\documentclass[11pt,a4paper]{article}
\usepackage[top=25mm,bottom=25mm,left=25mm,right=25mm,headheight=14pt]{geometry}
\usepackage{amsmath,amssymb,amsthm,mathtools,mathrsfs,graphicx,booktabs,longtable,tabularx,array,enumitem,xcolor,xurl}
\usepackage{xr-hyper}
\usepackage{hyperref,fancyhdr,lastpage}
\hypersetup{pdftitle={Global Existence and the Long-Wave Limit for Navier--Stokes Films with Order-One Thickness Variations},pdfauthor={Hang Yu},colorlinks=true,allcolors=black}
\setlist{leftmargin=1.7em,itemsep=3pt,topsep=4pt}
\allowdisplaybreaks[2]
\numberwithin{equation}{section}
\newtheorem{theorem}{Theorem}[section]
\newtheorem{proposition}[theorem]{Proposition}
\newtheorem{lemma}[theorem]{Lemma}
\newtheorem{corollary}[theorem]{Corollary}
\theoremstyle{definition}
\newtheorem{definition}[theorem]{Definition}

\theoremstyle{remark}
\newtheorem{remark}[theorem]{Remark}
\newcommand{\eps}{\varepsilon}
\newcommand{\TT}{\mathbb T}
\newcommand{\RR}{\mathbb R}

\newcommand{\cS}{\mathcal S}
\newcommand{\Rr}{\mathfrak R}
\newcommand{\norm}[1]{\left\|#1\right\|}

\newcommand{\ip}[2]{\left\langle #1,#2\right\rangle}
\newcommand{\av}[1]{\left\langle #1\right\rangle}
\newcommand{\dd}{\,\mathrm d}

\newcommand{\diag}{\operatorname{diag}}

\newcolumntype{Y}{>{\raggedright\arraybackslash}X}

\begin{document}
\title{Global Existence and the Long-Wave Limit\\
for Navier--Stokes Films with Order-One Thickness Variations}
\author{Hang Yu\thanks{Department of Mathematics, The Chinese University of Hong Kong, Shatin, NT, Hong Kong.\newline
Email: \href{mailto:hangyu@link.cuhk.edu.hk}{\texttt{hangyu@link.cuhk.edu.hk}}.}}
\date{}
\maketitle

\begin{abstract}
We prove global existence and justify the thin-film limit for
two-dimensional periodic Navier--Stokes films driven solely by surface
tension over a no-slip bottom. For sufficiently small aspect ratio
$\eps$, the initial thickness may vary by an amount comparable to its
mean. Our assumptions keep the initial kinetic energy small on the
natural scale of the surface energy while allowing initial velocities
far above the lubrication scale.

As $\eps\to0$, the velocity rescaled by the characteristic lubrication
speed converges in $L_Y^2H_X^2$ to the transported leading-order
lubrication profile, uniformly for all times after a fast viscous
initial layer. On the slow capillary time scale, the film thickness
differs from the solution of the thin-film equation with the same
initial thickness by $O(\eps^2)$ in $H^3$, uniformly for all time,
including the initial layer. For compatible data, we also prove global
strong regularity and exponential convergence to a flat film at rest.
\end{abstract}

{\small\tableofcontents}
\clearpage\section{Introduction}\label{s1:section}

\subsection{The problem and its motivation}\label{s1:motivation}

We consider a two-dimensional incompressible viscous fluid above a horizontal rigid bottom. The flow is horizontally periodic, with no slip at the bottom. Gravity is absent and surface tension acts on the free surface. Use the thickness
scale $d$, viscous time $\rho d^2/\mu$, velocity $\mu/(\rho d)$, and
pressure $\mu^2/(\rho d^2)$, where $\rho$, $\mu$, and $\sigma$ are the
density, viscosity, and surface tension. The dimensionless capillary
coefficient is
\begin{equation}\label{s1:capillary-parameter}
 \Rr=\frac{\rho\sigma d}{\mu^2}>0.
\end{equation}
It is fixed throughout the paper. The aspect ratio $\eps$ determines
the horizontal period $2\pi/\eps$. At viscous time $\tau$, the fluid
occupies
\[
 \Omega(\tau)=\{(x,z):x\in\RR/(2\pi\eps^{-1}\mathbb Z),\quad
                         0<z<\zeta(x,\tau)\}.
\]
Write $u^{\rm phys}$ and $p^{\rm phys}$ for the dimensionless Cartesian
velocity and pressure. Their equations and boundary conditions are
\begin{equation}\label{s1:NS}
 \begin{cases}
 \partial_\tau u^{\rm phys}
   +u^{\rm phys}\cdot\nabla u^{\rm phys}
   -\Delta u^{\rm phys}+\nabla p^{\rm phys}=0
                                      &\text{in }\Omega(\tau),\\
 \operatorname{div}u^{\rm phys}=0      &\text{in }\Omega(\tau),\\
 (p^{\rm phys}I-\mathbb D u^{\rm phys})n
                 =-\Rr\kappa_{\rm phys}(\zeta)n &\text{on }z=\zeta,\\
 \zeta_\tau=u^{\rm phys}_2-u^{\rm phys}_1\zeta_x
                                      &\text{on }z=\zeta,\\
 u^{\rm phys}=0                      &\text{on }z=0.
 \end{cases}
\end{equation}
Here $\mathbb D u=\nabla u+(\nabla u)^{\mathsf T}$,
$n=(-\zeta_x,1)/\sqrt{1+\zeta_x^2}$, and
$\kappa_{\rm phys}(\zeta)=\zeta_{xx}(1+\zeta_x^2)^{-3/2}$.
The complete traction condition fixes the pressure, including its
constant.

The long horizontal variable and capillary time are
\begin{equation}\label{s1:coordinates}
 X=\eps x,\qquad \alpha=\Rr\eps^4,\qquad T=\alpha\tau,
 \qquad h(X,T)=\zeta(X/\eps,T/\alpha),
 \qquad \TT=\RR/(2\pi\mathbb Z).
\end{equation}
Write $H$ for the leading approximation to $h$ on the capillary
time scale. At leading order the capillary pressure is $-\Rr\eps^2 H_{XX}$. Balancing
its horizontal gradient against vertical viscosity and measuring
horizontal velocity in units of $\alpha/\eps$ gives
$\partial_z^2 a_0=-H_{XXX}$. No slip at $z=0$ and zero leading
shear at $z=H$ give the profile and its flux
\begin{equation}\label{s1:leading-profile}
 a_0[H](X,z)=H_{XXX}(Hz-z^2/2),\qquad
 q_0[H]=\int_0^H a_0[H]\dd z=\tfrac13H^3H_{XXX}.
\end{equation}
Conservation of volume then gives the thin-film equation
\begin{equation}\label{s1:thin-film}
 H_T+\partial_X\bigl(\tfrac13H^3H_{XXX}\bigr)=0,
 \qquad H(0)=h_0.
\end{equation}
Here $h_0=h(\cdot,0)$. We give a sufficient condition on $h_0$ for
positive thickness at all times. It includes, for example, a cosine
wave whose trough and crest have heights $0.1$ and $1.9$ times the
mean.
For fixed $\Rr$, the initial velocity may have size $O(\eps\delta)$ in the norm of \eqref{s1:physical-natural-size}, whereas the characteristic lubrication velocity is of order $\Rr\eps^3$.

Theorems~\ref{s1:posterior} and~\ref{s1:main} give global
Navier--Stokes solutions. For sufficiently small $\delta$ and $\eps$, the free surface stays within $O(\eps^2)$ of the thin-film solution in $H^3$ for all time. Both evolutions start from the same height. After a viscous interval of length $L_*(1+|\log\eps|)$, the surface error tends to zero in $H^7$ and the velocity error relative to the transported leading film profile is $o(\Rr\eps^3)$ in $L_Y^2H_X^2$. These limits are uniform over the remaining time interval, even for fixed small $\delta$.

For compatible data we also obtain global strong regularity and exponential decay in the full spatial norms at fixed $\eps$. The tracking estimates are independent of the additional high initial velocity norms. This allows us to construct solutions by approximation for all initial velocities satisfying \eqref{s1:natural-data}. The comparison with the leading film
is stated in Remark~\ref{s1:uncorrected}.

For local existence and uniqueness with compatible data we follow
the regularization and iteration argument for the viscous problem
in the author's thesis~\cite{AuthorThesis}. Appendix~\ref{a2:local-match}
explains the reduction to pure capillarity and the regularity needed
for continuation.

\subsection{Literature review}\label{s1:related}

Solonnikov~\cite{Sol77} and Beale~\cite{Beale81} established local
solvability for viscous incompressible fluids with a free surface in
Lagrangian coordinates. For viscous surface waves without surface tension,
Guo and Tice~\cite{GuoTiceLocal} developed a local theory based on the
geometric form of the equations and a Galerkin method with a
time-dependent basis. Wu~\cite{Wu14} treated more general initial
geometries by introducing a parameter in the extension of the free
surface. Here the lower bound on the initial depth must suffice to keep
the Jacobian positive even when the displacement from the mean is large.

For small perturbations of a flat equilibrium with surface tension,
Beale~\cite{Beale84} proved global regularity, and Nishida, Teramoto and
Yoshihara~\cite{NTY04} proved exponential decay in the horizontally
periodic setting. Bae~\cite{Bae11} established global solvability in a
layer of finite depth. Cheng and Zheng~\cite{CZ24} obtained exponential
stability at lower regularity by combining horizontal energy estimates
with a nonlinear bootstrap argument. Tani and Tanaka~\cite{TT95}
studied large-time existence both with and without surface tension.

Without surface tension the dissipation does not control the highest
surface derivatives in the energy. Early global results in this
case include those of Sylvester~\cite{Syl90} and Hataya~\cite{Hat09}.
Guo and Tice coupled a high-order energy bound to the decay of a
lower-order energy. Their two-tier method gives algebraic decay in
horizontally infinite domains~\cite{GTinfinite} and almost exponential
decay in periodic domains~\cite{GTperiodic}. By exploiting anisotropic
decay of the velocity, Wang~\cite{Wang20} removed the additional
low-frequency assumption on the initial data and proved global
well-posedness in two and three dimensions. Sun~\cite{Sun24} obtained
optimal low-order decay in three dimensions with fewer derivatives. Wang, Tice and Kim~\cite{WTK14} studied
the coupled evolution of a free surface and an internal interface.
For the linearized problem, Tice and Zbarsky~\cite{TZ20} related the
decay rate to the order of the restoring force at the boundary.

A separate issue is the dependence of the estimates on the physical
parameters. Tan and Wang~\cite{Tan14} justified the zero surface tension
limit, Masmoudi and Rousset~\cite{MR17} obtained uniform regularity in
the vanishing viscosity limit, and Wang and Xin~\cite{WX21} treated
the simultaneous vanishing of viscosity and surface tension. In the
present long-wave regime the aspect ratio tends to zero. The viscous relaxation then takes place on a much shorter
time scale than the evolution of the surface.

For large surface variations one must also control the geometry
throughout the evolution. Coutand and Shkoller~\cite{CS07} proved local
well-posedness for the free-surface Euler equations with or without
surface tension. The splash constructions of Castro et al.~\cite{Castro19}
and Coutand and Shkoller~\cite{CS19} show that even a viscous free
surface can lose injectivity. In the present graph setting our task is
to keep the surface separated from the bottom while its height varies
by an amount comparable to the mean depth.

Nonflat reference states also arise in the theory of traveling waves.
Leoni and Tice~\cite{LT23} constructed traveling waves for the
free-boundary Navier--Stokes equations, and Koganemaru and
Tice~\cite{KT23} treated inclined or periodic configurations.
Banihashemi and Nguyen~\cite{BanNg26} constructed large periodic waves
for the Stokes and Navier--Stokes equations and proved stability for
the dynamic Stokes problem. Their analysis of the map from normal
stress to normal velocity is related to the stationary response in
Section~\ref{s2:stokes}. Brownfield and Nguyen~\cite{BN24} proved stability
of large, slowly traveling gravity waves in Darcy flow. Nguyen and
Stevenson~\cite{NS26} constructed large periodic waves in the same
model.
Stevenson and Tice~\cite{STstationary} studied stationary solutions of
the viscous shallow-water equations for forcing of small and large
amplitude.

Our reference surface evolves according to a fourth-order thin-film
equation. Bertozzi and Pugh~\cite[Theorem~17]{BertozziPugh1996}
studied the regularity and long-time behavior of nonnegative weak
solutions, and Laugesen~\cite{Laugesen2005} identified additional
dissipated energies. Here the comparison requires a strong solution
whose thickness stays strictly positive. Giacomelli and
Otto~\cite{GiacomelliOtto2003} justified the lubrication approximation
for spreading in a Darcy model. For capillary Stokes flow,
G\"unther and Prokert~\cite[Theorem~2.2]{GuntherProkert2008} justified
the thin-film approximation by estimates uniform in the thickness.
In that problem the instantaneous surface determines the velocity.
An independently prescribed Navier--Stokes velocity introduces an
initial relaxation during which the surface itself moves.

For gravity-driven flows with bottom slip, Bresch and Noble estimated
the remainder in the depth-averaged equations~\cite{Bresch07} and
justified the viscous shallow-water limit for prepared
data~\cite{Bresch11}. Stevenson and Tice~\cite{STbore} used a
shallow-water limit to construct traveling bores for the full
Navier--Stokes equations. For flow down an inclined plane, Ueno,
Shiraishi and Iguchi~\cite{USI16} derived uniform thin-film estimates.
Ueno and Iguchi~\cite[Assumption~2.1 and Theorem~2.2]{UenoIguchi2016}
then proved global error estimates for several long-wave approximations
of perturbations of a Nusselt flow. Their amplitude parameter is tied
to the aspect ratio, and the initial velocity satisfies preparation
conditions. In the purely capillary problem with a no-slip bottom,
Theorems~\ref{s1:posterior} and~\ref{s1:main} allow non-small relative
height variations and an initial velocity larger than the leading
lubrication velocity. We track the film issued from the original height,
including the displacement accumulated during relaxation.

\subsection{Coordinates, data, and comparison quantities}\label{s1:equations}

\emph{Initial heights.}
Write $\av f=(2\pi)^{-1}\int_0^{2\pi}f(X)\dd X$ and use this
normalization in all horizontal integrals. For surface functions set
$\widehat f(k)=\av{f(X)e^{-ikX}}$ and
$\|f\|_{H^s}^2=\sum_k(1+k^2)^s|\widehat f(k)|^2$. Fix the mean $\bar h>0$,
a margin $0<\eta_*<1$ and a bound $M_9<\infty$. For a strictly
positive initial height with $\av{h_0}=\bar h$, put $u_0=h_0/\bar h$
and set
\begin{equation}\label{s1:criterion}
 \begin{gathered}
 E_0=\av{|(u_0)_X|^2},\qquad S_0=\av{u_0^{-3/2}},\qquad
 K_0=E_0\left(\frac{S_0^2}{12}+\frac{45}{16}\right),\\
 b_1=1-\pi\sqrt{E_0/3},\qquad
 b_2=\frac{31-22\sqrt{K_0}}{7(4+\sqrt7)}.
 \end{gathered}
\end{equation}
As in Definition~\ref{s3:positive-class}, both theorems require
\begin{equation}\label{s1:class}
 \norm{h_0}_{H^9(\TT)}\le M_9,\qquad
 \bigl[b_1\ge\eta_*\quad\text{or}\quad K_0\le(31/22)^2-\eta_*\bigr],
\end{equation}
where the norm bound is required in either case. By
Theorem~\ref{s3:global-film} and Corollary~\ref{s3:mean-scaling},
the solution of \eqref{s1:thin-film} exists for all time and satisfies
\begin{equation}\label{s1:lower}
 H(X,T)\ge\bar h\max\{b_1,(\max\{b_2,0\})^4\}>0 .
\end{equation}
The right side has a positive lower bound depending only on
$\bar h$ and $\eta_*$. The $H^9$ bound controls the derivatives
needed for comparison with the fluid.

\emph{Initial velocities.}
We use the fixed strip $\cS=\TT\times(0,1)$. The coordinates and
fluxes are those of Definitions~\ref{coordinates}
and~\ref{piola}. For a scalar periodic function $f$, let $E_\eps f$
solve
\[
 (\partial_Y^2+\eps^2\partial_X^2)E_\eps f=0,
 \qquad E_\eps f|_0=0,\quad E_\eps f|_1=f.
\]
The map anchored at the initial surface is
\begin{equation}\label{s1:fixed-map}
 \begin{gathered}
 \phi=Yh_0+E_\eps(h-h_0),\qquad
 F_\phi(X,Y)=(X/\eps,\phi(X,Y)),\\
 J=\phi_Y,\qquad G=\eps\phi_X,\qquad
 R_\phi=\begin{pmatrix}J^{-1}&0\\G/J&1\end{pmatrix}.
 \end{gathered}
\end{equation}
The chart requires $J>0$. The bound for the reference chart is
proved in Proposition~\ref{s3:reference}. For the actual chart one
uses the initial displacement estimate in Theorem~\ref{entry:existing}
and then the comparison in Definition~\ref{s5:horizontal-norm}.
A smooth flux $f=(P_f,Q_f)$ has scaled vector $z_f=(P_f,\eps Q_f)$ and
satisfies
\begin{equation}\label{s1:flux}
 P_{f,X}+Q_{f,Y}=0,\qquad f|_0=0,\qquad
 Bf=Q_f|_1=-\partial_X\int_0^1P_f\dd Y.
\end{equation}
The integral defines $Bf$ distributionally when needed. The velocity
spaces $H$ and $V$ are the completions of smooth fluxes satisfying
these constraints in the first and second norms below. In $H$ the
divergence constraint and the weak zero normal trace at the bottom
persist. In $V$ the entire bottom trace vanishes.
As in Definition~\ref{velocity-spaces}, for integers $r\ge0$ we use
\begin{align}\label{s1:data-norms}
 \|f\|_H^2&=\|z_f\|_{L^2(\cS)}^2,\qquad
 \|f\|_V^2=\|z_f\|_2^2+\|\partial_Yz_f\|_2^2
                                      +\|\eps\partial_Xz_f\|_2^2,\notag\\
 \|f\|_{H_X^r}^2&=\sum_{j=0}^r\|\partial_X^jf\|_H^2,
 \qquad
 \|f\|_{V_X^r}^2=\sum_{j=0}^r\|\partial_X^jf\|_V^2.
\end{align}
Thus $H_X^r$ counts horizontal derivatives of both components with the
displayed weight on the second component. In $V_X^r$ the normal
derivative is also controlled at each horizontal order. For Cartesian
vectors we use the unweighted horizontal norm
\begin{equation}\label{s1:cartesian-horizontal}
 \|w\|_{L_Y^2H_X^r}^2
     =\sum_{j=0}^r\|\partial_X^jw\|_{L^2(\cS)^2}^2.
\end{equation}

The slow flux $U$ and natural flux $v$ are defined by
\begin{equation}\label{s1:velocity-scale}
 u^{\rm phys}\circ F_\phi
    =\frac\alpha\eps R_\phi z_U
    =\sqrt{\Rr}\,\eps R_\phi z_v,
 \qquad v=\sqrt\alpha U,\qquad h_T=BU.
\end{equation}
The natural initial velocity assumption is
\begin{equation}\label{s1:natural-data}
 v_0\in H_X^6\cap V,\qquad
 \|v_0\|_{H_X^6}+\|v_0\|_V\le\delta,
 \qquad U(0)=v_0/\sqrt\alpha.
\end{equation}
In particular, $V$ control in \eqref{s1:natural-data} is required
only at horizontal order zero. For the fixed bounded positive initial surface class, multiplication
by $R_{Yh_0}$ in \eqref{s1:velocity-scale} gives
\begin{equation}\label{s1:physical-natural-size}
 \|u^{\rm phys}(0)\circ F_{Yh_0}\|_{L_Y^2H_X^6}
           \le C\sqrt{\Rr}\,\eps\delta.
\end{equation}
The normalization $v=\sqrt\alpha U$ absorbs the coefficient $\alpha$
in the kinetic energy \eqref{s6:physical-energy}. The factor for
a bounded slow reference flux in \eqref{s1:velocity-scale}
is $\alpha/\eps=\Rr\eps^3$.

\emph{The comparison on the moving domain.}
We first compare the fluid to a corrected film. The mean-zero
correction $\chi$ solves the linear equation \eqref{s3:chi-eq} with
$\chi(0)=0$. With the horizontal velocity $a^{\mathrm a}(X,z)$, polynomial in $z$ and defined in
\eqref{s3:reference-def}, set
\begin{equation}\label{s1:corrected-reference}
 \begin{gathered}
 b=H+\eps^2\chi,\quad
 \psi=Yh_0+E_\eps(b-h_0),\quad
 w^{\mathrm a}(X,z)=-\int_0^z\partial_Xa^{\mathrm a}(X,s)\dd s,\\
 A=(P_A,Q_A),\qquad
 P_A=\psi_Y(a^{\mathrm a}\circ\psi),\quad
 Q_A=w^{\mathrm a}\circ\psi-\psi_X(a^{\mathrm a}\circ\psi).
 \end{gathered}
\end{equation}
Then $b(0)=h_0$ and $b_T=BA$ exactly by \eqref{s3:BA}.
The pair $(A,b)$ is determined by $h_0$ and $\eps$, independently of
$v_0$. Its pressure normalizations are
\begin{equation}\label{s1:reference-pressure}
 p_A=\eps^{-1}\pi^{\mathrm a}\circ\psi,\qquad
 \Pi_A=\eps p_A=\pi^{\mathrm a}\circ\psi,
\end{equation}
where $\pi^{\mathrm a}$ is the scalar pressure in \eqref{s3:reference-def}.
Its velocity transported to the actual fluid region
is defined by $u_A\circ F_\phi=(\alpha/\eps)R_\phi z_A$. We measure
the errors
\[
 W=U-A,\qquad \eta=h-b,\qquad \eta_T=BW,\qquad \av\eta=0.
\]

\emph{Tracking norms.}
To measure the time derivative along with two horizontal derivatives,
we introduce a small fixed constant $\kappa>0$ and set
\begin{equation}\label{s1:time-weight}
 \begin{gathered}
 c_\kappa=\kappa\eps^2,\qquad
 \Lambda_\kappa=c_\kappa\partial_T=(c_\kappa/\alpha)\partial_\tau,\\
 \mathcal I_2=\{(0,0),(1,0),(2,0),(0,1)\},\qquad
 D_I=\partial_X^j\Lambda_\kappa^\ell\quad (I=(j,\ell)).
 \end{gathered}
\end{equation}
Write $W_I=D_IW$, $\eta_I=D_I\eta$. For mean-zero surface functions
we use the norms
\[
 Z_r(f)^2=\sum_{k\ne0}\frac{(1+k^2)^r|k|^6}{1+(\eps|k|)^3}
                          |\widehat f(k)|^2,\qquad r=0,6 .
\]
We use the fixed positive weights $\omega_I$ of
Proposition~\ref{s5:mixed-energy}.
The mixed energy and dissipation are
\begin{align}\label{s1:mixed-norms}
 E_\kappa&=\sum_{I\in\mathcal I_2}\omega_I
       \{\alpha\|W_I\|_H^2+\|\eta_I\|_{H^1}^2\},\notag\\
 D_\kappa&=\sum_{I\in\mathcal I_2}\omega_I
       \{\|W_I\|_V^2+Z_0(\eta_I)^2\}.
\end{align}
Six horizontal derivatives are controlled separately by
\begin{align}\label{s1:horizontal-norms}
 x^2&=\alpha\|W\|_{H_X^6}^2+\|\eta\|_{H^7}^2,\notag\\
 d^2&=\|W\|_{V_X^6}^2+Z_6(\eta)^2 .
\end{align}
For purely spatial derivatives the stationary Stokes response supplies
the surface dissipation, including frequencies above $\eps^{-1}$.
For $\Lambda_\kappa\eta$ we use the kinematic relation and the normal
trace estimate in \eqref{tracking:time-surface}.

Choose $L_*\ge1$ as in Section~\ref{s4:section} and set
\begin{align}\label{s1:budgets}
 L&=L_*(1+|\log\eps|),\qquad T_e=\alpha L,\notag\\
 b_\eps(\delta)&=\delta^2+\eps^2(1+\delta L^2)+\eps^4L^3
      +\eps^{4/3}[\delta+\eps^2(1+L)]^{2/3},\notag\\
 B_\eps(\delta)&=b_\eps(\delta)+\eps^4,\qquad
 K_\eps(\delta)=\delta^2/L+\eps^4(1+L+b_\eps(\delta)).
\end{align}
The dependence on $\delta$ records the contribution of the initial
motion to the surface displacement. For the range of parameters
used below,
\[
 \sqrt{B_\eps(\delta)}\asymp\delta+\eps,\qquad
 \sqrt{K_\eps(\delta)}\asymp\delta/\sqrt L+\eps^2\sqrt{1+L}.
\]

\emph{Compatible data.}
For full spatial regularity we use the height chart
\begin{equation}\label{s1:height-coordinates}
 \Psi_h(X,Y)=(X/\eps,Yh(X,T)),\qquad
 w=(\eps/\alpha)u^{\rm phys}\circ\Psi_h,\qquad
 z_{\mathcal U}=(h w^1,w^2-\eps Yh_Xw^1).
\end{equation}
We write the normalized pressure $p$ in the chart currently used,
\begin{equation}\label{s1:pressure-normalization}
 \begin{aligned}
 p&=(\eps/\alpha)p^{\rm phys}\circ F_\phi
                 &&\text{in the anchored chart},\\
 p&=(\eps/\alpha)p^{\rm phys}\circ\Psi_h
                 &&\text{in the height chart}.
 \end{aligned}
\end{equation}
When both pressures occur we denote these pullbacks by $p^\phi$
and $p^h$, respectively. Both charts coincide at $T=0$, so
$U(0)=\mathcal U(0)$. Although $BU=B\mathcal U=h_T$ throughout
the evolution, their interior time derivatives generally differ. The extra assumption for a solution
with full spatial regularity is
$w_0=R_{Yh_0}z_{v_0}/\sqrt\alpha\in H^8(\cS)^2$, together with the
actual compatibility conditions through order three in
Definition~\ref{local:compatibility}. A subscript $j$ and
superscript $0$ denote $\partial_T^j$ evaluated at zero in the
height chart. Momentum, divergence, kinematics and the pressure
equation determine these derivatives recursively. They must satisfy
the no-slip and full traction conditions differentiated through
order three and have the regularity
\begin{equation}\label{s1:initial-chain}
 \begin{aligned}
 \mathcal U_j^0&\in H^{8-2j},&&0\le j\le4,\\
 p_j^0&\in H^{7-2j},&&0\le j\le3,\\
 h_j^0&\in H^{19/2-2j},&&1\le j\le4,
 \qquad h_5^0=B\mathcal U_4^0\in H^{-1/2}.
 \end{aligned}
\end{equation}
The smallness condition remains \eqref{s1:natural-data}.

\subsection{Main results}\label{s1:results}

\begin{theorem}[Global regularity, thin-film tracking, and decay]
\label{s1:posterior}
Fix $\Rr>0$, $\bar h>0$, $0<\eta_*<1$ and $M_9<\infty$.
In terms of these parameters one can choose the energy weights,
then $\kappa>0$ sufficiently small, and constants $L_*\ge1$,
$\delta_0>0$ and $\eps_0=\eps_0(\kappa)>0$ with
$\Rr\eps_0/\kappa\le1$. Let $0\le\delta\le\delta_0$ and
$0<\eps\le\eps_0$. Assume that $h_0>0$ has mean $\bar h$ and
satisfies \eqref{s1:class}, and that
\[
 v_0\in H_X^6\cap V,\qquad
 \|v_0\|_{H_X^6}+\|v_0\|_V\le\delta,\qquad
 w_0=R_{Yh_0}z_{v_0}/\sqrt\alpha\in H^8(\cS)^2 .
\]
Require compatibility through order three as in
Definition~\ref{local:compatibility} with
\eqref{s1:initial-chain}. No smallness is imposed on
$\|w_0\|_{H^8}$.

Problem~\eqref{s1:NS} has a global strong solution with uniformly
positive height. In the height chart \eqref{s1:height-coordinates},
\begin{equation}\label{s1:global-regularity}
 \begin{aligned}
 h&\in C([0,\infty);H^9),\qquad
       h-\bar h\in L^2(0,\infty;H^{19/2}),\\
 w&\in C([0,\infty);H^8)\cap L^2(0,\infty;H^9),\\
 p&\in C([0,\infty);H^7)\cap L^2(0,\infty;H^8).
 \end{aligned}
\end{equation}
These integrated high-order bounds are at fixed $\eps$ and may
depend on the finite high initial norms. The solution has the full
time regularity \eqref{s6:local-class} on every finite interval.
In particular, it attains the initial height and Cartesian velocity
in their original $H^9$ and $H^8$ spaces.

At the prescribed time $T_e=\alpha L\le1$ in \eqref{s1:budgets},
the errors relative to \eqref{s1:corrected-reference} satisfy
\begin{align}\label{s1:entry}
 E_\kappa(T_e)&\le C\alpha b_\eps(\delta),\notag\\
 x(T_e)^2&\le C\{\delta^2/L+\eps^4(1+L)\}.
\end{align}
There are uniform $C,\beta>0$ such that
\begin{align}\label{s1:global-budgets}
 \sup_{T\ge T_e}e^{\beta(T-T_e)}E_\kappa(T)
   +\int_{T_e}^{\infty}e^{\beta(T-T_e)}D_\kappa(T)\dd T
                       &\le C\alpha B_\eps(\delta),\\
 \sup_{T\ge T_e}e^{\beta(T-T_e)}x(T)^2
   +\int_{T_e}^{\infty}e^{\beta(T-T_e)}d(T)^2\dd T
                       &\le CK_\eps(\delta).\notag
\end{align}
Consequently, for a uniform $\lambda>0$ and every $T\ge T_e$,
\begin{align}\label{s1:surface-tracking}
 \|h(T)-H(T)\|_{H^3}
    &\le C\eps^2e^{-\lambda(T-T_e)}(1+\sqrt{B_\eps(\delta)}),\notag\\
 \|h(T)-H(T)\|_{H^7}
    &\le Ce^{-\lambda(T-T_e)}(\sqrt{K_\eps(\delta)}+\eps^2),\\
 \|u^{\rm phys}\circ F_\phi-u_A\circ F_\phi\|_{L_Y^2H_X^2}
    &\le C\Rr\eps^3e^{-\lambda(T-T_e)}\sqrt{B_\eps(\delta)}.
       \label{s1:velocity-tracking}
\end{align}
The constants and smallness thresholds in these tracking estimates
are independent of $\eps$ and of the additional high initial velocity
norm.

For each fixed admissible $\eps$, there are $T_*\ge T_e$ and
$\lambda_8>0$, depending only on $\eps$ and the fixed parameters above,
such that
\begin{equation}\label{s1:posterior-decay}
 \alpha\|w(T)\|_{H^8}^2+\|p(T)\|_{H^7}^2
          +\|h(T)-\bar h\|_{H^9}^2
       \le C_{\rm hi}e^{-\lambda_8(T-T_*)},\qquad T\ge T_*.
\end{equation}
The finite amplitude $C_{\rm hi}$ may depend on the additional high
initial norms. More precisely, the differentiated energy of the actual
Navier--Stokes solution obeys the Lyapunov inequality \eqref{sr:late}.
\end{theorem}
The proof is given \hyperref[main:compatible-proof]{at the end of Section~\ref*{s6:section}}.

\begin{theorem}[Global tracking for natural initial velocities]
\label{s1:main}
Fix $\Rr>0$ and the class \eqref{s1:class} of positive initial
heights with mean $\bar h$. Take the constants of
Theorem~\ref{s1:posterior}. For $0\le\delta\le\delta_0$ and
$0<\eps\le\eps_0$, let $h_0$ belong to this class and assume only
\[
 v_0\in H_X^6\cap V,\qquad \|v_0\|_{H_X^6}+\|v_0\|_V\le\delta .
\]
Problem~\eqref{s1:NS} has a global solution with uniformly positive
height. In the anchored chart \eqref{s1:fixed-map} it satisfies
\begin{align}\label{s1:natural-class}
 U&\in C([0,\infty);H_X^6)\cap L^2(0,\infty;V_X^6),\notag\\
 v=\sqrt\alpha U&\in C_{\rm w}([0,\infty);V),\qquad
 h\in C([0,\infty);H^7),\\
 h-\bar h&\in L^2(0,\infty;H^{15/2}),\qquad
 v(0)=v_0,\quad h(0)=h_0.\notag
\end{align}
Thus $v_0$ is attained strongly in $H_X^6$ and weakly in $V$,
and $h_0$ is attained strongly in $H^7$. At $T_e=\alpha L$ the
solution satisfies both bounds in \eqref{s1:entry}. It obeys the
global estimates \eqref{s1:global-budgets} and, for all $T\ge T_e$,
the height and velocity bounds
\eqref{s1:surface-tracking}--\eqref{s1:velocity-tracking},
with the same uniform constants. The reference is determined by
the original height $h_0$.

For every $0<a<b<\infty$, the Cartesian fields on the
anchored chart satisfy
\begin{equation}\label{s1:natural-strong-class}
 \begin{aligned}
 u^{\rm phys}\circ F_\phi&\in CH^2\cap L^2H^3,\\
 (\partial_\tau u^{\rm phys})\circ F_\phi
                         &\in CL^2\cap L^2H^1,\\
 p^{\rm phys}\circ F_\phi&\in CH^1\cap L^2H^2.
 \end{aligned}
\end{equation}
Here $CH^s=C([a,b];H^s(\cS))$ and $L^2H^s=L^2(a,b;H^s(\cS))$.
The velocity derivative is taken in Eulerian coordinates before
pullback. The positive-time estimates of
Proposition~\ref{regularity:positive} hold with constants that
may depend on $\eps,a,b$.
\end{theorem}
The proof is given \hyperref[main:natural-proof]{at the end of Section~\ref*{s6:section}}.

The mixed estimate in both theorems also controls the time derivative
of the flux error. Indeed, the $(0,1)$ terms in \eqref{s1:mixed-norms}
control $\alpha\|\Lambda_\kappa W\|_H^2$ and
$\|\Lambda_\kappa W\|_V^2$, respectively. Since
$\partial_\tau W=(\alpha/c_\kappa)\Lambda_\kappa W$ and
$\alpha/c_\kappa^2=\Rr/\kappa^2$, \eqref{s1:global-budgets} gives
for $T\ge T_e$
\begin{equation}\label{s1:acceleration}
 \begin{aligned}
 \|\partial_\tau W(T)\|_H
 &\le C\frac{\Rr\eps^2}{\kappa}
       e^{-\beta(T-T_e)/2}\sqrt{B_\eps(\delta)},\\
 \int_T^\infty e^{\beta(s-T)}\|W_T(s)\|_V^2\dd s
 &\le C\frac{\Rr}{\kappa^2}e^{-\beta(T-T_e)} B_\eps(\delta).
 \end{aligned}
\end{equation}
These derivatives are taken at fixed strip coordinates. The estimate
on unit intervals appears in \eqref{s5:acceleration-window}.
The physical velocity in \eqref{s1:velocity-tracking} carries the factor
$\alpha/\eps$, and the decay is measured in $T=\alpha\tau$.

\begin{remark}[Uniform comparison with the leading film]
\label{s1:uncorrected}
For either solution in Theorems~\ref{s1:posterior} and~\ref{s1:main}, the comparison of the
surfaces in $H^3$ holds from the initial time. More precisely,
\[
  \sup_{T\ge0} e^{\lambda T}\|h(T)-H(T)\|_{H^3}
  \le C\eps^2 .
\]
Let $A^{(0)}=\mathcal P_{\psi_H}[a_0[H]]$ be the Piola flux on the graph of $H$ in \eqref{s3:profile-Piola-map}--\eqref{s3:leading-reference}
and define the transported leading film velocity by
$u_0^{\mathrm{film}}\circ F_\phi=(\alpha/\eps)R_\phi z_{A^{(0)}}$.
For $T\ge T_e$ we have
\begin{equation}\label{s1:leading-velocity-tracking}
  \frac{\|(u^{\mathrm{phys}}-u_0^{\mathrm{film}})\circ F_\phi
          \|_{L_Y^2 H_X^2}}{\Rr\eps^3}
  \le C_\kappa e^{-\lambda(T-T_e)}
  \left(\eps^{1/2}B_\eps(\delta)^{3/8}
                         K_\eps(\delta)^{1/8}
        +\eps^2\right).
\end{equation}
Consequently, for each fixed admissible $\delta$, the velocity error
divided by $\Rr\eps^3$ tends to zero uniformly for
$T\ge T_e$ as $\eps\downarrow0$. The surface error in $H^7$
also tends to zero uniformly on this interval by \eqref{s1:surface-tracking}.

For $0<\eta_*\le211/154880$, there is a common radius $\rho>0$
such that both theorems apply, under their respective velocity
assumptions, to the initial heights
\begin{equation}\label{s1:non-small-example}
 \begin{gathered}
 h_0=\bar h\bigl(1+a\cos(X-\vartheta)+r_0\bigr),\qquad
 |a|\le9/10,\quad \vartheta\in\TT,\\
 \av{r_0}=0,\qquad \norm{r_0}_{H^1}<\rho,\qquad
 \norm{h_0}_{H^9}\le M_9 .
 \end{gathered}
\end{equation}
Indeed, $h_0/\bar h\ge1/20$ and
$K_0\le(31/22)^2-211/154880$ throughout the indicated $H^1$
neighborhood. For $r_0=0$, the slope condition $b_1>0$ alone would
require $|a|<\sqrt6/\pi$.
\end{remark}
The proof is given \hyperref[main:film-proof]{at the end of Section~\ref*{s6:section}}.

\begin{remark}[Release from rest]\label{s1:rest}
Let $h_0=\bar h(1+a\cos(X-\vartheta))$ be an admissible nonflat profile in \eqref{s1:non-small-example} with $0<|a|\le9/10$ and $M_9$ sufficiently large, and set $v_0=0$. Theorem~\ref{s1:main} applies with $\delta=0$. These data already fail the first differentiated no-slip condition of Theorem~\ref{s1:posterior}. Indeed, if the data were compatible, the initial physical pressure
$p_0^{\rm phys}$ would be harmonic and the initial acceleration would
equal $-\nabla p_0^{\rm phys}$. Differentiating the no-slip condition
would give $\nabla p_0^{\rm phys}=0$ on the flat bottom. Thus
$p_0^{\rm phys}$ would have constant Dirichlet data and zero Neumann
data there. A Fourier expansion in a horizontal strip above the bottom,
followed by unique continuation, would make $p_0^{\rm phys}$ constant
throughout the fluid. The normal stress condition would then force the periodic graph to have constant curvature and hence to be flat.
Indeed, integrating
$\partial_x(\zeta_x/\sqrt{1+\zeta_x^2})=\mathrm{const}$
over one period gives zero curvature, and a periodic affine graph is
flat. In the compatible approximation of these data the smallness
bounds may tend to zero as in Proposition~\ref{realization:density-main}.
\end{remark}

\subsection{Main analytical difficulties and ideas of the proof}\label{s1:ideas}

\subsubsection*{Positive geometry and the reference film}

Unlike the usual perturbative setting for viscous free-boundary problems, we do not
require the initial surface to be close to a flat equilibrium in the long-wave
coordinates. Although the physical slope is small owing to the long-wave scaling,
the film thickness and its horizontal derivatives in the rescaled coordinates need
not be small. In particular, the coefficients of the transformed mass and viscous
forms cannot in general be regarded as small perturbations of constant coefficients.

The first difficulty is therefore to develop spatial estimates that remain valid for
non-small positive geometries, with constants independent of the aspect ratio
\(\varepsilon\). This requires, in particular, uniform coercivity of the complete
viscous form, suitable anisotropic product and trace estimates, and careful control
of the derivatives of the coordinate transformation. Throughout the analysis, we
distinguish the smallness arising from the long-wave scaling from the boundedness of
the underlying non-small geometry. Sections~\ref{s2:spaces} and~\ref{s2:products}
develop these estimates, in particular Proposition~\ref{s2:form-comparison} and
Lemmas~\ref{s2:traces}--\ref{s2:hessian}.

Positive thickness at the initial time does not give a useful
lower bound later through the mechanical energy alone. The dissipation of
the slope energy and of a negative-power entropy, together with the
prescribed mean, gives a global positive thin-film solution by
Theorem~\ref{s3:global-film}. This furnishes a lower bound even for
profiles outside the direct slope criterion. We use that solution
as a time-dependent reference, with its large variations included
in the coefficients of the linear forms.

For the fluid there are two conditions to preserve. Besides the
thickness we must control the Jacobian of the chart
\eqref{s1:fixed-map}. On the initial interval the increment is
measured from $h_0$. Later, writing $\phi=\psi+E_\eps(h-b)$
separates the reference Jacobian from the derivative of the error.
Proposition~\ref{s3:reference} bounds $\psi_Y$ from below, and the
$H^7$ error controls the perturbation of that derivative. In each
interval the energy estimates start under lower bounds on the
geometry and improve them by continuity. This avoids assuming the
persistence of the chart for the entire evolution.

\subsubsection*{Initial relaxation and surface displacement}

With \(\Rr>0\) fixed, the natural initial velocity
assumption~\eqref{s1:natural-data} allows a physical velocity of order
\(\varepsilon\delta\), whereas the leading lubrication velocity is of order
\(\varepsilon^3\). Thus, even when \(\delta\) is small, the initial velocity may be
much larger than the velocity associated with the thin-film dynamics. In the slow
variables, this mismatch becomes singular as \(\varepsilon\) tends to zero.

A direct stability argument around the lubrication profile is therefore not
appropriate at the initial time. We first analyze the viscous relaxation in the fast
time variable \(\tau\), related to the slow time \(T\) by
\[
T=\alpha\tau,
\qquad
\alpha=\Rr\varepsilon^4.
\]

The natural velocity variable is \(v=\sqrt{\alpha}U\). In Section~\ref{s4:section}
we write \(h\) and \(v\) as functions of \(\tau\). In these variables, viscosity
acts on the fast time scale, while the motion of the surface is governed by
\[
h_\tau=\sqrt{\alpha}Bv.
\]

The accumulated surface displacement need not vanish as the initial velocity relaxes. Since the reference film starts from the original height, we must estimate the time integral of the normal flux.
In slow-time notation for the surface this reads
\[
 h(\alpha\tau)-h_0=\sqrt\alpha\int_0^\tau Bv(s)\dd s .
\]
Decay of the velocity at the final time alone would leave this
integral uncontrolled. For the lower comparison norm,
\eqref{entry:impulse-integral} uses
\[
 \|Bv\|_{H^3}\le C\|v\|_{H_X^4}
 \le C\|v\|_{H_X^2}^{1/2}\|v\|_{H_X^6}^{1/2}.
\]
The first factor supplies decay, while the second remains bounded.
The exponentially decreasing part of the integrand has a uniformly
bounded integral. The part supplied by capillarity carries a power
of $\eps$ which offsets the logarithmic length of the interval.
This is the origin of the $O(\eps^2)$ displacement bound
in the proof of Remark~\ref{s1:uncorrected}.

An additional complication is that the natural initial velocity class does not
provide all the stronger form and acceleration norms at the initial time. Requiring
these quantities to be small initially would substantially restrict the
admissible initial velocities.

To overcome this difficulty, we introduce time-weighted estimates. In particular,
during the fast evolution we employ the weighted quantities of
Definition~\ref{s4:spatial-definition} and Lemma~\ref{entry:low-tests}, given
in~\eqref{entry:J0S1},
\[
\sup_{0<\tau\le t}\sqrt{\tau}\,\|v(\tau)\|_{V_X^1}
\qquad\text{and}\qquad
\tau v_\tau\ \text{in } L^\infty_\tau H\cap L^2_\tau V.
\]

These estimates provide positive-time bounds for stronger form norms and
acceleration norms without imposing the corresponding stronger initial assumptions.
They are used together with the unweighted horizontal dissipation, rather than as a
replacement for it.

The first weighted acceleration test supplies the time integral
used when the viscous term is integrated by parts in the second
test. Both estimates enter the localization at the bottom wall.
In particular, the proof does not require an initial $V_X^1$ bound
in the smallness hypothesis.

For a compatible strong solution that reaches the end of this layer,
Theorem~\ref{entry:existing} gives two entrance estimates at the same time
\[
T_e=\alpha L,
\qquad
L=L_*(1+|\log\varepsilon|).
\]

The first, Proposition~\ref{entry:low}, provides the small mixed energy required
for the precise long-wave comparison. The second, Proposition~\ref{entry:high},
yields the higher horizontal regularity needed to control the geometry and the
nonlinear coefficients. In obtaining the latter, comparison with an auxiliary
evolution on the frozen initial geometry provides an additional gain in the
contribution of the initial velocity, from \(\delta^2\) to \(\delta^2/L\) in the
squared estimate (Lemma~\ref{entry:comparison} and
Appendix~\ref{frozen:appendix}).

The preceding interpolation argument cannot be repeated at the
highest surface order. Indeed the integrated flux formula for $Bv$
would then require two more horizontal derivatives than are
available. On the frozen graph the homogeneous evolution with
initial velocity and zero surface displacement admits a stronger
decay estimate than the one for general initial pairs. The comparison
in Lemma~\ref{entry:comparison} lets us use that gain at the
single time $L$. We never reset the initial height of the reference
film at the end of the layer.

\subsubsection*{The corrected thin-film reference}

The scale of the kinetic energy determines the required accuracy
of the reference. In the estimate for $E_\kappa/\alpha$, an
$O(\eps^2)$ residual would contribute a term of order one after
squaring and dividing by $\alpha=\Rr\eps^4$. For the static terms
the second-order correction reduces this contribution to
$O(\eps^4)$. The time-dependent residuals must also be estimated
in the norms of Section~\ref{s3:residual-subsection}.

We therefore introduce a second-order corrected reference surface
\[
b=H+\varepsilon^2\chi,
\]
together with the corresponding correction of the velocity and pressure obtained
from the stationary Stokes expansion (Section~\ref{s3:reference-subsection}
and~\eqref{s3:chi-eq}).

The equation for $\chi$ matches the coefficient of $\eps^2$ in
the flux law, with $\chi(0)=0$. This still leaves a finite flux
defect on the corrected graph. In \eqref{s3:reference-def},
$\Delta q$ is the prescribed flux minus the flux of the unadjusted
profile. We add $\Delta q\,\rho_b$, where $\int_0^b\rho_b\,\dd z=1$,
and recover the vertical velocity by incompressibility. The resulting
pair satisfies
\[
 b_T=BA,\qquad \eta_T=B(U-A)=BW.
\]
Thus every surface test of the error equation has the same kinematic
identity as the underlying evolution. A residual in this identity
would be differentiated along with the surface and would also
enter the time derivative of the cross term used below.

The introduction of the second-order correction also creates a regularity
difficulty. The corrected flux involves higher horizontal derivatives of the
thin-film profile, and the residual estimates require a finite number of mixed
spatial and temporal derivatives. These quantities cannot all be controlled
uniformly up to the initial time using additional initial regularity, since we wish
to retain the prescribed \(H^9\) initial surface class.

For this reason, the corrected reference is accompanied by finite families of
time-weighted regularity estimates (Proposition~\ref{s3:weighted} and
Lemma~\ref{s3:jets}). These estimates exploit the smoothing of the thin-film
equation and of the linear equation for \(\chi\), allowing the higher reference
norms to be used at the appropriate positive times without strengthening the initial
regularity assumptions.

For example, the cost of one extra horizontal derivative of the
fourth-order flow can be $T^{-1/4}$. When it is accompanied by
$\eps$ the cost on the comparison interval is bounded by
$\eps T_e^{-1/4}=\Rr^{-1/4}L^{-1/4}$. This explains why the
starting time matters even in estimates that concern only the
reference solution. The estimates for the complete traction and
the body residual are collected in Proposition~\ref{s3:residual}.

\subsubsection*{Surface dissipation and the two energies}

The classical mechanical energy identity provides viscous dissipation of the
velocity. However, it does not directly yield the higher-order surface dissipation
needed to close the estimates for a moving free boundary.

This difficulty is particularly significant in the present formulation, since the
transformed viscous form contains second derivatives of the coordinate map. At high
horizontal orders, differentiation of these coefficients produces terms involving
higher derivatives of the surface. Estimating such terms solely through the surface
energy may lead to derivative loss.

To recover the missing dissipation, we associate with a mean-zero surface variation
\(f\) with \(Z_0(f)<\infty\) a stationary capillary Stokes response \(l_{h,f}\),
defined on the current geometry in Section~\ref{s2:stokes} through
\[
a_h(l_{h,f},\Phi)
=
-K_h(f,B\Phi),\qquad \Phi\in V,
\]
where $a_h$ is the complete viscous form. With
$a_\Sigma=(1+\eps^2h_X^2)^{-3/2}$ the expression for smooth traces
is $K_h(f,g)=\av{a_\Sigma f_Xg_X}$. For a general test we use
\[
 K_h(f,B\Phi)
 =\langle-\partial_X(a_\Sigma f_X),B\Phi
      \rangle_{\mathcal B_\eps^*,\mathcal B_\eps}.
\]
This pairing uses the normal trace space in Lemma~\ref{s2:trace}.

For the purely horizontal derivatives, the response is incorporated into the energy
through a cross term of the form
\[
-\theta\alpha M_h(\partial_X^jW,l_{h,\partial_X^j\eta}),
\]
with \(\theta>0\) suitably chosen (Lemma~\ref{tracking:current-cross}). When
differentiated along the evolution, this cross term generates the additional
positive quantity associated with the stationary Stokes response. Indeed, with
\(f=\partial_X^j\eta\), the test \(\partial_X^jW-\theta l_{h,f}\) gives
\[
 -\theta K_h(f,Bl_{h,f})=\theta a_h(l_{h,f},l_{h,f})
 \ge c\theta Z_0(f)^2
\]
by Proposition~\ref{s2:lift-dissipation}. We use this test for \(0\le j\le2\) in the
mixed estimate and for \(0\le j\le6\) in the higher horizontal estimate
(Propositions~\ref{s5:mixed-energy} and~\ref{tracking:high-energy}).

One of the essential features of this approach is that it retains the different
dissipation scales at low and high horizontal frequencies. More precisely, the
surface dissipation is characterized by the norm
\[
Z_r(f)^2
=
\sum_{k\ne0}
\frac{(1+k^2)^r|k|^6}
{1+(\varepsilon|k|)^3}
|\widehat f(k)|^2.
\]

The corresponding multiplier in \(Z_0(f)^2\) behaves as \(|k|^6\) in the long-wave
frequency range and as \(\varepsilon^{-3}|k|^3\) at sufficiently high frequencies.
Thus, the actual dissipation cannot throughout the spectrum be identified with the
dissipation of the fourth-order thin-film equation alone.

The recovery of this frequency-dependent surface dissipation is also directly
related to the highest-order geometric terms. For the harmonic extension used in the
coordinate transformation, Lemma~\ref{s2:hessian} gives estimates of the form
\[
\|\partial_X^r\nabla_\varepsilon^2
E_\varepsilon f\|_{L^2}
\lesssim
\varepsilon\|f\|_{H^{r+1}}
+\varepsilon^3Z_r(f).
\]

The highest derivatives of the coordinate map can therefore be controlled by a
combination of the surface energy and the recovered surface dissipation. See, for
example, \eqref{s4:top-hessian}--\eqref{s4:viscous-source} for the sixth derivative
of the viscous form.

The mixed estimate measures the error in the lower norms with
the accuracy needed for the long-wave limit. The sixth horizontal
estimate keeps the geometry and the nonlinear coefficients under
control. The energies in \eqref{s1:mixed-norms} and
\eqref{s1:horizontal-norms} therefore need different bounds. In the
mixed energy we count $\Lambda_\kappa=\kappa\eps^2\partial_T$ as
two horizontal derivatives.

Only the three purely spatial terms carry the cross terms
in~\eqref{tracking:mixed-modified}. For the time derivative we test with
\(\Lambda_\kappa W\) and use the exact kinematic equation and the normal trace
estimate of Lemma~\ref{s2:trace}. As shown in~\eqref{tracking:time-surface},
\[
 Z_0(\Lambda_\kappa\eta)^2=Z_0(c_\kappa BW)^2
 \le C_{\rm tr}\kappa^2\|\partial_X^2W\|_V^2.
\]
We first fix the cross coefficient \(\theta\) and the relative weights, then choose
\(\kappa>0\) so that \(C_{\rm tr}\kappa^2\omega_{0,1}\le\omega_{2,0}=\vartheta^4\).

The time scale also enters the inertia estimates. For example,
the differentiated mass matrix at horizontal order two leaves a
factor $\partial_X\Lambda_\kappa W$, one derivative beyond the mixed
energy. Integrating once in $X$ transfers the derivative to the
coefficient or the test. The cost in the latter case is
$\alpha/(\eps c_\kappa)=\Rr\eps/\kappa$, since the form controls
$\eps\partial_X$ of the test. A time derivative on the coefficient
instead gives $(\alpha/c_\kappa)\Lambda_\kappa C_\phi
=\alpha\partial_T C_\phi$. We take $\eps$ small after fixing the
weights and $\kappa$, as in \eqref{red:four-mass}.

In the transport terms $\Gamma_a=Q_a-E_\eps Ba$ vanishes on both
boundaries, so integration by parts in the vertical variable in
\eqref{in2:weak} has no boundary contribution. The viscous and
pressure terms retain the complete traction. The factor
$\alpha/\eps$ in \eqref{in2:combined}, together with
$\sqrt\alpha\|W\|_{H_X^6}\le x$, then leads to the bound
$C_{K,\Rr,\omega}(\eps^3+\eps x)D_\kappa$ of Lemma~\ref{in2:lemma}.

Terms involving the non-small reference coefficients are treated differently from
those involving the error. The reference coefficients need not be uniformly small,
but their suitable time integrability and eventual decay allow them to enter the
coefficient of an energy inequality. Thus, the lower-order inequality in
Proposition~\ref{s5:mixed-energy} takes the form
\[
 \frac{d}{dT}Y_\kappa+c_DD_\kappa
 \le C Q(T)^2 E_\kappa+C r_{2,\kappa}(T)^2,
\]
where \(Y_\kappa\) is equivalent to the mixed energy \(E_\kappa\), \(D_\kappa\) is
its associated dissipation, and \(r_{2,\kappa}\) denotes the mixed reference
residual in~\eqref{s3:r-def}.

The integrability of the reference quantities permits the use of a bounded
integrating factor, while the recovered surface dissipation and the velocity
coercivity provide the gap required for decay.

The higher horizontal estimate is subsequently controlled using the mixed energy and
its dissipation. Conversely, the horizontal energy supplies the geometric and
regularity bounds required in the mixed estimates. The two estimates are therefore
closed through a joint bootstrap argument in Theorem~\ref{tracking:existing},
using~\eqref{s5:mixed-differential} and~\eqref{tracking:high-integral}.

\subsubsection*{Pressure and recovery of regularity}

For temporal derivatives, we exploit the Piola formulation of the velocity
(Section~\ref{s2:scaling}). The Piola flux belongs to a fixed solenoidal space, and
the temporal derivatives of this flux preserve the divergence constraint. As a
consequence, the pressure volume term continues to vanish when the temporally
differentiated weak equations are tested with admissible solenoidal fields.

A different difficulty arises in the high-order horizontal estimates. Direct
differentiation of the momentum equation at the required horizontal order would
generate high-order acceleration commutators through the variable mass matrix.
Estimating these commutators directly would require additional horizontal regularity
of the acceleration, and could therefore prevent the closure of the energy
hierarchy.

Instead, we first invert the mass matrix pointwise and then differentiate the
resulting equation horizontally. See Proposition~\ref{pressure:inverse-first} and
its application to the error in Proposition~\ref{tracking:horizontal-sources}.

This procedure replaces the problematic high-order acceleration commutators by
pressure-gradient terms of lower differentiation order. The pressure contribution
in~\eqref{tracking:pressure-row} is
\[
P_j(\Phi)=-\sum_{a=1}^{j}
\binom ja
\int_{\mathcal S}
\nabla_\varepsilon\partial_X^{j-a}\pi_s
\cdot \mathsf K_{h,a} z_\Phi,
\]
where \(\pi_s=p-p_A\) denotes the pressure error in the slow variables and
\(\mathsf K_{h,a}=(\partial_X^a C_\phi^{-1})C_\phi\) is determined by the differentiated inverse
mass matrix. For \(j\le6\) the gradient of the pressure error carries at most five
horizontal derivatives.

The pressure equation in Section~\ref{pressure:recovery} poses an additional
boundary difficulty. In particular, its lower-wall data involve normal derivatives
of the velocity that are not directly controlled at the required order by the
horizontal energy. Therefore, an application of a standard elliptic estimate to the
pressure equation alone would not close the argument.

We address this difficulty by combining a localized spatial Stokes estimate near the
lower wall with a localized acceleration test using the same cutoff
(Proposition~\ref{pressure:local-graph} and Lemma~\ref{entry:wall-test}). This
recovers the velocity quantities required by the pressure boundary data and allows
the pressure gradient to be estimated at the appropriate horizontal order.

The time-weighted estimates during the initial layer and the localized energy
estimates on overlapping time intervals during the subsequent evolution are
essential in this recovery. They provide the acceleration and velocity-gradient
control needed to estimate the pressure work without demanding an additional
high-order acceleration norm. See Proposition~\ref{entry:pressure-integral} for
the initial layer and Lemma~\ref{tracking:pressure-work} for the subsequent
evolution.

The estimate for the integral of the pressure work in
\eqref{tracking:pressure-slow-bound} allows us to absorb a small
multiple of the higher energy supremum and the time integral of its
dissipation. The ordinary source terms, including the differentiated
reference residuals, are estimated separately in
\eqref{tracking:source-young}.

The preceding estimates do not immediately provide all the norms required by the
high-order energy of the actual Navier--Stokes solution. In particular, horizontal
regularity alone does not give the complete hierarchy of normal derivatives, time
derivatives, and pressure regularity appearing in the differentiated free-boundary
equations.

We therefore introduce a separate positive-time recovery argument
(Propositions~\ref{bpt:target} and~\ref{regularity:positive}). Its purpose is to
construct, from the quantities already controlled in the horizontal and mixed
estimates, a complete lower-order spacetime hierarchy that is independent of the
additional high initial velocity norms.

The recovery is based on successive time cutoffs, energy estimates for the
time-differentiated equations, classical spatial elliptic estimates, and the
kinematic equation.

In the anchored coordinates $\partial_T^{j+1}h=B\partial_T^jU$
for $j\ge0$. A time cutoff at a given order requires enough
regularity of the surface for the differentiated curvature term.
This is where the order of the elliptic estimates matters.
After the cutoff for $\partial_T^2U$, an estimate for $\partial_T U$
gives $\partial_T^2 h=B\partial_T U\in L^2H^{5/2}$
(Lemma~\ref{bpt:curvature-supply}). This is enough to proceed to
the third cutoff. Once $\partial_T^3U$ is bounded in $H$, testing
the second time equation at a fixed time gives the $V$ bound for
$\partial_T^2U$. Returning to the elliptic estimate now yields the
pointwise $H^{5/2}$ bound for $\partial_T^2 h$
(Lemma~\ref{s6:instantaneous}). We transfer the recovered spatial
velocity norm to the height chart and determine the pressure there
before computing the next acceleration
(Appendix~\ref{s6:pressure-before}).

Moreover, the positive-time estimates are constructed using only preceding times
within an existing solution interval. This one-sided character of the recovery is
needed in the continuation argument, where the estimates must remain valid near a
possible finite maximal existence time without presupposing the existence of the
solution beyond that time.

\subsubsection*{Continuation, decay and natural data}

Let $T_{\max}$ be a putative finite maximal time for a compatible
strong solution. If $T_{\max}\le T_e$, the initial estimates
\eqref{n2-entry:main-spatial} and \eqref{entry:J0-full} supply
the bounds on the lower-order norms needed away from the initial time, after the
conversion in \eqref{realization:remove-weight}. If
$T_{\max}>T_e$, the tracking estimates \eqref{joint2:final-budgets}
supply them on a terminal interval. In both cases the recovery in
Proposition~\ref{bpt:target} uses only a preceding time window. It
bounds $K_6^{\rm low}$ independently of the additional high initial
velocity norm, with constants allowed to depend on $\eps$ and the
window length.

Propagation at order eight concerns the actual solution. For pure
space derivatives the correction in
\eqref{s6:good-unknown}--\eqref{s6:three-divergences} cancels
the highest geometric terms. For mixed derivatives we use the
Piola flux and its fixed divergence constraint. The dissipation
estimate in Lemma~\ref{a6:recovery} first recovers the Cartesian
velocity from the controlled flux traces and the interior equations.
The complete traction fixes the pressure constant and then recovers
surface regularity. This order avoids requiring from the start the
surface derivative which the elliptic argument is to supply.

The finite-time inequality \eqref{s6:finite-growth} is linear in the
initial high energy. Strong time traces are needed to restart the
solution at the endpoint. Lemma~\ref{realization:mass-trace}
provides a strongly continuous representative of the highest Piola
time derivative for a varying mass. Testing the complete weak equation
with $z=(0,Y)$ fixes the pressure mean in
\eqref{s6:pressure-mean-continuity}, while the momentum equation
gives the gradient in \eqref{s6:pressure-row-continuity}. The
limits in \eqref{s6:strong-limits} therefore give data for
Proposition~\ref{s6:local-theorem}, excluding a finite maximal time.

For decay one needs a further observation. Keeping the coefficients
which vanish at flat rest, including derivatives of positive order
of the height, leaves a remainder bounded by
$C_0(K_6^{\rm low}-1)D_r^{\rm full}$. At fixed $\eps$ the lower
comparison and positive-time recovery give $K_6^{\rm low}-1\to0$.
The threshold \eqref{s6:low-threshold} then permits absorption and
yields the Lyapunov inequality
\[
\frac{d}{dT}Y_r
+\lambda_rY_r
+c_rD_r^{\mathrm{full}}
\leq0.
\]

This yields exponential decay of the full high-order solution at fixed
\(\varepsilon\), as in~\eqref{sr:late}.

For natural initial data the heat kernel preserves the admissible
height class. On the smooth graphs we construct velocities satisfying
the compatibility conditions through order three, as in
Proposition~\ref{realization:density-main}. Each approximating
solution is global, and their comparison estimates are uniform even
when the high velocity norms are unbounded along the sequence.
Compactness in \eqref{realization:compactness} gives strong
convergence below the top orders. For the highest horizontal
derivatives the limiting equation \eqref{realization:actual-row}
and Lemma~\ref{realization:mass-trace} give the strong initial
trace in $H_X^6$. The kinematic relation supplies the corresponding
$H^7$ trace of the height. The velocity is weakly continuous in $V$
up to time zero. Lemma~\ref{realization:same-reference} identifies
the comparison pair in the limit with the one generated by the
original initial surface.

\subsection{Organization of the proof}\label{s1:organization}

Section~\ref{s2:section} introduces the fixed coordinates and function
spaces, proves the spatial and pressure estimates, and constructs the
stationary capillary Stokes response. It also states the local result
for compatible initial data.

Section~\ref{s3:section} constructs the global thin-film solution and
the second-order corrected reference. We estimate their regularity and
decay and bound the residuals that enter the stability argument.

Section~\ref{s4:section} studies the relaxation of natural initial velocities.
Theorem~\ref{entry:existing} controls the solution during this period
and gives both entrance estimates at the same time.

Section~\ref{s5:section} combines mixed and horizontal energy estimates for
the difference from the corrected reference. Theorem~\ref{tracking:existing}
gives uniform tracking on every existing strong-solution interval,
independently of the additional high initial velocity norm.

Section~\ref{s6:section} recovers lower-order space and time derivatives
at positive times and propagates the higher energy to prove global
existence and decay for compatible data in Theorem~\ref{s6:posterior-theorem}.
Theorem~\ref{realization:natural} extends global existence and tracking
to natural data, and Section~\ref{main:proofs} concludes the proofs
of the main results.

Appendix~\ref{a2:appendix} contains the spatial Stokes estimates and
describes the adaptation of the local theory used in
Proposition~\ref{s6:local-theorem}.
Appendix~\ref{frozen:appendix} develops the frozen auxiliary problem used in the
initial relaxation analysis. Appendix~\ref{tracking:appendix} provides the
detailed error estimates and the pressure-work analysis required in
Section~\ref{s5:section}. Appendix~\ref{realization:appendix} concerns compatible
approximation and strong time continuity. Finally, Appendix~\ref{a6:appendix}
contains the positive-time regularity recovery and the higher-order energy
calculations underlying Section~\ref{s6:section}.

The table collects the principal quantities. The symbol $\pi$ denotes
a different pressure in each of the two indicated problems.
\begin{longtable}{@{}p{0.20\textwidth}p{0.49\textwidth}p{0.23\textwidth}@{}}
\toprule
Quantity & Meaning & Definition \\
\midrule
\endfirsthead
\toprule
Quantity & Meaning & Definition \\
\midrule
\endhead
\bottomrule
\endfoot
$\eps,\Rr,\alpha$ & Aspect ratio, fixed capillary coefficient, and
 $\alpha=\Rr\eps^4$. & \eqref{s1:capillary-parameter}, \eqref{s1:coordinates} \\
$\tau,T$ & Viscous time and capillary time $T=\alpha\tau$.
 & \eqref{s1:coordinates} \\
$c_\kappa,\Lambda_\kappa$ & Time derivative scale $c_\kappa=\kappa\eps^2$ and
 $\Lambda_\kappa=c_\kappa\partial_T=(c_\kappa/\alpha)\partial_\tau$.
 & \eqref{s1:time-weight} \\
$E_0,S_0,K_0$ & Initial slope energy, entropy and their combination
 for the height divided by its mean.
 & \eqref{s1:criterion}, \eqref{s1:class} \\
$F_\phi,\Psi_h$ & Anchored harmonic-increment chart and height chart.
 & \eqref{s1:fixed-map}, \eqref{s1:height-coordinates} \\
$f,z_f,Bf$ & Flux pair $(P_f,Q_f)$, its weighted vector
 $(P_f,\eps Q_f)$, and top Piola flux.
 & Definition~\ref{piola}, \eqref{s1:flux} \\
$H,V,H_X^r,V_X^r$ & Flux spaces with the $\eps$ weight on the second
 component. $V$ controls $\partial_Y$ and $\eps\partial_X$.
 & \eqref{s1:data-norms}, Definition~\ref{velocity-spaces} \\
$L_Y^2H_X^r$ & Horizontal norm of an unweighted Cartesian vector on
 the strip. & \eqref{s1:cartesian-horizontal} \\
$U,v$ & Slow flux and natural flux $v=\sqrt\alpha U$ in the anchored
 chart. & \eqref{s1:velocity-scale} \\
$w,\mathcal U$ & Cartesian velocity and Piola flux in the height chart.
 & \eqref{s1:height-coordinates} \\
$Z_r$ & Surface dissipation norm of order $r$. & \eqref{s2:surface-norm} \\
$H,b,A$ & Thin-film surface, corrected surface $b=H+\eps^2\chi$, and
 its flux satisfying $b_T=BA$.
 & \eqref{s1:thin-film}, \eqref{s1:corrected-reference},
 Definition~\ref{reference:definition} \\
$W,\eta$ & Errors $U-A$ and $h-b$ in the anchored chart.
 & Definition~\ref{s5:error-definition} \\
$E_\kappa,D_\kappa,x^2,d^2$ & Mixed energy and dissipation, and sixth-order
 horizontal energy and dissipation.
 & \eqref{s1:mixed-norms}, \eqref{s1:horizontal-norms} \\
$L,T_e,B_\eps,K_\eps$ & Duration of the initial layer, entrance time
 and the two bounds used for tracking.
 & \eqref{s1:budgets} \\
$p$ & Normalized complete pressure pulled back by the specified
 anchored or height chart. & \eqref{s1:pressure-normalization} \\
$\pi$ (natural problem) & $\sqrt\alpha p^\phi$ in the anchored chart.
 & Definition~\ref{pressure:objects} \\
$\pi$ (error problem) & $\sqrt\alpha(p^\phi-p_A)$ in the anchored chart.
 & Definition~\ref{tracking:fast-objects} \\
$p_A,\Pi_A$ & Reference slow pressure and
 $\Pi_A=\eps p_A=\pi^a\circ\psi$.
 & \eqref{s1:reference-pressure} \\
\end{longtable}

\subsection{Research provenance and disclosure of AI use}\label{s1:provenance}

The problem and the initial analytical framework grew out of the author's earlier work on the long-time stability of free-boundary flows with large surface variations. Beginning around September 2026, the author made extensive use of generative AI systems in the mathematical investigation of the long-wave regime. These systems played a leading role in developing the corrected thin-film reference and its flux adjustment, the anisotropic dissipation and pressure estimates, the bottom-wall and commutator estimates, the positive-time recovery and continuation arguments, and the extension to natural initial velocities by compatible approximation.

The author identified derivative losses and other gaps in earlier arguments, proposed changes to the scaling, the allocation of derivatives, the energy estimates and the elliptic recovery, and revised the theorem statements and parts of the proofs. Some alternative proofs were developed by the author. In other cases the author proposed the approach and AI systems developed the detailed argument. The author takes responsibility for the mathematical claims and the contents of this paper.

\clearpage\section{Equations and Spatial Estimates}\label{s2:section}

We write the fluid equations on a fixed strip and prove the spatial estimates used in the energy argument. The stationary capillary Stokes problem converts a displacement of the surface into an admissible velocity test and reveals the surface dissipation. For higher horizontal derivatives, we first invert the explicit mass matrix, then keep pressure and complete viscous stress together in the differentiated equation. A mixed elliptic problem for pressure and a localized Stokes estimate recover the normal derivatives required by these tests.

\subsection{Scaling and the fixed-domain equations}\label{s2:scaling}

\begin{definition}[Coordinates, extension and time scales]\label{coordinates}
Write $\TT=\RR/(2\pi\mathbb Z)$ and $\cS=\TT\times(0,1)$.  All integrals over $X$ in this paper use the measure $\dd X/(2\pi)$; strip integrals use $\dd X\dd Y/(2\pi)$.  Thus $\widehat f(k)=(2\pi)^{-1}\int_0^{2\pi}f(X)e^{-ikX}\dd X$ and Parseval has no additional factor.  Physical-domain integrals will always be indicated explicitly.  We take
\begin{equation}\label{s2:scales}
 \begin{gathered}
 \Rr>0\ \text{fixed},\qquad
 0<\eps\le1,\qquad \alpha=\Rr\eps^4,\qquad T=\alpha\tau,\\
 c_\kappa=\kappa\eps^2,\qquad
 \Lambda_\kappa=c_\kappa\partial_T=(c_\kappa/\alpha)\partial_\tau .
 \end{gathered}
\end{equation}
We use six horizontal derivatives. The fixed initial graph belongs to $H^9$; the moving displacement will be controlled in $H^7$. Each estimate states its additional geometric requirements. Constants may depend on the fixed $\Rr$. In viscous time, $h(X,\tau)$ denotes the pullback of $h(X,T)$ under
$T=\alpha\tau$, so $\partial_\tau=\alpha\partial_T$ at fixed strip
coordinates. The horizontal physical coordinate is $x=X/\eps$, so a graph written as $h(X,\tau)$ has physical period $2\pi/\eps$.

Let $h_0$ denote the fixed initial graph.  The extension $E_\eps f$ is the solution of
\begin{equation}\label{s2:extension}
 (\partial_Y^2+\eps^2\partial_X^2)E_\eps f=0,
 \qquad E_\eps f|_{Y=0}=0,\qquad E_\eps f|_{Y=1}=f.
\end{equation}
Its $k$th Fourier multiplier is $t_q(Y)=\sinh(qY)/\sinh q$ for $q=\eps|k|>0$ and $t_0(Y)=Y$.  Set
\begin{equation}\label{s2:geometry}
 \begin{gathered}
 \phi=Yh_0+E_\eps(h-h_0),\quad
 F_\phi(X,Y)=(X/\eps,\phi(X,Y)),\\
 \delta_X=\eps\partial_X,\quad J=\phi_Y,\quad G=\delta_X\phi,
 \quad R_\phi=\begin{pmatrix}J^{-1}&0\\G/J&1\end{pmatrix}.
 \end{gathered}
\end{equation}
Only the increment in this extension is harmonic.  In particular,
\begin{equation}\label{s2:anchor-identities}
 G_Y=\delta_XJ,\qquad J_Y=-\delta_XG+\beta_0,
 \qquad \beta_0=\eps^2Yh_{0,XX}.
\end{equation}
At the initial time $\phi=Yh_0$, and the prescribed $H^9$ norm
controls this fixed part of the map. It contributes the term
$\beta_0$ in \eqref{s2:anchor-identities} and in the strain below.
For the evolving displacement the harmonic extension gives the
interior high-frequency decay used in Lemma~\ref{s2:hessian}
and in the estimates near the lower wall. The height
chart is $F_{Yh}(X,Y)=(X/\eps,Yh(X))$; its coefficients are obtained
from \eqref{s2:geometry} by setting $\phi=Yh$.
\end{definition}

\begin{definition}[Piola flux and Cartesian velocity]\label{piola}
A flux $u=(P_u,Q_u)$ is represented by the scaled vector $z_u=(P_u,\eps Q_u)$.  The constraints and kinematic map are
\begin{equation}\label{s2:flux}
 P_{u,X}+Q_{u,Y}=0,\qquad P_u|_0=Q_u|_0=0,
 \qquad Bu=Q_u|_1=-\partial_X\int_0^1P_u\dd Y.
\end{equation}
The last expression defines $B$ distributionally when a top trace is unavailable.  In particular $Bu$ has zero mean.  The physical velocity and the two normalized velocities are related by
\begin{equation}\label{s2:physical-velocity}
 u^{\rm phys}\circ F_\phi
   =\frac{\sqrt\alpha}{\eps}R_\phi z_v
   =\frac{\alpha}{\eps}R_\phi z_U,\qquad v=\sqrt\alpha U.
\end{equation}
The factor multiplying a bounded natural velocity $v$ is
$\sqrt{\Rr}\eps$. The natural smallness condition is imposed on this
flux, and its physical velocity carries one power of $\eps$.

For a pulled-back Cartesian vector $w$, the Cartesian derivatives are
\begin{equation}\label{s2:cartesian-derivatives}
 D_1w=\delta_Xw-(G/J)w_Y,\qquad D_2w=J^{-1}w_Y,
 \qquad (\mathbb D_\phi w)_{ij}=D_iw_j+D_jw_i.
\end{equation}
Direct use of $G_Y=\delta_XJ$ gives
$\operatorname{div}_\phi(R_\phi z_u)=\eps J^{-1}(P_{u,X}+Q_{u,Y})$.
For a map increment $q$ vanishing at the bottom,
\begin{equation}\label{s2:reconstruction-derivative}
 DR_\phi[q]=
 \begin{pmatrix}-q_Y/J^2&0\\ \eps q_X/J-Gq_Y/J^2&0\end{pmatrix}.
\end{equation}
\end{definition}
The Piola representation fixes the divergence constraint on the strip:
$P_X+Q_Y=0$ has coefficients independent of $h$, and the surface
velocity is the single normal flux $Bu$. In particular, differentiation
in $T$ preserves this constraint, while the Cartesian velocity satisfies
\[
 \partial_T(R_\phi z_U)=R_\phi z_{U_T}+DR_\phi[\phi_T]z_U.
\]
A formulation in Cartesian components keeps the corresponding
variable-coefficient divergence and these differentiated coefficients.
We return to this spatial problem in
Proposition~\ref{s2:traction-recovery} and Proposition~\ref{a2:finite-graph}.
Define the mass and viscous forms, initially on smooth fluxes satisfying \eqref{s2:flux}, by
\begin{equation}\label{s2:forms}
 \begin{aligned}
 M_h(u,w)&=\int_\cS J(R_\phi z_u)\cdot(R_\phi z_w)
       =\int_\cS z_u^{\mathsf T}C_\phi z_w,\\
 C_\phi&=\begin{pmatrix}(1+G^2)/J&G\\G&J\end{pmatrix},\qquad \det C_\phi=1,\\
 a_h(u,w)&=\frac12\int_\cS J\,
          \mathbb D_\phi(R_\phi z_u):\mathbb D_\phi(R_\phi z_w).
 \end{aligned}
\end{equation}
The capillary load and the complete transport expression are
\begin{align}
 f_\eps(p)&=p(1+\eps^2p^2)^{-1/2},\qquad
 \ell_h(\Phi)=\int_\TT\partial_X f_\eps(h_X)B\Phi,\label{s2:capillary-load}\\
 \mathcal N_\phi(u,w;\Phi)
 &=\int_\cS\big\{JDR_\phi[E_\eps Bu]z_w
       +P_u\partial_X(R_\phi z_w)
       +(Q_u-E_\eps Bu)\partial_Y(R_\phi z_w)\big\}
                 \cdot R_\phi z_\Phi.\label{s2:transport}
\end{align}
The terms in \eqref{s2:transport} will arise from the time derivative of $R_\phi z_U$ and the two relative transport directions.

\begin{proposition}[The exact equation on the fixed strip]\label{s2:fixed-equation}
Let a smooth solution of \eqref{s1:NS} have $J>0$, and define $U,h$ by \eqref{s2:geometry} and \eqref{s2:physical-velocity}.  For every flux test $\Phi$ satisfying \eqref{s2:flux}, its equation is
\begin{equation}\label{s2:weak-equation}
 \begin{split}
 M_h(\partial_\tau U,\Phi)+a_h(U,\Phi)-\ell_h(\Phi)
           +\alpha\mathcal N_\phi(U,U;\Phi)&=0,\\
 \partial_\tau h&=\alpha BU.
 \end{split}
\end{equation}
For the same solution the transport term obeys
\begin{equation}\label{s2:transport-energy}
 \mathcal N_\phi(U,U;U)=\tfrac12DM_\phi[E_\eps BU](U,U).
\end{equation}

\end{proposition}
\begin{proof}
\textit{Step 1. The complete strong equation.}
Put $w=R_\phi z_U$, $p=(\eps/\alpha)p^{\rm phys}\circ F_\phi$, and $q=E_\eps BU$.  The chain rule and $\phi_\tau=\alpha q$ give
\begin{equation}\label{s2:strong-pulled}
 \begin{cases}
 R_\phi z_{U_\tau}+\alpha DR_\phi[q]z_U
   +\dfrac\alpha J\{P_Uw_X+(Q_U-q)w_Y\}
                 -\Delta_\phi w+\nabla_\phi p=0&\text{in }\cS,\\
 \operatorname{div}_\phi w=0&\text{in }\cS,\\
 (pI-\mathbb D_\phi w)n_h
           =-\eps^{-1}\partial_X f_\eps(h_X)n_h&\text{on }Y=1,\\
 w=0&\text{on }Y=0,\\
 h_\tau=\alpha BU,\qquad
 n_h=\dfrac{(-\eps h_X,1)}{\sqrt{1+\eps^2h_X^2}}.
 \end{cases}
\end{equation}
In fact $w\cdot\nabla_\phi=(\eps/J)(P_U\partial_X+Q_U\partial_Y)$.  This verifies the factor $\alpha/J$ in the transport term.  The curvature in physical coordinates is $\eps^2\partial_Xf_\eps(h_X)$; multiplying the physical pressure and velocity by $\eps/\alpha$ gives the traction factor $\Rr\eps^3/\alpha=\eps^{-1}$.

\textit{Step 2. Test the stress, including pressure and the top boundary.}
Take $\zeta=R_\phi z_\Phi$.  For the moment the test need only vanish at the bottom.  Integration by parts gives
\begin{equation}\label{s2:stress-test}
 \begin{aligned}
 \int_\cS J(-\Delta_\phi w+\nabla_\phi p)\cdot\zeta
 &=\underbrace{\tfrac12\int_\cS J\mathbb D_\phi w:
                     \mathbb D_\phi\zeta}_{\mathrm I}
   \underbrace{-\int_\cS Jp\operatorname{div}_\phi\zeta}_{\mathrm {II}}\\
 &\quad+\underbrace{\int_\TT\sqrt{1+\eps^2h_X^2}
                (pI-\mathbb D_\phi w)n_h\cdot\zeta|_1}_{\mathrm {III}}.
 \end{aligned}
\end{equation}
The bottom term is zero and periodic side terms cancel.  If $\Phi$ also satisfies $P_{\Phi,X}+Q_{\Phi,Y}=0$, the three terms become
\begin{equation}\label{s2:stress-components}
 \mathrm I=a_h(U,\Phi),\qquad
 \mathrm {II}=-\eps\int_\cS p(P_{\Phi,X}+Q_{\Phi,Y})=0,
 \qquad \mathrm {III}=-\int_\TT\partial_X f_\eps(h_X)B\Phi.
\end{equation}
Here $\zeta\cdot n_h=\eps B\Phi/\sqrt{1+\eps^2h_X^2}$ was used only on the top.  Thus the pressure is removed by the divergence constraint, while its complete traction remains in the surface term.

The time and transport terms in \eqref{s2:strong-pulled}, tested against $J\zeta$, give
\begin{equation}\label{s2:inertia-components}
 \begin{aligned}
 &\int_\cS J R_\phi z_{U_\tau}\cdot\zeta=M_h(U_\tau,\Phi),\\
 &\int_\cS\{JDR_\phi[q]z_U+P_Uw_X+(Q_U-q)w_Y\}\cdot\zeta
       =\mathcal N_\phi(U,U;\Phi).
 \end{aligned}
\end{equation}
The divergence constraint cancels the interior pressure in
\eqref{s2:stress-test}. Its boundary term gives $-\ell_h(\Phi)$,
and \eqref{s2:inertia-components} supplies the changing velocity
and the relative transport in \eqref{s2:weak-equation}.

\textit{Step 3. The transport boundary and the changing mass.}
Since $(P_U,Q_U-q)$ has zero vertical component at $Y=0,1$ and divergence $-q_Y$, integration by parts gives
\begin{equation}\label{s2:transport-parts}
 \begin{aligned}
 \mathcal N_\phi(U,U;U)
 &=\underbrace{\int_\cS JDR_\phi[q]z_U\cdot w}_{\mathrm I_t}
   +\underbrace{\tfrac12\int_\cS
               \{P_U\partial_X+(Q_U-q)\partial_Y\}|w|^2}_{\mathrm {II}_t},\\
 \mathrm {II}_t&=\tfrac12\int_\cS q_Y|w|^2,\\
 DM_\phi[q](U,U)&=\int_\cS q_Y|w|^2
                         +2\int_\cS JDR_\phi[q]z_U\cdot w.
 \end{aligned}
\end{equation}
Thus the relative transport gives exactly the Jacobian variation in
$\tfrac12 DM_\phi[q]$, proving \eqref{s2:transport-energy}.

At fixed $\eps>0$ and for a smooth chart with $J$ bounded away from
zero, the trace theorem and harmonic extension give
$\|E_\eps Bu\|_{H^1(\cS)}\le C_\eps\|u\|_V$.
The embedding $H^1(\cS)\hookrightarrow L^4(\cS)$ then gives continuity
of the trilinear forms in \eqref{s2:transport-energy} on $V^3$.
Hence that identity extends by density, and \eqref{s2:weak-equation}
holds for all $\Phi\in V$ for the smooth solution considered here.
The limit along compatible approximations is taken in the proof of
Theorem~\ref{realization:natural}.
\end{proof}

Since $\phi_\tau=\alpha E_\eps BU$, identity
\eqref{s2:transport-energy} yields
\[
 M_h(U_\tau,U)+\alpha\mathcal N_\phi(U,U;U)
 =\tfrac12\frac{\dd}{\dd\tau}M_h(U,U).
\]
Transport thus accounts for the time dependence of the kinetic
energy in the moving coordinates.

In the equation for $v=\sqrt\alpha U$, both capillary and transport coefficients are $\sqrt\alpha$, and $h_\tau=\sqrt\alpha Bv$.  In slow time the mass term in \eqref{s2:weak-equation} is $\alpha M_h(U_T,\Phi)$.  Thus if a reference satisfies $b_T=BA$, subtraction gives the exact equation $\eta_T=BW$ for $\eta=h-b$ and $W=U-A$.

\subsection{Function spaces, the complete strain, and coercivity}\label{s2:spaces}

\begin{definition}[Velocity and test spaces]\label{velocity-spaces}
Let $\mathscr V_\infty$ be the smooth periodic fluxes
$u=(P_u,Q_u)$ satisfying
$P_{u,X}+Q_{u,Y}=0$ and $P_u|_0=Q_u|_0=0$.
Their completions in the mass and form norms are denoted by $H$ and $V$,
respectively. For integers $r\ge0$, the horizontal spaces are defined by
\begin{equation}\label{s2:norms}
 \begin{aligned}
 \|u\|_H^2&=\|z_u\|_{L^2(\cS)}^2,\\
 \|u\|_V^2&=\|z_u\|_2^2+\|(z_u)_Y\|_2^2+\|\delta_Xz_u\|_2^2,\\
 \|u\|_{H_X^r}^2&=\sum_{j=0}^r\|\partial_X^ju\|_H^2,
 &\|u\|_{V_X^r}^2&=\sum_{j=0}^r\|\partial_X^ju\|_V^2.
 \end{aligned}
\end{equation}
The derivatives in the last line are distributional, and membership
means that the corresponding sum is finite. In $H_X^r$ the norm of a
flux $u$ is taken componentwise on $z_u=(P_u,\eps Q_u)$. Ordinary
vectors and matrices are measured componentwise without additional
scaling, including when the argument is already $z_u$.
For an integer $m\ge0$ set
\begin{equation}\label{s2:scaled-sup}
 \|f\|_{W^{m,\infty}_\eps}
 =\sum_{a+b\le m}\|\delta_X^a\partial_Y^bf\|_{L^\infty(\cS)} .
\end{equation}
For vectors and matrices we sum these norms over the components.
\end{definition}

The closure in $H$ preserves the divergence equation and the weak
normal bottom condition. Concretely, for every smooth scalar $q$ with
$q|_1=0$,
\begin{equation}\label{spaces:weak-bottom}
 \int_\cS z_u\cdot(\eps q_X,q_Y)=0,\qquad u\in H.
\end{equation}
For a smooth flux, integration by parts identifies this with zero
bottom normal component; for an $L^2$ solenoidal vector it defines the
same weak boundary condition. Tangential traces require additional
regularity. In $V$, the scaled first derivatives are square integrable,
so at fixed $\eps>0$ both bottom components have traces and both vanish.
No Dirichlet condition is imposed at the top. At fixed $\eps>0$ the
normal trace theorem for divergence-free fields gives a weak normal
flux $Bu\in H^{-1/2}(\TT)$ of zero mean for $u\in H$, whereas $u\in V$
has a full $H^{1/2}$ trace. Lemma~\ref{s2:trace} gives a uniform bound
for $B$ in the trace norm adapted to $\eps$.
Thus $H_X^r\cap V$ controls horizontal derivatives through $r$ and the
first normal derivative of the undifferentiated flux, whereas $V_X^r$
also controls the first normal derivative at each horizontal order.

\begin{definition}[Allowed geometric class]\label{s2:geometry-class}
Fix $h_-,h_+,K_3>0$.  The basic class is
\begin{equation}\label{s2:low-geometry}
 h_-\le h\le h_+,\qquad
 \norm{h_0}_{H^3}+\norm{h-h_0}_{H^3}\le K_3.
\end{equation}
Any additional fixed horizontal regularity is specified by
$K_q=\norm{h_0}_{H^q}+\norm{h-h_0}_{H^q}$.

\end{definition}

To expose the derivatives of both Cartesian factors $R_\phi z_u$ and $R_\phi z_w$ in $a_h$, put $z_u=(P,Z)$, so $Z_Y=-\delta_XP$.  Substitution into \eqref{s2:cartesian-derivatives} yields
\begin{equation}\label{s2:full-strain}
 \begin{aligned}
 E_{11}(u)&=2J^{-1}\delta_XP-2GJ^{-2}P_Y+r_1P,\\
 E_{12}(u)&=\delta_XZ+2GJ^{-1}\delta_XP
                         +(1-G^2)J^{-2}P_Y+r_2P,\\
 E_{22}(u)&=-E_{11}(u),\\
 r_1&=-2J^{-2}\delta_XJ-2GJ^{-3}\delta_XG+2GJ^{-3}\beta_0,\\
 r_2&=(J^2+1-G^2)J^{-3}\delta_XG
                -2GJ^{-2}\delta_XJ+(G^2-1)J^{-3}\beta_0.
 \end{aligned}
\end{equation}
Consequently
\begin{equation}\label{s2:expanded-viscosity}
 a_h(u,w)=\int_\cS J\{E_{11}(u)E_{11}(w)+E_{12}(u)E_{12}(w)\}.
\end{equation}
For example the coefficient of $P_{u,Y}P_{w,Y}$ is $(1+G^2)^2/J^3$.
For subsequent differentiation, the same form can be written without an implicit tensor contraction.  Put
\begin{equation}\label{s2:viscous-coefficients}
 \begin{gathered}
 T(u)=(\delta_XP_u,P_{u,Y},P_u,\delta_Xz_{u,2}),\\
 c_1=(2J^{-1},-2GJ^{-2},r_1,0),\qquad
 c_2=(2GJ^{-1},(1-G^2)J^{-2},r_2,1),\\
 a_h(u,w)=\sum_{i=1}^2\sum_{\mu,\nu=1}^4
        \int_\cS Jc_{i\mu}c_{i\nu}T_\mu(u)T_\nu(w).
 \end{gathered}
\end{equation}
The terms $r_iP$ contain a second derivative of the map on either side of the form.  They account for the highest extension Hessians estimated below.

\begin{proposition}[Uniform comparison of the physical forms]\label{s2:form-comparison}
For the class \eqref{s2:low-geometry}, there are $\eps_0,c,C>0$, depending only on that class, such that for $0<\eps\le\eps_0$,
\begin{equation}\label{s2:coercivity}
 J\ge h_-/2,\qquad
 c\norm{u}_H^2\le M_h(u,u)\le C\norm{u}_H^2,
 \qquad c\norm{u}_V^2\le a_h(u,u)\le C\norm{u}_V^2.
\end{equation}
The constants are independent of the physical period and of $\eps$.
For a prescribed graph with finite $K_{r+3}$, coefficient-only horizontal derivatives satisfy
\begin{equation}\label{s2:frozen-form-derivatives}
 |M_h^{[r]}(u,w)|\le C_r(K_{r+3})\norm{u}_H\norm{w}_H,
 \qquad |a_h^{[r]}(u,w)|\le C_r(K_{r+3})\norm{u}_V\norm{w}_V.
\end{equation}
The last bounds concern prescribed coefficients, not the unknown highest derivatives in the nonlinear argument.
\end{proposition}

\begin{proof}
The extension multipliers obey $|t_q|\le1$, $|t_q'|\le1+q$, and
$\sup_Y|t_q'-1|\le Cq^2$.  Fourier summation and Cauchy--Schwarz give
\begin{equation}\label{s2:coefficient-estimates}
 \norm{J-h}_\infty\le C\eps^2\norm{h-h_0}_{H^3},\quad
 \norm{G}_\infty\le C\eps K_3,\quad
 \norm{(J,G,R_\phi,R_\phi^{-1})}_{W^{1,\infty}_\eps}\le C,
\end{equation}
where the last norm is defined in \eqref{s2:scaled-sup}.  For instance,
$\sum_k k^2|\widehat f(k)|\le(\sum_k k^4/(1+k^2)^3)^{1/2}\norm{f}_{H^3}$.
Choosing $\eps_0$ first so that $C\eps_0^2K_3\le h_-/2$ proves positivity.  The eigenvalues of $C_\phi$ are bounded above and below because its trace is bounded and its determinant is one.  This proves the mass comparison.  The product rule in \eqref{s2:cartesian-derivatives} and \eqref{s2:coefficient-estimates} gives the upper viscous bound.

To obtain a Korn constant independent of the physical period,
we use blocks of comparable width. Divide the physical period $\mathcal L=2\pi/\eps$ into $n=\lfloor\mathcal L\rfloor$ intervals of width $d=\mathcal L/n\in[1,2]$.  On the interval with midpoint $x_i$, put $H_i=h(\eps x_i)$ and flatten only that block by
\[
 (x,z)\longmapsto \left(x,\frac{h(\eps x)}{H_i}z\right)=F_i(x,z).
\]
On rectangles with $1\le d\le2$ and $h_-\le H_i\le h_+$, the bottom Dirichlet Korn inequality has a common constant.  Indeed Korn's second inequality and compactness exclude a normalized sequence whose strain tends to zero: its limit is a rigid motion vanishing on the bottom interval, hence zero.  Uniformity in the two rectangle parameters follows by a finite cover and absorption under affine changes close to the identity.  No conditions are imposed on the vertical sides.

For $\widetilde u\circ F_\phi=R_\phi z_u$,
\[
 \mathbb D(\widetilde u\circ F_i)
  =(\mathbb D\widetilde u)\circ F_i
   +2\operatorname{sym}\big[(\nabla\widetilde u)\circ F_i(DF_i-I)\big],
 \qquad \norm{DF_i-I}_\infty\le C\eps\norm{h_X}_\infty.
\]
Thus the rectangle estimate gives
\[
 \norm{\widetilde u}_{H^1(\Omega_i)}
 \le C\norm{\mathbb D\widetilde u}_{L^2(\Omega_i)}
       +C\eps\norm{h_X}_\infty\norm{\nabla\widetilde u}_{L^2(\Omega_i)}.
\]
Reduce $\eps_0$ to absorb the final term.  Squaring and summing over disjoint blocks gives the same estimate on the entire physical domain; neither side acquires a block-count factor.  Since our strip integrals are normalized,
\[
 M_h(u,u)=\frac{\eps}{2\pi}\norm{\widetilde u}_{L^2(\Omega_h^{\rm phys})}^2,
 \qquad
 a_h(u,u)=\frac{\eps}{4\pi}\norm{\mathbb D\widetilde u}_{L^2(\Omega_h^{\rm phys})}^2.
\]
The chain rule and \eqref{s2:coefficient-estimates} compare
$\sqrt{\eps/(2\pi)}\norm{\widetilde u}_{H^1}$ with $\norm{u}_V$, proving the lower bound.

Write $\mathscr E_\phi z=\mathbb D_\phi(R_\phi z)$ and translate
$h_0$ and $h$ simultaneously by $X\mapsto X+y$. Differentiation at
$y=0$, holding the fluxes $u,w$ fixed, gives
\begin{equation}\label{s2:two-sided-leibniz}
 a_h^{[r]}(u,w)=\frac12
 \sum_{r_0+r_1+r_2=r}\frac{r!}{r_0!r_1!r_2!}
 \int_\cS (\partial_X^{r_0}J)
       \mathscr E_\phi^{[r_1]}z_u:\mathscr E_\phi^{[r_2]}z_w.
\end{equation}
Equivalently, for the explicit coefficients in \eqref{s2:viscous-coefficients}, every summand is
\begin{equation}\label{s2:coefficient-term}
 I_{i\mu\nu}^{r_0r_1r_2}
 =\int_\cS(\partial_X^{r_0}J)
       (\partial_X^{r_1}c_{i\mu})(\partial_X^{r_2}c_{i\nu})
                              T_\mu(u)T_\nu(w),
 \qquad r_0+r_1+r_2=r.
\end{equation}
Here $r$ counts coefficient derivatives only.  The rational formulas for $c_{i\mu}$, the extension multipliers, and $J\ge h_-/2$ give
\[
 |I_{i\mu\nu}^{r_0r_1r_2}|
 \le\norm{\partial_X^{r_0}J}_\infty
      \norm{\partial_X^{r_1}c_{i\mu}}_\infty
      \norm{\partial_X^{r_2}c_{i\nu}}_\infty
      \norm{T_\mu(u)}_2\norm{T_\nu(w)}_2
 \le C_r(K_{r+3})\norm{u}_V\norm{w}_V.
\]
Summing with the multinomial coefficients in \eqref{s2:two-sided-leibniz}
gives the viscous estimate in \eqref{s2:frozen-form-derivatives}.
The highest derivatives of the geometry may occur in either strain
factor, a distinction used in Lemma~\ref{s2:two-hessians}.
The mass derivative is the explicit sum
$M_h^{[r]}(u,w)=\sum_{i,j=1}^2\int_\cS(\partial_X^r C_{\phi,ij})(z_u)_i(z_w)_j$;
its $L^\infty\cdot L^2\cdot L^2$ bound proves the other assertion.
\end{proof}

In the subsequent uniform estimates for the anchored chart we take
$\eps$ in the range of Proposition~\ref{s2:form-comparison}, unless
a positive lower bound for $J$ is specified separately.

\begin{lemma}[Differentiation along a prescribed geometry]\label{s2:form-rate}
For the class \eqref{s2:low-geometry}, a map variation $q$ vanishing at the bottom satisfies
\begin{equation}\label{s2:geometry-rate}
 |Da_\phi[q](u,w)|+|DM_\phi[q](u,w)|
 \le C\norm{(q_Y,\delta_Xq)}_{W^{1,\infty}_\eps}\norm{u}_V\norm{w}_V.
\end{equation}
For a flux $u\in H_X^4$ the extension satisfies
\begin{equation}\label{s2:extension-rate}
 \begin{aligned}
 \|\nabla_\eps E_\eps Bu\|_{W_\eps^{1,\infty}}
 &\le C\big(\|Bu\|_{H^1}+\eps\|Bu\|_{H^2}+\eps^2\|Bu\|_{H^3}\big)\\
 &\le C\big(\|u\|_{H_X^2}+\eps\|u\|_{H_X^3}+\eps^2\|u\|_{H_X^4}\big).
 \end{aligned}
\end{equation}
Here $\nabla_\eps=(\delta_X,\partial_Y)$.
For the actual path $q=\partial_\tau\phi=\sqrt\alpha E_\eps Bv$,
\begin{equation}\label{s2:actual-coefficient-rate}
 \norm{(q_Y,\delta_Xq)}_{W^{1,\infty}_\eps}
 \le C\sqrt\alpha\big(\norm{v}_{H_X^2}
            +\eps\norm{v}_{H_X^3}+\eps^2\norm{v}_{H_X^4}\big).
\end{equation}
The constants use only the low geometric class.
\end{lemma}
\begin{proof}
With $\mathscr E_\phi z=\mathbb D_\phi(R_\phi z)$, differentiating the two factors as well as the Jacobian gives
\begin{equation}\label{s2:rate-parent}
 \begin{aligned}
 Da_\phi[q](u,w)
 &=\underbrace{\tfrac12\int_\cS q_Y\mathscr E_\phi z_u:
                              \mathscr E_\phi z_w}_{\mathrm I_a}
  +\underbrace{\tfrac12\int_\cS J D\mathscr E_\phi[q]z_u:
                              \mathscr E_\phi z_w}_{\mathrm {II}_a}\\
 &\quad+\underbrace{\tfrac12\int_\cS J\mathscr E_\phi z_u:
                         D\mathscr E_\phi[q]z_w}_{\mathrm {III}_a},\\
 DM_\phi[q](u,w)
 &=\int_\cS q_Y(R_\phi z_u)\cdot(R_\phi z_w)
   +\int_\cS J(DR_\phi[q]z_u)\cdot(R_\phi z_w)\\
 &\quad+\int_\cS J(R_\phi z_u)\cdot(DR_\phi[q]z_w).
 \end{aligned}
\end{equation}
Put $Q=\norm{(q_Y,\delta_Xq)}_{W^{1,\infty}_\eps}$.  Formula \eqref{s2:reconstruction-derivative} and the differentiated Cartesian derivatives give
\[
 \norm{DR_\phi[q]z_u}_2\le CQ\norm{u}_H,
 \qquad \norm{D\mathscr E_\phi[q]z_u}_2\le CQ\norm{u}_V.
\]
The three viscosity terms therefore obey, separately,
\begin{equation}\label{s2:rate-estimates}
 |\mathrm I_a|\le C\norm{q_Y}_\infty\norm{u}_V\norm{w}_V,
 \quad |\mathrm {II}_a|\le CQ\norm{u}_V\norm{w}_V,
 \quad |\mathrm {III}_a|\le CQ\norm{u}_V\norm{w}_V.
\end{equation}
The three mass terms in \eqref{s2:rate-parent} have the same bounds with $H$ in place of $V$.  Combining these bounds proves \eqref{s2:geometry-rate}.

For $f=Bu$, the extension multipliers give
\[
 \norm{\nabla_\eps E_\eps f}_{W^{1,\infty}_\eps}
 \le C\sum_k(1+\eps|k|+\eps^2|k|^2)|\widehat f(k)|
 \le C(\norm{f}_{H^1}+\eps\norm{f}_{H^2}+\eps^2\norm{f}_{H^3}).
\]
Since $\widehat{Bu}(k)=-ik\int_0^1P_{u,k}\dd Y$,
Cauchy--Schwarz gives $\|Bu\|_{H^j}\le C_j\|u\|_{H_X^{j+1}}$.
This proves \eqref{s2:extension-rate}. Taking $u=v$ and multiplying
by $\sqrt\alpha$ yields \eqref{s2:actual-coefficient-rate}.
\end{proof}

\subsection{Products, traces, and the highest extension Hessian}\label{s2:products}

\begin{lemma}[Horizontal products and the finite derivative sum]\label{s2:horizontal-product-lemma}
For periodic scalar, vector, or matrix fields, interpreted componentwise, and integer $r\ge1$,
\begin{align}
 \norm{fg}_{H^r}&\le C_r\big(\norm{f}_\infty\norm{g}_{H^r}
                       +\norm{g}_\infty\norm{f}_{H^r}\big),\label{s2:tame-product}\\
 \sum_{a=1}^r\binom ra\norm{(\partial_X^af)\partial_X^{r-a}g}_2
 &\le C_r\big(\norm{f_X}_\infty\norm{g}_{H_X^{r-1}}
                        +\norm{f}_{H_X^r}\norm{g}_\infty\big).
 \label{s2:commutator-product}
\end{align}
In \eqref{s2:tame-product}, $H^r$ denotes the usual isotropic norm on $\TT$ or the strip; the horizontal version holds with $H_X^r$.  In \eqref{s2:commutator-product}, all $L^2$ and $L^\infty$ norms are over the same periodic domain.  The constant is independent of $\eps$.
\end{lemma}
\begin{proof}
Expanding the horizontal commutator $[\partial_X^r,f]g$, we obtain
\begin{equation}\label{s2:product-parent}
 \partial_X^r(fg)-f\partial_X^rg
 =\underbrace{r f_X\partial_X^{r-1}g}_{\mathrm I}
   +\underbrace{\sum_{a=2}^{r-1}\binom ra
        (\partial_X^af)\partial_X^{r-a}g}_{\mathrm {II}}
   +\underbrace{(\partial_X^rf)g}_{\mathrm {III}},\qquad r\ge2.
\end{equation}
The middle sum is empty for $r=2$.  The two endpoint bounds are
\[
 \norm{\mathrm I}_2\le r\norm{f_X}_\infty\norm{g}_{H_X^{r-1}},
 \qquad \norm{\mathrm {III}}_2\le\norm{f}_{H_X^r}\norm{g}_\infty.
\]
For $2\le a\le r-1$, set $\theta=(a-1)/(r-1)$.  The one-dimensional Gagliardo--Nirenberg inequality, applied on each horizontal line and then integrated in $Y$, gives
\begin{equation}\label{s2:internal-product}
 \begin{aligned}
 \norm{(\partial_X^af)\partial_X^{r-a}g}_2
 &\le\norm{\partial_X^{a-1}f_X}_{L^{2/\theta}}
       \norm{\partial_X^{r-a}g}_{L^{2/(1-\theta)}}\\
 &\le C_r\big(\norm{f_X}_\infty\norm{g}_{H_X^{r-1}}\big)^{1-\theta}
          \big(\norm{f}_{H_X^r}\norm{g}_\infty\big)^\theta\\
 &\le C_r\big((1-\theta)\norm{f_X}_\infty\norm{g}_{H_X^{r-1}}
                  +\theta\norm{f}_{H_X^r}\norm{g}_\infty\big).
 \end{aligned}
\end{equation}
The endpoint inequality used here is
$\norm{\partial_X^j a}_{L^{2q/j}}
 \le C_q\norm{a}_\infty^{1-j/q}\norm{a}_{H_X^q}^{j/q}$
for $1\le j\le q$, with the inhomogeneous norm accounting for the low modes.  Combining \eqref{s2:product-parent} and \eqref{s2:internal-product}, and summing the finite binomial coefficients, proves \eqref{s2:commutator-product}.  For $r=1$ the only term is $f_Xg$ and its bound is immediate.  Applying the same endpoint allocation to the full Leibniz sum proves the horizontal form of \eqref{s2:tame-product}; the usual multi-index sum and the corresponding two-dimensional interpolation prove its isotropic strip form.  The time norms are chosen separately in each energy estimate.
\end{proof}

\begin{lemma}[Mixed norms and scaled traces]\label{s2:traces}
The following bounds hold with constants independent of $\eps$:
\begin{equation}\label{s2:mixed-embeddings}
 \norm{z}_{L_Y^\infty L_X^2}\le C\norm{z}_{H_Y^1L_X^2},\qquad
 \norm{z}_{L_Y^2L_X^\infty}\le C\norm{z}_{L_Y^2H_X^1},\qquad
 \norm{z}_{L^\infty(\cS)}\le C\norm{z}_{H_Y^1H_X^1}.
\end{equation}
For $s\in\RR$ let
$\norm{f}_{H^s_{\eps,\Sigma}}^2=\sum_k(1+\eps^2k^2)^s|\widehat f(k)|^2$.
We also write $H_\eps^s$ for this space on either boundary. Then
\begin{equation}\label{s2:scaled-traces}
 \norm{z_u|_1}_{H^{1/2}_{\eps,\Sigma}}\le C\norm{u}_V,\qquad
 \norm{z_u|_1}_{H^{3/2}_{\eps,\Sigma}}
       \le C\big(\norm{u}_V+\norm{\delta_Xu}_V\big).
\end{equation}
Multiplication by $c\in H^2(\TT)$ is bounded on $H^{1/2}_{\eps,\Sigma}$ with norm at most $C\norm{c}_{H^2}$.
\end{lemma}
\begin{proof}
For the first bound use the fundamental theorem of calculus in $Y$:
\[
 \sup_Y\norm{z(Y)}_{L_X^2}^2
 \le \norm{z}_2^2+2\norm{z}_2\norm{z_Y}_2
 \le 2\norm{z}_2^2+\norm{z_Y}_2^2.
\]
The one-dimensional periodic inequality
$\norm{z(Y)}_{L_X^\infty}\le C\norm{z(Y)}_{H_X^1}$
then gives the second bound after integration, and its application to the first bound with values in $H_X^1$ gives the third.  The horizontal derivatives here are unscaled.

For a Fourier mode put $\lambda_k=(1+\eps^2k^2)^{1/2}$.  The same one-dimensional calculation, on an interval of length $\lambda_k^{-1}$ adjacent to $Y=1$, gives
\begin{equation}\label{s2:trace-mode}
 \lambda_k|z_k(1)|^2
 \le C\big(\lambda_k^2\norm{z_k}_{L_Y^2}^2
                              +\norm{z_k'}_{L_Y^2}^2\big).
\end{equation}
Summing \eqref{s2:trace-mode} proves the first estimate in \eqref{s2:scaled-traces}; multiplying it by $\lambda_k^2$ and summing proves the second.  Finally,
$\lambda_k^{1/2}\le C\lambda_{k-l}^{1/2}\langle l\rangle^{1/2}$.
Young's convolution inequality and Cauchy--Schwarz give
\[
 \norm{cf}_{H^{1/2}_{\eps,\Sigma}}
 \le C\left(\sum_l\langle l\rangle^{1/2}|\widehat c(l)|\right)
                      \norm{f}_{H^{1/2}_{\eps,\Sigma}}
 \le C\norm{c}_{H^2}\norm{f}_{H^{1/2}_{\eps,\Sigma}}.
\]
Combining these mode estimates proves all the claims.
\end{proof}

Define the full-frequency surface norm
\begin{equation}\label{s2:surface-norm}
 Z_r(f)^2=\sum_{k\ne0}(1+k^2)^r
             \frac{|k|^6}{1+(\eps|k|)^3}|\widehat f(k)|^2.
\end{equation}
It is a norm on mean-zero functions. Its weight follows from the
trace norm in Lemma~\ref{s2:trace}. For a flat surface the squared dual
trace norm of the load $F_f=-f_{XX}$ has Fourier weight
\[
 \frac{|k|^4}{|k|^{-2}+\eps^3|k|}
 =\frac{|k|^6}{1+\eps^3|k|^3},\qquad k\ne0.
\]
Proposition~\ref{s2:lift-dissipation} relates this norm to Stokes
dissipation on a variable graph. We first show how the same weight
controls the interior $L^2$ norm of the extension Hessian.

\begin{lemma}[Highest extension Hessian]\label{s2:hessian}
For every integer $r\ge0$,
\begin{equation}\label{s2:hessian-bound}
 \norm{\partial_X^r\nabla_\eps^2E_\eps f}_2
   \le C_r\big(\eps\norm{f}_{H^{r+1}}+\eps^3Z_r(f)\big),
 \qquad \nabla_\eps=(\eps\partial_X,\partial_Y).
\end{equation}
The zero mode has zero Hessian.  At lower orders one also has
\begin{align}
 \norm{\partial_X^a\nabla_\eps E_\eps f}_{L_Y^\infty L_X^2}
  &\le C_a\norm{f}_{H^{a+1}},\label{s2:first-extension}\\
 \norm{\partial_X^a\nabla_\eps^2E_\eps f}_{L_Y^\infty L_X^2}
  &\le C_a\big(\eps\norm{f}_{H^{a+1}}+\eps^2\norm{f}_{H^{a+2}}\big).
 \label{s2:lower-hessian}
\end{align}
\end{lemma}
\begin{proof}
Counting both mixed entries in the Hessian, its exact mode integral is
\[
 \int_0^1\{2q^4t_q^2+2q^2(t_q')^2\}\dd Y
       =2q^2[t_qt_q']_0^1=2q^3\coth q.
\]
For $q\le1$ this is at most $Cq^2=C\eps^2k^2$.  For $q\ge1$ it is at most
$Cq^6/(1+q^3)=C\eps^6k^6/(1+(\eps|k|)^3)$.
Multiply by $|k|^{2r}|\widehat f(k)|^2$ and sum.  This proves \eqref{s2:hessian-bound}.  The supremum bounds follow instead from $|t_q'|\le1+q$ and $|t_q''|\le q^2$.  The second supremum estimate uses one additional horizontal derivative of $f$.
\end{proof}

Differentiating either Cartesian factor in the viscous form produces the highest map Hessian. The next lemma gives the two allocations; the second uses $L_Y^2L_X^\infty$ for the low velocity gradient.

\begin{lemma}[The two highest-Hessian pairings]\label{s2:two-hessians}
Put $e_r=\norm{f}_{H^{r+1}}$, $d_r=Z_r(f)$, and $v_r=\norm{w_r}_V$.  For coefficient arrays $c=(c_{ijk\ell m})$, with every index in $\{1,2\}$, define
\begin{equation}\label{s2:hessian-contraction}
 \mathcal C_c(H,z,G)
    =\sum_{i,j,k,\ell,m=1}^2c_{ijk\ell m}H_{ij}z_kG_{\ell m},
 \qquad (\nabla_\eps z)_{\ell m}=\partial_{\eps,\ell}z_m,
\end{equation}
where $\partial_{\eps,1}=\delta_X$ and $\partial_{\eps,2}=\partial_Y$.
Suppose each entry of $c$ and $\widetilde c$ is bounded by $C_0$.  For every $\nu>0$,
\begin{align}
 \left|\int_\cS\mathcal C_c(\partial_X^r\nabla_\eps^2E_\eps f,
                   z_u,\nabla_\eps z_{w_r})\right|
 &\le C(\eps e_r+\eps^3d_r)\norm{z_u}_\infty v_r\notag\\
 &\le \nu v_r^2+C_\nu\eps^2\norm{z_u}_\infty^2e_r^2
               +C\eps^3\norm{z_u}_\infty d_rv_r,\label{s2:input-hessian}\\
 \left|\int_\cS\mathcal C_{\widetilde c}(\partial_X^r\nabla_\eps^2E_\eps f,
                   z_{w_r},\nabla_\eps z_u)\right|
 &\le C(\eps e_r+\eps^3d_r)
       \norm{\nabla_\eps z_u}_{L_Y^2L_X^\infty}v_r.\label{s2:test-hessian}
\end{align}
The constants depend on $C_0$ and the displayed derivative order.
\end{lemma}
\begin{proof}
Write $H_r=\partial_X^r\nabla_\eps^2E_\eps f$.  For example, the input-side scalar term with indices $(2,2,1,1,2)$ is
\[
 I_{22112}=\int_\cS c_{22112}
   (\partial_X^r\partial_Y^2E_\eps f)(z_u)_1\delta_X(z_{w_r})_2.
\]
H\"older's inequality gives
$|I_{22112}|\le C_0\norm{(H_r)_{22}}_2\norm{(z_u)_1}_\infty
\norm{\delta_X(z_{w_r})_2}_2$.
The same $L^2\cdot L^\infty\cdot L^2$ estimate applies to the other
components. Summing and using \eqref{s2:hessian-bound}, we obtain
\begin{equation}\label{s2:hessian-preyoung}
 \begin{aligned}
 \left|\int_\cS\mathcal C_c(H_r,z_u,\nabla_\eps z_{w_r})\right|
 &\le C\eps e_r\|z_u\|_\infty v_r+C\eps^3d_r\|z_u\|_\infty v_r\\
 &\le \nu v_r^2+C_\nu\eps^2 e_r^2\|z_u\|_\infty^2
       +C\eps^3d_r\|z_u\|_\infty v_r .
 \end{aligned}
\end{equation}
We applied Young's inequality only to the term containing $\eps e_r$.
In the term containing $\eps^3d_r$ we keep $\|z_u\|_\infty$ explicit
because its size enters the absorption argument for the surface
energy in Sections~\ref{s4:section} and~\ref{s5:section}.

For the test-side scalar term, first integrate in $X$ and then in $Y$:
\begin{equation}\label{s2:test-hessian-holder}
 \begin{aligned}
 &\left|\int_\cS \widetilde c_{ijk\ell m}(H_r)_{ij}
                         (z_{w_r})_k(\nabla_\eps z_u)_{\ell m}\right|\\
 &\quad\le C_0\int_0^1\norm{(H_r)_{ij}(Y)}_{L_X^2}
       \norm{(z_{w_r})_k(Y)}_{L_X^2}
       \norm{(\nabla_\eps z_u)_{\ell m}(Y)}_{L_X^\infty}\dd Y\\
 &\quad\le C_0\norm{(H_r)_{ij}}_2
       \norm{z_{w_r}}_{L_Y^\infty L_X^2}
       \norm{\nabla_\eps z_u}_{L_Y^2L_X^\infty}.
 \end{aligned}
\end{equation}
Combining \eqref{s2:test-hessian-holder}, \eqref{s2:mixed-embeddings}, and \eqref{s2:hessian-bound}, and summing all indices, proves \eqref{s2:test-hessian}.
\end{proof}

In \eqref{s2:test-hessian} both the highest derivative of the extension
and the velocity gradient may be only square integrable in time, so
their product gives an $L^1$ bound in time. To obtain the
$L^2(0,t;V^*)$ bound in Section~\ref{s4:section}, we transfer a
horizontal derivative by integration by parts in \eqref{s4:test-transpose}.

\subsection{Stationary capillary Stokes response and surface dissipation}\label{s2:stokes}

Testing momentum with the velocity gives viscous dissipation, while
the capillary term contributes to the derivative of the surface
energy. To obtain dissipation for the displacement itself we introduce
a stationary Stokes velocity driven by the linearized capillary traction.

\begin{definition}[Capillary Stokes response]\label{s2:response-definition}
Fix a graph $b$ in the allowed class and let $\psi=Yh_0+E_\eps(b-h_0)$.  Set
\begin{equation}\label{s2:surface-form}
 a_\Sigma(b)=(1+\eps^2b_X^2)^{-3/2},\qquad
 K_b(f,g)=\int_\TT a_\Sigma(b)f_Xg_X,\qquad
 \kappa_b'[f]=\partial_X(a_\Sigma(b)f_X).
\end{equation}
The integral defining $K_b$ is initially taken for smooth arguments.
For general $\Phi\in V$ we interpret $K_b(f,B\Phi)$ by boundary
duality as in \eqref{static:scalar-vector} below.
The auxiliary Cartesian Stokes problem generated by a mean-zero displacement $f$ is
\begin{equation}\label{s2:strong-lift}
 \begin{cases}
 -\Delta\widetilde u+\nabla\widetilde p=0,\quad
             \operatorname{div}\widetilde u=0&\text{in }\Omega_b^{\rm phys},\\
 \widetilde u=0&\text{on the bottom},\\
 (\widetilde pI-\mathbb D\widetilde u)n_b
                 =-\eps^{-1}\kappa_b'[f]n_b&\text{on the top}.
 \end{cases}
\end{equation}
Here $n_b=(-\eps b_X,1)/(1+\eps^2b_X^2)^{1/2}$ and
$\widetilde u\circ F_\psi=R_\psi z_u$, without the evolutionary velocity prefactor.  Write $l_{b,f}=(P_{b,f},Q_{b,f})$ for its Piola flux, so $\widetilde u\circ F_\psi=R_\psi(P_{b,f},\eps Q_{b,f})^{\mathsf T}$.  Its weak definition is
\begin{equation}\label{s2:lift-definition}
 a_b(l_{b,f},\Phi)=-K_b(f,B\Phi),\qquad \Phi\in V.
\end{equation}
It is defined whenever the right side belongs to $V^*$; the criterion for that membership is proved below.
\end{definition}

For clarity, the full-stress test leading from \eqref{s2:strong-lift} to \eqref{s2:lift-definition} is
\begin{equation}\label{s2:lift-parent}
 \underbrace{\frac\eps{4\pi}\int_{\Omega_b^{\rm phys}}
      \mathbb D\widetilde u:\mathbb D\widetilde\Phi}_{\mathrm I_s}
 \underbrace{-\frac\eps{2\pi}\int_{\Omega_b^{\rm phys}}
       \widetilde p\operatorname{div}\widetilde\Phi}_{\mathrm {II}_s}
 =\underbrace{\frac1{2\pi}\int_{\Gamma_b^{\rm phys}}
          \kappa_b'[f]\,\widetilde\Phi\cdot n_b\dd s}_{\mathrm {III}_s}.
\end{equation}
The test has zero bottom trace.  Using its Piola divergence and the exact surface factors gives
\[
 \begin{aligned}
 \mathrm I_s&=a_b(u,\Phi),\qquad \mathrm {II}_s=0,\\
 \mathrm {III}_s&=\int_\TT\kappa_b'[f]B\Phi=-K_b(f,B\Phi),\\
 \widetilde\Phi\cdot n_b&=\frac{\eps B\Phi}{\sqrt{1+\eps^2b_X^2}},
 \qquad\dd s=\frac{\sqrt{1+\eps^2b_X^2}}\eps\dd X.
 \end{aligned}
\]
Combining these terms in \eqref{s2:lift-parent} proves the weak identity.  The complete normal traction fixes the pressure constant, so no additional zero-mean pressure condition is imposed.

\begin{lemma}[The normal-trace space]\label{s2:trace}
Let $\mathcal B_\eps$ be the completion of mean-zero trigonometric polynomials in
\begin{equation}\label{s2:trace-norm}
 \norm{g}_{\mathcal B_\eps}^2
   =\sum_{k\ne0}(|k|^{-2}+\eps^3|k|)|\widehat g(k)|^2.
\end{equation}
Then $B:V\to\mathcal B_\eps$ is bounded and has a bounded linear right inverse, with bounds independent of $\eps$.
\end{lemma}
\begin{proof}
The term $|k|^{-2}$ comes from the depth-integrated divergence
constraint. At high frequencies the scaled trace of
$z_{u,2}=\eps Q_u$ contributes $\eps^3|k|$.
The identity in \eqref{s2:flux} gives
$|k|^{-2}|(Bu)_k|^2\le\norm{P_k}_{L_Y^2}^2$.
For $q=\eps|k|\ge1$, the bottom-zero trace estimate gives
$q|z_{u,2,k}(1)|^2\le C(q^2\norm{z_{u,2,k}}_2^2+\norm{z_{u,2,k}'}_2^2)$.
Its left side is $\eps^3|k||(Bu)_k|^2$; for $q\le1$ this term is bounded by the first contribution.  Summation proves boundedness.

For a prescribed $g_k$, let $p_k=\max(1,\lceil\eps|k|\rceil)$ and define
\begin{equation}\label{s2:trace-right-inverse}
 P_k=\frac{i(p_k+1)}k g_kY^{p_k},\qquad Q_k=g_kY^{p_k+1}.
\end{equation}
Both bottom values vanish, $ikP_k+Q_k'=0$, and $Q_k(1)=g_k$.
For $q=\eps|k|\ge1$, the choice $p_k=\lceil q\rceil$ concentrates
these modes within a distance of order $q^{-1}$ of the top, since
$Y^{p_k}\le e^{-q(1-Y)}$.
Direct integration of the flat strain gives, with $p=p_k$,
\[
 a_{\rm flat}(u_k,u_k)=\frac{|g_k|^2}{|k|^2}
 \left\{\frac{p^2(p+1)^2}{2p-1}
   +\frac{(p+1)(6p+4)}{2p+1}q^2+\frac{q^4}{2p+3}\right\}.
\]
The bracket is bounded for $q\le1$ and by $Cq^3$ for $q>1$.  Flat Korn therefore bounds the $V$ norm of \eqref{s2:trace-right-inverse} by $C\norm{g}_{\mathcal B_\eps}$.  Density completes the construction.
\end{proof}

The following coefficient estimate saves a derivative in the finite initial-shape assumptions.
\begin{lemma}[A uniform surface multiplier]\label{s2:surface-multiplier}
For $c\in H^2(\TT)$ and mean-zero $f$,
\begin{equation}\label{s2:surface-multiplier-bound}
 \norm{\partial_X(cf_X)}_{\mathcal B_\eps^*}
       \le C\norm{c}_{H^2}Z_0(f).
\end{equation}
\end{lemma}
\begin{proof}
For nonzero modes introduce $r_\eps(k)=|k|^2/(1+\eps^3|k|^3)^{1/2}$.
Then the left side of \eqref{s2:surface-multiplier-bound} is the $r_\eps$-weighted $\ell^2$ norm of the nonzero modes of $cf_X$, while $Z_0(f)$ is that of $f_X$.
To include the zero mode during multiplication, use the uniformly equivalent weight
\[
 \widetilde r_\eps(k)^2
       =\frac{\langle k\rangle^4}{1+\eps^3\langle k\rangle^3},
 \qquad \langle k\rangle=(1+k^2)^{1/2}.
\]
The squared norm of the Hilbert sum space
\[
 \inf_{q=q_1+q_2}
       \big(\norm{q_1}_{H^2}^2+\eps^{-3}\norm{q_2}_{H^{1/2}}^2\big)
\]
has exactly this Fourier weight. Indeed, with $A=\langle k\rangle^4$
and $D=\eps^{-3}\langle k\rangle$, the minimum for each mode is
\[
 \inf_{x+y=z}\{A|x|^2+D|y|^2\}
 =(A^{-1}+D^{-1})^{-1}|z|^2
 =\frac{\langle k\rangle^4}{1+\eps^3\langle k\rangle^3}|z|^2.
\]
Multiplication by $c\in H^2$ is bounded on $H^2$ by its algebra property and on $H^{1/2}$ by weighted convolution, since
$\sum_k\langle k\rangle^{1/2}|\widehat c(k)|\le C\norm{c}_{H^2}$.
Apply these two bounds to any decomposition $q=q_1+q_2$ and take the infimum.  The bound on the sum space has the same constant for every $\eps$.  Take $q=f_X$, whose zero mode vanishes, and finally discard the output zero mode.  This proves the assertion.
\end{proof}

\begin{proposition}[The stationary velocity and surface dissipation]\label{s2:lift-dissipation}
Fix the positive geometric bounds in \eqref{s2:low-geometry}. There is
$\eps_0>0$, depending only on these bounds, such that for
$0<\eps\le\eps_0$ and every mean-zero $f$ with $Z_0(f)<\infty$,
\eqref{s2:strong-lift} has a unique weak velocity $l_{b,f}\in V$ and
\begin{equation}\label{s2:lift-dissipation-bound}
 c Z_0(f)^2\le a_b(l_{b,f},l_{b,f})\le C Z_0(f)^2.
\end{equation}
The constants are independent of $\eps$. In particular, testing the
momentum equation by this stationary velocity controls the surface
norm $Z_0(f)$.
\end{proposition}
\begin{proof}
Put $F_f=-\partial_X(a_\Sigma(b)f_X)$. This is a scalar distribution
on the top boundary. Its action on a velocity test is the concrete
functional
\begin{equation}\label{static:scalar-vector}
 \langle F_f,B\Phi\rangle=K_b(f,B\Phi),\qquad
 |\langle F_f,B\Phi\rangle|
 \le C\|F_f\|_{\mathcal B_\eps^*}\|\Phi\|_V.
\end{equation}
Lemma~\ref{s2:surface-multiplier} bounds its dual norm by
$C\|a_\Sigma(b)\|_{H^2}Z_0(f)$. Coercivity therefore gives a unique
$l_{b,f}\in V$ with $a_b(l_{b,f},\Phi)=-\langle F_f,B\Phi\rangle$.
Cauchy's inequality for the positive bilinear form and the choice
$\Phi=l_{b,f}$ show, respectively, the upper bound and equality in
\begin{equation}\label{static:dual-identity}
 \sup_{\Phi\in V\setminus\{0\}}
 \frac{|\langle F_f,B\Phi\rangle|^2}{a_b(\Phi,\Phi)}
       =a_b(l_{b,f},l_{b,f}).
\end{equation}
The trace bound gives one comparison with the boundary dual norm.
For the reverse comparison, choose the velocity in
\eqref{s2:trace-right-inverse} for any $g\in\mathcal B_\eps$. Then
$B\Phi_g=g$ and $a_b(\Phi_g,\Phi_g)\le C\|g\|_{\mathcal B_\eps}^2$.
Taking the supremum first over $g$ gives
\begin{equation}\label{static:boundary-comparison}
 c_{\rm tr}\|F_f\|_{\mathcal B_\eps^*}^2
 \le a_b(l_{b,f},l_{b,f})
 \le C_{\rm tr}\|F_f\|_{\mathcal B_\eps^*}^2.
\end{equation}
It remains to calculate this scalar norm. Split
\[
 F_f=\underbrace{-f_{XX}}_{\mathrm I_f}
       \underbrace{-\partial_X((a_\Sigma(b)-1)f_X)}_{\mathrm {II}_f}.
\]
The Fourier definition of $\mathcal B_\eps$ gives exactly
\[
 \|\mathrm I_f\|_{\mathcal B_\eps^*}^2
 =\sum_{k\ne0}\frac{|k|^6}{1+\eps^3|k|^3}|\widehat f(k)|^2
 =Z_0(f)^2.
\]
For the second term, set $c=a_\Sigma(b)-1$. Its first two
horizontal derivatives are
\begin{equation}\label{static:capillary-coefficient}
 \begin{aligned}
 c&=(1+\eps^2b_X^2)^{-3/2}-1
   =-\tfrac32\eps^2b_X^2\int_0^1
                    (1+\theta\eps^2b_X^2)^{-5/2}\,d\theta,\\
 c_X&=-3\eps^2b_Xb_{XX}(1+\eps^2b_X^2)^{-5/2},\\
 c_{XX}&=-3\eps^2\{b_{XX}^2+b_Xb_{XXX}\}
                           (1+\eps^2b_X^2)^{-5/2}\\
 &\qquad+15\eps^4b_X^2b_{XX}^2(1+\eps^2b_X^2)^{-7/2}.
 \end{aligned}
\end{equation}
All denominators are at least one. Consequently
\[
 \begin{aligned}
 \|c\|_2+\|c_X\|_2
 &\le C\eps^2\|b_X\|_\infty(\|b_X\|_2+\|b_{XX}\|_2),\\
 \|c_{XX}\|_2
 &\le3\eps^2\{\|b_{XX}\|_\infty\|b_{XX}\|_2
                     +\|b_X\|_\infty\|b_{XXX}\|_2\}\\
 &\qquad+15\eps^4\|b_X\|_\infty^2
                         \|b_{XX}\|_\infty\|b_{XX}\|_2.
 \end{aligned}
\]
The one-dimensional inclusion $H^1(\mathbb T)\hookrightarrow L^\infty$
and $\|b\|_{H^3}\le K_3$ therefore give
$\|c\|_{H^2}\le C(K_3)\eps^2$.
Apply Lemma~\ref{s2:surface-multiplier} to this coefficient and the
same displacement $f$:
\begin{equation}\label{static:capillary-perturbation}
 \|\mathrm {II}_f\|_{\mathcal B_\eps^*}
 =\|\partial_X(cf_X)\|_{\mathcal B_\eps^*}
 \le C\|c\|_{H^2}Z_0(f)
 \le C(K_3)\eps^2 Z_0(f).
\end{equation}
Choose $\eps_0$ so that the last coefficient is at most $1/2$.
The triangle and reverse triangle inequalities now yield
$\tfrac12 Z_0(f)\le\|F_f\|_{\mathcal B_\eps^*}
\le\tfrac32 Z_0(f)$.
Combining this comparison with \eqref{static:boundary-comparison}
gives
\begin{equation}\label{static:energy-root-comparison}
 \frac{\sqrt{c_{\rm tr}}}{2}Z_0(f)
 \le a_b(l_{b,f},l_{b,f})^{1/2}
 \le\frac{3\sqrt{C_{\rm tr}}}{2}Z_0(f).
\end{equation}
Taking $\Phi=l_{b,f}$ in \eqref{s2:lift-definition} therefore gives
\[
 -K_b(f,B l_{b,f})=a_b(l_{b,f},l_{b,f})\asymp Z_0(f)^2 .
\]
This fixes the sign of the stationary correction in the energy tests
of Sections~\ref{s4:section} and~\ref{s5:section}.
For general bottom-zero vector tests the residual in the weak
stress equation vanishes on the solenoidal kernel. At fixed $\eps$
the divergence right inverse \eqref{a2:actual-divergence-lift},
including its zero mode, thus determines a unique $L^2$ pressure.
\end{proof}

The symbol in \eqref{s2:surface-norm} is of order $|k|^6$ for $\eps|k|\le1$ and $\eps^{-3}|k|^3$ for $\eps|k|\ge1$.  Both ranges are retained throughout the argument.

The first bound below controls the cross term $\alpha M_b(u,l_{b,f})$
in the modified energy. For smooth data with $b$ fixed and $f_T=Bu$,
we have $\partial_T l_{b,f}=l_{b,Bu}$. The second bound controls the
resulting mass pairing. For a moving graph, Lemma~\ref{tracking:current-cross}
treats the additional contribution of the changing geometry.

\begin{lemma}[Mass bounds for the response]\label{s2:lift-mass}
Assume also $K_4<\infty$. For $f\in H^1(\TT)$ of zero mean and $u\in V$,
\begin{equation}\label{s2:lift-mass-bounds}
 \sqrt\alpha\norm{l_{b,f}}_H\le C\sqrt{\Rr}\norm{f}_{H^1},
 \qquad
 \alpha|M_b(g,l_{b,Bu})|\le C\Rr\norm{g}_H\norm{u}_V
 \quad(g\in H).
\end{equation}
The constants may depend on $K_4$ and are uniform in $\eps$. The first response extends by density as an $H$-valued map.  The second pairing is defined by transposition when $Bu$ is rough.
\end{lemma}
\begin{proof}
Let $q\in V$ solve $a_b(q,\Phi)=M_b(g,\Phi)$.  The first test is $\Phi=q$, which gives $c\norm{q}_V^2\le C\norm{g}_H\norm{q}_V$ and hence $\norm{q}_V\le C\norm{g}_H$.
For the extra horizontal derivative set
$D_s=\eps(\mathsf T_s-I)/s$ with $\mathsf T_s$ translation by $s$ in
$X$. Horizontal differences preserve solenoidality and the zero
bottom trace, so $-D_{-s}D_sq$ is an admissible test. The bound
$\|D_{-s}D_sq\|_H\le\|\delta_X D_sq\|_H$ follows mode by mode.
Moving one difference onto the viscous term leaves a coercive form
with translated coefficients and a coefficient difference bounded
by \eqref{s2:frozen-form-derivatives} with $r=1$. Hence
\[
 c\|D_sq\|_V^2\le C(\|g\|_H+\|q\|_V)\|D_sq\|_V .
\]
Passing to the limit gives $\delta_Xq\in V$. Differentiating weakly
and then taking $\Phi=\delta_Xq$ yields
\begin{equation}\label{s2:mass-lift-parent}
 \begin{aligned}
 a_b(\delta_Xq,\Phi)
  &=-M_b(g,\delta_X\Phi)-a_b^{[\delta_X]}(q,\Phi),\\
 a_b(\delta_Xq,\delta_Xq)
  &=\underbrace{-M_b(g,\delta_X^2q)}_{\mathrm I_q}
     \underbrace{-a_b^{[\delta_X]}(q,\delta_Xq)}_{\mathrm {II}_q}.
 \end{aligned}
\end{equation}
Neither term differentiates $g$.  Their bounds are
\begin{equation}\label{s2:mass-lift-estimates}
 \begin{aligned}
 |\mathrm I_q|&\le C\norm{g}_H\norm{\delta_Xq}_V
       \le\tfrac c4\norm{\delta_Xq}_V^2+C\norm{g}_H^2,\\
 |\mathrm {II}_q|&\le C\norm{q}_V\norm{\delta_Xq}_V
       \le\tfrac c4\norm{\delta_Xq}_V^2+C\norm{q}_V^2.
 \end{aligned}
\end{equation}
Combining \eqref{s2:mass-lift-parent},
\eqref{s2:mass-lift-estimates}, and the first test leaves half the
coercivity and proves
\begin{equation}\label{static:dual-velocity-bound}
 \|q\|_V+\|\delta_Xq\|_V\le C\|g\|_H.
\end{equation}

For these particular fields, the two scaled trace estimates
\eqref{s2:scaled-traces} read
\begin{equation}\label{static:dual-traces}
 \begin{aligned}
 \|z_q|_1\|_{H^{3/2}_{\eps,\Sigma}}
   &\le C(\|q\|_V+\|\delta_Xq\|_V)\le C\|g\|_H,\\
 \|z_u|_1\|_{H^{1/2}_{\eps,\Sigma}}&\le C\|u\|_V.
 \end{aligned}
\end{equation}
Since the Fourier multiplier of $\delta_X$ is $i\eps k$,
\begin{equation}\label{static:normal-trace-derivative}
 \begin{aligned}
 \|\delta_X(z_{q,2}|_1)\|_2
 &\le\|\delta_X(z_{q,2}|_1)\|_{H^{1/2}_{\eps,\Sigma}}
 \le\|z_q|_1\|_{H^{3/2}_{\eps,\Sigma}}\le C\|g\|_H,\\
 (Bq)_X&=\eps^{-2}\delta_X(z_{q,2}|_1).
 \end{aligned}
\end{equation}
Symmetry and \eqref{s2:lift-definition} give
$M_b(l_{b,f},g)=-K_b(f,Bq)$. Consequently
\[
 \begin{aligned}
 |K_b(f,Bq)|
 &=\eps^{-2}\left|\int_\TT a_\Sigma(b)f_X
                            \delta_X(z_{q,2}|_1)\right|\\
 &\le\eps^{-2}\|a_\Sigma(b)\|_\infty\|f_X\|_2
                       \|\delta_X(z_{q,2}|_1)\|_2
 \le C\eps^{-2}\|f_X\|_2\|g\|_H.
 \end{aligned}
\]
Duality and $\sqrt\alpha\eps^{-2}=\sqrt{\Rr}$ prove the first assertion.
For smooth data the second pairing satisfies
\[
 \alpha M_b(g,l_{b,Bu})
   =-\Rr\int_\TT a_\Sigma(b)\,
             \delta_X(z_{u,2}|_1)\delta_X(z_{q,2}|_1).
\]
For $u\in V$ and $g\in H$ define this pairing by transposition,
\[
 \alpha M_b(g,l_{b,Bu})
 :=-\Rr\big\langle \delta_X(z_{u,2}|_1),\,
       a_\Sigma(b)\delta_X(z_{q,2}|_1)
 \big\rangle_{H^{-1/2}_{\eps,\Sigma},H^{1/2}_{\eps,\Sigma}} .
\]
This agrees with the smooth identity since
$(Bu)_X=\eps^{-2}\delta_X(z_{u,2}|_1)$ and
$\alpha\eps^{-4}=\Rr$. The Fourier multiplier gives
\[
 \|\delta_X(z_{u,2}|_1)\|_{H^{-1/2}_{\eps,\Sigma}}
       \le\|z_u|_1\|_{H^{1/2}_{\eps,\Sigma}},\qquad
 \|\delta_X(z_{q,2}|_1)\|_{H^{1/2}_{\eps,\Sigma}}
       \le\|z_q|_1\|_{H^{3/2}_{\eps,\Sigma}}.
\]
Multiply the second factor by $a_\Sigma(b)$ using
Lemma~\ref{spatial:half-multiplier} and
$\|a_\Sigma(b)\|_{H^1}\le C(K_3)$. Duality between these two trace spaces
and the actual bounds in \eqref{static:dual-traces} give
\[
 \alpha|M_b(g,l_{b,Bu})|\le
 C\Rr\norm{z_u|_1}_{H^{1/2}_{\eps,\Sigma}}
             \norm{z_q|_1}_{H^{3/2}_{\eps,\Sigma}}
 \le C\Rr\norm{u}_V\norm{g}_H
 \le\nu\norm{u}_V^2+C_\nu\Rr^2\norm{g}_H^2.
\]

\end{proof}

\subsection{Pressure and complete stress in horizontal tests}\label{pressure:section}

For $j\ge1$, differentiating the momentum equation directly gives
\[
 \partial_X^j(C_\phi z_\tau)=C_\phi\partial_X^j z_\tau+
 [\partial_X^j,C_\phi]z_\tau .
\]
The commutator contains up to $j-1$ horizontal derivatives of the
acceleration. We avoid it by first inverting $C_\phi$ pointwise.
The principal test remains solenoidal, whereas the commutator tests
need not be. The normal stress condition cancels their capillary terms
against the pressure boundary term. The remaining pressure integrals
in the bulk involve at most $j-1$ horizontal derivatives of
$\nabla_\eps\pi$.

\begin{definition}[The strong flux equation]\label{pressure:objects}
Put $\nabla_\eps=(\delta_X,\partial_Y)$,
$\operatorname{div}_\eps y=\delta_Xy_1+\partial_Yy_2$ and
$z=z_v=(P,\eps Q)$, $w=R_\phi z$. For the natural velocity $v=\sqrt\alpha U$
the corresponding pressure is $\pi=\sqrt\alpha\,p$.
The natural-velocity equation is
\begin{equation}\label{pressure:strong}
 \begin{gathered}
 C_\phi z_\tau+\mathcal T_\phi(z,\pi)=f,\qquad
 \mathcal T_\phi(z,\pi)=-JR_\phi^{\mathsf T}\Delta_\phi(R_\phi z)
                                      +\nabla_\eps\pi,\\
 \pi=\frac\eps{\sqrt\alpha}p^{\rm phys}\circ F_\phi,
 \quad\gamma=\frac{\sqrt\alpha}\eps,\quad
 \kappa_\eps(h)=\partial_Xf_\eps(h_X),\\
 (\pi I-\mathbb D_\phi w)n_h=-\gamma\kappa_\eps(h)n_h,
 \quad w|_0=0,\quad\operatorname{div}_\eps z=0,
 \quad h_\tau=\sqrt\alpha Bv.
 \end{gathered}
\end{equation}
The actual volume density in this equation is
\begin{equation}\label{pressure:actual-force}
 f=-\sqrt\alpha R_\phi^{\mathsf T}
 \{JDR_\phi[q]z+P\partial_X(R_\phi z)
                +(Q-q)\partial_Y(R_\phi z)\},\qquad q=E_\eps Bv.
\end{equation}
For arbitrary scaled vectors $y,\psi$ with zero bottom trace set
\begin{equation}\label{pressure:full-form}
 \mathfrak a_\phi(y,\psi)=\tfrac12\int_\cS J
               \mathbb D_\phi(R_\phi y):\mathbb D_\phi(R_\phi\psi).
\end{equation}
Thus $\mathfrak a_\phi(z_u,z_\Phi)=a_h(u,\Phi)$.
For a scaled vector $z$, the notation $\|z\|_{H_X^j}$ and
$\|z\|_{V_X^j}$ denotes the sums of its Euclidean $L^2$ and scaled
$H^1$ norms, respectively, as in \eqref{s2:norms}.
\end{definition}

The simplification $Z_Y=-\delta_XP$ in \eqref{s2:full-strain}
is unavailable for general commutator tests.
For $y=(P_y,Z_y)$ the three strain entries for an arbitrary test are
\begin{equation}\label{pressure:three-strains}
 \begin{aligned}
 E_{11}(y)&=2J^{-1}\delta_XP_y-2GJ^{-2}P_{y,Y}+r_1P_y,\\
 E_{12}(y)&=GJ^{-1}\delta_XP_y+(1-G^2)J^{-2}P_{y,Y}
                 +\delta_XZ_y-GJ^{-1}Z_{y,Y}+r_2P_y,\\
 E_{22}(y)&=2GJ^{-2}P_{y,Y}+2J^{-1}Z_{y,Y}-r_1P_y.
 \end{aligned}
\end{equation}
Here $r_1,r_2$ are defined in \eqref{s2:full-strain}. Consequently
\[
 \mathfrak a_\phi(y,\psi)=\tfrac12\int_\cS J
 \{E_{11}(y)E_{11}(\psi)+2E_{12}(y)E_{12}(\psi)
                                      +E_{22}(y)E_{22}(\psi)\}.
\]
This is a finite sum of products of the five entries
$(\delta_XP,P_Y,\delta_XZ,Z_Y,P)$. Gradient--gradient coefficients
use $(J,G)$, gradient--value coefficients contain one derivative of
$(J,G)$, and value--value coefficients contain at most two such factors.

\begin{lemma}[The full stress Green formula]\label{pressure:green}
Let $(z,\pi)$ satisfy the spatial constraints and traction in
\eqref{pressure:strong}. For every smooth bottom-zero vector $\psi$,
\begin{equation}\label{pressure:green-eq}
 \int_\cS\mathcal T_\phi(z,\pi)\cdot\psi
 =\underbrace{\mathfrak a_\phi(z,\psi)}_{\mathrm I}
   \underbrace{-\int_\cS\pi\operatorname{div}_\eps\psi}_{\mathrm {II}}
   \underbrace{-\gamma\int_\TT\kappa_\eps(h)\psi_2|_1}_{\mathrm {III}}.
\end{equation}
Let $\mathfrak a_\phi^{[b]}$ mean $b$ horizontal derivatives of its
coefficients, with both arguments fixed. Then
\begin{equation}\label{pressure:green-derivative}
 \begin{split}
 \int_\cS \partial_X^m\mathcal T_\phi(z,\pi)\cdot\psi
 ={}&\sum_{b=0}^m\binom mb\mathfrak a_\phi^{[b]}(\partial_X^{m-b}z,\psi)
       -\int_\cS \partial_X^m\pi\operatorname{div}_\eps\psi\\
    &-\gamma\int_\TT \partial_X^m\kappa_\eps(h)\psi_2|_1.
 \end{split}
\end{equation}
Both identities extend by density whenever the volume and
boundary terms define continuous functionals on the space of
bottom-zero $H^1$ tests.
\end{lemma}
\begin{proof}
The Piola identities, valid for every vector $\psi$, are
\[
 J\operatorname{div}_\phi(R_\phi\psi)=\operatorname{div}_\eps\psi,
 \qquad \sqrt{1+\eps^2h_X^2}\,n_h\cdot R_\phi\psi|_1=\psi_2|_1.
\]
Multiply $-\Delta_\phi w+\nabla_\phi\pi$ by $JR_\phi\psi$.
Integration by parts gives the volume stress contraction
$\tfrac12J\mathbb D_\phi w:\mathbb D_\phi(R_\phi\psi)
-J\pi\operatorname{div}_\phi(R_\phi\psi)$ and the top term
$\int_\TT\sqrt{1+\eps^2h_X^2}(\pi I-\mathbb D_\phi w)n_h
\cdot R_\phi\psi$. The bottom test is zero. Substituting the
traction and the two Piola identities gives $\mathrm I$,
$\mathrm {II}$ and $\mathrm {III}$ in \eqref{pressure:green-eq}.
For the differentiated identity write a typical full-form term as
$\int c_{ij}^{\mu\nu}\partial_\mu z_i\partial_\nu\psi_j$,
where $\partial_\mu,\partial_\nu\in\{1,\delta_X,\partial_Y\}$.
Periodic integration by parts gives
\[
 -\int c_{ij}^{\mu\nu}\partial_\mu z_i \partial_X\partial_\nu\psi_j
 =\int\{(\partial_X c_{ij}^{\mu\nu})\partial_\mu z_i
        +c_{ij}^{\mu\nu}\partial_\mu \partial_X z_i\}\partial_\nu\psi_j.
\]
Iteration gives the displayed binomial sum. Differentiate the pressure
and top terms in the same periodic variable and combine the three
identities to obtain \eqref{pressure:green-derivative}.
\end{proof}

\begin{proposition}[The differentiated equation after pointwise inversion]
\label{pressure:inverse-first}
For a smooth solution of \eqref{pressure:strong}, put
\[
 C_\phi^{-1}=\begin{pmatrix}J&-G\\-G&(1+G^2)/J\end{pmatrix},
 \quad z_j=\partial_X^jz,\quad \mathsf K_{h,a}=(\partial_X^aC_\phi^{-1})C_\phi.
\]
Here $\mathsf K_{h,a}$ is a matrix acting on a scaled vector. We use $K_b(f,g)$
with two arguments for the surface form and $K_q$ in the geometric
bounds of Definition~\ref{s2:geometry-class}.
For $0\le j\le6$ its exact horizontal energy identity is
\begin{equation}\label{pressure:inverse-energy}
 \begin{split}
 \frac12\frac d{d\tau}\int_\cS z_j^{\mathsf T}C_\phi z_j
   +\mathfrak a_\phi(z_j,z_j)
 ={}&\frac12\int_\cS z_j^{\mathsf T}(C_\phi)_\tau z_j
     +\int_\cS C_\phi \partial_X^j(C_\phi^{-1}f)\cdot z_j\\
    &-\mathcal V_j+\mathcal P_j+\mathcal S_j,
 \end{split}
\end{equation}
where the complete sums are
\begin{align}
 \mathcal V_j={}&\sum_{b=1}^j\binom jb\mathfrak a_\phi^{[b]}(z_{j-b},z_j)
 +\sum_{a=1}^j\sum_{b=0}^{j-a}\binom ja\binom{j-a}b
                  \mathfrak a_\phi^{[b]}(z_{j-a-b},\mathsf K_{h,a} z_j),
                      \label{pressure:viscous-sum}\\
 \mathcal P_j={}&\sum_{a=1}^j\binom ja\int_\cS
               \partial_X^{j-a}\pi\operatorname{div}_\eps(\mathsf K_{h,a} z_j),
                      \label{pressure:pressure-sum}\\
 \mathcal S_j={}&\gamma\int_\TT \partial_X^j\kappa_\eps(h)(z_j)_2|_1
 +\gamma\sum_{a=1}^j\binom ja\int_\TT
               \partial_X^{j-a}\kappa_\eps(h)(\mathsf K_{h,a} z_j)_2|_1.
                      \label{pressure:surface-sum}
\end{align}
Define the actual top normal strain
\begin{equation}\label{pressure:normal-strain}
 N_h(w)=-2\eps\frac{(1,\eps h_X)}{1+\eps^2h_X^2}\cdot \partial_X(w|_1).
\end{equation}
Then $\pi|_1=N_h(w)-\gamma\kappa_\eps(h)$, and
\begin{equation}\label{pressure:combined-work}
 \begin{split}
 \mathcal P_j+\mathcal S_j={}&
    \gamma\int_\TT \partial_X^j\kappa_\eps(h)(z_j)_2|_1
 -\sum_{a=1}^j\binom ja\int_\cS
                 \nabla_\eps \partial_X^{j-a}\pi\cdot \mathsf K_{h,a} z_j\\
 &+\sum_{a=1}^j\binom ja\int_\TT
                   \partial_X^{j-a}N_h(w)(\mathsf K_{h,a} z_j)_2|_1.
 \end{split}
\end{equation}
\end{proposition}
\begin{proof}
Multiply the strong equation by $C_\phi^{-1}$, apply $\partial_X^j$, and test
with $C_\phi z_j$. Its time term is
\[
 \int_\cS C_\phi z_{j,\tau}\cdot z_j
 =\tfrac12\frac d{d\tau}\int_\cS z_j^{\mathsf T}C_\phi z_j
       -\tfrac12\int_\cS z_j^{\mathsf T}(C_\phi)_\tau z_j.
\]
Its spatial term is
\[
 \int_\cS C_\phi \partial_X^j(C_\phi^{-1}\mathcal T_\phi)\cdot z_j
 =\sum_{a=0}^j\binom ja\int_\cS \partial_X^{j-a}\mathcal T_\phi\cdot \mathsf K_{h,a} z_j.
\]
Indeed $[C_\phi(\partial_X^aC_\phi^{-1})]^{\mathsf T}
=(\partial_X^aC_\phi^{-1})C_\phi$. Each $\mathsf K_{h,a} z_j$ has zero bottom trace.
Apply \eqref{pressure:green-derivative} to this test. The $a=b=0$
term is the positive viscous form. The other viscous terms are
\eqref{pressure:viscous-sum}. The pressure term with $a=0$
vanishes by $\operatorname{div}_\eps z_j=0$; the remaining two groups
are \eqref{pressure:pressure-sum} and \eqref{pressure:surface-sum}.
Combining these identities proves \eqref{pressure:inverse-energy}.
For the top formula, put $s=\eps h_X$, $t=(1,s)/\sqrt{1+s^2}$ and
$n=(-s,1)/\sqrt{1+s^2}$. Solenoidality gives
$n\cdot(\mathbb D_\phi w)|_1\,n=-2t\cdot\partial_{\rm tan}w$,
where $\partial_{\rm tan}w=(t\cdot\nabla_\phi w)|_1$.
Along the graph $\partial_{\rm tan}w=\eps\partial_X(w|_1)/\sqrt{1+s^2}$.
This proves
\eqref{pressure:normal-strain}. Finally
\[
 \int_\cS \partial_X^{j-a}\pi\operatorname{div}_\eps(\mathsf K_{h,a} z_j)
 =-\int_\cS\nabla_\eps \partial_X^{j-a}\pi\cdot \mathsf K_{h,a} z_j
   +\int_\TT \partial_X^{j-a}\pi(\mathsf K_{h,a} z_j)_2|_1.
\]
Insert the normal traction. The capillary boundary terms with $a\ge1$
cancel those in \eqref{pressure:surface-sum}, proving
\eqref{pressure:combined-work}.
\end{proof}

At order six the last two sums in \eqref{pressure:combined-work}
require at most five horizontal derivatives of the pressure gradient
and of the normal strain. The principal curvature term remains in the
surface energy estimate. For natural data the limit in
\eqref{realization:compactness}--\eqref{realization:actual-row}
uses $h-h_0\in L^2H^{15/2}$ and $v\in L^2V_X^6$.
In particular, $f_6=\partial_X^6(h-h_0)\in L^2H^{3/2}$,
so $\partial_X(a_\Sigma(h)\partial_X f_6)\in L^2H^{-1/2}$
pairs with $B\partial_X^6v\in L^2H^{1/2}$ at fixed $\eps$ as in
\eqref{static:scalar-vector}. The $H^7$ bound below is used for
the two remaining sums.

\begin{lemma}[The pressure work at order six]\label{pressure:work-bound}
Assume $h_0,h\ge c_0>0$, $J\ge c_0$ and
$\|h_0\|_{H^9}+\|h\|_{H^7}\le K$.
The last two sums in \eqref{pressure:combined-work} obey
\begin{align}
 \left|\sum_{a=1}^6\binom6a\int_\cS
      \nabla_\eps \partial_X^{6-a}\pi\cdot \mathsf K_{h,a} z_6\right|
 &\le C_K\|z_6\|_2\|\nabla_\eps\pi\|_{H_X^5},
                           \label{pressure:bulk-work-bound}\\
 \left|\sum_{a=1}^6\binom6a\int_\TT
      \partial_X^{6-a}N_h(w)(\mathsf K_{h,a} z_6)_2|_1\right|
 &\le C_K\eps\|z\|_{V_X^6}^2.
                           \label{pressure:top-work-bound}
\end{align}
\end{lemma}
\begin{proof}
Put $g=(J,G)$. The extension multipliers give
\begin{equation}\label{pressure:geometry-bounds}
 \begin{split}
 \|\partial_X^ag\|_\infty&\le C_K,\qquad 0\le a\le5,\\
 \|\partial_X^6g\|_{L_Y^\infty L_X^2}
       +\|\partial_X^6g|_1\|_2&\le C_K,\\
 \|\partial_X^a\nabla_\eps^m E_\eps(h-h_0)\|_{L_Y^\infty(0,3/4;L_X^2)}
       &\le C_m\|h-h_0\|_{H^7},\qquad a\le7,\quad m\le3.
 \end{split}
\end{equation}
For the first two lines use $|t_q'|\le C(1+q)$ and
$|q t_q|\le q$, followed by one horizontal embedding derivative in
the first line. For the last line, at $q\ge1$ every scaled derivative
is bounded by $C_m(1+q)^m e^{-q/4}$ on $Y\le3/4$, while the
$q\le1$ multipliers are bounded. Parseval and the $H^7$ norm prove
the assertion. The rational formulas for $C_\phi^{-1}$ and $J\ge c_0$
therefore give $\|\mathsf K_{h,a}\|_\infty\le C_K$ for $a\le5$ and
$\|\mathsf K_{h,6}\|_{L_Y^\infty L_X^2}\le C_K$.
For $a\le5$ use $L^2\cdot L^\infty\cdot L^2$ in the volume integral.
At $a=6$, first integrate in $X$, then in $Y$:
\[
 \int_0^1\|\mathsf K_{h,6}\|_{L_X^2}\|\nabla_\eps\pi\|_{L_X^\infty}
                         \|z_6\|_{L_X^2}\,dY
 \le C_K\|\nabla_\eps\pi\|_{L_Y^2H_X^1}\|z_6\|_2.
\]
This proves \eqref{pressure:bulk-work-bound} after summation.
For $1\le a\le5$, expand the product in
\eqref{pressure:normal-strain}. The only coefficient that may
carry six horizontal derivatives is $R_\phi|_1$ inside $w|_1$.
Its sixth derivative has an $L^2$ bound by
\eqref{pressure:geometry-bounds} and multiplies $z|_1$ in
$L^\infty$. Every other coefficient is bounded in $L^\infty$,
so
\[
 \|\partial_X^{6-a} N_h(w)\|_2
 \le C_K\eps\big(\|z|_1\|_\infty+\|z|_1\|_{H^6}\big).
\]
At $a=6$, use instead
$\|N_h(w)\|_\infty\le C_K\eps\|z|_1\|_{H^2}$ and
$\|\mathsf K_{h,6}|_1\|_2\le C_K$. The vertical trace gives
$\|z|_1\|_{H^6}\le C\|z\|_{V_X^6}$.
Combining the six boundary estimates proves
\eqref{pressure:top-work-bound}.
\end{proof}

\subsection{The pressure equation and recovery at the lower wall}
\label{pressure:recovery}

The wall datum for the pressure in \eqref{pressure:combined-work}
involves the bottom shear. Its trace estimate requires a bound for
the second normal derivative of velocity near the wall, which in turn
depends on the pressure gradient. The factor $\eps$ in the wall
pressure estimate offsets $\eps^{-1}$ in the localized Stokes
estimate. Using the same cutoff allows us to absorb the mixed term.
Throughout this subsection $C_K$ may depend on $c_0$ and, once chosen,
the wall cutoff $\chi=\chi^{\mathrm{wall}}$.

\begin{lemma}[The mixed pressure problem]\label{pressure:mixed}
Under the geometric assumptions of Lemma~\ref{pressure:work-bound},
a smooth solution of \eqref{pressure:strong} with
$f|_0=0$ satisfies
\begin{equation}\label{pressure:mixed-equation}
 \begin{cases}
 \operatorname{div}_\eps(C_\phi^{-1}\nabla_\eps\pi)
      =\operatorname{div}_\eps(C_\phi^{-1}f)&\text{in }\cS,\\
 \pi=N_h(w)-\gamma\kappa_\eps(h)&\text{on }Y=1,\\
 (C_\phi^{-1}\nabla_\eps\pi)_2
       =-\delta_X(J^{-2}P_Y)&\text{on }Y=0.
 \end{cases}
\end{equation}
Write the scalar Fourier multiplier as $b(q)=\sqrt{q\tanh q}$, and let $\pi[r]$ solve the homogeneous
volume equation with top value $r$ and zero bottom conormal derivative.
The following table defines the four summands of
$\pi=\pi_F+\pi_N+\pi_\kappa+\pi_B$. The last column specifies the
\emph{upward} component at the bottom.
\begin{equation}\label{s2:pressure-data}
\begin{array}{c|ccc}
 p &\operatorname{div}_\eps(C_\phi^{-1}\nabla_\eps p)
       & p|_1 &(C_\phi^{-1}\nabla_\eps p)_2|_0 \\ \hline
 \pi_F &\operatorname{div}_\eps(C_\phi^{-1}f)&0&0\\
 \pi_N &0&N_h(w)&0\\
 \pi_\kappa &0&-\gamma\kappa_\eps(h)&0\\
 \pi_B &0&0&-\delta_X[(J^{-2}P_Y)|_0]
\end{array}
\end{equation}
Thus $\pi_N=\pi[N_h(w)]$ and
$\pi_\kappa=\pi[-\gamma\kappa_\eps(h)]$. The volume and top
responses satisfy
\begin{align}
 \|\nabla_\eps\pi_F\|_{H_X^5}&\le C_K\|f\|_{H_X^5},
                           \label{pressure:body-estimate}\\
 \|\nabla_\eps\pi[r]\|_{H_X^5}
       &\le C_K\|b(\eps|\partial_X|)r\|_{H^5},
                           \label{pressure:top-estimate}\\
 b(q)&\asymp\min(q,\sqrt q),\qquad
 b(q)\le\min(q,\sqrt q)\quad(q\ge0).
                           \label{s2:pressure-multiplier}
\end{align}
The constants in \eqref{pressure:body-estimate}--\eqref{pressure:top-estimate}
depend only on $K,c_0$ and are uniform in $\eps$.
\end{lemma}
\begin{proof}
We derive the mixed problem by removing the acceleration in the
interior and using the normal momentum equation at the fixed wall.
The same weak estimate then treats both the volume response and the
correction to a flat pressure extension.

\emph{1. Divergence in the actual chart.}
Recall that
\[
 R_\phi=\begin{pmatrix}J^{-1}&0\\G/J&1\end{pmatrix},\qquad
 R_\phi^{-1}=\begin{pmatrix}J&0\\-G&1\end{pmatrix},\qquad
 G_Y=\delta_XJ .
\]
For a pulled-back Cartesian vector $U$ one has
\begin{align*}
 \operatorname{div}_\eps(R_\phi^{-1}U)
 &=\delta_X(JU_1)+\partial_Y(U_2-GU_1)\\
 &=J(D_1U_1+D_2U_2)+(\delta_X J-G_Y)U_1
 =J\operatorname{div}_\phi U .
\end{align*}
Only equality of the mixed derivatives of $\phi$ was used.
The pullbacks $D_1=\delta_X-(G/J)\partial_Y$ and $D_2=J^{-1}\partial_Y$
of the two Cartesian derivatives commute, as one also sees
from $[D_1,D_2]=(G_Y-\delta_XJ)J^{-2}\partial_Y=0$.
Thus the mixed derivatives in the complete stress combine as
\[
 \begin{aligned}
 (\operatorname{div}_\phi\mathbb D_\phi w)_1
 &=2D_1^2w_1+D_2^2w_1+D_2D_1w_2
   =\Delta_\phi w_1+D_1\operatorname{div}_\phi w,\\
 (\operatorname{div}_\phi\mathbb D_\phi w)_2
 &=D_1^2w_2+D_1D_2w_1+2D_2^2w_2
   =\Delta_\phi w_2+D_2\operatorname{div}_\phi w .
 \end{aligned}
\]
The last term on each line vanishes by incompressibility.
Since $C_\phi^{-1}JR_\phi^{\mathsf T}=R_\phi^{-1}$, the inverted
momentum equation reads
\[
 z_\tau-R_\phi^{-1}\Delta_\phi w+C_\phi^{-1}\nabla_\eps\pi
 =C_\phi^{-1} f.
\]
Its first two terms have zero scaled divergence. Indeed
$\partial_\tau\operatorname{div}_\eps z=0$ and
\[
 \operatorname{div}_\eps(R_\phi^{-1}\Delta_\phi w)
 =J\operatorname{div}_\phi\Delta_\phi w
 =J\Delta_\phi\operatorname{div}_\phi w=0 .
\]
This gives the volume equation, including the full source.

\emph{2. The two boundaries.}
At the top, normal traction and \eqref{pressure:normal-strain}
give the prescribed value. At the bottom we use
\[
 C_\phi^{-1}=\begin{pmatrix}J&-G\\-G&(1+G^2)/J\end{pmatrix},
 \qquad (C_\phi^{-1}\nabla_\eps\pi)_2=-G D_1\pi+D_2\pi .
\]
Flatness gives $G|_0=\delta_X(\phi|_0)=0$, hence the conormal
component there equals $D_2\pi|_0=J^{-1}\pi_Y|_0$.
In \eqref{pressure:actual-force}, $z,P,Q$ vanish at the wall
by no slip and $q=E_\eps Bv$ vanishes there by \eqref{s2:extension}.
In particular
\[
 (JDR_\phi[q]z)|_0=0,\qquad (P w_X)|_0=0,\qquad ((Q-q)w_Y)|_0=0.
\]
This proves $f|_0=0$ for the actual flow, even when the wall shear
is nonzero.

Multiplication of \eqref{pressure:strong} by
$(JR_\phi^{\mathsf T})^{-1}$ gives
\[
 R_\phi z_\tau-\Delta_\phi w+\nabla_\phi\pi
             =(JR_\phi^{\mathsf T})^{-1}f .
\]
Here $z_\tau|_0=0$ because $z|_0=0$ at all times, and
$D_1^2w_2|_0=\delta_X^2(w_2|_0)=0$. The second component and then
incompressibility give
\begin{equation}\label{s2:wall-momentum}
 \begin{aligned}
 (C_\phi^{-1}\nabla_\eps\pi)_2|_0
 &=D_2\pi|_0=\Delta_\phi w_2|_0=D_2^2 w_2|_0\\
 &=-D_2D_1w_1|_0=-D_1D_2w_1|_0
   =-\delta_X[(J^{-2}P_Y)|_0].
 \end{aligned}
\end{equation}
In the last line $D_2 w_1=J^{-2}P_Y-J^{-3}J_YP$ and $P|_0=0$.
Thus $\pi_Y|_0=\eps(2J^{-2}J_X P_Y-J^{-1}P_{XY})|_0$.
We retain the tangential derivative of the product for the trace estimate.

For any $\zeta\in H^1(\cS)$ vanishing at the top, the four weak
problems in \eqref{s2:pressure-data} have common left side
$\int_\cS C_\phi^{-1}\nabla_\eps p\cdot\nabla_\eps\zeta$.
Their respective right sides are
\[
 \int_\cS C_\phi^{-1}f\cdot\nabla_\eps\zeta,\qquad
 0,\qquad 0,\qquad
 \langle\delta_X[(J^{-2}P_Y)|_0],\zeta|_0\rangle .
\]
The first identity uses $(C_\phi^{-1}f)_2|_0=0$ in the
integration by parts. The last sign comes from the outward normal $-e_2$.
After lifting the top values, vertical Poincar\'e and uniform ellipticity
give existence and uniqueness by the coercive form theorem. Summing the
four problems therefore recovers $\pi$, including its constant.
The Dirichlet condition fixes that constant without a compatibility
condition on the bottom flux.

\emph{3. A common estimate for zero top data.}
Let $p|_1=0$ and suppose
\begin{equation}\label{s2:common-pressure}
 \int_\cS C_\phi^{-1}\nabla_\eps p\cdot\nabla_\eps\zeta
 =\int_\cS C_\phi^{-1}F\cdot\nabla_\eps\zeta
     +\langle d,\zeta|_0\rangle .
\end{equation}
For a general $L^2$ force $F$, the weak formulation in
\eqref{s2:general-force} treats the conormal component of
$C_\phi^{-1}(\nabla_\eps\pi-F)$ without taking a separate boundary
trace of $F$. For each mode, set
$\lambda_k=(1+\eps^2k^2)^{1/2}$. Then
\[
 \lambda_k|\widehat\zeta(k,0)|^2
 \le 2\lambda_k\|\widehat\zeta(k)\|_{L_Y^2}
                \|\partial_Y\widehat\zeta(k)\|_{L_Y^2}
 \le\lambda_k^2\|\widehat\zeta(k)\|_{L_Y^2}^2
                 +\|\partial_Y\widehat\zeta(k)\|_{L_Y^2}^2 .
\]
Summation and $\|\zeta\|_2\le C\|\zeta_Y\|_2$ give
\begin{equation}\label{s2:zero-top-trace}
 \|\zeta|_0\|_{H_\eps^{1/2}}\le C\|\nabla_\eps\zeta\|_2
 \qquad(\zeta|_1=0).
\end{equation}
First replace $\zeta$ by $(-1)^j\partial_X^j\zeta$, $0\le j\le5$,
and integrate horizontally by parts. This differentiates the conormal
condition together with the interior equation, giving
\begin{equation}\label{pressure:elliptic-test}
 \begin{aligned}
 &\int_\cS C_\phi^{-1}\nabla_\eps\partial_X^jp\cdot\nabla_\eps\zeta\\
 &=\int_\cS\partial_X^j(C_\phi^{-1}F)\cdot\nabla_\eps\zeta
     +\langle\partial_X^jd,\zeta|_0\rangle\\
 &\quad-\sum_{a=1}^j\binom ja\int_\cS
  (\partial_X^a C_\phi^{-1})\nabla_\eps\partial_X^{j-a}p
                        \cdot\nabla_\eps\zeta .
 \end{aligned}
\end{equation}
Now take $\zeta=\partial_X^jp$ and write
$M_j=\|\nabla_\eps\partial_X^j p\|_2$. By
\eqref{pressure:geometry-bounds}, the first five horizontal
derivatives of $C_\phi^{-1}$ are bounded in $L^\infty$. Its determinant
is one and its trace is uniformly bounded. Hence
\[
 \begin{aligned}
 c_K M_j^2
 &\le M_j\sum_{a=0}^j\binom ja\|\partial_X^a C_\phi^{-1}\|_\infty
                                  \|\partial_X^{j-a}F\|_2
       + C M_j\|\partial_X^j d\|_{H_\eps^{-1/2}}\\
 &\quad+M_j\sum_{a=1}^j\binom ja
         \|\partial_X^a C_\phi^{-1}\|_\infty M_{j-a}\\
 &\le \tfrac12c_KM_j^2+
       C_K\left(\|F\|_{H_X^j}^2+
         \|\partial_X^j d\|_{H_\eps^{-1/2}}^2+\sum_{a<j}M_a^2\right).
 \end{aligned}
\]
At $j=0$ the test is $p$ itself and the sum over $a<j$ is
empty, giving $M_0\le C_K(\|F\|_2+\|d\|_{H_\eps^{-1/2}})$.
At each higher order the coefficient commutator contains only
$M_0,\ldots,M_{j-1}$. Induction therefore gives, for $0\le j\le5$,
\begin{equation}\label{s2:common-estimate}
 \|\nabla_\eps p\|_{H_X^j}\le C_K\left(
 \|F\|_{H_X^j}+\sum_{i=0}^j\|\partial_X^i d\|_{H_\eps^{-1/2}}\right).
\end{equation}
The same proof with periodic difference quotients justifies the tests
for weak solutions. Taking $(F,d)=(f,0)$ proves
\eqref{pressure:body-estimate}.

\emph{4. The top response.}
We match the top trace while imposing the homogeneous bottom condition
in the flat strip. Thus $(\eps^2\partial_X^2+\partial_Y^2)Lr=0$,
$Lr|_1=r$ and $\partial_YLr|_0=0$. For $q=\eps|k|$ write
$\widehat{Lr}(k,Y)=\ell_q(Y)\widehat r(k)$. The scalar problem
\[
 \ell_q''=q^2\ell_q,\qquad \ell_q(1)=1,\qquad \ell_q'(0)=0
\]
gives $\ell_q(Y)=\cosh(qY)/\cosh q$, including $\ell_0=1$.
The bottom Neumann condition gives the identity
$\int_0^1(q^2\ell_q^2+|\ell_q'|^2)\dd Y
=[\ell_q\ell_q']_0^1=q\tanh q$.
Parseval and commutation with $\partial_X$ now yield
\begin{equation}\label{s2:top-energy}
 \begin{aligned}
 \|\nabla_\eps Lr\|_2^2
 &=\sum_k b(\eps|k|)^2|\widehat r(k)|^2,\\
 \|\nabla_\eps Lr\|_{H_X^5}^2
 &=\sum_k\left(\sum_{j=0}^5|k|^{2j}\right)b(\eps|k|)^2|\widehat r(k)|^2
 \asymp\|b(\eps|\partial_X|)r\|_{H^5}^2 .
 \end{aligned}
\end{equation}
Here $\sum_{j=0}^5|k|^{2j}\asymp(1+k^2)^5$.

The actual response requires a correction $q_r=\pi[r]-Lr$.
Since $G|_0=0$, the bottom flux of the lift is
$(C_\phi^{-1}\nabla_\eps Lr)_2|_0=(J^{-1}\partial_Y Lr)|_0=0$.
Thus
\begin{equation}\label{s2:pressure-correction}
 \begin{cases}
 \operatorname{div}_\eps(C_\phi^{-1}\nabla_\eps q_r)
 =-\operatorname{div}_\eps(C_\phi^{-1}\nabla_\eps Lr)&\text{in }\cS,\\
 q_r=0&\text{on }Y=1,\\
 (C_\phi^{-1}\nabla_\eps q_r)_2=0&\text{on }Y=0 .
 \end{cases}
\end{equation}
Subtracting the lift in the weak equation gives
\[
 \int_\cS C_\phi^{-1}\nabla_\eps q_r\cdot\nabla_\eps\zeta
 =-\int_\cS C_\phi^{-1}\nabla_\eps Lr\cdot\nabla_\eps\zeta .
\]
Using \eqref{s2:common-estimate} with $F=-\nabla_\eps Lr$ and
$d=0$ gives $\|\nabla_\eps q_r\|_{H_X^5}\le
C_K\|\nabla_\eps Lr\|_{H_X^5}$. Hence
\[
 \|\nabla_\eps\pi[r]\|_{H_X^5}
 \le\|\nabla_\eps Lr\|_{H_X^5}+\|\nabla_\eps q_r\|_{H_X^5}
 \le C_K\|b(\eps|\partial_X|)r\|_{H^5}.
\]
Only the gradient of the lift enters this bound. Since
$\tanh q\asymp\min(q,1)$ and $\tanh q\le\min(q,1)$, the correction
preserves the low-frequency factor $\eps|k|$. For constant $r$,
$\ell_0=1$, so the correction has zero gradient and zero top value,
and hence vanishes.
\end{proof}

\begin{lemma}[Pressure induced by the bottom shear]\label{pressure:observation}
Fix a smooth $0\le\chi(Y)=\chi^{\mathrm{wall}}(Y)\le1$ independent of the parameters,
equal to one near zero and zero for $Y\ge1/2$. Under the assumptions of Lemma~\ref{pressure:mixed}, set
\[
 \begin{aligned}
 V_6&=\|z\|_{V_X^6}, & Y_6&=\|\chi z_{YY}\|_{H_X^6},\\
 G_5&=\|\nabla_\eps\pi\|_{H_X^5},&
 R_5&=\|\nabla_\eps(\pi_F+\pi_N+\pi_\kappa)\|_{H_X^5}.
 \end{aligned}
\]
Then
\begin{align}
 \|\nabla_\eps\pi_B\|_{H_X^5}
 &\le C_K\eps\{V_6^{1/2}Y_6^{1/2}+V_6\},
                                      \label{s2:wall-response}\\
 G_5&\le C_K\eps\{V_6^{1/2}Y_6^{1/2}+V_6\}+R_5 .
                                      \label{pressure:observation-eq}
\end{align}
On $0<\tau<t$ this yields
\begin{equation}\label{pressure:time-observation}
 \|G_5\|_{L^1}
 \le C_K\eps\left\{t^{1/4}\|V_6\|_{L^2}^{1/2}
                \|\sqrt\tau Y_6\|_{L^2}^{1/2}
                       +t^{1/2}\|V_6\|_{L^2}\right\}
       +\|R_5\|_{L^1}.
\end{equation}
For a special case, consider only the momentum and divergence
equations of \eqref{pressure:strong} in the fixed chart $\phi=Yh_0$,
with no slip at the bottom and homogeneous complete traction in
place of the capillary condition. No kinematic equation is imposed.
Assume $\operatorname{div}_\eps(C_\phi^{-1}f)=0$ and
$(C_\phi^{-1}f)_2|_0=0$. Then $\pi=\pi_B+\pi_N$ and
\begin{equation}\label{s2:frozen-normal}
 \|\nabla_\eps\pi_N\|_{H_X^5}\le C_K\eps V_6.
\end{equation}
Hence \eqref{pressure:observation-eq} and
\eqref{pressure:time-observation} hold without a separate remainder.
One may then also replace $Y_6$ by the full norm
$\|z_{YY}\|_{H_X^6}$. Constants here may depend on the fixed $\chi$.
\end{lemma}
\begin{proof}
By \eqref{s2:pressure-data} the wall pressure has zero
interior source, zero top value and upward bottom conormal $-d$,
where $d=\delta_X[(J^{-2}P_Y)|_0]$. Hence
\[
 \int_\cS C_\phi^{-1}\nabla_\eps\pi_B\cdot\nabla_\eps\zeta
 =\langle d,\zeta|_0\rangle,\qquad\zeta|_1=0 .
\]
For $F=0$, the differentiated weak equation
\eqref{pressure:elliptic-test} and \eqref{s2:zero-top-trace}
give
\begin{equation}\label{s2:wall-recurrence}
 \|\nabla_\eps\partial_X^j\pi_B\|_2\le C_K
 \left(\|\partial_X^j d\|_{H_\eps^{-1/2}}
       +\sum_{a=0}^{j-1}\|\nabla_\eps\partial_X^a\pi_B\|_2\right),
 \quad 0\le j\le5 .
\end{equation}
To keep the factor $\eps$ in $d$ we need six bounded derivatives of
the coefficient at the bottom. The extension in \eqref{s2:extension}
gives
\begin{equation}\label{s2:wall-symbol}
 \widehat{J|_0}(k)=\widehat h_0(k)
   +\frac{q}{\sinh q}\widehat{(h-h_0)}(k),\qquad q=\eps|k|.
\end{equation}
The ratio is one at zero and at most one elsewhere.
Thus with $\xi=h-h_0$ and $0\le a\le6$,
\[
 \|\partial_X^a((J-h_0)|_0)\|_\infty
 \le\sum_k(1+k^2)^{a/2}|\widehat\xi(k)|
 \le C\|\xi\|_{H^{a+1}}\le C_K.
\]
At the top $q\coth q$ grows linearly at high frequency, which costs
one derivative in this argument. At the wall, $J\ge c_0$ and the
chain rule give
$\sum_{a=0}^6\|\partial_X^a(J^{-2}|_0)\|_\infty\le C_K$,
without using surface dissipation.

Since $\|g\|_{H_\eps^{-1/2}}^2=\sum_k\lambda_k^{-1}|\widehat g(k)|^2
\le\|g\|_2^2$ for $\lambda_k=(1+\eps^2k^2)^{1/2}$, we have
$\|\partial_X^jd\|_{H_\eps^{-1/2}}
\le\eps\|\partial_X^{j+1}[(J^{-2}P_Y)|_0]\|_2$.
Iteration of \eqref{s2:wall-recurrence} and the product rule give
\begin{equation}\label{s2:wall-product}
 \begin{aligned}
 \|\nabla_\eps\pi_B\|_{H_X^5}
 &\le C_K\sum_{j=0}^5\|\partial_X^j d\|_{H_\eps^{-1/2}}\\
 &\le C_K\eps\sum_{j=0}^5\sum_{a=0}^{j+1}\binom{j+1}a
 \|\partial_X^a(J^{-2}|_0)\|_\infty
 \|\partial_X^{j+1-a}(P_Y|_0)\|_2\\
 &\le C_K\eps\|P_Y|_0\|_{H^6}.
 \end{aligned}
\end{equation}
For $v_j=\partial_X^jz_Y$, integration of the derivative of
$|\chi v_j|^2$ gives
\begin{equation}\label{s2:wall-trace}
 \begin{aligned}
 \|v_j|_0\|_2^2
 &=-2\int_\cS\chi\chi'|v_j|^2-2\int_\cS\chi^2v_j\cdot\partial_Yv_j\\
 &\le C_\chi\|v_j\|_2^2+2\|v_j\|_2\|\chi\partial_Yv_j\|_2.
 \end{aligned}
\end{equation}
Summing over $0\le j\le6$ and using Cauchy--Schwarz gives
\[
 \|z_Y|_0\|_{H^6}^2
 \le C_\chi\left(\|z_Y\|_{H_X^6}^2+
                \|z_Y\|_{H_X^6}\|\chi z_{YY}\|_{H_X^6}\right)
 \le C_\chi(V_6^2+V_6Y_6).
\]
Thus the cutoff derivative costs only $V_6$, and the second normal
derivative occurs with the original cutoff. The component $P_Y$
satisfies the same trace bound. Combining with
\eqref{s2:wall-product} proves \eqref{s2:wall-response} and
\[
 G_5\le\|\nabla_\eps\pi_B\|_{H_X^5}+R_5
 \le C_K\eps\|P_Y|_0\|_{H^6}+R_5
 \le C_K\eps(V_6+\sqrt{V_6Y_6})+R_5 .
\]

The weight in \eqref{pressure:time-observation} matches the $L^2$
bound for $\sqrt\tau\,Y_6$ from the localized acceleration estimate
in Lemma~\ref{entry:wall-test}. H\"older's inequality with exponents $4,4,2$ gives
\[
 \begin{aligned}
 \int_0^t V_6^{1/2}Y_6^{1/2}\dd\tau
 &=\int_0^t V_6^{1/2}(\sqrt\tau Y_6)^{1/2}\tau^{-1/4}\dd\tau\\
 &\le \|V_6\|_{L^2}^{1/2}\|\sqrt\tau Y_6\|_{L^2}^{1/2}
       \left(\int_0^t\tau^{-1/2}\dd\tau\right)^{1/2}.
 \end{aligned}
\]
The last factor is $\sqrt2\,t^{1/4}$. The linear term integrates
to at most $t^{1/2}\|V_6\|_{L^2}$, proving
\eqref{pressure:time-observation}.

In the fixed-chart case the source and flux assumptions eliminate
the volume pressure, and the traction is homogeneous.
The normal strain still
produces a pressure $\pi_N$. By \eqref{pressure:normal-strain},
with $s=\eps\partial_Xh_0$, its datum
is $-2\eps(1,s)\cdot\partial_X(w|_1)/(1+s^2)$.
Use \eqref{pressure:top-estimate}, $b(\eps|k|)^2\le\lambda_k$
and the scaled trace bound
\eqref{s2:scaled-traces}. The fixed $H^9$ bound supplies $H^2$
multipliers for the first five derivatives of $(1,s)/(1+s^2)$
and the first six of $R_\phi|_1$. Thus
\[
 \begin{aligned}
 \|\nabla_\eps\pi_N\|_{H_X^5}
 &\le C_K\sum_{j=0}^5\|\partial_X^j N_{h_0}(w)\|_{H_\eps^{1/2}}\\
 &\le C_K\eps\sum_{j=0}^6\|\partial_X^j z|_1\|_{H_\eps^{1/2}}
 \le C_K\eps V_6 .
 \end{aligned}
\]
This absorbs the top response into the linear term. A nonzero
capillary load must still be estimated separately.

\end{proof}

\begin{corollary}[Pressure estimates relative to a prescribed surface]
\label{pressure:reference-geometry}
Let $h_0,b\ge c_0$, $\|h_0\|_{H^9}+\|b\|_{H^9}\le K$ and
$\psi=Yh_0+E_\eps(b-h_0)$ satisfy $\psi_Y\ge c_0$.
For $h=b+\eta$, $\|\eta\|_{H^7}\le e_0(K,c_0)$, the geometric
assumptions of Lemmas~\ref{pressure:work-bound}--\ref{pressure:observation}
hold in $\phi=\psi+E_\eps\eta$ with lower bound $c_0/2$ and norm
bound $K+1$. All other hypotheses of the respective statements are
retained.
\end{corollary}
\begin{proof}
The reference map obeys
\[
 \sum_{a=0}^5\|\partial_X^a(\psi_Y,\delta_X\psi)\|_\infty
 +\|\partial_X^6(\psi_Y,\delta_X\psi)\|_{L_Y^\infty L_X^2}
 \le C_K.
\]
On $Y\le3/4$, its scaled derivatives through $\partial_X^6\nabla_\eps^3\psi$
are bounded by $C_K$ in $L^\infty$ except for the possible ninth
anchor derivative, bounded in $L_Y^\infty L_X^2$.
These assertions follow by applying \eqref{pressure:geometry-bounds}
to $b-h_0$ and differentiating the fixed term $Yh_0$.
Since $|t_q'|\le1+q$, Fourier summation gives
\[
 \|\partial_Y E_\eps\eta\|_\infty
 \le\sum_k(1+\eps|k|)|\widehat\eta(k)|
 \le C\|\eta\|_{H^2}.
\]
Choose $e_0\le1$ so that $J=\psi_Y+\partial_YE_\eps\eta\ge c_0/2$ and
$h\ge c_0/2$. Finally
$\|h_0\|_{H^9}+\|h\|_{H^7}\le K+e_0$, giving the required bounds.
\end{proof}

Two spatial estimates will be needed. For the undifferentiated
velocity we can use the complete traction at the free surface.
At the highest horizontal order we need the second normal derivative
only near the wall, where the extension has stronger bounds. We use
the same chart for both estimates.

\begin{proposition}[Uniform scaled Stokes recovery in the actual chart]
\label{pressure:general-base}
For scalar or vector fields on $\cS$ use the scaled norms
\[
 \|u\|_{H_\eps^k}^2
   =\sum_{a+b\le k}\|\delta_X^a\partial_Y^b u\|_2^2 .
\]
Suppose
\[
 h_0,h\ge c_0>0,\qquad
 \|h_0\|_{H^9}+\|h\|_{H^7}\le K,\qquad
 \phi=Yh_0+E_\eps(h-h_0),\quad J=\phi_Y\ge c_0.
\]
Let $f\in L^2(\cS)^2$ and $g\in H^{1/2}_\eps(\mathbb T)^2$.
The complete-traction problem
\begin{equation}\label{pressure:general-base-problem}
 \begin{cases}
 -JR_\phi^{\mathsf T}\Delta_\phi(R_\phi z)+\nabla_\eps\pi=f,
       \quad\operatorname{div}_\eps z=0&\text{in }\cS,\\
 (\pi I-\mathbb D_\phi(R_\phi z))n_h=g&\text{on }Y=1,\\
 z=0&\text{on }Y=0
 \end{cases}
\end{equation}
has a unique weak solution, whose pressure constant is fixed by the
complete traction, and
\begin{equation}\label{pressure:general-base-estimate}
 \|z\|_{H^2_\eps}+\|\pi\|_{H^1_\eps}
       \le C_{c_0,K}(\|f\|_2+\|g\|_{H^{1/2}_\eps}).
\end{equation}
The constant is uniform for $0<\eps\le\eps_0(c_0,K)$.
The same conclusion holds for $h=b+\eta$ and
$\phi=\psi+E_\eps\eta$, where
$\psi=Yh_0+E_\eps(b-h_0)$, $\psi_Y\ge c_0$,
$h_0,b\ge c_0$, $\|h_0\|_{H^9}+\|b\|_{H^9}\le K$ and
$\|\eta\|_{H^7}\le e_0(c_0,K)$.
In particular $\phi=Yh_0$ is covered by taking $h=h_0$.
\end{proposition}
\begin{proof}
We give the proof in Appendix~\ref{appendix:scaled-stokes}.
For zero traction, one scaled horizontal differentiation controls
all second derivatives except $z_{YY}$. The wall trace in the mixed
pressure problem costs an arbitrarily small multiple of $\|z_{YY}\|_2$,
so the normal part of the momentum equation recovers this derivative.
A divergence-free lift supplies the general traction.
\end{proof}

\begin{proposition}[Localized estimates for second normal derivatives]
\label{pressure:local-graph}
Let $\phi=Yh_0+E_\eps\xi$, $h_0\ge c_0>0$,
$\|h_0\|_{H^9}\le K$ and $\|\xi\|_{H^7}\le e_0(K,c_0)$.
Use the fixed $\chi$ of Lemma~\ref{pressure:observation}.
Suppose that the smooth fields $z,\pi$ satisfy
\[
 C_\phi z_\tau-JR_\phi^{\mathsf T}\Delta_\phi(R_\phi z)
       +\nabla_\eps\pi=f,\qquad
 \operatorname{div}_\eps z=0,\qquad z|_0=0 .
\]
No top condition or bottom trace of $f$ is needed. At each time,
\begin{equation}\label{pressure:local-graph-eq}
 \begin{aligned}
 \|\chi z_{YY}\|_{H_X^6}
 &\le C_{K,c_0,\chi}\bigg(\sum_{j=0}^6
              \|\chi\partial_X^j z_\tau\|_2+\|\chi f\|_{H_X^6}\\
 &\hspace{38mm}+\|z\|_{V_X^6}
       +\eps^{-1}\|\nabla_\eps\pi\|_{H_X^5}\bigg).
 \end{aligned}
\end{equation}
Each acceleration term on the right carries the same cutoff $\chi$
as $z_{YY}$ on the left. The finite regularity needed near the wall
is specified in \eqref{A:local-strip}. The same estimate
holds for $\phi=\psi+E_\eps\xi$ with the same bound on $\xi$, where
$\psi=Yh_*+E_\eps(b-h_*)$, $h_*,b\ge c_0$, $\psi_Y\ge c_0$,
and $\|h_*\|_{H^9}+\|b\|_{H^9}\le K$.
\end{proposition}
\begin{proof}
Appendix~\ref{appendix:local-graph} tests the full momentum
and pressure equations with $\chi^2$ and then recovers the second
normal derivative. At horizontal order $j$ the cutoff derivative
pairs with $\partial_X^j\pi-d_j$, with no further pressure derivative.
Here $d_0=\overline\pi$ is the spatial mean and $d_j=0$ for $j\ge1$.
These constants are subtracted only in the test. The term costs at most
$C_\chi\eps^{-1}\|\nabla_\eps\pi\|_{H_X^5}$ for every $j\le6$.
The other terms with two normal derivatives have lower horizontal
order and are controlled by induction.
\end{proof}

\begin{corollary}[Pointwise absorption of the wall-pressure term]
\label{pressure:wall-absorption}
Under the preceding hypotheses, set
$A_6=\sum_{j=0}^6\|\chi\partial_X^j z_\tau\|_2$ and
$Q_6=\|\chi f\|_{H_X^6}$. Whenever
\eqref{pressure:observation-eq} holds, in particular for the actual
flow with $R_5$ as in Lemma~\ref{pressure:observation}, we have
\begin{equation}\label{pressure:wall-absorbed}
 Y_6\le C_{K,c_0,\chi}(A_6+V_6+Q_6+\eps^{-1}R_5).
\end{equation}
The same implication holds with any nonnegative upper bound for
the contribution of the other pressure components in place of $R_5$.
\end{corollary}
\begin{proof}
Inserting \eqref{pressure:observation-eq} into
\eqref{pressure:local-graph-eq} cancels the factor $\eps^{-1}$
on the wall term. Thus for some $C=C(K,c_0,\chi)$,
\[
 \begin{aligned}
 Y_6&\le C\big(A_6+Q_6+V_6+\eps^{-1}R_5+\sqrt{V_6Y_6}\big),\\
 C\sqrt{V_6Y_6}&\le\tfrac12Y_6+\tfrac12C^2V_6 .
 \end{aligned}
\]
Subtracting $Y_6/2$ proves \eqref{pressure:wall-absorbed}.
\end{proof}

\subsection{Fixed-parameter strong estimates and the local strong solution}\label{s2:local-input}

The uniform estimates in Section~\ref{pressure:recovery} control
the long-wave dynamics. For continuation in Section~\ref{s6:section}
we also need ordinary Sobolev estimates at fixed $\eps>0$ with
constants that may depend on $\eps$.
For a similar full-traction Stokes estimate see Guo--Tice
\cite[Lemma~3.6]{GuoTiceLocal}. We prove the height-chart estimate
used here in Appendix~\ref{a2:stokes-proof}.

\begin{proposition}[Full-traction Stokes recovery]\label{s2:traction-recovery}
Fix $\eps>0$, an anchored chart with $J\ge c_0>0$, and
$\|h\|_{H^7}+\|h_0\|_{H^9}\le K$. Consider
\begin{equation}\label{s2:strong-traction-problem}
 \begin{cases}
 -\Delta_\phi w+\nabla_\phi p=F,\quad
       \operatorname{div}_\phi w=g_0&\text{in }\cS,\\
 (pI-\mathbb D_\phi w)(-\eps h_X,1)=t&\text{on }Y=1,\\
 w=0&\text{on }Y=0.
 \end{cases}
\end{equation}
For $k=2,3$, put
\[
 X_k=\norm w_{H^k}+\norm p_{H^{k-1}},\qquad
 \mathcal F_k=\norm F_{H^{k-2}}+\norm{g_0}_{H^{k-1}}
                                  +\norm t_{H^{k-3/2}}.
\]
There is a unique weak solution for $\mathcal F_2<\infty$ and
\begin{equation}\label{s2:traction-estimate}
 X_k\le C_{\eps,c_0,K}\mathcal F_k,\qquad k=2,3.
\end{equation}
The normal in \eqref{s2:strong-traction-problem} is unnormalized.
The complete traction fixes the pressure constant; neither $p$ nor
$g_0$ is required to have zero mean. In the height chart $\phi=Yh$,
the corresponding estimates through order nine, with a low $H^5$
graph bound and a separately displayed high coefficient factor,
are given in Proposition~\ref{pc:stokes-low}.
\end{proposition}
\begin{proof}
Appendix~\ref{a2:stokes-proof} proves the height-chart estimate first
from the full weak stress equation. The spatial coordinate change
$y=\phi(X,Y)/h(X)$ is a positive diffeomorphism from the anchored
strip to the height chart. Under the stated bounds, it and its inverse
have bounded spatial composition operators through order three.
For velocity and pressure the transformed fields are Cartesian
pullbacks; the chain rule transforms $\Delta_\phi$, $\nabla_\phi$
and $\operatorname{div}_\phi$ into their height-chart counterparts.
The top and bottom coordinates are unchanged. Thus the complete
traction $t$ is the same top field. Applying
\eqref{pc:stokes-low-est} at $k=2,3$ and composing back proves
\eqref{s2:traction-estimate}. This comparison is purely spatial. The initial time
derivatives in Definition~\ref{local:compatibility} are taken in
the height chart.
\end{proof}

\begin{definition}[Compatibility for the local strong solution]
\label{local:compatibility}
Fix $\eps>0$ and write the Cartesian velocity in the height chart $Yh$
as $w$ and its Piola flux as $\mathcal U$, so
$w=R_{Yh}z_{\mathcal U}$. We use the slow normalization
\eqref{s2:physical-velocity}, so $h_T=B\mathcal U$; the pressure is
$p=(\eps/\alpha)p^{\rm phys}\circ F_{Yh}$.
For $h_0\in H^9$ and $w_0\in H^8$, define all initial time derivatives
in the same slow time $T$:
\begin{equation}\label{local:jet-definition}
 \mathcal U_j^0=(\partial_T^j\mathcal U)|_{T=0},\qquad
 p_j^0=(\partial_T^jp)|_{T=0},\qquad h_j^0=(\partial_T^jh)|_{T=0}.
\end{equation}
These derivatives are determined recursively from
momentum, divergence, kinematics and complete traction. At each step
the mixed pressure equation fixes the next pressure, including its
constant. Compatibility through order three means that the resulting
bottom velocity traces and complete top stress identities hold for
$0\le j\le3$. The required jets lie in
\begin{equation}\label{local:jet-spaces}
 \begin{aligned}
 \mathcal U_j^0&\in H^{8-2j},&&0\le j\le4,\\
 p_j^0&\in H^{7-2j},&&0\le j\le3,\\
 h_j^0&\in H^{19/2-2j},&&1\le j\le4,\qquad
 h_5^0=B\mathcal U_4^0\in H^{-1/2}.
 \end{aligned}
\end{equation}
The unit tangent and unit normal in this height chart are
\[
 t_h=\frac{(1,\eps h_X)}{\sqrt{1+\eps^2h_X^2}},\qquad
 n_h=\frac{(-\eps h_X,1)}{\sqrt{1+\eps^2h_X^2}}.
\]
For example, writing $\mathcal S=pI-\mathbb D_{Yh}w$, the actual
tangential condition for $0\le j\le3$ is
\begin{equation}\label{a2:compatibility-sum}
 \begin{aligned}
 0&=\left.\partial_T^j(t_h\cdot\mathcal S n_h)\right|_{T=0}\\
  &=\left.\left\{t_h\cdot\partial_T^j\mathcal S n_h
    +\sum_{\substack{a+b+c=j\\b<j}}
       \frac{j!}{a!b!c!}(\partial_T^at_h)\cdot
              (\partial_T^b\mathcal S)(\partial_T^cn_h)\right\}\right|_{T=0}.
 \end{aligned}
\end{equation}
The time derivatives of the strain coefficients are included in
$\partial_T^j\mathcal S$. Appendix~\ref{a2:local-match} gives the product rule
and explains the reduction to the present problem.
\end{definition}

\begin{proposition}[Fixed-parameter pure-capillary local solution]
\label{s6:local-theorem}\label{a2:local-input}\label{s2:local-ranges}
Fix $\eps>0$, positive initial thickness $h_0\in H^9$, and
$w_0\in H^8$ satisfying Definition~\ref{local:compatibility}.
There is $T_*>0$ and a unique local strong solution of the pure-capillary
problem. On $[0,T_*]$, with $r=8$ and $q=4$, it has
\begin{align}\label{s6:local-class}
 w&\in CH^r\cap L^2H^{r+1},\qquad \mathcal U\in CH^r,\notag\\
 \partial_T^j\mathcal U&\in CH^{r-2j}\cap L^2H^{r-2j+1},&&1\le j\le q,\notag\\
 \partial_T^jp&\in CH^{r-2j-1}\cap L^2H^{r-2j},&&0\le j<q,\notag\\
 h&\in CH^{r+1}\cap L^2H^{r+3/2},\\
 \partial_T^jh&\in CH^{r-2j+3/2}\cap L^2H^{r-2j+5/2},&&1\le j\le q,\notag\\
 \partial_T^{q+1}h&\in CH^{-1/2}\cap L^2H^{1/2}.\notag
\end{align}
The local time and bounds may depend on the finite high initial norms.
No smallness of these norms is assumed. Every strong endpoint in this
class with positive thickness supplies data for the same local result.
\end{proposition}
For local existence and uniqueness, we follow the argument for
viscous free-surface liquid crystal flows in the author's
thesis~\cite{AuthorThesis}, with suitable adjustments to the regularity
assumptions. We take the director to be constant, set $g=0$, and work
with initial velocity in $H^8$ and initial height in $H^9$. The proof in
Appendix~\ref{a2:local-match} derives the strong time traces in
\eqref{s6:local-class} from the corresponding spatial bounds.

The uniform estimates in Sections~\ref{s4:section} and \ref{s5:section}
are first applied on intervals of these compatible strong solutions.
Section~\ref{s6:section} then proves their continuation and constructs
the solution for the natural data by compatible approximation.

\clearpage\section{Global Thin-Film Profiles and a Corrected Reference}\label{s3:section}

A film with a deep trough can have too much slope energy for the usual
mean-zero estimate to ensure positive thickness. A second dissipated
quantity measures the depth of the trough. We combine the two quantities
in an inequality that uses the prescribed mass and applies, in particular,
to the whole cosine family of relative amplitude at most $9/10$.
We then correct the flux and velocity of the resulting global film.
The correction enforces exact kinematics and reduces the momentum and
traction errors to the orders needed for the Navier--Stokes comparison.

\subsection{Mass, slope energy and entropy}\label{s3:film}
Throughout this section, spatial integrals on $\TT=\RR/(2\pi\mathbb Z)$ use
$\av f=(2\pi)^{-1}\int_0^{2\pi} f(X)\dd X$, and
$\norm f_{H^r}^2=\sum_k(1+k^2)^r|\widehat f(k)|^2$. Strip integrals use the
same horizontal normalization and ordinary integration in $Y$. Write
$\bar h=\av{h_0}>0$. The equation in slow time is
\begin{equation}\label{s3:film-eq}
 H_T+\partial_Xq_0[H]=0,\qquad
 q_0[H]=\tfrac13H^3H_{XXX},\qquad H(0)=h_0.
\end{equation}
On a compact time interval $I$ a strong solution will mean a solution
in $C(I;H^2)\cap L^2(I;H^4)$ with $H_T\in L^2(I;L^2)$, satisfying
\eqref{s3:film-eq} almost everywhere. Integration in $X$ preserves the
mean. For $u=H/\bar h$ the equation and the two functionals are
\[
 u_T=-\tfrac{\bar h^3}{3}\partial_X(u^3u_{XXX}),\qquad
 \av u=1,\qquad E=\av{|u_X|^2},\qquad S=\av{u^{-3/2}}.
\]
We write $E_0=E(u_0)$ and $S_0=S(u_0)$, where $u_0=h_0/\bar h$.

\begin{lemma}[Dissipation on a positive interval]\label{s3:slope}
On every compact interval of positivity of a strong solution, $E,S$
are absolutely continuous and
\begin{align}
 E'&=-\tfrac{2\bar h^3}{3}\av{u^3u_{XXX}^2},\label{s3:slope-energy}\\
 S'&=-5\bar h^3\av{\sqrt u\,|(\sqrt u)_{XX}|^2}.\label{s3:entropy}
\end{align}
In particular, on such an interval starting at zero,
\begin{equation}\label{s3:embedding}
 1-\pi\sqrt{E_0/3}\le u\le 1+\pi\sqrt{E_0/3}.
\end{equation}
\end{lemma}
\begin{proof}
Testing by $-2u_{XX}$ gives \eqref{s3:slope-energy} by periodicity.
The test also works after orthogonal Fourier projection of the equation,
since $-2u_{XX}$ then lies in the same finite-dimensional space.
For any mean-zero $f$,
$\norm f_\infty\le(\sum_{k\ne0}k^{-2})^{1/2}\norm{f_X}_2
=(\pi/\sqrt3)\norm{f_X}_2$, which yields \eqref{s3:embedding}.

For clarity we derive the negative-power entropy dissipation
(cf.~\cite{Laugesen2005}) directly on the strong solution.
On the compact range of $u$ we may extend $s^{-3/2}$ smoothly with
bounded second derivative outside that range. The Taylor remainder of
its integral is bounded by $C\norm{\Delta u}_2^2$ for an increment
$\Delta u$, so the chain rule applies along this $H^1_TL^2_X$ curve.
At almost every time $u\in H^4$. Integrating
$\partial_X(u^{-3/2}u_X^3)$ gives
$\av{u^{-3/2}u_X^2u_{XX}}=\tfrac12\av{u^{-5/2}u_X^4}$. Thus
\begin{align*}
 S'&=\tfrac{5\bar h^3}{4}\av{u^{-1/2}u_Xu_{XXX}}\\
 &=-\tfrac{5\bar h^3}{4}
 \left(\av{u^{-1/2}u_{XX}^2}-\tfrac14\av{u^{-5/2}u_X^4}\right)
 =-\tfrac{5\bar h^3}{4}\av{u^{-1/2}
      \left(u_{XX}-\tfrac{u_X^2}{2u}\right)^2}.
\end{align*}
This is \eqref{s3:entropy}. The test $u^{-5/2}$ would in general
introduce a projection error for a Fourier approximation.
\end{proof}

\subsection{A lower bound using the prescribed mean}
The slope estimate loses positivity when $E_0\ge3/\pi^2$. To exploit
the entropy as well, we estimate the variation from minimum to maximum
with a weight whose linear term integrates to a known multiple of the mass.

\begin{lemma}\label{s3:static-bound}
If $u\in H^1(\TT)$ is positive with mean one, then
\[
 (4+\sqrt7)(\min u)^{1/4}\ge
 \frac{31-22\sqrt{K}}7,\qquad K=E\left(\frac{S^2}{12}+\frac{45}{16}\right).
\]
\end{lemma}
\begin{proof}
Set $d=\min u$ and $A=\max u\ge1$. Use the weight
\[
 \begin{aligned}
 W_A(s)&=(s^{-3/2}-A^{-3/2})+8A^{-5/2}(A-s)\\
       &=s^{-3/2}+7A^{-3/2}-8A^{-5/2}s .
 \end{aligned}
\]
Both terms in the first line are nonnegative for $0<s\le A$ and
vanish at the maximum. The prescribed mean determines the integral
of the linear term, since $\av{A-u}=A-1$.
On each of the two arcs between a minimum and a maximum the variation
of $\int_d^{u(X)}\sqrt{W_A(s)}\dd s$ dominates the endpoint difference.
For the absolutely continuous representative this gives
\[
 2\int_d^A\sqrt{W_A(s)}\dd s
 \le2\pi\av{|u_X|\sqrt{W_A(u)}}
 \le2\pi\sqrt{E(S+7A^{-3/2}-8A^{-5/2})}.
\]
The constant case is immediate. Put $x=A^{-1}$,
$F(y)=\sqrt{y^{-3/2}+7-8y}$ and $J=\int_0^1F(y)\dd y$.
Changing variables $s=Ay$ and dividing by $2A^{1/4}$ yields
\[
 J-\int_0^{d/A}F(y)\dd y
 \le\pi\sqrt{E(S\sqrt x+7x^2-8x^3)}.
\]
First use $S\sqrt x\le S^2/12+3x$, since
$3x+S^2/12-S\sqrt x=(S-6\sqrt x)^2/12$.
To see why the weight contains the coefficient $8$, replace it
temporarily by $\lambda\ge0$. After the same change of variables
and bound on $S\sqrt x$, the polynomial to be bounded above is
\[
 p_\lambda(x)=3x+(\lambda-1)x^2-\lambda x^3.
\]
Choosing $\lambda=8$ makes $x=3/4$ a stationary point. In fact,
\[
 45/16-p_8(x)=45/16-3x-7x^2+8x^3=(4x-3)^2(8x+5)/16\ge0 .
\]
Thus $J-\int_0^{d/A}F(y)\dd y\le\pi\sqrt K$.
Since $F(y)\le y^{-3/4}+\sqrt7$, the omitted integral is at most
$(4+\sqrt7)d^{1/4}$. It remains to show $J>31/7$ and use $\pi<22/7$.

The substitution $y=t^4$ gives
$J/4=\int_0^1\sqrt{P(t)}\dd t$ with $P=1+7t^6-8t^{10}$.
Let $r=(7/8)^{1/4}$. On $[r,1]$, $0\le P\le1$ so $\sqrt P\ge P$.
On $[0,r]$ we use, for $z=\sqrt P\ge1$,
\[
 z-1-\tfrac7{15}(z^2-1)+\tfrac4{75}(z^2-1)^2
 =\tfrac1{75}(z-1)(z+4)(2z-3)^2\ge0.
\]
Integrating the monomials and using $r^4=7/8$ gives
\[
 \int_0^1P\dd t=\tfrac{14}{11},\quad
 \int_0^r(P-1)\dd t=\tfrac4{11}r^7,\quad
 \int_0^r(P-1)^2\dd t=\tfrac{224}{663}r^{13}.
\]
Hence $J/4\ge14/11-(32/165)r^7-(896/49725)r^{13}$.
Comparing fourth powers gives $(7/8)^7<(19/24)^4$ and
$(7/8)^{13}<(13/20)^4$. Substitution yields
$J>310648/70125=31/7+661/490875$.
\end{proof}

\subsection{Global strong solutions and continuation}
\begin{definition}[Initial profiles]\label{s3:positive-class}
For strictly positive $h_0\in H^1(\TT)$ define
\[
 K_0=K(u_0)=E_0(S_0^2/12+45/16),\qquad
 b_1=1-\pi\sqrt{E_0/3},\qquad
 b_2=\frac{31-22\sqrt{K_0}}{7(4+\sqrt7)}.
\]
We admit the profile if $b_1>0$ or $K_0<(31/22)^2$.
In a uniform reference class we fix $\bar h>0$, $0<\eta_*<1$ and
$M_9<\infty$, and require
\begin{equation}\label{s3:uniform-class}
 \bigl[b_1\ge\eta_*\ \text{or}\ K_0\le(31/22)^2-\eta_*\bigr],
 \qquad \norm{h_0}_{H^9}\le M_9.
\end{equation}
\end{definition}

\begin{theorem}[Positive global thin-film solutions]\label{s3:global-film}
Every admitted $h_0\in H^2$ gives a unique strong solution of
\eqref{s3:film-eq} on every $[0,B]$, $B<\infty$. For all $T\ge0$,
\[
 0<h_*:=\bar h\max\{b_1,(\max\{b_2,0\})^4\}
 \le H(T,X)\le\bar h(1+\pi\sqrt{E_0/3}).
\]
\end{theorem}
\begin{proof}
First construct a strong solution for arbitrary positive $H^2$ data.
We derive estimates up to a possible loss of half the initial minimum.
The entropy bound is used only after passage to the limit.

Let $P_n$ be Fourier projection onto $|k|\le n$, and solve
\[
 (H_n)_T=-\tfrac13P_n\partial_X(H_n^3\partial_X^3H_n),\qquad
 H_n(0)=P_nh_0.
\]
If $d_0=\min h_0$, then $\min P_nh_0\ge3d_0/4$ for large $n$ by
$H^2$ convergence. Stop at the first minimum $d_0/2$ or at time one.
Until then the mean and slope bound control every coordinate of the
polynomial ordinary differential equation, ensuring existence up to the stop.

For either a projected or a strong solution, denoted here by $H$,
suppose $0<c\le H\le U$ on $[0,B]$. We can take $U$ from
\eqref{s3:embedding}. With $y=\norm{H_{XX}}_2^2$ and
$Z=\norm{\partial_X^4 H}_2^2$, testing by $\partial_X^4 H$ gives
\begin{equation}\label{s3:H2-identity}
 \tfrac12 y'+\tfrac13\av{H^3|\partial_X^4H|^2}
 =-\av{H^2H_XH_{XXX}\partial_X^4H}.
\end{equation}
Orthogonality removes $P_n$. For the strong solution one may first
differentiate finite Fourier sums of the energy and pass to the limit
using $H_T,\partial_X^4H\in L^2_TL^2_X$. The right side has modulus
at most $U^2\norm{H_X}_\infty y^{1/4}Z^{3/4}$ by interpolation.
Young's inequality with exponents $4/3,4$ absorbs $c^3 Z/6$, giving
\begin{equation}\label{s3:H2-energy}
 y'+(c^3/3)Z\le C(c,U)\norm{H_X}_\infty^4 y.
\end{equation}
For real mean-zero $f$, integration of $(f^2)_X$ from a zero gives
$\norm f_\infty^2\le4\pi\norm f_2\norm{f_X}_2$.
Interpolation and \eqref{s3:slope-energy} yield
\begin{equation}\label{s3:H1-GN}
 \norm{H_X}_\infty^4\le C\norm{H_X}_2^3\norm{H_{XXX}}_2,\qquad
 \int_0^B\norm{H_{XXX}}_2^2\dd T
 \le\tfrac3{2c^3}\norm{H_X(0)}_2^2.
\end{equation}
The coefficient of $y$ is integrable by Cauchy--Schwarz.
Gronwall gives $L^\infty H^2\cap L^2H^4$ bounds, and the equation
gives $H_T\in L^2L^2$ with the same dependence, since $H_X$ is now
bounded and $P_n$ is contractive in $L^2$.

Before the stops these bounds depend only on $d_0^{-1}$ and
$\norm{h_0}_{H^2}$. They give
\[
 \norm{H_n(t)-H_n(s)}_{H^1}^2\le
 \norm{H_n(t)-H_n(s)}_2\norm{H_n(t)-H_n(s)}_{H^2}\le C|t-s|^{1/2}.
\]
Choose a common short interval so that the variation in $C^0_X$
is less than $d_0/4$. No stop occurs there. Compactness of
$H^2\Subset H^1$ and equicontinuity give subsequential convergence
in $CH^1$, together with weak convergence in $L^2H^4$ and of the time
derivatives in $L^2L^2$. Moving $P_n$ onto smooth tests passes the
equation to the limit since the cubic coefficients converge uniformly
and the third derivatives converge weakly. The limit has initial value
$h_0$ and is positive. For $w=(P_N-P_n)H$, $N>n$, we have
\begin{equation}\label{s3:band}
 \sup_{0\le t\le B}\norm{w_{XX}(t)}_2^2
 \le\norm{w_{XX}(0)}_2^2+2\norm{w_T}_{L^2L^2}
                   \norm{\partial_X^4w}_{L^2L^2}\longrightarrow0
\end{equation}
on the common interval as $n\to\infty$. These bands have mean zero,
so the partial sums converge in $CH^2$.

For two positive solutions $H,V$ with the same data and common bounds
$c,U$ the difference $e=H-V$ has mean zero. Testing by $-e_{XX}$,
\begin{align}
 \tfrac12(\norm{e_X}_2^2)'+\tfrac{c^3}3\norm{e_{XXX}}_2^2
 &\le U^2\norm e_\infty\norm{V_{XXX}}_2\norm{e_{XXX}}_2\notag\\
 &\le\tfrac{c^3}6\norm{e_{XXX}}_2^2
       +C(c,U)\norm{V_{XXX}}_2^2\norm{e_X}_2^2.\label{s3:uniqueness}
\end{align}
Gronwall proves uniqueness. On each compact subinterval of the maximal
positive solution, Lemma~\ref{s3:slope} gives $K(T)\le K_0$.
Lemma~\ref{s3:static-bound} and \eqref{s3:embedding} now give the
asserted bounds for admitted data. If the maximal time were finite,
\eqref{s3:H2-energy}--\eqref{s3:H1-GN} with $c=h_*$ would bound
$\norm H_{H^2}$ uniformly up to it. The local construction from any
sufficiently late time would extend the solution by uniqueness. Any
other strong solution starts positive and agrees up to a possible first
zero, which the same lower bound excludes.
\end{proof}

\subsection{Uniform classes and non-small profiles}
\label{s3:non-small-subsection}
\begin{corollary}[Scaling and uniform bounds]\label{s3:mean-scaling}
The bounds in Theorem~\ref{s3:global-film} are uniform on
\eqref{s3:uniform-class}. Mean normalization preserves the two
criteria. Periodic heat regularization preserves the class.
\end{corollary}
\begin{proof}
The substitution $H(T,X)=\bar h\,\widetilde H(\bar h^3T,X)$ reduces
\eqref{s3:film-eq} to the mean-one equation. In the lower bound use the
smaller of $\eta_*$ and $[(31-22\sqrt{(31/22)^2-\eta_*})/(7(4+\sqrt7))]^4$
as a common lower bound for $u$. Both branches bound $E_0$.
If $G_s$ is the periodic heat kernel of mass one, positivity,
Jensen's inequality and Fourier contraction give
\begin{equation}\label{s3:heat}
 S(G_s*u_0)\le\av{G_s*(u_0^{-3/2})}=S_0,\quad
 E(G_s*u_0)\le E_0,\quad \norm{G_s*h_0}_{H^9}\le\norm{h_0}_{H^9}.
\end{equation}
The mean is preserved and the multiplier $e^{-sk^2}$ gives strong
convergence in $H^9$ as $s\downarrow0$.
\end{proof}

\begin{corollary}[A common neighborhood of the cosine family]\label{s3:cosines}
There is a $\rho>0$ such that all profiles
\begin{equation}\label{s3:example-ball}
 h_0=\bar h(1+a\cos(X-\vartheta)+r_0),\quad |a|\le9/10,\quad
 \vartheta\in\TT,\quad \av{r_0}=0,\quad \norm{r_0}_{H^1}<\rho
\end{equation}
satisfy $u_0\ge1/20$ and $K_0\le(31/22)^2-211/154880$.
Theorem~\ref{s3:global-film} applies to the $H^2$ members.
For the uniform reference class the $H^9$ bound is imposed separately.
\end{corollary}
\begin{proof}
First set $r_0=0$. The slope energy is $a^2/2$, so
\eqref{s3:embedding} alone gives positivity only for $|a|<\sqrt6/\pi$.
Translation leaves $E_0,S_0$ unchanged, and averaging the uniformly
convergent binomial series of $(1+a\cos X)^{-3/2}$ leaves only even
powers of $a$ with positive coefficients. It suffices to bound $S_0$
at $a=9/10$. With $k=2a/(1+a)=18/19$ and $q=1-k\sin^2\theta$,
the half-angle substitution gives
\[
 S_0=(1+a)^{-3/2}\tfrac2\pi\int_0^{\pi/2}q^{-3/2}\dd\theta
 =\tfrac{20}\pi\sqrt{\tfrac{10}{19}}\int_0^{\pi/2}\sqrt q\dd\theta.
\]
Indeed $\sqrt q-(1-k)q^{-3/2}
=k\partial_\theta(\sin\theta\cos\theta/\sqrt q)$ integrates to zero.
Write $d_j=4^{-j}\binom{2j}j$. Integration by parts gives
$(2/\pi)\int_0^{\pi/2}\sin^{2j}\theta\dd\theta=d_j$
by the recursion $d_j/d_{j-1}=(2j-1)/(2j)$.
All nonconstant coefficients of $\sqrt{1-z}$ are negative, equal
to $-d_j/(2j-1)$. Truncating the series for $0\le z\le k$ gives
\[
 \tfrac2\pi\int_0^{\pi/2}\sqrt q\dd\theta
 \le 1-\sum_{j=1}^6\frac{d_j^2(18/19)^j}{2j-1}
 =\frac{11}{16}-\frac{79543243}{770799714304}.
\]
Consequently $S_0<(55/8)\sqrt{10/19}<5$ and
\[
 K_0<\tfrac{81}{200}\left(\tfrac{25}{12}+\tfrac{45}{16}\right)
 =\tfrac{1269}{640}=(31/22)^2-\tfrac{211}{77440}.
\]
The family is compact in $H^1$ with minimum at least $1/10$ after
normalization. By $H^1\hookrightarrow C^0$ a common small radius gives
$u_0\ge1/20$. On this range the entropy is Lipschitz in $L^2$
with constant $\tfrac32\,20^{5/2}$ by the mean value theorem. Continuity
of $E$ in $H^1$ then gives the asserted margin on reducing $\rho$.
\end{proof}
\subsection{Uniform low regularity and finite weighted smoothing}
\label{s3:regularity-subsection}
With initial order nine the natural continuous orders for $H,\chi$
are nine and seven, whereas $b=H+\eps^2\chi$ is needed in $H^9$.
At fixed $z$, six horizontal derivatives of the static profiles $a_0$
and $a_2$ involve height derivatives of orders nine and eleven,
respectively. Since $w_j(X,z)=-\int_0^z\partial_Xa_j(X,s)\dd s$
for $j=0,2$, the corresponding orders for $w_0$ and $w_2$ are ten
and twelve. On $T\ge c\alpha$ the smoothing estimates below allow
the factor $\eps$ on the vertical component to compensate for this
extra derivative. A term of the sixth-order residual can involve,
for instance, thirteen height derivatives.
For the logarithmic choice of $L$ in \eqref{s1:budgets},
$T_e=\alpha L=\Rr\eps^4 L$ tends to zero, so smoothness at fixed
positive time alone gives no uniform estimate.
We retain powers of $\rho(T)=\min\{T,1\}$ near zero and an exponential
weight at infinity. For fourth-order smoothing each extra derivative
costs $T^{-1/4}$ in norm, so
$\eps^j T_e^{-j/4}=\Rr^{-j/4}L^{-j/4}$.
We take $L\ge1$, $T_e\le1$ and fixed $\Rr>0$. Write $g=H-\bar h$
and first allow a general integer initial order $s_{\mathrm{in}}$.
\begin{lemma}[Higher-order decay from the low-order energy estimates]\label{s3:low-H4}
Let the solution in Theorem~\ref{s3:global-film} satisfy $H\ge h_*>0$.
If $h_0\in H^{s_{\mathrm{in}}}$, $s_{\mathrm{in}}\ge4$, then
$\sup_{T\ge0}\norm{H(T)}_{H^4}<\infty$. More precisely, for every fixed
integer $4\le r\le s_{\mathrm{in}}$ there exist $C_r,\omega_r>0$ such that
\begin{equation}\label{s3:natural-H}
 \sup_{T\ge0}e^{\omega_rT}\norm{H(T)-\bar h}_{H^r}^2
 +\int_0^\infty e^{\omega_rT}\norm{H(T)-\bar h}_{H^{r+2}}^2\dd T
 \le C_r\norm{h_0-\bar h}_{H^r}^2.
\end{equation}
The constants depend only on $h_*^{-1}$, the mean, the initial
$H^2$ bound and $r$.
\end{lemma}
\begin{proof}
\emph{Approximation on a fixed interval.}
For each $B<\infty$ all sufficiently large projections in the construction
of Theorem~\ref{s3:global-film} stay above $c=h_*/2$ on $[0,B]$.
Otherwise stop a subsequence at first hits $t_n\to t\in[0,B]$ of $c$
and continue constantly for compactness only. The $L^\infty H^2$ bound
and $H^1$ modulus of continuity give a limit in $C([0,B];H^1)$.
The initial value excludes $t=0$. On each $[0,b]$ with $b<t$, passage
to the limit in the equation and uniqueness identify the limit with $H$,
hence also at $t$ by continuity. Uniform convergence would give
$\min H(t)=c$, a contradiction. The cutoff may depend on $B$.

Temporarily denote the projections by $H,g$. Since
$\norm{g_{XXX}}_2\ge\norm{g_X}_2$, multiplying \eqref{s3:slope-energy}
by $e^{\sigma T}$ with $0<\sigma<c^3/3$ bounds
$\sup_{[0,B]}e^{\sigma T}\norm{g_X}_2^2+
\int_0^B e^{\sigma T}\norm{g_{XXX}}_2^2\dd T$ by $C\norm{g_X(0)}_2^2$.
Thus \eqref{s3:H1-GN} yields
\[
 \int_0^B\norm{g_X}_\infty^4\dd T
 \le C\left(\int_0^B\norm{g_X}_2^6\dd T\right)^{1/2}
       \left(\int_0^B\norm{g_{XXX}}_2^2\dd T\right)^{1/2}\le C.
\]
Multiply \eqref{s3:H2-energy} by
$\exp(\sigma_2T-\int_0^T C(c,U)\norm{g_X}_\infty^4\dd s)$
with $0<\sigma_2<c^3/6$. Since $Z\ge y$, this gives
\begin{equation}\label{s3:weighted-H2}
 \sup_{[0,B]}e^{\sigma_2T}\norm g_{H^2}^2+
 \int_0^B e^{\sigma_2T}\norm g_{H^4}^2\dd T\le C\norm{g(0)}_{H^2}^2.
\end{equation}
With $m=H^3/3$, differentiate the projected equation, test by
$\partial_X^qg$ and integrate twice in the principal term to get
\begin{align}\label{s3:high-parent}
 \tfrac12(\norm{\partial_X^qg}_2^2)'+\av{m|\partial_X^{q+2}g|^2}
 ={}&\underbrace{-\av{m_X\partial_X^{q+2}g\partial_X^{q+1}g}}_{\mathrm I_q}\notag\\
 &+\underbrace{\sum_{a=1}^q\binom qa
       \av{\partial_X^am\partial_X^{q-a+3}g\partial_X^{q+1}g}}_{\mathrm {II}_q}.
\end{align}

For $q=1$ the terms cancel. For $q\ge2$ use $n=q-1$, $b=a-1$,
$f=m_X$, $v=g_{XXX}$ in
\begin{equation}\label{s3:commutator-allocation}
 \norm{\partial_X^bf\,\partial_X^{n-b}v}_2
 \le C_n(\norm f_\infty\norm v_{H^n}+\norm f_{H^n}\norm v_\infty),
 \qquad 0\le b\le n.
\end{equation}
Indeed H\"older with exponents $2n/b,2n/(n-b)$ and derivative
interpolation give the geometric mean of the two products with weights
$1-b/n,b/n$. For $Z_i=\norm{\partial_X^if}_{2n/i}$, $Z_0=\norm f_\infty$,
integration by parts and H\"older give
$Z_i^2\le(2n/i-1)Z_{i-1}Z_{i+1}$ for $0<i<n$.
Interpolation of the logarithms yields
$Z_i\le C_n Z_0^{1-i/n}Z_n^{i/n}$, with vanishing derivatives
handled directly. Applying this also to the three factors of $H^3$
gives $\norm{\partial_X^qm}_2\le C_q U^2\norm{\partial_X^qg}_2$.
Since $m_X=H^2g_X$, we have
\begin{equation}\label{s3:high-commutator}
 \left\|\sum_{a=1}^q\binom qa\partial_X^am\partial_X^{q-a+3}g\right\|_2
 \le C_q\{\norm{g_X}_\infty\norm g_{H^{q+2}}
                 +\norm g_{H^q}\norm{g_{XXX}}_\infty\}.
\end{equation}
For the mean-zero function $g$, let
$Y_r=\sum_{q=1}^r\norm{\partial_X^qg}_2^2\asymp\norm g_{H^r}^2$.
Interpolation between $H^r$ and $H^{r+2}$ gives
$\norm g_{H^{r+1}}\le C Y_r^{1/4}Y_{r+2}^{1/4}$.
Combining this inequality with \eqref{s3:high-commutator} estimates the
two groups of \eqref{s3:high-parent}, summed over $1\le q\le r$, by
\begin{align}\label{s3:high-groups}
 \sum_{q=1}^r|\mathrm I_q|
 &\le C_r\norm{g_X}_\infty Y_r^{1/4}Y_{r+2}^{3/4},\notag\\
 \sum_{q=1}^r|\mathrm {II}_q|
 &\le C_r\norm{g_X}_\infty Y_r^{1/4}Y_{r+2}^{3/4}
       +C_r\norm{g_{XXX}}_\infty Y_r^{3/4}Y_{r+2}^{1/4}.
\end{align}

The principal form dominates $(c^3/9)Y_{r+2}$ since
$\sum_{q=1}^r\norm{\partial_X^{q+2}g}_2^2\ge Y_{r+2}/3$.
Young's inequality with pairs $(4/3,4)$ and $(4,4/3)$ retains half
the dissipation and gives
\begin{equation}\label{s3:high-energy}
 Y_r'+c_rY_{r+2}\le a_r(T)Y_r,\qquad
 a_r=C_r\{\norm{g_X}_\infty^4+\norm{g_{XXX}}_\infty^{4/3}\}.
\end{equation}
The mean-zero estimate used in \eqref{s3:H1-GN} and interpolation give
\begin{equation}\label{s3:H3-GN}
 \norm{g_{XXX}}_\infty^{4/3}
 \le C\norm{g_{XX}}_2^{1/3}\norm{g_{XXXX}}_2.
\end{equation}
Thus
\[
 \int_0^B\norm{g_{XXX}}_\infty^{4/3}\dd T
 \le C\left(\int_0^B\norm{g_{XX}}_2^{2/3}\dd T\right)^{1/2}
       \left(\int_0^B\norm{g_{XXXX}}_2^2\dd T\right)^{1/2}\le C
\]
by the decay and dissipation in \eqref{s3:weighted-H2}.
Hence $\int_0^B a_r\le C_r$ depends only on low norms and $r$.
For $0<\omega_r<c_r/2$ and $w=e^{\omega_rT-\int_0^Ta_r}$,
\eqref{s3:high-energy} gives $(wY_r)'+(c_r/2)wY_{r+2}\le0$.
Integrate, use $w\asymp e^{\omega_rT}$, then pass to the limit at
fixed $B$ by convergence of finite Fourier sums at each time and
lower semicontinuity. Letting $B\to\infty$ proves \eqref{s3:natural-H}.
The equation gives $H_T\in L^2H^{r-2}$ since
$H_{XXX}\in L^2H^{r-1}$ and $H^3\in L^\infty H^r$.
The band argument \eqref{s3:band} with paired orders $r-2,r+2$
gives $H\in CH^r$.
\end{proof}

Since dissipation gains two derivatives over the energy, each additional
pair of pointwise derivatives calls for one more power of $\rho$
on the squared norm.
\begin{lemma}[Finite weighted smoothing of the background]\label{s3:finite-smoothing-lemma}
Let $h_0\in H^{s_{\mathrm{in}}}$ with $s_{\mathrm{in}}\ge4$ as in Lemma~\ref{s3:low-H4}.
For every prescribed integer $J\ge0$, set $R_j=s_{\mathrm{in}}+2j$.
The solution satisfies
\[
 \sup_{T>0}e^{\omega T}\rho^j\norm g_{H^{R_j}}^2
 +\int_0^\infty e^{\omega T}\rho^j\norm g_{H^{R_j+2}}^2\dd T
 \le C_J\norm{g(0)}_{H^{s_{\mathrm{in}}}}^2,\qquad 0\le j\le J.
\]
For each fixed $J$, the constants $C_J,\omega>0$ are uniform for $0\le j\le J$.
\end{lemma}
\begin{proof}
On the same projections on $[0,B]$, put
$a=\sum_{j=0}^J a_{R_j}$ and $w_j=e^{\omega T-\int_0^Ta}\rho^j$,
where $0<\omega\le\min_j c_{R_j}/2$. By \eqref{s3:high-energy},
\begin{equation}\label{s3:H-ladder}
 (w_jY_{R_j})'+\tfrac12c_{R_j}w_jY_{R_j+2}
 \le j\mathbf1_{T<1}w_{j-1}Y_{R_j},
\end{equation}
with zero right side for $j=0$. For $j\ge1$ the integral on the
right is bounded by $j$ times the previous dissipation integral, since $R_j=R_{j-1}+2$.
At fixed cutoff $w_j(0)Y_{R_j}(0)=0$ for $j\ge1$. Thus finite
induction and $\int_0^B a\le C_J$ give the claimed bounds up to $B$.
Pass first to the limit in the cutoff and then let $B\to\infty$ as in
Lemma~\ref{s3:low-H4}. No initial derivative above order $s_{\mathrm{in}}$ enters.
\end{proof}

The static capillary problem in Section~\ref{s3:reference-subsection}
has flux $q_0[H]+\eps^2q_2[H]$ through second order in $\eps$.
Lemma~\ref{s3:profile-flux}, in particular
\eqref{s3:q2-check}--\eqref{s3:q2-collect}, derives $q_2$ from the
vertical Stokes problem. The following linear height correction incorporates
this second-order flux while retaining a fourth-order evolution equation.

\begin{definition}[Second-order flux and height correction]
\label{reference:chi-definition}
For the thin-film solution $H$, define
\begin{align}\label{s3:q2}
 q_2[H]={}&\tfrac35H^5H_{XXXXX}+3H^4H_XH_{XXXX}
       +H^4H_{XX}H_{XXX}\\
       &+\tfrac{11}{6}H^3H_X^2H_{XXX}-H^3H_XH_{XX}^2,\notag
\end{align}
and solve the mean-zero linear problem
\begin{equation}\label{s3:chi-eq}
 \chi_T+\partial_X(a\chi_{XXX}+d\chi)=-\partial_Xq_2[H],\quad
 a=H^3/3,\quad d=H^2H_{XXX},\quad\chi(0)=0.
\end{equation}
Matching the coefficient of $\eps^2$ in the flux balance for
$H+\eps^2\chi$ gives
\[
 \chi_T+\partial_X\{Dq_0[H]\chi+q_2[H]\}=0,
 \qquad Dq_0[H]\chi=H^3\chi_{XXX}/3+H^2H_{XXX}\chi.
\]
Here $Dq_0$ denotes the derivative of the flux with respect to the
profile. The finite remainder of this expansion will be corrected in the
velocity flux in Definition~\ref{reference:definition}.
\end{definition}
\begin{lemma}[The forced correction energy]\label{s3:correction-energy-lemma}
Let $H\ge h_*$ have the bounds of Lemma~\ref{s3:low-H4} through a fixed
$H^6$ norm, and let $\chi$ solve \eqref{s3:chi-eq}. For every integer
$r\ge4$ at which the expressions are finite, put
$E_r=\norm{\partial_X^r\chi}_2^2\asymp\norm\chi_{H^r}^2$ and
$D_r=\norm{\partial_X^{r+2}\chi}_2^2\asymp\norm\chi_{H^{r+2}}^2$.
There are constants $c_r>0$ and $C_r$ such that
\begin{equation}\label{s3:chi-energy}
 E_r'+c_rD_r\le A_rE_r
       +C_r\norm g_{H^{r+2}}^2\norm\chi_{H^4}^2
       +C_r\norm g_{H^{r+4}}^2,
 \quad A_r=C_r(\norm g_{H^2}^4+\norm g_{H^4}^2).
\end{equation}
Their dependence is on $r$, $h_*^{-1}$ and the fixed low background bound,
not on $E_r$.
\end{lemma}
\begin{proof}
The principal part is fourth order, while $\partial_X q_2$ has six
background derivatives. Two integrations by parts give
\begin{align*}
 \tfrac12 E_r'
 &=\av{\partial_X^r(a\chi_{XXX}+d\chi+q_2)\,\partial_X^{r+1}\chi}\\
 &=-\av{\partial_X^{r-1}(a\chi_{XXX}+d\chi+q_2)\,\partial_X^{r+2}\chi}.
\end{align*}
In particular the forcing flux takes only $r-1$ derivatives. Hence
\begin{align}\label{s3:chi-parent}
 \tfrac12 E_r'+\av{a|\partial_X^{r+2}\chi|^2}
 ={}&-\av{[\partial_X^{r-1},a]\chi_{XXX}\,\partial_X^{r+2}\chi}\notag\\
 &-\av{\partial_X^{r-1}(d\chi)\,\partial_X^{r+2}\chi}
   -\av{\partial_X^{r-1}q_2[H]\,\partial_X^{r+2}\chi}.
\end{align}
Denote the terms in order by $\mathrm I_r,\mathrm{II}_r,\mathrm{III}_r$.
For the forcing group, differentiate each of the five monomials in
\eqref{s3:q2}. Each has six height factors, counting also the
undifferentiated ones. For $M(H)=\prod_{\nu=1}^6\partial_X^{a_\nu}H$
with $a_\nu\ge0$ and $\sum_{\nu=1}^6 a_\nu=5$, we have
\begin{equation}\label{s3:q2-products}
 \partial_X^{r-1}M(H)=
 \sum_{b_1+\cdots+b_6=r-1}
 \frac{(r-1)!}{b_1!\cdots b_6!}
       \prod_{\nu=1}^6\partial_X^{a_\nu+b_\nu}H.
\end{equation}

By the interpolation in \eqref{s3:commutator-allocation} with
total order $r+4$, these products require one $H^{r+4}$
norm and bounded height factors. Every product has a derivative,
so the high norm may be taken on $g$. The highest term is
$\tfrac35H^5\partial_X^{r+4}g$. Thus
\begin{equation}\label{s3:q2-bound}
 \norm{q_2[H]}_{H^{r-1}}\le C_r\norm g_{H^{r+4}}.
\end{equation}
At $r=s_{\mathrm{in}}-2$ this requires precisely the dissipation order $s_{\mathrm{in}}+2$.
For the coefficient terms use
\begin{align*}
 [\partial_X^{r-1},a]\chi_{XXX}
 &=\sum_{j=1}^{r-1}\binom{r-1}{j}\partial_X^ja\,\partial_X^{r+2-j}\chi,\\
 \partial_X^{r-1}(d\chi)
 &=\sum_{j=0}^{r-1}\binom{r-1}{j}\partial_X^jd\,\partial_X^{r-1-j}\chi .
\end{align*}
Applying \eqref{s3:commutator-allocation} to $a_X,\chi_{XXX}$
and to $d,\chi$ gives
\begin{align}\label{s3:chi-coefficient-bounds}
 \norm{[\partial_X^{r-1},a]\chi_{XXX}}_2
 &\le C_r\{\norm{g}_{H^2}\norm\chi_{H^{r+1}}
                    +\norm g_{H^{r-1}}\norm\chi_{H^4}\},\notag\\
 \norm{d\chi}_{H^{r-1}}
 &\le C_r\{\norm g_{H^4}\norm\chi_{H^{r-1}}
                          +\norm g_{H^{r+2}}\norm\chi_{H^1}\}.
\end{align}
Using $\norm\chi_{H^{r+1}}\le C E_r^{1/4}D_r^{1/4}$, we obtain
\begin{align}\label{s3:chi-pre-young}
 |\mathrm I_r|&\le C\norm g_{H^2}E_r^{1/4}D_r^{3/4}
       +C\norm g_{H^{r+2}}\norm\chi_{H^4}D_r^{1/2},\notag\\
 |\mathrm {II}_r|&\le C\norm g_{H^4}E_r^{1/2}D_r^{1/2}
       +C\norm g_{H^{r+2}}\norm\chi_{H^4}D_r^{1/2},\notag\\
 |\mathrm {III}_r|&\le C\norm g_{H^{r+4}}D_r^{1/2}.
\end{align}
Young's inequality with $(4/3,4)$ for the first product and $(2,2)$
for the others leaves at least half of $(h_*^3/3)D_r$ and gives
\eqref{s3:chi-energy}.
The tests belong to the Fourier space used to construct $\chi$, so the
calculation also proves the cutoff-independent estimate.
\end{proof}

\begin{proposition}[Finite weighted reference regularity]\label{s3:weighted}
Fix $s_{\mathrm{in}}\ge6$ and $h_0\in H^{s_{\mathrm{in}}}$ in Theorem~\ref{s3:global-film}. The unique
solution of \eqref{s3:chi-eq} belongs to
$C H^{s_{\mathrm{in}}-2}\cap L^2_{\rm loc}H^{s_{\mathrm{in}}}$, with
$\chi_T\in L^2_{\rm loc}H^{s_{\mathrm{in}}-4}$. Put
\begin{equation}\label{s3:G}
 G_d(T)=\norm{H(T)-\bar h}_{H^d}+\norm{\chi(T)}_{H^{d-2}},\qquad d\ge2.
\end{equation}
For each prescribed finite set of $\ell\ge0$, there are $C,\omega>0$ such
that
\begin{equation}\label{s3:weighted-estimate}
 \sup_{T>0}e^{\omega T}\rho(T)^{\ell/2}G_{s_{\mathrm{in}}+\ell}(T)^2
 +\int_0^\infty e^{\omega T}\rho(T)^{\ell/2}G_{s_{\mathrm{in}}+\ell+2}(T)^2\dd T
 \le C\norm{h_0-\bar h}_{H^{s_{\mathrm{in}}}}^2.
\end{equation}
Consequently, for every required finite $d\ge2$ and $0<t\le1$,
\begin{align}\label{s3:pointwise-G}
 G_d(T)&\le C e^{-\omega T/2}
                  [1+\rho(T)^{-(d-s_{\mathrm{in}})_+/4}],\\
 \int_t^\infty e^{\omega T}G_d(T)^2\dd T
 &\le C[1+t^{-(d-s_{\mathrm{in}}-2)_+/2}].\label{s3:tail-G}
\end{align}
Constants are uniform for fixed mean, a common positive margin as in
\eqref{s3:uniform-class}, bounded $H^{s_{\mathrm{in}}}$ norm and fixed finite orders.
\end{proposition}
\begin{proof}
Project only $\chi$ onto the zero-mean Fourier space, keeping the given
$H$ as coefficient. This linear system has zero initial data. At $r=4$
the mean-zero norm equivalence in \eqref{s3:chi-energy} gives
\[
 E_4'+c_4D_4\le (A_4+C\norm g_{H^6}^2)E_4+C\norm g_{H^8}^2 .
\]
The coefficient is integrable by \eqref{s3:natural-H}. Multiply by
$\exp(\omega T-\int_0^T(A_4+C\norm g_{H^6}^2)\dd s)$ with
$\omega\le\min(c_4/2,\omega_6)$, using $D_4\ge E_4$. This gives
\begin{equation}\label{s3:chi-low-closed}
 \sup_T e^{\omega T}\norm\chi_{H^4}^2
 +\int_0^\infty e^{\omega T}\norm\chi_{H^6}^2\dd T
 \le C\int_0^\infty e^{\omega T}\norm g_{H^8}^2\dd T
 \le C\norm{h_0-\bar h}_{H^6}^2.
\end{equation}
At $r=s_{\mathrm{in}}-2$, the remaining high-background product is bounded by
\[
 \int_0^\infty e^{\omega T}\norm g_{H^{s_{\mathrm{in}}}}^2\norm\chi_{H^4}^2\dd T
 \le\sup_T\norm\chi_{H^4}^2
       \int_0^\infty e^{\omega T}\norm g_{H^{s_{\mathrm{in}}}}^2\dd T
 \le C\norm{h_0-\bar h}_{H^{s_{\mathrm{in}}}}^2.
\]
The last estimate uses \eqref{s3:chi-low-closed} and the natural
background dissipation. Thus this product is a known source. The other
source is $\norm g_{H^{s_{\mathrm{in}}+2}}^2$, so the same argument at
$r=s_{\mathrm{in}}-2$ gives \eqref{s3:weighted-estimate} for $\ell=0$ after reducing
$\omega$.

The flux belongs to $L^2_{\rm loc}H^{s_{\mathrm{in}}-3}$ by
\eqref{s3:q2-bound} and the bounds just obtained.
Thus $\chi_T$ is bounded in $L^2_{\rm loc}H^{s_{\mathrm{in}}-4}$.
Weak convergence passes the linear equation to the
limit against smooth tests including the initial time.
The triple $H^{s_{\mathrm{in}}}\hookrightarrow H^{s_{\mathrm{in}}-2}\hookrightarrow H^{s_{\mathrm{in}}-4}$
gives the strong continuous trace with value zero, as in
\eqref{s3:band}. The homogeneous $r=4$ inequality gives uniqueness.

For $R_j=s_{\mathrm{in}}+2j$ as in Lemma~\ref{s3:finite-smoothing-lemma}, put
$r_j=R_j-2$, $A=\sum_{j=0}^J A_{r_j}$ and
$w_j=e^{\omega T-\int_0^T A}\rho^j$ with a smaller common exponent.
Then
\[
 r_j=r_{j-1}+2,\qquad
 E_{r_j}=\norm{\partial_X^{r_j}\chi}_2^2=D_{r_{j-1}}
 \qquad (j\ge1).
\]
Differentiating the time weight therefore produces exactly the
dissipation from the preceding level. The background dissipation at
the current level controls the forcing, since $r_j+4=R_j+2$.
On the projections, \eqref{s3:chi-energy} and
\eqref{s3:chi-low-closed} give, for $j\ge1$,
\begin{equation}\label{s3:chi-recursion}
 (w_jE_{r_j})'+\tfrac12c_{r_j}w_jD_{r_j}
 \le j\mathbf1_{T<1}w_{j-1}D_{r_{j-1}}
       +C_jw_j\norm g_{H^{R_j+2}}^2 .
\end{equation}
Integrate the second source term using Lemma~\ref{s3:finite-smoothing-lemma}.
As in \eqref{s3:H-ladder}, the weighted initial term vanishes at fixed
cutoff. Finite induction and lower semicontinuity yield the bounds
at $\ell=2j$, with strong traces on closed positive-time intervals
by the same triple argument. Between adjacent levels use Sobolev
interpolation and H\"older in time with the same interpolation parameter.
Finally take $\ell=(d-s_{\mathrm{in}})_+$ and a square root for \eqref{s3:pointwise-G}.
For \eqref{s3:tail-G} take $\ell=(d-s_{\mathrm{in}}-2)_+$ in the dissipation and
use $\rho(T)\ge t$ on $[t,\infty)$.
\end{proof}

For the remainder of this section we work with the initial profiles
in \eqref{s3:uniform-class} and apply Proposition~\ref{s3:weighted}
with $s_{\mathrm{in}}=9$. The natural continuous norms are $H\in CH^9$ and
$\chi\in CH^7$, and the natural dissipations are $H-\bar h\in L^2H^{11}$
and $\chi\in L^2H^9$. In particular \eqref{s3:pointwise-G} and
\eqref{s3:tail-G} now read
\begin{align}\label{s3:nine-derivative-point}
 G_d(T)&\le Ce^{-\omega T/2}
       \{1+\rho(T)^{-(d-9)_+/4}\},\\
 \int_t^\infty e^{\omega T}G_d(T)^2\dd T
 &\le C\{1+t^{-(d-11)_+/2}\},\qquad 0<t\le1.
 \label{s3:nine-derivative-tail}
\end{align}
The first estimate bounds pointwise multipliers. The second is used
for squared residuals. In particular $\int_0^\infty e^{\omega T}G_{11}^2
\dd T\le C$ follows from the natural dissipation itself.
Integrating the square of the pointwise $T^{-1/2}$ estimate instead
would introduce a logarithmic loss.

\begin{lemma}[Time derivatives of the reference profiles]\label{s3:jets}
For every fixed integer $q\ge0$ and every nonnegative target order
$r-2$, the positive-time solutions satisfy
\begin{equation}\label{s3:jet-bound}
 \norm{\partial_T^q(H-\bar h)}_{H^r}
 +\norm{\partial_T^q\chi}_{H^{r-2}}\le C_{r,q}G_{r+4q}.
\end{equation}
The constant uses only a fixed finite low reference bound. The estimate
extends to $T=0$ whenever $r+4q\le s_{\mathrm{in}}$, with
$s_{\mathrm{in}}=9$ in the present application.
\end{lemma}
\begin{proof}
Recall the evolution maps
\[
 \begin{aligned}
 P_1(H)&=-\partial_X(H^3H_{XXX}/3),\\
 L_1(H)\chi&=-\partial_X(H^3\chi_{XXX}/3+H^2H_{XXX}\chi),\\
 Q_1(H)&=-\partial_Xq_2[H].
 \end{aligned}
\]
Differentiation and substitution give finite differential polynomials
\begin{equation}\label{s3:jet-polynomials}
 \partial_T^qH=P_q[H],\qquad
 \partial_T^q\chi=L_q[H]\chi+Q_q[H].
\end{equation}
The recursions, with $P_0(H)=H$, $L_0=I$, $Q_0=0$, are
\begin{align}\label{s3:jet-recursion}
 P_{q+1}&=DP_q(H)[P_1(H)],\notag\\
 L_{q+1}\chi&=(DL_q(H)[P_1(H)])\chi+L_q(H)L_1(H)\chi,\notag\\
 Q_{q+1}&=L_q(H)Q_1(H)+DQ_q(H)[P_1(H)].
\end{align}
Every substitution of an $H_T$ increases the total spatial count by four.
The homogeneous substitution for $\chi_T$ does the same. Its forcing has
six background derivatives, which is four more than the two-derivative
shift of $\chi$. Thus the three counts in \eqref{s3:jet-polynomials} are
$4q$, $4q$ including the single $\chi$ factor, and $4q+2$.
For real $\sigma\ge0$ a monomial of total derivative order $a=\sum a_i$
satisfies the Fourier weight estimate
\begin{equation}\label{s3:jet-product-bounds}
 \langle\textstyle\sum_i k_i\rangle^\sigma\prod_i |k_i|^{a_i}
 \le C_{\sigma,a}\sum_i\langle k_i\rangle^{\sigma+a},
 \qquad \langle k\rangle=(1+k^2)^{1/2},
\end{equation}
by choosing a largest frequency (the constant also depends on the
number of factors). Expand $H=\bar h+g$. In convolution take the
weighted factor in $\ell^2$ and the others in $\ell^1$, bounded by
their $H^1$ norms. For $q\ge1$ each pure background product contains a
derivative. With $\sigma=r$ for $P_q$ and $\sigma=r-2$ for the other
two polynomials, the highest required orders are $r+4q$ on $g$ and
$r-2+4q$ on $\chi$. This gives \eqref{s3:jet-bound}, with $q=0$
immediate. On compact positive-time intervals the continuous spatial
bounds at all required finite orders justify successive differentiation
of the two equations in the indicated Sobolev spaces.
\end{proof}

Only $q=0,1,2$ are used in the uniform reference estimates.
The entry comparison uses first time derivatives, whereas differentiating
the acceleration in the residual gives
$\Lambda_\kappa(\alpha A_T)=\alpha c_\kappa A_{TT}$,
where $c_\kappa=\kappa\eps^2$ and $\Lambda_\kappa=c_\kappa\partial_T$.
At zero the equations give $H_T\in CH^5$ and $\chi_T\in CH^3$.
Higher norms retain their positive-time weights. For example,
\[
 \eps^j G_{9+j}(T_e)\le C_{j,\Rr}(\eps^j+L^{-j/4}),\qquad
 \norm{b(T_e)}_{H^9}\le C+\eps^2 G_{11}(T_e)\le C_{\Rr}.
\]
For a sixth-order residual the other estimate gives
\[
 \int_{T_e}^\infty e^{\omega T}\eps^8G_{13}^2\dd T
 \le C\eps^8(1+T_e^{-1})\le C_{\Rr}(\eps^8+\eps^4/L).
\]

\subsection{The second-order velocity and exact kinematics}
\label{s3:reference-subsection}
The inertial coefficient $\alpha=\Rr\eps^4$ first contributes beyond
the two orders retained here. We therefore compute the coefficients
of $1,\eps^2$ on a fixed graph by the stationary Stokes equations.
Both coefficients retain the full nonlinear dependence on the graph.
We then match the evolution at the two orders and place the velocity
and pressure on one moving graph.
For a positive prescribed graph $\beta(X)$, all interior derivatives below
are taken at fixed $z$ before restriction to $z=\beta(X)$. The stationary
scaled momentum and complete traction equations are
\begin{equation}\label{reference:static-parent}
 \begin{gathered}
 -a_{zz}-\eps^2a_{XX}+\pi_X=0,\qquad
 \pi_z-\eps^2w_{zz}-\eps^4w_{XX}=0,\qquad a_X+w_z=0,\\
 (a,w)|_{z=0}=0,\\
 [-\beta_X\pi+2\eps^2\beta_Xa_X-(a_z+\eps^2w_X)
                       -\kappa_\eps(\beta)\beta_X]_{z=\beta}=0,\\
 [\pi+\eps^2\beta_X(a_z+\eps^2w_X)-2\eps^2w_z
                       +\kappa_\eps(\beta)]_{z=\beta}=0.
 \end{gathered}
\end{equation}
Indeed, the two top equations are the components of
\[
 \left[\begin{pmatrix}
 \pi-2\eps^2a_X&-\eps(a_z+\eps^2w_X)\\
 -\eps(a_z+\eps^2w_X)&\pi-2\eps^2w_z
 \end{pmatrix}+\kappa_\eps(\beta)I\right]
 \binom{-\eps\beta_X}{1}=0
\]
after dividing the first by $\eps$. We substitute
\[
 a=a_0+\eps^2a_2,\qquad w=w_0+\eps^2w_2,\qquad
 \pi=\pi_0+\eps^2\pi_2,
 \qquad \kappa_\eps(\beta)=\beta_{XX}+\eps^2\kappa_2+O(\eps^4),
\]
to cancel the coefficients of $1$ and $\eps^2$ in these static equations.
At order zero the vertical momentum and normal traction give
$\pi_0=-\beta_{XX}$. The horizontal momentum and tangential traction then
give $(a_0)_{zz}=-\beta_{XXX}$, $a_0(0)=0$, and $(a_0)_z(\beta)=0$.
At order $\eps^2$, vertical momentum gives $(\pi_2)_z=(w_0)_{zz}$,
and normal traction gives $\pi_2|_\beta=-\kappa_2+2(w_0)_z|_\beta$.
Since $(w_0)_z=-(a_0)_X$, these determine $\pi_2$ below.
Finally the horizontal equation and tangential traction at this order give
\[
 (a_2)_{zz}=(\pi_2)_X-(a_0)_{XX},\qquad
 (a_2)_z|_\beta=-(w_0)_X|_\beta+4\beta_X(a_0)_X|_\beta.
\]
Together with the bottom condition, these are the vertical boundary
problems solved in the following formulas. Define
\begin{align}\label{s3:profiles}
 a_0[\beta]&=\beta_{XXX}(\beta z-z^2/2),&
 w_0[\beta]&=-\int_0^z(a_0)_X(X,s)\dd s,& \pi_0[\beta]&=-\beta_{XX},\\
 \kappa_2&=-\tfrac32\beta_X^2\beta_{XX},&
 B_0&=(a_0)_X|_\beta,&
 \pi_2&=-(a_0)_X-B_0-\kappa_2.\notag
\end{align}
The second velocity is the unique solution of the vertical boundary problem
\begin{equation}\label{s3:a2-problem}
 \begin{aligned}
 (a_2)_{zz}&=f_2=(\pi_2)_X-(a_0)_{XX},\qquad a_2|_0=0,\\
 (a_2)_z|_\beta&=\tau_2:=-(w_0)_X|_\beta+4\beta_XB_0,\\
 w_2&=-\int_0^z(a_2)_X\dd s.
 \end{aligned}
\end{equation}
\begin{lemma}[The Stokes expansion and its flux]\label{s3:profile-flux}
The solution of \eqref{s3:a2-problem} is given by \eqref{s3:a2-integral}
below. The profiles satisfy \eqref{s3:profile-cancellations}, and
$\int_0^\beta a_2\dd z=q_2[\beta]$ with exactly the five coefficients in
\eqref{s3:q2}.
\end{lemma}
\begin{proof}
Using the two boundary conditions, we integrate first from $z$ to
$\beta$ and then from $0$ to $z$ to obtain the following formula.
\begin{equation}\label{s3:a2-integral}
 a_2=z\tau_2+\int_0^z(z-s)f_2(s)\dd s-z\int_0^\beta f_2(s)\dd s.
\end{equation}
The cancellations are
\begin{equation}\label{s3:profile-cancellations}
 \begin{gathered}
 (a_0)_{zz}=(\pi_0)_X,\quad (a_0)_z|_\beta=0,\quad
 (\pi_2)_z=(w_0)_{zz},\quad \pi_2|_\beta=-\kappa_2+2(w_0)_z|_\beta,\\
 [(a_2)_z+(w_0)_X+2\beta_X((w_0)_z-(a_0)_X)]|_\beta=0.
 \end{gathered}
\end{equation}
To compute the horizontal flux through the depth,
write $\beta_j=\partial_X^j\beta$,
$A_0=\beta\beta_4+\beta_1\beta_3$, $A_1=\partial_XA_0$ and
$C_*=-\partial_X(B_0+\kappa_2)$. Then
\[
 f_2=\beta_5z^2-2A_1z+C_*,\qquad
 \tau_2=\tfrac12A_1\beta^2-\tfrac16\beta_5\beta^3+4\beta_1B_0,
\]
and testing $(a_2)_{zz}=f_2$ by $\beta z-z^2/2$ gives, after
two vertical integrations by parts,
\[
 \int_0^\beta a_2\dd z=\tfrac12\beta^2\tau_2
 -\int_0^\beta(\beta z-z^2/2)f_2\dd z.
\]
Integrating the three monomials gives
\begin{equation}\label{s3:q2-check}
 \int_0^\beta a_2\dd z
 =\tfrac12\beta^2\tau_2-\tfrac3{20}\beta^5\beta_5
                         +\tfrac5{12}\beta^4A_1-\tfrac13\beta^3C_*.
\end{equation}
Here $B_0=\beta^2\beta_4/2+\beta\beta_1\beta_3$ and
$-C_*=\beta^2\beta_5/2+2\beta\beta_1\beta_4
+(\beta\beta_2-\beta_1^2/2)\beta_3-3\beta_1\beta_2^2$. Substituting in \eqref{s3:q2-check} and collecting like products gives
\begin{align}\label{s3:q2-collect}
 \int_0^\beta a_2\dd z
 ={}&\left(-\tfrac1{12}-\tfrac3{20}+\tfrac23+\tfrac16\right)\beta^5\beta_5
       +\left(\tfrac43+1+\tfrac23\right)\beta^4\beta_1\beta_4\notag\\
 &+\left(\tfrac23+\tfrac13\right)\beta^4\beta_2\beta_3
       +\left(2-\tfrac16\right)\beta^3\beta_1^2\beta_3
       -\beta^3\beta_1\beta_2^2.
\end{align}
Combining \eqref{s3:a2-integral}, \eqref{s3:q2-check} and
\eqref{s3:q2-collect} proves the flux assertion. The two momentum
cancellations follow by differentiating \eqref{s3:profiles}, which
also gives $(a_0)_z|_\beta=0$. The two second-order traction identities
use $(w_0)_z=-(a_0)_X$ and the stated upper derivative of $a_2$.
Thus all identities in \eqref{s3:profile-cancellations} use the same
pressure and complete traction.
\end{proof}

\emph{Matching the two evolutions.}
Substitution of $H+\eps^2\chi$ into the
static profiles gives two contributions to the velocity at order
$\eps^2$, namely $Da_0[H]\chi+a_2[H]$, where
\[
 Da_0[H]\chi=\chi_{XXX}(Hz-z^2/2)+H_{XXX}\chi z .
\]
The corresponding flux coefficient is $Dq_0[H]\chi+q_2[H]$. Here
the moving endpoint contributes to the derivative,
\[
 Dq_0[H]\chi=\int_0^H Da_0[H]\chi\dd z+a_0[H](H)\chi
 =H^3\chi_{XXX}/3+H^2H_{XXX}\chi .
\]
Matching mass conservation gives first \eqref{s3:film-eq} and then
\eqref{s3:chi-eq}. In particular the sixth derivative in
$-\partial_Xq_2[H]$ is a prescribed forcing estimated by
\eqref{s3:q2-bound}. The corresponding operator on the unknown
correction would have the unfavorable sixth-order sign, but
\[
 \begin{aligned}
 \eps^2 b^5\partial_X^5b
 &=\eps^2 H^5\partial_X^5 H
   +\eps^4(H^5\partial_X^5\chi+5H^4\chi\partial_X^5H)+O(\eps^6),\\
 b&=H+\eps^2\chi .
 \end{aligned}
\]
Its action on $\chi$ enters only at the next order, in the remainder
below. Both evolution problems are fourth order. This matching constructs
a reference. The actual velocity may have an initial layer.

\emph{Evaluation on the corrected graph.}
Evaluating both Stokes profiles on $b$ places the velocity and
pressure on the same moving boundary. Since
\[
 a_0[b]=a_0[H]+\eps^2 Da_0[H]\chi+\eps^4\chi\chi_{XXX}z
\]
and $a_2[b]-a_2[H]$ is divisible by $\eps^2$, the flux of this
velocity agrees with the prescribed evolution through order $\eps^2$.
We correct the remaining difference with a unit-flux Poiseuille profile.
\begin{definition}[The corrected reference]
\label{reference:definition}
Let $H,\chi$ be the solutions defined above.
For $\eps$ small enough that $b>0$, define
\begin{equation}\label{s3:reference-def}
 \begin{aligned}
 b&=H+\eps^2\chi,\qquad
 \widehat q=q_0[H]+\eps^2\{Dq_0[H]\chi+q_2[H]\},\\
 \Delta q&=\widehat q-q_0[b]-\eps^2 q_2[b],\qquad
 \rho_b(z)=3(bz-z^2/2)/b^3,\\
 a^{\mathrm a}&=a_0[b]+\eps^2 a_2[b]+\Delta q\,\rho_b,\qquad
 w^{\mathrm a}=-\int_0^z(a^{\mathrm a})_X(X,s)\dd s,\\
 \pi^{\mathrm a}&=\pi_0[b]+\eps^2\pi_2[b].
 \end{aligned}
\end{equation}
With $E_\eps$ the harmonic extension in \eqref{s2:extension}, put
\begin{equation}\label{s3:Piola}
 \begin{aligned}
 \psi&=Yh_0+E_\eps(b-h_0),\qquad
 J=J_\psi=\psi_Y,\qquad G_\psi=\eps\psi_X,\\
 P_A&=J(a^{\mathrm a}\circ\psi),\qquad Q_A=w^{\mathrm a}\circ\psi-\psi_X(a^{\mathrm a}\circ\psi).
 \end{aligned}
\end{equation}
Define $A:=(P_A,Q_A)$, the reference flux vector on the fixed strip,
and $z_A:=(P_A,\eps Q_A)$, its scaled vector used in the velocity norms.
The pressure in the scaled Stokes equations is
\begin{equation}\label{reference:pressure-definition}
 p_A=\eps^{-1}(\pi^{\mathrm a}\circ\psi).
\end{equation}
Thus $(A,b,p_A)$ is a single reference determined by $h_0$ and $\eps$.
\end{definition}

Adding $\Delta q\,\rho_b$ enforces the flux identity exactly, since
$\int_0^b\rho_b\dd z=1$. The added horizontal velocity vanishes at
the bottom and its vertical derivative vanishes at the top,
\[
 \rho_b(0)=0,\qquad (\Delta q\,\rho_b)_z|_b=0 .
\]
We keep the static pressure. The full traction still receives the
correction in \eqref{s3:flux-traction}. Taylor's integral identity gives
\begin{align}\label{s3:Delta}
 \Delta q=-\eps^4\bigg\{&\int_0^1(1-\theta)
 D^2q_0[H+\theta \eps^2\chi](\chi,\chi)\dd\theta\\
 &+\int_0^1Dq_2[H+\theta \eps^2\chi]\chi\dd\theta\bigg\},\notag
\end{align}
where $D^2q_0[\beta](\chi,\chi)=2\beta\chi^2\beta_{XXX}
+2\beta^2\chi\chi_{XXX}$. To specify the other derivative completely,
write $\beta_j=\partial_X^j\beta$ and $\chi_j=\partial_X^j\chi$. Then
\begin{align}\label{s3:flux-derivative}
 Dq_2[\beta]\chi
 ={}&\underbrace{\tfrac35(5\beta^4\chi\beta_5+\beta^5\chi_5)}_{\mathrm I}\notag\\
 &+\underbrace{3(4\beta^3\chi\beta_1\beta_4
              +\beta^4\chi_1\beta_4+\beta^4\beta_1\chi_4)}_{\mathrm {II}}\notag\\
 &+\underbrace{4\beta^3\chi\beta_2\beta_3
              +\beta^4\chi_2\beta_3+\beta^4\beta_2\chi_3}_{\mathrm {III}}\notag\\
 &+\underbrace{\tfrac{11}6(3\beta^2\chi\beta_1^2\beta_3
              +2\beta^3\beta_1\chi_1\beta_3
              +\beta^3\beta_1^2\chi_3)}_{\mathrm {IV}}\notag\\
 &-\underbrace{\big(3\beta^2\chi\beta_1\beta_2^2
              +\beta^3\chi_1\beta_2^2
              +2\beta^3\beta_1\beta_2\chi_2\big)}_{\mathrm V}.
\end{align}
The five groups correspond in order to the five monomials of
\eqref{s3:q2}. Each has five spatial derivatives and one explicit
$\chi$ factor, giving the shifted order seven used below. The factor
$\eps^4$ alone gives no uniform high-order Sobolev estimate without
accounting for the derivatives and the time weights.

\begin{proposition}[The single corrected reference]\label{s3:reference}
Fix the class \eqref{s3:uniform-class}.
For sufficiently small $\eps>0$, the reference in
Definition~\ref{reference:definition} satisfies $b\ge h_*/2$, $b(0)=h_0$,
$\av b=\bar h$, and
\begin{equation}\label{s3:kinematic}
 a_X^{\mathrm a}+w_z^{\mathrm a}=0,\quad(a^{\mathrm a},w^{\mathrm a})|_0=0,\quad
 \int_0^b a^{\mathrm a}\dd z=\widehat q,\quad
 b_T=w^{\mathrm a}|_b-b_Xa^{\mathrm a}|_b.
\end{equation}
Then $J\ge h_*/4$, $P_{A,X}+Q_{A,Y}=0$, $A|_0=0$, and
\begin{equation}\label{s3:BA}
 BA=-\partial_X\int_0^1P_A\dd Y=Q_A|_1=b_T,
 \qquad\psi_T=E_\eps b_T.
\end{equation}
The reference depends on $h_0$ and $\eps$, not on the actual initial velocity.
\end{proposition}
\begin{proof}
At $T=0$, $b=h_0$ since $\chi(0)=0$, and $\av b=\bar h$ by
conservation of the mean and $\av\chi=0$. The two surface equations give
$b_T=-\partial_X\{q_0[H]+\eps^2(Dq_0[H]\chi+q_2[H])\}
=-\partial_X\widehat q$. Moreover,
\[
 \int_0^b\rho_b\dd z
 =\frac3{b^3}\left(\frac{b^3}2-\frac{b^3}6\right)=1,
 \qquad \rho_b(0)=0,\qquad (\rho_b)_z(b)=0.
\]
The flux identity of Lemma~\ref{s3:profile-flux} therefore yields
\begin{equation}\label{s3:exact-flux}
 \int_0^b a^{\mathrm a}\dd z
 =\underbrace{q_0[b]+\eps^2 q_2[b]}_{\text{Stokes expansion}}
   +\underbrace{\Delta q}_{\text{flux correction}}=\widehat q.
\end{equation}
Differentiation of this integral, with its moving endpoint, gives
\[
 -\partial_X\int_0^b a^{\mathrm a}\dd z
 =-\int_0^b a_X^{\mathrm a}\dd z-b_Xa^{\mathrm a}|_b=w^{\mathrm a}|_b-b_Xa^{\mathrm a}|_b=b_T.
\]
Together with $w_z^{\mathrm a}=-a_X^{\mathrm a}$ and the bottom values, this proves every
assertion in \eqref{s3:kinematic}. The uniform low correction bound permits
$\eps^2\sup_T\norm\chi_\infty\le h_*/2$. For the graph, the Fourier
multiplier $t_q(Y)=\sinh(qY)/\sinh q$, $q=\eps|k|$, satisfies
$\sup_Y|t_q'(Y)-1|\le Cq^2$. This follows from Taylor expansion for $q\le1$
and $q\coth q+1\le Cq^2$ for $q\ge1$. Hence
\[
 \norm{J-b}_\infty\le C\eps^2\sum_k k^2|\widehat{b-h_0}(k)|
 \le C\eps^2\norm{b-h_0}_{H^3}.
\]
Decreasing $\eps$ using the fixed finite bound proves $J\ge h_*/4$.
For $F=a^{\mathrm a}\circ\psi$, the divergence calculation is
\begin{align}\label{s3:piola-cancellation}
 P_{A,X}+Q_{A,Y}
 ={}&\underbrace{J_XF-\psi_{XY}F}_{0}
   +\underbrace{J\psi_X(a_z^{\mathrm a}\circ\psi)
               -\psi_XJ(a_z^{\mathrm a}\circ\psi)}_{0}\notag\\
 &+J(a_X^{\mathrm a}+w_z^{\mathrm a})\circ\psi=0.
\end{align}
At $Y=1$, $\psi=b$ and $\psi_X=b_X$. At $Y=0$ both velocity components
vanish. Integrating \eqref{s3:piola-cancellation} in $Y$ gives
$-\partial_X\int_0^1P_A\dd Y=Q_A|_1=b_T$. Finally the fixed anchor has
zero time derivative, so $\psi_T=E_\eps b_T$. Combining these equalities
proves \eqref{s3:BA}. Thus the error variables $\eta=h-b$ and
$W=U-A$ satisfy $\eta_T=BW$ without a kinematic source.
\end{proof}

\subsection{Residuals and multiplier estimates for the corrected reference}
\label{s3:residual-subsection}
Unless stated otherwise, the residuals and their differentiated
estimates below are considered for $T>0$. Indeed, \eqref{s3:chi-eq}
gives $\chi_T(0)=-\partial_Xq_2[h_0]\in H^3$, which does not by
itself control $\partial_X^5 b_T(0)$ in $\partial_T a_2[b]$.
We first identify the bulk and boundary terms algebraically, then bound
the differentiated densities on the strip before using the time weights.
For $0<\kappa\le1$ set
\begin{equation}\label{s3:operators}
 c_\kappa=\kappa\eps^2,\quad
 \Lambda_\kappa=c_\kappa\partial_T=(c_\kappa/\alpha)\partial_\tau,\quad
 D_I=\partial_X^i\Lambda_\kappa^\ell,\quad |I|_p=i+2\ell,\quad I=(i,\ell).
\end{equation}
A time derivative adds four spatial derivatives in \eqref{s3:jet-bound}.
The two powers of $\eps$ in $\Lambda_\kappa$ compensate two of these
at $T\sim\alpha$. Hence the time derivative has the same cost there as
two ordinary horizontal derivatives, with a further factor $\kappa$.
The inertial coefficient $\alpha$ and physical velocity scale $\alpha/\eps$
are unchanged.
\begin{definition}[Body-force and traction residuals]
\label{reference:residual-definition}
At fixed Eulerian $z$, set $\alpha=\Rr\eps^4$ and
\begin{align}\label{s3:bulk-residual}
 F_1&=\alpha(a_T^{\mathrm a}+a^{\mathrm a}a_X^{\mathrm a}+w^{\mathrm a}a_z^{\mathrm a})-a_{zz}^{\mathrm a}-\eps^2 a_{XX}^{\mathrm a}+\pi_X^{\mathrm a},\\
 F_2&=\alpha \eps^2(w_T^{\mathrm a}+a^{\mathrm a}w_X^{\mathrm a}+w^{\mathrm a}w_z^{\mathrm a})
                  +\pi_z^{\mathrm a}-\eps^2 w_{zz}^{\mathrm a}-\eps^4w_{XX}^{\mathrm a}.\notag
\end{align}
Write $S_a=a_z^{\mathrm a}+\eps^2 w_X^{\mathrm a}$ and
$\kappa_\eps(b)=b_{XX}(1+\eps^2 b_X^2)^{-3/2}$. The two unnormalized
traction residuals, evaluated at $z=b$, are
\begin{align}\label{s3:traction-residual}
 t_1&=-b_X\pi^{\mathrm a}+2\eps^2 b_Xa_X^{\mathrm a}-S_a-\kappa_\eps(b)b_X,\\
 t_2&=\pi^{\mathrm a}+\eps^2 b_XS_a-2\eps^2 w_z^{\mathrm a}+\kappa_\eps(b).\notag
\end{align}
These definitions include the complete reference inertia.
\end{definition}

\begin{lemma}[Complete cancellation of orders zero and two]\label{s3:residual-identity}
Let $(a^{\mathrm a},w^{\mathrm a},\pi^{\mathrm a},b)$ be the reference in
Proposition~\ref{s3:reference}. Its residuals are the inertia in
\eqref{s3:bulk-residual}, the static terms \eqref{s3:static-bulk},
\eqref{s3:static-traction}, and the flux-correction terms
\eqref{s3:flux-bulk}, \eqref{s3:flux-traction}. The bulk and traction
residuals decompose as in \eqref{s3:residual-families}. Each nonzero
static term has at least four powers of $\eps$.
\end{lemma}
\begin{proof}
Omit $\delta a=\Delta q\rho_b$ and
$\delta w=-\int_0^z\delta a_X\dd s$ temporarily. Then
substitution into the two bulk equations gives
\begin{align}\label{s3:static-parent}
 F_1^{\rm stat}
 ={}&\underbrace{-(a_0)_{zz}+(\pi_0)_X}_{0}
 +\eps^2\underbrace{\{-(a_2)_{zz}-(a_0)_{XX}+(\pi_2)_X\}}_{0}
       -\eps^4(a_2)_{XX},\notag\\
 F_2^{\rm stat}
 ={}&\underbrace{(\pi_0)_z}_{0}
 +\eps^2\underbrace{\{(\pi_2)_z-(w_0)_{zz}\}}_{0}
       -\eps^4\{(w_2)_{zz}+(w_0)_{XX}\}
       -\eps^6(w_2)_{XX}.
\end{align}
Using \eqref{s3:profiles} for $(\pi_0)_z=0$,
\eqref{s3:a2-problem} for $(a_2)_{zz}=(\pi_2)_X-(a_0)_{XX}$ and
the cancellations in \eqref{s3:profile-cancellations} leaves
\begin{equation}\label{s3:static-bulk}
 F_1^{\rm stat}=-\eps^4(a_2)_{XX},\qquad
 F_2^{\rm stat}=-\eps^4\{(w_2)_{zz}+(w_0)_{XX}\}
                        -\eps^6(w_2)_{XX}.
\end{equation}
The exact curvature remainder is
\begin{equation}\label{s3:curvature-remainder}
 \begin{aligned}
 \kappa_\eps(b)&=b_{XX}+\eps^2\kappa_2+\eps^4R_{\mathrm{curv},\eps}[b],\\
 R_{\mathrm{curv},\eps}[b]&=\tfrac{15}4 b_X^4b_{XX}
        \int_0^1(1-\theta)(1+\theta\eps^2 b_X^2)^{-7/2}\dd\theta .
 \end{aligned}
\end{equation}
At the top, $S^{(2)}=(a_2)_z+(w_0)_X=4b_XB_0$. The coefficient of $\eps^2$
in $t_1$ is
$-b_X(-2B_0-\kappa_2)+2b_XB_0-S^{(2)}-\kappa_2b_X=0$, and that in $t_2$ is
$\pi_2-2(w_0)_z+\kappa_2=0$. The full static remainders are therefore
\begin{align}\label{s3:static-traction}
 t_1^{\rm stat}&=\eps^4\{2b_X(a_2)_X-(w_2)_X-b_XR_{\mathrm{curv},\eps}\},\\
 t_2^{\rm stat}&=\eps^4\{b_XS^{(2)}-2(w_2)_z+R_{\mathrm{curv},\eps}\}
                                      +\eps^6b_X(w_2)_X.\notag
\end{align}
The correction adds, in the two bulk equations,
\begin{equation}\label{s3:flux-bulk}
 -\delta a_{zz}-\eps^2\delta a_{XX},\qquad
 -\eps^2\delta w_{zz}-\eps^4\delta w_{XX},
\end{equation}
and, because $\delta a_z|_b=0$, in the two traction components,
\begin{equation}\label{s3:flux-traction}
 \delta t_1=2\eps^2 b_X\delta a_X-\eps^2\delta w_X,\qquad
 \delta t_2=\eps^4b_X\delta w_X-2\eps^2\delta w_z.
\end{equation}
Combining these terms with the full inertia gives five groups.
Each underbrace includes the sign of its contribution. We suppress
the argument $[b]$ in $R_{\mathrm{curv},\eps}$.
\begin{equation}\label{s3:residual-families}
 \begin{aligned}
 F_1={}&\underbrace{\alpha(a_T^{\mathrm a}+a^{\mathrm a}a_X^{\mathrm a}+w^{\mathrm a}a_z^{\mathrm a})}_{\mathrm I_1}
        +\underbrace{(-\eps^4(a_2)_{XX})}_{\mathrm {II}_1}
        +\underbrace{(-\delta a_{zz}-\eps^2\delta a_{XX})}_{\mathrm {III}_1},\\
 F_2={}&\underbrace{\alpha\eps^2(w_T^{\mathrm a}+a^{\mathrm a}w_X^{\mathrm a}+w^{\mathrm a}w_z^{\mathrm a})}_{\mathrm I_2}\\
       &+\underbrace{\big(-\eps^4\{(w_2)_{zz}+(w_0)_{XX}\}
                           -\eps^6(w_2)_{XX}\big)}_{\mathrm {II}_2}
        +\underbrace{(-\eps^2\delta w_{zz}-\eps^4\delta w_{XX})}_{\mathrm {III}_2},\\
 t_1={}&\underbrace{\eps^4\{2b_X(a_2)_X-(w_2)_X-b_XR_{\mathrm{curv},\eps}\}}_{\mathrm {IV}_1}
           +\underbrace{(2\eps^2 b_X\delta a_X-\eps^2\delta w_X)}_{\mathrm V_1},\\
 t_2={}&\underbrace{\eps^4\{b_XS^{(2)}-2(w_2)_z+R_{\mathrm{curv},\eps}\}
                        +\eps^6b_X(w_2)_X}_{\mathrm {IV}_2}
           +\underbrace{(\eps^4b_X\delta w_X-2\eps^2\delta w_z)}_{\mathrm V_2}.
 \end{aligned}
\end{equation}
The displayed powers of $\eps$ give the algebraic order. Uniform
Sobolev estimates also require control of the differentiated factors.
\end{proof}

Let $\Phi=(P,Q)\in V$. The body-force densities $f_P,f_Q$ below are
functions on the fixed strip, and $\tau_A,\nu_A$ are functions on its top
boundary $Y=1$. After the anchored Piola change of variables, their complete
pairing with this test is
\begin{equation}\label{s3:effective-load}
 \begin{aligned}
 f_P&=F_1\circ\psi+\psi_X(F_2\circ\psi),\qquad f_Q=J(F_2\circ\psi),\\
 \tau_A&=-(t_1+b_Xt_2)/(J|_1),\qquad \nu_A=-t_2,\\
 \mathcal R_A(\Phi)&=\av{\int_0^1(f_PP+f_QQ)\dd Y}
              +\av{\tau_AP|_1+\nu_AB\Phi}.
 \end{aligned}
\end{equation}
\begin{lemma}[The complete reference load]\label{s3:load}
The functional in \eqref{s3:effective-load} is the pullback of the complete
Eulerian bulk and traction residual. For every $\Phi=(P,Q)\in V$,
\begin{equation}\label{s3:load-dual}
 \norm{\mathcal R_A}_{V^*}
 \le C(\norm{f_P}_2+\norm{\partial_Xf_Q}_2
                          +\norm{\tau_A}_2+\norm{\partial_X\nu_A}_2).
\end{equation}
The constant uses only the fixed admissible geometry class. In particular,
no inverse power of $\eps$ is introduced by the vertical test component.
\end{lemma}
\begin{proof}
The Eulerian test pulls back as $(P/J,Q+\psi_XP/J)$ and the volume element
as $J\dd X\dd Y$. Thus the original residual pairing becomes
\begin{align}\label{s3:load-parent}
 &\av{\int_0^b(F_1\phi_a+F_2\phi_w)\dd z}
       -\av{(t_1\phi_a+t_2\phi_w)|_b}\notag\\
 &\quad=\underbrace{\av{\int_0^1f_PP\dd Y}}_{\mathrm I}
       +\underbrace{\av{\int_0^1f_QQ\dd Y}}_{\mathrm {II}}
       +\underbrace{\av{\tau_AP|_1}}_{\mathrm {III}}
       +\underbrace{\av{\nu_AB\Phi}}_{\mathrm {IV}}.
\end{align}
Here the top substitutions are $\psi_X|_1=b_X$ and $Q|_1=B\Phi$.
These give exactly the signs and the single factor $J|_1$ in
\eqref{s3:effective-load}. Applying
\eqref{s2:stress-test}--\eqref{s2:inertia-components}
on the reference graph and using
\eqref{s3:kinematic}--\eqref{s3:BA} in slow time gives
\[
 \mathcal R_A(\Phi)=\alpha M_b(A_T,\Phi)+a_b(A,\Phi)
         +\alpha\mathcal N_\psi(A,A;\Phi)-\ell_b(\Phi).
\]
Group $\mathrm I$ of \eqref{s3:residual-families} accounts for
both inertial terms. Removing it leaves the static functional
$a_b(A,\cdot)-\ell_b$ used at the entrance time.

To bound the pairing \eqref{s3:load-parent}, we transfer a
derivative from each vertical test component to its density.
The constraint $P_X+Q_Y=0$, together with $Q|_0=0$, gives
$Q(X,Y)=-\int_0^YP_X(X,s)\dd s$. Hence the second and fourth groups
are transposed as
\begin{align}\label{s3:normal-transpose}
 \mathrm {II}
 &=-\av{\int_0^1f_Q(X,Y)\int_0^YP_X(X,s)\dd s\dd Y}
 =\av{\int_0^1P(X,s)\int_s^1\partial_Xf_Q(X,Y)\dd Y\dd s},\notag\\
 \mathrm {IV}&=-\av{\nu_A\partial_X\int_0^1P\dd Y}
       =\av{\partial_X\nu_A\int_0^1P\dd Y}.
\end{align}
The minus signs from the divergence constraint cancel those from
integration by parts in $X$. Cauchy--Schwarz in
$X,Y$ and the bottom-zero estimate
$\norm{P|_1}_2\le\norm{P_Y}_2$ give the four separate bounds
\begin{align}\label{s3:load-groups}
 |\mathrm I|&\le\norm{f_P}_2\norm P_2,&
 |\mathrm {II}|&\le\norm{\partial_Xf_Q}_2\norm P_2,\notag\\
 |\mathrm {III}|&\le\norm{\tau_A}_2\norm{P_Y}_2,&
 |\mathrm {IV}|&\le\norm{\partial_X\nu_A}_2\norm P_2.
\end{align}
Combining \eqref{s3:load-parent}, \eqref{s3:normal-transpose} and
\eqref{s3:load-groups}, and using the $V$ control of $P,P_Y$, proves
\eqref{s3:load-dual}. Density gives the same identity for every $\Phi\in V$.
\end{proof}

\begin{definition}[Differentiated residual norms]
\label{reference:weak-residual-norms}
For $I=(i,\ell)$ write $D_{(i,\ell)}=D_I$ as in
\eqref{s3:operators}, $r_{(i,\ell)}=r_I$ and
$\omega_{(i,\ell)}=\omega_I$. Let
$\mathcal I_2=\{(0,0),(1,0),(2,0),(0,1)\}$. Set
\begin{equation}\label{s3:r-def}
 \begin{aligned}
 r_I&=\norm{D_If_P}_2+\norm{\partial_XD_If_Q}_2
              +\norm{D_I\tau_A}_2+\norm{\partial_XD_I\nu_A}_2,\\
 r_{2,\kappa}^2&=\sum_{I\in\mathcal I_2}\omega_I r_I^2.
 \end{aligned}
\end{equation}
The fixed positive $\omega_I$ are the triangular energy weights chosen in
Section~\ref{s5:section}. All estimates are first proved componentwise.
These constants are independent of $\eps$ and separate from the
smoothing weights and $c_\kappa$.
The two purely horizontal norms used later are
\begin{equation}\label{reference:r1-definition}
 r_1^2=r_{(0,0)}^2+r_{(1,0)}^2,
\end{equation}
\begin{equation}\label{s3:horizontal-residual-def}
 r_6^2=\sum_{i=0}^6r_{(i,0)}^2.
\end{equation}
Here $r_1$ denotes the first-order residual norm.
\end{definition}

To differentiate the residual in space we differentiate the densities,
not the value of the integral. For a fixed smooth test define
\[
 (\mathscr D_I\mathcal R_A)(\Phi)
   =(-1)^i\Lambda_\kappa^\ell
           \{\mathcal R_A(\partial_X^i\Phi)\},\qquad
 \partial_X^p\mathcal R_A=\mathscr D_{(p,0)}\mathcal R_A .
\]
Integrating by parts and applying \eqref{s3:normal-transpose}
to the differentiated densities gives the continuous extension to $V$,
\begin{equation}\label{s3:dual-I}
 |(\mathscr D_I\mathcal R_A)(\Phi)|\le C r_I\norm\Phi_V.
\end{equation}
This also holds for individual groups in \eqref{s3:residual-families}
or for the static load alone, with the corresponding densities.
The transfer avoids estimating $Q$ from $\eps Q$ at a cost of
$\eps^{-1}$. Tests modified by a variable inverse mass matrix need
not be divergence free. For those tests we give strong estimates in
Section~\ref{reference:strong-subsection}.

Since $\norm\chi_{H^r}\le G_{r+2}$, we allow two extra orders for
each correction factor. For example $\eps^4H^5\partial_X^5\chi$
and $\eps^4H\chi^2H_{XXX}$ both admit the bound $C\eps^4G_7$
in $L^2$. This common count is a sufficient upper bound.
\begin{lemma}[Derivative count for products containing the correction]
\label{reference:shifted-products}
Consider one term after the finite product rule and the substitution
$b=H+\eps^2\chi$. Remove its bounded undifferentiated coefficient and
write the remaining product as
\begin{equation}\label{reference:raw-product}
 \eps^p\mathcal M
 =\eps^p\prod_{\mu=1}^{n_H}\partial_X^{a_\mu}H
             \prod_{\nu=1}^{n_\chi}\partial_X^{b_\nu}\chi,
 \qquad
 d=\sum_\mu a_\mu+\sum_\nu b_\nu,\qquad s=d+2n_\chi.
\end{equation}
Suppose the product contains a derivative of $H$ or a factor $\chi$.
For any fixed finite family of such terms, the already proved low norms
of $H$ and $\chi$ give
\begin{equation}\label{reference:shifted-product-bound}
 \norm{\eps^p\mathcal M}_2\le C\eps^pG_{\max\{2,s\}}.
\end{equation}
Here $d$ is the sum of the derivative orders on all factors. The
largest order on any one factor depends on their distribution.
The index $s$ accounts for the two fewer derivatives available on
each $\chi$ factor. One more horizontal derivative increases both
$d$ and $s$ by one.
\end{lemma}
\begin{proof}
For $d>0$, put exponent $2d/a_\mu$ on each positive-order $H$ factor,
exponent $2d/b_\nu$ on each positive-order $\chi$ factor, and
$L^\infty$ on all zero-order factors. The reciprocals sum to $1/2$.
For $f=H-\bar h$ or $f=\chi$, the interpolation used on each
positive-order factor is
\[
 \norm{\partial_X^a f}_{2d/a}
 \le C_d\norm f_\infty^{1-a/d}\norm f_{H^d}^{a/d},
 \qquad 1\le a\le d.
\]
The powers of the high norms sum to one. Weighted arithmetic--geometric
mean therefore gives the concrete bound
\begin{equation}\label{reference:raw-product-bound}
 \norm{\mathcal M}_2\le
 C\bigl(\norm{H-\bar h}_{H^d}
            +\mathbf1_{n_\chi>0}\norm\chi_{H^d}\bigr).
\end{equation}
If $n_\chi=0$, the right side is bounded by $CG_{\max\{2,d\}}$.
If $n_\chi\ge1$, then $s-2=d+2n_\chi-2\ge d$, so
$\norm\chi_{H^d}\le G_s$ and $\norm{H-\bar h}_{H^d}\le G_s$.
For one correction factor, $G_{d+2}$ covers even the endpoint
with all $d$ derivatives on $\chi$. For $d=0$ there is an undifferentiated $\chi$ factor.
Put one such factor in $L^2$ and the others in $L^\infty$, giving
$C\norm\chi_2\le CG_{2n_\chi}$. These arguments prove
\eqref{reference:shifted-product-bound} for every partition of the
finite product, including the allocation of all $d$ derivatives to one $\chi$ factor.
\end{proof}

\begin{lemma}[Profile and residual derivative counts]\label{s3:count}
A pair $(p_0,s_0)$ below imposes two bounds on each term in
\eqref{reference:raw-product},
\[
 p\ge p_0,\qquad s-p\le s_0-p_0 .
\]
With $j=p-p_0$ these give $j\ge0$ and $s\le s_0+j$, so the
contribution is bounded by $C\eps^{p_0+j}G_{s_0+j}$.
The first bound controls the nonsingular contribution. The second
controls the power of $\eps$ arising from short-time smoothing.
Indeed, for $T\asymp\alpha$ and $T_e=\alpha L\le1$, the singular
factors in \eqref{s3:nine-derivative-point} and
\eqref{s3:nine-derivative-tail} satisfy
\[
 \begin{aligned}
 \eps^p T^{-(s-9)/4}&\lesssim \eps^{9-(s-p)} &&(s>9),\\
 \eps^{2p}T_e^{-(s-11)/2}
 &=\Rr^{-(s-11)/2}\eps^{22-2(s-p)}L^{-(s-11)/2} &&(s>11).
 \end{aligned}
\]
For example, the term of $a_0$ containing $H_{XXX}$ and no correction
factor has $(p,s)=(0,3)$. The profiles on $b$ satisfy
\begin{equation}\label{s3:basic-table}
\begin{array}{c|ccc|ccc}
 &a_0&w_0&\pi_0&a_2&w_2&\pi_2\\ \hline
 (p_0,s_0)&(0,3)&(0,4)&(0,2)&(0,5)&(0,6)&(0,4)\\
 s_0-p_0&3&4&2&5&6&4\\ \hline
 &\eps^2a_2&\eps^2w_2&\eps^2\pi_2&\Delta q&\delta a&\delta w\\ \hline
 (p_0,s_0)&(2,5)&(2,6)&(2,4)&(4,7)&(4,7)&(4,8)\\
 s_0-p_0&3&4&2&3&3&4
\end{array}
\end{equation}
In particular $s-p\le3,4,2$ for $a^{\mathrm a},w^{\mathrm a},\pi^{\mathrm a}$, respectively.
The residuals $F_1,t_1$ admit $(4,7)$ and $F_2,t_2$ admit $(4,6)$.
For $m\in\{\mathrm I,\mathrm{II},\mathrm{III},\mathrm{IV},\mathrm V\}$,
insert only group $m$ of \eqref{s3:residual-families} in
\eqref{s3:effective-load}, setting absent components to zero.
Write $f_P^{(m)},f_Q^{(m)},\tau_A^{(m)},\nu_A^{(m)}$ for the resulting
densities. The parenthesized superscript denotes the group. Square
brackets on forms will indicate differentiation of coefficients.
As in \eqref{s3:r-def}, put
\[
 \begin{aligned}
 r_I^{(m)}={}&\norm{D_I f_P^{(m)}}_2+\norm{\partial_XD_I f_Q^{(m)}}_2\\
             &+\norm{D_I\tau_A^{(m)}}_2+\norm{\partial_XD_I\nu_A^{(m)}}_2 .
 \end{aligned}
\]
Here $D_I$ acts on the entire pulled-back density, including
$\psi_X,J,b_X$ and $J|_1$ wherever they occur.
For $I\in\mathcal I_2\cup\{(i,0):0\le i\le6\}$, we have
\begin{align}
 \norm{D_I f_P^{(m)}}_2+\norm{D_I\tau_A^{(m)}}_2
 &\le Cc_\kappa^\ell\sum_{j=0}^{J_*}\eps^{4+j}G_{i+7+j+4\ell},
 \label{s3:p-count}\\
 \norm{D_I f_Q^{(m)}}_2+\norm{D_I\nu_A^{(m)}}_2
 &\le Cc_\kappa^\ell\sum_{j=0}^{J_*}\eps^{4+j}G_{i+6+j+4\ell},
 \label{s3:q-count}\\
 r_I^{(m)}
 &\le Cc_\kappa^\ell\sum_{j=0}^{J_*}\eps^{4+j}G_{i+7+j+4\ell}.
 \label{s3:family-bounds}
\end{align}
For each such $I$, \eqref{s3:q-count} also holds at $(i+1,\ell)$.
The additional horizontal derivative is required by the integration
by parts in \eqref{s3:normal-transpose}. At horizontal order six
this leads to $\partial_X^7 J$ in the vertical body force.
The bounds also hold for the total densities and $r_I$.
We may fix $J_*$ for all the reference norms of this section before
choosing $\kappa,\eps$.
\end{lemma}
\begin{proof}
\emph{Profiles.}
The first row follows from \eqref{s3:profiles} and
\eqref{s3:a2-integral}. For example $(a_0)_X$ has total order four,
so $w_0,\pi_2$ have order four and $f_2,\tau_2$ order five.
Differentiating an Eulerian polynomial in $z$ leaves its horizontal
count unchanged. Both integrands in \eqref{s3:Delta} have shifted order
seven, since $D^2q_0$ has $3+2\cdot2$ and $Dq_2$ has $5+2$.
The factor $\eps^4$ is common. Multiplication by $\rho_b$ preserves
this count, and $\delta w$ requires one more derivative.
Each replacement $H\mapsto\theta\eps^2\chi$ along the Taylor segment
adds two to both $s,p$. This proves the second row.

For $\partial_T$ use \eqref{s3:jet-recursion}. The replacement of
$H_T$ costs four orders. In $\chi_T$ the homogeneous terms have
shifted order $4+2$ and the forcing has order six, both four above
the original $\chi$. Thus the changes are
\[
\begin{array}{c|rrrrrr}
 &\partial_X&\eps\partial_X&\partial_T&\Lambda_\kappa&
 H\mapsto\eps^2\chi&\partial_z\\ \hline
 \Delta p&0&1&0&2&2&0\\
 \Delta s&1&1&4&4&2&0\\
 \Delta(s-p)&1&0&4&2&0&0
\end{array}
\]
with an additional $\kappa$ for each $\Lambda_\kappa$.

\emph{Eulerian residuals.}
The three inertial terms in $F_1$ use respectively $3+4$,
$3+3+1$, $4+3$ derivatives with $\alpha=\Rr\eps^4$.
In $F_2$ they use $4+4$, $3+4+1$, $4+4$ with $\alpha\eps^2$.
The entries in each row follow the order of the terms in
\eqref{s3:residual-families}.
\begin{equation}\label{s3:res-table}
\begin{array}{c|l|l}
 &\text{first component}&\text{second component}\\ \hline
 \mathrm{I}&(4,7),(4,7),(4,7)&(6,8),(6,8),(6,8)\\
 \mathrm{II}&(4,7)&(4,6),(4,6),(6,8)\\
 \mathrm{III}&(4,7),(6,9)&(6,8),(8,10)\\
 \mathrm{IV}&(4,7),(4,7),(4,7)&(4,6),(4,6),(4,6),(6,8)\\
 \mathrm V&(6,9),(6,9)&(8,10),(6,8)
\end{array}
\end{equation}
Indeed $(a_2)_{XX},(w_2)_{zz},(w_0)_{XX},(w_2)_{XX}$ have orders
$7,6,6,8$, and the corresponding correction orders are $7,9,8,10$.
For the top terms $S^{(2)}$ has order five and $R_{\mathrm{curv},\eps}$ order six
by \eqref{s3:curvature-remainder}. Thus $b_X(a_2)_X,(w_2)_X,b_XR_{\mathrm{curv},\eps}$
all have order seven, and $b_X S^{(2)},(w_2)_z,R_{\mathrm{curv},\eps},b_X(w_2)_X$
have orders $6,6,6,8$. The last row uses the orders $9,9,10,8$ of
$b_X\delta a_X,\delta w_X,b_X\delta w_X,\delta w_z$.

\emph{Pullback and products.}
For $F=F(X,z,T)$ and $\xi=X,T$ we use
\[
 \partial_\xi(F\circ\psi)=F_\xi\circ\psi+\psi_\xi(F_z\circ\psi),
 \qquad \partial_Y(F\circ\psi)=J(F_z\circ\psi).
\]
At the top use the first formula with $b$ in place of $\psi$.
The polynomials can be evaluated directly, so no trace derivative
is charged. For products and smooth functions of a denominator use
the multi-index rule ($\partial^\gamma$ may include $Y$ derivatives)
\begin{align}\label{s3:finite-chain}
 \partial^\gamma\prod_{\nu=1}^dF_\nu
 &=\sum_{\gamma_1+\cdots+\gamma_d=\gamma}
       \frac{\gamma!}{\gamma_1!\cdots\gamma_d!}
                     \prod_{\nu=1}^d\partial^{\gamma_\nu}F_\nu,\notag\\
 \partial^\gamma F(u)
 &=\gamma!\sum_{k=1}^{|\gamma|}\frac{F^{(k)}(u)}{k!}
       \sum_{\substack{\gamma_1+\cdots+\gamma_k=\gamma\\
                       |\gamma_\nu|\ge1}}
                   \prod_{\nu=1}^k\frac{\partial^{\gamma_\nu}u}{\gamma_\nu!}
                   \qquad(|\gamma|\ge1).
\end{align}

The outer derivatives for $b^{-1},J^{-1}$ are bounded by the lower
bounds of Proposition~\ref{s3:reference}. For
$(1+\theta\eps^2 b_X^2)^{-7/2}$ each inner factor $\eps^2 b_X^2$
has $s-p=0$ before differentiation.

For the harmonic terms write $\psi=(Y-E_\eps)h_0+E_\eps b$.
The symbol in the proof of \eqref{s3:BA} obeys
$\sup_Y|\partial_Y^q t_{\eps|k|}|\le C_q\sum_{a=0}^q(\eps|k|)^a$
by direct differentiation, including the limit at $k=0$.
Thus a vertical derivative here may require horizontal derivatives,
each accompanied by $\eps$. The same bound holds at $Y=1$.
When the input is a product such as a term of $b_T$, the multiplier
acts on its total frequency. Bound $|\sum k_i|^a$ by the multinomial
expansion of $(\sum |k_i|)^a$, then apply
\eqref{s3:jet-product-bounds} to the absolute Fourier convolutions
of all dynamic factors, uniformly in $Y$. The high factor is in
$\ell^2$ and the others are in $\ell^1$ by the fixed low norms.
Each residual term retains a derivative of $H$ or a factor $\chi$,
so this gives the decaying $G_s$ of
Lemma~\ref{reference:shifted-products}. Bounded outer coefficients
from \eqref{s3:finite-chain} multiply the result in physical space.

The initial graph is fixed in time, so the smoothing of $H$ and
$\chi$ supplies no additional derivatives of $h_0$. Through order eight
$\sum_k\langle k\rangle^a|\widehat h_0(k)|\le C\norm{h_0}_{H^9}$
by Cauchy--Schwarz. The largest possible order here is eight in
$\partial_X^7J$. In the later strong velocity norms there can be
$i+a+b+1\le9$ derivatives on a single map factor for
$\partial_X^i(\eps\partial_X)^a\partial_Y^b z_A$, $i\le6$, $a+b\le2$.
Order nine requires every external derivative on $J$ or $\eps\psi_X$.
Use $L_Y^\infty L_X^2$ there by Parseval and $L_Y^2H_X^1$
on the remaining undifferentiated dynamic profile, bounded by $CG_9$
from \eqref{s3:reference-def} and \eqref{s3:Delta}. For the low
supremum norms, adding one derivative each in $X,Y$ gives anchor order
at most five.

Finally $\psi_X,b_X$ add one to $s-p$, while $J,J^{-1}$ add zero.
Thus \eqref{s3:effective-load} preserves the respective bounds three
and two. The additional $\partial_X$ on $f_Q,\nu_A$ raises two to
three. Applying the preceding rules for $D_I$ proves
\eqref{s3:p-count}--\eqref{s3:family-bounds} for each $m$.
The triangle inequality gives $r_I\le\sum_m r_I^{(m)}$ and, by
summing \eqref{s3:p-count} and \eqref{s3:q-count} separately,
the corresponding bounds for the total densities.

To make the finite choice precise, include the residual derivatives
just listed, the velocity and acceleration derivatives in
\eqref{s3:profile-dictionary} and \eqref{s3:horizontal-profile-count},
the coefficient derivatives in \eqref{s3:geo} and
\eqref{s3:coeff-six}, and the strong spatial derivatives in
\eqref{reference:QA2-definition} with the low embeddings above.
Expand polynomials, products and differentiated denominators by
\eqref{s3:finite-chain}, substitute time derivatives and expand the
finite symbol bounds. With $\mathcal P$ the resulting nonnegative powers
of $\eps$ and $\mathcal S_*$ the resulting shifted orders, take
\begin{equation}\label{reference:Jstar}
 J_*=\max(\{0\}\cup\mathcal P),\qquad
 D_*=\max(\{15+J_*\}\cup\mathcal S_*).
\end{equation}
These lists are finite and depend only on the formulas. In particular
the acceleration in \eqref{s3:bulk-residual} and one mixed derivative
require at most two ordinary time derivatives in the substitutions.
Since each summand is nonnegative, we may extend all sums to the
common upper limit $J_*$. Use Proposition~\ref{s3:weighted}
through order $D_*$ with a common rate.
\end{proof}

\begin{proposition}[The mixed second-order residual estimate]\label{s3:residual}
For the class \eqref{s3:uniform-class}, $I\in\mathcal I_2$ and
$0<\kappa\le1$, we have for $T>0$
\begin{equation}\label{s3:grading}
 r_I(T)\le C\kappa^\ell\sum_{j=0}^{J_*}
           \eps^{4+j+2\ell}G_{i+7+j+4\ell}(T).
\end{equation}
For fixed energy weights and $c>0$, uniformly in $\eps,\kappa$ for $T\ge c\alpha$, we have
\begin{align}
 e^{\omega T/2}r_{(0,1)}(T)&\le C_c\kappa\eps^4,\qquad
 \int_{c\alpha}^\infty e^{\omega T}r_{(0,1)}^2\dd T\le C_c\kappa^2\eps^{12},
 \label{s3:rtime}\\
 e^{\omega T/2}r_{2,\kappa}(T)&\le C_c\eps^4,\qquad
 \int_{c\alpha}^\infty e^{\omega T}r_{2,\kappa}^2\dd T\le C_c\eps^8 .
 \label{s3:residual-bound}
\end{align}
Moreover
\begin{equation}\label{reference:r1-bound}
 \left(\sum_{p=0}^1\norm{\partial_X^p\mathcal R_A}_{V^*}^2\right)^{1/2}
 \le Cr_1\le Cr_{2,\kappa}\le C_c\eps^4e^{-\omega T/2},\qquad T\ge c\alpha.
\end{equation}

\end{proposition}
\begin{proof}
Sum \eqref{s3:family-bounds} to get \eqref{s3:grading}. For
$p=4+j+2\ell$, $s=i+7+j+4\ell$ we have $s-p=3+i+2\ell$.
For $T=\alpha\lambda\le1$ and $t=\alpha\lambda_0\le1$,
$\lambda,\lambda_0\ge c$, the singular parts of
\eqref{s3:nine-derivative-point} squared and
\eqref{s3:nine-derivative-tail}, apart from $\kappa^{2\ell}$, give
\begin{align}\label{s3:mixed-cutoff-power}
 \eps^{2p}T^{-(s-9)/2}
 &= (\Rr\lambda)^{-(s-9)/2}\eps^{18-2(s-p)}
 = (\Rr\lambda)^{-(s-9)/2}\eps^{12-2i-4\ell},\quad s>9,\notag\\
 \eps^{2p}t^{-(s-11)/2}
 &= (\Rr\lambda_0)^{-(s-11)/2}\eps^{22-2(s-p)}
 = (\Rr\lambda_0)^{-(s-11)/2}\eps^{16-2i-4\ell},\quad s>11 .
\end{align}
Including $\kappa^{2\ell}$, the singular contributions alone are
bounded by $C_c$ times
\begin{equation}\label{s3:mixed-power-table}
\begin{array}{c|cccc}
 (i,\ell)&(0,0)&(1,0)&(2,0)&(0,1)\\ \hline
 \text{pointwise square}&\eps^{12}&\eps^{10}&\eps^8&\kappa^2\eps^8\\
 \text{integrated square}&\eps^{16}&\eps^{14}&\eps^{12}&\kappa^2\eps^{12}
\end{array}
\end{equation}
For the full estimate we add the nonsingular terms bounded by a constant times $\kappa^{2\ell}\eps^{8+2j+4\ell}$.
In particular $G_{11}$ is square integrable with the exponential weight
down to zero. Summing gives \eqref{s3:rtime} and
\eqref{s3:residual-bound}. Finally \eqref{s3:dual-I} and positivity
of $\omega_{(0,0)},\omega_{(1,0)}$ give \eqref{reference:r1-bound}.
\end{proof}
For the terms multiplying the unknown errors, let
$\norm z_{\mathcal B_0}=\norm z_2$ and set
\begin{equation}\label{s3:B2-norm}
 \norm z_{\mathcal B_2}=\norm z_{L^2_YH^1_X}
       +\norm{\partial_Yz}_{L^2_YH^1_X}
       +\norm{\eps\partial_Xz}_{L^2_YH^1_X}
       +\norm z_{L^\infty_YH^1_X}.
\end{equation}

The horizontal $H^1$ in this norm allows the reference gradient to
multiply the highest geometry Hessian. For example, writing
$\mathcal H_\eta=\nabla_\eps^2 E_\eps\eta$, the corresponding product
in a test against $\Phi$ is bounded componentwise by
\[
 \int_\cS|\mathcal H_\eta|\,|\nabla_\eps z_A|\,|z_\Phi|
 \le\norm{\mathcal H_\eta}_2\norm{\nabla_\eps z_A}_{L_Y^2 L_X^\infty}
      \norm{z_\Phi}_{L_Y^\infty L_X^2}.
\]
With $J,G_\psi$ from \eqref{s3:Piola}, write
$\mathcal A_{\mu\nu,b}=J\sum_{a=1}^2 c_{a\mu}c_{a\nu}$
for the coefficients of \eqref{s2:viscous-coefficients} on $b$.
In $a_b^{[(0,1)]}$ the operator $\Lambda_\kappa$ acts only on
these coefficients. To compare the required multipliers, set
\begin{equation}\label{s3:Qfin}
 Q_{\rm fin}(T)=C\sum_{j=0}^{J_*}
 \left(\eps^j G_{9+j}(T)+\kappa\eps^{2+j}G_{11+j}(T)\right).
\end{equation}

\begin{proposition}[Reference multipliers]\label{s3:multipliers}
Fix \eqref{s3:uniform-class}. For $T>0$, $I=(i,\ell)\in\mathcal I_2$,
$d=0,2$ and $0<\kappa\le1$, the following bounds hold with the finite
sums of \eqref{reference:Jstar}.
\begin{equation}\label{s3:profile-dictionary}
 \begin{aligned}
 \norm{\partial_X^i\partial_T^\ell z_A}_{\mathcal B_d}
 &\le C\sum_j\eps^jG_{i+3+d+j+4\ell},\\
 \norm{D_I z_A}_{\mathcal B_d}
 &\le C\kappa^\ell\sum_j\eps^{2\ell+j}G_{i+3+d+j+4\ell},\\
 \norm{D_I z_{A,T}}_2
 &\le C\kappa^\ell\sum_j\eps^{2\ell+j}G_{i+7+j+4\ell}.
 \end{aligned}
\end{equation}
In particular
\begin{align}
 \norm{D_I A}_{V_X^1}+\norm{D_Iz_A}_\infty+
 \norm{\nabla_\eps D_I z_A}_{L_Y^2L_X^\infty}
 &\le C\norm{D_I z_A}_{\mathcal B_2}\le C Q_{\rm fin},\label{s3:reference-gradient}\\
 \norm{D_I z_{A,T}}_2+
 \sum_{0<\gamma\le I}\norm{D_{I-\gamma}z_{A,T}}_{L_Y^2L_X^\infty}
 &\le C Q_{\rm fin},\label{s3:accel}\\
 \norm{E_\eps BA}_{W_\eps^{3,\infty}}+
 \norm{\partial_X BA}_\infty&\le C Q_{\rm fin}.\label{s3:BA-mult}
\end{align}
Here $W_\eps^{3,\infty}$ uses derivatives in $\eps\partial_X,\partial_Y$
through order three. For $U_b=(J,G_\psi,\nabla_\eps J,\nabla_\eps G_\psi)$
and the mass matrix $C_\psi$ of \eqref{s2:forms}, we have
\begin{equation}\label{s3:geo}
\begin{aligned}
 &\norm{\Lambda_\kappa U_b}_\infty+\norm{\Lambda_\kappa C_\psi}_\infty
 +\sum_{\mu,\nu=1}^4\norm{\Lambda_\kappa\mathcal A_{\mu\nu,b}}_\infty
 +\norm{a_b^{[(0,1)]}}_{V\to V^*}\\
 &\qquad\le C c_\kappa\norm{b_T}_{H^3}
 \le Cc_\kappa(G_7+\eps^2G_9)\le Cc_\kappa Q_{\rm fin}.
\end{aligned}
\end{equation}
For fixed $c>0$, $T\ge c\alpha$, one has
\begin{align}
 \norm{\Lambda_\kappa z_A}_{\mathcal B_2}
 &\le C_c\kappa\eps^2e^{-\omega T/2},\qquad
 \norm{\Lambda_\kappa z_{A,T}}_2\le C_c\kappa e^{-\omega T/2},
 \label{s3:mult-time}\\
 Q_{\rm fin}(T)&\le C_ce^{-\omega T/2},\qquad
 \int_{c\alpha}^\infty(Q_{\rm fin}^2+Q_{\rm fin}^4)\dd T\le C_c .
 \label{s3:Qbound}
\end{align}
At $T_e=\alpha L\le1$,
\[
 \norm{\Lambda_\kappa z_{A,T}(T_e)}_2\le C_{\Rr}\kappa L^{-1/2},
 \qquad \int_{T_e}^\infty e^{\omega T}
 \norm{\Lambda_\kappa z_{A,T}}_2^2\dd T\le C_{\Rr}\kappa^2\eps^4 .
\]
\end{proposition}
\begin{proof}
\emph{Spatial products.}
Write $F=a^{\mathrm a}\circ\psi$ and $W^{\mathrm a}=w^{\mathrm a}\circ\psi$, so
$z_A=(JF,\eps W^{\mathrm a}-G_\psi F)$. The chain rules at fixed $Y$ give
\begin{equation}\label{s3:reference-normal-gradient}
 \begin{aligned}
 \partial_X\partial_Y(JF)
 ={}&J_{XY}F+J_Y\bigl((a_X^{\mathrm a})\circ\psi+\psi_X(a_z^{\mathrm a})\circ\psi\bigr)\\
    &+2JJ_X(a_z^{\mathrm a})\circ\psi
     +J^2\bigl((a_{Xz}^{\mathrm a})\circ\psi+\psi_X(a_{zz}^{\mathrm a})\circ\psi\bigr),\\
 \partial_X\partial_Y(\eps W^{\mathrm a}-G_\psi F)
 ={}&\eps J_X(w_z^{\mathrm a})\circ\psi
    +\eps J\bigl((w_{Xz}^{\mathrm a})\circ\psi+\psi_X(w_{zz}^{\mathrm a})\circ\psi\bigr)\\
    &-(G_\psi)_{XY}F
     -(G_\psi)_Y\bigl((a_X^{\mathrm a})\circ\psi+\psi_X(a_z^{\mathrm a})\circ\psi\bigr)\\
    &-\bigl((G_\psi)_XJ+G_\psi J_X\bigr)(a_z^{\mathrm a})\circ\psi\\
    &-G_\psi J\bigl((a_{Xz}^{\mathrm a})\circ\psi+\psi_X(a_{zz}^{\mathrm a})\circ\psi\bigr).
 \end{aligned}
\end{equation}

Indeed the first $Y$ derivatives are $J_YF+J^2(a_z^{\mathrm a}\circ\psi)$ and
$\eps J(w_z^{\mathrm a}\circ\psi)-(G_\psi)_YF-G_\psi J(a_z^{\mathrm a}\circ\psi)$.
Harmonicity of the increment gives
\[
 J_Y=-\eps^2\partial_X^2E_\eps(b-h_0),\quad
 J_{XY}=-\eps^2\partial_X^3E_\eps(b-h_0),\quad
 (G_\psi)_{XY}=\eps\partial_X^2J .
\]
In \eqref{s3:reference-normal-gradient} the coefficients $J,G_\psi$
and their $Y$ derivatives thus have $s-p\le0$, while $J_X,\psi_X$,
$(G_\psi)_X$ and the mixed map derivatives cost at most one.
Both $a^{\mathrm a}$ and $\eps w^{\mathrm a}$ have count three, including after a $z$
derivative. Each displayed term has count at most four.
The other highest derivative, $\eps\partial_X^2 z_A$, also costs
at most four since the outer $\eps$ is retained. For example
\[
 \eps\partial_X^2(JF)=\eps J_{XX}F+2\eps J_XF_X+
 \eps J\big[(a^{\mathrm a}_{XX}\circ\psi)+2\psi_X(a^{\mathrm a}_{Xz}\circ\psi)
 +\psi_X^2(a^{\mathrm a}_{zz}\circ\psi)+\psi_{XX}(a^{\mathrm a}_z\circ\psi)\big].
\]
The same formula applies to $G_\psi F$ and to $\eps W^{\mathrm a}$ with its
constant prefactor. The mixed derivatives use \eqref{s3:finite-chain}.
Thus Lemma~\ref{s3:count} gives \eqref{s3:profile-dictionary}
with room for one extra order in $\mathcal B_2$.
Here the $L_Y^\infty H_X^1$ term follows from $H^1$ embedding in $Y$.
In the mass norm an additional $\partial_T$ costs four orders.

For the most differentiated correction in the leading part of
$J^2(a_{Xz}^{\mathrm a}\circ\psi)$ time differentiation gives
\begin{align}\label{reference:mixed-normal-parent}
 \Lambda_\kappa[J^2(b-\psi)\partial_X^4b]
  ={}&\underbrace{2c_\kappa JJ_T(b-\psi)\partial_X^4b}_{\mathrm I}
    +\underbrace{c_\kappa J^2(b_T-\psi_T)\partial_X^4b}_{\mathrm {II}}\notag\\
    &+\underbrace{c_\kappa J^2(b-\psi)\partial_X^4H_T}_{\mathrm {III}}
    +\underbrace{c_\kappa\eps^2J^2(b-\psi)\partial_X^4\chi_T}_{\mathrm {IV}}.
\end{align}

The first two terms cost at most
$Cc_\kappa\norm{b_T}_{H^3}\norm b_{H^4}$ by $\psi_T=E_\eps b_T$.
The third is bounded by $Cc_\kappa G_8$. For the fourth,
\eqref{s3:jet-bound} with $q=1,r=6$ gives
\begin{equation}\label{reference:mixed-normal-chi-bound}
 \norm{\mathrm{IV}}_2\le C\kappa\eps^4\norm{\chi_T}_{H^4}
 \le C\kappa\eps^4G_{10}\le C\kappa\eps^4G_{11}.
\end{equation}
The latter bound is $O_c(\kappa\eps^2)$ on $T\ge c\alpha$
and has weighted square integral $O(\kappa^2\eps^8)$ by natural
dissipation.

Horizontal $H^1$ embedding in \eqref{s3:B2-norm} proves
\eqref{s3:reference-gradient}. In \eqref{s3:accel} the highest
acceleration requires only $L^2$. For $0<\gamma\le I$, $I-\gamma$
is $(0,0)$ or $(1,0)$, including $(0,0)$ when $\gamma$ is the time
derivative. One more horizontal derivative for embedding is therefore
available among the pure spatial rows.
For \eqref{s3:BA-mult}, use $BA=-\partial_X\int_0^1P_A\dd Y$
and the extension symbol to bound the left side by
$C(\sum_{a=0}^3\eps^a\norm A_{H_X^{a+2}}+\norm A_{H_X^3})$.
By \eqref{s3:Piola} and Lemma~\ref{s3:count},
$\norm A_{H_X^6}\le C\sum_j\eps^jG_{9+j}$.
For \eqref{s3:geo}, $\psi_T=E_\eps b_T$ costs at most two
derivatives before the supremum, and Fourier summation gives
$\norm{\partial_T U_b}_\infty\le C\norm{b_T}_{H^3}$.
The fixed anchor has zero time derivative. The formulas for $C_\psi$ and
\eqref{s2:viscous-coefficients} are smooth on the bounded range
with $J\ge h_*/4$. Apply the chain rule and use
$\norm{T_\mu(\Phi)}_2\le C\norm\Phi_V$. Finally \eqref{s3:jet-bound}
bounds $b_T$ by the two indicated orders. Static geometry need not decay.

\emph{Time estimates.}
In \eqref{s3:profile-dictionary} monotonicity in the Sobolev index
gives the two sums of \eqref{s3:Qfin}, since $i\le2$ for $\ell=0$
and $i=0$ for $\ell=1$. For $\mathcal B_2$ and acceleration, the
singular pointwise powers at $T\ge c\alpha$ are respectively
$4-i-2\ell$ and $2-i-2\ell$ by \eqref{s3:nine-derivative-point}.
The nonsingular time row already contains $\kappa\eps^2$. This proves
\eqref{s3:mult-time}. For the acceleration at entry, the singular
part of $\kappa\eps^{2+j}G_{11+j}$ costs
$C_{\Rr}\kappa L^{-(2+j)/4}$ and $\eps^2\le(\Rr L)^{-1/2}$.
Its weighted square integral is at most
$C\kappa^2\eps^{4+2j}(1+T_e^{-j/2})$ by
\eqref{s3:nine-derivative-tail}. Summation proves both entry bounds.
Finally $\eps^jG_{9+j}$ and $\kappa\eps^{2+j}G_{11+j}$ are bounded
by $C_ce^{-\omega T/2}$, whose square and fourth power are integrable.
\end{proof}
\subsection{The sixth horizontal order and the entry reference}
\label{s3:horizontal-subsection}
The mixed estimate uses either one time derivative or up to two horizontal derivatives.
The separate horizontal estimate uses six horizontal derivatives. The following
spatial and time bounds all follow from the same finite $H^9$ reference class.

\begin{proposition}[Sixth-order reference bounds and coefficient variation]
\label{s3:horizontal-reference}
Fix $c>0$, $0<\nu<1/2$ and $d=1/2-\nu$.
For $T>0$ one has
\begin{align}
 r_6&\le C\sum_{j=0}^{J_*}\eps^{4+j}G_{13+j},\label{s3:horizontal-load-count}\\
 \norm A_{V_X^6}&\le C\sum_{j=0}^{J_*}\eps^jG_{9+j},\qquad
 \norm{\alpha A_T}_{H_X^6}
 \le C\sum_{j=0}^{J_*}\eps^{4+j}G_{13+j}.\label{s3:horizontal-profile-count}
\end{align}
Moreover $\norm{b_T}_{H^{9-d}}\le C(G_{13-d}+\eps^2G_{15-d})
\le g_\eps(T)$, where
\begin{equation}\label{s3:coefficient-rate}
 g_\eps(T)=
 \begin{cases}
 C\{1+T^{-1+d/4}+\eps^2T^{-3/2+d/4}\},&0<T\le1,\\
 Ce^{-\omega T/2},&T>1.
 \end{cases}
\end{equation}
For $T\ge c\alpha$,
\begin{align}
 \norm b_{H^9}&\le C_c,\qquad
 \norm{b-\bar h}_{H^9}\le C_ce^{-\omega T/2},\label{s3:b-nine}\\
 \sum_{i=0}^6\sum_{F}\norm{\partial_X^i\partial_T F}_\infty
 &\le C_c\norm{b_T}_{H^{9-d}},
 \quad F\in\{C_\psi,(\mathcal A_{\mu\lambda,b})_{\mu,\lambda=1}^4,
 f_\eps'(b_X)\} .\label{s3:coeff-six}
\end{align}
The norms are on the strip for the first two arrays and on $\TT$
for the surface coefficient. For $L\ge1$ and $\alpha L\le t_0\le1$, 
\begin{equation}\label{s3:coefficient-variation}
 \int_{\alpha L}^{t_0}g_\eps(T)\dd T
 \le C\{t_0+t_0^{d/4}+\eps^dL^{-1/2+d/4}\}.
\end{equation}
Hence with $c=1$ the same bound up to a constant holds for the
integral of the left side of \eqref{s3:coeff-six}, and the total
variation from $T_e$ to infinity is uniformly bounded.
For $r_6$ in \eqref{s3:horizontal-residual-def},
\begin{equation}\label{s3:high-horizontal-residual}
 \int_{\alpha L}^\infty e^{\omega T}r_6(T)^2\dd T
 \le C(\eps^8+\eps^4/L).
\end{equation}
Moreover,
\begin{equation}\label{s3:high-profile-bound}
 \norm{A(T)}_{V_X^6}+\norm{\alpha A_T(T)}_{H_X^6}
 \le C_c e^{-\omega_1T},\qquad T\ge c\alpha,
\end{equation}
for a fixed $\omega_1>0$. Constants depend on
\eqref{s3:uniform-class}, $c,\nu$ and $\Rr$.
\end{proposition}
\begin{proof}
\emph{1. Bound the spatial coefficients before their rates.}
By \eqref{s3:nine-derivative-point},
\begin{equation}\label{s3:static-H9}
 \norm{b-\bar h}_{H^9}\le G_9+\eps^2G_{11}
 \le Ce^{-\omega T/2}[1+\eps^2(1+\rho^{-1/2})]\le C_c e^{-\omega T/2}.
\end{equation}
Indeed $\eps^2T^{-1/2}\le(c\Rr)^{-1/2}$ for $c\alpha\le T\le1$
and $\rho=1$ thereafter.
The positive Jacobian bound and the spatial product estimates in
Section~\ref{s2:section} therefore apply at horizontal order six.
For the rate, write a scalar coefficient of the viscous form as
$\mathcal C(J,G,K)$, where $G=\eps\psi_X$ and $K$ denotes the scaled
second derivatives of $\psi$. Both strain factors and the Jacobian enter
this expression. Differentiating the coefficient in time gives
\begin{equation}\label{s3:coefficient-rate-parent}
 \partial_T\mathcal C
 =\underbrace{\mathcal C_J(E_\eps b_T)_Y}_{\mathrm I}
  +\underbrace{\mathcal C_G\eps(E_\eps b_T)_X}_{\mathrm {II}}
  +\underbrace{\mathcal C_K\cdot\nabla_\eps^2E_\eps b_T}_{\mathrm {III}}.
\end{equation}
Horizontal differentiation through six uses the full finite product rule
\eqref{s3:finite-chain}. The highest graph derivative is eight, in
$\mathrm {III}$. For each $a\ge0$, Fourier Cauchy--Schwarz gives
\begin{equation}\label{s3:fractional-coefficient}
 \sum_k|k|^a|\widehat f(k)|
 \le\left(\sum_k(1+|k|)^{-1-2\nu}\right)^{1/2}
       C_a\norm f_{H^{a+1/2+\nu}}.
\end{equation}
Together with
$|\partial_Y^qt_{\eps|k|}|\le C_q(1+\eps|k|)^q$, this bounds the
highest term by $C\norm{b_T}_{H^{8+1/2+\nu}}$. All other factors are
bounded by \eqref{s3:static-H9}. Every lower allocation is covered by
the same finite product rule with one high factor. The mass and
surface coefficients contain fewer graph derivatives. Thus
\eqref{s3:coefficient-rate-parent} reduces their time variation to the
explicit scalar quantity $\norm{b_T}_{H^{9-d}}$.

\emph{2. Integrate the fractional rate.}
The equations \eqref{s3:film-eq} and \eqref{s3:chi-eq} give
\begin{align}\label{s3:fractional-rate-calculation}
 \norm{b_T}_{H^{9-d}}
 &\le C\{G_{13-d}+\eps^2G_{15-d}\}\notag\\
 &\le C\{1+T^{-1+d/4}+\eps^2T^{-3/2+d/4}\}
       \qquad(0<T\le1).
\end{align}
Applying six horizontal derivatives to a second derivative of the
map requires control of eighth derivatives in the supremum norm.
The choice $9-d=8+1/2+\nu$ gives the one-dimensional embedding in
\eqref{s3:fractional-coefficient} while keeping $d>0$. Thus the
$H_T$ term has the integrable bound $CT^{-1+d/4}$ near zero. Indeed,
\[
 \int_{T_e}^{t_0}T^{-1+d/4}\dd T\le(4/d)t_0^{d/4},\qquad
 \eps^2\int_{T_e}^{t_0}T^{-3/2+d/4}\dd T
 \le C_d\eps^2 T_e^{-1/2+d/4}=C_{d,\Rr}\eps^d L^{-1/2+d/4}.
\]
The integral for $\eps^2\chi_T$ still needs the positive lower limit. Adding the constant
term proves \eqref{s3:coefficient-variation}. After time one
\eqref{s3:jet-bound} gives exponential decay.

\emph{3. Estimate the complete sixth-order load.}
Sum \eqref{s3:family-bounds} for $\ell=0$, $0\le i\le6$.
Monotonicity in the Sobolev index gives \eqref{s3:horizontal-load-count}
for the entire square sum. By \eqref{s3:nine-derivative-tail},
\begin{align}\label{s3:horizontal-cutoff-power}
 \int_{T_e}^\infty e^{\omega T}r_6^2\dd T
 &\le C\sum_j\eps^{8+2j}\int_{T_e}^\infty e^{\omega T}G_{13+j}^2\dd T
 \le C\sum_j\eps^{8+2j}(1+T_e^{-1-j/2})\notag\\
 &=C\sum_j(\eps^{8+2j}+\Rr^{-1-j/2}\eps^4L^{-1-j/2})
 \le C_{\Rr}(\eps^8+\eps^4/L).
\end{align}
This $L^{-1}$ comes from smoothing of the film, independently of the
relaxation of the initial velocity.

For $0\le i\le6$ apply Lemma~\ref{s3:count} to
$\partial_X^i z_A,\partial_X^i\partial_Y z_A,\eps\partial_X^{i+1}z_A$.
The $\eps$ on $w^{\mathrm a}$ compensates its extra derivative. The scaled
horizontal derivative and the normal derivative after composition
preserve the count, giving $3+i\le9$. A plain $\partial_T$ on $z_A$
costs four more, and multiplication by $\alpha=\Rr\eps^4$ gives the
acceleration bound in \eqref{s3:horizontal-profile-count}.
For $T\ge c\alpha$, \eqref{s3:nine-derivative-point} bounds
$\eps^jG_{9+j}$ and $\eps^{4+j}G_{13+j}$ by $C_ce^{-\omega T/2}$,
since $\eps\rho^{-1/4}\le C_c$. This proves \eqref{s3:high-profile-bound}.
\end{proof}

\begin{corollary}[Reference estimates at the prescribed entrance time]
\label{s3:entry-reference}
Let $L\ge1$, $T_e=\alpha L\le1$. We have
\begin{equation}\label{s3:entry-low}
 \begin{gathered}
 A\in C([0,1];V),\qquad \Delta q\in C([0,1];H^2),\\
 \norm{b_T(T)}_{H^3}+\norm{A(T)}_V+\eps^{-4}\norm{\Delta q(T)}_{H^2}
 \le C,\\
 \norm{b(T)-h_0}_{H^3}\le CT,\qquad
 \norm{b(T)-h_0}_{H^7}\le C(\sqrt T+\eps^2)
 \qquad (0\le T\le1).
 \end{gathered}
\end{equation}
At the entrance time,
\begin{equation}\label{s3:entry-high}
 \begin{gathered}
 \norm{b(T_e)-h_0}_{H^3}\le C\alpha L,\qquad
 \norm{b(T_e)-h_0}_{H^7}\le C_{\Rr}\eps^2(1+\sqrt L),\\
 \norm{A(T_e)}_{H_X^6}+\norm{A(T_e)}_V\le C.
 \end{gathered}
\end{equation}
The weighted derivative satisfies
\begin{equation}\label{s3:entry-jets}
 \norm{\Lambda_\kappa A(T)}_H\le C\kappa\eps^2 e^{-\omega_1 T},
                   \qquad T\ge\alpha/2.
\end{equation}
The order-zero static complete load obeys
\begin{equation}\label{s3:static-entry-load}
 s_0(T_e):=\norm{a_b(A,\cdot)-\ell_b}_{V^*}\le C\eps^4.
\end{equation}
The derivative in \eqref{s3:entry-jets} is taken on the positive-time reference trajectory.
\end{corollary}
\begin{proof}
The exact kinematic flux equation is
\begin{equation}\label{s3:entry-parent}
 b_T=-\partial_X\{q_0[H]+\eps^2(a\chi_{XXX}+d\chi+q_2[H])\}.
\end{equation}
In this equation $a=H^3/3$ and $d=H^2H_{XXX}$, as in
\eqref{s3:chi-eq}. Its order-three norm is bounded by
$C(G_7+\eps^2G_9)\le C$ from time zero. Therefore
\begin{equation}\label{s3:entry-low-estimate}
 \norm{b(T)-h_0}_{H^3}
 \le\int_0^T\norm{b_T(s)}_{H^3}\dd s\le CT.
\end{equation}
For continuity from zero use $H\in CH^9$, $\chi\in CH^7$ and
$b\in CH^7$. In \eqref{s3:Delta} the highest raw derivative in either
integrand is five. Taking two further derivatives therefore uses at
most seven on $\chi$ or $H$, with continuous products in $H^2$ by
the one-dimensional algebra property. This proves the asserted
$\Delta q$ bound and continuity. The coefficients of $a_0[b],a_2[b]$
and $\Delta q\rho_b$ are in $CH^2$, those of $w^{\mathrm a}$ in $CH^1$.
By the extension bounds for $b-h_0$ and \eqref{s3:Piola},
$z_A,\partial_Yz_A,\eps\partial_Xz_A$ are continuous into $L^2$
with uniform bounds. Thus $A\in CV$.
For the order-seven displacement, \eqref{s3:jet-bound} controls
$\norm{H_T}_{H^7}$ by $CG_{11}$. The natural dissipation
\eqref{s3:weighted-estimate} with $\ell=0$ already gives
$\int_0^\infty e^{\omega T}G_{11}^2\dd T\le C$, so Cauchy--Schwarz
gives the factor $\sqrt T$ directly,
\begin{align}\label{s3:entry-displacement-parts}
 \norm{H(T)-h_0}_{H^7}
 &\le\int_0^T CG_{11}(s)\dd s
 \le C\sqrt T\left(\int_0^T G_{11}(s)^2\dd s\right)^{1/2}
 \le C\sqrt T,\notag\\
 \eps^2\norm{\chi(T)}_{H^7}&\le C\eps^2.
\end{align}
At $T=T_e$, \eqref{s3:entry-low-estimate} and
\eqref{s3:entry-displacement-parts} give the two displacement
bounds in \eqref{s3:entry-high}. The velocity bounds, including
the $H_X^6$ norm of $A(T_e)$, follow from \eqref{s3:high-profile-bound}
with $c=1$ since $T_e\ge\alpha$.

For the time derivative use the second line of
\eqref{s3:profile-dictionary} with $I=(0,1)$ and $d=0$ to obtain
\begin{equation}\label{s3:entry-time-count}
 \norm{\Lambda_\kappa A}_H
 \le C\kappa\eps^2\sum_{j=0}^{J_*}\eps^jG_{7+j}
 \le C\kappa\eps^2e^{-\omega_1T},\qquad T\ge\alpha/2.
\end{equation}
Finally, removing group $\mathrm I$ from \eqref{s3:residual-families}
leaves the static functional $a_b(A,\cdot)-\ell_b$. By
\eqref{s3:dual-I} and \eqref{s3:family-bounds},
\[
 s_0(T_e)\le C\sum_j\eps^{4+j}G_{7+j}(T_e)
 \le C\eps^4\sum_j\eps^jG_{9+j}(T_e)\le C\eps^4.
\]
This is the functional multiplied by $-\sqrt\alpha$ in the entry
Stokes comparison.
\end{proof}

\subsection{Strong body forces and complete traction}
\label{reference:strong-subsection}
The transfer in \eqref{s3:normal-transpose} requires the divergence
constraint. Differentiating after inversion of the mass matrix gives
tests $(\partial_X^a C_\phi^{-1})C_\phi z_\Phi$ with $a\ge1$,
where $C_\phi$ denotes the mass matrix on the moving strip.
They need not satisfy that constraint. Pressure recovery and localized
acceleration tests also use the two body forces directly. Since
$z_\Phi=(P,\eps Q)$, their pairing is
$f_PP+f_QQ=(f_P,\eps^{-1}f_Q)\cdot z_\Phi$.
This accounts for the inverse power of $\eps$ in the following norms.

\begin{definition}[Strong residual norms]\label{reference:strong-norms}
Let $f_P,f_Q,\tau_A,\nu_A$ be the four explicit functions in
\eqref{s3:effective-load}. For strip fields the integer norm
$L_Y^2H_X^q$ uses the sum of squared horizontal derivative norms
through order $q$, as in \eqref{s2:norms}. On the top we use
$H^q(\TT)$. For an integer $q\ge0$, set
\begin{align}\label{reference:strong-norm-def}
 r_{q,H}&=\norm{f_P}_{L_Y^2H_X^q}+\eps^{-1}\norm{f_Q}_{L_Y^2H_X^q},\notag\\
 r_{0,\mathrm{str}}&=r_{0,H}+\norm{\tau_A}_{H^1}
                                      +\eps^{-1}\norm{\nu_A}_{H^1},\\
 r_{5,\mathrm{com}}&=r_{5,H}
       +\norm{\tau_A}_{H_X^5H_\eps^{1/2}}
       +\eps^{-1}\norm{\nu_A}_{H_X^5H_\eps^{1/2}}.\notag
\end{align}
The last two norms are surface norms, defined by
\begin{equation}\label{reference:scaled-half-definition}
 \norm g_{H_X^qH_\eps^{1/2}}^2
 =\sum_{k\in\mathbb Z}(1+k^2)^q(1+\eps^2k^2)^{1/2}|\widehat g(k)|^2.
\end{equation}
The low Stokes estimate uses $r_{0,\mathrm{str}}$, and the pressure
due to body forces uses $r_{5,H}$. The inverse-mass commutators use
$r_{5,\mathrm{com}}$, including the traction, once one horizontal
derivative falls on the matrix.
The norm $r_{6,H}$ measures the six derivatives of the body force needed
in a localized acceleration test.
\end{definition}

\begin{proposition}[Strong reference residuals]
\label{reference:strong-residuals}
Fix the class \eqref{s3:uniform-class}.
There is a finite integer $J_*$, independent of the initial velocity and
of $\eps$, such that, for $0\le q\le6$ and $T>0$,
\begin{align}\label{reference:component-count}
 \norm{f_P}_{L_Y^2H_X^q}+\norm{\tau_A}_{H^q}
 &\le C\sum_{j=0}^{J_*}\eps^{4+j}G_{q+7+j},\notag\\
 \norm{f_Q}_{L_Y^2H_X^q}+\norm{\nu_A}_{H^q}
 &\le C\sum_{j=0}^{J_*}\eps^{4+j}G_{q+6+j}.
\end{align}
Consequently
\begin{equation}\label{s3:strong-body}
 r_{q,H}\le C\sum_{j=0}^{J_*}
    (\eps^{3+j}G_{q+6+j}+\eps^{4+j}G_{q+7+j}).
\end{equation}
In particular,
\begin{align}\label{reference:strong-count}
 r_{0,\mathrm{str}}&\le C\sum_{j=0}^{J_*}
             \{\eps^{3+j}G_{7+j}+\eps^{4+j}G_{8+j}\},\notag\\
 r_{5,H}&\le C\sum_{j=0}^{J_*}
             \{\eps^{3+j}G_{11+j}+\eps^{4+j}G_{12+j}\},\\
 r_{6,H}&\le C\sum_{j=0}^{J_*}
             \{\eps^{3+j}G_{12+j}+\eps^{4+j}G_{13+j}\}.\notag
\end{align}
The half-order traction in \eqref{reference:strong-norm-def} satisfies
the explicit estimate
\begin{align}\label{reference:half-trace-bound}
 r_{5,\mathrm{com}}^2\le C\{&r_{5,H}^2+\norm{\tau_A}_{H^5}^2
       +\eps\norm{\tau_A}_{H^5}\norm{\tau_A}_{H^6}\notag\\
       &+\eps^{-2}\norm{\nu_A}_{H^5}^2
       +\eps^{-1}\norm{\nu_A}_{H^5}\norm{\nu_A}_{H^6}\}.
\end{align}
Alternatively,
\begin{equation}\label{s3:half-direct}
 r_{5,\mathrm{com}}^2\le C\big(
 r_{5,H}^2+\norm{\tau_A}_{H^5}^2+\eps^2\norm{\tau_A}_{H^6}^2
 +\eps^{-2}\norm{\nu_A}_{H^5}^2+\norm{\nu_A}_{H^6}^2\big).
\end{equation}
Both follow from
\begin{equation}\label{reference:half-trace-calculation}
 \norm g_{H_X^5H_\eps^{1/2}}^2
 \le\norm g_{H^5}^2+
 \min\{\eps\norm g_{H^5}\norm g_{H^6},\eps^2\norm g_{H^6}^2\}.
\end{equation}
All constants depend only on the fixed reference class and $\Rr$.
\end{proposition}
\begin{proof}
Sum over the groups in \eqref{s3:p-count} and \eqref{s3:q-count} at
$\ell=0$ for $0\le i\le q$, without transferring any derivative.
Summing and using monotonicity gives \eqref{reference:component-count}.
Multiplying the vertical body force by $\eps^{-1}$ yields
\eqref{s3:strong-body}. Take $q=5,6$ for the body terms and
orders zero in the body and one on the surface for $r_{0,\mathrm{str}}$
to obtain \eqref{reference:strong-count}.

We illustrate the derivative count for the two strong body forces at
orders five and six. In each of the two products below we first
examine the term in which all exterior horizontal derivatives fall
on the differentiated height factor. This shows how the $\eps^2$
in $b$ compensates for the two fewer initial derivatives of $\chi$.
The coefficient of $b_{XXXXX}$ in the horizontal profile
\eqref{s3:a2-integral} is
\begin{equation}\label{reference:a2-highest}
 a_2[b]=C_5(b,z)\partial_X^5b+\mathcal P_{\le4}[b],\qquad
 C_5(b,z)=\tfrac32b^3z-\tfrac14b^2z^2-\tfrac13bz^3+\tfrac1{12}z^4.
\end{equation}
Here $\mathcal P_{\le4}$ is the sum of the other polynomial terms in
\eqref{s3:a2-integral}. Every derivative on an individual $b$ factor
in this sum is at most four. Its total raw derivative order is five,
just as for the displayed term. Indeed
$(C_5)_{zz}=z^2-2bz-b^2/2$, $C_5(b,0)=0$ and
$(C_5)_z(b,b)=b^3/3$, the fifth-derivative data in
\eqref{s3:a2-problem}. Also $\int_0^b C_5(b,z)\dd z=3b^5/5$,
as in \eqref{s3:q2}. The horizontal term of \eqref{s3:static-bulk}
and the part of the scaled vertical force containing $w_2$ give,
using $(w_2)_z=-(a_2)_X$,
\[
 -\eps^4\partial_X^2a_2,
 \qquad -\eps^{-1}\eps^4(w_2)_{zz}
                 =\eps^3\partial_X(a_2)_z.
\]
For $q=5,6$, their complete product partitions on the displayed leading
term are
\begin{align}\label{reference:highest-chi-partitions}
 -\eps^4\partial_X^{q+2}(C_5\partial_X^5b)
   &=-\eps^4\sum_{a=0}^{q+2}\binom{q+2}{a}
                 (\partial_X^aC_5)\partial_X^{q+7-a}b,\notag\\
 \eps^3\partial_X^{q+1}((C_5)_z\partial_X^5b)
   &=\eps^3\sum_{a=0}^{q+1}\binom{q+1}{a}
                 (\partial_X^a(C_5)_z)\partial_X^{q+6-a}b.
\end{align}
In the $a=0$ endpoints the $\eps^2\chi$ part of $b$ is exactly
\begin{equation}\label{reference:highest-chi-endpoint}
 -\eps^6C_5\partial_X^{q+7}\chi,
 \qquad \eps^5(C_5)_z\partial_X^{q+6}\chi.
\end{equation}
Since $C_5,(C_5)_z$ are uniformly bounded, \eqref{s3:G} gives
\[
 \norm{\eps^6 C_5\partial_X^{q+7}\chi}_2\le C\eps^6G_{q+9},\qquad
 \norm{\eps^5(C_5)_z\partial_X^{q+6}\chi}_2\le C\eps^5G_{q+8}.
\]
The two endpoints in \eqref{reference:highest-chi-endpoint}
are examples with $j=2$ in \eqref{s3:strong-body}.
A higher derivative occurs in the term $-\eps^6(w_2)_{XX}$ of
\eqref{s3:static-bulk}. Multiplying by the vertical weight $\eps^{-1}$
and taking $q$ horizontal derivatives at fixed $z$ gives
\[
 -\eps^5\partial_X^{q+2}w_2
 =\eps^5\int_0^z\partial_X^{q+3}a_2[b](X,s)\dd s .
\]
One endpoint in this product expansion is
\[
 \eps^7\left(\int_0^z C_5(b,s)\dd s\right)\partial_X^{q+8}\chi,
 \qquad \eps^7\norm{\chi}_{H^{q+8}}\le\eps^7G_{q+10}.
\]
This contributes to $j=4$ in the vertical estimate
\eqref{s3:strong-body}. It has two more horizontal derivatives
and two more powers of $\eps$ than the vertical term of
\eqref{reference:highest-chi-endpoint}. Lemma~\ref{s3:count}
covers the other allocations, including derivatives on the coefficients
or the evaluation map. We integrate all these terms below using
\eqref{reference:tail-power-rule}.

Finally $\sqrt{1+\eps^2k^2}$ is bounded both by $1+\eps|k|$
and by $1+\eps^2k^2$. In the first case Cauchy--Schwarz bounds
$\sum_k(1+k^2)^5|k||\widehat g(k)|^2$ by
$\norm g_{H^5}\norm g_{H^6}$. The second case uses
$k^2\le1+k^2$. This proves \eqref{reference:half-trace-calculation}.
Apply the two bounds to $\tau_A,\eps^{-1}\nu_A$ to get respectively
\eqref{reference:half-trace-bound} and \eqref{s3:half-direct}.
\end{proof}

\begin{proposition}[Integrated strong residuals]
\label{reference:strong-time-bounds}
Let $L\ge1$, $T_e=\alpha L\le1$ and $0<\beta\le\omega$, with
$\omega$ as in \eqref{s3:nine-derivative-tail}. Then
\begin{align}\label{reference:strong-time-low}
 \int_{T_e}^\infty e^{\beta(T-T_e)}
       (r_{0,\mathrm{str}}^2+r_{5,H}^2+r_{5,\mathrm{com}}^2)\dd T
       &\le C\eps^6,\\
 \int_{T_e}^\infty e^{\beta(T-T_e)}r_{6,H}^2\dd T
       &\le C(\eps^6+\eps^4L^{-1/2}).
       \label{reference:strong-time-six}
\end{align}
More precisely, write
$[u]_q=\int_{T_e}^\infty e^{\beta(T-T_e)}\norm u_{H^q}^2\dd T$.
The two traction components satisfy
\begin{equation}\label{reference:traction-four-bounds}
\begin{aligned}
 [\nu_A]_5&\le C\eps^8,&
 [\nu_A]_6&\le C(\eps^8+\eps^6L^{-1/2}),\\
 [\tau_A]_5&\le C(\eps^8+\eps^6L^{-1/2}),&
 [\tau_A]_6&\le C(\eps^8+\eps^4/L).
\end{aligned}
\end{equation}
The combination entering the normal pressure satisfies
\begin{equation}\label{reference:pressure-traction-time}
 \int_{T_e}^\infty e^{\beta(T-T_e)}
     (\norm{\nu_A}_{H^6}^2+\eps^4\norm{\tau_A}_{H^6}^2)\dd T
 \le C(\eps^8+\eps^6L^{-1/2}+\eps^8/L)\le C\eps^6.
\end{equation}
The constants are uniform for the fixed reference class and $\Rr$.
\end{proposition}
\begin{proof}
Write $\norm F_{2,\beta}^2=\int_{T_e}^\infty
e^{\beta(T-T_e)}|F(T)|^2\dd T$. The natural dissipation and the
weighted higher dissipation in \eqref{s3:nine-derivative-tail} give
\begin{equation}\label{reference:tail-power-rule}
 \norm{\eps^{p+j}G_{d+j}}_{2,\beta}^2
 \le C\eps^{2p+2j}
       \{1+(\Rr\eps^4L)^{-(d+j-11)_+/2}\}.
\end{equation}
Order eleven is the natural dissipation order and requires no
pointwise integration. For $d+j>11$ we use
\[
 \eps^{2p+2j}T_e^{-(d+j-11)/2}
 =(\Rr L)^{-(d+j-11)/2}\eps^{22-2(d-p)} .
\]
In particular the extra $j$ cancels in the power of $\eps$.

\emph{Representative correction terms and the full body-force estimates.}
For \eqref{reference:highest-chi-endpoint}, take $(p,d)=(6,q+9)$
and $(5,q+8)$ with $j=0$, $q=5,6$. We get
\begin{align*}
 \norm{\eps^6G_{q+9}}_{2,\beta}^2
 &\le C\eps^{12}(1+T_e^{-(q-2)/2})
 \le C_{\Rr}(\eps^{12}+\eps^{16-2q}L^{-(q-2)/2}),\\
 \norm{\eps^5G_{q+8}}_{2,\beta}^2
 &\le C\eps^{10}(1+T_e^{-(q-3)/2})
 \le C_{\Rr}(\eps^{10}+\eps^{16-2q}L^{-(q-3)/2}).
\end{align*}
The resulting upper bounds are
\begin{equation}\label{reference:highest-chi-time}
\begin{array}{c|cc}
 q&\displaystyle\int_{T_e}^\infty e^{\beta(T-T_e)}
                        \eps^{12}G_{q+9}^2\dd T
  &\displaystyle\int_{T_e}^\infty e^{\beta(T-T_e)}
                        \eps^{10}G_{q+8}^2\dd T\\ \hline
 5&C(\eps^{12}+\eps^6L^{-3/2})
       &C(\eps^{10}+\eps^6L^{-1})\\
 6&C(\eps^{12}+\eps^4L^{-2})
       &C(\eps^{10}+\eps^4L^{-3/2})
\end{array}
\end{equation}

In \eqref{s3:strong-body}, $n_\chi$ substitutions of $\eps^2\chi$
alone give $j=2n_\chi$. Other terms can also contain extra static powers
or extension multipliers. For all these partitions the horizontal
and vertical pairs $(4,q+7),(3,q+6)$ have the same difference $q+3$.
Applying \eqref{reference:tail-power-rule} to the finite sums gives
\begin{align}
 \norm{r_{5,H}}_{2,\beta}^2
 &\le C\sum_j\big[\eps^{6+2j}(1+T_e^{-j/2})
       +\eps^{8+2j}(1+T_e^{-(1+j)/2})\big]\notag\\
 &\le C_{\Rr}\sum_j\big[\eps^{6+2j}+\eps^6L^{-j/2}
       +\eps^{8+2j}+\eps^6L^{-(1+j)/2}\big]\le C_{\Rr}\eps^6,
       \label{reference:all-chi-powers}\\
 \norm{r_{6,H}}_{2,\beta}^2
 &\le C\sum_j\big[\eps^{6+2j}(1+T_e^{-(1+j)/2})
       +\eps^{8+2j}(1+T_e^{-1-j/2})\big]\notag\\
 &\le C_{\Rr}\sum_j\big[\eps^{6+2j}+\eps^4L^{-(1+j)/2}
       +\eps^{8+2j}+\eps^4L^{-1-j/2}\big]\notag\\
 &\le C_{\Rr}(\eps^6+\eps^4L^{-1/2}).\label{reference:six-cutoff}
\end{align}
For $q=5,j=0$ the first term uses $G_{11}$ directly.
The lower indices for $r_{0,\mathrm{str}}$ in
\eqref{reference:strong-count} give the same $C\eps^6$ bound.
The difference from \eqref{s3:high-horizontal-residual} comes from
the vertical force. At order six its strong scaling leads to
$\eps^6T_e^{-1/2}=\eps^4/\sqrt{\Rr L}$, whereas the weak transfer
gives $\eps^8T_e^{-1}=\eps^4/(\Rr L)$.

\emph{Traction and pressure.}
In \eqref{reference:component-count} the pairs for
$\nu_A$ and $\tau_A$ are $(4,q+6)$ and $(4,q+7)$.
Thus $d=11,12,12,13$ in the order of
\eqref{reference:traction-four-bounds}. The natural term costs
$C\eps^8$. For $d=11$ the remaining sum costs at most
$C\sum_{j>0}\eps^8 L^{-j/2}$, for $d=12$ at most
$C\sum_j\eps^6 L^{-(1+j)/2}$, and for $d=13$ at most
$C\sum_j\eps^4 L^{-1-j/2}$. This proves all four bounds.
By \eqref{s3:half-direct},
\begin{align*}
 \norm{r_{5,\mathrm{com}}}_{2,\beta}^2
 &\le C\big(\eps^6+[\tau_A]_5+\eps^2[\tau_A]_6
          +\eps^{-2}[\nu_A]_5+[\nu_A]_6\big)\\
 &\le C(\eps^6+\eps^8+\eps^6 L^{-1/2}+\eps^{10}+\eps^6/L)
 \le C\eps^6 .
\end{align*}
This completes \eqref{reference:strong-time-low}.

To explain the combination in \eqref{reference:pressure-traction-time},
put $\sigma_b=\sqrt{1+\eps^2 b_X^2}$,
$n_b=(-\eps b_X,1)/\sigma_b$ and let $\mathbf t_A$ be the complete
scaled traction residual on the unit normal. By
\eqref{s3:traction-residual} and \eqref{s3:effective-load},
\begin{align}
 \sigma_b\mathbf t_A&=(t_1,\eps^{-1}t_2)
 =-(J|_1)\tau_A e_1-\eps^{-1}\nu_A(-\eps b_X,1),\notag\\
 -\mathbf t_A\cdot n_b&=\eps^{-1}\nu_A
 -\frac{\eps(J|_1)b_X}{1+\eps^2b_X^2}\tau_A.\label{s3:normal-traction}
\end{align}
By \eqref{pressure:top-estimate}--\eqref{s2:pressure-multiplier},
the pressure multiplier $\sqrt{\eps|k|\tanh(\eps|k|)}\le\eps|k|$
introduces one further $\eps$. The $H^5$ bound for its action on
this scalar therefore uses $\norm{\nu_A}_{H^6}+\eps^2\norm{\tau_A}_{H^6}$,
with the product coefficients controlled by \eqref{s3:static-H9}.
Squaring and using
\eqref{reference:traction-four-bounds} gives
$[\nu_A]_6+\eps^4[\tau_A]_6\le
C(\eps^8+\eps^6L^{-1/2}+\eps^{12}+\eps^8/L)$, as claimed.
\end{proof}

\begin{definition}[Reference derivatives for the strong spatial estimates]
\label{reference:second-order-norm}
Set $z_A=(P_A,\eps Q_A)$,
$\mathbf w_A=(a^{\mathrm a}\circ\psi,\eps w^{\mathrm a}\circ\psi)$ and
$\Pi_A=\pi^{\mathrm a}\circ\psi$. Thus $\Pi_A=\eps p_A$ when the pressure is
written in the scaled Stokes equations. Following the convention
after \eqref{pressure:full-form}, we take ordinary horizontal norms
componentwise on already scaled vectors. In particular,
\[
 \norm{\alpha A_T}_{H_X^6}
 =\norm{\alpha\partial_T z_A}_{L_Y^2H_X^6},
 \qquad z_A=(P_A,\eps Q_A).
\]
For a scalar or an already scaled vector $f$, put
\[
 \norm f_{H_X^6H_\eps^2}
  =\sum_{a+b\le2}\eps^a
         \norm{\partial_X^a\partial_Y^bf}_{L_Y^2H_X^6},\qquad
 \norm f_{W_\eps^{2,\infty}}
  =\sum_{a+b\le2}\eps^a
         \norm{\partial_X^a\partial_Y^bf}_\infty.
\]
Define the finite reference quantity
\begin{align}\label{reference:QA2-definition}
 Q_{A,2}(T)={}&
 \sum_{f\in\{z_A,\mathbf w_A,\Pi_A\}}
    (\norm f_{H_X^6H_\eps^2}+\norm f_{W_\eps^{2,\infty}})\notag\\
 &+\norm{\alpha\partial_Tz_A}_{H_X^6}
       +\norm{\alpha\partial_Tz_A}_{L^\infty}.
\end{align}
The first line supplies the known first and second spatial derivatives in
the strong error equation, and the second supplies its reference acceleration.
\end{definition}

\begin{lemma}[Finite strong reference coefficients]
\label{reference:QA2-bound}
For $T>0$ the two parts of \eqref{reference:QA2-definition} satisfy
\begin{align}
 \sum_{f\in\{z_A,\mathbf w_A,\Pi_A\}}
 (\norm f_{H_X^6H_\eps^2}+\norm f_{W_\eps^{2,\infty}})
 &\le C\sum_{j=0}^{J_*}\eps^jG_{9+j},\label{s3:strong-space}\\
 \norm{\alpha\partial_T z_A}_{H_X^6}+\norm{\alpha\partial_T z_A}_\infty
 &\le C\sum_{j=0}^{J_*}\eps^{4+j}G_{13+j}.\label{s3:strong-acc}
\end{align}
Consequently
\begin{equation}\label{reference:QA2-count}
 Q_{A,2}(T)\le C\sum_{j=0}^{J_*}
           \{\eps^jG_{9+j}+\eps^{4+j}G_{13+j}\}.
\end{equation}
For each fixed $c>0$ it follows that
$Q_{A,2}(T)\le C_ce^{-\omega_1T}$ for $T\ge c\alpha$, for some
$\omega_1>0$ independent of $\eps$.
\end{lemma}
\begin{proof}
Beyond \eqref{s3:horizontal-profile-count} we need
$\partial_Y^2,\eps\partial_X\partial_Y,\eps^2\partial_X^2$
on both velocity representations and on $\Pi_A=\eps p_A$.
With $F=a^{\mathrm a}\circ\psi$, twice differentiating \eqref{s3:Piola} gives
\begin{align}\label{reference:second-normal-parent}
 \partial_Y^2(JF)
 &=J_{YY}F+3JJ_Y(a_z^{\mathrm a}\circ\psi)+J^3(a_{zz}^{\mathrm a}\circ\psi),\notag\\
 \partial_Y^2(\eps w^{\mathrm a}\circ\psi-G_\psi F)
 &=\eps J_Y(w_z^{\mathrm a}\circ\psi)+\eps J^2(w_{zz}^{\mathrm a}\circ\psi)
   -(G_\psi)_{YY}F\notag\\
 &\quad-(2(G_\psi)_YJ+G_\psi J_Y)(a_z^{\mathrm a}\circ\psi)
   -G_\psi J^2(a_{zz}^{\mathrm a}\circ\psi).
\end{align}
The harmonic identity supplies
$J_{YY}=-\eps^2\partial_X^2(E_\eps(b-h_0))_Y$ and
$(G_\psi)_{YY}=-\eps^3\partial_X^3E_\eps(b-h_0)$.
The other derivatives retain one or two scaled horizontal factors.
By Lemma~\ref{s3:count}, the net count is at most $3+6$.
Only a coefficient with all external derivatives can require nine
anchor derivatives. For example, use
$\norm{\partial_X^6J_{YY}}_{L_Y^\infty L_X^2}\norm F_{L_Y^2H_X^1}$
for its product with $F$. The fixed part costs at most
$C\eps^2\norm{h_0}_{H^9}$ by the symbol bound, and $F$ contributes
a decaying $CG_9$. The same allocation applies to $(G_\psi)_{YY}$.
The same chain rules applied to $\Pi_A=\pi_0[b]\circ\psi+
\eps^2\pi_2[b]\circ\psi$ start at orders two and four. They fit within
the first sum of \eqref{reference:QA2-count}. The $L^\infty$ norms
use at most two scaled derivatives and one additional horizontal and
normal derivative for Sobolev embedding, hence fit within that sum too.

For the acceleration apply \eqref{s3:jet-bound} after differentiating
\eqref{s3:Piola}. For instance
$(a_0)_T=b_{XXX,T}(bz-z^2/2)+b_{XXX}b_T z$ at fixed $z$,
and composition adds $\psi_T(a_0)_z\circ\psi$.
The cost of four orders gives $3+6+4=13$ for the mass norm.
For the supremum use one extra $X$ and $Y$ derivative at horizontal
order zero. Both bounds retain the momentum factor $\alpha$.
This proves \eqref{s3:strong-space}--\eqref{s3:strong-acc}.
Each summand has a decaying dynamic factor. At $T\ge c\alpha$ the
singular factors in \eqref{s3:nine-derivative-point} satisfy
\[
 \eps^jT^{-j/4}\le(c\Rr)^{-j/4},\qquad
 \eps^{4+j}T^{-1-j/4}\le(c\Rr)^{-1-j/4}.
\]
Combining the finite sum with these inequalities proves the decay assertion.
\end{proof}

\subsection{Comparison with the leading thin-film velocity}
\label{s3:leading-subsection}
The exact kinematics and the momentum and traction estimates for
$(A,b)$ permit the tracking argument to estimate $W=U-A$ and
$\eta=h-b$. The superscript in $A^{(0)}$ denotes the leading flux
determined by $H$ alone. We reserve $A(0)$ for the initial value of
the corrected flux. To compare the fluid velocity with the leading
thin-film profile, we use
\[
 U-A^{(0)}=W+(A-A^{(0)}),\qquad h-H=\eta+(b-H).
\]
We now estimate the two prescribed differences, independently of
existence or estimates for the Navier--Stokes solution.
\begin{lemma}[The leading-profile correction]
\label{s3:film-comparison-reference}
For a horizontal velocity polynomial $a(X,z)$ with $a(X,0)=0$
and a graph map $\psi$ with $\psi_Y>0$ and $\psi|_0=0$, set
\begin{equation}\label{s3:profile-Piola-map}
 \mathcal P_\psi[a]
 =\left(\psi_Y(a\circ\psi),
  -\left[\int_0^z a_X(X,s)\dd s\right]\circ\psi
                                -\psi_X(a\circ\psi)\right).
\end{equation}
Set
\begin{equation}\label{s3:leading-reference}
 \psi_H=Yh_0+E_\eps(H-h_0),\qquad
 A^{(0)}=\mathcal P_{\psi_H}[a_0[H]].
\end{equation}
For the class \eqref{s3:uniform-class} and sufficiently small $\eps$,
$(\psi_H)_Y\ge h_*/2$, and $A^{(0)}=(P^{(0)},Q^{(0)})$ satisfies
\begin{equation}\label{s3:leading-kin}
 P^{(0)}_X+Q^{(0)}_Y=0,\qquad A^{(0)}|_0=0,\qquad BA^{(0)}=H_T.
\end{equation}
For $T>0$,
\begin{align}
 \norm{\Delta q}_{H^2}&\le C\eps^4G_9,\qquad
 \norm{\Delta q}_{H^3}\le C\eps^4G_{10},\label{s3:flux-low}\\
 \norm{b-H}_{H^7}&=\eps^2\norm\chi_{H^7}\le\eps^2G_9,\notag\\
 \norm{b-H}_{H^7}+\norm{A-A^{(0)}}_{H_X^2}
 &\le C(\eps^2 G_9+\eps^5G_{10}).\label{s3:leading-space}
\end{align}
The $H^2$ estimate for $\Delta q$ in \eqref{s3:flux-low} extends
to $T=0$, where $\Delta q(0)=0$. For each fixed $c>0$,
\begin{equation}\label{s3:leading-profile-error}
 \norm{b-H}_{H^7}+\norm{A-A^{(0)}}_{H_X^2}
 \le C_c\eps^2 e^{-\omega_1T},\qquad T\ge c\alpha.
\end{equation}
The flux norm in this statement measures $(P,\eps Q)$, as in
Section~\ref{s2:section}.
\end{lemma}
\begin{proof}
Apply the Jacobian estimate of Proposition~\ref{s3:reference}
with $H$ in place of $b$. We obtain
\[
 \norm{(\psi_H)_Y-H}_\infty\le C\eps^2\norm{H-h_0}_{H^3},
 \qquad (\psi_H)_Y\ge h_*/2
\]
for small $\eps$. Formula \eqref{s3:piola-cancellation}
applies with $\psi_H$. Changing variables from $Y$ to $z$ gives
\[
 BA^{(0)}=-\partial_X\int_0^1P^{(0)}\dd Y
 =-\partial_X\int_0^H a_0[H]\dd z=-\partial_Xq_0[H]=H_T.
\]

For a fixed finite polynomial $a=\sum_m c_m(X)z^m$, the two scaled
components in \eqref{s3:profile-Piola-map} are
\[
 P=J\sum_m c_m\psi^m,\qquad
 \eps Q=-\eps\sum_m\frac{\partial_X c_m}{m+1}\psi^{m+1}
          -\eps\psi_X\sum_m c_m\psi^m .
\]
For either map $\psi,J,\psi_X$ are bounded in $L_Y^\infty H_X^2$
by the extension symbol, the natural $H^7$ height bound and the fixed
$H^9$ anchor. Thus the algebra property of $H^2(\TT)$ gives
\begin{equation}\label{s3:piola-low}
 \norm{\mathcal P_\psi[a]}_{H_X^2}
 \le C\sum_m(\norm{c_m}_{H^2}+\eps\norm{c_m}_{H^3}).
\end{equation}
At time zero, $\chi(0)=0$ and $\psi(0)=\psi_H(0)=Yh_0$. Hence
\[
 A(0)-A^{(0)}(0)=\eps^2\mathcal P_{Yh_0}[a_2[h_0]] .
\]
By \eqref{s3:piola-low} its $H_X^2$ norm is at most $C\eps^2$,
since the $H^3$ norms of the coefficients of $a_2[h_0]$ use at most
eight derivatives of $h_0$. This estimate uses no $G_{10}(0)$.

At positive times the references differ in both the map and the velocity polynomial.
Separate the map change, the change of the leading profile, the second
Stokes profile and the correction enforcing the exact flux,
in that order. Linearity at a fixed map gives
\begin{align}\label{s3:four-profile-parts}
 A-A^{(0)}={}&
 \underbrace{(\mathcal P_\psi-\mathcal P_{\psi_H})[a_0[H]]}_{\mathrm I}
 +\underbrace{\mathcal P_\psi[a_0[b]-a_0[H]]}_{\mathrm {II}}\notag\\
 &+\underbrace{\eps^2\mathcal P_\psi[a_2[b]]}_{\mathrm {III}}
 +\underbrace{\mathcal P_\psi[\Delta q\rho_b]}_{\mathrm {IV}}.
\end{align}
In $\mathrm I$ the anchor cancels, so $\psi-\psi_H=\eps^2E_\eps\chi$.
With $J_H=(\psi_H)_Y$ the symbol bound yields
\[
 \norm{(\psi-\psi_H,J-J_H,\psi_X-(\psi_H)_X)}_{L_Y^\infty H_X^2}
 \le C\eps^2\norm\chi_{H^3}.
\]
Writing $a=a_0[H]$, the horizontal difference is
$(J-J_H)(a\circ\psi)+J_H(a\circ\psi-a\circ\psi_H)$, where
\[
 a_0[H](X,\psi)-a_0[H](X,\psi_H)
 =\eps^2E_\eps\chi\int_0^1
      (a_0[H])_z(X,\psi_H+\theta\eps^2E_\eps\chi)\dd\theta.
\]
The same path integral applies to $-\int_0^z a_X\dd s$, and the
product difference with $\psi_X$ retains the factor $\eps$.
The coefficients of both polynomials are bounded in $H^2$ by
the natural norms. Hence $\norm{\mathrm I}_{H_X^2}\le C\eps^2G_9$.
The polynomial difference in $\mathrm{II}$ is
\begin{equation}\label{s3:leading-polynomial-difference}
 a_0[b]-a_0[H]
 =\eps^2\{\chi_{XXX}(Hz-z^2/2)+H_{XXX}\chi z\}
      +\eps^4\chi\chi_{XXX}z.
\end{equation}
The $H^2$ coefficient norms use at most five derivatives of $\chi$,
and the additional derivative in the vertical component uses six.
Applying \eqref{s3:piola-low} therefore gives
\begin{equation}\label{s3:profile-first-pair}
 \norm{\mathrm I}_{H_X^2}+\norm{\mathrm {II}}_{H_X^2}
 \le C\eps^2G_9.
\end{equation}
The formula \eqref{s3:a2-integral} for the horizontal profile $a_2$
contains at most five horizontal derivatives of its height. The
vertical velocity in \eqref{s3:a2-problem} takes one more horizontal
derivative and carries the additional factor $\eps$. Including the
two tested horizontal derivatives therefore gives
\begin{align}\label{s3:profile-second-correction}
 \norm{\mathrm {III}}_{H_X^2}
 &\le C\eps^2(\norm{b-\bar h}_{H^7}+\eps\norm{b-\bar h}_{H^8})\notag\\
 &\le C\eps^2\big(\norm{H-\bar h}_{H^7}+\eps^2\norm\chi_{H^7}
           +\eps\norm{H-\bar h}_{H^8}+\eps^3\norm\chi_{H^8}\big)\notag\\
 &\le C\eps^2(G_9+\eps^3G_{10}).
\end{align}
Only the extra derivative in the vertical component requires $G_{10}$.

For $\mathrm {IV}$ keep $\beta_\theta=H+\theta\eps^2\chi$ intact in
\eqref{s3:Delta}. The two integrands have total derivative orders
three and five. Apply \eqref{reference:raw-product-bound}
to $\beta_\theta-\bar h,\chi$ after expanding off the constant mean.
For $r=2,3$ the total order is at most $r+5$, giving
\[
 \norm{\Delta q}_{H^r}\le C\eps^4
 \big(\norm{H-\bar h}_{H^{r+5}}+\norm\chi_{H^{r+5}}\big).
\]
This proves \eqref{s3:flux-low}, including the $H^2$ initial trace.
Since $\rho_b=3z/b^2-3z^2/(2b^3)$ and $b^{-1}$ has uniformly bounded
$H^3$ norm, \eqref{s3:piola-low} gives
\begin{equation}\label{s3:profile-flux-correction}
 \norm{\mathrm {IV}}_{H_X^2}
 \le C(\norm{\Delta q}_{H^2}+\eps\norm{\Delta q}_{H^3})
 \le C\eps^4(G_9+\eps G_{10}).
\end{equation}
Adding \eqref{s3:profile-first-pair}--\eqref{s3:profile-flux-correction}
and using $b-H=\eps^2\chi$ gives \eqref{s3:leading-space}.
By \eqref{s3:nine-derivative-point}, $G_9\le Ce^{-\omega T/2}$ and
\begin{equation}\label{s3:extra-correction-cutoff}
 \eps G_{10}(T)\le C\eps e^{-\omega T/2}(1+\rho(T)^{-1/4}),
 \qquad \eps T_e^{-1/4}=\Rr^{-1/4}L^{-1/4}.
\end{equation}
On $c\alpha\le T\le1$ we have $\eps T^{-1/4}\le(c\Rr)^{-1/4}$.
For $T\ge1$ use $\rho=1$. Thus $\eps^2G_9+\eps^4(\eps G_{10})
\le C_c(\eps^2+\eps^4)e^{-\omega T/2}$, proving
\eqref{s3:leading-profile-error}.
\end{proof}

The comparison of the two prescribed fields holds for $T\ge c\alpha$.
The estimate for the fluid solution in \eqref{fg2:film-velocity}
starts at $T_e=\alpha L$, after the relaxation interval of
Section~\ref{s4:section}, and uses the transport defined in
\eqref{fg2:leading-transport}. The strip flux pair transports the
leading velocity from the graph of $H$ to the actual fluid domain.
Both velocities are reconstructed by the same actual map $\phi$, so
\[
 (u^{\rm phys}-u_0^{\rm film})\circ F_\phi
 =\frac{\alpha}{\eps} R_\phi(z_W+z_A-z_{A^{(0)}}).
\]
The estimate on the actual multiplier $R_\phi$ and the bound for $W$
are supplied in Section~\ref{s5:section}.

\clearpage\section{Relaxation from Natural Initial Velocities}\label{s4:section}

Viscosity must damp a velocity which can initially exceed the lubrication
scale by two powers of $\eps$. Even a rapidly decaying velocity can
displace the surface appreciably through its time-integrated flux.
We estimate both effects on the existing interval of a compatible strong
solution. Section~\ref{s6:section} uses the whole-interval bound
\eqref{n2-entry:main-spatial} to continue the solution and treats the
full class of natural data. At the same prescribed time,
\eqref{s4:entry-budget} and \eqref{s4:sharp-entry-target} of
Theorem~\ref{entry:existing} start the two estimates of
Section~\ref{s5:section}.

\subsection{The initial scale and the two entrance estimates}\label{s4:data}

\begin{definition}[Initial velocities and reference]\label{s4:data-definition}
Fix the positive graph $h_0\in H^9$ and the corrected reference of
Section~\ref{s3:section}. Fix $\Rr>0$, the reference class (including
its mean, positivity margins and initial norm bound), and $K\ge1$
large enough that, for some $h_->0$,
\[
 h_0\ge h_-,\quad h_-^{-1}+\norm{h_0}_{H^9}\le K,\qquad
 \sup_{0\le T\le1}(\norm{b(T)}_{H^3}+\norm{A(T)}_V)\le K .
\]
We include in $K$ the uniform constants of the reference estimates.
After fixing these bounds, choose
$\bar e\le\min\{1,e_0(K,h_-/2)\}$ as in
Proposition~\ref{pressure:local-graph}, small enough that $\norm{\xi}_{H^7}\le\bar e$
implies $J,h\ge h_-/2$ by \eqref{s2:first-extension} and horizontal
embedding. Throughout this neighborhood $C_K$ can depend on these fixed
bounds, $\Rr$, the strip and the fixed cutoff. It is independent of
$\eps,\delta$, any smaller neighborhood and additional high norms of
the initial data. Set
\begin{equation}\label{s4:natural-data}
 \alpha=\Rr\eps^4,\qquad T=\alpha\tau,\qquad
 v=\sqrt\alpha U,\qquad
 \norm{v_0}_{H_X^6}+\norm{v_0}_V\le\delta.
\end{equation}
The reference velocity is the vector $A=(P_A,Q_A)$ in
Definition~\ref{reference:definition}, with its components given
by \eqref{s3:Piola};
its surface $b=H+\eps^2\chi$ is defined in
\eqref{s3:reference-def}, and $b_T=BA$.
We use the same reference throughout and write
\[
 \xi=h-h_0,\qquad \eta=h-b,\qquad W=U-A.
\]
The physical velocity satisfies
\begin{equation}\label{entry:physical-scale}
 u^{\rm phys}(0)\circ F_{\phi_0}
       =\sqrt{\Rr}\,\eps R_{\phi_0}z_{v_0}.
\end{equation}
For the initial velocity and the corrected reference velocity $u_A$
of Section~\ref{s1:section}, the two physical scales are
\[
 \begin{aligned}
 \norm{u^{\rm phys}(0)\circ F_{\phi_0}}_{L_Y^2H_X^6}
 &\le C_K\sqrt{\Rr}\,\eps\delta,\\
 \norm{u_A\circ F_\phi}_{L^2(\cS)}
 &\le C_K(\alpha/\eps)\norm A_V\le C_K\Rr\eps^3.
 \end{aligned}
\]
Here $F_\phi$ in the second line is the reference chart.
Indeed $M_h(v,v)=\alpha M_h(U,U)$ is the kinetic energy on the
scale of the surface energy, while $\sqrt\alpha A=O_K(\eps^2)$.
The bound allows $\delta$ to be a fixed small constant.
\end{definition}

\begin{definition}[Quantities on an initial interval]\label{s4:spatial-definition}
For $0<t$ in the fast-time existence interval, put
\begin{equation}\label{s4:spatial-budget}
 X_6(t)^2=\sup_{0\le s\le t}
       \{\norm{v(s)}_{H_X^6}^2+\norm{\xi(s)}_{H^7}^2\}
       +\int_0^t\{\norm v_{V_X^6}^2+\alpha Z_6(\xi)^2\}\dd s.
\end{equation}
The norms $H_X^r,V_X^r$ and the surface quantity $Z_r$ are those of
Section~\ref{s2:section}. For an already scaled vector $z$, horizontal
Sobolev norms are applied componentwise without further scaling,
\[
 \norm z_{H_X^r}^2=\sum_{j=0}^r\norm{\partial_X^jz}_{L^2(\cS)}^2,
 \qquad \norm{z_v}_{H_X^r}=\norm v_{H_X^r}.
\]
We abbreviate
\[
 \begin{aligned}
 M_r^{\mathrm{vel}}(t)&=\sup_{0\le s\le t}\norm{v(s)}_{H_X^r},
 &B_r&=\norm v_{L^2(0,t;V_X^r)},\\
 V_*&=\sup_{[0,t]}\norm v_V,
 &A_0&=\norm{v_\tau}_{L^2(0,t;H)},\\
 e&=\sup_{[0,t]}\norm\xi_{H^7},
 &S&=\sqrt\alpha\norm{Z_6(\xi)}_{L^2(0,t)}.
 \end{aligned}
\]
We omit the argument when the interval is clear.
The two time-weighted quantities needed for the wall calculation are
\begin{equation}\label{entry:J0S1}
 J_0^{\mathrm{acc}}(t)=\sup_{0\le s\le t}\norm{s v_s}_H
                +\norm{\tau v_\tau}_{L^2(0,t;V)},\qquad
 S_1(t)=\sup_{0<s\le t}\sqrt s\,\norm{v(s)}_{V_X^1}.
\end{equation}
For a density $F$ or a functional on $V$, a subscript $r,H^*$ or
$r,V^*$ denotes the square sum of its horizontal derivatives through
order $r$. In the latter case $(\partial_X^jF)(\Phi)=(-1)^jF(\partial_X^j\Phi)$. Such a bound specifies the number of derivatives on the
test function; each occurrence below is obtained from its displayed
integral formula.
\end{definition}

\begin{theorem}[Relaxation on existing strong intervals]
\label{entry:existing}\label{s4:entry-theorem}\label{n2-entry:theorem}
There are $L_*\ge1$, $\delta_*>0$, $\eps_*>0$, and $C_K$, depending
only on the fixed class above and $\Rr$, with the following property.
Let a compatible strong solution have the initial data
\eqref{s4:natural-data}, where $\delta\le\delta_*$ and
$0<\eps\le\eps_*$. Define
\begin{equation}\label{s4:entry-time}
 L=L_*(1+|\log\eps|),\qquad T_e=\alpha L\le1.
\end{equation}
After fixing $L_*$ we also require $\sqrt\alpha L\le1$, which
holds for all sufficiently small $\eps$.
On every part $[0,t]$ of its existing interval with $t\le L$, its
geometry stays in the positive class and
\begin{equation}\label{n2-entry:main-spatial}
 X_6(t)\le C_K(\delta+\sqrt\alpha LK),\qquad
 V_*^2+A_0^2\le C_K(\delta^2+\alpha LK^2).
\end{equation}
If the interval reaches $L$, the same solution satisfies
\begin{align}\label{s4:entry-budget}
 E_\kappa(T_e)&\le C_K\alpha b_\eps(\delta),\\
 \alpha\norm{W(T_e)}_{H_X^6}^2+\norm{\eta(T_e)}_{H^7}^2
 &\le C_K\{\delta^2/L+\eps^4(1+L)\}.
 \label{s4:sharp-entry-target}
\end{align}
Here
\begin{equation}\label{entry:beps}
 b_\eps(\delta)=\delta^2+\eps^2(1+\delta L^2)+\eps^4L^3
      +\eps^{4/3}[\delta+\eps^2(1+L)]^{2/3},
\end{equation}
and the mixed energy is
\begin{equation}\label{s4:entry-energy}
 E_\kappa=\sum_{j+2\ell\le2}\omega_{j,\ell}
    \{\alpha\norm{\partial_X^j\Lambda_\kappa^\ell W}_H^2
              +\norm{\partial_X^j\Lambda_\kappa^\ell\eta}_{H^1}^2\}.
\end{equation}
Here $0<\kappa\le1$ is fixed, $c_\kappa=\kappa\eps^2$,
$\Lambda_\kappa=c_\kappa\partial_T=(c_\kappa/\alpha)\partial_\tau$,
and $\omega_{j,\ell}=\vartheta^{j+2(1-\ell)}$ as in
\eqref{s1:time-weight}--\eqref{s1:mixed-norms},
Definition~\ref{s5:error-definition} and Proposition~\ref{s5:mixed-energy}.
\end{theorem}

Two time weights first recover the acceleration and one horizontal
derivative in the viscous norm at positive times. At order six we
invert the mass matrix before differentiating, to avoid high derivatives
of the acceleration. This introduces pressure. It also differentiates
the extension Hessian on both sides of the viscous form. We estimate
the term on the velocity side by surface dissipation and integrate
horizontally on the test side.

The bottom pressure depends on a normal velocity derivative. We recover
this derivative near the wall and combine the pressure equation with a
localized acceleration test there. The ordinary velocity test and a
stationary Stokes response then give dissipation of velocity and surface
together. We can now estimate the low-order decay up to the persistent
capillary forcing and integrate the flux. At $L$ a stationary estimate
and interpolation yield the mixed error. To obtain the additional
$L^{-1}$ in the squared sixth-order error, we compare the evolution
with a linear one at the initial geometry.

\subsection{The equation and the first time-weighted tests}\label{s4:first-window}

The actual equation in flux coordinates is
\begin{equation}\label{s4:finite-equation}
 M_h(v_\tau,\Phi)+a_h(v,\Phi)
      =\sqrt\alpha\ell_h(\Phi)
          -\sqrt\alpha\mathcal N_\phi(v,v;\Phi),\qquad
 h_\tau=\sqrt\alpha Bv,\qquad\Phi\in V.
\end{equation}
In the notation of \eqref{s2:transport} put $q_a=E_\eps Ba$,
$\Gamma_a=Q_a-q_a$ and $a^\flat=R_\phi z_a$. Explicitly,
\[
 \ell_h(\Phi)=\int_\TT\kappa_\eps(h) B\Phi,\qquad
 \mathcal N_\phi(a,c;\Phi)=\int_\cS\mathbf N_\phi(a,c)\cdot z_\Phi ,
\]
\begin{equation}\label{s4:strong-density}
 \mathbf N_\phi(a,c)=R_\phi^{\mathsf T}
  \{JD_\phi R_\phi[q_a]z_c+P_a\partial_X(c^\flat)
                     +\Gamma_a\partial_Y(c^\flat)\}.
\end{equation}
The first term accounts for the moving reconstruction. The last two
transport $c^\flat$ with relative vertical flux zero on both boundaries.
We use this density on general vector tests. In the strong momentum
equation \eqref{pressure:strong} it supplies the volume force
\eqref{pressure:actual-force} for the mixed pressure problem
\eqref{pressure:mixed-equation}--\eqref{s2:pressure-data}.
For a velocity paired with an acceleration
we also need a weaker estimate, in which $\sqrt\alpha/\eps=\sqrt{\Rr}\eps$
is still small.

\begin{lemma}[Transport and low curvature derivatives]\label{s4:low-density}
In the fixed neighborhood above, for $0\le j\le2$,
\begin{equation}\label{s4:strong-inertia}
 \norm{\partial_X^j\mathbf N_\phi(v,v)}_2
 \le C_K(\norm v_{H_X^{j+2}}+\eps\norm v_{H_X^{j+3}})\norm v_{V_X^j}.
\end{equation}
In particular
\begin{equation}\label{entry:one-source}
 \norm{\mathbf N_\phi(v,v)}_{H_X^1}\le C_K M_4^{\mathrm{vel}}\norm v_{V_X^1},
 \qquad \norm{\partial_X\kappa_\eps(h)}_{H^1}\le C_K K .
\end{equation}
For $d,\Phi\in V$ and $\phi_\tau=\sqrt\alpha q_v$,
\begin{align}
 |\mathcal N_\phi(d,v;\Phi)|+|\mathcal N_\phi(v,d;\Phi)|
 &\le C_K\eps^{-1}\norm v_{H_X^4}\norm d_V\norm\Phi_V,\label{s4:weak-n}\\
 \sqrt\alpha\mathcal N_\phi(v,d;d)&=\tfrac12\dot M_h(d,d),\notag\\
 \norm{D_\phi\mathbf N_\phi[q_v](v,v)}_2
 &\le C_K (M_6^{\mathrm{vel}})^2\norm v_V .\label{s4:shape-n}
\end{align}
A dot differentiates coefficients only, and $D_\phi$ denotes variation
along a prescribed direction with all flux arguments fixed.
\end{lemma}
\begin{proof}
The divergence equation and the wall condition give
$Q_v=-\partial_X\int_0^Y P_v\,\dd y$ and $Bv=Q_v|_1$.
By the extension formula \eqref{s2:extension}, the multiplier and its
vertical derivative have sizes at most $1$ and $1+\eps|k|$.
Taking one horizontal derivative for the flux and using
$H^1(\TT)\subset L^\infty(\TT)$ gives
\begin{equation}\label{s4:flux-sup}
 \begin{aligned}
 \norm{\partial_X^b\nabla_\eps q_v}_\infty
 &\le C(\norm v_{H_X^{b+2}}+\eps\norm v_{H_X^{b+3}}),\\
 \norm{\partial_X^b\Gamma_v}_\infty&\le C\norm v_{H_X^{b+2}} .
 \end{aligned}
\end{equation}
By \eqref{s2:first-extension}--\eqref{s2:lower-hessian} and the same
embedding, $\partial_X^{\le4}R_\phi$ and
$\partial_X^{\le2}\partial_Y R_\phi$ are uniformly bounded. In
particular the ordinary derivative $\partial_XR_\phi$ needs no division
by $\eps$. For example,
\[
 \partial_Y(v^\flat)=R_\phi\partial_Yz_v+(\partial_YR_\phi)z_v.
\]
These estimates and \eqref{s2:reconstruction-derivative}
bound the first term of \eqref{s4:strong-density}. For $b+c\le j$,
vertical integration from the bottom and horizontal embedding give
\[
 \begin{aligned}
 \norm{(\partial_X^bP_v)\partial_X^{c+1}(v^\flat)}_2
 &\le\norm{\partial_X^bP_v}_{L_Y^\infty L_X^2}
    \norm{\partial_X^{c+1}(v^\flat)}_{L_Y^2L_X^\infty}
 \le C_K\norm v_{V_X^b}\norm v_{H_X^{c+2}},\\
 \norm{(\partial_X^b\Gamma_v)\partial_X^c\partial_Y(v^\flat)}_2
 &\le C_K\norm v_{H_X^{b+2}}\norm v_{V_X^c}.
 \end{aligned}
\]
Leibniz' rule gives \eqref{s4:strong-inertia}.

For the curvature write $p=h_X$ and $f=f_\eps$. Then
\[
 \partial_X\kappa_\eps=f''(p)p_X^2+f'(p)p_{XX},\qquad
 \partial_X^2\kappa_\eps=f'''(p)p_X^3+3f''(p)p_Xp_{XX}+f'(p)p_{XXX}.
\]
These require respectively $H^3$ and $H^4$ of $h$, bounded by
$\norm{h_0}_{H^4}+e\le K+1$. An acceleration controlled only in $H$
has no available ordinary trace. For smooth tests periodic integration
instead gives
\begin{equation}\label{s4:cap-bulk}
 \ell_h(\Phi)=-\int_\TT\kappa_\eps(h)\partial_X
  \int_0^1P_\Phi\,\dd Y\,\dd X
 =\int_\cS\partial_X\kappa_\eps(h)P_\Phi ,
\end{equation}
which extends to $H$.

For $d$ we cannot use \eqref{s4:flux-sup}. The competitor
$(z_d)_2/\eps$ has the two boundary values of $q_d$. Minimization
of the scaled Dirichlet integral and vertical integration give
\[
 \norm{\nabla_\eps q_d}_2+\norm{\partial_Y\Gamma_d}_2+
 \norm{\Gamma_d}_{L_Y^\infty L_X^2}\le C\eps^{-1}\norm d_V .
\]
In $\mathcal N_\phi(d,v;\Phi)$ use $L^2,L_Y^2L_X^\infty,
L_Y^\infty L_X^2$ for $\nabla_\eps q_d,z_v,z_\Phi$. In the horizontal
term use these norms for $\partial_X(v^\flat),P_d,\Phi^\flat$,
respectively, with $\norm{P_d}_{L_Y^2L_X^\infty}\le C\eps^{-1}\norm d_V$.
Since $\Gamma_d|_{0,1}=0$, the vertical integral equals
\[
 -\int_\cS v^\flat\cdot
 [(\partial_Y\Gamma_d)\Phi^\flat+\Gamma_d\partial_Y(\Phi^\flat)].
\]
Place $v^\flat$ in $L_Y^2L_X^\infty$, the differentiated factor
in $L^2$ and the other in $L_Y^\infty L_X^2$.
For $\mathcal N_\phi(v,d;\Phi)$ use \eqref{s4:flux-sup} and
$\norm{P_v}_{L_Y^2L_X^\infty}\norm{\partial_X(d^\flat)}_2
\norm{\Phi^\flat}_{L_Y^\infty L_X^2}$, proving \eqref{s4:weak-n}.
For $\Phi=d$, integration of transport against $d^\flat$ gives
$\frac12\int_\cS(q_v)_Y|d^\flat|^2$ since
$\partial_XP_v+\partial_Y\Gamma_v=-(q_v)_Y$. Adding the reconstruction
term and using $J_\tau=\sqrt\alpha(q_v)_Y$ gives the mass identity.

Finally write $R=R_\phi$, $R'=D_\phi R[q_v]$,
$R''=D_\phi^2R[q_v,q_v]$ and
$\mathcal T=P_v\partial_X+\Gamma_v\partial_Y$ locally.
Neither $q_v$ nor $\Gamma_v$ varies. Differentiation gives
\[
 (R')^{\mathsf T}[J R'z_v+\mathcal T(Rz_v)]
 +R^{\mathsf T}[(q_v)_Y R'z_v+J R''z_v+\mathcal T(R'z_v)] .
\]
The second columns of $R',R''$ vanish and the first column of $R''$ is
\[
 (2(q_v)_Y^2/J^3,\ 2G(q_v)_Y^2/J^3-2\eps(\partial_Xq_v)(q_v)_Y/J^2)^{\mathsf T}.
\]
Thus $\norm{R''}_\infty\le C_K(M_6^{\mathrm{vel}})^2$ and
$\norm{R'}_{W^{1,\infty}}\le C_KM_6^{\mathrm{vel}}$ by the extension multipliers.
The two product estimates above with $b=c=0$ apply also to $R'z_v$
with an extra $C_KM_6^{\mathrm{vel}}$. This proves \eqref{s4:shape-n}.
\end{proof}

\begin{lemma}[The first form norm and the unweighted acceleration]\label{s4:zero-form-lemma}
Let a compatible strong solution satisfy \eqref{s4:finite-equation} on $[0,t]$
in the allowed positive geometric class. With the quantities from
Definition~\ref{s4:spatial-definition} we have
\begin{equation}\label{s4:zero-form-target}
 \sup_{[0,t]}\norm v_V^2+\int_0^t\norm{v_\tau}_H^2\dd\tau
 \le Ce^{C\sqrt\alpha tM_6^{\mathrm{vel}}}
       \bigl(\norm{v_0}_V^2+\alpha tK^2+\alpha (M_4^{\mathrm{vel}})^2B_1^2\bigr).
\end{equation}
Moreover,
\begin{equation}\label{s4:pointwise-low}
 \norm{\partial_X^jz_v}_\infty
 \le C_j\norm v_{H_X^6}^{1/2}\norm v_V^{1/2},
 \qquad j=0,1,2.
\end{equation}
\end{lemma}
\begin{proof}
By \eqref{s4:cap-bulk} and \eqref{s4:strong-inertia}, both loads
can be paired against an acceleration in the mass norm.
Testing \eqref{s4:finite-equation} by $v_\tau$ now gives
\begin{equation}\label{s4:form-identity}
 M_h(v_\tau,v_\tau)+\tfrac12\partial_\tau a_h(v,v)
 =\underbrace{\sqrt\alpha\ell_h(v_\tau)}_{\mathrm I_0}
  \underbrace{-\sqrt\alpha\mathcal N_\phi(v,v;v_\tau)}_{\mathrm {II}_0}
  +\underbrace{\tfrac12\dot a_h(v,v)}_{\mathrm {III}_0}.
\end{equation}
If $c_M>0$ is the
lower mass constant, the three terms have the following separate bounds:
\begin{align}\label{s4:zero-form-estimates}
 |\mathrm I_0|&\le C\sqrt\alpha K\norm{v_\tau}_H
 \le \tfrac18c_M\norm{v_\tau}_H^2+C\alpha K^2,\\
 |\mathrm {II}_0|&\le C\sqrt\alpha M_4^{\mathrm{vel}}\norm v_{V}\norm{v_\tau}_H
 \le \tfrac18c_M\norm{v_\tau}_H^2
                    +C\alpha (M_4^{\mathrm{vel}})^2\norm v_{V}^2,\notag\\
 |\mathrm {III}_0|&\le C\sqrt\alpha M_6^{\mathrm{vel}}\norm v_V^2.\notag
\end{align}
For $\mathrm I_0$ and $\mathrm {II}_0$ we used
Lemma~\ref{s4:low-density}. For $\mathrm {III}_0$ apply
\eqref{s2:geometry-rate} with $\phi_\tau=\sqrt\alpha q_v$.
The multiplier bound for two scaled derivatives gives
$\norm{\nabla_\eps q_v}_\infty+\norm{\nabla_\eps^2q_v}_\infty
\le C M_4^{\mathrm{vel}}$ by horizontal embedding.
Combining \eqref{s4:form-identity} and
\eqref{s4:zero-form-estimates} leaves at least
$3c_M\norm{v_\tau}_H^2/4$ on the left.  Integrating and applying
Gronwall gives \eqref{s4:zero-form-target}.
For each horizontal mode the bottom trace gives
$\norm{z_k}_{L_Y^\infty}^2\le2\norm{z_k}_2\norm{z_{k,Y}}_2$.
For $0\le j\le2$, H\"older's inequality with exponents $2,4,4$ gives
\[
 \sum_k\langle k\rangle^j\norm{z_k}_\infty\le
 C\Big(\sum_k\langle k\rangle^{2j-6}\Big)^{1/2}
 \norm v_{H_X^6}^{1/2}\norm v_V^{1/2}.
\]
This proves \eqref{s4:pointwise-low}, which controls the
undifferentiated velocity in the highest coefficient products.
\end{proof}

\begin{remark}\label{s4:aux-form}
Since $M_4^{\mathrm{vel}},M_6^{\mathrm{vel}},B_1\le X_6(t)$, on $t\le L$, $X_6(t)\le1$,
$\sqrt\alpha L\le1$, we obtain
\[
 V_*^2+A_0^2\le C_K(\delta^2+\alpha tK^2+\alpha X_6(t)^4).
\]
These additional norms are needed in the weighted tests and in Stokes
recovery near the wall.
\end{remark}

Neither $v_\tau(0)$ in $H$ nor $\partial_Xv_0$ in $V$ is controlled
by \eqref{s4:natural-data}. Time weights remove both initial terms.
The first test supplies $\tau v_\tau$ in $L^2V$, precisely the factor
left by a time integration by parts in the second viscous test.

\begin{lemma}[Two time-weighted tests]\label{entry:low-tests}
On an interval $[0,t]$ in the allowed geometric class, put
$\lambda=\sqrt\alpha/\eps$. If $C_K(\sqrt\alpha+\lambda)M_6^{\mathrm{vel}}$
is sufficiently small, then
\begin{equation}\label{entry:J0-full}
 \begin{aligned}
 J_0^{\mathrm{acc}}(t)
 &\le C_K\big[(1+\sqrt\alpha M_6^{\mathrm{vel}}+\sqrt\alpha\,tM_6^{\mathrm{vel}}
                   +\alpha t(M_6^{\mathrm{vel}})^2)B_0\\
 &\qquad\quad+\sqrt{\alpha t}K+\alpha t^{3/2}M_6^{\mathrm{vel}}\big],
 \end{aligned}
\end{equation}
\begin{equation}\label{entry:S1-full}
 \begin{aligned}
 &S_1(t)^2+\int_0^t s\norm{\partial_X v_s}_H^2\dd s\\
 &\quad\le C_K\big[(1+\sqrt\alpha\,tM_6^{\mathrm{vel}})B_1^2
      +t(A_0^2+V_*^2)\\
 &\qquad\quad+\alpha t^2K^2+\alpha t(M_4^{\mathrm{vel}})^2B_1^2
        +J_0^{\mathrm{acc}}(t)B_1\big].
 \end{aligned}
\end{equation}
For $t\le L$, in a fixed small neighborhood $X_6(t)\le\eta_{\rm in}$,
these imply
\begin{equation}\label{entry:J0S1-simple}
 \begin{split}
 J_0^{\mathrm{acc}}(t)&\le C_K[X_6(t)+\sqrt{\alpha t}K],\\
 S_1(t)+\norm{\sqrt\tau \partial_X v_\tau}_{L^2H}&\le C_K[X_6(t)+\sqrt t\,\delta
                          +\sqrt\alpha(\sqrt t+t)K].
 \end{split}
\end{equation}
\end{lemma}
\begin{proof}
As in Section~\ref{s2:section}, the dot and $[j]$ differentiate
only coefficients, in time and $j$ times in $X$, respectively. We use
\begin{equation}\label{entry:low-coefficients}
 \begin{aligned}
 |M_h^{[1]}(u,w)|&\le C_K\norm u_H\norm w_H,\\
 |a_h^{[1]}(u,w)|&\le C_K\norm u_V\norm w_V,\\
 |\dot M_h(u,w)|&\le C_K\sqrt\alpha M_6^{\mathrm{vel}}\norm u_H\norm w_H,\\
 |\dot a_h(u,w)|+|\dot a_h^{[1]}(u,w)|
          &\le C_K\sqrt\alpha M_6^{\mathrm{vel}}\norm u_V\norm w_V.
 \end{aligned}
\end{equation}
These follow from \eqref{s2:geometry-rate} and Leibniz' rule applied
also to $\partial_X$ of the coefficients. The largest derivative is
$\partial_X\nabla_\eps^2q_v$. For $a\le1$, $j\le2$, its analogues have
multipliers bounded by $C\langle k\rangle^{a+j}$ acting on $Bv$, so
$\norm{\partial_X^a\nabla_\eps^j q_v}_\infty
\le C\norm{Bv}_{H^4}\le C M_5^{\mathrm{vel}}$.
No acceleration occurs in $\dot a_h^{[1]}$.

\emph{The weighted acceleration.}
First fix a smooth time-independent flux $\Phi$. The space $V$ is
fixed but $R_\phi z_\Phi$ changes with the surface. The strong
regularity in \eqref{s6:local-class} justifies differentiation and
the tests below, without using the higher initial norms in estimates.
With $d=v_\tau$ the differentiated left side is
\[
 M_h(d_\tau,\Phi)+a_h(d,\Phi)+\dot M_h(d,\Phi)+\dot a_h(v,\Phi).
\]
On the right, $\partial_\tau\ell_h(\Phi)=-\sqrt\alpha K_h(Bv,B\Phi)$
and transport has two velocity derivatives and one geometry derivative.
Put $w=\tau d$. Multiplying by $\tau$ and replacing the extra
$M_h(d,\Phi)$ in $M_h(w_\tau,\Phi)$ by \eqref{s4:finite-equation} gives
\begin{align}\label{entry:w-parent}
 M_h(w_\tau,\Phi)+a_h(w,\Phi)
={}&\underbrace{-a_h(v,\Phi)}_{F_1}
 +\underbrace{\sqrt\alpha\ell_h(\Phi)}_{F_2}
 +\underbrace{(-\sqrt\alpha\mathcal N_\phi(v,v;\Phi))}_{F_3}
 \notag\\
 &\underbrace{-\alpha\tau K_h(Bv,B\Phi)}_{F_4}
 \underbrace{-\sqrt\alpha\tau D_\phi a_h[q_v](v,\Phi)}_{F_5}
 \underbrace{-\alpha\tau D_\phi\mathcal N_\phi[q_v](v,v;\Phi)}_{F_6}
 \notag\\
 &-\dot M_h(w,\Phi)
 -\sqrt\alpha\{\mathcal N_\phi(w,v;\Phi)
                         +\mathcal N_\phi(v,w;\Phi)\}.
\end{align}
The first three terms use form continuity, \eqref{s4:cap-bulk}
and \eqref{s4:strong-inertia} with $j=0$. For $F_4$, put
$c=f_\eps'(h_X)$. Substitution of the flux and two periodic integrations give
\begin{equation}\label{s4:capillary-density}
 \begin{aligned}
 K_h(Bv,B\Phi)&=\int_\TT c\,\partial_X Bv\,\partial_XB\Phi\\
 &=-\int_\cS c\,\partial_X Bv\,\partial_X^2 P_\Phi
  =-\int_\cS\partial_X^2(c\,\partial_XBv)P_\Phi .
 \end{aligned}
\end{equation}
Thus $|F_4(\Phi)|\le C_K\alpha\tau\norm{Bv}_{H^3}\norm\Phi_H
\le C_K\alpha\tau M_4^{\mathrm{vel}}\norm\Phi_H$.
Using \eqref{entry:low-coefficients} and \eqref{s4:shape-n}
for $F_5,F_6$, we obtain, for every $\Phi\in V$,
\[
 \begin{aligned}
 |F_1(\Phi)|&\le C_K\norm v_V\norm\Phi_V,&
 |F_2(\Phi)|&\le C_K\sqrt\alpha K\norm\Phi_H,\\
 |F_3(\Phi)|&\le C_K\sqrt\alpha M_6^{\mathrm{vel}}\norm v_V\norm\Phi_H,&
 |F_4(\Phi)|&\le C_K\alpha\tau M_6^{\mathrm{vel}}\norm\Phi_H,\\
 |F_5(\Phi)|&\le C_K\sqrt\alpha\tau M_6^{\mathrm{vel}}\norm v_V\norm\Phi_V,&
 |F_6(\Phi)|&\le C_K\alpha\tau (M_6^{\mathrm{vel}})^2\norm v_V\norm\Phi_H .
 \end{aligned}
\]
Use $\norm\Phi_H\le C\norm\Phi_V$ and take the supremum over the
unit ball of $V$ at each time. Taking $L^2(0,t)$ norms with
$\norm\tau_{L^2}=t^{3/2}/\sqrt3$ and $\norm{\tau v}_{L^2V}\le t B_0$ gives
\begin{equation}\label{entry:w-forces}
 \begin{array}{lll}
 \norm{F_1}_{L^2V^*}\le C_KB_0,&
 \norm{F_2}_{L^2V^*}\le C_K\sqrt{\alpha t}K,&
 \norm{F_3}_{L^2V^*}\le C_K\sqrt\alpha M_6^{\mathrm{vel}}B_0,\\
 \norm{F_4}_{L^2V^*}\le C_K\alpha t^{3/2}M_6^{\mathrm{vel}},&
 \norm{F_5}_{L^2V^*}\le C_K\sqrt\alpha tM_6^{\mathrm{vel}}B_0,&
 \norm{F_6}_{L^2V^*}\le C_K\alpha t(M_6^{\mathrm{vel}})^2B_0.
 \end{array}
\end{equation}
Testing by $w$ yields, with $F=\sum_{i=1}^6F_i$,
\[
 \tfrac12\partial_\tau M_h(w,w)+a_h(w,w)
 =F(w)-\tfrac12\dot M_h(w,w)
 -\sqrt\alpha\{\mathcal N_\phi(w,v;w)
                         +\mathcal N_\phi(v,w;w)\}.
\]
By Lemma~\ref{s4:low-density}, the mass derivative and the
last transport term together equal $-\dot M_h(w,w)$. The two remaining
contributions are therefore bounded by
$C_K\sqrt\alpha M_6^{\mathrm{vel}}\norm w_H^2+C_K\lambda M_6^{\mathrm{vel}}\norm w_V^2$.
Choose the smallness constant so that their sum uses at most one
quarter of the viscous term. Also
$|F(w)|\le c_a\norm w_V^2/4+C_K\norm F_{V^*}^2$, where $c_a$
is the lower coercivity constant. Since $w(0)=0$, integration and
\eqref{entry:w-forces} prove \eqref{entry:J0-full}.

\emph{One horizontal derivative of the form norm.}
Set $r=\partial_X v$ and test first by $-\partial_X \Phi$. Periodicity gives
$-M_h(v_\tau,\partial_X \Phi)=M_h(r_\tau,\Phi)+M_h^{[1]}(v_\tau,\Phi)$ and
$-a_h(v,\partial_X \Phi)=a_h(r,\Phi)+a_h^{[1]}(v,\Phi)$. Hence
\begin{equation}\label{entry:r-parent}
 M_h(r_\tau,\Phi)+a_h(r,\Phi)
   =\sqrt\alpha \partial_X \ell_h(\Phi)
    -\sqrt\alpha \partial_X \mathcal N_\phi(v,v)(\Phi)
    -M_h^{[1]}(v_\tau,\Phi)-a_h^{[1]}(v,\Phi).
\end{equation}
Call the first three right-hand terms $F_r$. Test by $\tau r_\tau$
and integrate to $s\le t$ to obtain
\begin{equation}\label{s4:second-test}
 \begin{aligned}
 \int_0^s\tau M_h(r_\tau,r_\tau)\dd\tau+\tfrac s2a_h(r(s),r(s))
 &=\tfrac12\int_0^s (a_h+\tau\dot a_h)(r,r)\dd\tau\\
 &\quad+\int_0^s\tau[F_r(r_\tau)-a_h^{[1]}(v,r_\tau)]\dd\tau .
 \end{aligned}
\end{equation}
Form continuity bounds the first integral without $\tau$ by $C_K B_1^2$,
and \eqref{entry:low-coefficients} bounds its weighted companion by
$C_K\sqrt\alpha tM_6^{\mathrm{vel}}B_1^2$. By \eqref{entry:one-source} the
terms in $\tau F_r$
are bounded, before Young's inequality, by
\[
 C_K\int_0^s\sqrt\tau
 \{\sqrt\alpha K+\sqrt\alpha M_4^{\mathrm{vel}}\norm v_{V_X^1}
                       +\norm{v_\tau}_H\}\sqrt\tau\norm{r_\tau}_H\dd\tau.
\]
Apply $ab\le\nu b^2+a^2/(4\nu)$ with $b=\sqrt\tau\norm{r_\tau}_H$,
using $\int_0^s\tau\,\dd\tau\le t^2/2$ for the first term and
$\tau\le t$ for the other two. The sum is bounded by
\begin{equation}\label{entry:r-sources}
 3\nu\int_0^s\tau\norm{r_\tau}_H^2\dd\tau
 +C_{K,\nu}\{\alpha t^2K^2+\alpha t(M_4^{\mathrm{vel}})^2B_1^2+tA_0^2\}.
\end{equation}
The mass term does not control $\sqrt\tau r_\tau$ in $V$.
Transfer the time derivative instead, retaining the factor $\tau$
when it falls on $v$,
\begin{align}\label{entry:S1-ibp}
 -\int_0^s\tau a_h^{[1]}(v,r_\tau)\dd\tau
 ={}&\underbrace{-s a_h^{[1]}(v(s),r(s))}_{\mathrm I}
  +\underbrace{\int_0^s a_h^{[1]}(v,r)\dd\tau}_{\mathrm {II}}\notag\\
 &+\underbrace{\int_0^s\tau\dot a_h^{[1]}(v,r)\dd\tau}_{\mathrm {III}}
  +\underbrace{\int_0^s a_h^{[1]}(\tau v_\tau,r)\dd\tau}_{\mathrm {IV}}.
\end{align}
All four terms now involve an available form norm:
\begin{align}\label{entry:S1-terms}
 |\mathrm I|&\le C_K s V_*\norm{r(s)}_V
 \le \nu s\norm{r(s)}_V^2+C_{K,\nu}tV_*^2,\notag\\
 |\mathrm {II}|+|\mathrm {III}|
       &\le C_K(1+\sqrt\alpha tM_6^{\mathrm{vel}})B_0B_1,\\
 |\mathrm {IV}|&\le C_KJ_0^{\mathrm{acc}}B_1.\notag
\end{align}
In \eqref{s4:second-test} choose $3\nu\le c_M/2$ and
$\nu\le c_a/4$ in \eqref{entry:r-sources} and
\eqref{entry:S1-terms}. This leaves at least half of both positive
terms. Take the supremum in $s$ and add $tV_*^2$ for the zeroth
derivative. This gives \eqref{entry:S1-full}.

For $X=X_6(t)\le1$ and $\sqrt\alpha L\le1$ the first bound gives
$J_0^{\mathrm{acc}}\le C_K(X+\sqrt{\alpha t}K)$, so $J_0^{\mathrm{acc}} B_1\le C_K(X^2+\alpha tK^2)$.
Remark~\ref{s4:aux-form} gives
$t(A_0^2+V_*^2)\le C_K(t\delta^2+\alpha t^2K^2+X^2)$.
Substituting in \eqref{entry:S1-full} and taking square roots
proves \eqref{entry:J0S1-simple}.
\end{proof}

\subsection{Horizontal differentiation and estimates for the source terms}\label{entry:horizontal}

We derive \eqref{entry:row-equation} for each horizontal
derivative of the velocity, with acceleration only in the principal
mass term. Differentiating the original
mass form six times would require five horizontal derivatives of $v_\tau$.
Inverting first removes this term, but introduces tests with nonzero
divergence. We must retain the pressure and the full traction. A source
in $L^1H^*$ pairs with the supremum of the mass norm, one in $L^2V^*$
with integrated viscous dissipation. This distinction matters when two
factors have only square-integrable time norms, as for the extension
Hessian and a velocity gradient. Only the pressure integral will be
left for Section~\ref{entry:wall}.
For a time-dependent functional $F$ on $V$, define
\begin{equation}\label{entry:source-norms}
 \begin{aligned}
 (\partial_X^jF)(\Phi)&=(-1)^jF(\partial_X^j\Phi),\qquad 0\le j\le6,\\
 \norm F_{L^p;6,\mathcal H^*}^2
  &=\sum_{j=0}^6\norm{\partial_X^jF}_{L^p(0,t;\mathcal H^*)}^2,
       \qquad \mathcal H=H\ \hbox{or }V,\quad p=1,2 .
 \end{aligned}
\end{equation}
The derivative is first taken against smooth constrained tests and then
extended to $\mathcal H$ by the bounds below. The pointwise notation
$\norm F_{6,\mathcal H^*}^2=\sum_{j=0}^6\norm{\partial_X^jF}_{\mathcal H^*}^2$
will also be used. These bounds will be applied to the velocity test
and to the static capillary Stokes test.

Put $\ell=\sup_{[0,t]}\sum_{j\le2}\norm{\partial_X^jz_v}_\infty$ and
$m=C_K(M_6^{\mathrm{vel}}+V_*)$ with $C_K$ large enough that $\ell+M_6^{\mathrm{vel}}\le m$ by
\eqref{s4:pointwise-low}. For the forms on the initial graph write
$M_0=M_{h_0}$, $a_0=a_{h_0}$ and $K_0=K_{h_0}$.
On matrices and spatial operators the subscripts $h$ and $0$
refer to the maps $\phi$ and $\phi_0=Yh_0$, respectively.
In particular $R_0=R_{\phi_0}$ and $C_0=C_{\phi_0}$.
The matrix in the differentiated test is
$\mathsf K_{h,a}=(\partial_X^a C_h^{-1})C_h$ with $\mathsf K_{h,0}=I$,
where $C_h=C_\phi$. The second index counts derivatives.
A superscript $[b]$ differentiates only the coefficients $b$ times in $X$.

\begin{lemma}[Viscous difference and full commutator]\label{s4:horizontal-sources}
On the fixed neighborhood, for $u,\Phi\in V$,
\[
 |(a_h-a_{h_0})(u,\Phi)|\le C_K e\norm u_V\norm\Phi_V.
\]
The full horizontal difference satisfies
\begin{equation}\label{s4:viscous-target}
 \norm{(a_h-a_{h_0})v}_{L^2;6,V^*}
        \le C\{e B_6+\eps^3\norm{Z_6(\xi)}_{L^2(0,t)}\ell\}.
\end{equation}
For $0\le j\le6$ and $z=z_v$ one also has
\begin{equation}\label{s4:viscous-comm}
 \begin{aligned}
 &\left|\sum_{1\le a+b\le j}\frac{j!}{a!b!(j-a-b)!}
 \mathfrak a_\phi^{[b]}(\partial_X^{j-a-b}z,\mathsf K_{h,a} z_\Phi)\right|\\
 &\qquad\le C_K\big\{\mathbf1_{j\ge1}\norm v_{V_X^{j-1}}
 +\mathbf1_{j=6}\eps^3 Z_6(\xi)\norm{z_v}_\infty\big\}\norm\Phi_V .
 \end{aligned}
\end{equation}
The lower-order term is understood as zero for $j=0$.
\end{lemma}
\begin{proof}
Integrating \eqref{s2:geometry-rate} along
$\phi_0+s E_\eps\xi$, $0\le s\le1$, gives the first inequality.
For the other two use $g=(J,G)$, $f=E_\eps\xi$,
$\delta_X=\eps\partial_X$ and the chain rule for $j\ge1$,
\begin{equation}\label{s4:chain-rule}
 \partial_X^jF(g)=
 \sum_{p=1}^{j}\frac1{p!}
 \sum_{\substack{j_1+\cdots+j_p=j\\j_a\ge1}}
 \frac{j!}{j_1!\cdots j_p!}
 F^{(p)}(g)[\partial_X^{j_1}g,\ldots,\partial_X^{j_p}g].
\end{equation}
In \eqref{pressure:three-strains}, $E_i(y)=d_i\cdot Ty$ for
$i=11,12,22$ and $y=(P,Z)$. With $\beta_0=\eps^2 Y h_{0,XX}$,
\begin{align}\label{s4:strain-entries}
 d_{11}&=(2/J,-2G/J^2,0,0,r_1),\quad
 d_{22}=(0,2G/J^2,0,2/J,-r_1),\\
 d_{12}&=(G/J,(1-G^2)/J^2,1,-G/J,r_2),\notag\\
 r_1&=-2J^{-2}\delta_XJ-2GJ^{-3}\delta_XG+2GJ^{-3}\beta_0,\notag\\
 r_2&=(J^2+1-G^2)J^{-3}\delta_XG-2GJ^{-2}\delta_XJ
                               +(G^2-1)J^{-3}\beta_0.\notag
\end{align}
Use all five entries before imposing any divergence condition. With
$(\omega_{11},\omega_{12},\omega_{22})=(1,2,1)$,
\begin{equation}\label{s4:strain-dictionary}
 \begin{gathered}
 Ty=(\delta_XP,P_Y,\delta_XZ,Z_Y,P),\qquad
 C_h^{\mu\nu}=\tfrac J2\sum_i\omega_i d_{i\mu}d_{i\nu},\\
 \mathfrak a_\phi(y,\psi)=\sum_{\mu,\nu=1}^5\int_\cS
                 C_h^{\mu\nu}T_\mu y\,T_\nu\psi .
 \end{gathered}
\end{equation}
For $F_{\rm visc}=(a_h-a_{h_0})(v,\cdot)$, periodicity gives
\begin{equation}\label{s4:viscous-functional-jets}
 \begin{aligned}
 (\partial_X^jF_{\rm visc})(\Phi)
 &=(-1)^jF_{\rm visc}(\partial_X^j\Phi)\\
 &=\sum_{\mu,\nu}\int_\cS
 \partial_X^j[(C_h^{\mu\nu}-C_{h_0}^{\mu\nu})T_\mu z_v]\,T_\nu z_\Phi\\
 &=\sum_{\mu,\nu}\sum_{a=0}^j\binom ja\int_\cS
   \partial_X^a(C_h^{\mu\nu}-C_{h_0}^{\mu\nu})
             T_\mu\partial_X^{j-a}z_v\cdot T_\nu z_\Phi.
 \end{aligned}
\end{equation}

In either form the coefficient derivative is
\begin{equation}\label{s4:strain-coefficient-sum}
 \partial_X^a C_h^{\mu\nu}
 =\tfrac12\sum_i\omega_i\sum_{b+c+d=a}\frac{a!}{b!c!d!}
            (\partial_X^bJ)(\partial_X^cd_{i\mu})(\partial_X^dd_{i\nu}).
\end{equation}
The rational factors in $d_i$ are differentiated by
\eqref{s4:chain-rule}; $r_1,r_2$ are the two linear Hessian combinations in \eqref{s4:strain-entries}.
When both velocity factors carry a derivative, the coefficient
depends only on $(J,G)$. When one factor is undifferentiated, it
contains one factor of $\nabla_\eps(J,G)$; when both are
undifferentiated, it contains at most two. All horizontal derivatives
are given by the finite product rule in
\eqref{s4:strain-coefficient-sum}.
In particular, if $g=(J,G)$ and $\mathsf H_h=\nabla_\eps^2\phi$ is the map Hessian, the
coefficient differences have exactly the following three forms:
\begin{equation}\label{s4:viscous-difference-parent}
 \begin{aligned}
 \mathrm I_v&=F(g_h)-F(g_0),\\
 \mathrm {II}_v&=F(g_h)\mathsf H_\xi+[F(g_h)-F(g_0)]\mathsf H_0,\\
 \mathrm {III}_v&=F(g_h)(\mathsf H_\xi \mathsf H_0+\mathsf H_0\mathsf H_\xi+\mathsf H_\xi \mathsf H_\xi)
                       +[F(g_h)-F(g_0)]\mathsf H_0\mathsf H_0.
 \end{aligned}
\end{equation}
Here each scalar entry of $F$ is one of the rational functions fixed
by \eqref{s4:strain-dictionary}, $\mathsf H_\xi=\nabla_\eps^2E_\eps\xi$,
and $\mathsf H_0=\nabla_\eps^2(Yh_0)$.  Matrix products in this display mean
the indicated scalar coefficient contractions from
\eqref{s4:strain-coefficient-sum}.  The three lines multiply,
respectively, gradient--gradient, gradient--value, and value--value
velocity factors.  This lists every occurrence of $\mathsf H_0$, including
$\beta_0$; none is discarded as a flat-background term.

By \eqref{s2:anchor-identities} the anchor cancels in the
increment. With $\Theta_J=\partial_X^6(J-J_0)$,
$\Theta_G=\partial_X^6(G-G_0)$, subscripts $0$ here meaning the
initial geometry, the only derivative beyond \eqref{s2:lower-hessian} is
\[
 \partial_X^6\nabla_\eps^2 f
 =\delta_X\begin{pmatrix}\Theta_G&\Theta_J\\\Theta_J&-\Theta_G\end{pmatrix}.
\]
Its contributions in \eqref{s4:strain-entries} are
\[
 H_1=-2J^{-2}\delta_X\Theta_J-2GJ^{-3}\delta_X\Theta_G,\quad
 H_2=(J^2+1-G^2)J^{-3}\delta_X\Theta_G-2GJ^{-2}\delta_X\Theta_J .
\]
Write $(H_{11}^*,H_{12}^*,H_{22}^*)=(H_1,H_2,-H_1)$. Define
\[
 \begin{aligned}
 \mathcal V_{\rm in,j}(\Phi)&=\mathbf1_{j=6}
 \int_\cS\tfrac J2\sum_i\omega_i H_i^* P_v E_i(z_\Phi),\\
 \mathcal V_{\rm test,j}(\Phi)&=\mathbf1_{j=6}
 \int_\cS\tfrac J2\sum_i\omega_i E_i(z_v)H_i^*P_\Phi,\\
 \mathcal V_{\rm mid,j}&=\partial_X^jF_{\rm visc}
                   -\mathcal V_{\rm in,j}-\mathcal V_{\rm test,j}.
 \end{aligned}
\]
At $a=0$ the coefficient difference in \eqref{s4:viscous-functional-jets}
is bounded by $C_K e$ in $L^\infty$, so both other factors go in $L^2$.
For $1\le a\le5$ use $U_a=\partial_X^a(C_h^{\mu\nu}-C_{h_0}^{\mu\nu})$,
and for $a=6$ use the remainder
\[
 U_6=\partial_X^6(C_h^{\mu\nu}-C_{h_0}^{\mu\nu})
 -\tfrac J2\sum_i\omega_i H_i^*
  (\mathbf1_{\mu=5}d_{i\nu}+d_{i\mu}\mathbf1_{\nu=5}).
\]
Then $\norm{U_a}_{L_Y^\infty L_X^2}\le C_K e$. Indeed, in
\eqref{s4:viscous-difference-parent} only $\partial_X^{\le6}g$
and $\partial_X^{\le5}\mathsf H_\xi$ remain besides fixed derivatives.
At most one reaches its last order. Place it in $L_Y^\infty L_X^2$
by \eqref{s2:first-extension}--\eqref{s2:lower-hessian}, all others
in $L^\infty$ by horizontal embedding. Derivatives of $\mathsf H_0$
through order six use $h_0\in H^9$. Each term still has an increment,
by the mean value formula for the rational differences. Consequently
\[
 \left|\int_\cS U_a T_\mu\partial_X^{j-a}z_v T_\nu z_\Phi\right|
 \le C_K e\norm{T_\mu\partial_X^{j-a}z_v}_{L_Y^2L_X^\infty}\norm\Phi_V
 \le C_K e\norm v_{V_X^{j-a+1}}\norm\Phi_V ,
\]
where $j-a+1\le6$. On the velocity side Lemma~\ref{s2:hessian} gives
\begin{equation}\label{s4:top-hessian}
 \norm{\partial_X^6\nabla_\eps^2f}_2
 \le C\{\eps\norm\xi_{H^7}+\eps^3Z_6(\xi)\}.
\end{equation}
The first two groups have the following pointwise bounds:
\begin{align}\label{s4:viscous-group-bounds}
 |\mathcal V_{\mathrm{mid},j}(\Phi)|
   &\le C_K e\,\norm v_{V_X^6}\norm\Phi_V,\\
 |\mathcal V_{\mathrm{in},j}(\Phi)|
   &\le C_K\{\eps e\,\norm v_{V_X^1}
                         +\eps^3Z_6(\xi)\ell\}\norm\Phi_V.
   \notag
\end{align}
For the second bound, each highest solution coefficient has the
explicit pairing
\[
 \begin{aligned}
 \left|\int c\,\partial_X^6\nabla_\eps^2f\,P_vT_\nu z_\Phi\right|
 &\le C_K\norm{\partial_X^6\nabla_\eps^2f}_2
                \norm{P_v}_\infty\norm{T_\nu z_\Phi}_2\\
 &\le C_K\{\eps e\,\norm v_{V_X^1}
                 +\eps^3Z_6(\xi)\ell\}\norm\Phi_V .
 \end{aligned}
\]
The first line is the $L^2\times L^\infty\times L^2$ allocation;
the second uses \eqref{s4:top-hessian}. Here $\norm{P_v}_\infty\le C\norm v_{V_X^1}$
by the two one-dimensional embeddings.

On the test side, multiplying the Hessian and a velocity gradient
controlled only in $L^2$ time would give merely $L^1$. Write $w$ for
$P_v$ or a scaled first derivative of $z_v$ and $c$ for the remaining
coefficient. Use periodic integration instead,
\begin{equation}\label{s4:test-transpose}
 \int c\,\delta_X\Theta\,wP_\Phi
 =-\int\Theta\{(\delta_Xc)wP_\Phi
                 +c(\delta_Xw)P_\Phi+cw\delta_XP_\Phi\}.
\end{equation}
Here $\norm\Theta_{L_Y^\infty L_X^2}\le C e$ and
$\norm{c}_\infty+\norm{\delta_X c}_\infty\le C_K$.
The three terms
produced by \eqref{s4:test-transpose} satisfy, respectively,
\[
 \begin{aligned}
 \left|\int\Theta(\delta_Xc)wP_\Phi\right|
   &\le C_K\norm\Theta_{L_Y^\infty L_X^2}
                    \norm w_{L_Y^2H_X^1}\norm\Phi_V,\\
 \left|\int\Theta c(\delta_Xw)P_\Phi\right|
   &\le C_K\norm\Theta_{L_Y^\infty L_X^2}
                    \norm{\delta_Xw}_{L_Y^2H_X^1}\norm\Phi_V,\\
 \left|\int\Theta cw\delta_XP_\Phi\right|
   &\le C_K\norm\Theta_{L_Y^\infty L_X^2}
                    \norm w_{L_Y^2H_X^1}\norm\Phi_V .
 \end{aligned}
\]
Here the horizontal $H^1$ embedding places $w$ in $L_X^\infty$;
the remaining vertical factors are $L_Y^\infty,L_Y^2,L_Y^2$.
If $P_\Phi$ carries no derivative, its bottom trace also gives
$\norm{P_\Phi}_{L_Y^\infty L_X^2}\le C\norm\Phi_V$.
Since the displayed $w$ and $\delta_Xw$ norms are bounded by
$C_K\norm v_{V_X^2}$, summing the test-side subset gives
\begin{equation}\label{entry:viscous-test-group}
 |\mathcal V_{\mathrm{test},j}(\Phi)|
       \le C_K e\,\norm v_{V_X^2}\norm\Phi_V.
\end{equation}
Combining these estimates gives the pointwise bound
$C_K(e\norm v_{V_X^6}+\eps^3 Z_6(\xi)\ell)\norm\Phi_V$.
Taking the supremum over unit tests, then integrating and summing gives
\eqref{s4:viscous-target} and
\begin{equation}\label{s4:viscous-source}
 \norm{F_{\rm visc}}_{L^2;6,V^*}
 \le C\{X_6(t)^2+(\eps/\sqrt{\Rr})\ell X_6(t)\}.
\end{equation}
Indeed for $q_k=\eps|k|$ the Hessian square multiplier is
$2q_k^3\coth q_k\asymp q_k^2+q_k^3$ off zero. Thus after $r$ horizontal
derivatives the norm is comparable to
$\eps\norm\xi_{H^{r+1}}+\eps^{3/2}\norm\xi_{H^{r+3/2}}$
for mean-zero $\xi$. Splitting at $q_k=1$ gives
\[
 Z_r(\xi)^2\asymp\norm{\xi_{\rm low}}_{H^{r+3}}^2+
 \eps^{-3}\norm{\xi_{\rm high}}_{H^{r+3/2}}^2,\qquad
 \eps^3\norm{Z_6(\xi)}_{L^2}=\eps S/\sqrt{\Rr}.
\]
Using only $\sqrt\alpha\norm{\xi}_{L^2 H^{15/2}}$ would give the
coefficient $\eps^{3/2}/\sqrt\alpha=\eps^{-1/2}/\sqrt{\Rr}$.

For \eqref{s4:viscous-comm} expand each scaled derivative
$\partial_\mu(\mathsf K_{h,a} z_\Phi)=\mathsf K_{h,a}\partial_\mu z_\Phi+
(\partial_\mu\mathsf K_{h,a})z_\Phi$. If $a+b=1$ all coefficients are
bounded, leaving order $j-1$. If $a+b\ge2$, the ordinary products
just estimated, now without taking differences, require at most
$j-a-b+1\le j-1$ derivatives. For $b=6$ the two exceptional terms
are exactly the ones above and the $\eps e\norm v_{V_X^1}$ part is
lower order. For $a=6$ a new term occurs in $\partial_\mu\mathsf K_{h,6}$,
\[
 d(C^{-1})(g)[\partial_X^6\partial_\mu(g-g_0)] C_\phi,\quad
 d(C^{-1})(g)[p,r]=
 \begin{pmatrix}p&-r\\-r&2Gr/J-(1+G^2)p/J^2\end{pmatrix}.
\]
For $\partial_\mu=\delta_X,\partial_Y$ the two directions are respectively
$\delta_X(\Theta_J,\Theta_G)$ and $\delta_X(-\Theta_G,\Theta_J)$.
The rest has the same bounds as the ordinary products. Apply
\eqref{s4:test-transpose} with either component of $z_\Phi$ in place
of $P_\Phi$. The resulting bound $C_K e\norm v_{V_X^2}\norm\Phi_V$
is again lower order since $j=6$. This proves
\eqref{s4:viscous-comm} without assuming a form bound for
$\mathsf K_{h,6} z_\Phi$.
\end{proof}

\begin{lemma}[Horizontal derivatives of transport]\label{s4:inertia}
On the same neighborhood, with $V_j=\norm v_{V_X^j}$ at a given time,
\begin{align}
 \norm{\mathbf N_\phi(v,v)}_{H_X^5}&\le C_K m V_6,\label{s4:n-five}\\
 \sqrt\alpha\norm{\mathbf N_\phi(v,v)}_{L^1 H_X^6}
 &\le C_K\Big\{\tfrac{\sqrt\alpha}{\eps}
 (m\sqrt t B_6+B_6B_1)
 +(\sqrt\alpha te+\eps^2\sqrt t S)(M_4^{\mathrm{vel}}+\ell)^2\Big\}.
 \label{s4:n-six}
\end{align}
One may also replace the first parenthesis by $B_6^2$ by estimating
the low factors pointwise in time before integration.
\end{lemma}
\begin{proof}
Recall $q_v=E_\eps Bv$, $\Gamma_v=Q_v-q_v$, and
$z_v=(P_v,\eps Q_v)$ in the actual density
\eqref{s4:strong-density}. Write $R=R_\phi$.
To expand the derivative of the Cartesian velocity in
\eqref{s4:strong-density}, put
\begin{equation}\label{s4:inertia-dictionary}
 \begin{gathered}
 c_y=\binom{-(1+G^2)/J^2}{-G/J},\qquad
 c_x=\binom{G/J}{1},\qquad C^0=R^{\mathsf T}R,\\
 C^X=R^{\mathsf T}R_X,\qquad C^Y=R^{\mathsf T}R_Y,\\
 \mathbf N_\phi(u,w)=
 \underbrace{c_y(q_u)_YP_w+c_x\delta_Xq_uP_w}_{\mathrm I}
 +\underbrace{P_uC^0\partial_Xz_w+P_uC^Xz_w}_{\mathrm {II}}
 +\underbrace{\Gamma_uC^0\partial_Yz_w+\Gamma_uC^Yz_w}_{\mathrm {III}}.
 \end{gathered}
\end{equation}
The three groups describe reconstruction, horizontal transport
and relative vertical transport, respectively.
For each of these six products $F(g,\mathsf H)A(u)C(w)$ its $j$th horizontal
source is exactly
\begin{equation}\label{s4:inertial-horizontal-sum}
 \partial_X^j\{F A C\}
   =\sum_{a+b+c=j}\frac{j!}{a!b!c!}
          (\partial_X^aF)(\partial_X^bA)(\partial_X^cC),\qquad 0\le j\le6.
\end{equation}
For example, the first term is
$\sum_{a+b+c=j}\frac{j!}{a!b!c!}
 (\partial_X^ac_y)(\partial_X^b(q_v)_Y)\partial_X^cP_v$.
The coefficients $C^X,C^Y$ contain one derivative of $(J,G)$; $c_x,c_y,C^0$
depend only on $(J,G)$.  Hence this list also identifies every
highest geometric derivative.

First take the terms with bounded coefficient derivative, $a\le5$
for $c_y,c_x,C^0$ and $a\le4$ for $C^X,C^Y$. In every sum below
$a+b+c=j$ with this restriction. The energy comparison for $q_d$ in
Lemma~\ref{s4:low-density} and the flux formula give
\begin{equation}\label{s4:inertial-endpoints}
 \norm{\partial_X^b\nabla_\eps q_v}_2\le C\eps^{-1}V_b,\qquad
 \norm{\partial_X^b\Gamma_v}_{L_Y^\infty L_X^2}\le C\norm v_{H_X^{b+1}}.
\end{equation}
For both terms of $\mathrm I$, \eqref{s4:flux-sup} yields
\begin{equation}\label{s4:inertial-group-bounds}
 \begin{aligned}
 \sum\norm{(\partial_X^b\nabla_\eps q_v)\partial_X^cP_v}_2
 &\le\sum_{b\le3}\norm{\partial_X^b\nabla_\eps q_v}_\infty\norm{\partial_X^cP_v}_2
 +\sum_{b\ge4}\norm{\partial_X^b\nabla_\eps q_v}_2\norm{\partial_X^cP_v}_\infty\\
 &\le C(M_6^{\mathrm{vel}} V_6+\eps^{-1} V_6\ell).
 \end{aligned}
\end{equation}
Indeed $b\ge4$ leaves $c\le2$. For $j\le5$ that term needs no loss,
since the multipliers also give
$\norm{\partial_X^b\nabla_\eps q_v}_{L_Y^\infty L_X^2}
\le C(\norm v_{H_X^{b+1}}+\eps\norm v_{H_X^{b+2}})\le C V_6$.

For $\mathrm {II}$ use
\[
 \begin{aligned}
 \sum\norm{(\partial_X^bP_v)\partial_X^{c+1}z_v}_2
 &\le\sum_{b\le2}\norm{\partial_X^bP_v}_\infty\norm{\partial_X^{c+1}z_v}_2
 +\sum_{b\ge3}\norm{\partial_X^bP_v}_{L_Y^\infty L_X^2}
                  \norm{\partial_X^{c+1}z_v}_{L_Y^2L_X^\infty}\\
 &\le C\sum_{b\le2}\ell\norm v_{H_X^{c+1}}
       +C\sum_{b\ge3} V_b\norm v_{H_X^{c+2}} .
 \end{aligned}
\]
Only $c=6$ requires $\norm v_{H_X^7}\le C\eps^{-1}V_6$.
For $C^X$ decrease the indicated order on $z_v$ by one.
For $\mathrm {III}$ the last flux derivative has to be paired
with a low velocity gradient,
\[
 \begin{aligned}
 \sum\norm{(\partial_X^b\Gamma_v)\partial_X^cz_{v,Y}}_2
 &\le\sum_{b\le4}\norm{\partial_X^b\Gamma_v}_\infty V_c
 +\sum_{b=5,6}\norm{\partial_X^b\Gamma_v}_{L_Y^\infty L_X^2}
                 \norm{\partial_X^cz_{v,Y}}_{L_Y^2L_X^\infty}\\
 &\le C\Big(\sum_{b\le4}M_6^{\mathrm{vel}} V_c+\sum_{b=5} M_6^{\mathrm{vel}} V_{c+1}
       +\mathbf1_{j=6}\eps^{-1}V_6 V_1\Big).
 \end{aligned}
\]
The $C^Y$ term has the same estimate with $z_v$ replacing $z_{v,Y}$.

For $\partial_X^6(c_x,c_y,C^0)$ and $\partial_X^5(C^X,C^Y)$ the coefficient lies in
$L_Y^\infty L_X^2$ by \eqref{s4:chain-rule}. In the latter case
$\partial_X^5R_X=\partial_X^6R$ is still available. There is at most one remaining
derivative. Put the low flux or extension in $L^\infty$ by
\eqref{s4:pointwise-low} or \eqref{s4:flux-sup}, for instance
\[
 \norm{(\partial_X^6 C^0)\Gamma_v z_{v,Y}}_2\le
 \norm{\partial_X^6 C^0}_{L_Y^\infty L_X^2}\norm{\Gamma_v}_\infty
 \norm{z_{v,Y}}_{L_Y^2L_X^\infty}\le C_K M_2^{\mathrm{vel}} V_1.
\]
For $\partial_\mu=\partial_X,\partial_Y$, subtract
$R^{\mathsf T}dR(g)[\partial_X^6\partial_\mu(g-g_0)]$ from $\partial_X^6C^\mu$.
The remainder has the preceding mixed bound. For these two exceptional
derivatives, \eqref{s4:top-hessian} gives respectively
\[
 \norm{\partial_X^7(g-g_0)}_2\le C(e+\eps^2Z_6(\xi)),\qquad
 \norm{\partial_X^6\partial_Y(g-g_0)}_2\le C(\eps e+\eps^3Z_6(\xi)).
\]
Multiply by $(\norm{P_v}_\infty+\norm{\Gamma_v}_\infty)\norm{z_v}_\infty
\le C(M_4^{\mathrm{vel}}+\ell)^2$. Thus \eqref{s4:n-five} holds, and
\[
 \norm{\mathbf N_\phi(v,v)}_{H_X^6}
 \le C_K\{\eps^{-1}(mV_6+V_6 V_1)
       +(e+\eps^2 Z_6(\xi))(M_4^{\mathrm{vel}}+\ell)^2\}.
\]
Alternatively, in the ordinary terms put each low velocity factor
under the pointwise $V_6$ bound. Their integral then uses
$\int_0^t V_6^2=B_6^2$ directly. For the stated version use
$\int V_6\le\sqrt t B_6$,
$\int V_6V_1\le B_6 B_1$ and
$\sqrt\alpha\int Z_6\le\sqrt t S$. This proves \eqref{s4:n-six}
and, on restricting to flux tests,
\begin{equation}\label{s4:remaining-sources}
 \sqrt\alpha\norm{\mathcal N_\phi(v,v)}_{L^1;6,H^*}
 \le C_K\{\sqrt{\Rr}\eps X_6^2
        +(\sqrt\alpha t+\eps^2\sqrt t)(M_4^{\mathrm{vel}}+\ell)^2X_6\}.
\end{equation}
\end{proof}

\begin{lemma}[Curvature difference and fixed coefficient]\label{s4:curvature}
\begin{equation}\label{s4:curvature-estimate}
 \norm{\ell_h-\ell_{h_0}+K_{h_0}(\xi,B\cdot)}_{6,V^*}
        \le C\eps^2\norm\xi_{H^3}Z_6(\xi).
\end{equation}
The corresponding $L^2;6,V^*$ norm times $\sqrt\alpha$ is at most
$C_K\eps^2 e S$. For $c_0=f_\eps'(h_{0,X})$, $1\le j\le6$, the
fixed coefficient terms satisfy
\begin{equation}\label{s4:cap-comm}
 \left|\int_\TT [\partial_X^j,c_0]\xi_X\,\partial_X (B\Phi)\right|
 \le C_K\min\{\eps^2 Z_{j-1}(\xi),\eps\norm\xi_{H^7}\}\norm\Phi_V .
\end{equation}
\end{lemma}
\begin{proof}
Let $p=h_{0,X}$, $q=\xi_X$.  Two scalar integrations of the derivative
give the identity
\begin{equation}\label{s4:curvature-parent}
 \begin{aligned}
 g_\kappa&=f_\eps(p+q)-f_\eps(p)-f_\eps'(p)q
       =q^2\int_0^1(1-\theta)f_\eps''(p+\theta q)\dd\theta,\\
 f_\eps''(p)&=-3\eps^2p(1+\eps^2p^2)^{-5/2},\\
 (\ell_h-\ell_{h_0}+K_{h_0}(\xi,B\cdot))(\Phi)
       &=-\int_\TT g_\kappa(B\Phi)_X.
 \end{aligned}
\end{equation}
For $0\le j\le6$ its full derivative is
$\sum_{a+b+c=j}\frac{j!}{a!b!c!}
 (\partial_X^aq)(\partial_X^bq)
 \partial_X^c\int_0^1(1-\theta)f_\eps''(p+\theta q)\dd\theta$.
The exact principal-test contribution is
\[
 (\partial_X^j\ell_h)(\Phi)+K_0(\partial_X^j\xi,B\Phi)
 =(\partial_X^j\ell_{h_0})(\Phi)
 -\int_\TT\Big[\partial_X^j g_\kappa+
 \sum_{a=1}^j\binom ja \partial_X^ac_0 \partial_X^{j-a}q\Big]\partial_X (B\Phi).
\]
By \eqref{s4:cap-bulk} the first term has density
$\partial_X^{j+1}\kappa_\eps(h_0)$ bounded in $L^2$ by $C_K K$ since $j+3\le9$.
The same conversion for the remainder would require ordinary $H^9$
of $\xi$. Instead Lemma~\ref{s2:trace} puts the weight
$|k|^2/\sqrt{1+\eps^3|k|^3}$ on the bracket. Including the constant
mode for multiplication, let
\[
 W_r(k)=\frac{\langle k\rangle^{r+2}}{\sqrt{1+\eps^3\langle k\rangle^3}},
 \qquad \norm{W_6 q}_2\asymp Z_6(\xi).
\]
Monotonicity and uniform doubling give
$W_r(k)\le C_r(W_r(k-l)+W_r(l))$. Young's convolution inequality
and $\ell^1$ summability of Fourier coefficients of $H^2$ functions give
\[
 \norm{W_r(uv)}_2\le C_r(\norm{W_r u}_2\norm v_{H^2}
                              +\norm u_{H^2}\norm{W_r v}_2).
\]
For $u=p+\theta q$, each $f_\eps^{(a+2)}(u)$ through $a=6$
has $H^2$ norm at most $C_K\eps^2$. Apply \eqref{s4:chain-rule} to
$\partial_X^j f_\eps''(u)$, $j\le6$, placing a factor with the largest
derivative in the $W_0$ norm. All other differentiated factors have
order at most three and are bounded in $H^2$. Multiplication in the
$W_0$ norm by $H^2$ follows from Lemma~\ref{s2:surface-multiplier}.
Since $\norm{W_6 p}_2\le C\norm{h_0}_{H^9}$,
\[
 \begin{aligned}
 \norm{W_6 f_\eps''(u)}_2&\le C_K\eps^2(1+Z_6(\xi)),\\
 \norm{W_6 g_\kappa}_2&\le C_K\eps^2
 [\norm q_{H^2}Z_6(\xi)+\norm q_{H^2}^2(1+Z_6(\xi))]
 \le C_K\eps^2\norm\xi_{H^3}Z_6(\xi).
 \end{aligned}
\]
This proves \eqref{s4:curvature-estimate} and the stated time bound.
Finally $\norm{\partial_X^ac_0}_{H^2}\le C_K\eps^2$ for $1\le a\le6$.
Multiply $\partial_X^{j-a}q$ in $W_0$, or use $W_0(k)\le C\eps^{-1}\langle k\rangle$
and $j-a+2\le7$, to obtain \eqref{s4:cap-comm}.
\end{proof}

\begin{lemma}[The horizontally differentiated equation and its source terms]\label{entry:row}
Let $u_j=\partial_X^jv$ and $\xi_j=\partial_X^j\xi$, $0\le j\le6$. For every smooth
solenoidal bottom-zero test $\Phi$, the actual equation is
\begin{equation}\label{entry:row-equation}
 M_h((u_j)_\tau,\Phi)+a_h(u_j,\Phi)
       +\sqrt\alpha K_0(\xi_j,B\Phi)=F_{H,j}(\Phi)+F_{V,j}(\Phi),
 \qquad (\xi_j)_\tau=\sqrt\alpha Bu_j.
\end{equation}
Put $m=C_K(M_6^{\mathrm{vel}}+V_*)$ and
$\mathfrak P_5(t)=\int_0^t\norm{\nabla_\eps\pi}_{H_X^5}\dd\tau$.
Write $\mathbf f=-\sqrt\alpha\mathbf N_\phi(v,v)$.
The terms $F_{H,j}$ contain the transformed body force, the pressure
gradient and the volume density of the fixed curvature.
The two viscous sums, the top normal strain and the remaining
capillary terms form $F_{V,j}$. To separate the bounds in
\eqref{s4:viscous-comm} define the scalar
\[
 D_j=\mathbf1_{\{j=6\}}\eps^3Z_6(\xi)m+\eps V_6
 +\sqrt\alpha(\eps^2\norm\xi_{H^3}Z_6(\xi)+\eps\norm\xi_{H^7}).
\]
With $V_j=\norm v_{V_X^j}$ we have
\begin{equation}\label{s4:row-point}
 \begin{aligned}
 |F_{H,j}(\Phi)|&\le C_K(\sqrt\alpha K+\norm{\nabla_\eps\pi}_{H_X^5}
                                +\norm{\mathbf f}_{H_X^6})\norm\Phi_H,\\
 \norm{F_{V,j}}_{V^*}&\le C_K\big(\mathbf1_{\{j\ge1\}}V_{j-1}+D_j\big).
 \end{aligned}
\end{equation}
Consequently, with $\mathcal N_1=\norm{\mathbf f}_{L^1H_X^6}$,
\begin{align}\label{entry:FH}
 \sum_{j=0}^6\norm{F_{H,j}}_{L^1H^*}
 &\le C_K\{\mathfrak P_5(t)+\sqrt\alpha tK+\mathcal N_1\},\\
 \mathcal N_1&\le C_K\left[
  \frac{\sqrt\alpha}{\eps}\{m\sqrt t B_6+B_6B_1\}
  +\sqrt\alpha te m^2+\eps^2\sqrt t Sm^2\right],
                         \label{entry:N1}\\
 \sum_{j=0}^6\norm{D_j}_{L^2(0,t)}
 &\le C_K\left[\frac{\eps^3}{\sqrt\alpha}mS
       +\eps B_6+\eps^2eS+\eps\sqrt{\alpha t}\,e\right].
                         \label{entry:FV}
\end{align}
Omit the lower-order term for $j=0$. The separation here concerns
the scalar upper bound for the dual norm.
\end{lemma}
\begin{proof}
Write $z=z_v$ and $R=R_\phi$. In \eqref{pressure:strong} separate
the viscous operator from the pressure,
\[
 \mathcal L_\phi z=-JR_\phi^{\mathsf T}\Delta_\phi(R_\phi z),
 \qquad \mathcal T_\phi(z,\pi)=\mathcal L_\phi z+\nabla_\eps\pi .
\]
In $C_\phi z_\tau+\mathcal T_\phi(z,\pi)=\mathbf f$ multiply by
$C_\phi^{-1}$, apply $\partial_X^j$, then
multiply back by $C_\phi$. The mass term becomes $C_\phi \partial_X^j z_\tau$.
In the interior,
\[
 \begin{aligned}
 C_\phi \partial_X^j(C_\phi^{-1}\mathcal L_\phi z)
 &=\mathcal L_\phi \partial_X^jz+[\partial_X^j,\mathcal L_\phi]z+
 C_\phi[\partial_X^j,C_\phi^{-1}]\mathcal L_\phi z,\\
 C_\phi \partial_X^j(C_\phi^{-1}\nabla_\eps\pi)
 &=\nabla_\eps \partial_X^j\pi+C_\phi[\partial_X^j,C_\phi^{-1}]\nabla_\eps\pi .
 \end{aligned}
\]
To include traction, pair against $z_\Phi$ and apply
\eqref{pressure:green-derivative} to $\mathsf K_{h,a} z_\Phi$.
For $a=0$ we obtain the principal viscous and capillary pairing.
For $a\ge1$, inserting $\pi|_1=N_h(Rz)-\sqrt\alpha\kappa_\eps(h)/\eps$
as in \eqref{pressure:combined-work} gives
\begin{align}\label{entry:row-full}
 F_{H,j}(\Phi)+F_{V,j}(\Phi)
={}&\int_\cS C_\phi \partial_X^j(C_\phi^{-1}\mathbf f)\cdot z_\Phi\notag\\
 &-\sum_{b=1}^j\binom jb\mathfrak a_\phi^{[b]}(\partial_X^{j-b}z,z_\Phi)
 -\sum_{a=1}^j\sum_{b=0}^{j-a}\binom ja\binom{j-a}b
              \mathfrak a_\phi^{[b]}(\partial_X^{j-a-b}z,\mathsf K_{h,a} z_\Phi)\notag\\
 &-\sum_{a=1}^j\binom ja\int_\cS
                  \nabla_\eps \partial_X^{j-a}\pi\cdot \mathsf K_{h,a} z_\Phi
 +\sum_{a=1}^j\binom ja\int_\TT
                  \partial_X^{j-a}N_h(Rz)(\mathsf K_{h,a} z_\Phi)_2|_1\notag\\
 &+\sqrt\alpha\{\partial_X^j\ell_h(\Phi)+K_0(\partial_X^j\xi,B\Phi)\}.
\end{align}
In the third line the top capillary pieces have canceled against the
normal-pressure trace. This identity, including its two complete
viscous sums, applies to arbitrary $\Phi\in V$ whenever the displayed
pairings are finite. The full form uses the five strain entries in
\eqref{pressure:three-strains} when its second argument is $\mathsf K_{h,a} z_\Phi$.

The bulk pressure in \eqref{entry:row-full} is bounded by
$C_K\norm{\nabla_\eps\pi}_{H_X^5}\norm\Phi_H$.
For $a\le5$ its coefficient is bounded. For $a=6$ put $\mathsf K_{h,6}$ in
$L_Y^\infty L_X^2$, the gradient in $L_Y^2L_X^\infty$ and $z_\Phi$
in $L^2$. This uses exactly the pressure integral $\mathfrak P_5$,
avoiding both a sixth gradient derivative and recovery of the pressure
itself. On top, \eqref{pressure:normal-strain} and the $H^6(\TT)$
algebra give $\norm{N_h(Rz)}_{H^5}\le C_K\eps\norm{z|_1}_{H^6}
\le C_K\eps V_6$. For $a\le5$ multiply by the bounded matrix and
$\norm{z_\Phi|_1}_2\le C\norm\Phi_V$. For $a=6$ use
$\norm{\mathsf K_{h,6}|_1}_2\norm{N_h(Rz)}_\infty\norm{z_\Phi|_1}_2$.

The two viscous sums together are the negative of the sum in
\eqref{s4:viscous-comm}. Apply Lemma~\ref{s4:curvature}
to the last line, keeping only the fixed bulk density in $F_{H,j}$.
Finally $\norm{C_\phi^{\pm1}}_{L_Y^\infty H_X^6}\le C_K$
by \eqref{s4:chain-rule}. Horizontal multiplication gives
\[
 \norm{C_\phi \partial_X^j(C_\phi^{-1}\mathbf f)}_2\le C_K\norm{C_\phi^{-1}\mathbf f}_{H_X^6}
 \le C_K\norm{\mathbf f}_{H_X^6}.
\]
This requires the actual density. Together these estimates prove
\eqref{s4:row-point}. Integrating in the indicated norms and using
\eqref{s4:n-six}, $\ell+M_4^{\mathrm{vel}}\le m$ and $\sqrt\alpha\norm{Z_6}_{L^2}=S$
gives \eqref{entry:FH}--\eqref{entry:FV}.
\end{proof}

\subsection{The wall pressure and the sixth-order bound}\label{entry:wall}

Inverting the mass matrix in \eqref{entry:row-full} replaces
differentiated accelerations by the pressure gradient. We estimate its
time integral using a localized acceleration test and the boundary
conditions in \eqref{pressure:mixed-equation}.

Throughout the wall calculation write $\chi=\chi^{\mathrm{wall}}$
for the cutoff of Lemma~\ref{pressure:observation},
equal to one near the bottom and supported in $Y<1/2$. Here the
exponential decay of the extension and the weighted norm $S_1$
improve the global $L^1$ estimate to weighted $L^2$. Write $R=R_\phi$,
\(q_v=E_\varepsilon Bv\), \(\Gamma=Q_v-q_v\), \(z=(P_v,\varepsilon Q_v)\),
\(w=Rz\), and \(\lambda=\sqrt\alpha/\varepsilon\).
The nonlinear term after multiplication by $C_\phi^{-1}$ is
\begin{equation}\label{ln:actual-source}
 \mathbf f_{\mathrm{inv}}:=C_\phi^{-1}\mathbf f
 =-\sqrt\alpha R^{-1}D_\phi R[q_v]z
      -\frac{\sqrt\alpha}{J}R^{-1}
                    \{P_v\partial_Xw+\Gamma\partial_Yw\}.
\end{equation}
This is the same source as
\(-\sqrt\alpha C^{-1}\mathbf N_\phi(v,v)\), where
\(C=JR^{\mathsf T}R\) is inverted pointwise on all vectors.
In particular
\[
 D_\phi R[q_v]=\begin{pmatrix}
 -(q_v)_Y/J^2&0\\
 \varepsilon(q_v)_X/J-G(q_v)_Y/J^2&0
 \end{pmatrix}.
\]
Only \(\nabla_\varepsilon q_v\), not an unscaled extra horizontal
derivative of \(q_v\), occurs in this matrix.

Set
\[
 M_6^{\mathrm{vel}}=\sup_{\tau\le t}\|v\|_{H_X^6},\quad
 V_*=\sup_{\tau\le t}\|v\|_V,\quad
 B_j=\|v\|_{L^2(0,t;V_X^j)},\quad
 S_1=\sup_{0<\tau\le t}\sqrt\tau\|v(\tau)\|_{V_X^1}.
\]
Constants below use only the fixed \(h_0\in H^9\), the original
bounded \(H^7\) displacement bootstrap and positive Jacobian,
and the fixed distance of the cutoff from the top.
\begin{lemma}[The localized nonlinear source]\label{entry:local-nonlinearity}
Both $\mathbf f$ and $\mathbf f_{\mathrm{inv}}$ satisfy the following estimate, displayed for the latter,
\begin{equation}\label{ln:result}
 \boxed{\quad
 \|\sqrt\tau\,\chi \mathbf f_{\mathrm{inv}}\|_{L^2(0,t;H_X^6)}
 \le C_{K,\chi}\lambda B_6
                   \{\sqrt t(M_6^{\mathrm{vel}}+V_*)+S_1\}.\quad}
\end{equation}
\end{lemma}
\begin{proof}
Here $\mathbf f$ remains the strong density in
\eqref{pressure:actual-force}, and $\mathbf f_{\mathrm{inv}}$ is its
pointwise mass inverse. Multiplication by
$C_\phi$ or $C_\phi^{-1}$ preserves the localized $H_X^6$ norm,
by the coefficient bounds proved next. Thus the bound for
$\chi \mathbf f_{\mathrm{inv}}$ also bounds $\chi \mathbf f$; the pressure Poisson
equation and the wall quantity $Q_6$ below use this original density $\mathbf f$.

\emph{Local extension and coefficient endpoints.}
For a nonzero horizontal mode put \(q=\varepsilon|k|\). The extension
profile is $t_q(Y)=\sinh(qY)/\sinh q$. On $Y\le\eta=1/2$,
\[
 |t_q|+|t_q'|\le C_\eta\quad(q\le1),\qquad
 |t_q|+q^{-1}|t_q'|\le C_\eta e^{-(1-\eta)q}\quad(q\ge1).
\]
Thus \(q|t_q|,q^2|t_q|,|t_q'|,q|t_q'|\) are uniformly bounded
there. Modewise comparison with the input \(H_X^5\) norm gives
\begin{align}\label{ln:q-endpoints}
 \|\chi\nabla_\varepsilon q_v\|_{L_Y^\infty H_X^5}
       &\le C_\chi\|Bv\|_{H^5}\le C_\chi\|v\|_{H_X^6},\\
 \|\chi \partial_X^6\nabla_\varepsilon q_v\|_{L_Y^\infty L_X^2}
       &\le C_\chi\varepsilon^{-1}\|v\|_{H_X^6}.\notag
\end{align}
For example, Parseval gives
\[
 \norm{\chi\partial_X^6(q_v)_Y}_{L_Y^\infty L_X^2}^2
 =\sup_Y\sum_k |k|^{12}|\chi t_q'|^2|\widehat{Bv}_k|^2
 \le C_\chi\eps^{-2}\sum_k |k|^{10}|\widehat{Bv}_k|^2.
\]
This requires only $M_6^{\mathrm{vel}}$ for the time supremum. The multiplier relative to the
input is \(|k|t_q'=\varepsilon^{-1}qt_q'\); the scaled horizontal
one is \(\varepsilon k^2t_q=\varepsilon^{-1}q^2t_q\).
An \emph{unscaled} sixth horizontal derivative of \((q_v)_X\)
would instead cost \(\varepsilon^{-2}\), but it does not occur
without its displayed \(\varepsilon\) in \eqref{ln:actual-source}.
The coefficients with at most four horizontal derivatives are in
\(L^\infty\), by one-dimensional horizontal embedding in the
first line of \eqref{ln:q-endpoints}.

The same interior exponential decay controls the local geometry.
For each fixed scaled differential order \(b\),
\[
 \|\chi \partial_X^7\nabla_\varepsilon^bE_\varepsilon\xi\|_{L_Y^\infty L_X^2}
       \le C_{b,\chi}\|\xi\|_{H^7}.
\]
The zero mode is killed by \(\partial_X^7\). Consequently the rational
coefficients \(J^{-1},R,R^{-1}\) have bounded local horizontal
derivatives through six in \(L^\infty\), as do the coefficient
factors in \(R_Y\). Their seventh horizontal derivatives needed
in \(\partial_X^7(Rz)\) are used in \(L_Y^\infty L_X^2\), against
\(z\in L_Y^2L_X^\infty\). The fixed anchor derivatives required
here are within $h_0\in H^9$. Thus, on the support of $\chi$,
\[
 \sum_{a=0}^6\norm{\partial_X^a(J^{-1},R,R^{-1},R_Y,C_\phi^{\pm1})}_\infty+
 \norm{\partial_X^7 R}_{L_Y^\infty L_X^2}\le C_{K,\chi}.
\]
Since $\chi$ commutes with $\partial_X$, for $j\le6$
\[
 \norm{\chi \partial_X^j(C_\phi^{\pm1}F)}_2\le C_{K,\chi}
 \sum_{a=0}^j\binom ja\norm{\chi \partial_X^{j-a}F}_2 .
\]
Use $w_Y=R_Yz+Rz_Y$ for the normal derivative and isolate
the last horizontal coefficient,
\[
 \norm{\chi \partial_X w}_{H_X^6}\le C_{K,\chi}\norm v_{H_X^7}
 +C\norm{\chi \partial_X^7R}_{L_Y^\infty L_X^2}\norm z_{L_Y^2L_X^\infty}.
\]
It follows that
\begin{equation}\label{ln:local-velocity}
 \|\chi w_Y\|_{H_X^6}\le C_{K,\chi}\|v\|_{V_X^6},\qquad
 \|\chi \partial_X w\|_{H_X^6}
                    \le C_{K,\chi}\varepsilon^{-1}\|v\|_{V_X^6}.
\end{equation}
The second estimate spends the one displayed scaled horizontal
derivative in \(V_X^6\). No top-surface \(H^8\) bound is used.

\emph{The three products and their time norms.}
In this subsection all coefficient bounds are on the fixed bottom
region, so multiplication by the outer factors of
\eqref{ln:actual-source} preserves the estimates. The one-dimensional
horizontal product estimate is applied at each fixed \(Y\), and
then its factors are placed in the indicated vertical spaces.

\emph{The coordinate-rate product.}
The two endpoints of that product estimate give
\[
 \|\chi D_\phi R[q_v]z\|_{H_X^6}
 \le C_{K,\chi}\left(
 \|v\|_{H_X^6}\|v\|_{V_X^6}
       +\varepsilon^{-1}\|v\|_{H_X^6}\|v\|_{V_X^1}\right).
\]
The first places the low coefficient in \(L^\infty\). The second
places its sixth derivative in \(L_Y^\infty L_X^2\), and
\(z\) in \(L_Y^2H_X^1\subset L_Y^2L_X^\infty\).
Every intermediate horizontal allocation is included by the same
horizontal tame product inequality. Therefore
\begin{equation}\label{ln:rate-time}
 \sqrt\alpha\|\sqrt\tau\,\chi D_\phi R[q_v]z\|_{L^2H_X^6}
 \le C_{K,\chi}\left(
 \sqrt{\alpha t}M_6^{\mathrm{vel}}B_6+\lambda\sqrt t M_6^{\mathrm{vel}}B_1\right).
\end{equation}
In both products we estimate $\|v\|_{H_X^6}$ in $L^\infty_\tau$ and
$\|v\|_{V_X^j}$ in $L^2_\tau$, with $j=6$ and $j=1$, respectively.

\emph{The horizontal transport product.}
By \eqref{s4:pointwise-low},
$\norm{P_v}_\infty+\norm{\partial_X w}_\infty\le C_K(M_6^{\mathrm{vel}}+V_*)$.
Use the horizontal tame inequality in the form
\[
 \|\chi P_v\partial_X w\|_{H_X^6}
 \le C\left(
 \|P_v\|_\infty\|\chi \partial_X w\|_{H_X^6}
       +\|P_v\|_{H_X^6}\|\partial_X w\|_\infty\right).
\]
By \eqref{ln:local-velocity} this is at most
$C_{K,\chi}\eps^{-1}(M_6^{\mathrm{vel}}+V_*)V_6$. Hence
\begin{equation}\label{ln:horizontal-time}
 \sqrt\alpha\|\sqrt\tau\,\chi P_v\partial_X w\|_{L^2H_X^6}
 \le C_{K,\chi}\lambda\sqrt t(M_6^{\mathrm{vel}}+V_*)B_6 .
\end{equation}

\emph{The relative vertical transport product.}
The flux primitive and the extension give
\[
 \|\Gamma\|_\infty\le C\|v\|_{H_X^2},\qquad
 \|\Gamma\|_{L_Y^\infty H_X^6}
       \le C\|P_v\|_{H_X^7}
       \le C\varepsilon^{-1}\|v\|_{V_X^6}.
\]
Here \(Q_v=-\partial_X \int_0^YP_v\,dY\), and the top value of that
primitive supplies the extension input. The appropriate product
allocation is
\[
 \|\chi\Gamma w_Y\|_{H_X^6}
 \le C\left(
 \|\Gamma\|_\infty\|\chi w_Y\|_{H_X^6}
 +\|\Gamma\|_{L_Y^\infty H_X^6}
                           \|w_Y\|_{L_Y^2L_X^\infty}\right).
\]
By horizontal embedding $\norm{w_Y}_{L_Y^2L_X^\infty}\le C_K V_1$.
Thus the product is bounded by $C_{K,\chi}(M_6^{\mathrm{vel}} V_6+\eps^{-1}V_6V_1)$.
Since
\[
 \norm{\sqrt\tau V_6 V_1}_{L^2(0,t)}
 \le \norm{V_6}_{L^2(0,t)}\sup_{0<\tau\le t}\sqrt\tau V_1=B_6S_1,
\]
we obtain
\begin{equation}\label{ln:vertical-time}
 \sqrt\alpha\|\sqrt\tau\,\chi\Gamma w_Y\|_{L^2H_X^6}
 \le C_{K,\chi}
             \left(\sqrt{\alpha t}M_6^{\mathrm{vel}}B_6+\lambda S_1B_6\right).
\end{equation}
Combining \eqref{ln:rate-time}--\eqref{ln:vertical-time}, using
\(B_1\le B_6\) and \(\varepsilon\le1\), proves \eqref{ln:result}.

\end{proof}

\begin{lemma}[The three pressure components other than bottom shear]\label{entry:nonwall}
Decompose the actual pressure as
$\pi=\pi_B+\pi_N+\pi_\kappa+\pi_F$, using the four mixed problems
in \eqref{s2:pressure-data} for wall shear, top normal strain,
top curvature and the actual volume source. Define
\[
 \begin{aligned}
 R_5(\tau)&=\norm{\nabla_\eps(\pi_N+\pi_\kappa+\pi_F)}_{H_X^5},\\
 R_5^{L^1}&=\norm{R_5}_{L^1(0,t)},\qquad R_5^{\mathrm{wt}}=\norm{\sqrt\tau R_5}_{L^2(0,t)} .
 \end{aligned}
\]
With $m=C_K(M_6^{\mathrm{vel}}+V_*)$ as in Lemma~\ref{entry:row} and
the notation of Definition~\ref{s4:spatial-definition},
\begin{align}\label{entry:R-time}
 R_5^{L^1}+R_5^{\mathrm{wt}}\le C_K\bigl[&\eps\sqrt t B_6
    +\eps^4\alpha^{-1/2}\sqrt t Sm+\sqrt{\alpha t}\,mB_6\notag\\
 &+\sqrt\alpha t(K+e)+\alpha^{1/4}t^{3/4}\sqrt{eS}
                                  +\eps\sqrt t S\bigr].
\end{align}
\end{lemma}
\begin{proof}
Write $R_i=\norm{\nabla_\eps\pi_i}_{H_X^5}$ for $i=N,\kappa,F$.
Thus $R_5\le R_N+R_\kappa+R_F$. The multiplier in
\eqref{pressure:top-estimate}
is $b(q)=\sqrt{q\tanh q}$, $q=\eps|k|$, and
$b(q)\le\min(q,\sqrt q)$. Set
$\pi_{\kappa,0}=\pi_\phi[-(\sqrt\alpha/\eps)\kappa_\eps(h_0)]$, writing $\pi_\phi[r]$ for the response $\pi[r]$
as in \eqref{s2:pressure-data}. The index $0$ fixes the top
curvature alone. The elliptic operator still uses the current chart.
The fixed curvature gives
\[
 \norm{\nabla_\eps\pi_{\kappa,0}}_{H_X^5}
 \le C_K\frac{\sqrt\alpha}{\eps}
       \norm{b(\eps|\partial_X|)\kappa_\eps(h_0)}_{H^5}
 \le C_K\sqrt\alpha K.
\]
Put $p=h_{0,X}$, $q=\xi_X$ and temporarily $f=f_\eps$.
The highest differentiated increment is
\[
 \begin{aligned}
 \partial_X^6[f(p+q)-f(p)]={}& f'(p+q)\partial_X^6q+[f'(p+q)-f'(p)]\partial_X^6p\\
 &+\sum_{\substack{r\ge2,\ i_l\ge1\\\sum i_l=6}}
 \frac{6!}{r!\prod_l i_l!}
 \Big[f^{(r)}(u)\prod_l \partial_X^{i_l}u\Big]_{u=p}^{p+q}.
 \end{aligned}
\]
In the sum $i_l\le5$. Subtract one factor at a time in the $H^1$
algebra, using $\norm{\partial_X^{i_l}q}_{H^1}\le\norm\xi_{H^7}$ and the
$O_K(\eps^2)$ derivatives of $f'$ on bounded ranges. The last two
terms together have $H^1$ norm at most $C_K\eps^2\norm\xi_{H^7}$.
Lower differences through order five have $H^1$ norm at most
$C_K\norm\xi_{H^7}$. Here $\eps^{-1}b(\eps|\partial_X|)$ maps $H^1$ to $L^2$.
For $c=f'(p+q)$ and $u=\partial_X^6q$, write $b(\eps|\partial_X|)(cu)=
c b(\eps|\partial_X|)u+[b(\eps|\partial_X|),c]u$. The symbol is Lipschitz, hence
\[
 \norm{[b(\eps|\partial_X|),c]u}_2
 \le C\eps\Big\|\sum_l|k-l||\widehat c_{k-l}||\widehat u_l|\Big\|_{\ell^2_k}
 \le C\eps\norm c_{H^2}\norm u_2 .
\]
This cancels the exterior $\eps^{-1}$. For $q_k=\eps|k|$,
\[
 \eps^{-1}|k|^7 b(q_k)\le
 \begin{cases}|k|^8,& q_k\le1,\\
 \eps^{-1/2}|k|^{15/2},&q_k>1 .
 \end{cases}
\]
Interpolate $H^8$ between $H^7$ and the low-frequency $H^9$ part
of $Z_6$ with exponent $1/2$. On high frequencies the weight is
bounded by $C\eps$ times that of $Z_6$. Thus
\begin{equation}\label{entry:R-cap-point}
 R_\kappa\le C_K\sqrt\alpha
       \{K+\norm\xi_{H^7}^{1/2}Z_6(\xi)^{1/2}
                              +\eps Z_6(\xi)+\norm\xi_{H^7}\}.
\end{equation}
For linearized curvature $\partial_X (c_0\xi_X)$ use $c=c_0$ and
$[\partial_X^6,c_0]q$, whose $H^1$ norm is at most $C_K\eps^2\norm\xi_{H^7}$.
This gives the same bound with the fixed term omitted.

For normal strain let $A=(1,G|_1)/(1+(G|_1)^2)$ locally. By
\eqref{pressure:normal-strain}, for $j\le5$,
\[
 \partial_X^jN_h=-2\eps\sum_{a+b+c=j}\frac{j!}{a!b!c!}
 \partial_X^aA\cdot[(\partial_X^{b+1}R)\partial_X^cz+(\partial_X^bR)\partial_X^{c+1}z]|_1 .
\]
Here $\norm A_{H^6}\le C_K$. Write $|u|_{j,\eps}$ for the top
$L^2$ norm with multiplier $\langle k\rangle^j(1+q_k^2)^{1/4}$.
By the same doubling and convolution argument as for $W_r$,
\[
 |uv|_{j,\eps}\le C_j(|u|_{j,\eps}\norm v_{H^1}
                                   +\norm u_{H^1}|v|_{j,\eps}).
\]
The square norm $\lvert\operatorname{Tr}_1(g-g_0)\rvert_{6,\eps}^2$ has multiplier
\[
 \langle k\rangle^{12}(1+q_k^2)^{1/2}
 [(q_k\coth q_k)^2+q_k^2]\le C
 \begin{cases}
 \langle k\rangle^{14},&q_k\le1,\\
 \eps^6\langle k\rangle^{12}|k|^6/(1+q_k^3),&q_k>1 .
 \end{cases}
\]
Indeed the high-frequency factor after $\langle k\rangle^{12}$
is comparable to $q_k^3$. In $\partial_X^6R(g)$ the term $dR(g)\partial_X^6g$ uses
the $H^2$ coefficient as multiplier on the scaled half derivative
(by convolution with $\langle k\rangle^{1/2}|\widehat{dR}_k|$).
The other products in \eqref{s4:chain-rule} are bounded in $H^1$.
Including $g_0$ we get
\[
 \begin{aligned}
 |R|_{6,\eps}&\le C_K(1+e+\eps^3 Z_6(\xi)),\\
 |Rz|_{6,\eps}&\le C_K\{V_6+V_1+\eps^3 Z_6(\xi)m\}.
 \end{aligned}
\]
Here and in these products traces are understood. We used
$\norm{z|_1}_{H^1}\le C\min(V_1,m)$ by vertical integration and
\eqref{s4:pointwise-low}, and $|z|_{6,\eps}\le C V_6$ by
\eqref{s2:scaled-traces}. Applying the product bound again at $j=5$
to $A\cdot \partial_X (Rz)$ and using $|A|_{5,\eps}\le C_K$ gives
\begin{equation}\label{entry:R-normal-point}
 R_N\le C_K\{\eps\norm v_{V_X^6}+\eps^4 Z_6(\xi)m\}.
\end{equation}
The volume density is precisely $\mathbf f$ in
\eqref{pressure:actual-force}. Its bottom value is zero, so the
mixed pressure problem for $\pi_F$ has zero top datum and zero
bottom conormal datum. The spatial estimate gives
\[
 R_F\le C_K\norm{\mathbf f}_{H_X^5}\le C_K\sqrt\alpha m\norm v_{V_X^6}.
\]
Here we used \eqref{s4:n-five}. Add the three pointwise bounds
\eqref{entry:R-cap-point}, \eqref{entry:R-normal-point} and the
last display. Since
\[
 \sqrt\alpha\norm{\norm\xi_{H^7}^{1/2}Z_6(\xi)^{1/2}}_{L^2}
 \le\sqrt\alpha e^{1/2}t^{1/4}\norm{Z_6(\xi)}_{L^2}^{1/2}
 =\alpha^{1/4}t^{1/4}\sqrt{eS},
\]
we have
\[
 \norm{R_5}_{L^2}\le C_K\big[
 \eps B_6+\eps^4\alpha^{-1/2}Sm+\sqrt\alpha mB_6+
 \sqrt{\alpha t}(K+e)+\alpha^{1/4}t^{1/4}\sqrt{eS}+\eps S\big].
\]
Use $R_5^{L^1}+R_5^{\mathrm{wt}}\le2\sqrt t\norm{R_5}_{L^2}$ to conclude.
\end{proof}

\begin{lemma}[A localized time-weighted acceleration test]
\label{entry:wall-test}
Let a bounded positive chart
$\phi=Yh_0+E_\eps\xi$, with $h_0\in H^9$ and $\xi\in H^7$,
and a smooth constrained flux $v$ with
$z=z_v=(P_v,\eps Q_v)$ satisfy
\begin{equation}\label{entry:wall-test-parent}
 C_\phi z_\tau+\mathcal L_\phi z+\nabla_\eps\pi=\mathbf f,\qquad
 \mathcal L_\phi z=-JR_\phi^{\mathsf T}
                         \Delta_\phi(R_\phi z).
\end{equation}
Keep the same $\chi$. The force is arbitrary subject to the two
spatial estimates below. At each time set
\[
 \begin{aligned}
 V_6&=\norm v_{V_X^6},
 &Y_6&=\norm{\chi z_{YY}}_{H_X^6},\\
 A_\chi&=\norm{\chi z_\tau}_{H_X^6},
 &G_5&=\norm{\nabla_\eps\pi}_{H_X^5},\\
 Q_6&=\norm{\chi \mathbf f}_{H_X^6},
 &L_{\mathrm{low}}&=\norm{z_\tau}_2+\norm z_{H_\eps^2}.
 \end{aligned}
\]
For the actual solution \eqref{pressure:local-graph-eq} and
\eqref{pressure:observation-eq} give the two bounds below with
the $R_5$ of Lemma~\ref{entry:nonwall}. The sum $A_6$ in the first
spatial estimate satisfies $A_\chi\le A_6\le\sqrt7 A_\chi$.
More generally, let $R_5$ be any nonnegative majorant such that
\begin{equation}\label{entry:wall-test-spatial}
 \begin{aligned}
 Y_6&\le C_K(A_\chi+V_6+Q_6+\eps^{-1}G_5),\\
 G_5&\le C_K\eps(\sqrt{V_6Y_6}+V_6)+R_5,
 \end{aligned}
\end{equation}
and the coefficient time derivative of the localized viscous form
below is bounded by
$|(a_\chi)_\tau(\partial_X^6z,\partial_X^6z)|\le C_K\rho(\tau)V_6^2$.
Then, with $\rho_*=\sup_{[0,t]}\rho$,
\begin{equation}\label{entry:wall-test-estimate}
 \int_0^t\tau A_\chi^2\dd\tau
 \le C_K\left[
 (1+t+t\rho_*)\int_0^tV_6^2\dd\tau
 +\int_0^t\tau\{Q_6^2+\eps^{-2}R_5^2+L_{\mathrm{low}}^2\}\dd\tau
 \right].
\end{equation}
The estimate also holds after a time translation, with the time
weight equal to the distance from the translated left endpoint.
In particular put $B_6=\norm{V_6}_{L^2}$, $L_0=\norm{z_\tau}_{L^2L^2}
+\norm z_{L^2 H_\eps^2}$, $\mathcal Q=\norm{\sqrt\tau Q_6}_{L^2}$,
$R_5^{L^1}=\norm{R_5}_{L^1}$ and $R_5^{\mathrm{wt}}=\norm{\sqrt\tau R_5}_{L^2}$. Then
\begin{align}
 \norm{\sqrt\tau A_\chi}_{L^2}+\norm{\sqrt\tau Y_6}_{L^2}
 &\le C_K[(1+t+t\rho_*)^{1/2}B_6+\sqrt t L_0+
 \mathcal Q+\eps^{-1}R_5^{\mathrm{wt}}],\label{s4:wall-y}\\
 \norm{G_5}_{L^1}+\norm{\sqrt\tau G_5}_{L^2}
 &\le C_K[\eps(1+t+t\rho_*)^{1/2}B_6+\eps\sqrt t L_0\notag\\
 &\hspace{23mm}+\eps\mathcal Q+R_5^{L^1}+R_5^{\mathrm{wt}}].\label{s4:wall-both}
\end{align}
\end{lemma}
\begin{proof}
First combine \eqref{entry:wall-test-spatial} pointwise.
The inequality $C_K\sqrt{V_6Y_6}\le Y_6/2+C_KV_6$ yields
\begin{equation}\label{entry:wall-test-joined}
 Y_6\le C_K(A_\chi+V_6+Q_6+\eps^{-1}R_5).
\end{equation}
This is the absorption of Corollary~\ref{pressure:wall-absorption}.
Substitute it back into the second line of \eqref{entry:wall-test-spatial}.
For any $\eta>0$, Young's inequality gives
\[
 \begin{aligned}
 \eps^{-1}G_5&\le C_K(\sqrt{V_6A_\chi}+V_6+\sqrt{V_6Q_6}
                 +\sqrt{V_6 R_5/\eps}+\eps^{-1}R_5)\\
 &\le\eta A_\chi+C_{K,\eta}(V_6+Q_6+\eps^{-1}R_5).
 \end{aligned}
\]
Put $u=\partial_X^6 z$. Invert, differentiate and multiply back as in
Lemma~\ref{entry:row}. In the interior,
\[
 \begin{aligned}
 C_\phi u_\tau+\mathcal L_\phi u+\nabla_\eps \partial_X^6\pi
 &= C_\phi \partial_X^6(C_\phi^{-1}\mathbf f)-C_\phi[\partial_X^6,C_\phi^{-1}\mathcal L_\phi]z\\
 &\quad-C_\phi[\partial_X^6,C_\phi^{-1}]\nabla_\eps\pi .
 \end{aligned}
\]
Pair with $\tau\chi^2 u_\tau$ to obtain
\begin{align}\label{entry:wall-test-four}
 &\tau\int_\cS\chi^2u_\tau^{\mathsf T}C_\phi u_\tau
     +\tau\int_\cS\mathcal L_\phi u\cdot\chi^2u_\tau
 \notag\\
 &\quad=
 \underbrace{\tau\int_\cS C_\phi \partial_X^6(C_\phi^{-1}\mathbf f)
                                 \cdot\chi^2u_\tau}_{I_f}
 -\underbrace{\tau\int_\cS C_\phi[\partial_X^6,C_\phi^{-1}\mathcal L_\phi]z
                                 \cdot\chi^2u_\tau}_{I_a}
 \notag\\
 &\qquad+
 \underbrace{\tau\int_\cS(\chi^2)'\partial_X^6\pi\,(u_\tau)_2}_{I_p}
 -\underbrace{\tau\sum_{r=1}^6\binom6r
       \int_\cS\chi^2\nabla_\eps \partial_X^{6-r}\pi
                  \cdot(\partial_X^rC_\phi^{-1})C_\phi u_\tau}_{I_c}.
\end{align}
For the principal pressure term,
\[
 \operatorname{div}_\eps u_\tau=0,\qquad
 \operatorname{div}_\eps(\chi^2 u_\tau)=(\chi^2)'(u_\tau)_2 .
\]
Thus integration by parts leaves $I_p$ in
\eqref{entry:wall-test-four}. The cutoff removes the top boundary
term and no slip gives $u_\tau|_0=0$ at the bottom.

Define the localized viscous form
\[
 a_\chi(y,w)=\frac12\int_\cS\chi^2J
       \mathbb D_\phi(R_\phi y):\mathbb D_\phi(R_\phi w),
 \qquad b_Y=\nabla_\phi Y=(-G/J,J^{-1}).
\]
The full stress Green identity gives
\begin{align}\label{entry:wall-test-viscous}
 \tau\int_\cS\mathcal L_\phi u\cdot\chi^2u_\tau
 ={}&\frac12\partial_\tau\{\tau a_\chi(u,u)\}
      -\frac12a_\chi(u,u)-\frac{\tau}{2}(a_\chi)_\tau(u,u)
 \notag\\
 &+2\tau\int_\cS J\chi\chi'
    \{\mathbb D_\phi(R_\phi u)b_Y\}\cdot R_\phi u_\tau .
\end{align}
The last integral is bounded by
$C_K\tau V_6A_\chi\le\nu\tau A_\chi^2+C_{K,\nu}\tau V_6^2$.
The two form terms are bounded by
$C_KV_6^2+C_K\tau\rho(\tau)V_6^2$.
Thus, with $(a_\chi)_\tau$ acting on coefficients only,
\[
 \begin{aligned}
 c_M\tau\norm{\chi u_\tau}_2^2+\tfrac12\partial_\tau(\tau a_\chi(u,u))
 &\le C_{K,\nu}(1+\tau+\tau\rho)V_6^2+\nu\tau A_\chi^2\\
 &\quad+|I_f|+|I_a|+|I_p|+|I_c|.
 \end{aligned}
\]
For $I_f$ use its full product rule,
\[
 C_\phi \partial_X^6(C_\phi^{-1}\mathbf f)
 =\sum_{r=0}^6\binom6r C_\phi(\partial_X^rC_\phi^{-1})\partial_X^{6-r}\mathbf f .
\]
The local multiplication estimate preceding \eqref{ln:local-velocity}
bounds the norm after multiplication by $\chi$ by
$C_K\sum_{r=0}^6\norm{\chi \partial_X^{6-r}\mathbf f}_2\le C_K Q_6$. Thus
$|I_f|\le C_K\tau Q_6A_\chi
\le\nu\tau A_\chi^2+C_{K,\nu}\tau Q_6^2$.

For $I_a$, use $C_\phi=JR_\phi^{\mathsf T}R_\phi$.
Writing $b=G/J$, $a=1/J$, $D_1=\delta_X-b\partial_Y$,
$D_2=a\partial_Y$, one obtains
\[
 \begin{aligned}
 C_\phi^{-1}\mathcal L_\phi z
 &=-R_\phi^{-1}\Delta_\phi(R_\phi z)\\
 &=-\Delta_\phi z-2R_\phi^{-1}\sum_{i=1}^2(D_iR_\phi)D_i z
                  -R_\phi^{-1}(\Delta_\phi R_\phi)z,\\
 \Delta_\phi&=\delta_X^2-2b\delta_X\partial_Y+(a^2+b^2)\partial_Y^2
 +(-\delta_X b+b\partial_Yb+a\partial_Ya)\partial_Y .
 \end{aligned}
\]
Thus the coefficients $b_\mu$ of $\partial_\eps^\mu$ at orders
two, one and zero contain at most zero, one and two scaled derivatives
of $(J,G)$ respectively. By the local extension estimate all derivatives
through $\partial_X^6$ are bounded except possibly $\partial_X^6 b_{0}$, which can
contain $\partial_X^6\delta_X^2G_0=\eps^3Y \partial_X^9h_0$. This belongs to
$L_Y^\infty L_X^2$ and multiplies $z$ in $L_Y^2L_X^\infty$.
The full sum is
\[
 [\partial_X^6,C_\phi^{-1}\mathcal L_\phi]z
  =\sum_{|\mu|\le2}\sum_{r=1}^6\binom6r
                    (\partial_X^rb_\mu)\partial_\eps^\mu \partial_X^{6-r}z .
\]
A second normal derivative has at most five horizontal derivatives.
For $r\ge1$,
\[
 \norm{\delta_X^2 \partial_X^{6-r}z}_2=\eps\norm{\delta_X\partial_X^{7-r}z}_2\le\eps V_6,\quad
 \norm{\delta_X\partial_Y \partial_X^{6-r}z}_2
 =\eps\norm{\partial_Y\partial_X^{7-r}z}_2\le\eps V_6.
\]
The first and zeroth derivatives use $V_6$ directly, giving
\[
 |I_a|\le C_K\tau A_\chi
                  \{\norm{\chi z_{YY}}_{H_X^5}+V_6\}.
\]
Interpolate using this same cutoff:
\[
 \norm{\chi z_{YY}}_{H_X^5}
       \le\zeta Y_6+C_\zeta\norm{\chi z_{YY}}_2
       \le\zeta Y_6+C_\zeta L_{\mathrm{low}}.
\]
Thus \eqref{entry:wall-test-joined} bounds this by
$C_K\zeta(A_\chi+V_6+Q_6+\eps^{-1}R_5)+C_\zeta L_{\rm low}$.
Choose $C_K^2\zeta\le\nu/2$ and apply Young to the other factors, giving
\begin{equation}\label{entry:wall-test-commutator}
 |I_a|\le\nu\tau A_\chi^2+
 C_{K,\nu}\tau(V_6^2+Q_6^2+\eps^{-2}R_5^2+L_{\mathrm{low}}^2).
\end{equation}

For $I_p$ use $\partial_X^6\pi=\eps^{-1}\delta_X\partial_X^5\pi$ and
$(\chi^2)'=2\chi\chi'$. In $I_c$ the coefficient
$(\partial_X^rC_\phi^{-1})C_\phi$ is bounded locally through $r=6$ by
the same extension estimate. Hence
\[
 |I_p|\le C_K\tau\eps^{-1}G_5A_\chi,\qquad
 |I_c|\le C_K\tau G_5A_\chi.
\]
Apply the arbitrary relative bound for $\eps^{-1}G_5$ above with
$C_K\eta\le\nu/2$, then Young's inequality, to obtain
\begin{equation}\label{entry:wall-test-pressure}
 |I_p|+|I_c|\le\nu\tau A_\chi^2+
                      C_{K,\nu}\tau(V_6^2+Q_6^2+\eps^{-2}R_5^2).
\end{equation}
Finally, horizontal Fourier summation gives
\[
 A_\chi^2\le C_6\{\norm{\chi \partial_X^6z_\tau}_2^2+\norm{z_\tau}_2^2\},
 \qquad C_6=7.
\]
If $c_M$ is the mass coercivity constant, choose the four Young
allowances (cutoff, $I_f$, $I_a$, and $I_p+I_c$) so that
$4C_6\nu\le c_M/2$. Their highest acceleration contributions
then use at most half of the mass term. The remaining low
acceleration correction is bounded by $4C_6\nu\tau L_{\rm low}^2$.
After \eqref{entry:wall-test-commutator} and
\eqref{entry:wall-test-pressure} the result is
\[
 \begin{aligned}
 \tfrac{c_M}2\tau\norm{\chi u_\tau}_2^2+
 \tfrac12\partial_\tau(\tau a_\chi(u,u))
 &\le C_K(1+\tau+\tau\rho)V_6^2\\
 &\quad+C_K\tau(Q_6^2+\eps^{-2}R_5^2+L_{\rm low}^2).
 \end{aligned}
\]
Integrate, adding the low correction to recover $A_\chi$ and
retaining the nonnegative terminal form $t a_\chi(u(t),u(t))/2$.
The initial weighted form is zero. The unweighted form,
cutoff, and coefficient-rate integrals give respectively
$CB_6^2$, $CtB_6^2$, and $Ct\rho_*B_6^2$.
Combining these terms proves \eqref{entry:wall-test-estimate}.
Time translation changes only the origin of the weight.
Taking square roots and using \eqref{entry:wall-test-joined}
with $\norm{\sqrt\tau V_6}_{L^2}\le\sqrt t B_6$ gives
\eqref{s4:wall-y}. For $Y_w=\norm{\sqrt\tau Y_6}_{L^2}$,
H\"older with $4,4,2$ on $V_6^{1/2},(\sqrt\tau Y_6)^{1/2},\tau^{-1/4}$
and Cauchy--Schwarz respectively give
\[
 \int_0^t\sqrt{V_6Y_6}\dd\tau\le\sqrt2\,t^{1/4}\sqrt{B_6Y_w},\qquad
 \int_0^t\tau V_6Y_6\dd\tau\le\sqrt t B_6Y_w .
\]
Apply $2t^{1/4}\sqrt{B_6Y_w}\le\sqrt t B_6+Y_w$ in the second line
of \eqref{entry:wall-test-spatial}, then use \eqref{s4:wall-y}.
The outer $\eps$ cancels $\eps^{-1}$ on $R_5^{\mathrm{wt}}$, proving
\eqref{s4:wall-both}.
\end{proof}

\begin{proposition}[The pressure integral on the initial interval]
\label{entry:pressure-integral}
For $0<t\le L$ on an existing strong interval with $X_6(t)\le\eta_{\rm in}$,
\begin{equation}\label{entry:pressure-integral-bound}
 \mathfrak P_5(t)\le C_K\{
       \eps(1+L)[X_6(t)+\delta]+\sqrt\alpha(1+L)K\}.
\end{equation}
The same assertion holds with $L=1$ on the unit interval.
\end{proposition}
\begin{proof}
For the same cutoff and notation as in Lemma~\ref{entry:wall-test},
\eqref{pressure:local-graph-eq} and \eqref{pressure:observation-eq}
give \eqref{entry:wall-test-spatial} with the actual $R_5$. In particular
\begin{equation}\label{entry:wall-pointwise}
 Y_6\le C_K(A_\chi+V_6+Q_6+\eps^{-1}R_5).
\end{equation}

Apply Lemma~\ref{entry:wall-test} to the actual strong equation
\eqref{pressure:strong} with the density
$\mathbf f=-\sqrt\alpha\mathbf N_\phi(v,v)$ from \eqref{pressure:actual-force}.
The pressure estimates just displayed are exactly
\eqref{entry:wall-test-spatial}, with the nonwall remainder $R_5$
of \eqref{entry:R-time}. Since $h_\tau=\sqrt\alpha Bv$,
\eqref{entry:low-coefficients} and its localized version give
$\rho_*\le C_K\sqrt\alpha M_6^{\mathrm{vel}}$. These inputs use only the
existing solution on $[0,t]$.

Write
\[
 \begin{aligned}
 L_0&=\norm{v_\tau}_{L^2(0,t;H)}
                      +\norm z_{L^2(0,t;H_\eps^2)},\\
 \mathcal A&=\norm{\sqrt\tau A_\chi}_{L^2(0,t)},\qquad
 \mathcal Q=\norm{\sqrt\tau Q_6}_{L^2(0,t)}.
 \end{aligned}
\]
Using $\int_0^t\tau L_{\mathrm{low}}^2\le tL_0^2$ in
\eqref{entry:wall-test-estimate} gives
\begin{equation}\label{entry:wall-time}
 \mathcal A^2\le C_K\{(1+t+\sqrt\alpha tM_6^{\mathrm{vel}})B_6^2
                      +tL_0^2+\mathcal Q^2+\eps^{-2}(R_5^{\mathrm{wt}})^2\}.
\end{equation}
To estimate $L_0$, first subtract the actual capillary pressure
\[
 \pi_{\mathrm{cap}}(X,\tau)
       =-\frac{\sqrt\alpha}{\eps}\kappa_\eps(h(X,\tau)),
 \qquad \widehat\pi=\pi-\pi_{\mathrm{cap}}.
\]
This pressure is independent of $Y$, so
$\nabla_\eps\pi_{\mathrm{cap}}
=(-\sqrt\alpha \partial_X \kappa_\eps(h),0)$.
The original strong equation and its full traction become
\begin{equation}\label{entry:low-graph-capillary}
 \begin{cases}
 \mathcal L_\phi z+\nabla_\eps\widehat\pi
     =-C_\phi z_\tau+\mathbf f+\sqrt\alpha(\partial_X \kappa_\eps(h),0),
                       &\text{in }\cS,\\
 (\widehat\pi I-\mathbb D_\phi(R_\phi z))n_h=0,
                       &Y=1,\\
 z=0,                  &Y=0 .
 \end{cases}
\end{equation}
Indeed the original traction is
$-(\sqrt\alpha/\eps)\kappa_\eps(h)n_h$ and is canceled exactly
by $\pi_{\mathrm{cap}}n_h$. Apply the actual-chart Stokes
estimate \eqref{pressure:general-base-estimate} to
\eqref{entry:low-graph-capillary}. The actual density products
in \eqref{s4:strong-density}--\eqref{s4:strong-inertia} give
$\norm{\mathbf f}_2\le C_K\sqrt\alpha M_4^{\mathrm{vel}}\norm v_{V_X^1}$.
Consequently
\[
 \begin{aligned}
 \norm z_{H_\eps^2}
   &\le C_K\{\norm{v_\tau}_H+
                  \sqrt\alpha M_4^{\mathrm{vel}}\norm v_{V_X^1}+\sqrt\alpha K\},\\
 L_0&\le C_K\{A_0+\sqrt\alpha M_4^{\mathrm{vel}}B_1+\sqrt{\alpha t}K\}\\
    &\le C_K\{\delta+\sqrt{\alpha t}K+\sqrt\alpha X_6^2\}.
 \end{aligned}
\]
The last line uses \eqref{s4:zero-form-target} on $t\le L$ and
$M_4^{\mathrm{vel}},B_1\le X_6$.
By \eqref{entry:wall-time} and \eqref{entry:wall-pointwise},
\[
 \begin{aligned}
 \mathcal A&\le C_K[(1+t+\sqrt\alpha tM_6^{\mathrm{vel}})^{1/2}B_6+
 \sqrt t L_0+\mathcal Q+\eps^{-1}R_5^{\mathrm{wt}}],\\
 Y_w&\le C_K(\mathcal A+\sqrt t B_6+\mathcal Q+\eps^{-1}R_5^{\mathrm{wt}}).
 \end{aligned}
\]
Thus \eqref{s4:wall-both} gives
\begin{equation}\label{entry:wall-pressure-pre}
 \mathfrak P_5(t)\le C_K[\eps(1+t+\sqrt\alpha tM_6^{\mathrm{vel}})^{1/2}B_6+
 \eps\sqrt tL_0+\eps\mathcal Q+R_5^{L^1}+R_5^{\mathrm{wt}}].
\end{equation}
With $X=X_6(t)$, \eqref{ln:result}, Remark~\ref{s4:aux-form}
and \eqref{entry:J0S1-simple} give
\[
 \mathcal Q\le C_K\lambda B_6
 [(1+\sqrt t)X+\sqrt t\delta+\sqrt\alpha(\sqrt t+t)K].
\]
For $X,\delta,\sqrt\alpha L\le1$, $\eps\mathcal Q\le
C_K\sqrt\alpha(1+\sqrt t)X$. Since $m\le C_K(X+\delta+\sqrt{\alpha t}K)$,
$e,B_6,S\le X$ and $\alpha^{1/4}=\Rr^{1/4}\eps$, we obtain from
\eqref{entry:R-time} and the bound on $L_0$
\[
 \begin{aligned}
 R_5^{L^1}+R_5^{\mathrm{wt}}&\le C_K[\eps(1+t)X+\sqrt\alpha t K],\\
 \eps\sqrt t L_0&\le C_K\eps(\sqrt t\delta+\sqrt\alpha tK+
                                      \sqrt{\alpha t}X^2).
 \end{aligned}
\]
Consequently $\mathfrak P_5(t)\le C_K[\eps(1+t)(X+\delta)+\sqrt\alpha tK]$,
which proves \eqref{entry:pressure-integral-bound} including $t\le1$.
\end{proof}

\begin{lemma}[A static test for the surface dissipation]\label{entry:surface-test}
In the fixed neighborhood of Definition~\ref{s4:data-definition}
assume the coefficient bounds \eqref{entry:low-coefficients}.
Suppose a sufficiently regular pair $(u,f)$ satisfies
\[
 M_h(u_\tau,\Phi)+a_h(u,\Phi)+\sqrt\alpha K_0(f,B\Phi)=F(\Phi),
 \qquad f_\tau=\sqrt\alpha Bu,
\]
where $f$ has zero mean. Assume
$|F_H(\Phi)|\le h_1(\tau)\norm\Phi_H$,
$|F_V(\Phi)|\le d_1(\tau)\norm\Phi_V$ and $F=F_H+F_V$,
with $h_1\in L^1(0,t)$, $d_1\in L^2(0,t)$.
If $e$ is sufficiently small, then
\begin{equation}\label{entry:surface-test-bound}
 \begin{aligned}
 &\sup_{[0,t]}(\norm u_H^2+\norm f_{H^1}^2)
       +\int_0^t(\norm u_V^2+\alpha Z_0(f)^2)\dd\tau\\
 &\quad\le C_Ke^{C_K\sqrt\alpha tM_6^{\mathrm{vel}}}
       \{\norm{u(0)}_H^2+\norm{f(0)}_{H^1}^2
                              +\norm{h_1}_{L^1}^2+\norm{d_1}_{L^2}^2\}.
 \end{aligned}
\end{equation}
\end{lemma}
\begin{proof}
Let $l_f=l_{h_0,f}$ be the stationary velocity of
Section~\ref{s2:stokes}, so $a_0(l_f,\Phi)=-K_0(f,B\Phi)$.
With $\Phi=u$, the equation reads
$M_h(u_\tau,u)+a_h(u,u)+\sqrt\alpha K_0(f,Bu)=F(u)$.
By kinematics and the product rule this gives
\[
 \tfrac12\partial_\tau\{M_h(u,u)+K_0(f,f)\}+a_h(u,u)
                 =F(u)+\tfrac12\dot M_h(u,u).
\]
With $\Phi=-\theta\sqrt\alpha l_f$ it gives
\[
 -\theta\sqrt\alpha M_h(u_\tau,l_f)-\theta\sqrt\alpha a_h(u,l_f)
 -\theta\alpha K_0(f,Bl_f)=-\theta\sqrt\alpha F(l_f).
\]
Since the response is linear at fixed geometry, $(l_f)_\tau=\sqrt\alpha l_{Bu}$.
Using symmetry and the defining equation,
\[
 \begin{aligned}
 -\theta\sqrt\alpha M_h(u_\tau,l_f)
 &= -\theta\sqrt\alpha\partial_\tau M_h(u,l_f)
 +\theta\sqrt\alpha\dot M_h(u,l_f)+\theta\alpha M_h(u,l_{Bu}),\\
 -\theta\sqrt\alpha a_h(u,l_f)
 &=\theta\sqrt\alpha K_0(f,Bu)-\theta\sqrt\alpha(a_h-a_0)(u,l_f),\\
 -\theta\alpha K_0(f,Bl_f)&=\theta\alpha a_0(l_f,l_f).
 \end{aligned}
\]
As $\sqrt\alpha K_0(f,Bu)=\tfrac12\partial_\tau K_0(f,f)$, we have
\begin{align}\label{entry:cross-identity}
 \partial_\tau\{-\theta\sqrt\alpha M_h(u,l_f)
                  +\tfrac\theta2K_0(f,f)\}
       +\theta\alpha a_0(l_f,l_f)
 ={}&-\theta\sqrt\alpha F(l_f)
     -\theta\sqrt\alpha\dot M_h(u,l_f)\notag\\
 &-\theta\alpha M_h(u,l_{Bu})
     +\theta\sqrt\alpha(a_h-a_0)(u,l_f).
\end{align}
Define
\[
 \mathcal E=\tfrac12M_h(u,u)+\tfrac{1+\theta}{2}K_0(f,f)
                                      -\theta\sqrt\alpha M_h(u,l_f).
\]
Addition yields
\begin{equation}\label{s4:combined}
 \begin{aligned}
 \mathcal E'+a_h(u,u)+\theta\alpha a_0(l_f,l_f)
 &=F(u-\theta\sqrt\alpha l_f)+\tfrac12\dot M_h(u,u)\\
 &\quad-\theta\sqrt\alpha\dot M_h(u,l_f)-\theta\alpha M_h(u,l_{Bu})\\
 &\quad+\theta\sqrt\alpha(a_h-a_0)(u,l_f).
 \end{aligned}
\end{equation}
By \eqref{s2:coercivity} and \eqref{s2:lift-dissipation-bound} the
positive terms control $c_a\norm u_V^2+\theta c_s\alpha Z_0(f)^2$.
By \eqref{s2:lift-mass-bounds},
\[
 \theta\sqrt\alpha|M_h(u,l_f)|\le C_K\theta\sqrt{\Rr}\norm u_H\norm f_{H^1}.
\]
Thus mass coercivity and mean-zero Poincar\'e give
$\mathcal E\asymp_K\norm u_H^2+\norm f_{H^1}^2$ for sufficiently small
fixed $\theta$.

The moving mass in $M_h(g,l_{Bu})$ requires a dual problem on the
initial geometry, $a_0(q,\Phi)=M_h(g,\Phi)$. Testing with $q$ gives
$c_a\norm q_V^2\le C_K\norm g_H\norm q_V$. The scaled derivative solves
\[
 a_0(\delta_X q,\Phi)=-M_h(g,\delta_X\Phi)
                         -\eps a_0^{[1]}(q,\Phi).
\]
Indeed test first with a negative backward scaled difference.
The forward coefficient difference is uniformly bounded by
\eqref{s2:frozen-form-derivatives}, the translated $q$ has the same
$V$ norm, and the backward difference of $\Phi$ in $H$ is bounded by
$\norm\Phi_V$. Coercivity on the forward difference and weak passage
to the limit thus give, with $c_0=f_\eps'(h_{0,X})$,
\[
 \norm q_V+\norm{\eps \partial_X q}_V\le C_K\norm g_H,
 \qquad
 \alpha M_h(g,l_{Bu})
       =-\Rr\int_\TT c_0\eps \partial_X (z_u)_2|_1\,
                                      \eps \partial_X (z_q)_2|_1.
\]
The first factor in the last pairing lies in $H_\eps^{-1/2}$ and
the second in $H_\eps^{1/2}$. The trace inequality yields
$\alpha|M_h(g,l_{Bu})|\le C_K\Rr\norm g_H\norm u_V$.

Take $g=u$. In addition to energy positivity, require
$C_K\theta\Rr\le c_a/4$ to absorb this term. No restriction on the
fixed Reynolds parameter is needed. The constants were fixed on
$e\le\bar e$. By Lemma~\ref{s4:horizontal-sources},
\[
 \theta\sqrt\alpha|(a_h-a_0)(u,l_f)|
 \le C_K\theta e\norm u_V\sqrt\alpha Z_0(f)
 \le\tfrac{\theta c_s}4\alpha Z_0(f)^2+C_K\theta e^2\norm u_V^2.
\]
Now choose $e_*\le\bar e$ with $C_K\theta e_*^2\le c_a/4$
and assume $e\le e_*$. By \eqref{entry:low-coefficients},
\[
 \begin{aligned}
 \tfrac12|\dot M_h(u,u)|&\le C_K\sqrt\alpha M_6^{\mathrm{vel}}\mathcal E,\\
 \theta\sqrt\alpha|\dot M_h(u,l_f)|
 &\le C_K\theta\alpha M_6^{\mathrm{vel}}\norm u_H\norm{l_f}_H
 \le C_K\sqrt\alpha M_6^{\mathrm{vel}}\mathcal E .
 \end{aligned}
\]
The two bounds on the stationary response give
\[
 \begin{aligned}
 |F(u-\theta\sqrt\alpha l_f)|
 &\le h_1(\norm u_H+\theta\sqrt\alpha\norm{l_f}_H)
 +d_1(\norm u_V+\theta\sqrt\alpha\norm{l_f}_V)\\
 &\le C_K h_1\mathcal E^{1/2}+C_Kd_1(\norm u_V+\theta\sqrt\alpha Z_0(f)).
 \end{aligned}
\]
Young's inequality absorbs the last product using $c_a/4$ and
$\theta c_s/4$ of the respective dissipations. At least a quarter of
each remains. Hence
\[
 \mathcal E'+c_K(\norm u_V^2+\alpha Z_0(f)^2)
 \le \lambda_0\mathcal E+C_K h_1\mathcal E^{1/2}+C_Kd_1^2,
 \qquad \lambda_0=C_K\sqrt\alpha M_6^{\mathrm{vel}} .
\]
Multiply by $e^{-\lambda_0\tau}$. For $s\le t$,
\[
 \int_0^s e^{-\lambda_0\tau}h_1\mathcal E^{1/2}\dd\tau
 \le\norm{h_1}_{L^1(0,t)}
 \sup_{[0,t]}(e^{-\lambda_0\tau}\mathcal E)^{1/2}.
\]
Absorb half the weighted supremum by Young, then use the same bound
in the integral at $s=t$. Removing the weight proves
\eqref{entry:surface-test-bound}.
\end{proof}

\begin{proposition}[Sixth-order control on the initial interval]
\label{entry:sixth-control}\label{n2-entry:spatial-lemma}
For every $t\le L$ in an existing compatible strong interval,
\begin{equation}\label{entry:sixth-bound}
 X_6(t)\le C_K(\delta+\sqrt\alpha LK).
\end{equation}
The geometric lower bound and the small displacement neighborhood
persist on this interval. With $L=1$, the same proof gives
\begin{equation}\label{entry:unit}
 X_6(1)+\norm{v(1)}_{V_X^1}+\norm{v_\tau(1)}_H
                     \le C_K(\delta+\sqrt\alpha K)
\end{equation}
whenever the strong interval reaches $1$.
\end{proposition}
\begin{proof}
Use $u_j=\partial_X^jv$, $\xi_j=\partial_X^j\xi$ from \eqref{entry:row-equation}.
All $\xi_j$ have zero mean by $\xi(0)=0$ and $\int_\TT Bv=0$.
With $\theta$ fixed in Lemma~\ref{entry:surface-test}, set
\[
 E_j=\tfrac12 M_h(u_j,u_j)+\tfrac{1+\theta}2K_0(\xi_j,\xi_j)
 -\theta\sqrt\alpha M_h(u_j,l_{\xi_j}),\qquad
 \mathcal E_6=\sum_{j=0}^6\rho^j E_j .
\]
For fixed $0<\rho<1$, \eqref{s4:combined} and the equivalences
in its proof give
\[
 \begin{aligned}
 \mathcal E_6&\asymp_{K,\rho}\norm v_{H_X^6}^2+\norm\xi_{H^7}^2,\\
 \sum_{j=0}^6\rho^j(\norm{u_j}_V^2+\alpha Z_0(\xi_j)^2)
 &\asymp_\rho\norm v_{V_X^6}^2+\alpha Z_6(\xi)^2 .
 \end{aligned}
\]
Apply \eqref{entry:surface-test-bound} with $(u,f)=(u_j,\xi_j)$.
For $j\ge1$ the first term on the right of the $V^*$ estimate in
\eqref{s4:row-point} contributes
$V_{j-1}^2=\sum_{r<j}\norm{u_r}_V^2$. Thus
\[
 \begin{aligned}
 &\sup_{[0,t]}E_j+\int_0^t(\norm{u_j}_V^2+\alpha Z_0(\xi_j)^2)\dd\tau\\
 &\quad\le C_K e^{C_K\sqrt\alpha tM_6^{\mathrm{vel}}}
 \Big[E_j(0)+\norm{F_{H,j}}_{L^1 H^*}^2+
 \norm{D_j}_{L^2(0,t)}^2+
 \sum_{r<j}\int_0^t\norm{u_r}_V^2\dd\tau\Big].
 \end{aligned}
\]
Assume for now $X_6(t)\le e_*$, $M_6^{\mathrm{vel}},\sqrt\alpha L\le1$, so the
exponential is uniformly bounded. Reverse the order of summation,
\[
 C_K\sum_{r=0}^5\Big(\sum_{j=r+1}^6\rho^j\Big)
 \int_0^t\norm{u_r}_V^2\dd\tau
 \le C_K\frac{\rho}{1-\rho}
 \sum_{r=0}^5\rho^r\int_0^t\norm{u_r}_V^2\dd\tau .
\]
Choose $\rho$ to make the coefficient at most $1/4$, using the
maximum of the constants for this geometry, the initial geometry
and the difference problem below. It follows that
\begin{equation}\label{s4:weighted-sum}
 \begin{aligned}
 &\sup_{[0,t]}\mathcal E_6+
 \sum_j\rho^j\int_0^t(\norm{u_j}_V^2+\alpha Z_0(\xi_j)^2)\dd\tau\\
 &\qquad\le C_K\Big[\mathcal E_6(0)+
 \sum_j\rho^j(\norm{F_{H,j}}_{L^1 H^*}^2+
 \norm{D_j}_{L^2(0,t)}^2)\Big].
 \end{aligned}
\end{equation}
Passing to $X_6^2$ costs at most a fixed factor $C_K\rho^{-6}$.
Since $\mathcal E_6(0)\le C_K\delta^2$, taking square roots gives
\[
 X_6(t)\le C_K[\delta+\sum_j(\norm{F_{H,j}}_{L^1 H^*}
                   +\norm{D_j}_{L^2(0,t)})].
\]
Now insert \eqref{entry:FH}--\eqref{entry:FV}, obtaining
\begin{align}\label{entry:sixth-before}
 X_6(t)\le C_K\bigl[&\delta+\mathfrak P_5(t)+\sqrt\alpha tK
       +\mathcal N_1+(\eps^3/\sqrt\alpha)mS\notag\\
       &+\eps B_6+\eps^2eS+\eps\sqrt{\alpha t}\,e\bigr].
\end{align}
Set $d_*=\delta+\sqrt\alpha LK$, $X=X_6(t)$.
If $X,d_*\le\eta_{\rm in}\le\min\{1,e_*,\bar e\}$, then
$e,B_1,B_6,S\le X$ and
Remark~\ref{s4:aux-form} gives
$m\le C_K(X+\delta+\sqrt{\alpha t}K+\sqrt\alpha X^2)\le C_K(X+d_*)$.
By Proposition~\ref{entry:pressure-integral},
\[
 \delta+\mathfrak P_5(t)+\sqrt\alpha tK
 \le C_K[d_*+\eps(1+L)X]
\]
when $\eps(1+L)\le1$. Since $\sqrt\alpha/\eps=\sqrt{\Rr}\eps$,
\eqref{entry:N1} gives
\[
 \mathcal N_1\le C_K[\eps\sqrt L(X+d_*)X+\eps X^2+
 (\sqrt\alpha L+\eps^2\sqrt L)X(X+d_*)^2].
\]
Finally
\[
 \frac{\eps^3}{\sqrt\alpha}mS\le C_K\eps(X+d_*)X,\qquad
 \eps B_6+\eps^2eS+\eps\sqrt{\alpha t}\,e\le C_K\eps X .
\]
Thus \eqref{entry:sixth-before} implies
\[
 X\le C_Kd_*+
 C_K\{\eta_{\rm in}+\eps(1+L)+\sqrt\alpha L\eta_{\rm in}\}X.
\]
All constants, including those from $\theta,\rho$, are fixed before
$\eta_{\rm in}$ is chosen. Choose $\eta_{\rm in}$ so that $C_K\eta_{\rm in}\le1/6$
and $\norm{J-h_0}_\infty=\norm{\partial_Y E_\eps\xi}_\infty
\le C X\le h_-/4$. For any fixed $L_*$ (chosen below from uniform
decay rates), $\eps(1+L),\sqrt\alpha L\to0$. Take $\delta_*$ small,
then $\eps_*$ small so each of the last two coefficients is at most
$1/6$ and $2C_Kd_*<\eta_{\rm in}/2$. Hence $X\le C_Kd_*+X/2$, or
$X\le2C_Kd_*<\eta_{\rm in}/2$. Since $X_6(0)\le\delta$ and $X_6$ is
continuous on the existing interval, a first time with $X_6=\eta_{\rm in}$
is impossible. This also preserves positivity, proving
\eqref{entry:sixth-bound}. By Remark~\ref{s4:aux-form},
$V_*^2+A_0^2\le C_K(\delta^2+\alpha LK^2+\alpha X^4)
\le C_K(\delta^2+\alpha LK^2)$.

If the interval reaches $1$, take target length one throughout,
including in Proposition~\ref{entry:pressure-integral}.
Then $X_6(1)\le C_K(\delta+\sqrt\alpha K)$, and
\eqref{entry:J0S1-simple} gives
\[
 \begin{gathered}
 \norm{v_\tau(1)}_H\le J_0^{\mathrm{acc}}(1),\qquad \norm{v(1)}_{V_X^1}\le S_1(1),\\
 J_0^{\mathrm{acc}}(1)+S_1(1)\le C_K(X_6(1)+\delta+\sqrt\alpha K).
 \end{gathered}
\]
This proves \eqref{entry:unit}.
\end{proof}

\subsection{The low velocity tail and the surface impulse}\label{entry:tail}

\begin{proposition}[Second-order decay and accumulated displacement]
\label{entry:low-tail}\label{s4:low-decay}
The mass norm has a pointwise tail, while the form norm is
integrated on unit intervals. This uses the natural initial
$H_X^6\cap V$ bounds and the dissipation supplied by the equations.
From here on $M_6^{\mathrm{vel}}$ denotes the supremum $M_6^{\mathrm{vel}}(L)$
on the entire initial interval.
For some $\mu>0$ depending only on the fixed class, an existing
solution on $[0,L]$ satisfies, for each integer $0\le k\le L$
and $0\le\tau\le L$,
\begin{align}\label{entry:tail-bound}
 \sup_{[k,k+1]\cap[0,L]}\norm v_{H_X^2}^2
 +\int_{[k,k+1]\cap[0,L]}\norm v_{V_X^2}^2\dd\tau
       &\le C_K\{\delta^2e^{-\mu k}+\alpha K^2\},\\
 \norm{h(\tau)-h_0}_{H^3}
       &\le C_K\sqrt\alpha (M_6^{\mathrm{vel}})^{1/2}
                 (\delta^{1/2}+\alpha^{1/4}K^{1/2}\tau).
                         \label{entry:impulse}
\end{align}
For $1\le\tau\le L$, the actual acceleration satisfies the finer bound
\begin{equation}\label{entry:acc-tail}
 \norm{v_\tau(\tau)}_H^2
 \le C_K\{(\delta^2+\alpha K^2)e^{-\mu(\tau-1)}+\alpha^2 (M_6^{\mathrm{vel}})^2\}.
\end{equation}
Moreover $\norm{v(\tau)}_{V_X^1}^2\le
C_K(\delta^2e^{-\mu(\tau-1)}+\alpha K^2)$ for $1\le\tau\le L$.
\end{proposition}
\begin{proof}
The second horizontal derivative of the mass term contains
$\partial_Xv_\tau$. We estimate this derivative before testing the
twice differentiated equation. Throughout the proof $M_6^{\mathrm{vel}}\le\eta_{\rm in}$.
For $0\le j\le2$, the complete coefficient and source estimates are
\begin{equation}\label{entry:tail-sources}
 \begin{aligned}
 |M_h^{[j]}(a,c)|&\le C_K\norm a_H\norm c_H,\\
 |a_h^{[j]}(a,c)|&\le C_K\norm a_V\norm c_V,\\
 |\partial_X^j\ell_h(\Phi)|&\le C_KK\norm\Phi_H,\\
 \norm{\partial_X^j\mathbf N_\phi(v,v)}_2
       &\le C_K(\norm v_{H_X^{j+2}}+\eps\norm v_{H_X^{j+3}})V_j
       \le C_K M_6^{\mathrm{vel}} V_j.
 \end{aligned}
\end{equation}
The curvature density is $\partial_X^{j+1}\kappa_\eps(h)$ and uses $h\in H^5$.
The last line is \eqref{s4:strong-inertia}. It uses the horizontal
mass derivatives of both velocity inputs. For $d=v_\tau$ only $V$
is available in the acceleration test, so we use \eqref{s4:weak-n}
instead. The first unit interval is controlled by \eqref{entry:unit},
without initial $V_X^1$ or $V_X^2$ control.

\emph{Zeroth velocity.}
The flux identity $\partial_X P_v+\partial_Y\Gamma_v=-\partial_Yq_v$ gives
$\sqrt\alpha\mathcal N_\phi(v,v;v)=\dot M_h(v,v)/2$.
The test $\Phi=v$ therefore yields
\[
 \tfrac12\partial_\tau M_h(v,v)+a_h(v,v)=\sqrt\alpha\ell_h(v).
\]
Coercivity and Young's inequality give, for fixed $\gamma_0,c>0$,
\begin{equation}\label{entry:zero-tail}
 E_0'+\gamma_0E_0+c\norm v_V^2\le C_K\alpha K^2,
                       \qquad E_0=\tfrac12M_h(v,v).
\end{equation}
Multiplication by $e^{\gamma\tau}$, $0<\gamma<\gamma_0$, controls
both the velocity and its weighted form integral,
\begin{equation}\label{s4:velocity-weight}
 e^{\gamma t}E_0(t)+c\int_0^te^{\gamma s}\norm{v(s)}_V^2\dd s
 \le E_0(0)+C_K\alpha K^2\int_0^te^{\gamma s}\dd s
 \le C_K(\delta^2+\alpha K^2 e^{\gamma t}).
\end{equation}

\emph{Zeroth acceleration.}
Put $d=v_\tau$ and differentiate the original equation:
\begin{align}\label{entry:d-parent}
 M_h(d_\tau,\Phi)+a_h(d,\Phi)
={}&-\dot M_h(d,\Phi)
 -\sqrt\alpha\{\mathcal N_\phi(d,v;\Phi)+\mathcal N_\phi(v,d;\Phi)\}
 \notag\\
 &-\sqrt\alpha D_\phi a_h[q_v](v,\Phi)
 -\alpha D_\phi\mathcal N_\phi[q_v](v,v;\Phi)
 -\alpha K_h(Bv,B\Phi).
\end{align}
Testing by $d$, the first line together with the mass rate is
bounded by $C_K(\sqrt\alpha+\sqrt\alpha/\eps)M_6^{\mathrm{vel}}\norm d_V^2$ by
\eqref{s4:weak-n} and \eqref{entry:low-coefficients}.
Take $\eps_*$ small enough to spend at most $c_a/4$ here.
For the second line use \eqref{s2:geometry-rate},
\eqref{s4:shape-n} and the horizontal density
\eqref{s4:capillary-density}. With $\nu=c_a/12$ the three bounds are
\[
 \begin{aligned}
 C_K\sqrt\alpha M_6^{\mathrm{vel}}\norm v_V\norm d_V
 &\le\nu\norm d_V^2+C_K\alpha (M_6^{\mathrm{vel}})^2\norm v_V^2,\\
 C_K\alpha (M_6^{\mathrm{vel}})^2\norm v_V\norm d_V
 &\le\nu\norm d_V^2+C_K\alpha^2 (M_6^{\mathrm{vel}})^4\norm v_V^2,\\
 C_K\alpha\norm{Bv}_{H^3}\norm d_H
 &\le\nu\norm d_V^2+C_K\alpha^2 (M_6^{\mathrm{vel}})^2 .
 \end{aligned}
\]
Since $\alpha (M_6^{\mathrm{vel}})^2\le1$ and at least half of the viscous form
remains, Poincar\'e gives a fixed $\gamma_d>0$ such that
\begin{equation}\label{entry:d-energy}
 E_d'+\gamma_dE_d+c\norm d_V^2
       \le C_K\alpha (M_6^{\mathrm{vel}})^2\norm v_V^2+C_K\alpha^2(M_6^{\mathrm{vel}})^2,
                   \qquad E_d=\tfrac12M_h(d,d).
\end{equation}
Start at $1$, where \eqref{entry:unit} controls $d(1)$.
Choose $\gamma$ below half the two gaps in
\eqref{entry:zero-tail} and \eqref{entry:d-energy}.
Multiplying by $e^{\gamma(s-1)}$ and integrating gives
\[
 \begin{aligned}
 e^{\gamma(t-1)}E_d(t)+c\int_1^t e^{\gamma(s-1)}\norm d_V^2\dd s
 &\le E_d(1)+C_K\alpha (M_6^{\mathrm{vel}})^2\int_1^t e^{\gamma(s-1)}\norm v_V^2\dd s\\
 &\quad+C_K\alpha^2 (M_6^{\mathrm{vel}})^2 e^{\gamma(t-1)} .
 \end{aligned}
\]
The velocity integral is bounded by
$C_K(\delta^2+\alpha K^2 e^{\gamma(t-1)})$ by
\eqref{s4:velocity-weight}. Hence
\begin{equation}\label{entry:d-weight}
 \sup_{1\le s\le t}e^{\gamma(s-1)}\norm{d(s)}_H^2
 +\int_1^t e^{\gamma(s-1)}\norm d_V^2\dd s
 \le C_K\{\delta^2+\alpha K^2+\alpha^2(M_6^{\mathrm{vel}})^2e^{\gamma(t-1)}\}.
\end{equation}
Thus \eqref{entry:acc-tail} follows for $\mu\le\gamma$.
The differentiated capillary force carries $\alpha$ and the
persistent part of the velocity integral supplies another $\alpha$
to the geometric terms. Both preserve $(M_6^{\mathrm{vel}})^2$. Finally test the
original equation at time $t$ by $v$. By \eqref{entry:tail-sources},
\[
 c_a\norm v_V^2\le C_K(\norm d_H+\sqrt\alpha K)\norm v_V
                    +C_K\sqrt\alpha M_6^{\mathrm{vel}}\norm v_V^2.
\]
After absorption this gives
\begin{equation}\label{entry:point-form}
 \norm{v(t)}_V^2\le C_K\{\norm{d(t)}_H^2+\alpha K^2\},\qquad t\ge1.
\end{equation}

\emph{One horizontal velocity derivative.}
Use $r=\partial_X v$ in \eqref{entry:r-parent} and test by $r$.
The mass and viscous coefficient terms are bounded by
$C_K\norm d_H\norm r_H$ and $C_K\norm v_V\norm r_V$;
the nonlinear $r$ term is absorbed by its small factor
$\sqrt\alpha M_6^{\mathrm{vel}}$ by \eqref{entry:tail-sources}. Thus
\[
 E_r'+\gamma_rE_r+c\norm r_V^2
       \le C_K(\norm d_H^2+\norm v_V^2+\alpha K^2),
                       \qquad E_r=\tfrac12M_h(r,r).
\]
Decrease $\gamma$ if necessary so that $0<\gamma<\gamma_r$.
Combining this estimate with \eqref{entry:d-weight},
\eqref{entry:point-form}, and the bound for $\partial_X v(1)$ in \eqref{entry:unit} gives
\begin{equation}\label{entry:one-weight}
 \sup_{1\le s\le t}e^{\gamma(s-1)}\norm{v(s)}_{H_X^1}^2
 +\int_1^t e^{\gamma(s-1)}\norm v_{V_X^1}^2\dd s
       \le C_K\{\delta^2+\alpha K^2e^{\gamma(t-1)}\}.
\end{equation}

\emph{The first form derivative and the second velocity derivative.}
The twice differentiated mass coefficient produces
$-2M_h^{[1]}(r_\tau,\Phi)$. We first control $r_\tau$ in $L^2 H$.
Testing \eqref{entry:r-parent} by $r_\tau$ gives only its mass norm.
To avoid its form norm use
\[
 -a_h^{[1]}(v,r_\tau)=-\partial_\tau a_h^{[1]}(v,r)+\dot a_h^{[1]}(v,r)+a_h^{[1]}(d,r).
\]
This gives
\begin{align}\label{entry:G1-parent}
 \partial_\tau\{\tfrac12a_h(r,r)+a_h^{[1]}(v,r)\}+M_h(r_\tau,r_\tau)
={}&\underbrace{\tfrac12\dot a_h(r,r)+\dot a_h^{[1]}(v,r)+a_h^{[1]}(d,r)}_{\mathrm I}
 \notag\\
 &+\underbrace{\sqrt\alpha \partial_X \ell_h(r_\tau)}_{\mathrm {II}}
 +\underbrace{(-\sqrt\alpha\int \partial_X \mathbf N_\phi(v,v)\cdot z_{r_\tau})}_{\mathrm {III}}
 \notag\\
 &+\underbrace{(-M_h^{[1]}(d,r_\tau))}_{\mathrm {IV}}.
\end{align}
The coefficient group satisfies
$|\mathrm I|\le C_K(\norm v_{V_X^1}^2+\norm d_V^2)$.
The other three absolute values are, before Young,
\[
 C_K\sqrt\alpha K\norm{r_\tau}_H,\quad
 C_K\sqrt\alpha M_6^{\mathrm{vel}}\norm v_{V_X^1}\norm{r_\tau}_H,\quad
 C_K\norm d_H\norm{r_\tau}_H.
\]
Young's inequality absorbs each product using one eighth of
the positive mass term. The remainder
is $C_K[\alpha K^2+\alpha (M_6^{\mathrm{vel}})^2\norm v_{V_X^1}^2+\norm d_H^2]$.
The original equation tested by $d$ reads
\[
 \tfrac12\partial_\tau a_h(v,v)+M_h(d,d)
   =\tfrac12\dot a_h(v,v)+\sqrt\alpha\ell_h(d)
                         -\sqrt\alpha\int\mathbf N_\phi(v,v)\cdot z_d.
\]
Choose a fixed sufficiently large $A_K$ and set
\[
 G_1=\tfrac12a_h(r,r)+a_h^{[1]}(v,r)+\tfrac{A_K}{2}a_h(v,v)
                          \simeq_K\norm v_{V_X^1}^2.
\]
Indeed, by continuity of $a_h^{[1]}$,
\[
 G_1\ge\tfrac{c_a}4\norm r_V^2+
 (A_K c_a/2-C'_K)\norm v_V^2 .
\]
Fix $A_K$ so that the second coefficient is positive. Multiply the
last velocity identity by $A_K$, estimate its loads as in
\eqref{s4:zero-form-estimates}, and add to \eqref{entry:G1-parent}.
As in \eqref{entry:d-energy}, $\alpha (M_6^{\mathrm{vel}})^2\le1$.
Thus $\alpha (M_6^{\mathrm{vel}})^2\norm v_{V_X^1}^2$ is controlled by the first-order
term already on the right, and we obtain
\begin{equation}\label{entry:G1}
 G_1'+c_2\norm{r_\tau}_H^2
 \le C_K(\norm d_V^2+\norm v_{V_X^1}^2+\alpha K^2).
\end{equation}
For $s=\partial_X^2v$ the full equation is
\begin{align}\label{entry:second-row}
 M_h(s_\tau,\Phi)+a_h(s,\Phi)
={}&\sqrt\alpha \partial_X^2\ell_h(\Phi)-\sqrt\alpha \partial_X^2\mathcal N_\phi(v,v)(\Phi)
 \notag\\
 &-2M_h^{[1]}(r_\tau,\Phi)-M_h^{[2]}(d,\Phi)
                   -2a_h^{[1]}(r,\Phi)-a_h^{[2]}(v,\Phi).
\end{align}
Test by $s$ and add the two lower equations.
By \eqref{entry:tail-sources}, before Young's inequality the
commutators cost at most
\[
 C_K(\norm{r_\tau}_H+\norm d_H+\norm v_{V_X^1})\norm v_{V_X^2}.
\]
Transport and the coefficient rates cost at most
$C_K\sqrt\alpha M_6^{\mathrm{vel}}\norm v_{V_X^2}^2$ and are absorbed for small
$\eps$. Retaining the time-dependent mass form gives
\[
 \begin{aligned}
 &\tfrac12\frac{\dd}{\dd\tau}\sum_{j=0}^2 M_h(\partial_X^jv,\partial_X^jv)
   +c_1\norm v_{V_X^2}^2\\
 &\qquad\le C_1\norm{r_\tau}_H^2+
 C_K(\norm d_H^2+\norm v_{V_X^1}^2+\alpha K^2).
 \end{aligned}
\]
With $A_K$ fixed, take $B_Kc_2\ge2C_1$ and add $B_K$ times
\eqref{entry:G1}. The combined energy satisfies
\[
 \begin{aligned}
 \mathcal E^{\mathrm{comb}}_2
 &=\tfrac12\sum_{j=0}^2 M_h(\partial_X^jv,\partial_X^jv)+B_KG_1\\
 &\asymp_K\norm v_{H_X^2}^2+\norm v_{V_X^1}^2
 \le C_K\norm v_{V_X^2}^2 .
 \end{aligned}
\]
Reserve a fixed fraction of $c_1\norm v_{V_X^2}^2$ for exponential
decay. For some $\gamma_2>0$,
\begin{equation}\label{entry:tail-combined}
 \partial_\tau\mathcal E^{\mathrm{comb}}_2+\gamma_2\mathcal E^{\mathrm{comb}}_2
   +c\norm v_{V_X^2}^2
 \le C_K(\norm d_V^2+\norm v_{V_X^1}^2+\alpha K^2).
\end{equation}
The initial value at $1$ follows from \eqref{entry:unit}.
Choose the common exponential weight $\mu=\gamma$ below all the
fixed decay rates, including $\gamma_2$. With this weight
\eqref{entry:d-weight} controls both squared norms of $d$,
since $V\hookrightarrow H$, and \eqref{entry:one-weight} controls
the first-order velocity dissipation. Integration gives
\[
 \begin{aligned}
 &\sup_{1\le s\le t} e^{\mu(s-1)}
       (\norm{v(s)}_{H_X^2}^2+\norm{v(s)}_{V_X^1}^2)
  +\int_1^t e^{\mu(s-1)}\norm{v(s)}_{V_X^2}^2\dd s\\
 &\qquad\le C_K(\delta^2+\alpha K^2 e^{\mu(t-1)}).
 \end{aligned}
\]
For $k\ge1$ put $t=\min(k+1,L)$, multiply by $e^{-\mu(k-1)}$
and restrict to $[k,t]$ to obtain \eqref{entry:tail-bound}.
For $k=0$ use \eqref{entry:unit}. This calculation
uses an integral of $\norm v_{V_X^2}^2$, with no initial
$V_X^2$ bound.

For the displacement, the flux identity and interpolation give
\[
 \norm{Bv}_{H^3}\le C\norm v_{H_X^4}
       \le C (M_6^{\mathrm{vel}})^{1/2}\norm v_{H_X^2}^{1/2}.
\]
The fourth root of the squared mass bound consequently gives
\begin{align}\label{entry:impulse-integral}
 \norm{h(\tau)-h_0}_{H^3}
 &\le\sqrt\alpha\int_0^\tau\norm{Bv(s)}_{H^3}\dd s\notag\\
 &\le C_K\sqrt\alpha (M_6^{\mathrm{vel}})^{1/2}
       \int_0^\tau
        \{\delta^{1/2}e^{-\mu\lfloor s\rfloor/4}
                             +\alpha^{1/4}K^{1/2}\}\dd s\notag\\
 &\le C_K\sqrt\alpha (M_6^{\mathrm{vel}})^{1/2}
       \left\{\frac{\delta^{1/2}}{1-e^{-\mu/4}}
                                 +\alpha^{1/4}K^{1/2}\tau\right\}.
\end{align}
Absorbing the fixed geometric sum into $C_K$ proves
\eqref{entry:impulse}.
\end{proof}

\subsection{The two estimates at the prescribed entrance time}

\begin{proposition}[The low mixed entrance]\label{entry:low}\label{s4:entry-proposition}
At the time $T_e$ in \eqref{s4:entry-time}, an existing strong solution
satisfies \eqref{s4:entry-budget} relative to the original reference $(A,b)$.
\end{proposition}
\begin{proof}
Set $Z(\tau)=v(\tau)-\sqrt\alpha A(\alpha\tau)$, so
$Z(L)=\sqrt\alpha W(T_e)$ and $\eta(T_e)=h(L)-b(T_e)$.
By \eqref{s4:entry-energy} we have to estimate
\[
 E_\kappa(T_e)\asymp_K
 \alpha\norm W_{H_X^2}^2+\norm\eta_{H^3}^2+
 \alpha\norm{\Lambda_\kappa W}_H^2+\norm{\Lambda_\kappa\eta}_{H^1}^2 .
\]
The static comparison divides the acceleration by $\sqrt\alpha$.
The time derivative of $W$ introduces the additional factor
$c_\kappa/\alpha$, so the precise tail matters here. Fix $L_*$
large enough that $e^{-\mu(L-1)}\le\eps^{10}$. By \eqref{entry:acc-tail},
\begin{equation}\label{entry:acc-at-L}
 \norm{v_\tau(L)}_H^2
 \le C_K[(\delta^2+\alpha K^2)\eps^{10}+\alpha^2 (M_6^{\mathrm{vel}})^2],\qquad
 \frac{\norm{v_\tau(L)}_H}{\sqrt\alpha}\le C_K\eps^2 .
\end{equation}
At fast time $L$ the slow time is $T_e=\alpha L$.
Use \eqref{s3:entry-low}--\eqref{s3:entry-high} of
Corollary~\ref{s3:entry-reference} for the reference velocity and
displacement, divide \eqref{s3:entry-jets} for $\Lambda_\kappa A$
by $\kappa\eps^2$ to bound $A_T$, and use
\eqref{s3:static-entry-load} for the static residual. Thus at $T_e$,
\[
 \begin{aligned}
 \norm A_V+\norm A_{H_X^6}+\norm{A_T}_H&\le C_K,\quad
 \norm{b-h_0}_{H^3}\le C_K\alpha L,\\
 \norm{a_b(A,\cdot)-\ell_b}_{V^*}&\le C_K\eps^4,\quad
 \norm{\Lambda_\kappa A}_H\le C_K\kappa\eps^2 .
 \end{aligned}
\]
By \eqref{entry:sixth-bound} take $B_e=C_K[\delta+\eps^2(1+L)]$
so that $M_6^{\mathrm{vel}}+\sqrt\alpha\norm A_{H_X^6}\le B_e$.
Adding the two displacements from $h_0$ and using
\eqref{entry:impulse} gives
\begin{align}\label{s4:entry-surface}
 J_e:=\norm{\eta(T_e)}_{H^3}
 &\le C_K\{\sqrt\alpha B_e^{1/2}\delta^{1/2}
                   +\alpha^{3/4}B_e^{1/2}L+\alpha L\},\notag\\
 J_e^2/\alpha
 &\le C_K\{B_e\delta+\sqrt\alpha B_eL^2+\alpha L^2\}
 \le C_K\{\delta^2+\eps^2\delta L^2+\eps^4L^3\}.
\end{align}
In the small fixed ball this also gives $J_e\le C_K\eps^2$.
Use this latter bound for static comparison, keeping the squared
estimate for the energy. By \eqref{entry:point-form} and
\eqref{entry:tail-bound},
\begin{equation}\label{entry:V-at-L}
 \norm{v(L)}_V\le C_K(\norm{v_\tau(L)}_H+\sqrt\alpha K)
 \le C_K\sqrt\alpha,\qquad \norm{v(L)}_{H_X^2}\le C_K\sqrt\alpha .
\end{equation}
The exact static error equation at $L$ is
\begin{align}\label{entry:static-error}
 a_h(Z,\Phi)={}&\underbrace{-M_h(v_\tau,\Phi)}_{\mathrm I}
 +\underbrace{\sqrt\alpha(\ell_h-\ell_b)(\Phi)}_{\mathrm {II}}
 +\underbrace{(-\sqrt\alpha(a_h-a_b)(A,\Phi))}_{\mathrm {III}}\notag\\
 &+\underbrace{(-\sqrt\alpha\{a_b(A,\Phi)-\ell_b(\Phi)\})}_{\mathrm {IV}}
 +\underbrace{(-\sqrt\alpha\mathcal N_\phi(v,v;\Phi))}_{\mathrm V}.
\end{align}
Along $h_\theta=b+\theta\eta$, $\phi_\theta=\phi_b+\theta E_\eps\eta$,
both thickness and Jacobian have uniform positive lower bounds by
convexity. Using the flux formula and periodicity twice gives
\[
 \begin{aligned}
 (\ell_h-\ell_b)(\Phi)
 &=-\int_0^1\!\int_\TT f_\eps'(h_{\theta,X})\eta_X(B\Phi)_X\dd X\dd\theta\\
 &=\int_0^1\!\int_\cS
 \partial_X^2(f_\eps'(h_{\theta,X})\eta_X) P_\Phi\,\dd X\dd Y\dd\theta .
 \end{aligned}
\]
The $H^2$ product bound gives $C_K J_e\norm\Phi_H$.
Integrating \eqref{s2:geometry-rate} in direction $E_\eps\eta$ gives
\[
 |(a_h-a_b)(A,\Phi)|\le C_K
 (\norm\eta_{H^1}+\eps\norm\eta_{H^2}+\eps^2\norm\eta_{H^3})
 \norm A_V\norm\Phi_V\le C_K J_e\norm\Phi_V .
\]
Finally by horizontal interpolation and \eqref{s4:strong-inertia},
\[
 \begin{aligned}
 \eps\norm{v(L)}_{H_X^3}
 &\le C\eps\norm{v(L)}_{H_X^2}^{3/4} B_e^{1/4}
 \le C_K\eps\alpha^{3/8}B_e^{1/4}\le C_K\sqrt\alpha,\\
 \norm{\mathbf N_\phi(v,v)(L)}_2
 &\le C_K(\norm v_{H_X^2}+\eps\norm v_{H_X^3})\norm v_V\le C_K\alpha .
 \end{aligned}
\]
Thus, componentwise in \eqref{entry:static-error},
\begin{equation}\label{entry:static-terms}
 \frac{(|\mathrm I|,|\mathrm {II}|,|\mathrm {III}|,|\mathrm {IV}|,|\mathrm V|)}
 {\sqrt\alpha}
 \le C_K\Big(\frac{\norm{v_\tau(L)}_H}{\sqrt\alpha},J_e,J_e,\eps^4,\alpha\Big)
 \norm\Phi_V .
\end{equation}
Divide by $\sqrt\alpha$, test with $W$ and use coercivity,
\begin{equation}\label{entry:Z-low}
 \norm W_H+\norm W_V
 \le C_K\Big(\frac{\norm{v_\tau(L)}_H}{\sqrt\alpha}+J_e+\eps^4\Big)
 \le C_K\eps^2 .
\end{equation}
The endpoints for interpolation of the error are
$\norm{Z(L)}_H\le C_K\sqrt\alpha\eps^2$ and
$\norm{Z(L)}_{H_X^6}\le M_6^{\mathrm{vel}}+\sqrt\alpha\norm A_{H_X^6}\le B_e$.
Thus $\norm W_{H_X^2}^2$ is bounded by
\begin{equation}\label{entry:Z-two}
 \frac{\norm{Z(L)}_{H_X^2}^2}{\alpha}
 \le C\alpha^{-1}\norm{Z(L)}_H^{4/3}\norm{Z(L)}_{H_X^6}^{2/3}
 \le C_K\alpha^{-1/3}\eps^{8/3}B_e^{2/3}
 \le C_K\eps^{4/3}B_e^{2/3}.
\end{equation}
The two time derivatives at $T_e$ are exactly
\[
 \Lambda_\kappa W=\frac{c_\kappa}{\alpha\sqrt\alpha}v_\tau(L)-c_\kappa A_T,
 \qquad \Lambda_\kappa\eta=c_\kappa BW
 =\frac{c_\kappa}{\sqrt\alpha}BZ(L)
\]
by the two kinematic equations. Using \eqref{entry:acc-at-L} and
$\norm{BW}_{H^1}\le C\norm W_{H_X^2}$ we obtain
\begin{equation}\label{s4:time-entry}
 \begin{aligned}
 \norm{\Lambda_\kappa W}_H^2&\le C_K\frac{\kappa^2}{\Rr}
 \left[\frac{\eps^{10}}{\alpha^2}(\delta^2+\alpha K^2)+(M_6^{\mathrm{vel}})^2\right]
 +C_K\kappa^2\eps^4,\\
 \alpha^{-1}\norm{\Lambda_\kappa\eta}_{H^1}^2
 &\le C\frac{\kappa^2}{\Rr}\norm W_{H_X^2}^2 .
 \end{aligned}
\end{equation}
In particular $c_\kappa^2/\alpha=\kappa^2/\Rr$ is fixed.
Replacing $(M_6^{\mathrm{vel}})^2$ by a class constant would leave a nonvanishing
bound even at $\delta=0$. Instead use $M_6^{\mathrm{vel}}\le B_e$ and
$\eps^{10}/\alpha^2=\eps^2/\Rr^2$. Combining
\eqref{s4:entry-surface}, \eqref{entry:Z-two} and
\eqref{s4:time-entry} gives
\[
 \begin{aligned}
 E_\kappa(T_e)/\alpha
 &\le C_K[J_e^2/\alpha+(1+\kappa^2/\Rr)\eps^{4/3} B_e^{2/3}
       +\kappa^2(\eps^2(\delta^2+\alpha)+B_e^2+\eps^4)]\\
 &\le C_K[\delta^2+\eps^2(1+\delta L^2)+\eps^4 L^3+
           \eps^{4/3}(\delta+\eps^2(1+L))^{2/3}]
 = C_K b_\eps(\delta).
 \end{aligned}
\]
\end{proof}

The preceding mixed estimate will be paired with a sharper bound
at six horizontal derivatives. The estimate for $X_6$ preserves
the initial squared size $\delta^2$; the long-time estimate uses
$\delta^2/L$ at the same entrance time.
The homogeneous initial-velocity part of the frozen solution below
has velocity decay $\tau^{-1}$ and surface decay $\tau^{-1/2}$.
The constant force contributes $C_K\sqrt\alpha K$ to the velocity
and $C_K\sqrt{\alpha\tau}K$ to the surface, as in
\eqref{frozen:decay-bound}. We compare the two forced evolutions
so that the initial curvature cancels from their boundary data.
At the prescribed time $L$ the slower of the two homogeneous rates
then determines the squared initial contribution $\delta^2/L$.

\begin{definition}[The frozen auxiliary solution]\label{frozen:definition}
On $\phi_0=Yh_0$ let $(v^f,\xi^f,\pi^f)$ solve the fixed-geometry system
\[
 C_0\partial_\tau z_{v^f}+\mathcal T_{\phi_0}(z_{v^f},\pi^f)=0,
 \qquad \operatorname{div}_\eps z_{v^f}=0\quad\text{in }\cS.
\]
Impose no slip at the bottom. On the top, with outward unit normal
$n_0=n_{h_0}$, impose the full traction
\[
 (\pi^fI-\mathbb D_{\phi_0}(R_0z_{v^f}))n_0
 =-\frac{\sqrt\alpha}{\eps}
       \{\kappa_\eps(h_0)+\partial_X (c_0\xi_X^f)\}n_0,
 \qquad c_0=(1+\eps^2h_{0,X}^2)^{-3/2}.
\]
Since $(R_0z_\Phi)\cdot n_0=\eps B\Phi/\sqrt{1+\eps^2h_{0,X}^2}$
on top, the surface measure cancels the denominator. Integrating
the linear curvature term by parts gives the weak equation below,
which we use together with kinematics and the initial data,
\begin{equation}\label{frozen:equation}
 M_0(v^f_\tau,\Phi)+a_0(v^f,\Phi)+\sqrt\alpha K_0(\xi^f,B\Phi)
       =\sqrt\alpha\ell_{h_0}(\Phi),\qquad
 \xi^f_\tau=\sqrt\alpha Bv^f,\qquad(v^f,\xi^f)(0)=(v_0,0).
\end{equation}
Appendix~\ref{frozen:appendix} constructs this trajectory,
justifies its tests and proves all-time decay for its homogeneous part.
\end{definition}

The homogeneous system omits $\kappa_\eps(h_0)$ from the traction,
equivalently $\sqrt\alpha\ell_{h_0}$ from the weak equation.
Kinematics and the linear capillary force still exchange surface and
kinetic energy. Write $(v^{\rm hom},\xi^{\rm hom})=
(u_{v_0},\xi_{v_0})(t)=\mathcal S_{h_0}(t)(v_0,0)$ in the notation of Appendix~\ref{frozen:appendix}.
Its velocity primitive $\mathcal U_{\rm hom}(t)=
\int_0^tv^{\rm hom}(s)\dd s$ satisfies
$\sqrt\alpha B\mathcal U_{\rm hom}=\xi^{\rm hom}$.
Thus \eqref{frozen:primitive-identity} yields
\[
 \sup_{t\ge0}\norm{\mathcal U_{\rm hom}(t)}_V^2
 +\int_0^\infty\norm{\xi^{\rm hom}(t)}_{H^1}^2\dd t
 \le C_K\norm{v_0}_H^2 .
\]
Time weights and the forward and backward pairing
\eqref{frozen:midpoint} turn this integral into decay.
In the forced problem the common initial curvature cancels in the
comparison. We also need control of the integrated dissipation over
the whole interval before invoking any comparison.

\emph{The common pressure.}
For either geometry put
$\pi_*=-\sqrt\alpha\kappa_\eps(h_0)/\eps$ and subtract it from the
pressure, writing a tilde for the result. Since $\pi_*$ depends only
on $X$, it shares the top value of $\pi_{\kappa,0}$ but in general
solves a different interior equation. With $\kappa_0=\kappa_\eps(h_0)$,
\begin{equation}\label{s4:fixed-pressure}
 \begin{aligned}
 \nabla_\eps\pi_*&=(-\sqrt\alpha \partial_X \kappa_0,0),\qquad
 \norm{\nabla_\eps\pi_*}_{H_X^6}\le C_K\sqrt\alpha K,\\
 \operatorname{div}_\eps(C_\phi^{-1}\nabla_\eps\pi_*)
 &=-\sqrt\alpha[(\eps J_X-G_Y)\partial_X \kappa_0+\eps J \partial_X^2\kappa_0]\\
 &=-\sqrt\alpha\eps J \partial_X^2\kappa_0 .
 \end{aligned}
\end{equation}
Here $G_Y=\eps J_X$ and $G|_0=0$, hence the bottom conormal of
$\pi_*$ is zero. The new momentum force $-\nabla_\eps\pi_*$ need
not vanish at the bottom. Subtract in the pressure problem itself,
leaving its bottom datum unchanged and adding the scalar source
$+\sqrt\alpha\eps J \partial_X^2\kappa_0$ in the divergence equation.
For a test $p$ vanishing at the top, at each $0\le j\le5$,
\[
 \sqrt\alpha\eps\left|\int_\cS \partial_X^j(J \partial_X^2\kappa_0)p\right|
 \le C_K\sqrt\alpha\eps K\norm p_2
 \le C_K\sqrt\alpha\eps K\norm{\nabla_\eps p}_2.
\]
This uses only $h_0\in H^9$. Applying the induction of
\eqref{pressure:elliptic-test} with this functional in place of
the volume term bounds its pressure gradient in $H_X^5$ by
$C_K\sqrt\alpha\eps K$. Indeed all coefficient terms use gradients
of strictly lower horizontal order. The fixed top contribution in
\eqref{entry:R-cap-point} has disappeared.

\begin{proposition}[The frozen solution on the initial interval]
\label{s4:frozen-window}
Let $d_*=\delta+\sqrt\alpha LK$ and put
$\widetilde\pi^f=\pi^f-\pi_*$. With the norms of
Lemma~\ref{entry:wall-test} on $[0,L]$ and
$\mathcal A^f=\norm{\sqrt\tau A_\chi^f}_{L^2}$,
$Y_w^f=\norm{\sqrt\tau Y_6^f}_{L^2}$, one has
\begin{align}
 X_6(v^f,\xi^f;[0,L])+V_*^f+A_0^f+L_0^f&\le C_K d_*,\label{s4:frozen-x}\\
 \mathcal A^f+Y_w^f&\le C_K(1+L)d_*,\notag\\
 \norm{\nabla_\eps\widetilde\pi^f}_{L^1H_X^5}
 +\norm{\sqrt\tau\nabla_\eps\widetilde\pi^f}_{L^2H_X^5}
 &\le C_K\eps(1+L)d_* .\label{s4:frozen-p}
\end{align}
The regularizations of Corollary~\ref{s4:frozen-smooth} satisfy
these bounds with $D_*=d_*+d_r$ in place of $d_*$, where $d_r$ is the initial error in \eqref{s4:initial-r}.
\end{proposition}
\begin{proof}
Use the time-smoothed forced trajectory, suppress $r$ on the fields,
and write $X^f=X_6(v^f,\xi^f;[0,L])$. It is finite for fixed parameters
by Appendix~\ref{frozen:appendix}. By \eqref{frozen:cap-density}
the velocity equation has horizontal density
$\sqrt\alpha[\partial_X \kappa_0+\partial_X^2(c_0 \partial_X \xi^f)]$.
With $v_\tau^f$ as test the load is bounded by
\[
 C_K\sqrt\alpha(K+\norm{\xi^f}_{H^3})\norm{v_\tau^f}_H
 \le\tfrac12 M_0(v_\tau^f,v_\tau^f)+C_K\alpha(K+X^f)^2.
\]
Integrate from zero, using $\norm{v^f(0)}_V\le\delta+d_r$.
For low Stokes recovery alone subtract the entire pressure
$-\sqrt\alpha[\kappa_0+\partial_X (c_0 \partial_X \xi^f)]/\eps$, which leaves zero
traction and the same bulk density. By
\eqref{pressure:general-base-estimate},
\[
 V_*^f+A_0^f+L_0^f\le C_K[\delta+d_r+\sqrt{\alpha L}(K+X^f)].
\]

For the high pressure subtract only $\pi_*$. Then $\rho_*=0$ and
$\mathcal Q^f\le C_K\sqrt\alpha LK$. In
Lemma~\ref{entry:nonwall} the normal strain with fixed geometry
gives $C_K\eps V_6^f$ and the linear curvature estimate uses
$c_0$ with $\xi^f$. There is no transport. Adding the scalar
contribution from \eqref{s4:fixed-pressure} gives
\[
 R_5^{L^1,f}+R_5^{\mathrm{wt},f}\le C_K[
 (\eps\sqrt L+\alpha^{1/4}L^{3/4}+\sqrt\alpha L)X^f+
 \sqrt\alpha\eps LK].
\]
In particular \eqref{s4:wall-y} and \eqref{s4:wall-both} give
\[
 \begin{aligned}
 \mathcal A^f+Y_w^f&\le C_K(1+L)(X^f+D_*),\\
 \norm{\nabla_\eps\widetilde\pi^f}_{L^1H_X^5}+
 \norm{\sqrt\tau\nabla_\eps\widetilde\pi^f}_{L^2H_X^5}
 &\le C_K\eps(1+L)(X^f+D_*).
 \end{aligned}
\]

Apply the inverse-mass calculation of \eqref{entry:row-full}
to the reduced equation. The fixed force has
$\norm{C_0 \partial_X^j(C_0^{-1}\nabla_\eps\pi_*)}_{L^1L^2}
\le C_K\sqrt\alpha LK$. The fixed viscous commutators are lower order
by \eqref{s4:viscous-comm}. The remaining terms in $L^2V^*$ are
bounded by $C_K(\eps B_6^f+\eps^2 S^f)$ by the normal strain estimate
and \eqref{s4:cap-comm}. The two tests of
Lemma~\ref{entry:surface-test} have zero coefficient rates and
no viscous geometric difference. Thus \eqref{s4:weighted-sum}
with the fixed weights gives
\[
 X^f\le C_K[\delta+d_r+\sqrt\alpha LK+
 \norm{\nabla_\eps\widetilde\pi^f}_{L^1 H_X^5}+
 (\eps+\eps^2)X^f]
 \le C_K D_*+C_K\eps(1+L)X^f .
\]
Absorb the last term and substitute back in the preceding bounds.
Corollary~\ref{s4:frozen-smooth} permits $r\downarrow0$.
For the weighted velocity derivatives use weak lower semicontinuity
in $L^2$ and distributional identification. All constants are
independent of $r$ and of high norms used for the tests.
\end{proof}

\begin{lemma}[Comparison with the frozen solution]\label{entry:comparison}
Let $d_* =\delta+\sqrt\alpha LK$. On an existing strong interval
$[0,L]$,
\begin{equation}\label{entry:comparison-bound}
 X_6(v-v^f,\xi-\xi^f;[0,L])\le C_K\eps(1+L)^2d_*.
\end{equation}
Here $X_6$ is the same square-sum norm as in
\eqref{s4:spatial-budget}, applied to the pair of differences.
\end{lemma}
\begin{proof}
\emph{Geometry of the difference.}
Use the regularizations from Corollary~\ref{s4:frozen-smooth}
with $D_*=d_*+d_r$ as in Proposition~\ref{s4:frozen-window},
writing $v^f,\xi^f,\pi^f$ for the regularized fields during the
proof. Let $e_v=v-v^f$, $\zeta=\xi-\xi^f$ and
$\pi_e=\widetilde\pi-\widetilde\pi^f$. Then
$\zeta_\tau=\sqrt\alpha Be_v$ and the initial difference has norm
at most $d_r$ in $(H_X^6\cap V)\times H^7$. For the limiting pair
it is zero. By \eqref{n2-entry:main-spatial},
\[
 X_6(v,\xi;[0,L])+V_*+A_0\le C_Kd_*,
 \qquad M_6^{\mathrm{vel}}+B_6+e+S+m\le C_K d_* .
\]
Kinematics and interpolation give
\begin{equation}\label{s4:kinematic-gain}
 \begin{aligned}
 \norm{\xi(\tau)}_{H^5}
 &\le\sqrt\alpha\int_0^\tau\norm{Bv}_{H^5}\dd s
 \le C\sqrt{\alpha\tau} B_6,\\
 \norm{\xi(\tau)}_{H^6}
 &\le C\norm{\xi(\tau)}_{H^5}^{1/2}\norm{\xi(\tau)}_{H^7}^{1/2}
 \le C_K\eps\tau^{1/4}d_* .
 \end{aligned}
\end{equation}
For $p_\xi=\nabla_\eps E_\eps\xi$ the first and second derivative
multipliers are bounded respectively by $C(1+\eps|k|)$ and
$C(\eps|k|+\eps^2|k|^2)$. Thus the next two left sides are bounded
respectively by $C\sup(\norm\xi_{H^6}+\eps\norm\xi_{H^7})$ and
$C\sup(\norm\xi_{H^5}+\eps\norm\xi_{H^6}+\eps^2\norm\xi_{H^7})$,
giving
\begin{equation}\label{se6:increments}
 \begin{split}
 G_*:=\sup\norm{p_\xi}_{L_Y^\infty H_X^6}
       &\le C_K\eps(1+L^{1/4})d_*,\\
 B_*:=\sup\{\norm{p_\xi}_{L_Y^\infty H_X^5}
                 +\norm{\nabla_\eps p_\xi}_{L_Y^\infty H_X^5}\}
       &\le C_K\eps^2(1+\sqrt L)d_*.
 \end{split}
\end{equation}

\emph{Pressure in the two time norms.}
By \eqref{s4:fixed-pressure} the fixed contribution
$C_K\sqrt\alpha LK$ in \eqref{entry:R-time} is replaced by
$C_K\sqrt\alpha\eps LK$. Thus for the reduced pressure the two
nonwall norms sum to at most $C_K\eps(1+L)d_*$. The added force
has $\norm{\sqrt\tau\chi^{\mathrm{wall}}\nabla_\eps\pi_*}_{L^2H_X^6}
\le C_K\sqrt\alpha LK\le C_Kd_*$.
The other force and the low graph norm obey the bounds in
Proposition~\ref{entry:pressure-integral}, hence
$\mathcal Q+L_0\le C_Kd_*$.
By \eqref{s4:wall-y}, $Y_w\le C_K(1+L)d_*$. The two wall integrals
are controlled independently as in \eqref{s4:wall-both},
\[
 \eps\int_0^L\sqrt{V_6Y_6}\dd\tau\le C\eps L^{1/4}\sqrt{B_6Y_w},\quad
 \eps^2\int_0^L\tau V_6Y_6\dd\tau\le\eps^2\sqrt L B_6Y_w.
\]
Adding the bounds for $\eps V_6$ and the nonwall terms gives
\begin{equation}\label{entry:reduced-pressure}
 \norm{\nabla_\eps\widetilde\pi}_{L^1H_X^5}
 +\norm{\sqrt\tau\nabla_\eps\widetilde\pi}_{L^2H_X^5}
       \le C_K\eps(1+L)d_*.
\end{equation}
Together with \eqref{s4:frozen-p} this implies
\begin{equation}\label{entry:difference-pressure}
 \norm{\nabla_\eps\pi_e}_{L^1H_X^5}
                            \le C_K\eps(1+L)D_*.
\end{equation}

\emph{The two Green formulas.}
Write $z=z_v$, $z^f=z_{v^f}$ and $\varphi=z_\Phi$.
Put
\[
 \begin{aligned}
 \mathcal T_h&=\mathcal L_hz+\nabla_\eps\widetilde\pi,
 &k_h&=\kappa_\eps(h)-\kappa_\eps(h_0),\\
 \mathcal T_0&=\mathcal L_0z^f+\nabla_\eps\widetilde\pi^f,
 &k^{\rm lin}_0&=\partial_X (c_0 \partial_X \xi^f).
 \end{aligned}
\]
Invert each mass matrix in its own equation. The equations are
\begin{equation}\label{entry:compare-parent}
 \begin{aligned}
 z_\tau+C_h^{-1}\mathcal T_h
    &=-C_h^{-1}(\nabla_\eps\pi_*+\sqrt\alpha\mathbf N_\phi(v,v)),\\
 z^f_\tau+C_0^{-1}\mathcal T_0&=-C_0^{-1}\nabla_\eps\pi_* .
 \end{aligned}
\end{equation}
The fixed pressure occurs only as a volume force. For $0\le a\le j\le6$ set
\[
 \mathsf K_{0,a}=(\partial_X^a C_0^{-1})C_0,\qquad
 \Delta_a=[\partial_X^a(C_h^{-1}-C_0^{-1})]C_0 .
\]
Differentiate the two equations and pair each with $C_0\varphi$.
Symmetry of the differentiated inverse matrices gives
\begin{equation}\label{s4:comparison-sum}
 \begin{aligned}
 &M_0((\partial_X^je_v)_\tau,\Phi)\\
 &\quad+\sum_{a=0}^j\binom ja\int_\cS
    [\partial_X^{j-a}(\mathcal T_h-\mathcal T_0)\cdot \mathsf K_{0,a}\varphi
                    +\partial_X^{j-a}\mathcal T_h\cdot\Delta_a\varphi]\\
 &=-\int_\cS C_0\partial_X^j[(C_h^{-1}-C_0^{-1})\nabla_\eps\pi_*
                  +\sqrt\alpha C_h^{-1}\mathbf N_\phi(v,v)]\cdot\varphi.
 \end{aligned}
\end{equation}
In particular the right factor $C_0$ lies outside $\partial_X^a$ in $\Delta_a$.
In general $\Delta_a\ne \partial_X^a\Delta_0$ for $a\ge1$.

To evaluate the first integral in brackets, apply
\eqref{pressure:green-derivative} separately to the two stresses
before subtracting. In each summand put $q=j-a$.
For $i=h$ and $i=0$ respectively, the triples
$(z_i,\widetilde\pi_i,k_i)$ in the following formula stand for
\[
 (z,\widetilde\pi,k_h),\qquad (z^f,\widetilde\pi^f,k^{\rm lin}_0).
\]
For every test $\Psi$ vanishing at the bottom,
\begin{equation}\label{entry:compare-Green}
 \begin{aligned}
 \int_\cS \partial_X^q\mathcal T_i\cdot\Psi
 &=\sum_{b=0}^q\binom qb\mathfrak a_i^{[b]}(\partial_X^{q-b}z_i,\Psi)\\
 &\quad-\int_\cS \partial_X^q\widetilde\pi_i\,\operatorname{div}_\eps\Psi
         -\frac{\sqrt\alpha}{\eps}\int_\TT \partial_X^q k_i\,\Psi_2|_1 .
 \end{aligned}
\end{equation}
Each full traction has
zero tangential part on its own surface. This accounts for the
entire boundary work without a separate trace of $P_Y$.
Use the same formula for the second integral with $\Psi=\Delta_a\varphi$.
Both matrix tests vanish at the bottom.

\emph{Pressure and surface work.}
For $a=0$ the first test is $\varphi$, hence its pressure term
vanishes. By \eqref{s4:curvature-parent},
$k_h-k^{\rm lin}_0=\partial_X (c_0\partial_X \zeta)+\partial_X g_\kappa$. Since $\varphi_2|_1=\eps B\Phi$,
the resulting surface work on the left is
\[
 \sqrt\alpha K_0(\partial_X^j\zeta,B\Phi)
 +\sqrt\alpha\int_\TT\big([\partial_X^j,c_0]\partial_X \zeta+\partial_X^jg_\kappa\big)\partial_X (B\Phi).
\]
By Lemma~\ref{s4:curvature}, the two remainders have $L^2V^*$ bounds
$C_K\eps^2\sqrt\alpha\norm{Z_6(\zeta)}_{L^2}$ and $C_K\eps^2 eS$.

For the first test with $a\ge1$ and the second whenever $q\le5$,
use $\widetilde\pi_i|_1+(\sqrt\alpha/\eps)k_i=N_i$, where
$N_i$ is the normal strain in \eqref{pressure:normal-strain}
of $R_i z_i$. The last two terms of \eqref{entry:compare-Green}
then equal
\[
 \int_\cS\nabla_\eps \partial_X^q\widetilde\pi_i\cdot\Psi
            -\int_\TT \partial_X^q N_i\,\Psi_2|_1 .
\]
The first test therefore gives $\nabla_\eps \partial_X^q\pi_e$ and
$\partial_X^q(N_h-N_0)$. On the top, with $A_h^{\rm top}=(1,\eps h_X)/(1+\eps^2h_X^2)$,
\[
 -\frac{N_h-N_0}{2\eps}
 =A_0^{\rm top}\cdot \partial_X (R_0z_{e_v})
   +A_0^{\rm top}\cdot \partial_X ((R_h-R_0)z)
   +(A_h^{\rm top}-A_0^{\rm top})\cdot \partial_X (R_hz),
\]
where $A_0^{\rm top}$ is $A_h^{\rm top}$ evaluated at $h_0$.
The two coefficient differences have $H^6$ norm at most $C_KG_*$
by \eqref{se6:increments}. The $H^5$ product rule and vertical trace give
\[
 \norm{N_h-N_0}_{H^5}\le C_K\eps(\norm{e_v}_{V_X^6}+G_*V_6),
 \qquad \norm{N_h}_{H^5}\le C_K\eps V_6 .
\]
For $a\le5$ the matrices $\mathsf K_{0,a}$ and $\Delta_a$ are bounded by
$C_K$ and $C_KG_*$ in $L^\infty$. At $a=6$ these bounds hold in
$L_Y^\infty L_X^2$ and in $L^2$ on top. Since $q=0$ there, pair the
volume coefficient with a gradient in $L_Y^2H_X^1$ and $\varphi$ in
$L^2$, and the boundary coefficient with the strain in $L^\infty$
and $\varphi|_1$ in $L^2$. The combined volume bound in $H^*$ is thus
\[
 C_K(\norm{\nabla_\eps\pi_e}_{H_X^5}
                 +G_*\norm{\nabla_\eps\widetilde\pi}_{H_X^5}),
\]
and the boundary bound in $V^*$ is
$C_K\eps(\norm{e_v}_{V_X^6}+G_*V_6)$.

Only $(j,a)=(6,0)$ in the second test remains. Keep the pressure
in \eqref{entry:compare-Green} undifferentiated in the normal
variable. The extension estimate in low norms gives
$\norm{\Delta_0}_{W^{1,\infty}_\eps}\le C_K\norm{\xi(\tau)}_{H^5}$.
Use $\eps\norm{\partial_X^6\widetilde\pi}_2
\le\norm{\nabla_\eps\widetilde\pi}_{H_X^5}$ and
\eqref{s4:kinematic-gain} to obtain
\begin{equation}\label{entry:compare-top-pressure}
 \left|\int_\cS \partial_X^6\widetilde\pi\,\operatorname{div}_\eps(\Delta_0\varphi)\right|
 \le C_K(\sqrt\alpha/\eps) B_6\sqrt\tau
          \norm{\nabla_\eps\widetilde\pi}_{H_X^5}\norm\Phi_V .
\end{equation}
The weighted $L^2$ estimate in \eqref{entry:reduced-pressure} bounds
this term in $L^2V^*$ by $C_K\eps^2(1+L)d_*^2$.

For the capillary term, $\Delta_0\varphi$ need not be solenoidal.
On the top put $F=(1+G^2)/J$ and denote by $F_0,G_0,J_0$ the values
at the initial geometry. Multiplying the two matrices gives
\[
 \frac{(\Delta_0)_{21}}{\eps}=-\partial_X \xi\,F_0+(F-F_0)\partial_X h_0,\qquad
 (\Delta_0)_{22}=-\eps \partial_X \xi\, G_0+(F-F_0)J_0.
\]
Both right sides are bounded in $H^2$ by $C_K\norm\xi_{H^5}$.
Let $\mathcal P$ remove the mean. By \eqref{s2:trace-norm},
$\norm{\mathcal P u}_{\mathcal B_\eps}$ is controlled by
$\norm u_{H^{-1}}+\eps^{3/2}\norm u_{H^{1/2}}$.
Use multiplication by an $H^2$ function in each of these inhomogeneous
norms before projecting. Lemma~\ref{s2:trace} controls both norms
with their indicated factors for $B\Phi$, which has mean zero.
For $p=P_\Phi|_1$ the bottom condition and \eqref{s2:scaled-traces} give
\[
 \norm p_{H^{-1}}\le C\norm\Phi_V,\qquad
 \eps^{3/2}\norm p_{H^{1/2}}\le C\eps\norm p_{H_{\eps,\Sigma}^{1/2}}
 \le C\norm\Phi_V.
\]
Consequently
\begin{equation}\label{s4:comparison-trace}
 \begin{aligned}
 \norm{\mathcal P[(\Delta_0\varphi)_2|_1/\eps]}_{\mathcal B_\eps}
 &=\norm{\mathcal P[(\Delta_0)_{21}p/\eps+(\Delta_0)_{22}B\Phi]}_{\mathcal B_\eps}\\
 &\le C_K\norm\xi_{H^5}\norm\Phi_V .
 \end{aligned}
\end{equation}
The zero-mean function $\partial_X^6k_h$ has $\mathcal B_\eps^*$ norm at most
$C_K Z_6(\xi)$ by the $W_6$ product bound of
Lemma~\ref{s4:curvature} applied to $c_0\partial_X \xi+g_\kappa$.
Pair with \eqref{s4:comparison-trace} and integrate in time.
The $L^2V^*$ bound is $C_K\sup\norm\xi_{H^5} S
\le C_K\sqrt{\alpha L}d_*^2$.

\emph{Viscosity and the remaining forces.}
For each $a+b\le j$ write $s=j-a-b$. By
\eqref{entry:compare-Green} the three viscous terms on the left,
each with factor $\binom ja\binom{j-a}b$, are
\[
 \begin{aligned}
 &\mathfrak a_0^{[b]}(\partial_X^s z_{e_v},\mathsf K_{0,a}\varphi),\\
 &(\mathfrak a_h-\mathfrak a_0)^{[b]}(\partial_X^s z,\mathsf K_{0,a}\varphi),
 \qquad \mathfrak a_h^{[b]}(\partial_X^s z,\Delta_a\varphi).
 \end{aligned}
\]
The first gives the fixed principal form when $a=b=0$ and otherwise
the lower viscous terms in \eqref{s4:viscous-comm} with zero map
increment. For each $j$ move the last two terms to the right,
with $\mathfrak a_h=\mathfrak a_\phi$,
$\mathfrak a_0=\mathfrak a_{\phi_0}$ and $s=j-a-b$ in each summand,
\[
 \begin{aligned}
 F^{\mathrm{cmp}}_{\mathrm{visc},j}(\Phi)
 =-\sum_{a+b\le j}\binom ja\binom{j-a}b
 \big[&(\mathfrak a_h-\mathfrak a_0)^{[b]}
        (\partial_X^s z,\mathsf K_{0,a}z_\Phi)\\
      &+\mathfrak a_h^{[b]}(\partial_X^s z,\Delta_a z_\Phi)\big].
 \end{aligned}
\]
Both indices are nonnegative. The full forms act on general vectors.
Only for $a=0$ does $\mathsf K_{0,0}=I$ ensure solenoidality of
the first test. This is a family of functionals indexed by $j$.
For example, if $F_j(\Phi)=\int_\cS C_0\partial_X^jg\cdot z_\Phi$
for a smooth vector density $g$, then
\[
 (\partial_XF_0)(\Phi)=F_1(\Phi)+
       \int_\cS(\partial_XC_0)g\cdot z_\Phi .
\]
Thus even at order one, the position of $C_0$ matters on a
nonflat initial graph.

Use the three strains in \eqref{s4:strain-dictionary}.
For either matrix $M=\mathsf K_{0,a},\Delta_a$, every differentiated test
entry is a component of $M\partial_\mu\varphi+(\partial_\mu M)\varphi$,
where $\partial_\mu=\delta_X$ or $\partial_Y$.
The value entry is $(M\varphi)_1$. Thus
\eqref{s4:strain-coefficient-sum} and
\eqref{s4:viscous-difference-parent} apply with all five entries.
For $a+b=0$ the coefficient difference, including its occurrences
in $\Delta_0$ and $\nabla_\eps\Delta_0$, costs $C_K B_*$ in
$L^\infty$. For $a+b\ge1$, apart from the sixth Hessian derivatives
below, each product has a first derivative of the map through order
six or a second derivative through order five as its highest factor.
The fixed map can also have a second derivative of order six.
Place the largest factor in $L_Y^\infty L_X^2$ and the others in
$L^\infty$. The increment costs $C_K(B_*+G_*)$ by
\eqref{se6:increments} and \eqref{s4:chain-rule}. The velocity factor
in $L_Y^2 H_X^1$ uses $s+1\le6$, leaving the test entry in $L^2$.

If $b=6$ then $a=0$. On the input side \eqref{s4:top-hessian}
multiplies the low velocity in $L^\infty$ and gives
$C_K(\eps e V_1+\eps^3 Z_6(\xi)m)\norm\Phi_V$.
On the test side transfer $\delta_X$ by \eqref{s4:test-transpose},
using $\norm{(\Theta_J,\Theta_G)}_{L_Y^\infty L_X^2}\le G_*$.
The bounded matrix and its scaled derivative can enter the coefficient
in that formula. If $a=6$ then $b=0$ and the only extra highest
derivative in $\partial_\mu\Delta_6$ is
\[
 d(C^{-1})(g_h)[\partial_X^6\partial_\mu(g_h-g_0)]C_0,
 \qquad g_i=(J_i,G_i).
\]
Indeed the derivative of the fixed map in the difference
$d(C^{-1})(g_h)-d(C^{-1})(g_0)$ has a bounded coefficient times
an increment. The directions for $\delta_X,\partial_Y$ are respectively
$\delta_X(\Theta_J,\Theta_G)$ and $\delta_X(-\Theta_G,\Theta_J)$.
Apply \eqref{s4:test-transpose} to each component of $\varphi$.
Both transfers cost $C_KG_* V_2\norm\Phi_V$ and use just one
$L^2$ factor in time. Consequently
\begin{equation}\label{entry:compare-viscous}
 \begin{aligned}
 &\left(\sum_{j=0}^6\norm{F^{\mathrm{cmp}}_{\mathrm{visc},j}}_{L^2(0,L;V^*)}^2\right)^{1/2}\\
 &\qquad\le C_K[(B_*+G_*)B_6+\eps e B_1+\eps^3mS/\sqrt\alpha]
 \le C_K\eps(1+L)d_*^2 .
 \end{aligned}
\end{equation}

In the last line of \eqref{s4:comparison-sum}, apply
\eqref{s4:n-six} and the horizontal product bound for
$C_h^{-1}$ to the transport terms. With
\[
 F^{\mathrm{cmp}}_{\mathrm{tr},j}(\Phi)
 =-\sqrt\alpha\int_\cS C_0\partial_X^j
      [C_h^{-1}\mathbf N_\phi(v,v)]\cdot z_\Phi ,
\]
their sum satisfies
\[
 \begin{aligned}
 &\sum_{j=0}^6\norm{F^{\mathrm{cmp}}_{\mathrm{tr},j}}_{L^1(0,L;H^*)}\\
 &\quad\le C_K[(\sqrt\alpha/\eps)(m\sqrt L B_6+B_6B_1)
             +(\sqrt\alpha Le+\eps^2\sqrt L S)m^2]\\
 &\quad\le C_K\eps(1+L)d_*^2 .
 \end{aligned}
\]
For the other term, the spatial bound \eqref{s4:fixed-pressure} gives
\[
 \norm{C_0\partial_X^j[(C_h^{-1}-C_0^{-1})\nabla_\eps\pi_*]}_{L^1L^2}
 \le C_K\sqrt\alpha LKG_*\le C_K\eps(1+L)d_*^2 .
\]
Here $\sqrt\alpha LK\le d_*$ and \eqref{se6:increments} controls $G_*$.
At the sixth derivative of the matrix use the undifferentiated
gradient in $L_X^\infty$.

\emph{The two energy tests.}
Set $u_j=\partial_X^j e_v$, $\zeta_j=\partial_X^j\zeta$ and
$X^e=X_6(e_v,\zeta;[0,L])$. Collecting the terms above gives
\begin{equation}\label{entry:compare-fixed-row}
 \begin{aligned}
 M_0((u_j)_\tau,\Phi)+a_0(u_j,\Phi)+\sqrt\alpha K_0(\zeta_j,B\Phi)
  &=F_{H,j}(\Phi)+F_{V,j}(\Phi),\\
 (\zeta_j)_\tau&=\sqrt\alpha Bu_j .
 \end{aligned}
\end{equation}
The forces consist of the right side of \eqref{s4:comparison-sum}
and the negatives of all nonprincipal terms of
\eqref{entry:compare-Green} with the indicated matrix tests.
Collect the two gradient terms and the two volume forces in $F_{H,j}$.
In $F_{V,j}$ separate the scalar bounds as in
Lemma~\ref{entry:row}. Let $D_j^{\mathrm{cmp}}$ be the sum
of the pointwise dual norms of the nonprincipal surface and pressure
terms assigned to $V^*$ and of $F^{\mathrm{cmp}}_{\mathrm{visc},j}$.
Then
\[
 \norm{F_{V,j}}_{V^*}\le
 C_K\mathbf1_{\{j\ge1\}}\norm{e_v}_{V_X^{j-1}}+D_j^{\mathrm{cmp}},
\]
omitting the first term at $j=0$.
In summing \eqref{entry:compare-viscous} we lose at most a factor
$\sqrt7$. Before summation in energy we have
\[
 \begin{aligned}
 \sum_j\norm{F_{H,j}}_{L^1H^*}
 &\le C_K[\eps(1+L)D_*+G_*\eps(1+L)d_*+\eps(1+L)d_*^2],\\
 \sum_j\norm{D_j^{\mathrm{cmp}}}_{L^2(0,L)}
 &\le C_K[(\eps+\eps^2)X^e+\eps G_*B_6+\eps^2 e S\\
 &\qquad+(\eps^2(1+L)+\sqrt{\alpha L})d_*^2
                 +\eps(1+L)d_*^2].
 \end{aligned}
\]
Here the first two multiples of $X^e$ come from the normal strain
and the fixed capillary commutator, respectively.

Test \eqref{entry:compare-fixed-row} by $u_j$ and by
$-\theta\sqrt\alpha l_{h_0,\zeta_j}$ as in Lemma~\ref{entry:surface-test}.
Both forms are fixed and all coefficient rates vanish.
With the same $\theta$ and $\rho^j$, the lower viscous terms are
absorbed as in \eqref{s4:weighted-sum}. The initial weighted
energy is at most $C_Kd_r^2$. Taking square roots, using
\eqref{entry:compare-viscous} and absorbing $C_K(\eps+\eps^2)X^e$
gives
\[
 X^e\le C_K[d_r+\eps(1+L)D_*+\eps(1+L)^2 d_*^2].
\]
For fixed $\eps,L$ let $r\downarrow0$ by
Corollary~\ref{s4:frozen-smooth}. Then $d_r\to0$ and $D_*\to d_*$.
Since $d_*\le1$, this gives \eqref{entry:comparison-bound}.
\end{proof}

\begin{proposition}[The sixth-order entrance]\label{entry:high}\label{se6:seed}
At the same time $T_e$, the existing strong solution satisfies
\begin{equation}\label{se6:result}
 \alpha\norm{W(T_e)}_{H_X^6}^2+\norm{\eta(T_e)}_{H^7}^2
                 \le C_K\{\delta^2/L+\eps^4(1+L)\}.
\end{equation}
\end{proposition}
\begin{proof}
The frozen estimate \eqref{frozen:decay-bound} gives
\[
 \norm{v^f(L)}_{H_X^6}^2+\norm{\xi^f(L)}_{H^7}^2
                    \le C_K(\delta^2/L+\alpha LK^2).
\]
Here $L\ge1$ and the slower squared rate $\delta^2/L$ comes
from the homogeneous surface displacement.
By Lemma~\ref{entry:comparison} the squared error is bounded by
$C_K\eps^2(1+L)^4d_*^2$, where
\[
 \begin{aligned}
 \eps^2(1+L)^4d_*^2
 &\le 2\eps^2(1+L)^4(\delta^2+\alpha L^2K^2)\\
 &\le 2\eps^2(1+L)^5(\delta^2/L+\alpha LK^2).
 \end{aligned}
\]
Since $\eps^2(1+L)^5\to0$, it follows that
\[
 \norm{v(L)}_{H_X^6}^2+\norm{\xi(L)}_{H^7}^2
 \le C_K(\delta^2/L+\alpha LK^2).
\]
Finally \eqref{s3:entry-high} of Corollary~\ref{s3:entry-reference} gives
\[
 \alpha\norm{A(T_e)}_{H_X^6}^2+\norm{b(T_e)-h_0}_{H^7}^2
                         \le C_K\eps^4(1+L).
\]
Use $\sqrt\alpha W=v-\sqrt\alpha A$ and
$\eta=\xi-(b-h_0)$, square the triangle inequality, and combine
these three estimates to obtain \eqref{se6:result}.
\end{proof}

\begin{remark}[Decay at the highest order]\label{s4:decay-role}
Proposition~\ref{entry:sixth-control} and
Corollary~\ref{s3:entry-reference} alone would bound the left side of
\eqref{se6:result} by $C_K(\delta^2+\eps^4(1+L)^2)$.
Choosing first $\delta_0$ and then $\eps_0$ small would suffice to
start the high-order estimate in Section~\ref{s5:section}.
For fixed $\delta>0$, however, that bound retains a constant initial
contribution. In \eqref{se6:result} this contribution is $\delta^2/L$
and tends to zero. The tracking estimate of
Theorem~\ref{tracking:existing} then gives convergence after entrance
for the surface in $H^7$, the weighted velocity $\sqrt\alpha W$ in
$H_X^6$ and the corresponding integrated dissipation.
This conclusion gives no unweighted pointwise $H_X^6$ convergence of $W$.
\end{remark}

\begin{proof}[Proof of Theorem~\ref{entry:existing}]
Proposition~\ref{entry:sixth-control} and the first form estimate
supply \eqref{n2-entry:main-spatial} on existing intervals, including
those ending before $L$. When $L$ belongs to the interval,
Propositions~\ref{entry:low} and \ref{entry:high} give its two
asserted entrance estimates. All parameter thresholds were selected
from the fixed geometric and reference constants, in the order
specified in the proofs.
\end{proof}

\clearpage\section{Global Tracking on Existing Solution Intervals}\label{s5:section}
We propagate the two bounds obtained at $T_e$ in Section~\ref{s4:section}.
The mixed energy controls the time variation of the coefficients.
Together with the horizontal bound, it gives the pointwise velocity
estimate needed when six horizontal derivatives fall on the Hessian of
the coordinate map. At that order we invert the mass matrix before
differentiating and estimate the resulting pressure work on overlapping
time intervals. The stationary capillary Stokes response supplies the
surface dissipation. Theorem~\ref{tracking:existing} combines these
estimates on any interval on which the strong solution exists.
Section~\ref{s6:section} uses them to continue the solution.

Throughout this section $\Rr>0$ is fixed and $\alpha=\Rr\eps^4$.
We choose the weights of the energy first, then fix a sufficiently small
$\kappa>0$ and require $\Rr\eps/\kappa\le1$. Constants may depend
on these choices, $\Rr$ and the prescribed positive bounded $H^9$
reference class. They are independent of $\eps$, the terminal time,
and the additional compatible high initial norm.

\subsection{Error equations and energy norms}\label{s5:errors}

\begin{definition}[Mixed energy and dissipation]\label{s5:error-definition}
Recall that $T=\alpha\tau$, $c_\kappa=\kappa\eps^2$ and
$\Lambda_\kappa=c_\kappa\partial_T$. For any index $I=(j,\ell)$
occurring in the differentiated equations put
\[
 D_I=\partial_X^j\Lambda_\kappa^\ell,\qquad
 W_I=D_I W,\qquad \eta_I=D_I\eta,\qquad |I|_p=j+2\ell .
\]
Write $e_x=(1,0)$, $e_t=(0,1)$ and
$\binom{I}{\beta}=\binom{j}{\beta_x}\binom{\ell}{\beta_t}$
for $\beta\le I$ componentwise. The errors and the two maps satisfy
\begin{equation}\label{s5:error-geometry}
 \begin{gathered}
 W=U-A,\qquad \eta=h-b,\qquad\eta_T=BW,\qquad\langle\eta\rangle=0,\\
 \psi=Yh_0+E_\eps(b-h_0),\qquad \phi=\psi+E_\eps\eta .
 \end{gathered}
\end{equation}
Only $I\in\mathcal I_2=\{(0,0),(1,0),(2,0),(0,1)\}$ enter the
mixed energy. With the norms of \eqref{s2:norms} and
\eqref{s2:surface-norm} and fixed positive weights $\omega_I$, set
\begin{equation}\label{s5:energy}
 \begin{aligned}
 E_\kappa&=\sum_{I\in\mathcal I_2}\omega_I
       \left(\alpha\|W_I\|_H^2+\|\eta_I\|_{H^1}^2\right),\\
 D_\kappa&=\sum_{I\in\mathcal I_2}\omega_I
       \left(\|W_I\|_V^2+Z_0(\eta_I)^2\right).
 \end{aligned}
\end{equation}
\end{definition}

In particular $W_{(1,1)}$ can occur in a commutator, although its
mass norm does not occur in \eqref{s5:energy}. To estimate this term
we shall transfer one horizontal derivative to the coefficient and
the test.

When differentiating the weak equation we first hold the test fixed.
For example, set
\begin{equation}\label{s5:coefficient-derivatives}
 \begin{aligned}
 M_h^{[\beta]}(u,\Phi)&=\int_\cS z_u^{\mathsf T}(D_\beta C_\phi)z_\Phi,\\
 \mathscr D_I F(\Phi)&=(-1)^j\Lambda_\kappa^\ell
                              \{F(\partial_X^j\Phi)\}.
 \end{aligned}
\end{equation}
Thus $\mathscr D_{e_x}F(\Phi)=-F(\partial_X\Phi)$.
For $a_h^{[\beta]}$ we differentiate only the coefficients in
\eqref{s2:two-sided-leibniz}. Write
\[
 \begin{gathered}
 \delta C=C_\phi-C_\psi,\qquad\delta M=M_h-M_b,\qquad
 \delta a=a_h-a_b,\\
 \Delta\mathcal N=\mathcal N_\phi(A+W,A+W)-\mathcal N_\psi(A,A).
 \end{gathered}
\]

\begin{lemma}[The differentiated error equation]\label{s5:error-equation}
Let $(U,h)$ solve the equation of Proposition~\ref{s2:fixed-equation}, and let $(A,b)$ be the corrected reference of Section~\ref{s3:section}.  For every $I\in\mathcal I_2$ and every smooth fixed flux test $\Phi$, put
\begin{equation}\label{s5:curvature-C}
 C_I=D_I\{f_\eps(h_X)-f_\eps(b_X)\}
              -f_\eps'(h_X)\partial_X\eta_I.
\end{equation}
The differentiated errors satisfy
\begin{equation}\label{s5:node-equation}
 \alpha M_h((W_I)_T,\Phi)+a_h(W_I,\Phi)
       +K_h(\eta_I,B\Phi)=\mathcal F_I(\Phi),
 \qquad (\eta_I)_T=BW_I,
\end{equation}
where the source is
\begin{align}\label{s5:full-source}
 \mathcal F_I(\Phi)={}&
 \underbrace{-\frac{\alpha}{c_\kappa}\sum_{0<\beta\le I}\binom{I}{\beta}
 M_h^{[\beta]}(W_{I-\beta+e_t},\Phi)}_{\mathcal F_I^{\mathrm{I}}(\Phi)}
 \underbrace{-\sum_{0<\beta\le I}\binom{I}{\beta}
 a_h^{[\beta]}(W_{I-\beta},\Phi)}_{\mathcal F_I^{\mathrm{II}}(\Phi)}\notag\\
 &\underbrace{-\mathscr D_I[\delta M(\alpha A_T,\cdot)](\Phi)}_{\mathcal F_I^{\mathrm{III}}(\Phi)}
 \underbrace{-\mathscr D_I[\delta a(A,\cdot)](\Phi)}_{\mathcal F_I^{\mathrm{IV}}(\Phi)}\notag\\
 &\underbrace{-\alpha\mathscr D_I\Delta\mathcal N(\Phi)}_{\mathcal F_I^{\mathrm{V}}(\Phi)}
 \underbrace{-\mathscr D_I\mathcal R_A(\Phi)}_{\mathcal F_I^{\mathrm{VI}}(\Phi)}
 \underbrace{-\int_\TT C_I(B\Phi)_X}_{\mathcal F_I^{\mathrm{VII}}(\Phi)}.
\end{align}
The formula holds on every compatible strong solution interval in $T\ge T_e$.
\end{lemma}
\begin{proof}
\textit{Step 1. Subtract the complete equations.}
In slow time the two equations with their upper-boundary forces are
\begin{align}\label{s5:two-parent-equations}
 \alpha M_h(U_T,\Phi)+a_h(U,\Phi)+\alpha\mathcal N_\phi(U,U;\Phi)
       &=\ell_h(\Phi),\notag\\
 \alpha M_b(A_T,\Phi)+a_b(A,\Phi)+\alpha\mathcal N_\psi(A,A;\Phi)
       &=\ell_b(\Phi)+\mathcal R_A(\Phi).
\end{align}
Using $U=A+W$, their difference is
\begin{align}\label{s5:undifferentiated-error}
 \alpha M_h(W_T,\Phi)+a_h(W,\Phi)-(\ell_h-\ell_b)(\Phi)
 ={}&-\delta M(\alpha A_T,\Phi)-\delta a(A,\Phi)\notag\\
 &-\alpha\Delta\mathcal N(\Phi)-\mathcal R_A(\Phi).
\end{align}
Integrating the surface term by parts in $X$ gives
\begin{equation}\label{s5:surface-parent}
 -(\ell_h-\ell_b)(\Phi)
 =-\int_\TT\partial_X\{f_\eps(h_X)-f_\eps(b_X)\}B\Phi
 =\int_\TT\{f_\eps(h_X)-f_\eps(b_X)\}(B\Phi)_X.
\end{equation}
The stress integration behind \eqref{s5:two-parent-equations} has pressure contribution
$-\int_\cS p\,\eps(P_{\Phi,X}+Q_{\Phi,Y})=0$.
Its top contribution is the complete normal and tangential traction.  Thus the pressure volume term vanishes by solenoidality, and its complete stress remains in the boundary and reference load.

\textit{Step 2. Apply the finite product rule.}
Keeping the test fixed, differentiation gives
\begin{align}\label{s5:parent-product-rule}
 \mathscr D_I[\alpha M_h(W_T,\cdot)](\Phi)
 &=\alpha M_h((W_I)_T,\Phi)
  +\frac{\alpha}{c_\kappa}\sum_{0<\beta\le I}\binom{I}{\beta}
                  M_h^{[\beta]}(W_{I-\beta+e_t},\Phi),\notag\\
 \mathscr D_I[a_h(W,\cdot)](\Phi)
 &=a_h(W_I,\Phi)+\sum_{0<\beta\le I}\binom{I}{\beta}
                  a_h^{[\beta]}(W_{I-\beta},\Phi),\notag\\
 \mathscr D_I[-(\ell_h-\ell_b)](\Phi)
 &=K_h(\eta_I,B\Phi)+\int_\TT C_I(B\Phi)_X.
\end{align}
The coefficient in the first sum follows from
$\alpha W_T=(\alpha/c_\kappa)\Lambda_\kappa W$.
The prefactor of $\Delta\mathcal N$ remains $\alpha$.  Combining \eqref{s5:undifferentiated-error}, \eqref{s5:surface-parent}, and \eqref{s5:parent-product-rule} gives \eqref{s5:node-equation}--\eqref{s5:full-source}.  Since $h_T=BU$ and $b_T=BA$, differentiation commutes with the fixed map $B$ and gives the kinematic identity.

\textit{Step 3. Justification of the tests.}
Fix $\eps>0$ on a compact strong interval $[T_e,T_f]$. To transfer
\eqref{s6:local-class} to our anchored coordinates, write
$w^h=\mathsf R_h z_{\mathcal U}$ for the normalized Cartesian velocity
of Definition~\ref{s6:height-coordinates}. With
$\Xi=\Psi_h^{-1}\circ F_\phi=\Theta^{-1}$ we have
$\Xi(X,Y)=(X,\phi(X,Y)/h(X))$. Thus
\[
 \begin{aligned}
 z_U&=R_\phi^{-1}(w^h\circ\Xi),\\
 \partial_T z_U&=(R_\phi^{-1})_T(w^h\circ\Xi)\\
 &\quad+R_\phi^{-1}\big[(w_T^h)\circ\Xi+
             ((\partial_Yw^h)\circ\Xi)\,\partial_T(\phi/h)\big].
 \end{aligned}
\]
Indeed, \eqref{s6:local-class} gives $\mathcal U_T\in CH^6\cap L^2H^7$,
$w^h\in CH^8\cap L^2H^9$ and $h_T\in CH^{15/2}\cap L^2H^{17/2}$.
Differentiating $\mathsf R_h z_{\mathcal U}$ first gives
$w_T^h\in CH^6\cap L^2H^7$, since the differentiated matrix costs at
most one spatial derivative of $h_T$. The fixed $H^9$ anchor, $h\in CH^9$,
the extension formula and the lower bounds on $h,J_\phi$ give bounded
spatial composition through order seven. In the chain rule the leading
derivative is controlled by change of variables and bounded first
derivatives of $\Xi$. The remaining products use the $H^8$ bound of
$\Xi$ and Sobolev multiplication. The same extension applied to $h_T$
controls $(R_\phi^{-1})_T$ in $CH^6\cap L^2H^7$. Consequently
$U_T\in CH^6\cap L^2H^7$. Since $T_e>0$, \eqref{s3:jet-bound} and the
construction of the reference flux give the same regularity for $A_T$
and hence for $W_T$. These high norms justify the tests only and do
not enter the constants of \eqref{joint2:final-budgets}.
Horizontal difference quotients
preserve the divergence constraint and bottom trace. Their energy
identities converge by the displayed product estimates. Time difference
quotients give the single derivative $\Lambda_\kappa W$, and their paired
kinematic identity gives $(\Lambda_\kappa\eta)_T=B\Lambda_\kappa W$.
Thus every test below is a test of this same strong solution.
\end{proof}

\begin{definition}[Horizontal energy and dissipation]\label{s5:horizontal-norm}
In addition to \eqref{s5:energy}, use
\begin{equation}\label{s5:horizontal-energy}
 \begin{aligned}
 x^2&=\alpha\|W\|_{H_X^6}^2+\|\eta\|_{H^7}^2,&
 d^2&=\|W\|_{V_X^6}^2+Z_6(\eta)^2,\\
 \rho_\kappa^2&=E_\kappa/\alpha .
 \end{aligned}
\end{equation}
On the existing strong interval we assume
$\rho_\kappa\le\rho_0\le1$ and $x\le x_0\le1$. These two bounds
will be improved together. Since $T\ge T_e=\alpha L\ge\alpha$,
\eqref{s3:b-nine} and Proposition~\ref{s3:reference} provide a
uniform $H^9$ bound and positive thickness and Jacobian for the reference
graph. By Corollary~\ref{pressure:reference-geometry} these lower
bounds transfer to the current graph for small $x$, since
\[
 \|h-b\|_\infty+\|J_\phi-J_\psi\|_\infty
 \le C\|\eta\|_{H^2}\le Cx .
\]
Fix a neighbourhood $x\le\bar x\le1$ where both lower bounds are
at least half the reference bounds, and choose $x_0\le\bar x$.
\end{definition}

\subsection{Coefficient estimates for the mixed energy}
\paragraph{Reference estimates.}
\label{tracking:reference}\label{joint2:reference}
For $T\ge T_e$ we use one decreasing upper bound
$Q(T)=C_K e^{-\omega_1 T}$, reducing $\omega_1>0$ if necessary.
In particular, for $q_A=E_\eps BA$,
\begin{equation}\label{tracking:Qstar-definition}
 \begin{aligned}
 &Q_{\rm fin}+Q_{A,2}+\|A\|_{V_X^6}+\|\alpha A_T\|_{H_X^6}
       +\sum_{I\in\mathcal I_2}(\|D_I A\|_{V_X^1}+\|D_I A_T\|_H)\\
 &\qquad +\sum_{a+b\le3}\|\delta_X^a\partial_Y^bq_A\|_\infty
          +\|\partial_X BA\|_\infty\le Q(T).
 \end{aligned}
\end{equation}
These are \eqref{s3:reference-gradient}--\eqref{s3:BA-mult},
\eqref{s3:Qbound}, \eqref{s3:high-profile-bound} and
Lemma~\ref{reference:QA2-bound}. In particular $Q_{A,2}$
in \eqref{reference:QA2-definition} controls the $H_X^6H_\eps^2$
and $W_\eps^{2,\infty}$ norms of $z_A,\mathbf w_A,\Pi_A=\eps p_A$
and the $L^\infty$ norm of $\alpha z_{A,T}$. For the differentiated
accelerations with no prefactor $\alpha$ we use only
\eqref{s3:accel}. We have
\begin{equation}\label{tracking:reference-bounds}
 \sup_{T\ge T_e}Q(T)+\int_{T_e}^\infty(Q^2+Q^4)\dd T\le C_K .
\end{equation}
The fixed initial graph enters $C_K$. We keep the residuals separate
to retain their powers of $\eps$. Recall the complete load from \eqref{s3:effective-load}
\begin{equation}\label{tracking:reference-supply}
 \mathcal R_A(\Phi)=\int_\cS(f_P P_\Phi+f_Q Q_\Phi)
           +\int_\TT(\tau_A P_\Phi|_1+\nu_A B\Phi) .
\end{equation}
In the notation of \eqref{reference:r1-definition},
\eqref{s3:r-def} and \eqref{s3:horizontal-residual-def},
\[
 r_1^2=r_{(0,0)}^2+r_{(1,0)}^2,\qquad
 r_{2,\kappa}^2=\sum_{I\in\mathcal I_2}\omega_I r_I^2,\qquad
 r_6^2=\sum_{i=0}^6 r_{(i,0)}^2 .
\]
Propositions~\ref{s3:residual} and \ref{s3:horizontal-reference}
give, for some $\beta_r>0$,
\begin{equation}\label{tracking:residual-bounds}
 \begin{aligned}
 r_1(T)&\le C r_{2,\kappa}(T)\le C\eps^4 e^{-\omega_1T},\\
 \int_{T_e}^\infty e^{\beta_r(T-T_e)}r_{2,\kappa}^2\dd T&\le C\eps^8,\\
 \int_{T_e}^\infty e^{\beta_r(T-T_e)}r_6^2\dd T&\le C(\eps^8+\eps^4/L).
 \end{aligned}
\end{equation}
The first inequality uses the fixed positive weights of the two
lowest rows. For the strong residuals of
\eqref{reference:strong-norm-def} we use
Proposition~\ref{reference:strong-time-bounds}. Applying Lemma~\ref{s3:load},
\eqref{s3:load-dual} and its differentiated form \eqref{s3:dual-I}, at $p=0,1$ to the volume force and both
traction components gives the low-order pairing
\begin{equation}\label{tracking:r1-pairing}
 \left(\sum_{p=0}^1
       |\mathscr D_{(p,0)}\mathcal R_A(\Phi_p)|^2\right)^{1/2}
 \le Cr_1\left(\sum_{p=0}^1\|\Phi_p\|_V^2\right)^{1/2},
 \qquad \Phi_0,\Phi_1\in V.
\end{equation}

\begin{lemma}[Coefficient commutators and rates]\label{s5:four-coefficients}
\label{s5:ordinary-rates}
Under the two bounds of Definition~\ref{s5:horizontal-norm} choose
$\omega_{j,\ell}=\vartheta^{j+2(1-\ell)}$, $0<\vartheta<1$.
For the actual graph, with $a_\Sigma=f_\eps'(h_X)$, we have
\begin{align}
 \|\partial_T C_\phi\|_\infty+
 \| (a_h)_T\|_{V\to V^*}+\|(a_\Sigma)_T\|_{H^2}
 &\le C_\omega(Q+\rho_\kappa+\eps^2x),\label{red:rate-Lambda}\\
 \|(a_\Sigma)_T\|_\infty
 &\le C_\omega[\eps^2Q+\eps^{3/2}(\rho_\kappa+x)] .
 \label{red:surface-rate-work}
\end{align}
Here $(a_h)_T$ differentiates only the coefficients. For
$\sum_I\omega_I\|\Phi_I\|_V^2\le C_*D_\kappa$ with $C_*$ fixed,
the first two sums in \eqref{s5:full-source} satisfy
\begin{align}
 \sum_I\omega_I|\mathcal F_I^{\mathrm{I}}(\Phi_I)|
 &\le C_\omega\big(\Rr\eps/\kappa+\alpha\big)D_\kappa,
 \label{red:four-mass}\\
 \sum_I\omega_I|\mathcal F_I^{\mathrm{II}}(\Phi_I)|
 &\le (C_K\sqrt\vartheta+C_\omega c_\kappa)D_\kappa .
 \label{red:four-viscous}
\end{align}
The constant multiplying $\sqrt\vartheta$ is independent of the weights.
\end{lemma}

\begin{proof}
\emph{Spatial coefficients.}
By \eqref{s2:forms} and \eqref{s2:two-sided-leibniz}, the positive
$H^7$ neighbourhood supplies, for $1\le b\le2$,
\[
 \|\partial_X^b C_\phi\|_\infty\le C_K,\qquad
 |a_h^{[(b,0)]}(u,\Phi)|
 \le C_K\sum_{\mu,\nu}\|T_\mu(u)\|_2\|T_\nu(\Phi)\|_2
 \le C_K\|u\|_V\|\Phi\|_V .
\]
In the first sum of \eqref{s5:full-source} the horizontal derivatives
leave $W_{(0,1)}$ for $j=1$ and $W_{(1,1)},W_{(0,1)}$ for $j=2$,
with multiplicities $1$ and $2,1$. In the only term outside
$\mathcal I_2$, put $z=z_{\Lambda_\kappa W}$. Periodicity gives
\[
 \begin{aligned}
 \frac{\alpha}{c_\kappa}\int_\cS C_{\phi,X}\partial_X z\cdot z_\Phi
 &=-\frac{\alpha}{c_\kappa}\int_\cS C_{\phi,XX}z\cdot z_\Phi
   -\frac{\alpha}{\eps c_\kappa}\int_\cS C_{\phi,X}z\cdot\delta_X z_\Phi ,\\
 \left|\frac{\alpha}{c_\kappa}\int_\cS C_{\phi,X}\partial_X z\cdot z_\Phi\right|
 &\le C_K\frac{\Rr\eps}{\kappa}\|\Lambda_\kappa W\|_H\|\Phi\|_V .
 \end{aligned}
\]
The two other terms carry $\alpha/c_\kappa=\Rr\eps^2/\kappa$.
For viscosity the weights give, for $1\le b\le j\le2$,
\[
 \omega_{j,0}\|\partial_X^{j-b}W\|_V\|\Phi_{j,0}\|_V
 =\vartheta^{b/2}
 \sqrt{\omega_{j-b,0}}\|\partial_X^{j-b}W\|_V
 \sqrt{\omega_{j,0}}\|\Phi_{j,0}\|_V.
\]
Cauchy--Schwarz therefore gives the first terms on the right of
\eqref{red:four-mass} and \eqref{red:four-viscous}.

\emph{Time derivatives.}
Since $h_T=B(A+W)$, differentiating \eqref{s2:forms} gives
\[
 \partial_T C_\phi=
 \begin{pmatrix}2GG_T/J-(1+G^2)J_T/J^2&G_T\\G_T&J_T\end{pmatrix},
 \quad (G_T,J_T)=\nabla_\eps E_\eps B(A+W).
\]
The estimate \eqref{s2:extension-rate} and the inequality
$t+t^2\le C(1+t^4)$ at $t=\eps\langle k\rangle$ give
\begin{align*}
 \|\nabla_\eps E_\eps BW\|_{W_\eps^{1,\infty}}
 &\le C(\|W\|_{H_X^2}+\eps\|W\|_{H_X^3}+\eps^2\|W\|_{H_X^4})\\
 &\le C(\|W\|_{H_X^2}+\eps^4\|W\|_{H_X^6})
 \le C_\omega(\rho_\kappa+\eps^2 x).
\end{align*}
In particular, the use of the mixed energy here is essential. By the
matrix formula and \eqref{s2:geometry-rate},
\begin{align*}
 \|\alpha\partial_T C_\phi\|_\infty
 &\le C_K\alpha(\|\nabla_\eps q_A\|_\infty+
              \|\nabla_\eps E_\eps BW\|_\infty)
 \le C_\omega\alpha(Q+\rho_\kappa+\eps^2x),\\
 |a_h^{[e_t]}(u,\Phi)|
 &=c_\kappa|Da_\phi[E_\eps B(A+W)](u,\Phi)|\\
 &\le C_Kc_\kappa\|\nabla_\eps E_\eps B(A+W)\|_{W_\eps^{1,\infty}}
                 \|u\|_V\|\Phi\|_V\\
 &\le C_\omega c_\kappa(Q+\rho_\kappa+\eps^2x)\|u\|_V\|\Phi\|_V .
\end{align*}
Taking the supremum on the unit balls and dividing by $c_\kappa$
gives the form bound in \eqref{red:rate-Lambda}. The time commutators
involve $(\alpha/c_\kappa)\Lambda_\kappa C_\phi=\alpha\partial_T C_\phi$
paired with $\Lambda_\kappa W$, and $a_h^{[e_t]}$ paired with $W$.
For the latter $\sqrt{\omega_{0,1}/\omega_{0,0}}=\vartheta^{-1}$.
Since $Q+\rho_\kappa+\eps^2x$ is bounded, the two contributions are
at most $C_\omega\alpha D_\kappa$ and $C_\omega c_\kappa D_\kappa$.

Finally
\[
 (a_\Sigma)_T=-3\eps^2h_X(1+\eps^2h_X^2)^{-5/2}\partial_XB(A+W).
\]
Using \eqref{s2:flux} and horizontal interpolation between orders two
and six gives
\begin{align*}
 \|(a_\Sigma)_T\|_\infty
 &\le C_K\eps^2(Q+\|W\|_{H_X^3})
 \le C_\omega(\eps^2Q+\eps^{3/2}\rho_\kappa^{3/4}x^{1/4}),\\
 \|(a_\Sigma)_T\|_{H^2}
 &\le C_K\eps^2(Q+\|W\|_{H_X^4})
 \le C_\omega(\eps^2Q+\eps\sqrt{\rho_\kappa x})\\
 &\le C_\omega(\eps^2Q+\rho_\kappa+\eps^2x).
\end{align*}
Here $\eps^2\alpha^{-1/8}=\Rr^{-1/8}\eps^{3/2}$, whereas
$\eps^2/\sqrt\alpha=1/\sqrt{\Rr}$ would give no small factor
with the sixth-order energy alone. This proves both rate estimates.
\end{proof}

\subsection{Weak inertia and the long-wave parameter}
We estimate inertia before recovering a pointwise viscous norm. Moving
the vertical derivative of the transported velocity onto the test and
the coefficients lets us measure one velocity in the mass norm. The
factor $\alpha$ then makes the entire contribution small.

\begin{lemma}[The complete inertia estimate]\label{in2:lemma}
Assume Definition~\ref{s5:horizontal-norm}, the reference bounds
\eqref{tracking:Qstar-definition} and $h_T=BU$, $b_T=BA$.
For $\sum_I\omega_I\|\Phi_I\|_V^2\le C_* D_\kappa$ with fixed $C_*$,
\begin{equation}\label{in2:target}
 \left|\alpha\sum_{I\in\mathcal I_2}\omega_I
       \mathscr D_I\Delta\mathcal N(\Phi_I)\right|
 \le \mu_{\rm in}D_\kappa,\qquad
 \mu_{\rm in}\le C_{K,\Rr,\omega}(\eps^3+\eps x).
\end{equation}
\end{lemma}

\begin{proof}
\emph{1. The six weak densities and the two velocity orders.}
For $q_a=E_\varepsilon Ba$, $\Gamma_a=Q_a-q_a$, and $R=R_\phi$,
\eqref{s2:transport} reads
\[
 \mathcal N_\phi(a,c;\Phi)=
 \int_\cS\{JDR[q_a]z_c+P_a\partial_X(Rz_c)+\Gamma_a\partial_Y(Rz_c)\}
                    \cdot Rz_\Phi .
\]
By \eqref{s2:flux} and \eqref{s2:extension}, $\Gamma_a=0$ at both
ends and $\Gamma_{a,Y}=-P_{a,X}-q_{a,Y}$. Hence
\[
 \int_\cS\Gamma_a\partial_Y(Rz_c)\cdot Rz_\Phi
 =-\int_\cS Rz_c\cdot
 (\Gamma_{a,Y}Rz_\Phi+\Gamma_a R_Yz_\Phi+\Gamma_a Rz_{\Phi,Y}).
\]
Expanding the horizontal derivative as well gives
\begin{align}
 \mathcal N_\phi(a,c;\Phi)&=\int_\cS F_0(a,c)\cdot z_\Phi
                                 +\int_\cS F_1(a,c)\cdot z_{\Phi,Y},
                                                        \label{in2:weak}\\
 F_0={}&\underbrace{R^{\mathsf T}JDR[q_a]z_c}_{I}
 +\underbrace{R^{\mathsf T}RP_a\partial_Xz_c}_{II}
 -\underbrace{R^{\mathsf T}R\Gamma_{a,Y}z_c}_{III}\notag\\
 &+\underbrace{R^{\mathsf T}R_XP_az_c}_{IV}
 -\underbrace{R_Y^{\mathsf T}R\Gamma_az_c}_{V},\qquad
 F_1=\underbrace{-R^{\mathsf T}R\Gamma_az_c}_{VI}.\label{in2:six}
\end{align}
For every $\Phi\in V$, H\"older's inequality gives
\[
 |\mathcal N_\phi(a,c;\Phi)|
 \le\|F_0\|_{L_Y^1L_X^2}\|z_\Phi\|_{L_Y^\infty L_X^2}
   +\|F_1\|_2\|z_{\Phi,Y}\|_2
 \le C(\|F_0\|_{L_Y^1L_X^2}+\|F_1\|_2)\|\Phi\|_V .
\]
If $w\in V$ and $v\in H_X^4$, the six terms satisfy
\begin{align}
 \|I(w,v)\|_{L_Y^1L_X^2}
  &\le C\|\nabla_\varepsilon q_w\|_2
                   \|z_v\|_{L_Y^2L_X^\infty},\notag\\
 \|II(w,v)\|_{L_Y^1L_X^2}
  &\le C\|P_w\|_{L_Y^\infty L_X^2}
                \|\partial_Xz_v\|_{L_Y^2L_X^\infty},\notag\\
 \|III(w,v)\|_{L_Y^1L_X^2}
  &\le C\|\Gamma_{w,Y}\|_2
                   \|z_v\|_{L_Y^2L_X^\infty},\notag\\
 \|IV(w,v)\|_{L_Y^1L_X^2}
  &\le C\|P_w\|_{L_Y^\infty L_X^2}
                   \|z_v\|_{L_Y^2L_X^\infty},\notag\\
 \|V(w,v)\|_{L_Y^1L_X^2}+\|VI(w,v)\|_2
  &\le C\|\Gamma_w\|_{L_Y^\infty L_X^2}
                   \|z_v\|_{L_Y^2L_X^\infty}.
                                                        \label{in2:place-first}
\end{align}
By the scaled trace bound and the harmonic extension estimate
$\|\nabla_\eps E_\eps g\|_2\le C\|g\|_{H_\eps^{1/2}}$,
\[
 \|\nabla_\eps q_w\|_2\le C\eps^{-1}\|(z_w)_2|_1\|_{H_\eps^{1/2}}
 \le C\eps^{-1}\|w\|_V,\qquad
 \|\Gamma_w\|_{L_Y^\infty L_X^2}\le\|\Gamma_{w,Y}\|_2
 \le C\eps^{-1}\|w\|_V .
\]
For the reversed order we obtain
\begin{align*}
 \|(I,III)(v,w)\|_{L_Y^1L_X^2}
 &\le C\|(\nabla_\eps q_v,\Gamma_{v,Y})\|_{L_Y^2L_X^\infty}
                              \|z_w\|_{L_Y^\infty L_X^2},\\
 \|(II,IV)(v,w)\|_{L_Y^1L_X^2}
 &\le C\|P_v\|_{L_Y^2L_X^\infty}
                 (\eps^{-1}\|\delta_Xz_w\|_2+\|z_w\|_2),\\
 \|V(v,w)\|_{L_Y^1L_X^2}+\|VI(v,w)\|_2
 &\le C\|\Gamma_v\|_\infty\|z_w\|_2.
\end{align*}
Here $Q_v=-\int_0^Y\partial_X P_v\dd y$ and $q_v=E_\eps Bv$,
so the extension multiplier and $H^1(\TT)\subset L^\infty$ give
\[
 \|(\nabla_\eps q_v,\Gamma_{v,Y},z_v,\partial_Xz_v)\|_{L_Y^2L_X^\infty}
 +\|\Gamma_v\|_\infty\le C\|v\|_{H_X^4}.
\]
Combining both orders gives
\begin{equation}\label{in2:asym-zero}
 \|\mathcal N_\phi(w,v)\|_{V^*}
 +\|\mathcal N_\phi(v,w)\|_{V^*}
 \le C\varepsilon^{-1}\|v\|_{H_X^4}\|w\|_V.
\end{equation}
Apply $p=0,1,2$ horizontal derivatives to each of these six
densities. Their complete partitions are $a+b+c=p$, with coefficient
derivatives of order $a$, derivatives of $w$ of order $b$, and
derivatives of $v$ of order $c$. The $H^7$ geometry class
supplies all coefficient derivatives through $a=2$. Each norm of
the last factor uses at most $c+4\le p+4\le6$ mass derivatives.
For a functional $F$ set
$\|F\|_{H_X^pV^*}^2=\sum_{j=0}^p\|\mathscr D_{(j,0)}F\|_{V^*}^2$.
Summing the product estimates, with at most $p$ form derivatives on $w$, gives
\begin{equation}\label{in2:asym-p}
 \|\mathcal N_\phi(w,v)\|_{H_X^pV^*}
 +\|\mathcal N_\phi(v,w)\|_{H_X^pV^*}
 \le C\varepsilon^{-1}\|v\|_{H_X^{p+4}}\|w\|_{V_X^p}.
\end{equation}

For the known time derivative $a=\Lambda_\kappa A$ we use
\begin{equation}\label{in2:known-form}
 \|\mathcal N_\phi(w,a)\|_{V^*}
 +\|\mathcal N_\phi(a,w)\|_{V^*}
 \le C\varepsilon^{-1}\|a\|_{V_X^1}\|w\|_V.
\end{equation}
For its verification, $z_a\in L^\infty$ and
$\nabla_\varepsilon z_a\in L_Y^2L_X^\infty$ follow from
$V_X^1$. Moreover the flux and trace estimates at one extra horizontal
derivative give
\[
 \varepsilon\|\Gamma_a\|_\infty
 +\varepsilon\|\Gamma_{a,Y}\|_{L_Y^2L_X^\infty}
 +\varepsilon\|\nabla_\varepsilon q_a\|_{L_Y^2L_X^\infty}
 \le C\|a\|_{V_X^1}.
\]
Apply these inequalities to $\mathcal N_\phi(a,w)$. For $\mathcal N_\phi(w,a)$
use $z_a\in L^\infty$ and
$\|\partial_Xz_a\|_{L_Y^2L_X^\infty}
\le\varepsilon^{-1}\|a\|_{V_X^1}$.
This proves \eqref{in2:known-form}, in particular with $a=\Lambda_\kappa A$.

\emph{2. Spatial derivatives and the pure geometry error.}
Write $A_j=\partial_X^j A$ and similarly for the other fluxes.
In $\mathcal N_\phi^{[r]}$ only the geometric coefficients in
\eqref{in2:six} receive $r$ horizontal derivatives. Both inputs and
the induced $q_a,\Gamma_a$ are held fixed. For $p\le2$ we have
\begin{equation}\label{in2:spatial-parent}
 \mathscr D_{(p,0)}\Delta\mathcal N
 =\sum_{r+j+k=p}\frac{p!}{r!j!k!}
 \left\{\mathcal N_\phi^{[r]}(W_j,U_k)
       +\mathcal N_\phi^{[r]}(A_j,W_k)
       +(\mathcal N_\phi^{[r]}
                    -\mathcal N_\psi^{[r]})(A_j,A_k)\right\}.
\end{equation}
The first two sums, by \eqref{in2:asym-p}, are bounded by
$C\varepsilon^{-1}(Q+\|W\|_{H_X^6})\|W\|_{V_X^2}$.

For the third sum we differentiate
\[
 R=\begin{pmatrix}J^{-1}&0\\G/J&1\end{pmatrix},\qquad
 R_s=\begin{pmatrix}-J_s/J^2&0\\G_s/J-GJ_s/J^2&0\end{pmatrix},
 \qquad s=X,Y .
\]
Write $g_h=(J_\phi,G_\phi)$, $g_b=(J_\psi,G_\psi)$ and
$\delta g=g_h-g_b$, so $(\delta G,\delta J)=\nabla_\eps E_\eps\eta$.
Viewing the matrix $R$ as a function of $g$, we have
\[
 \partial_Y\delta R=D_gR(g_h)\partial_Y\delta g
      +[D_gR(g_h)-D_gR(g_b)]\partial_Yg_b .
\]
Here $\partial_Yg_b=O(\eps)$ by \eqref{s2:anchor-identities} and the
reference bound. The anchor cancels in $\partial_Y\delta g$, so
\eqref{s2:hessian-bound} gives
$\|\partial_Y\delta g\|_2\le C\eps\sqrt{E_\kappa}+C\eps^3\sqrt{D_\kappa}$.
Since $\partial_X=\eps^{-1}\delta_X$, the retained $\eps$ in
$\delta R_Y$ compensates for $\eps^{-1}$ in $\Gamma_{\Lambda_\kappa A}$.
By \eqref{s2:first-extension} and \eqref{s2:hessian-bound}, for any
$\beta\in\mathcal I_2$,
\begin{align*}
 \|D_\beta\delta R\|_{L_Y^\infty L_X^2}
 &\le C_\omega\sqrt{E_\kappa},\\
 \|D_\beta\delta R_X\|_2
 &\le C_\omega\sqrt{E_\kappa}
       +C\eps^{-1}\|\nabla_\eps^2 E_\eps D_\beta\eta\|_2
 \le C_\omega(\sqrt{E_\kappa}+\eps^2\sqrt{D_\kappa}),\\
 \|D_\beta\delta R_Y\|_2
 &\le C_\omega(\eps\sqrt{E_\kappa}+\eps^3\sqrt{D_\kappa}).
\end{align*}
Indeed, at each order put the differentiated difference in the indicated
norm and all other factors in $L^\infty$ by the $H^7$ bound and
\eqref{red:rate-Lambda} with its proof. In the last line
$G_Y=\delta_XJ$, $J_Y=-\delta_XG+\eps^2Yh_{0,XX}$.
The fixed term cancels in $\delta J_Y$ and carries $\eps^2$ when
multiplied by a difference of denominators. The same bounds for the
lower derivatives follow from the same inequalities.
If a product derivative splits between two geometric coefficients,
put the error coefficient in this same norm and the other one in
the bounded $H^7$ coefficient class. For $I,III$, the remaining
known extension or flux derivative has the reference bounds just
listed. In $II$ we retain the bound $\eps^{-1}Q$ on the
reference derivative when $k=2$. For $IV,V$,
the high geometric gradient is in $L^2$ and the two velocities
are in $L^\infty$. For $VI$, the matrix difference $R_\phi-R_\psi$ and both
known velocity/flux factors give an $L^2$ density. These six
placements give the conservative bound
\begin{equation}\label{in2:geom-space}
 \left\|\sum_{r+j+k=p}\frac{p!}{r!j!k!}
       (\mathcal N_\phi^{[r]}-\mathcal N_\psi^{[r]})
                          (A_j,A_k)\right\|_{V^*}
 \le C Q^2(\varepsilon^{-1}\sqrt{E_\kappa}+\varepsilon^2\sqrt{D_\kappa}).
\end{equation}
The estimate also applies to the undifferentiated geometric difference
with one factor $\Lambda_\kappa A$, since the norms in \eqref{in2:known-form}
control the reference gradient with a factor $\eps^{-1}$.
For example the product in $V$ satisfies
\[
 \|\delta R_Y\|_2\|\Gamma_{\Lambda_\kappa A}\|_\infty\|z_A\|_\infty
 \le C_\omega(\eps\sqrt{E_\kappa}+\eps^3\sqrt{D_\kappa})
                       \eps^{-1}Q^2 .
\]
Thus the normal derivative cancels the unscaled derivative of the flux.

\emph{3. All four shape terms at the single time derivative.}
For a direction $q$ independent of the two velocity inputs, put
$\mathscr V=JDR[q_a]z_c+P_a\partial_X(Rz_c)
+\Gamma_a\partial_Y(Rz_c)$. The exact derivative is
\begin{align}
 D_\phi\mathbf N[q](a,c)
 ={}&\underbrace{DR[q]^{\mathsf T}\mathscr V}_{I_s}
 +\underbrace{R^{\mathsf T}
       \{q_YDR[q_a]z_c+JD^2R[q,q_a]z_c\}}_{II_s}\notag\\
 &+\underbrace{R^{\mathsf T}P_a\partial_X(DR[q]z_c)}_{III_s}
 +\underbrace{R^{\mathsf T}\Gamma_a
                    \partial_Y(DR[q]z_c)}_{IV_s}.
                                                        \label{in2:shape-parent}
\end{align}
For smooth inputs we pair the differentiated density with $z_\Phi$
and integrate by parts as in \eqref{in2:weak}. The resulting weak
formula extends to the two orders of the velocity arguments in
\eqref{in2:asym-zero}.
For $\|q\|_{W_\eps^{2,\infty}}\le g$, use the derivative of the
six weak densities directly. By \eqref{s2:reconstruction-derivative},
\[
 DR[q]=\begin{pmatrix}-q_Y/J^2&0\\\delta_X q/J-Gq_Y/J^2&0\end{pmatrix},
 \quad \|DR[q]\|_\infty+\|\nabla_\eps DR[q]\|_\infty\le Cg .
\]
In $I$, $|D^2R[q,q_a]|\le Cg|\nabla_\eps q_a|$.
In $II,III,VI$ a matrix is replaced by $DR[q]$.
In $IV$ the additional derivative $\partial_X DR[q]$ contributes
$C\eps^{-1}g$ multiplying $P_a z_c$, which needs no derivative.
In $V$ differentiation of $R_Y^{\mathsf T}R$ gives both
$\partial_YDR[q]^{\mathsf T}R$ and $R_Y^{\mathsf T}DR[q]$,
each bounded by $Cg$. This includes the term from integrating
$I_s$ by parts. The two velocity orders above now give
\begin{equation}\label{in2:shape-low}
 \|D_\phi\mathcal N[q](w,v)\|_{V^*}
 +\|D_\phi\mathcal N[q](v,w)\|_{V^*}
 \le C\varepsilon^{-1}g\|v\|_{H_X^4}\|w\|_V.
\end{equation}

For the high direction $q=E_\varepsilon\Lambda_\kappa\eta$ with both
velocities equal to $A$, no $L^\infty$ norm of that direction is
used. In $I_s$ put its first gradient in $L_Y^\infty L_X^2$ and
the reference derivatives in $L_Y^2L_X^\infty$, using boundedness
when no derivative is present. In $II_s$ the same direction norm
multiplies the bounded $\nabla_\varepsilon q_A$ and $z_A$.
In $III_s$ its differentiated direction is in $L^2$, paired with
$P_A,z_A\in L^\infty$. The remaining term puts its first gradient
in $L_Y^\infty L_X^2$ and $\partial_Xz_A$ in
$L_Y^2L_X^\infty$. In $IV_s$ use the same two placements with
$\Gamma_A\in L^\infty$ and $\partial_Yz_A$ in
$L_Y^2L_X^\infty$. Thus each of the four terms is estimated and
\begin{equation}\label{in2:shape-high}
 \|D_\phi\mathcal N[E_\varepsilon\Lambda_\kappa\eta](A,A)\|_{V^*}
 \le C Q^2(\sqrt{E_\kappa}+\varepsilon^2\sqrt{D_\kappa}).
\end{equation}
The coefficient difference argument in
\eqref{in2:geom-space}, now with a bounded direction $q$, gives
\begin{equation}\label{in2:shape-coeff-difference}
 \|(D_\phi\mathcal N_\phi-D_\psi\mathcal N_\psi)
                                 [q](A,A)\|_{V^*}
 \le C\|q\|_{W^{2,\infty}_\varepsilon}
               Q^2(\varepsilon^{-1}\sqrt{E_\kappa}+\varepsilon^2\sqrt{D_\kappa}).
\end{equation}
The only $I\in\mathcal I_2$ with $\ell>0$ is $(0,1)$,
so only first shape derivatives occur.

\emph{4. The exact time-derivative subtraction.}
Let $\phi_\kappa=\Lambda_\kappa\phi=c_\kappa E_\varepsilon BU$ and
$\psi_\kappa=\Lambda_\kappa\psi=c_\kappa E_\varepsilon BA$. Exact kinematics gives
\begin{equation}\label{in2:exact-direction}
 \phi_\kappa-\psi_\kappa=E_\varepsilon\Lambda_\kappa\eta,
 \qquad \|\phi_\kappa\|_{W^{2,\infty}_\varepsilon}
       \le Cc_\kappa(Q+\|W\|_{H_X^6}),\qquad
 \|\psi_\kappa\|_{W^{2,\infty}_\varepsilon}\le Cc_\kappa Q.
\end{equation}
We use \eqref{in2:shape-coeff-difference} with $q=\psi_\kappa$.
Differentiating both velocity arguments and the two graph maps gives
\begin{align}
 \Lambda_\kappa\Delta\mathcal N={}&
 \underbrace{\mathcal N_\phi(\Lambda_\kappa W,U)
             +\mathcal N_\phi(U,\Lambda_\kappa W)}_{T_1}\notag\\
 &+\underbrace{\mathcal N_\phi(\Lambda_\kappa A,W)
             +\mathcal N_\phi(W,\Lambda_\kappa A)}_{T_2}\notag\\
 &+\underbrace{(\mathcal N_\phi-\mathcal N_\psi)(\Lambda_\kappa A,A)
             +(\mathcal N_\phi-\mathcal N_\psi)(A,\Lambda_\kappa A)}_{T_3}\notag\\
 &+\underbrace{D_\phi\mathcal N_\phi[\phi_\kappa](W,U)
             +D_\phi\mathcal N_\phi[\phi_\kappa](A,W)}_{T_4}\notag\\
 &+\underbrace{D_\phi\mathcal N_\phi
                    [E_\varepsilon\Lambda_\kappa\eta](A,A)}_{T_5}\notag\\
 &+\underbrace{(D_\phi\mathcal N_\phi-D_\psi\mathcal N_\psi)
                                         [\psi_\kappa](A,A)}_{T_6}.
                                                        \label{in2:time-parent}
\end{align}
The separate bounds are
\begin{align}
 \|T_1\|_{V^*}&\le C\varepsilon^{-1}(Q+\|W\|_{H_X^6})\|\Lambda_\kappa W\|_V,\notag\\
 \|T_2\|_{V^*}&\le C\varepsilon^{-1}Q\|W\|_V,\notag\\
 \|T_3\|_{V^*}&\le C Q^2(\varepsilon^{-1}\sqrt{E_\kappa}+\varepsilon^2\sqrt{D_\kappa}),\notag\\
 \|T_4\|_{V^*}&\le C\varepsilon^{-1}c_\kappa(Q+\|W\|_{H_X^6})^2\|W\|_V,\notag\\
 \|T_5\|_{V^*}&\le C Q^2(\sqrt{E_\kappa}+\varepsilon^2\sqrt{D_\kappa}),\notag\\
 \|T_6\|_{V^*}&\le Cc_\kappa Q^3
                              (\varepsilon^{-1}\sqrt{E_\kappa}+\varepsilon^2\sqrt{D_\kappa}).
                                                        \label{in2:time-estimates}
\end{align}
They follow respectively from \eqref{in2:asym-zero},
\eqref{in2:known-form}, \eqref{in2:geom-space},
\eqref{in2:shape-low}, \eqref{in2:shape-high}, and
\eqref{in2:shape-coeff-difference}. The estimate for $T_5$ retains the actual mixed height error $\sqrt{E_\kappa}$ and its surface dissipation.

\emph{5. Combining and absorption.}
Combining \eqref{in2:asym-p}, \eqref{in2:geom-space} and
\eqref{in2:time-estimates} by weighted Cauchy--Schwarz gives
\begin{equation}\label{in2:combined}
 \begin{aligned}
 \left|\alpha\sum_I\omega_I\mathscr D_I\Delta\mathcal N(\Phi_I)\right|
 &\le C_\omega\frac\alpha\eps(Q+\|W\|_{H_X^6})
            [1+c_\kappa(Q+\|W\|_{H_X^6})]D_\kappa\\
 &\quad+C_\omega\alpha Q^2(1+c_\kappa Q)
    (\eps^{-1}\sqrt{E_\kappa D_\kappa}+\eps^2D_\kappa).
 \end{aligned}
\end{equation}
First, since $\sqrt\alpha\|W\|_{H_X^6}\le x\le1$ and $\kappa\le1$,
\[
 \begin{aligned}
 &\frac\alpha\eps(Q+\|W\|_{H_X^6})[1+c_\kappa(Q+\|W\|_{H_X^6})]\\
 &\quad\le(\Rr\eps^3 Q+\sqrt{\Rr}\eps x)
      (1+\kappa\eps^2Q+\kappa x/\sqrt{\Rr})
 \le C_{K,\Rr}(\eps^3+\eps x).
 \end{aligned}
\]
Second, bottom Poincar\'e and the mean-zero Fourier bound
$|k|^6/(1+\eps^3|k|^3)\ge |k|^3/2\ge(1+k^2)/4$ give
\begin{equation}\label{s5:gap}
 E_\kappa\le C D_\kappa
\end{equation}
independently of the weights. Consequently
\[
 \frac\alpha\eps Q^2(1+c_\kappa Q)\sqrt{E_\kappa D_\kappa}
 \le C_{K,\Rr}\eps^3(E_\kappa+D_\kappa)
 \le C_{K,\Rr}\eps^3D_\kappa .
\]
The last coefficient in \eqref{in2:combined} is $O(\eps^6)$.
This proves \eqref{in2:target} without a growth term from inertia.
\end{proof}

\subsection{A static test on the current surface}

\begin{lemma}[The capillary cross identity on the current graph]
\label{tracking:current-cross}
On a compact interval $[T_e,T_f]$ of existence of a compatible strong
solution, let $u=\partial_X^jW$ and $f=\partial_X^j\eta$ for $0\le j\le6$.
Then $f$ has zero mean and $f_T=Bu$. Denote by $F$ the right-hand
side of the corresponding spatially differentiated equation, written as
\[
 \alpha M_h(u_T,\Phi)+a_h(u,\Phi)+K_h(f,B\Phi)=F(\Phi),
 \qquad \Phi\in V.
\]
This equation determines $F$. Proposition~\ref{s5:mixed-energy} uses
$j=0,1,2$ in \eqref{s5:node-equation}, whereas
Proposition~\ref{tracking:high-energy} uses $F=F_{V,j}+P_j$ from
\eqref{tracking:horizontal-row} for all $0\le j\le6$. The index
$(0,1)$ uses the ordinary energy identity.
Let $l=l_{h,f}$ solve $a_h(l,\Phi)=-K_h(f,B\Phi)$.  Define
\begin{equation}\label{tracking:cross-energy}
 Y(u,f)=\tfrac12\{\alpha M_h(u,u)+K_h(f,f)\}
                         -\theta\alpha M_h(u,l).
\end{equation}
For sufficiently small fixed $\theta>0$, this is equivalent to
$\alpha\|u\|_H^2+\|f\|_{H^1}^2$. Its exact derivative is
\begin{align}\label{tracking:cross-identity}
 Y'+a_h(u,u)+\theta a_h(l,l)
 ={}&\underbrace{F(u-\theta l)}_{\mathrm I}
 \underbrace{-\theta K_h(f,Bu)}_{\mathrm {II}}
 \underbrace{-\theta\alpha M_h(u,l_{h,Bu})}_{\mathrm {III}}\notag\\
 &\underbrace{-\theta\alpha M_h(u,v_g)}_{\mathrm {IV}}
 +\underbrace{\tfrac\alpha2(M_h)_T(u,u)}_{\mathrm V}
 +\underbrace{\tfrac12(K_h)_T(f,f)}_{\mathrm {VI}}
 \underbrace{-\theta\alpha(M_h)_T(u,l)}_{\mathrm {VII}},
\end{align}
where
\begin{equation}\label{tracking:response-rate}
 l_T=l_{h,Bu}+v_g,
 \qquad a_h(v_g,\Phi)=-(a_h)_T(l,\Phi)-(K_h)_T(f,B\Phi).
\end{equation}
For $h_T=B(A+W)$ under the joint bounds of
Definition~\ref{s5:horizontal-norm}, take $\theta>0$ sufficiently
small in terms of the fixed geometric class and $\Rr$, then reduce
$\eps_0$ after fixing the weights. Uniformly for $T\ge T_e$,
\begin{equation}\label{s5:cross-absorb}
 \sum_{i=\mathrm{II}}^{\mathrm{VII}}|i|
 \le\tfrac12 a_h(u,u)+\tfrac\theta2 a_h(l,l).
\end{equation}
Consequently
\begin{equation}\label{s5:cross-result}
 \begin{aligned}
 Y(u,f)&\asymp\alpha\|u\|_H^2+\|f\|_{H^1}^2,\\
 Y'(u,f)+c_*(\|u\|_V^2+Z_0(f)^2)&\le F(u-\theta l).
 \end{aligned}
\end{equation}
\end{lemma}
\begin{proof}
The mass estimate \eqref{s2:lift-mass-bounds} and Young give
\[
 \theta\alpha|M_h(u,l)|
 \le C\theta\sqrt{\Rr}\,(\sqrt\alpha\|u\|_H)\|f\|_{H^1}.
\]
Coercivity of $M_h,K_h$ proves the energy comparison for fixed small
$\theta$. We first differentiate at fixed $\eps>0$. By
\eqref{s6:local-class}, \eqref{s3:jet-bound} and $T_e>0$,
\[
 f_T=\partial_X^j(h_T-b_T)\in CH^{15/2-j}\subset CH^{3/2},
 \qquad
 Z_0(f_T)^2\le\eps^{-3}\sum_{k\ne0}|k|^3|\widehat{f_T}(k)|^2 .
\]
At $j=6$ this is exactly the $H^{3/2}$ endpoint.
Proposition~\ref{s2:lift-dissipation} therefore gives $l_{h,f_T}\in V$.
Write $a(T)=a_h:V\to V^*$ and $\mathcal K(T)f=K_h(f,B\,\cdot)$.
Subtracting the stationary equations and using coercivity first gives
continuity of $l$ in $V$. For nonzero $s$ we have
\[
 \begin{aligned}
 a(T)\frac{l(T+s)-l(T)}s
  ={}&-\mathcal K(T)\frac{f(T+s)-f(T)}s\\
     &-\frac{\mathcal K(T+s)-\mathcal K(T)}s f(T+s)\\
     &-\frac{a(T+s)-a(T)}s l(T+s).
 \end{aligned}
\]
By \eqref{s2:geometry-rate}, \eqref{s2:surface-multiplier-bound} and
time differentiability of the coefficients, the right-hand side
converges in $V^*$. Coercivity gives the limit in $V$ and hence
\eqref{tracking:response-rate}, with one-sided quotients at the endpoints.

Test the momentum equation with $u-\theta l$. Since
$a_h(u,l)=-K_h(f,Bu)$ and $K_h(f,Bl)=-a_h(l,l)$, its two
spatial terms are
\[
 a_h(u,u)+\theta K_h(f,Bu)+K_h(f,Bu)+\theta a_h(l,l).
\]
The ordinary derivative of the first part of
\eqref{tracking:cross-energy} is
$\alpha M_h(u_T,u)+K_h(f,Bu)+\frac\alpha2(M_h)_T(u,u)
+\frac12(K_h)_T(f,f)$.
The derivative of its cross term is
\[
 -\theta\alpha M_h(u_T,l)-\theta\alpha M_h(u,l_{h,Bu})
 -\theta\alpha M_h(u,v_g)-\theta\alpha(M_h)_T(u,l).
\]
Combining these identities gives \eqref{tracking:cross-identity}.

\emph{Variation of the graph.}
The coefficient in the differentiated surface functional is
$(a_\Sigma)_T$ of Lemma~\ref{s5:four-coefficients}. By
\eqref{s2:surface-multiplier-bound} and Lemma~\ref{s2:trace},
\[
 \begin{aligned}
 |(K_h)_T(f,B\Phi)|
 &\le\|\partial_X((a_\Sigma)_T f_X)\|_{\mathcal B_\eps^*}
                                      \|B\Phi\|_{\mathcal B_\eps}\\
 &\le C\|(a_\Sigma)_T\|_{H^2}Z_0(f)\|\Phi\|_V .
 \end{aligned}
\]
Thus testing \eqref{tracking:response-rate} by $v_g$ gives
\[
 \begin{aligned}
 c\|v_g\|_V^2
 &\le \left(\|(a_h)_T\|_{V\to V^*}\|l\|_V+
           C\|(a_\Sigma)_T\|_{H^2}Z_0(f)\right)\|v_g\|_V\\
 &\le C_\omega(Q+\rho_\kappa+\eps^2 x)Z_0(f)\|v_g\|_V ,
 \end{aligned}
\]
using \eqref{red:rate-Lambda} and \eqref{s2:lift-dissipation-bound}.
The fixed-parameter bound on $Z_0(f_T)$ justifies differentiation.
To estimate term $\mathrm{III}$ uniformly in $\eps$, we use the
transposed mass bound \eqref{s2:lift-mass-bounds} and the identity
$\theta\alpha\eps^{-4}=\theta\Rr$.

\emph{The six terms.}
Cauchy--Schwarz for the viscous form, followed by Young's inequality,
gives
\[
 |\mathrm{II}|=\theta|a_h(l,u)|
 \le\theta\sqrt{a_h(l,l)a_h(u,u)}
 \le\tfrac\theta4 a_h(l,l)+\theta a_h(u,u).
\]
The transposed estimate and bottom Poincar\'e give
\[
 |\mathrm{III}|=\theta\alpha|M_h(u,l_{h,Bu})|
 \le C_K\theta\frac{\alpha}{\eps^4}\|u\|_H\|u\|_V
 \le C_K\theta\Rr\,a_h(u,u).
\]
Here the two bounds are small by the choice of $\theta$. For the
other four terms we retain the powers of $\eps$. Boundedness of the
mass form and the estimate just proved yield
\begin{align*}
 |\mathrm{IV}|&=\theta\alpha |M_h(u,v_g)|
 \le C_K\theta\alpha\|u\|_H\|v_g\|_V\\
 &\le C_\omega\theta\alpha(Q+\rho_\kappa+\eps^2x)\|u\|_V Z_0(f).
\end{align*}
Differentiating only the mass matrix and the surface multiplier gives
\begin{align*}
 |\mathrm V|&\le\tfrac\alpha2\|\partial_T C_\phi\|_\infty\|u\|_H^2
 \le C_\omega\alpha(Q+\rho_\kappa+\eps^2x)a_h(u,u),\\
 |\mathrm{VI}|&=\tfrac12\left|\int_\TT(a_\Sigma)_T f_X^2\right|
 \le\tfrac12\|(a_\Sigma)_T\|_\infty\|f_X\|_2^2\\
 &\le C_\omega[\eps^2Q+\eps^{3/2}(\rho_\kappa+x)] Z_0(f)^2,\\
 |\mathrm{VII}|&\le\theta\alpha\|\partial_T C_\phi\|_\infty\|u\|_H\|l\|_H\\
 &\le C_\omega\theta\alpha(Q+\rho_\kappa+\eps^2x)\|u\|_V Z_0(f).
\end{align*}
In $\mathrm{VI}$ we used \eqref{red:surface-rate-work} and the
mean-zero gap. By coercivity and \eqref{s2:lift-dissipation-bound},
combining the estimates for $\theta\le1$ gives
\[
\begin{aligned}
 \sum_{i=\mathrm{II}}^{\mathrm{VII}}|i|
 &\le [C_K\theta(1+\Rr)+C_\omega\alpha(Q+\rho_\kappa+\eps^2x)]a_h(u,u)\\
 &\quad+\big[\theta/4+C_\omega\theta\alpha(Q+\rho_\kappa+\eps^2x)\\
 &\hspace{37mm}+C_\omega\{\eps^2Q+\eps^{3/2}(\rho_\kappa+x)\}\big]a_h(l,l).
\end{aligned}
\]
Take $C_K\theta(1+\Rr)\le1/4$ in addition to the energy comparison.
Since $\rho_\kappa,x\le1$ and $Q$ is bounded, reducing $\eps_0$
makes the brackets at most $1/2$ and $\theta/2$. By
\eqref{tracking:cross-identity},
\[
 Y'+\tfrac12a_h(u,u)+\tfrac\theta2a_h(l,l)\le F(u-\theta l),
\]
which proves \eqref{s5:cross-result}.
\end{proof}

\subsection{The modified mixed energy}
Only the three spatial equations need a stationary test. The normal
trace of $\partial_X^2 W$ controls the missing dissipation in the
time derivative, provided $\kappa$ is chosen after the spatial weights.

\begin{proposition}[The mixed energy inequality]\label{s5:mixed-energy}
On an existing compatible strong interval assume the bounds of
Definition~\ref{s5:horizontal-norm}. Take $\theta$ as in
Lemma~\ref{tracking:current-cross}, $\omega_{j,\ell}=
\vartheta^{j+2(1-\ell)}$ and $l_j=l_{h,\partial_X^j\eta}$. Define
\begin{equation}\label{tracking:mixed-modified}
 \begin{aligned}
 Y_\kappa={}&\tfrac12\sum_{I\in\mathcal I_2}\omega_I
   \{\alpha M_h(W_I,W_I)+K_h(\eta_I,\eta_I)\}\\
 &-\theta\alpha\sum_{j=0}^2\omega_{j,0} M_h(\partial_X^j W,l_j).
 \end{aligned}
\end{equation}
For sufficiently small fixed $\vartheta$, then sufficiently small
fixed $\kappa>0$, and $0<\eps\le\eps_0(\kappa)$, one has
\begin{equation}\label{s5:mixed-differential}
 \boxed{\begin{aligned}
 c_E E_\kappa&\le Y_\kappa\le C_E E_\kappa,\\
 Y_\kappa'+c_D D_\kappa&\le C Q^2 E_\kappa+C r_{2,\kappa}^2.
 \end{aligned}}
\end{equation}
All constants are independent of the length of the interval.
\end{proposition}

\begin{proof}
\emph{1. Tests and surface dissipation.}
In \eqref{s5:node-equation} take
$\Phi_{j,0}=\partial_X^j W-\theta l_j$ and
$\Phi_{0,1}=\Lambda_\kappa W$. By \eqref{s2:lift-dissipation-bound},
\[
 \sum_I\omega_I\|\Phi_I\|_V^2
 \le 2\sum_I\omega_I\|W_I\|_V^2
     +C_K\theta^2\sum_{j=0}^2\omega_{j,0}Z_0(\partial_X^j\eta)^2
 \le C_* D_\kappa .
\]
For $k\ne0$ put $q=\eps|k|$. The ratio of the weights of
$|\widehat{BW}(k)|^2$ in $Z_0(c_\kappa BW)^2$ and
$\|B\partial_X^2 W\|_{\mathcal B_\eps}^2$ is
\[
 \frac{c_\kappa^2|k|^6}{(1+q^3)|k|^2(1+q^3)}
 =\kappa^2\frac{q^4}{(1+q^3)^2}\le\kappa^2 .
\]
The kinematic equation and Lemma~\ref{s2:trace} therefore give
\begin{equation}\label{tracking:time-surface}
 Z_0(\Lambda_\kappa\eta)^2=Z_0(c_\kappa BW)^2
 \le\kappa^2\|B\partial_X^2 W\|_{\mathcal B_\eps}^2
 \le C_{\rm tr}\kappa^2\|\partial_X^2 W\|_V^2.
\end{equation}
Impose $C_{\rm tr}\kappa^2\omega_{0,1}\le\omega_{2,0}=\vartheta^4$.
Then
\[
 \begin{aligned}
 \omega_{0,1}Z_0(\Lambda_\kappa\eta)^2
 &\le\omega_{2,0}\|\partial_X^2W\|_V^2,\\
 D_\kappa&\le2\sum_I\omega_I\|W_I\|_V^2
           +\sum_{j=0}^2\omega_{j,0}Z_0(\partial_X^j\eta)^2 .
 \end{aligned}
\]
Apply \eqref{s5:cross-result} to the three spatial derivatives.
For the time derivative the ordinary energy identity adds
$\alpha(M_h)_T(W_{0,1},W_{0,1})/2+
 (K_h)_T(\eta_{0,1},\eta_{0,1})/2$ on the right. The two rate
estimates \eqref{red:rate-Lambda}--\eqref{red:surface-rate-work}
bound its absolute value after weighting by
$C_\omega(\alpha+\eps^{3/2})D_\kappa$.
Consequently $Y_\kappa\asymp E_\kappa$ and, with $c_0>0$
independent of $\vartheta,\kappa$,
\[
 Y_\kappa'+c_0D_\kappa\le
 \sum_I\omega_I\mathcal F_I(\Phi_I)
 +C_\omega(\alpha+\eps^{3/2})D_\kappa .
\]

\emph{2. Terms I, II, V and VI in \eqref{s5:full-source}.}
The actual coefficient bounds \eqref{red:four-mass}--\eqref{red:four-viscous},
the inertia estimate \eqref{in2:target} and the complete load bound
\eqref{s3:dual-I} give
\begin{align*}
 \sum_I\omega_I\big(|\mathcal F_I^{\mathrm{I}}(\Phi_I)|+|\mathcal F_I^{\mathrm{II}}(\Phi_I)|\big)
 &\le [C_K\sqrt\vartheta+C_\omega(\Rr\eps/\kappa+\alpha+c_\kappa)]D_\kappa,\\
 \left|\sum_I\omega_I\mathcal F_I^{\mathrm{V}}(\Phi_I)\right|
 &\le C_\omega(\eps^3+\eps x)D_\kappa,\\
 \sum_I\omega_I|\mathcal F_I^{\mathrm{VI}}(\Phi_I)|
 &\le C\sum_I\omega_I r_I\|\Phi_I\|_V
 \le C r_{2,\kappa}\sqrt{D_\kappa}.
\end{align*}
Both boundary tractions in \eqref{tracking:reference-supply}
are included in the last line.

\emph{3. Term III, the reference acceleration.}
With $A_I=D_I A$ the mass difference is
\[
 -\mathcal F_I^{\mathrm{III}}(\Phi)
 =\alpha\sum_{\beta\le I}\binom I\beta
  \int_\cS(D_\beta\delta C) z_{D_{I-\beta} A_T}\cdot z_\Phi .
\]
For $\beta=0$ the integral is bounded by
\[
 \|\delta C\|_\infty\|D_I A_T\|_H\|\Phi\|_H
 \le C\|\eta\|_{H^2}Q\|\Phi\|_H
 \le C_\omega Q\sqrt{E_\kappa}\|\Phi\|_V .
\]
For $\beta\ne0$, write $g_h=(J_\phi,G_\phi)$, $g_b=(J_\psi,G_\psi)$.
By \eqref{s2:first-extension} and the chain rule for \eqref{s2:forms},
\[
 \|D_\beta\delta C\|_{L_Y^\infty L_X^2}
 \le C\sum_{\gamma\le\beta}
       \|D_\gamma(g_h-g_b)\|_{L_Y^\infty L_X^2}
 \le C\sum_{\gamma\le\beta}\|\eta_\gamma\|_{H^1}
 \le C_\omega\sqrt{E_\kappa}.
\]
For example the time difference is
$DC(g_h)\Lambda_\kappa(g_h-g_b)
 +[DC(g_h)-DC(g_b)]\Lambda_\kappa g_b$.
Use \eqref{s3:geo} for the known coefficient here and
\eqref{s3:accel} for the remaining acceleration. The integral is
bounded by
\[
 \|D_\beta\delta C\|_{L_Y^\infty L_X^2}
 \|z_{D_{I-\beta}A_T}\|_{L_Y^2L_X^\infty}\|z_\Phi\|_2
 \le C_\omega Q\sqrt{E_\kappa}\|\Phi\|_V .
\]
Consequently, using \eqref{s5:gap},
\[
 \sum_I\omega_I|\mathcal F_I^{\mathrm{III}}(\Phi_I)|
 \le C_\omega\alpha Q\sqrt{E_\kappa D_\kappa}
 \le C_{\omega,\Rr}\eps^4 Q D_\kappa .
\]

\emph{4. Term IV, the reference viscous stress.}
From \eqref{s2:viscous-coefficients} we obtain
\[
 -\mathcal F_I^{\mathrm{IV}}(\Phi)=
 \sum_{\beta\le I}\binom I\beta\sum_{i,\mu,\nu}
 \int_\cS D_\beta\delta(Jc_{i\mu}c_{i\nu})
                T_\mu(A_{I-\beta})T_\nu(\Phi).
\]
For $c=c_{i\mu}$ and $\widetilde c=c_{i\nu}$ use the identity
\[
 \delta(Jc\widetilde c)
 =(\delta J)c_h\widetilde c_h
  +J_b(\delta c)\widetilde c_h+J_bc_b(\delta\widetilde c).
\]
The product rule distributes up to two horizontal derivatives or one
time derivative over these factors. For a smooth rational factor
$F(g)$ with bounded denominators away from zero, the preceding
argument for $\delta C$ gives
\[
 \begin{aligned}
 \left|\int_\cS D_\beta\delta F(g)\,T_\mu(A_{I-\beta})T_\nu(\Phi)\right|
 &\le \|D_\beta\delta F(g)\|_{L_Y^\infty L_X^2}
       \|T_\mu(A_{I-\beta})\|_{L_Y^2L_X^\infty}\|T_\nu(\Phi)\|_2\\
 &\le C_\omega Q\sqrt{E_\kappa}\|\Phi\|_V .
 \end{aligned}
\]
In particular the coefficient $(1+G^2)^2/J^3$ of the two vertical
derivatives contains $J_\phi^{-3}-J_\psi^{-3}$. There is no power of
$\eps$ in this difference at low frequencies.

Write $H_\gamma=D_\gamma\nabla_\eps^2E_\eps\eta$. By
\eqref{s2:hessian-bound},
\[
 \|H_\gamma\|_2\le C(\eps\|\eta_\gamma\|_{H^1}+
                    \eps^3 Z_0(\eta_\gamma))
 \le C_\omega(\eps\sqrt{E_\kappa}+\eps^3\sqrt{D_\kappa}).
\]
On the velocity side and on the test side, respectively, the
contractions are bounded, up to bounded coefficients, by
\begin{align*}
 \int_\cS |H_\gamma z_{A_{I-\beta}}\nabla_\eps z_\Phi|
 &\le\|H_\gamma\|_2\|z_{A_{I-\beta}}\|_\infty\|\nabla_\eps z_\Phi\|_2,\\
 \int_\cS |H_\gamma z_\Phi\nabla_\eps z_{A_{I-\beta}}|
 &\le\|H_\gamma\|_2\|z_\Phi\|_{L_Y^\infty L_X^2}
              \|\nabla_\eps z_{A_{I-\beta}}\|_{L_Y^2L_X^\infty}.
\end{align*}
Both are at most
$C_\omega Q(\eps\sqrt{E_\kappa}+\eps^3\sqrt{D_\kappa})\|\Phi\|_V$
by \eqref{s3:reference-gradient}. For two Hessians, write
$\mathcal H_h=\nabla_\eps^2\phi$ and $\mathcal H_b=\nabla_\eps^2\psi$.
The split $1+1$ gives, component by component,
\[
 2\delta(\partial_X\mathcal H\,\partial_X\mathcal H)
 =2H_{e_x}\partial_X\mathcal H_h+
   2\partial_X\mathcal H_b H_{e_x}.
\]
For example,
\[
 \int_\cS|H_{e_x}\partial_X\mathcal H_h z_A z_\Phi|
 \le\|H_{e_x}\|_2\|\partial_X\mathcal H_h\|_\infty
              \|z_A\|_\infty\|\Phi\|_H
 \le C Q\|H_{e_x}\|_2\|\Phi\|_V .
\]
All undifferenced Hessians through two horizontal derivatives are
bounded in $L^\infty$ by the $H^7$ bound. For one time derivative
use the extension bound proved in Lemma~\ref{s5:four-coefficients}.
Thus when the highest derivative falls on a known factor the lower
difference still gives the same estimates. Combining the products,
\[
 \sum_I\omega_I|\mathcal F_I^{\mathrm{IV}}(\Phi_I)|
 \le C_\omega Q\sqrt{E_\kappa D_\kappa}+C_\omega\eps^3 Q D_\kappa .
\]

\emph{5. Term VII, the curvature remainder.}
Put $p=b_X$, $q=\eta_X$. The four curvature remainders are exactly
\begin{align*}
 C_{0,0}&=-q^2\int_0^1s f_\varepsilon''(p+sq)\,ds,\\
 C_{1,0}&=[f_\varepsilon'(p+q)-f_\varepsilon'(p)]p_X,\\
 C_{2,0}&=[f_\varepsilon'(p+q)-f_\varepsilon'(p)]p_{XX}
       +[f_\varepsilon''(p+q)-f_\varepsilon''(p)]p_X^2\\
       &\quad+2f_\varepsilon''(p+q)p_Xq_X
                        +f_\varepsilon''(p+q)q_X^2,\\
 C_{0,1}&=[f_\varepsilon'(p+q)-f_\varepsilon'(p)]\Lambda_\kappa p.
\end{align*}
On the bounded slope class each derivative of $f_\eps$ of order at least two is $O(\eps^2)$.
The mean value formula for $m=1,2$ and the $H^1$ algebra bound give
\[
 \begin{aligned}
 \|f_\eps^{(m)}(p+q)-f_\eps^{(m)}(p)\|_{H^1}
 &\le C\|q\|_{H^1}\sup_{0\le s\le1}\|f_\eps^{(m+1)}(p+sq)\|_{H^1}
 \le C\eps^2\|q\|_{H^1},\\
 \|f_\eps''(p+q)q_X^2\|_{H^1}
 &\le C\eps^2\|q_X\|_{H^1}^2\le C_\omega\eps^2\sqrt{E_\kappa}.
 \end{aligned}
\]
Here $\|\eta\|_{H^3}\le C_\omega\sqrt{E_\kappa}$, $\|\eta\|_{H^7}\le1$,
and $\|\Lambda_\kappa p\|_{H^1}\le Cc_\kappa Q$ by $b_T=BA$.
Hence each $\|C_I\|_{H^1}\le C_\omega\eps^2\sqrt{E_\kappa}$, and
\[
 \begin{aligned}
 |\mathcal F_I^{\mathrm{VII}}(\Phi_I)|
 &=\left|\int_\TT(C_I)_X B\Phi_I\right|
 \le\|(C_I)_X\|_2\|B\Phi_I\|_2\\
 &\le C\eps^{-1}\|C_I\|_{H^1}\|\Phi_I\|_V
 \le C_\omega\eps\sqrt{E_\kappa}\|\Phi_I\|_V .
 \end{aligned}
\]
This uses $\eps B\Phi_I=(z_{\Phi_I})_2|_1$.

\emph{6. Absorption.}
Combining the above estimates and using \eqref{s5:gap}, we obtain
\[
 \begin{aligned}
 Y_\kappa'+c_0D_\kappa
 &\le (C_K\sqrt\vartheta+C_{\omega,\kappa}\eps)D_\kappa
     +C_\omega Q\sqrt{E_\kappa D_\kappa}
     +C r_{2,\kappa}\sqrt{D_\kappa}.
 \end{aligned}
\]
With $\theta$ fixed, take $C_K\sqrt\vartheta\le c_0/8$, then
$\kappa$ as in \eqref{tracking:time-surface}. After fixing
$x_0,\rho_0$ reduce $\eps_0$ so that $C_{\omega,\kappa}\eps_0\le c_0/8$.
Young's inequality bounds the two products by
\[
 \tfrac{c_0}{8}D_\kappa+C Q^2 E_\kappa,\qquad
 \tfrac{c_0}{8}D_\kappa+C r_{2,\kappa}^2 ,
\]
respectively. This proves \eqref{s5:mixed-differential} with
$c_D=c_0/2$.
\end{proof}

\begin{remark}[The scale of the reference correction]\label{s5:correction}
Omitting the second-order profile in \eqref{s3:static-parent}
leaves, for example, $-\eps^2(a_0)_{XX}$ in the horizontal momentum
equation. A residual estimate of order $\eps^2$ would give a squared
contribution of order $\eps^4$ in \eqref{s5:mixed-differential}.
Upon division by the natural energy scale $\alpha$ the two bounds are
\[
 \frac{\eps^4}{\alpha}=\frac1{\Rr},\qquad
 \frac{\eps^8}{\alpha}=\frac{\eps^4}{\Rr}\longrightarrow0 .
\]
Only the second bound, supplied by \eqref{tracking:residual-bounds},
gives smallness by decreasing $\eps$ in this argument.
\end{remark}

\subsection{Pointwise recovery of the low velocity gradient}
The highest differentiated extension Hessian will be in $L^2(\cS)$.
Its velocity factor therefore needs a pointwise bound in both variables.

\begin{lemma}[One horizontal derivative in the form norm]
\label{joint2:low-form}
Under the joint bounds in Definition~\ref{s5:horizontal-norm},
for $\eps_0$ sufficiently small,
\begin{equation}\label{joint2:sigma}
 \|W\|_{V_X^1}
 \le C\big(\Rr\eps\rho_\kappa/\kappa+x+r_1\big)=:\sigma
 \le C(\rho_\kappa+x+r_1).
\end{equation}
\end{lemma}
\begin{proof}
We test the error equation by $W$ and its horizontal derivative by
$W_X$, using coercivity successively. For horizontal order $p=0,1$
write $\mathscr D_X^p=\mathscr D_{(p,0)}$. Here we keep the full
differentiated mass term in group $\mathrm I$ and the full surface
force difference in group $\mathrm{VII}$. Equation
\eqref{s5:undifferentiated-error} gives
\begin{align*}
 a_h(\partial_X^pW,\Phi)={}&
 \underbrace{-\frac{\alpha}{c_\kappa}\int_\cS
        \partial_X^p(C_\phi z_{\Lambda_\kappa W})\cdot z_\Phi}_{\mathrm I_p}
 \underbrace{-{\bf1}_{p=1}a_h^{[1]}(W,\Phi)}_{\mathrm{II}_p}\\
 &\underbrace{-\mathscr D_X^p[\delta M(\alpha A_T,\cdot)](\Phi)}_{\mathrm{III}_p}
 \underbrace{-\mathscr D_X^p[\delta a(A,\cdot)](\Phi)}_{\mathrm{IV}_p}\\
 &\underbrace{-\alpha\mathscr D_X^p\Delta\mathcal N(\Phi)}_{\mathrm V_p}
 \underbrace{-\mathscr D_X^p\mathcal R_A(\Phi)}_{\mathrm{VI}_p}
 +\underbrace{\mathscr D_X^p(\ell_h-\ell_b)(\Phi)}_{\mathrm{VII}_p}.
\end{align*}
In $\mathrm I_1$ transfer the derivative of the entire density, so
$\partial_X\Lambda_\kappa W$ does not enter the estimate. We have
\begin{align*}
 |\mathrm I_0|&\le C(\alpha/c_\kappa)\|\Lambda_\kappa W\|_H\|\Phi\|_H
 \le C(\alpha/c_\kappa)\rho_\kappa\|\Phi\|_V,\\
 \mathrm I_1&=-\frac\alpha{c_\kappa}\int_\cS
      \partial_X(C_\phi z_{\Lambda_\kappa W})\cdot z_\Phi
 =\frac{\alpha}{\eps c_\kappa}\int_\cS
      C_\phi z_{\Lambda_\kappa W}\cdot\delta_X z_\Phi,\\
 |\mathrm I_1|&\le C(\Rr\eps/\kappa)\rho_\kappa\|\Phi\|_V,\qquad
 |\mathrm{II}_1|\le C\|W\|_V\|\Phi\|_V .
\end{align*}
In the three coefficient differences of the viscous form and the
mass difference, the extension has at most one horizontal derivative
outside its gradient or Hessian. By \eqref{s2:first-extension},
\eqref{s2:lower-hessian} and $H^1(\TT)\subset L^\infty$,
\begin{equation}\label{joint2:low-reference}
 \begin{aligned}
 |\mathrm{III}_p|+|\mathrm{IV}_p|
 &\le C(\|\alpha A_T\|_{H_X^1}+\|A\|_{V_X^1})\|\Phi\|_V
   \sum_{a=0}^1\|\partial_X^a\nabla_\eps E_\eps\eta\|_{W_\eps^{1,\infty}}\\
 &\le C Q\|\eta\|_{H^4}\|\Phi\|_V .
 \end{aligned}
\end{equation}
In \eqref{in2:asym-p} and \eqref{in2:geom-space} at $p\le1$
the mass factor uses at most five derivatives and the geometric
difference is bounded by the same extension estimate. Thus
\begin{equation}\label{joint2:low-inertia}
 |\mathrm V_p|\le C\frac\alpha\eps
 \left[(Q+\|W\|_{H_X^5})\|W\|_{V_X^1}
             +Q^2\|\eta\|_{H^4}\right]\|\Phi\|_V .
\end{equation}
The bound for $\mathrm{VI}_p$ is $Cr_1\|\Phi\|_V$ by
\eqref{tracking:r1-pairing}. Put $F=f_\eps(h_X)-f_\eps(b_X)$.
By \eqref{s2:flux},
\[
 |\mathrm{VII}_p|=\left|\int_\TT\partial_X^{p+1}F\,B\Phi\right|
 =\left|\int_\cS\partial_X^{p+2}F\,P_\Phi\right|
 \le C\|\eta\|_{H^4}\|\Phi\|_V .
\]
Now use $\Phi=W,W_X$, respectively, and divide the coercive bounds
by the nonzero test norms. With
$\lambda=C(\alpha/\eps)(Q+\|W\|_{H_X^5})\le C(\eps^3+\eps x)$,
\[
 \begin{aligned}
 \|W\|_V&\le C[(\alpha/c_\kappa)\rho_\kappa+x+r_1]+\lambda\|W\|_{V_X^1},\\
 \|W_X\|_V&\le C[\|W\|_V+(\Rr\eps/\kappa)\rho_\kappa+x+r_1]
                      +\lambda\|W\|_{V_X^1}.
 \end{aligned}
\]
Substituting the first estimate into the second and summing yields
\[
 \|W\|_{V_X^1}\le C'[(\Rr\eps/\kappa)\rho_\kappa+x+r_1]
                    +(2+C)\lambda\|W\|_{V_X^1}.
\]
Take $(2+C)\lambda\le1/2$ to obtain \eqref{joint2:sigma}.
\end{proof}

\begin{remark}[A stronger pointwise estimate]\label{s5:stronger-low}
For $a\le1$ formula \eqref{s2:lower-hessian} gives
$\|\partial_X^a\nabla_\eps^2 E_\eps\eta\|_{L_Y^\infty L_X^2}
\le C\eps\|\eta\|_{H^3}$. Placing the reference factor in
$L_Y^2L_X^\infty$ and the test in $L^2$ thus replaces $H^4$ by $H^3$
in \eqref{joint2:low-reference}. Also
\[
 |\mathrm{VII}_p|\le\|\partial_X^{p+1}F\|_2\|B\Phi\|_2
 \le C\eps^{-1}\|\eta\|_{H^3}\|\Phi\|_V
 \le C\eps\rho_\kappa\|\Phi\|_V .
\]
Keeping the pure geometric term in \eqref{joint2:low-inertia}
gives $\|W\|_{V_X^1}\le C_\kappa(\eps\rho_\kappa+\eps^3 x+r_1)$.
The bound \eqref{joint2:sigma} suffices below.
\end{remark}

\subsection{Horizontal products and interpolation}

At order six we must determine which factors in the derivatives of
the metric and its Hessian still admit uniform bounds.

\begin{lemma}[Geometry at six horizontal derivatives]
\label{joint2:geometry}
Write $\delta g=(\partial_Y,\delta_X)E_\eps\eta$ and
$\delta\mathcal H=\nabla_\eps^2E_\eps\eta$. For $\|\eta\|_{H^7}\le x$,
\begin{align}\label{joint2:geom-ledger}
 \|\partial_X^a\delta g\|_\infty&\le Cx &&(0\le a\le5),\\
\label{s5:geom-six}
 \|\partial_X^6\delta g\|_{L_Y^\infty L_X^2}&\le Cx,\\
\label{s5:hessian-four}
 \|\partial_X^a\delta\mathcal H\|_\infty&\le C\varepsilon x&&(0\le a\le4),\\
\label{s5:hessian-five}
 \|\partial_X^5\delta\mathcal H\|_{L_Y^\infty L_X^2}&\le C\varepsilon x,\\
\label{s5:hessian-six}
 \|\partial_X^6\delta\mathcal H\|_2&\le C(\varepsilon x+\varepsilon^3Z_6(\eta)).
\end{align}
The estimates apply componentwise in differences of rational functions
of $g$ multiplied by at most two Hessians. At total order at most six
only one factor can require a norm other than $L^\infty$.
\end{lemma}
\begin{proof}
For $q=\eps|k|$ the multipliers of the gradient and Hessian in
\eqref{s2:extension} are bounded by $C(1+q)$ and $Cq(1+q)$.
Absolute summation and Cauchy--Schwarz give
\begin{align*}
 \|\partial_X^a\delta g\|_\infty
 &\le C\sum_{k\ne0}|k|^a(1+q)|\widehat\eta(k)|\\
 &\le C\left(\sum_{k\ne0}\frac{|k|^{2a}(1+q)^2}{\langle k\rangle^{14}}\right)^{1/2}
              \|\eta\|_{H^7}\le Cx\quad(a\le5),\\
 \|\partial_X^a\delta\mathcal H\|_\infty
 &\le C\eps\sum_{k\ne0}|k|^{a+1}(1+q)|\widehat\eta(k)|\\
 &\le C\eps\left(\sum_{k\ne0}\frac{|k|^{2a+2}(1+q)^2}{\langle k\rangle^{14}}\right)^{1/2}
              \|\eta\|_{H^7}\le C\eps x\quad(a\le4).
\end{align*}
At the two endpoints the summands decay as $|k|^{-2}$ or faster.
One more derivative destroys summability. Parseval still gives
\[
 \begin{aligned}
 \|\partial_X^6\delta g\|_{L_Y^\infty L_X^2}^2+
 \eps^{-2}\|\partial_X^5\delta\mathcal H\|_{L_Y^\infty L_X^2}^2
 &\le C\sum_{k\ne0}|k|^{12}(1+q)^2|\widehat\eta(k)|^2
 \le C x^2 .
 \end{aligned}
\]
For the sixth Hessian derivative this estimate would require $H^8$.
Instead \eqref{s2:hessian-bound} uses integration in $Y$ to give
$\|\partial_X^6\delta\mathcal H\|_2\le C(\eps x+\eps^3Z_6(\eta))$.

For a rational coefficient use
\[
 F(g_h)-F(g_b)=\int_0^1DF(g_b+s\delta g)[\delta g]\,ds,
\]
where the denominators stay uniformly away from zero along the
segment $g_b+s\delta g$, $0\le s\le1$. In \eqref{s2:forms} and
\eqref{pressure:three-strains} this follows from the two endpoint
lower bounds for $J$. This formula covers order zero. For
$1\le a\le6$ use the finite chain rule
\[
 \partial_X^a F(g)=\sum_{q=1}^a\frac1{q!}
 \sum_{\substack{a_1+\cdots+a_q=a\\a_i\ge1}}
 \frac{a!}{a_1!\cdots a_q!}
 D^qF(g)[\partial_X^{a_1}g,\ldots,\partial_X^{a_q}g].
\]
For instance a derivative split $r+s\le6$ contributes
\[
 \delta(\partial_X^r\mathcal H\,\partial_X^s\mathcal H)
 =\partial_X^r\delta\mathcal H\,\partial_X^s\mathcal H_h
   +\partial_X^r\mathcal H_b\,\partial_X^s\delta\mathcal H .
\]
If $r\ge5$ then $s\le1$. In the first product the high difference
has the mixed or volume norm above. In the second, the $H^9$ bounds
on the reference and anchor give the known high factor in
$L_Y^\infty L_X^2$, and the low difference supplies $C\eps x$.
The same count applies when derivatives also hit $g$.
For example, by \eqref{joint2:sigma},
\[
 \int_\cS|\partial_X^6\delta\mathcal H\,z_W\nabla_\eps z_\Phi|
 \le \|\partial_X^6\delta\mathcal H\|_2\|z_W\|_\infty\|\Phi\|_V
 \le C(\eps x+\eps^3 Z_6(\eta))\sigma\|\Phi\|_V .
\]
\end{proof}

Horizontal Sobolev interpolation and Young's inequality allow us to
control $x$ by an arbitrarily small multiple of $d$ and a multiple
of $\sqrt{E_\kappa}$. This will control the products $kxd$ with bounded $k$.

\begin{lemma}[Horizontal interpolation]\label{joint2:interpolation}
For $0<\zeta\le1$,
\begin{equation}\label{joint2:bridge}
 x\le\zeta d+C\zeta^{-8}\sqrt{E_\kappa}.
\end{equation}
Consequently $kxd\le\nu d^2+C_{\nu,K_*}E_\kappa$
for $0\le k\le K_*$ and $\nu>0$.
\end{lemma}
\begin{proof}
By \eqref{s2:surface-norm} and the frequency comparison preceding
\eqref{s5:gap}, for $0<\eps\le1$ and mean-zero $\eta$,
\[
 Z_6(\eta)^2\ge\tfrac12\sum_{k\ne0}(1+k^2)^6|k|^3|\widehat\eta(k)|^2
 \gtrsim\|\eta\|_{H^{15/2}}^2 .
\]
Since $(7-3)/(15/2-3)=8/9$,
\[
 \|\eta\|_{H^7}\le C\|\eta\|_{H^3}^{1/9}\|\eta\|_{H^{15/2}}^{8/9}
 \le C E_\kappa^{1/18}d^{8/9}
 \le\tfrac\zeta2 d+C\zeta^{-8}\sqrt{E_\kappa}.
\]
Also $\sqrt\alpha\|W\|_{H_X^7}\le C_{\Rr}\|W\|_{V_X^6}$
since $\sqrt\alpha/\eps=\sqrt{\Rr}\eps$. With $(6-2)/(7-2)=4/5$,
\[
 \sqrt\alpha\|W\|_{H_X^6}
 \le C(\sqrt\alpha\|W\|_{H_X^2})^{1/5}
       (\sqrt\alpha\|W\|_{H_X^7})^{4/5}
 \le\tfrac\zeta2 d+C\zeta^{-4}\sqrt{E_\kappa}.
\]
Summing proves \eqref{joint2:bridge}. Choose $K_*\zeta\le\nu/2$
and use $CK_*\zeta^{-8}\sqrt{E_\kappa}d\le\nu d^2/2+C_{\nu,K_*}E_\kappa$.
\end{proof}

\subsection{Six horizontal derivatives of the actual equation}
\label{tracking:horizontal-equations}
We first multiply the strong equation by the inverse mass matrix,
then differentiate horizontally and pair with the mass matrix times
the test. This order avoids commutators with high derivatives of the
acceleration. The price is a volume pairing involving
$\|\nabla_\eps\pi_s\|_{H_X^5}$.

\begin{proposition}[The horizontal equations and their complete sources]
\label{tracking:horizontal-sources}\label{joint2:nonmass}
Let $\pi_s=p-p_A$ and
\[
 F_0=-(C_\phi-C_\psi)z_{\alpha A_T}
       -(\mathcal L_\phi-\mathcal L_\psi)z_A
       -\alpha\Delta\mathbf N-(f_P,\eps^{-1}f_Q).
\]
Here $\mathcal L_\phi y=-JR_\phi^{\mathsf T}\Delta_\phi(R_\phi y)$,
$p=(\eps/\alpha)p^{\rm phys}\circ F_\phi$ as in
\eqref{s2:strong-pulled}, and $p_A$ is the reference pressure
in the same slow-velocity normalization. The strong transport density is
\[
 \mathbf N_\phi(u,v)=R_\phi^{\mathsf T}
 \{JDR_\phi[E_\eps Bu]z_v+P_u\partial_X (R_\phi z_v)
                         +(Q_u-E_\eps Bu)\partial_Y(R_\phi z_v)\},
\]
and $\Delta\mathbf N=\mathbf N_\phi(A+W,A+W)-\mathbf N_\psi(A,A)$.
For every $0\le j\le6$ and $\Phi\in V$, the equation is
\begin{equation}\label{tracking:horizontal-row}
 \alpha M_h((\partial_X^jW)_T,\Phi)+a_h(\partial_X^jW,\Phi)
       +K_h(\partial_X^j\eta,B\Phi)=F_{V,j}(\Phi)+P_j(\Phi),
 \qquad (\partial_X^j\eta)_T=B\partial_X^jW,
\end{equation}
where $\mathsf K_{h,a}=(\partial_X^aC_\phi^{-1})C_\phi$ and
\begin{equation}\label{tracking:pressure-row}
 P_j(\Phi)=-\sum_{a=1}^j\binom ja
       \int_\cS\nabla_\eps \partial_X^{j-a}\pi_s\cdot \mathsf K_{h,a} z_\Phi.
\end{equation}
The accumulated work of \eqref{tracking:pressure-row} is estimated
separately in Lemma~\ref{tracking:pressure-work} and enters the
energy estimate through \eqref{tracking:pressure-slow-bound}.
Here $\mathcal B_h(W)=\sigma_hR_\phi^{\mathsf T}
\mathbb D_\phi(R_\phi z_W)n_h$ and $\sigma_h=(1+\eps^2h_X^2)^{1/2}$.
Put $e_2=(0,1)^{\mathsf T}$ and let $\mathscr D_X^j=\mathscr D_{(j,0)}$
act on functionals as in \eqref{s5:coefficient-derivatives}. With
\[
 C_j=\partial_X^j\{f_\eps(h_X)-f_\eps(b_X)\}
                       -f_\eps'(h_X)\partial_X^{j+1}\eta,
\]
the part with no derivative of the inverse mass matrix has two forms:
\begin{subequations}\label{tracking:source-main}
\begin{align}
 \mathrm I_j(\Phi)
   ={}&\int_\cS \partial_X^jF_0\cdot z_\Phi+
             K_h(\partial_X^j\eta,B\Phi)\notag\\
   &+\int_\TT\partial_X^j\big(\mathcal B_h(W)-(\pi_s|_1)e_2\big)
                    \cdot z_\Phi|_1,\label{s5:strong}\\
 \mathrm I_j(\Phi)
   ={}&-\mathscr D_X^j\big[\delta M(\alpha A_T,\cdot)+\delta a(A,\cdot)
                     +\alpha\Delta\mathcal N+\mathcal R_A\big](\Phi)\notag\\
   &-\int_\TT C_j(B\Phi)_X.\label{s5:weak}
\end{align}
\end{subequations}
The two boundary terms in \eqref{s5:strong} are defined separately
at the regularity of the compatible strong solution. In the uniform
estimates we use \eqref{s5:weak}, so no separate trace estimate for
$\partial_X^6\pi_s$ is required. The remaining source $F_{V,j}$,
estimated in $V^*$, is
\begin{align}\label{tracking:ordinary-source}
 F_{V,j}(\Phi)={}&\mathrm I_j(\Phi)\notag\\
 &\underbrace{-\sum_{b=1}^j\binom jb
                     a_h^{[b]}(\partial_X^{j-b}W,\Phi)}_{\mathrm {II}_j}\notag\\
 &\underbrace{-\sum_{a=1}^j\sum_{b=0}^{j-a}
       \binom ja\binom{j-a}b\,
       \mathfrak a_\phi^{[b]}(\partial_X^{j-a-b}z_W,\mathsf K_{h,a} z_\Phi)}_{\mathrm {III}_j}\notag\\
 &+\underbrace{\sum_{a=1}^j\binom ja
       \int_\cS \partial_X^{j-a}F_0\cdot \mathsf K_{h,a} z_\Phi}_{\mathrm {IV}_j}
 +\underbrace{\sum_{a=1}^j\binom ja
       \int_\TT \partial_X^{j-a}\mathcal B_h(W)\cdot \mathsf K_{h,a} z_\Phi}_{\mathrm V_j}.
\end{align}

For the residuals of \eqref{s3:horizontal-residual-def} and
\eqref{reference:strong-norm-def} $F_{V,j}$ satisfies
\begin{equation}\label{tracking:source-bound}
 \left(\sum_{j=0}^6\|F_{V,j}\|_{V^*}^2\right)^{1/2}
 \le C\left(\|W\|_{V_X^5}+(x+\eps)d+x+r_6+r_{5,\mathrm{com}}\right).
\end{equation}
\end{proposition}
\begin{proof}
\emph{Mass inversion.}
Subtracting the strong equations and multiplying by $C_\phi^{-1}$
gives successively
\begin{align*}
 \alpha C_\phi z_{W_T}+\mathcal L_\phi z_W+\nabla_\eps\pi_s&=F_0,\\
 \alpha z_{W_T}+C_\phi^{-1}(\mathcal L_\phi z_W+\nabla_\eps\pi_s)
 &=C_\phi^{-1}F_0 .
\end{align*}
Applying $\partial_X^j$ leaves the acceleration alone on the left,
\[
 \alpha \partial_X^j z_{W_T}=
 \sum_{a=0}^j\binom ja (\partial_X^a C_\phi^{-1})
     \partial_X^{j-a}(F_0-\mathcal L_\phi z_W-\nabla_\eps\pi_s).
\]
In the pairing with $C_\phi z_\Phi$, symmetry gives
$\mathsf K_{h,a}=(\partial_X^a C_\phi^{-1})^{\mathsf T}C_\phi
     =(\partial_X^a C_\phi^{-1})C_\phi$, so $\mathsf K_{h,0}=I$. We obtain
\begin{equation}\label{tracking:inverse-parent}
 \begin{aligned}
 &\alpha M_h((\partial_X^jW)_T,\Phi)
 +\sum_{a=0}^j\binom ja\int_\cS
      \partial_X^{j-a}(\mathcal L_\phi z_W+\nabla_\eps\pi_s)\cdot \mathsf K_{h,a} z_\Phi\\
 &\qquad=\sum_{a=0}^j\binom ja\int_\cS \partial_X^{j-a}F_0\cdot \mathsf K_{h,a} z_\Phi .
 \end{aligned}
\end{equation}

\emph{Pressure and viscosity.}
When $a=0$, the zero bottom trace and the divergence constraint give
\[
 \int_\cS \nabla_\eps \partial_X^j\pi_s\cdot z_\Phi
 =\int_\TT \partial_X^j\pi_s(z_\Phi)_2|_1
    -\int_\cS \partial_X^j\pi_s\,\operatorname{div}_\eps z_\Phi
 =\int_\TT \partial_X^j\pi_s(z_\Phi)_2|_1 .
\]
For $a\ge1$ the test $\mathsf K_{h,a} z_\Phi$ generally has nonzero divergence.
Moving the volume integral to the right gives
\eqref{tracking:pressure-row}. Its largest purely horizontal
derivative is $\eps \partial_X^6\pi_s$, included in the five horizontal
derivatives of the gradient. For $m=j-a$ and $y=\mathsf K_{h,a} z_\Phi$ the
viscous integration by parts in the proof of
Lemma~\ref{pressure:green}, before substitution of the traction
condition, gives
\[
 \int_\cS \partial_X^m\mathcal L_\phi z_W\cdot y
 =\sum_{b=0}^m\binom mb\mathfrak a_\phi^{[b]}(\partial_X^{m-b}z_W,y)
                    -\int_\TT \partial_X^m\mathcal B_h(W)\cdot y|_1.
\]
The case $a=b=0$ yields $a_h(\partial_X^jW,\Phi)$. The remaining terms in
the sum over $b$ give $\mathrm{II}_j$ for $a=0,b\ge1$ and
$\mathrm{III}_j$ for $a\ge1$, including $b=0$.

\emph{Body forces and boundary stress.}
The terms with $a\ge1$ on the right of \eqref{tracking:inverse-parent}
and the corresponding viscous boundary integrals give $\mathrm{IV}_j$
and $\mathrm V_j$, respectively. For $a=0$, take a fixed smooth
solenoidal test flux. The strong error equation, the same integration
by parts and horizontal periodicity give
\[
 \begin{aligned}
 &\int_\cS\partial_X^jF_0\cdot z_\Phi+
     \int_\TT\partial_X^j\big(\mathcal B_h(W)-(\pi_s|_1)e_2\big)
                      \cdot z_\Phi|_1\\
 &\qquad=\mathscr D_X^j\big[\alpha M_h(W_T,\cdot)+a_h(W,\cdot)\big](\Phi).
 \end{aligned}
\]
Insert \eqref{s5:undifferentiated-error} on the right and integrate
the surface term by parts in $X$:
\[
 \mathscr D_X^j(\ell_h-\ell_b)(\Phi)
 =-\int_\TT \partial_X^j(f_\eps(h_X)-f_\eps(b_X))(B\Phi)_X
 =-K_h(\partial_X^j\eta,B\Phi)-\int_\TT C_j(B\Phi)_X .
\]
Adding $K_h(\partial_X^j\eta,B\Phi)$ to both sides now turns
\eqref{s5:strong} into \eqref{s5:weak}.
This proves the identity for smooth tests, and the bounds in
Lemma~\ref{tracking:source-proof} give \eqref{tracking:source-bound}
by density. The pressure volume integral extends to $V$ by
$\|\mathsf K_{h,a} z_\Phi\|_2\le C\|\Phi\|_V$ for $a\le5$ and
$\|\mathsf K_{h,6}\|_{L_Y^\infty L_X^2}\le C$ paired with
$\|\nabla_\eps\pi_s\|_{L_Y^2L_X^\infty}\|z_\Phi\|_2$ for $a=6$.
\end{proof}

\begin{remark}
The strain products and the localized pressure estimates follow the
method of Section~\ref{s4:section}. Here the additional terms are
the reference coefficient differences and the complete residual.
The pressure work must also be controlled on intervals of arbitrary
length. Appendix~\ref{tracking:appendix} gives the detailed estimates.
\end{remark}

\subsection{Uniform estimates on a strong solution interval}
\label{tracking:closure}

\begin{proposition}[The sixth-order energy on a strong solution interval]
\label{tracking:high-energy}
There are fixed positive $C,\beta_1$ such that, on the joint class
and for $0<\beta\le\beta_1$, every $T_f\ge T_e$ in the strong
existence interval satisfies
\begin{align}\label{tracking:high-integral}
 &\sup_{T_e\le T\le T_f}e^{\beta(T-T_e)}x(T)^2
       +\int_{T_e}^{T_f}e^{\beta(T-T_e)}d(T)^2\,dT\notag\\
 &\quad\le C\left\{x(T_e)^2
       +\int_{T_e}^{T_f}e^{\beta(T-T_e)}(E_\kappa+D_\kappa+r_6^2)\,dT
       +\eps^6+\eps^8+\eps^6L^{-1/2}\right\}.
\end{align}
The thresholds use only the original natural data class.
\end{proposition}
\begin{proof}
We use the cross test of Lemma~\ref{tracking:current-cross}
in each of the seven horizontal equations. Interpolation suffices
for $F_{V,j}$. For the pressure we estimate the accumulated
work before absorbing any part of it into the energy.

\emph{1. The seven tests.}
For $0\le j\le6$ set $l_j=l_{h,\partial_X^j\eta}$ and
$\Phi_j=\partial_X^jW-\theta l_j$. The energy associated with these tests is
\begin{equation}\label{tracking:high-modified}
 Y_6=\sum_{j=0}^6\left[
 \tfrac12\{\alpha M_h(\partial_X^jW,\partial_X^jW)+K_h(\partial_X^j\eta,\partial_X^j\eta)\}
                  -\theta\alpha M_h(\partial_X^jW,l_j)\right].
\end{equation}
Apply \eqref{tracking:cross-identity} to
\eqref{tracking:horizontal-row}. The six terms independent of the
source are absorbed as in Lemma~\ref{tracking:current-cross}.
Summing leaves
\begin{equation}\label{s5:high-differential}
 \begin{aligned}
 c_E x^2&\le Y_6\le C_E x^2,\\
 Y_6'+c_d d^2&\le \sum_{j=0}^6 F_{V,j}(\Phi_j)+\sum_{j=0}^6 P_j(\Phi_j).
 \end{aligned}
\end{equation}

\emph{2. Estimate of the remaining source terms.}
The response estimate gives $\sum_j\|\Phi_j\|_V^2\le C d^2$.
Cauchy--Schwarz and \eqref{tracking:source-bound} yield
\begin{equation}\label{tracking:source-preyoung}
 \begin{aligned}
 \left|\sum_j F_{V,j}(\Phi_j)\right|
 &\le Cd\left(\sum_j\|F_{V,j}\|_{V^*}^2\right)^{1/2}\\
 &\le \underbrace{C\|W\|_{V_X^5}d}_{\mathrm I}
  +\underbrace{C(x+\eps)d^2}_{\mathrm {II}}
  +\underbrace{Cx d}_{\mathrm {III}}
  +\underbrace{C(r_6+r_{5,\mathrm{com}})d}_{\mathrm {IV}}.
 \end{aligned}
\end{equation}
Interpolate $z_W,\partial_Yz_W,\delta_X z_W$ separately in $X$.
Since $5=2/4+3\cdot6/4$, this gives uniformly in $\eps$
\[
 \mathrm I\le C\|W\|_{V_X^2}^{1/4}\|W\|_{V_X^6}^{3/4}d
       \le C D_\kappa^{1/8}d^{7/4}\le \nu d^2+C_\nu D_\kappa .
\]
Term $\mathrm {II}$ already has a small coefficient. In $\mathrm {III}$
use \eqref{joint2:bridge} and choose
$C\zeta\le\nu/2$. Then
\[
 \begin{aligned}
 \mathrm {III}&\le C\zeta d^2+C_\zeta \sqrt{E_\kappa}d
                  \le\nu d^2+C_\nu E_\kappa,\\
 \mathrm {IV}&\le\nu d^2+C_\nu(r_6^2+r_{5,\mathrm{com}}^2).
 \end{aligned}
\]
Thus the three applications of Young's inequality give
\begin{equation}\label{tracking:source-young}
 \left|\sum_jF_{V,j}(\Phi_j)\right|
 \le (C(x+\eps)+3\nu)d^2
       +C_\nu(E_\kappa+D_\kappa+r_6^2+r_{5,\mathrm{com}}^2).
\end{equation}

\emph{3. Pressure work.}
With $t=(T-T_e)/\alpha$, $w=\sqrt\alpha W$ and
$\pi=\sqrt\alpha\,\pi_s=\sqrt\alpha(p-p_A)$, the two tests satisfy
\[
 \Phi_j^{\rm slow}=\partial_X^jW-\theta l_j,\qquad
 \Phi_j^{\rm fast}=\partial_X^jw-\theta\sqrt\alpha\,l_j
              =\sqrt\alpha\,\Phi_j^{\rm slow}.
\]
The pressure gradient and the test in \eqref{tracking:pressure-row}
each gain $\sqrt\alpha$, while $\dd T=\alpha\dd t$.
Thus the integral in slow time equals the fast integral in
\eqref{tracking:pressure-work-bound}. We use its three estimates
in the following order. The nonwall pressure in
\eqref{tracking:nonwall-integral} contributes the integral of
$E_\kappa$ and an $O(\eps^6)$ remainder. The acceleration in
\eqref{tracking:low-graph-integral} uses
\[
 w_t=\sqrt\alpha\,\frac{\alpha}{c_\kappa}\Lambda_\kappa W,\qquad
 \eps^2(\alpha/c_\kappa)^2=\frac{\Rr^2\eps^6}{\kappa^2}
 \le\eps^4 .
\]
Consequently this estimate contributes the integrals of
$E_\kappa$ and $\eps^4D_\kappa$ and a remainder $O(\eps^8)$.
The localized forcing in \eqref{tracking:local-density-integral}
adds a multiple of the first integral and
$O(\eps^8+\eps^6 L^{-1/2})$. To bound the remaining coefficient in \eqref{tracking:low-graph-integral},
use $\kappa_N(T)=C(\alpha/\eps)(Q+\|W\|_{H_X^6}+\sigma)$.
By \eqref{s5:horizontal-energy}, \eqref{joint2:sigma} and the joint bounds,
\[
 \eps^2\kappa_N^2
 \le C\alpha\big[x+\sqrt\alpha(Q+\sigma)\big]^2\le C\alpha .
\]
Fix $C_\nu\ge1$ in \eqref{tracking:pressure-work-bound}.
Choose the allowances in the nonwall and localized forcing estimates
and then decrease $\eps_0$ so that each of the three coefficients
of the integral of $d^2$ is at most $\nu/(3C_\nu)$ before multiplication
by $C_\nu$. The original term costs another $\nu$ since
$\mathcal D^2\dd t=d^2\dd T$ by \eqref{tracking:wall-quantities}.
With $\varpi(T)=e^{\beta(T-T_e)}$ and fast upper limit $(s-T_e)/\alpha$, we obtain, at every $T_e\le s\le T_f$,
\begin{equation}\label{tracking:pressure-slow-bound}
 \begin{aligned}
 \int_{T_e}^{s}\varpi\left|\sum_j P_j(\Phi_j)\right|\dd T
 &\le\nu\sup_{[T_e,s]}\varpi x^2
       +2\nu\int_{T_e}^{s}\varpi d^2\dd T\\
 &\quad+C_\nu\int_{T_e}^{s}\varpi(E_\kappa+\eps^4 D_\kappa)\dd T\\
 &\quad+C_\nu(\eps^6+\eps^8+\eps^6L^{-1/2}).
 \end{aligned}
\end{equation}

\emph{4. The supremum and the integral.}
Let $\omega$ be a common positive rate in the weighted strong
residual bounds of Proposition~\ref{reference:strong-time-bounds}.
By bottom Poincar\'e and the surface spectral gap choose
$\beta_1\le\min(\beta_r,\omega)$
so that $\beta Y_6\le c_d d^2/8$. Write
$S_s=\sup_{[T_e,s]}\varpi x^2$ and $I_s=\int_{T_e}^s\varpi d^2\dd T$.
Let $A_s$ denote the right side of \eqref{tracking:high-integral}
with $T_f$ replaced by $s$. It includes the bound
$C\eps^6$ for the weighted integral of $r_{5,\mathrm{com}}^2$
from \eqref{reference:strong-time-low}. Integrating
\eqref{s5:high-differential} with the two work bounds gives
\[
 c_E\varpi(s)x(s)^2+
 \left(\tfrac78 c_d-5\nu-C(x_0+\eps_0)\right)I_s
 \le A_s+\nu S_s .
\]
Choose $\nu<c_E/2$ with $5\nu\le c_d/8$, then reduce $x_0,\eps_0$
so that $C(x_0+\eps_0)\le c_d/4$. The integral retains at least $c_d/2$.
First drop it and take the supremum over all earlier endpoints.
Monotonicity of $A_s$ gives $S_s\le2A_s/c_E$. Substitution in the
same inequality gives $I_s\le(2/c_d)(1+2\nu/c_E)A_s$. Taking
$s=T_f$ proves \eqref{tracking:high-integral}.
\end{proof}

\begin{theorem}[Tracking estimates for strong solutions]
\label{tracking:existing}\label{joint2:theorem}
Fix the reference class of \eqref{s3:uniform-class},
$\Rr>0$, and the compatible local solution of
Proposition~\ref{s6:local-theorem}. Assume its natural initial velocity
satisfies the smallness condition of Theorem~\ref{entry:existing}.
There exist $\delta_0,\eps_0,\beta,C>0$, independent of the
additional compatible high initial norm, with the following property.
Let
\begin{align}\label{tracking:small-quantities}
 L&=L_*(1+|\log\eps|),\qquad T_e=\alpha L,\notag\\
 b_\eps(\delta)&=\delta^2+\eps^2(1+\delta L^2)+\eps^4L^3
       +\eps^{4/3}\{\delta+\eps^2(1+L)\}^{2/3},\notag\\
 B_\eps&=b_\eps+\eps^4,\qquad
 K_\eps=\delta^2/L+\eps^4(1+L+b_\eps).
\end{align}
If $0\le\delta\le\delta_0$, $0<\eps\le\eps_0$, and
$T_e<T_f$ belongs to its strong existence interval, then
\begin{align}\label{joint2:final-budgets}
 \sup_{T_e\le T\le T_f}e^{\beta(T-T_e)}E_\kappa(T)
       +\int_{T_e}^{T_f}e^{\beta(T-T_e)}D_\kappa(T)\,dT
          &\le C\alpha B_\eps,\\
 \sup_{T_e\le T\le T_f}e^{\beta(T-T_e)}x(T)^2
       +\int_{T_e}^{T_f}e^{\beta(T-T_e)}d(T)^2\,dT
          &\le CK_\eps.\notag
\end{align}
The actual height and Jacobian remain bounded below by a fixed
positive number. The reference is the same $(A,b)$ constructed from
$h_0$ in Section~\ref{s3:section}.
\end{theorem}
\begin{proof}
\emph{1. Entrance.}
Propositions~\ref{entry:low} and \ref{entry:high} give
\[
 E_\kappa(T_e)\le C\alpha b_\eps,
 \qquad x(T_e)^2\le C\{\delta^2/L+\eps^4(1+L)\}.
\]
\emph{2. Mixed energy.}
Take the maximal subinterval starting at $T_e$ on which
$E_\kappa<\alpha\rho_0^2$ and $x<x_0$, which gives the positive margin
of Definition~\ref{s5:horizontal-norm}. On it \eqref{s5:mixed-differential} gives
\[
 Y_\kappa'+c_D D_\kappa\le CQ^2Y_\kappa+Cr_{2,\kappa}^2.
\]
Set $I(T)=C\int_{T_e}^T Q(s)^2\dd s$. By
\eqref{tracking:reference-bounds}, $0\le I(T)\le C_*$
uniformly. Multiply by $e^{-I(T)}$. The gap \eqref{s5:gap} and energy comparison give
$D_\kappa\ge cY_\kappa$. Choose $\beta>0$ smaller than the resulting gap
and the reference exponential rate, with $\beta\le\beta_1$.  Multiplication by
$e^{\beta(T-T_e)}$ gives, by reducing $\beta$ if necessary,
\[
 \frac{\dd}{\dd T}\big(e^{\beta(T-T_e)-I(T)}Y_\kappa\big)
  +\tfrac{c_D}{2}e^{\beta(T-T_e)-I(T)}D_\kappa
 \le C e^{\beta(T-T_e)}r_{2,\kappa}^2 .
\]
Thus on every such interval $[T_e,s]$, \eqref{tracking:residual-bounds}
and the entrance bound give
\begin{equation}\label{tracking:mixed-integrated}
 \sup_{[T_e,s]} e^{\beta(T-T_e)}E_\kappa
 +\int_{T_e}^s e^{\beta(T-T_e)}D_\kappa\,dT
 \le C\{\alpha b_\eps+\eps^8\}\le C\alpha B_\eps.
\end{equation}
This single bounded integrating factor treats both early and late
reference coefficients.

\emph{3. Horizontal energy.}
By the spectral gap, $\int\varpi E_\kappa\le C\int\varpi D_\kappa$
with $\varpi=e^{\beta(T-T_e)}$. Insert \eqref{tracking:mixed-integrated} into
\eqref{tracking:high-integral} and use
\eqref{s3:high-horizontal-residual}.  The right side is bounded by
\[
 \begin{aligned}
 &C\big\{\underbrace{\delta^2/L+\eps^4(1+L)}_{\text{entrance}}
 +\underbrace{\alpha B_\eps}_{\text{mixed energy}}
 +\underbrace{\eps^8+\eps^4/L}_{\text{horizontal residual}}
 +\underbrace{\eps^6+\eps^8+\eps^6 L^{-1/2}}_{\text{pressure and forcing}}\big\}\\
 &\qquad\le C\{\delta^2/L+\eps^4(1+L+b_\eps)\}=CK_\eps .
 \end{aligned}
\]
For the last inequality use $\alpha=\Rr\eps^4$ and
$\eps^2 L\to0$. In particular the two quantities have the scales
\[
 B_\eps\asymp\delta^2+\eps^2,\qquad
 K_\eps\asymp\delta^2/L+\eps^4(1+L).
\]
Indeed $2\eps^2\delta L^2\le\delta^2+\eps^4L^4$,
$\eps^{4/3}\delta^{2/3}\le C(\delta^2+\eps^2)$ and
$\eps^2(1+L)^4$ stays bounded.

\emph{4. Improvement of the estimates.}
After the cross coefficient, the relative weights and $\kappa$ have
been fixed, take the radii $\rho_0,x_0$ and the entrance constant
$L_*$. Choose $\delta_0$ and then $\eps_0(\kappa)$ so that
$\Rr\eps_0/\kappa\le1$, $\alpha L\le1$ and
$CB_\eps<\rho_0^2/2$ and $CK_\eps<x_0^2/4$.
In particular the entrance inequalities start the argument, and
throughout the interval we have
\[
 \rho_\kappa^2=E_\kappa/\alpha\le CB_\eps<\rho_0^2/2,\qquad
 x^2\le CK_\eps<x_0^2/4.
\]
Moreover $h=b+\eta$ and
$J=\psi_Y+\partial_YE_\eps\eta$ preserve the reference positive
margin because $\|\eta\|_{H^2}\le Cx_0$.
By continuity, these estimates hold up to any terminal time $T_f$
in the strong solution interval.
This proves \eqref{joint2:final-budgets}. Continuation of the solution itself is proved in Section~\ref{s6:section}.
\end{proof}

\begin{corollary}[Translated low estimates and finite-window pressure]
\label{tracking:translated-low}
Under the hypotheses of Theorem~\ref{tracking:existing} the following
three assertions hold.

\emph{(i) Unit windows.} For fixed $\eps>0$ there are $C_\eps<\infty$ and $\beta'>0$
such that every unit interval in slow time
$[s,s+1]\subset[T_e,T_f]$ satisfies
\begin{align}\label{tracking:translated-bound}
 &\sup_{s\le T\le s+1}
   \{\|h-\bar h\|_{H^7}^2+\|U\|_{H_X^6}^2+\|U_T\|_H^2\}
       +\int_s^{s+1}(\|U\|_{V_X^6}^2+\|U_T\|_V^2)\,dT
 \notag\\
 &\qquad\le C_\eps e^{-\beta'(s-T_e)}.
\end{align}
The acceleration bounds on these windows have explicit scales with
$C$ independent of $\eps$:
\begin{equation}\label{s5:acceleration-window}
 \begin{aligned}
 \|\partial_\tau W(T)\|_H
 &\le C\frac{\Rr\eps^2}{\kappa}\sqrt{B_\eps}\,e^{-\beta(T-T_e)/2},\\
 \int_s^{s+1}\|W_T\|_V^2\dd T
 &\le C\frac{\Rr}{\kappa^2}B_\eps e^{-\beta(s-T_e)} .
 \end{aligned}
\end{equation}
\emph{(ii) Pressure.} On each finite window contained in $[T_e,T_f]$,
$\nabla_\eps(p-p_A)\in L^1(H_X^5)$ with a bound independent of the
additional compatible high initial norm. Recovering the actual pressure
gradient also requires adding $\nabla_\eps p_A$.

\emph{(iii) Passage to the limit.} For fixed $\eps>0$, the current-surface
quadratic energies
are lower semicontinuous under weak convergence of their differentiated
fields, strong $H^6$ convergence of the surfaces, and strong $H^9$ convergence of their anchors within the bounded positive class.
We use this conclusion for the approximations in
Theorem~\ref{realization:natural}.
\end{corollary}
\begin{proof}
\emph{(i)} For the velocity and surface use $U=A+W$, $h=b+\eta$ and the
exponential reference estimates. For acceleration the exact conversion is
\[
 \begin{aligned}
 U_T&=A_T+c_\kappa^{-1}\Lambda_\kappa W,\\
 \sup_{[s,s+1]}\|W_T\|_H^2
 &\le \frac{C}{\alpha c_\kappa^2}\sup_{[s,s+1]}E_\kappa
 \le \frac{C B_\eps}{\kappa^2\eps^4}e^{-\beta(s-T_e)},\\
 \int_s^{s+1}\|W_T\|_V^2\dd T
 &\le C c_\kappa^{-2}\int_s^{s+1}D_\kappa\dd T
 \le \frac{C\Rr B_\eps}{\kappa^2}e^{-\beta(s-T_e)}.
 \end{aligned}
\]
Here we used both parts of the mixed estimate in
\eqref{joint2:final-budgets}. In particular $\alpha W_T=\partial_\tau W$
has $H$ norm bounded by
$C(\Rr\eps^2/\kappa)\sqrt{B_\eps}\,e^{-\beta(T-T_e)/2}$.
The integrated form bound for $W_T$ costs no negative power of $\eps$.
The reference derivatives have the same positive-time decay at
fixed $\eps$, giving \eqref{tracking:translated-bound}.

\emph{(ii)} For pressure, take $X_{\rm wall},G_5,Q_6,L_0$ from \eqref{tracking:wall-quantities}
and $\mathcal R_{5,\mathrm{err}}$ from \eqref{tracking:nonwall-definition}.
Estimates \eqref{tracking:unit-estimate},
\eqref{tracking:wall-joined} and \eqref{tracking:long-wall-graph} give $X_{\rm wall}\in L^2$ after the first
half unit of fast time, and $\sqrt t X_{\rm wall}\in L^2$ on that initial
half unit. H\"older as in Step 5 of
Lemma~\ref{tracking:pressure-work} gives $G_5\in L^1$
there. On every remaining finite interval Cauchy--Schwarz
and \eqref{tracking:wall-pointwise} apply. The actual norms
$\mathcal R_{5,\mathrm{err}},Q_6,L_0$ have the bounds just proved.

\emph{(iii)} The forms $M_h,K_h,a_h$ and the map
$f\mapsto l_{h,f}$ vary continuously in their low coefficients
on the uniformly positive class. For the response this follows by
subtracting the two variational equations and using coercivity.
For the mass-valued extension use the dual calculation
\eqref{s2:mass-lift-parent}--\eqref{s2:mass-lift-estimates}.
Indeed, subtract the two dual equations, test the difference, then apply a scaled horizontal derivative and test again. Coercivity and convergence of the coefficients and their first derivatives give convergence in operator norm from $H^1$ to $H$ for the mass-valued response. The whole expression in \eqref{tracking:cross-energy} is a uniformly
positive continuous quadratic form on $H\times\{f\in H^1:\langle f\rangle=0\}$ for the fixed
small $\theta$. Completing the square, or using its associated
positive square root, proves weak lower semicontinuity. Strong
convergence of the coefficients changes its value by a term tending
to zero uniformly on bounded sets. Applying this to the finite
sums defining $Y_\kappa,Y_6$ proves the assertion.
\end{proof}

\newpage
\subsection{Comparison with the original thin-film profile}

The estimate for the leading film follows by the triangle inequality
from Theorem~\ref{tracking:existing} and the comparison of the two
references in Lemma~\ref{s3:film-comparison-reference}.

\begin{corollary}[Tracking of the thin-film profile]
\label{fg2:film-tracking}
For every $T\in[T_e,T_f]$, the strong solution of
Theorem~\ref{tracking:existing} satisfies
\begin{align}
 \|h(T)-H(T)\|_{H^3}
   &\le C\varepsilon^2 e^{-\lambda(T-T_e)}
                                    (1+\sqrt{B_\varepsilon}),
                                      \label{fg2:film-height-low}\\
 \|h(T)-H(T)\|_{H^7}
   &\le Ce^{-\lambda(T-T_e)}
                                  (\sqrt{K_\varepsilon}+\varepsilon^2),
                                      \label{fg2:film-height-high}\\
 \|u^{\rm phys}\circ F_\phi-u_0^{\rm film}\circ F_\phi\|_{L_Y^2H_X^2}
   &\le C\frac\alpha\varepsilon e^{-\lambda(T-T_e)}
                                  (\sqrt{B_\varepsilon}+\varepsilon^2).
                                      \label{fg2:film-velocity}
\end{align}
Here $\lambda>0$ is uniform in the stated natural-data class,
$\Rr>0$ is fixed, and $u_0^{\rm film}$ denotes the
leading profile transported to the actual domain by the same
Piola map as the actual velocity, defined explicitly below.
The quantities $b_\varepsilon,B_\varepsilon,K_\varepsilon$ are those in \eqref{tracking:small-quantities}, including the initial velocity impulse.
\end{corollary}
\begin{proof}
The decompositions are
\[
 h-H=\eta+\eps^2\chi,\qquad U-A^{(0)}=W+(A-A^{(0)}).
\]
By \eqref{joint2:final-budgets},
\begin{equation}\label{fg2:tracking-seeds}
 \begin{aligned}
 \|\eta\|_{H^3}+\sqrt\alpha\|W\|_{H_X^2}
 &\le C\sqrt{E_\kappa}\le C\sqrt{\alpha B_\eps}\,e^{-\beta(T-T_e)/2},\\
 \|\eta\|_{H^7}&\le x\le C\sqrt{K_\eps}\,e^{-\beta(T-T_e)/2}.
 \end{aligned}
\end{equation}
Since $T\ge T_e\ge\alpha$, \eqref{s3:leading-profile-error} gives
\[
 \eps^2\|\chi\|_{H^7}+\|A-A^{(0)}\|_{H_X^2}
 \le C\eps^2 e^{-\omega_1 T}.
\]
Taking $\lambda=\min(\beta/2,\omega_1)$ and using
$\sqrt\alpha=\sqrt{\Rr}\eps^2$, we obtain
\begin{align*}
 \|h-H\|_{H^3}&\le\|\eta\|_{H^3}+\eps^2\|\chi\|_{H^3}
 \le C\eps^2(1+\sqrt{B_\eps})e^{-\lambda(T-T_e)},\\
 \|h-H\|_{H^7}&\le\|\eta\|_{H^7}+\eps^2\|\chi\|_{H^7}
 \le C(\sqrt{K_\eps}+\eps^2)e^{-\lambda(T-T_e)} .
\end{align*}
\newpage
The flux $A^{(0)}$ in \eqref{s3:leading-reference} is transported
to the actual domain using the chart $F_\phi$. By
\eqref{s2:physical-velocity} the comparison is between
\begin{equation}\label{fg2:leading-transport}
 \begin{aligned}
 u^{\rm phys}\circ F_\phi&=(\alpha/\eps)R_\phi z_U,
 &u_0^{\rm film}\circ F_\phi&=(\alpha/\eps)R_\phi z_{A^{(0)}},\\
 R_\phi&=\begin{pmatrix}J^{-1}&0\\G/J&1\end{pmatrix},
 &(J,G)&=(\phi_Y,\eps\phi_X).
 \end{aligned}
\end{equation}
Finally, the extension formulas, $h\in H^7$, $h_0\in H^9$,
and the positive lower bound for $J$ give
\[
 \sum_{j=0}^2\|\partial_X^jR_\phi\|_{L^\infty(\cS)}\le C.
\]
For a scaled vector $\zeta$, Leibniz's rule in $X$ gives
\begin{align*}
 \|R_\phi\zeta\|_{L_Y^2H_X^2}
 &\le C\sum_{j=0}^2\sum_{a=0}^j\binom ja
       \|\partial_X^aR_\phi\|_\infty\|\partial_X^{j-a}\zeta\|_{L^2(\cS)}\\
 &\le C\|\zeta\|_{L_Y^2H_X^2}.
\end{align*}
Taking $\zeta=z_W+z_A-z_{A^{(0)}}$ gives
\begin{align*}
 &\|u^{\rm phys}\circ F_\phi-u_0^{\rm film}\circ F_\phi\|_{L_Y^2H_X^2}\\
 &\quad=\frac\alpha\eps\|R_\phi(z_W+z_A-z_{A^{(0)}})\|_{L_Y^2H_X^2}\\
 &\quad\le C\frac\alpha\eps(\|W\|_{H_X^2}+\|A-A^{(0)}\|_{H_X^2})
 \le C\frac\alpha\eps(\sqrt{B_\eps}+\eps^2)e^{-\lambda(T-T_e)} .
\end{align*}
This proves \eqref{fg2:film-velocity}.
\end{proof}

\begin{remark}
The scales in Theorem~\ref{tracking:existing} yield
$\sqrt{B_\eps}\asymp\delta+\eps$ and
$\sqrt{K_\eps}\asymp\delta/\sqrt L+\eps^2\sqrt{1+L}$.
In particular, even for fixed sufficiently small $\delta$,
\[
 \sup_{T_e\le T\le T_f} e^{\lambda(T-T_e)}\|h-H\|_{H^7}
 \le C(\delta/\sqrt L+\eps^2\sqrt{1+L})\longrightarrow0
 \quad\text{as }\eps\to0 .
\]
\end{remark}

\clearpage\section{Global Realization and A Posteriori Regularity}\label{s6:section}
Sections~\ref{s4:section} and \ref{s5:section} control six horizontal
derivatives and the four terms of the mixed energy \eqref{s5:energy}
as long as a strong solution exists. The equations at order eight
also require bounds on vertical and time derivatives of the lower
orders. Near a possible finite maximal time, a bound on a terminal
interval suffices for Gronwall's inequality and continuation. Its
size may depend on the maximal time. Once global existence is proved,
we use decay of the lower norms on translated intervals to obtain
a homogeneous Lyapunov inequality for the same energy. Finally we
approximate natural data by compatible data and pass to the limit.

In the recovery and high-order estimates we fix an admissible
$\eps>0$ and take $r=8$, $q=4$. Constants in these estimates may
depend on $\eps$. The entrance and tracking estimates retain their
earlier uniformity with the fixed $\kappa$ of Section~\ref{s5:section}.

\subsection{Coordinates and the exact mechanical energy}\label{s6:coordinates}

\begin{definition}[Height coordinates and flux]\label{s6:height-coordinates}
For the spatial estimates in both strip variables use the height map
\begin{equation}\label{s6:height-map}
 \Psi_h(X,Y)=(X/\eps,Yh(X,T)),\qquad
 \mathsf R_h=\begin{pmatrix}h^{-1}&0\\ \eps Y(\partial_X h)/h&1\end{pmatrix},\qquad
 \mathsf P_h=\mathsf R_h^{-1}.
\end{equation}
Let $w=(\eps/\alpha)u^{\rm phys}\circ\Psi_h$ be the normalized
Cartesian velocity and $p$ the corresponding pressure in this
chart. The flux $\mathcal U=(\mathcal P,\mathcal Q)$ satisfies
\begin{equation}\label{s6:raw-flux}
 \begin{gathered}
 z_{\mathcal U}=(\mathcal P,\eps\mathcal Q)
      =\mathsf P_hw=(h w^1,w^2-\eps Y(\partial_X h)w^1),
 \qquad w=\mathsf R_hz_{\mathcal U},\\
 \partial_X\mathcal P+\partial_Y\mathcal Q=0,\qquad
 \mathcal U|_0=0,\qquad \partial_T h=\mathcal Q|_1=B\mathcal U.
 \end{gathered}
\end{equation}
Here $B$ is the fixed-strip trace in \eqref{s2:flux}. The flux $U$
and the difference $W=U-A$ remain in the anchored chart $F_\phi$,
where $w^{\rm anc}=R_\phi z_U$ and $p^{\rm anc}$ denote the
normalized Cartesian velocity and pressure. All strip time derivatives
are taken at fixed $(X,Y)$ in the chart of the field being differentiated.
\end{definition}

\begin{lemma}[Comparison of the two coordinate maps]\label{s6:coordinate-comparison}
At $T=0$ one has $\Psi_{h_0}=F_{Yh_0}$, exactly the original initial chart. At a positive time, both charts map onto the same physical graph. If $\Theta=F_\phi^{-1}\circ\Psi_h$, then $\Theta(X,Y)=(X,\vartheta(X,Y))$, where $\phi(X,\vartheta)=Yh(X)$. Differentiating this identity gives
\[
 \partial_Y\vartheta=\frac{h}{J(X,\vartheta)},\qquad
 \partial_X\vartheta=\frac{Y\partial_X h-(\partial_X\phi)(X,\vartheta)}{J(X,\vartheta)}.
\]
On an allowed geometric class with $h,h_0$ bounded in $H^7$ and
$h,J$ bounded away from zero, composition in either direction is
bounded on full $H^6(\cS)$. The same holds for the spatial Piola
changes between the charts. The subscript $\mathrm{geom}$ on
constants denotes these $H^7$ bounds and the positive lower bounds
on $h,J$. In coordinate formulas $G=\eps\partial_X\phi$ retains
its original meaning.
\end{lemma}
\begin{proof}
Implicit differentiation gives the two identities above. If
$f=w^{\rm anc}$, then $w=f\circ\Theta$ and
\begin{equation}\label{s6:chain}
 \begin{aligned}
 \partial_X w&=(\partial_X f)\circ\Theta
            +(\partial_X\vartheta)((\partial_Y f)\circ\Theta),\\
 \partial_X^2 w&=(\partial_X^2 f)\circ\Theta
        +2(\partial_X\vartheta)((\partial_X\partial_Y f)\circ\Theta)\\
 &\quad+(\partial_X\vartheta)^2((\partial_Y^2 f)\circ\Theta)
        +(\partial_X^2\vartheta)((\partial_Y f)\circ\Theta).
 \end{aligned}
\end{equation}
Thus even the first two horizontal derivatives involve vertical
derivatives in the anchored chart. The inverse is
$\Theta^{-1}(X,Y)=(X,\phi(X,Y)/h(X))$. Since
$\phi=Yh_0+E_\eps(h-h_0)$, the extension and product bounds give
$\|\phi\|_{H^7}+\|\Theta^{-1}\|_{H^7}\le C_{\mathrm{geom}}$. Both Jacobians are
bounded above and below. To bound $\Theta$, differentiate
$\phi(X,\vartheta)=Yh$ successively, isolating
$(J\circ\Theta)\partial^\gamma\vartheta$. Through order five all
factors are bounded by Sobolev embedding. At orders six and seven
at most one factor has more than five derivatives. Put it in $L^2$,
using change of variables for derivatives of $\phi$ and the
preceding step for derivatives of $\vartheta$. This bounds
$\|\Theta\|_{H^7}$ by $C_{\mathrm{geom}}$.

At order six the extreme terms are
$(\nabla^6 f\circ\Theta)(\nabla\Theta)^6$ and
$(\nabla f\circ\Theta)\nabla^6\Theta$. In every intermediate
partition each map factor has order at most five. Consequently
\begin{equation}\label{s6:composition-six}
 \begin{aligned}
 \|f\circ\Theta\|_{H^6}
 &\le C_{\mathrm{geom}}\sum_{d=0}^6\|\nabla^df\|_2+
       C_{\mathrm{geom}}\|\nabla f\|_\infty\|\Theta\|_{H^6}\\
 &\le C_{\mathrm{geom}}\|f\|_{H^6}.
 \end{aligned}
\end{equation}
The inverse calculation is identical with the two maps exchanged.
Finally $z_{\mathcal U}=\mathsf P_h(R_\phi\circ\Theta)
(z_U\circ\Theta)$ and the matrix and its inverse are bounded in
$H^6$. The algebra estimate proves the flux comparison.
\end{proof}

In the anchored chart $D_2=J^{-1}\partial_Y$. In height coordinates
the physical derivatives and strain are
\[
 \mathcal D_1=\eps\partial_X-\eps Y\frac{\partial_X h}{h}\partial_Y,
 \qquad \mathcal D_2=h^{-1}\partial_Y,
 \qquad (\mathbb D_hw)_{ij}=\mathcal D_iw^j+\mathcal D_jw^i.
\]
The mass and viscosity forms in these coordinates are
\begin{equation}\label{s6:raw-forms}
 M_h^\sharp(\mathcal U,\Phi)=\int_\cS h\,w\cdot\mathsf R_hz_\Phi,
 \qquad
 a_h^\sharp(\mathcal U,\Phi)=\frac12\int_\cS h\,
               \mathbb D_hw:\mathbb D_h(\mathsf R_hz_\Phi).
\end{equation}
The transport formula \eqref{s2:transport} now uses the map rate $YB\mathcal U$ in place of $E_\eps B\mathcal U$. In particular its relative vertical flux is $\mathcal Q-YB\mathcal U$, which vanishes at both boundaries.

\begin{lemma}[Mechanical energy in height coordinates]\label{s6:mechanical}
Define
\begin{equation}\label{s6:physical-energy}
 \mathscr E_0(T)=\frac\alpha2\int_\cS h|w|^2
   +\int_\TT\frac{\sqrt{1+\eps^2(\partial_X h)^2}-1}{\eps^2}.
\end{equation}
Along a classical interval, and in integrated form for the strong solution class \eqref{s6:local-class},
\begin{equation}\label{s6:physical-identity}
 \mathscr E_0'(T)+\frac12\int_\cS h|\mathbb D_hw|^2=0.
\end{equation}
\end{lemma}
\begin{proof}
Testing the slow momentum equation by $\mathcal U$ gives
\begin{equation}\label{s6:mechanical-parent}
 \underbrace{\alpha M_h^\sharp(\partial_T\mathcal U,\mathcal U)}_{\mathrm I}
 +\underbrace{\alpha\mathcal N_h^\sharp(\mathcal U,\mathcal U;\mathcal U)}_{\mathrm {II}}
 +a_h^\sharp(\mathcal U,\mathcal U)
 +\underbrace{\int_\TT f_\eps(\partial_X h)\partial_X(B\mathcal U)}_{\mathrm {III}}=0.
\end{equation}
The no-slip bottom and the complete capillary traction are already included in this equation. In the transport term,
\[
 \partial_X\mathcal P+\partial_Y(\mathcal Q-YB\mathcal U)=-\partial_T h.
\]
Integration of its two derivative terms therefore gives
$\frac12\int \partial_T h|w|^2$. The reconstruction term is
$\int h(\partial_T\mathsf R_h)z_{\mathcal U}\cdot w$. Their sum is precisely $\frac12(\partial_T^\circ M_h^\sharp)(\mathcal U,\mathcal U)$. Here $\partial_T^\circ$ acts only on the coefficients of the form,
holding both flux arguments fixed. Consequently
\[
 \mathrm I+\mathrm {II}
 =\frac\alpha2\frac{\dd}{\dd T}M_h^\sharp(\mathcal U,\mathcal U)
 =\frac\alpha2\frac{\dd}{\dd T}\int_\cS h|w|^2.
\]
The capillary work satisfies
\[
 -\ell_h(\mathcal U)
 =\int_\TT f_\eps(\partial_X h)\partial_X\partial_T h
 =\frac{\dd}{\dd T}\int_\TT
       \frac{\sqrt{1+\eps^2(\partial_X h)^2}-1}{\eps^2}.
\]
Combining \eqref{s6:mechanical-parent} with the displayed identity for $\mathrm I+\mathrm {II}$ and the capillary identity for $\mathrm {III}$ proves
\eqref{s6:physical-identity}. The relative normal flux vanishes at both boundaries. The viscous term controls velocity derivatives. The high-order calculation below recovers surface dissipation from the complete traction.
\end{proof}

\subsection{Compatible initial data and the high-order norm}\label{s6:high-data}

\begin{definition}[Compatible initial data]\label{s6:compatible-data}
At $r=8=2q$ we require the following spatial regularity in Cartesian components.
\begin{equation}\label{s6:additional-data}
 h_0\in H^{r+1}(\TT),\qquad
 w_0=\mathsf R_{h_0}z_{v_0}/\sqrt\alpha\in H^r(\cS)^2.
\end{equation}
The original smallness condition on $v_0$ in $H_X^6\cap V$ remains unchanged. No smallness is imposed on the $H^r$ norm in \eqref{s6:additional-data}.

The compatibility conditions and the spaces of the actual initial jets are those of Definition~\ref{local:compatibility} and \eqref{local:jet-spaces}.
\end{definition}

In the momentum equation one time derivative has the order of two
spatial derivatives through the viscous operator. We therefore use
$j+2\ell\le r=8$. The terms with $\ell=0$ require the Cartesian
correction that cancels the highest derivative of the coordinates.
For $\ell\ge1$ we instead differentiate the Piola flux in the fixed
solenoidal space.

\begin{definition}[Corrected spatial derivatives and Piola time derivatives]\label{s6:differentiated-fields}
For the purely spatial tests put
\begin{equation}\label{s6:good-unknown}
 Q_0=w,\qquad Q_j=\partial_X^jw-Y(\partial_X^jh)\mathcal D_2w,
                   \qquad 1\le j\le r.
\end{equation}
For time derivatives of order at least one use the divergence-free strip fields
$\partial_X^j\partial_T^\ell\mathcal U$ with
$1\le\ell\le q$, $0\le j\le r-2\ell$.
\end{definition}
All these tests have zero bottom trace at the form level.
To compute the divergence of $Q_j$, put
\[
 L_a(v)=\eps Y(\partial_X^{a+1} h)\partial_Y v^1
                  -\eps(\partial_X^a h)\partial_X v^1.
\]
Differentiate
$h\operatorname{div}_h w=\eps h\partial_X w^1
-\eps Y(\partial_X h)\partial_Y w^1+\partial_Y w^2=0$.
For the correction use
$[\mathcal D_i,\mathcal D_2]=0$ and $\operatorname{div}_h w=0$.
This gives separately
\begin{equation}\label{s6:three-divergences}
 \begin{aligned}
 h\operatorname{div}_h(\partial_X^jw)
   &=\sum_{a=1}^j\binom ja L_a(\partial_X^{j-a}w),\\
 h\operatorname{div}_h\bigl(Y(\partial_X^jh)\mathcal D_2w\bigr)
   &=h\sum_i\mathcal D_i(Y\partial_X^jh)\mathcal D_2w^i=L_j(w),\\
 h\operatorname{div}_h Q_j
   &=\sum_{a=1}^{j-1}\binom ja L_a(\partial_X^{j-a}w).
 \end{aligned}
\end{equation}
The correction cancels exactly the summand $a=j$, which contains
$\partial_X^{j+1}h$. The last sum is empty for $j=1$ and generally
nonzero for $j>1$, leaving a pressure term in the spatial test.

\begin{definition}[Full norm at the propagated order]\label{s6:full-norm-definition}
The full norm sought at this order is
\begin{align}\label{s6:full-norm}
 \mathcal H_r^2={}&\alpha\norm w_{H^r}^2+\norm{h-\bar h}_{H^{r+1}}^2\notag\\
 &+\sum_{\ell=1}^{q}
   \left\{\alpha\norm{\partial_T^\ell\mathcal U}_{H^{r-2\ell}}^2
          +\norm{\partial_T^\ell h}_{H^{r-2\ell+1}}^2\right\}.
\end{align}
The actual equations and the compatible initial data determine the time derivatives in this norm.
\end{definition}

\begin{definition}[Tangential energy and dissipation]\label{a6:norms}
For the height-chart fields in \eqref{s6:raw-flux} define
\begin{equation}\label{a6:concrete-energy}
 \begin{aligned}
 E_r^\circ={}&\sum_{j=0}^r\left(\alpha\|Q_j\|_2^2
                   +\|\partial_X^j(h-\bar h)\|_{H^1}^2\right)\\
 &+\sum_{\ell=1}^q\sum_{j=0}^{r-2\ell}
    \left(\alpha\|\partial_X^j\partial_T^\ell\mathcal U\|_H^2
             +\|\partial_X^j\partial_T^\ell h\|_{H^1}^2\right),\\
 D_r^\circ={}&\sum_{j=0}^r\|Q_j\|_{H^1}^2
   +\sum_{\ell=1}^q\sum_{j=0}^{r-2\ell}
               \|\partial_X^j\partial_T^\ell\mathcal U\|_V^2 .
 \end{aligned}
\end{equation}
The surface fields measured in \eqref{a6:concrete-energy} have zero
mean by volume conservation and periodicity. At fixed $\eps$ the $H^1$
norm and the corresponding scaled form norm are equivalent.

The full quantity used during recovery is
\begin{align}\label{a6:full-dissipation}
 D_r^{\rm full}={}&\|w\|_{H^{r+1}}^2+\|h-\bar h\|_{H^{r+3/2}}^2
 +\sum_{\ell=1}^q\|\partial_T^\ell\mathcal U\|_{H^{r-2\ell+1}}^2\notag\\
 &+\sum_{\ell=0}^{q-1}\|\partial_T^\ell p\|_{H^{r-2\ell}}^2
 +\sum_{\ell=1}^q\|\partial_T^\ell h\|_{H^{r-2\ell+5/2}}^2.
\end{align}
The tests give the viscous norms $D_r^\circ$ directly. The complete
spatial norms, pressure and surface terms in $D_r^{\rm full}$ must
be recovered from the equations. At time order zero the full velocity
here is Cartesian. There is no $L^2H^{r+1}$ requirement on the
undifferentiated Piola flux.
\end{definition}

The following table records the orders in \eqref{s6:local-class} on a
finite strong existence interval. These are regularity requirements
for the solution. Bounds at these orders may depend on the additional
high initial norms. The column $j$ gives the horizontal test orders.
\begin{center}
\textit{Orders of the strong time traces and the integrated surface estimates}

\begin{tabular}{@{}cccccc@{}}
\toprule
 & & \multicolumn{3}{c}{Continuous time traces} & $L^2$ in time\\
\cmidrule(lr){3-5}
$\ell$ & $j$ & $\partial_T^\ell\mathcal U$ & $\partial_T^\ell p$
       & $\partial_T^\ell h$ & $\partial_T^\ell(h-\bar h)$\\
\midrule
$0$ & $0$--$8$ & $H^8$ & $H^7$ & $H^9$ & $H^{19/2}$\\
$1$ & $0$--$6$ & $H^6$ & $H^5$ & $H^{15/2}$ & $H^{17/2}$\\
$2$ & $0$--$4$ & $H^4$ & $H^3$ & $H^{11/2}$ & $H^{13/2}$\\
$3$ & $0$--$2$ & $H^2$ & $H^1$ & $H^{7/2}$ & $H^{9/2}$\\
$4$ & $0$ & $L^2$ & --- & $H^{3/2}$ & $H^{5/2}$\\
$5$ & kinematics only & --- & --- & $H^{-1/2}$ & $H^{1/2}$\\
\bottomrule
\end{tabular}
\end{center}
For $1\le\ell\le4$ the surface norm in \eqref{s6:full-norm}
measures only $H^{r-2\ell+1}$. The identity
$\partial_T^\ell h=B(\partial_T^{\ell-1}\mathcal U)$ gives the
extra half derivative since the preceding flux is continuous in
$H^{r-2\ell+2}$ and its trace belongs to $H^{r-2\ell+3/2}$.
At $\ell=5$ we use the weak normal trace of
$\partial_T^4\mathcal U\in C H$ and its form trace in $L^2H^{1/2}$.

\subsection{Positive-time recovery of the full lower hierarchy}

We alternate time-weighted acceleration estimates with full-traction
Stokes estimates and kinematics. This recovers coefficients for the
high-order equations at a positive distance from the initial time,
without smallness of the lower norms or estimates on the additional
initial derivatives. The surface geometry is already controlled.
The issue is to obtain each time derivative of the curvature before
it is needed as a boundary datum.

\begin{definition}[Lower-order norms in height coordinates]\label{s6:low-hierarchy}
In the height chart take time derivatives at fixed $(X,Y)$ and set
\begin{equation}\label{pc:K6}
 \begin{aligned}
 K_6^{\rm low}={}&1+\|h-\bar h\|_{H^7}\\
 &+\|w\|_{H^6}+\|\partial_T w\|_{H^4}
        +\|\partial_T^2w\|_{H^2}+\|\partial_T^3w\|_2\\
 &+\|\partial_T h\|_{H^5}+\|\partial_T^2 h\|_{H^3}
        +\|\partial_T^3 h\|_{H^1}\\
 &+\|p\|_{H^5}+\|\partial_Tp\|_{H^3}+\|\partial_T^2p\|_{H^1}.
 \end{aligned}
\end{equation}
The Piola products in \eqref{s6:piola-time-products} give the corresponding
flux bounds. The quantity $K_6^{\rm low}-1$ vanishes at flat rest.
Its velocity orders stop at $H^6$ and the equations determine its
pressure terms.
\end{definition}

Although both calculations use the same reference strip,
\eqref{s6:chain} shows why the anchored horizontal norms cannot
be transferred directly. Both the Cartesian pullback and its Piola
flux change. We first recover full spatial derivatives there and
then apply Lemma~\ref{s6:coordinate-comparison}. In time the extra
term $(\partial_T\vartheta)((\partial_Y f)\circ\Theta)$ would enter even at first order.
We recover the time and pressure derivatives directly from the
height-chart equations.

\begin{proposition}[Full lower control using only past times]\label{bpt:target}
Let an existing strong solution have allowed positive geometry on
$I=[a,a+4\Delta]$, $\Delta>0$, and suppose
\begin{equation}\label{bpt:input}
 \sup_I\bigl(\|h-\bar h\|_{H^7}+\|U\|_{H_X^6}
       +\|\partial_T U\|_H\bigr)^2
 +\int_I\bigl(\|U\|_{V_X^6}^2+\|\partial_T U\|_V^2\bigr)\,\dd T\le M^2.
\end{equation}
Here $U$ is the anchored flux and $\Delta$ is measured in slow time
$T$. No smallness of $M$ is required. On $[a+2\Delta,a+4\Delta]$,
\begin{equation}\label{s6:bounded-low-output}
 K_6^{\rm low}-1\le P_{\eps,\Delta,\mathrm{geom}}(M),\qquad P(0)=0,
\end{equation}
where $P$ is finite, continuous and nondecreasing. It is independent of
the additional initial $H^8$ velocity norm. The same bound applies
on $[a+2\Delta,T_f]$ when the input interval is truncated to $[a,T_f]$,
$a+2\Delta\le T_f\le a+4\Delta$. For right-open input the estimate holds
at existing times $T<T_f$, without assuming a trace or extension at $T_f$.
\end{proposition}
\begin{proof}
The detailed estimates are in
Appendix~\ref{a6:bounded-smoothing}--\ref{s6:pressure-before}.
Work on $[a,T_f]$ with $a+2\Delta\le T_f\le a+4\Delta$.
We first differentiate $U,w^{\rm anc},p^{\rm anc}$ at fixed anchored
strip coordinates. By kinematics $\partial_T^{j+1}h=B\partial_T^jU$.
With $K_h$ from \eqref{s2:surface-form} put
\[
 \begin{aligned}
 e_j^2&=\alpha M_h(\partial_T^jU,\partial_T^jU)
               +K_h(\partial_T^j h,\partial_T^j h),\\
 d_j^2&=\|\partial_T^jU\|_V^2+\|\partial_T^j h\|_{H^{3/2}}^2 .
 \end{aligned}
\]
We write $P(M)$ for successive continuous nondecreasing bounds
vanishing at zero. The Stokes estimates
\eqref{bpt:base} and \eqref{bpt:shape-two} give
\[
 \begin{aligned}
 \|U\|_{H^2}+\|w^{\rm anc}\|_{H^2}
 +\|p^{\rm anc}\|_{H^1}+\|\partial_T h\|_{H^{11/2}}
 &\le P(M),\\
 \|\partial_T U\|_{H^2}+\|\partial_T w^{\rm anc}\|_{H^2}
 +\|\partial_T p^{\rm anc}\|_{H^1}+\|\partial_T^2 h\|_{H^{3/2}}
 &\le C_M e_2+P(M).
 \end{aligned}
\]
We use the second line for the highest shape variation, for example
$\|a_h'[\partial_T^2h](U,\cdot)\|_{V^*}
 \le C\|U\|_{H^2}\|\partial_T^2h\|_{H^{3/2}}$.
For the other factors we keep the known $L^2V$ bound on
$\partial_T U$. Thus \eqref{bpt:F2} is linear in $e_2$ with an $L^2$
coefficient.

For $j=2,3$ the source $F_j$ of \eqref{pt:row} satisfies
$\|F_j\|_{V^*}\le A_j e_j+\rho_j$ with $A_j,\rho_j\in L^2$
on the corresponding interval. The auxiliary energy
$Y_j\asymp e_j^2$ is defined just before \eqref{pt:cross-parent},
which differentiates its cross term. By \eqref{pt:energy},
\[
 Y_j'+c d_j^2\le C(1+A_j^2)e_j^2+C\rho_j^2 .
\]
Let $\sigma=T-a_j$ where $a_2=a$, $a_3=a+\Delta/2$.
Multiplication by $\sigma^2$ eliminates the high initial value.
To bound the derivative of the weight, test the preceding equation
with $\sigma\partial_T^jU$. On $[a_j,T_f]$ this gives
\eqref{pt:cutoff-bound},
\[
 \begin{aligned}
 \int_{a_j}^{T_f}\sigma e_j^2\,\dd T
 &\le \mu\int_{a_j}^{T_f}\sigma^2 d_j^2\,\dd T\\
 &\quad+C_{\mu,\mathrm{geom},\eps,4\Delta,M}
   \bigl(\|\partial_T^{j-1}U\|_{L^2V}^2
    +\|F_{j-1}\|_{L^2V^*}^2
    +\|\partial_T^{j-1}h\|_{L^\infty H^{3/2}}^2\bigr).
 \end{aligned}
\]
The coefficient derivatives of $a_h$ and $K_h$ in
\eqref{pt:cutoff-parent} use
$\|\partial_T h\|_{L^\infty H^{11/2}}
 \le C_\eps\|U\|_{L^\infty H_X^6}\le C_\eps M$
by the normal trace estimate following \eqref{bpt:base}.
Thus the constant is locally uniform for bounded $M$.
Kinematics bounds the positive surface term in that test by
\[
 \sigma\|\partial_T^j h\|_{H^1}^2
 \le C\sigma\|\partial_T^{j-1}U\|_V\|\partial_T^j h\|_{H^{3/2}} .
\]
Take $\mu$ small and use integral Gronwall. For $j=2$ this yields
\eqref{bpt:stage-two}, $\sup e_2+\|d_2\|_{L^2}\le P(M)$
from $a+\Delta/2$ onwards.

The undifferentiated Stokes equation now gives
$w^{\rm anc}\in H^4,p^{\rm anc}\in H^3$ uniformly. At the first
time derivative \eqref{s6:pointwise-stokes} gives
\[
 \|\partial_T U\|_{H^3}+\|\partial_T w^{\rm anc}\|_{H^3}
 +\|\partial_T p^{\rm anc}\|_{H^2}
 \le C_M\|\partial_T^2 U\|_V+P(M).
\]
Squaring and integrating gives
$\partial_T^2 h=B\partial_T U\in L^2H^{5/2}$
by \eqref{bpt:curvature-L2}. The second differentiated traction
$t_2$ in \eqref{bpt:stokes}--\eqref{bpt:stokes-body} contains two
horizontal derivatives of $\partial_T^2 h$. Hence its curvature
term belongs to $L^2H^{1/2}$ before the third time estimate.
Applying \eqref{bpt:shape-three} gives
\[
 \begin{aligned}
 &\|\partial_T^2 U\|_{H^2}+\|\partial_T^2 w^{\rm anc}\|_{H^2}
 +\|\partial_T^2 p^{\rm anc}\|_{H^1}+\|\partial_T^3 h\|_{H^{3/2}}\\
 &\qquad\le C_Me_3+C_M\|\partial_T^2 h\|_{H^{5/2}}+P(M).
 \end{aligned}
\]
The last two terms are square integrable independently of $e_3$.
Apply the cutoff at $a_3$ to obtain
$\sup(\|\partial_T^3 U\|_H+\|\partial_T^3 h\|_{H^1})\le P(M)$
after $a+\Delta$ by \eqref{s6:third-cutoff}.

Return to the twice differentiated equation and test with
$\partial_T^2 U$ at a fixed time. Lemma~\ref{s6:instantaneous}
now gives
\[
 c_{\rm geom}\|\partial_T^2 U\|_V\le\|F_2\|_{V^*}
  +C_{\rm geom}\alpha\|\partial_T^3 U\|_H
  +C_{\rm geom}\|\partial_T^2 h\|_{H^{3/2}}\le P(M).
\]
Using \eqref{s6:pointwise-stokes} again yields the pointwise
$H^{5/2}$ bound on $\partial_T^2h$ and hence the pointwise
$H^{1/2}$ traction bound after two horizontal derivatives.
The estimate for $\partial_T^2 U$ in $H^2$ and the steps in
\eqref{s6:spatial-descent} recover $\|w^{\rm anc}\|_{H^6}\le P(M)$.
Only this spatial norm is transferred by
\eqref{s6:composition-six}. Lemma~\ref{pc:low-chain} uses
\eqref{pc:pressure-problem}, \eqref{pc:pressure-weak}, momentum and
kinematics in height coordinates to recover precisely \eqref{pc:K6}.
Every estimate uses only $[a,T_f]$ with fixed delays and length at most
$4\Delta$. This proves \eqref{s6:bounded-low-output}, uniformly up to
a right-open endpoint.
\end{proof}

\begin{proposition}[Positive-time acceleration and strong traces]
\label{regularity:positive}
Fix $0<T_1<T_2<\infty$ and suppose the input \eqref{bpt:input} holds on
$[T_1/2,T_2]$. On $[T_1,T_2]$ the solution satisfies
\begin{align}\label{regularity:positive-output}
 &\|\partial_T U\|_{L^\infty H^2}+\|\partial_T U\|_{L^2H^3}
   +\|U\|_{L^\infty H^4}+\|p^{\rm anc}\|_{L^\infty H^3}\notag\\
 &\quad+\|\partial_T p^{\rm anc}\|_{L^2H^2}\le C_{\eps,T_1,T_2,\mathrm{geom},M},\notag\\
 &U\in C([T_1,T_2];V_X^2),\qquad \partial_T U\in C([T_1,T_2];H),\\
 &R_\phi z_U\in CH^2\cap L^2H^3,\qquad
   \partial_T(R_\phi z_U)-(\partial_T\phi)D_2(R_\phi z_U)
                         \in CL^2\cap L^2H^1,\notag\\
 &p^{\rm anc}\in CH^1\cap L^2H^2,\qquad
 \partial_T h\in CH^{11/2}\cap L^2H^{13/2},\notag\\
 &\partial_T^2 h\in CH^{-1/2}\cap L^2H^{1/2}.\notag
\end{align}
Here the Cartesian fields and $p^{\rm anc}$ are in the original anchored chart.
The constant is independent of additional high initial norms, and is
uniform under right truncation of the stated interval. These
conclusions also hold for the natural solution constructed below.
\end{proposition}
\begin{proof}
Apply \eqref{pt:weighted-result} on $[T_1/2,T_2]$ with $j=2$ and $\sigma=T-T_1/2$,
using \eqref{bpt:F2} and the accompanying $L^2V^*$ bound on $F_1$.
On $[T_1,T_2]$ the weight $\sigma^2$ is at least $T_1^2/4$. Dividing by this
lower bound gives $\partial_T^2 U\in L^\infty H\cap L^2V$ and
$\partial_T^2 h\in L^\infty H^1\cap L^2H^{3/2}$.
The Stokes estimate for the first time derivative then gives
\[
 \partial_T U\in L^\infty H^2,\qquad \partial_T p^{\rm anc}\in L^\infty H^1.
\]
The undifferentiated Stokes estimate at order four supplies
$U\in L^\infty H^4$, $p^{\rm anc}\in L^\infty H^3$. The order-three
estimate for the first time derivative has the explicit acceleration bound
\[
 \|\partial_T^2(R_\phi z_U)\|_{H^1}
 \le C_M\|\partial_T^2 U\|_V+C_M .
\]
Its highest reconstruction product is
$DR_\phi[E_\eps(\partial_T^2h)]z_U$. Indeed,
\[
 \begin{aligned}
 \partial_T^2(R_\phi z_U)
   ={}&R_\phi z_{\partial_T^2 U}
         +2DR_\phi[E_\eps(\partial_T h)]z_{\partial_T U}\\
      &+D^2R_\phi[E_\eps(\partial_T h),E_\eps(\partial_T h)]z_U
         +DR_\phi[E_\eps(\partial_T^2h)]z_U .
 \end{aligned}
\]
Here $D$ denotes variation in the map $\phi$. The differentiated coefficient is controlled by
$\nabla^2E_\eps(\partial_T^2 h)\in L^2$, paired with
$U\in H^4\subset W^{1,\infty}$. The internal product pairs
$\nabla E_\eps(\partial_T^2 h)\in L^4$ with $\nabla U\in L^4$.
Both use $\partial_T^2 h\in H^{3/2}$. The traction contains $\partial_T h$ and the
base stress, whose $H^{3/2}$ traces are already available.
The full-traction estimate therefore gives
\[
 \|\partial_T U\|_{H^3}+\|\partial_T(R_\phi z_U)\|_{H^3}
                       +\|\partial_T p^{\rm anc}\|_{H^2}
       \le C_M\|\partial_T^2 U\|_V+C_M.
\]
Squaring and integrating proves the quantitative assertions.

Since $U,\partial_T U\in L^2V_X^2$ and $\partial_T U$ is the distributional time
derivative, $U\in H^1([T_1,T_2];V_X^2)\subset CV_X^2$.
The bound $\partial_T^2 U\in L^\infty H$ gives $\partial_T U\in CH$ directly.
Moreover $\partial_T h=BU\in CH^{5/2}$ and
\[
 \partial_T(R_\phi z_U)=R_\phi z_{\partial_T U}+DR_\phi[E_\eps(\partial_T h)]z_U.
\]
These products give the stated Cartesian time traces. The anchored
pressure has $p^{\rm anc}\in L^\infty H^3$ and $\partial_T p^{\rm anc}\in L^2H^2$, hence
$p^{\rm anc}\in CH^2$. The Eulerian time derivative is the displayed Cartesian
time derivative minus $(\partial_T\phi)D_2(R_\phi z_U)$. Both factors in the
connection have the asserted continuous and integrated spatial
regularity. For the surface, the normal trace estimates give
\[
 \begin{aligned}
 \|BU\|_{H^{11/2}}&\le C_\eps\|U\|_{H_X^6},\\
 \|BU\|_{H^{13/2}}&\le C_\eps\|U\|_{V_X^6},\\
 \|B\partial_T U\|_{H^{-1/2}}&\le C_\eps\|\partial_T U\|_H,\\
 \|B\partial_T U\|_{H^{1/2}}&\le C_\eps\|\partial_T U\|_V .
 \end{aligned}
\]
The first estimate is proved by the Fourier calculation following
\eqref{bpt:base}. The second is its form-trace version.
Since $\partial_T h=BU$ and $\partial_T^2 h=B\partial_T U$, continuity of $U$ in $H_X^6$
and of $\partial_T U$ in $H$ gives the two surface time traces.
For the natural solution the required $CH_X^6$ continuity is supplied
by Theorem~\ref{realization:natural}.
Combining these facts proves \eqref{regularity:positive-output}.
The proof uses cutoff estimates entirely inside the existing
interval. Its passage to the natural solution is included in
Theorem~\ref{realization:natural}.
\end{proof}

\subsection{High-order energy estimates for continuation and decay}\label{s6:lyapunov}

The second and third time derivatives supply the bounds in
$K_6^{\rm low}$ for the geometric and nonlinear terms at order
eight. If the recovery interval in Proposition~\ref{bpt:target}
was $[a,T_f]$, we propagate the high energy on $[a+2\Delta,T_f]$.
It suffices that this energy be finite at the delayed starting time.

\begin{definition}[Differentiated energy]\label{s6:energy}
With the fields of Definitions~\ref{s6:differentiated-fields}
and~\ref{a6:norms} and the coefficient $a_\Sigma(h)$ in
\eqref{s2:surface-form}, the differentiated equations give the energy
\begin{equation}\label{s6:actual-energy}
 \begin{aligned}
 Y_r={}&\mathscr E_0+
 \frac12\sum_{j=1}^r\left[\alpha\int_\cS h|Q_j|^2
              +\int_\TT a_\Sigma(h)|\partial_X^{j+1}(h-\bar h)|^2\right]\\
 &+\frac12\sum_{\ell=1}^q\sum_{j=0}^{r-2\ell}
 \Bigl[\alpha M_h^\sharp\bigl(\partial_X^j\partial_T^\ell\mathcal U,
                                \partial_X^j\partial_T^\ell\mathcal U\bigr)
      +\int_\TT a_\Sigma(h)|\partial_X^{j+1}\partial_T^\ell h|^2\Bigr].
 \end{aligned}
\end{equation}
Here $\mathscr E_0$ includes the exact area energy. The remaining
surface terms use the Hessian of area. Positivity of the mass
and of $a_\Sigma(h)$, and Poincar\'e's inequality for the mean-zero
surface fields, compare $Y_r$ to $E_r^\circ$. No reference
derivative enters the energy.
\end{definition}

\begin{proposition}[Finite-time energy bounds and eventual exponential decay]\label{s6:two-estimates}
Let a solution in the class \eqref{s6:local-class} exist on $[a,T_f]$,
with positive thickness and $K_6^{\rm low}\le K$. Then
\begin{equation}\label{s6:finite-growth}
 Y_r(T)+c_K\int_a^T D_r^\circ(s)\,\dd s
 \le Y_r(a)\exp(C_K'(T-a)),\qquad a\le T\le T_f,
\end{equation}
where the constants depend on $K$, the lower thickness bound and
fixed $\eps$, and $D_r^{\rm full}$ is also integrable. If
$K_6^{\rm low}-1$ is below the threshold \eqref{s6:low-threshold},
the same energy obeys \eqref{s6:lyapunov-inequality}. Neither
estimate requires smallness of $Y_r(a)$.
\end{proposition}
\begin{proof}
For brevity put $E=E_r^\circ$, $D=D_r^{\rm full}$ and
$D^\circ=D_r^\circ$. We detail the comparisons before applying
Gronwall. By \eqref{a6:finite-high}, \eqref{a6:energy-recovery}
and \eqref{a6:full-recovery},
\begin{equation}\label{s6:comparisons}
 \begin{aligned}
 c_KE&\le Y_r\le C_KE,\qquad E\le C_KD,\\
 \mathcal H_r^2+\sum_{\ell=0}^{q-1}\|\partial_T^\ell p\|_{H^{r-2\ell-1}}^2
        &\le C_KE,\\
 D^\circ&\le C_KD,\qquad D\le C_K(D^\circ+E).
 \end{aligned}
\end{equation}
Indeed $Q_0=w$, and the product rule in \eqref{s6:good-unknown} gives
\[
 \|Q_j\|_{H^1}\le C_K\left(\|w\|_{H^{j+1}}
 +\|h-\bar h\|_{H^{j+1}}\|w\|_{H^3}\right),\qquad 1\le j\le r.
\]
Here $\mathcal D_2w$ is bounded in $H^2$ by $C_K\|w\|_{H^3}$.
For $1\le\ell\le q$, $0\le j\le r-2\ell$, we have
$\|\partial_X^j\partial_T^\ell\mathcal U\|_V
 \le C_\eps\|\partial_T^\ell\mathcal U\|_{H^{r-2\ell+1}}$.
Summing proves $D^\circ\le C_KD$ from \eqref{a6:concrete-energy}
and \eqref{a6:full-dissipation}.
At energy level the full-traction estimate uses the next time
derivative in the body at two fewer spatial derivatives. At
dissipation level the curvature is itself unknown at the required
order. Lemma~\ref{a6:recovery} therefore first takes the tested
velocity trace as Dirichlet data in \eqref{a6:dirichlet-stokes}.
The normal traction then fixes the pressure constant in
\eqref{a6:pressure-constant} and determines the curvature in
\eqref{a6:surface-recovery}. Thus the surface dissipation is
recovered without using it as prescribed boundary data.

The tests in the strong class are justified in
Appendix~\ref{a6:appendix} at \eqref{s6:strong-testing}. We recall the tests yielding
the differential inequality. For $\ell=0$ use the mechanical
identity at $j=0$ and test the corrected Cartesian momentum
equations with $Q_j$ at $1\le j\le r$, retaining the complete
traction. The volume pressure work vanishes for $j=0,1$ because
$g_j=\operatorname{div}_h Q_j=0$ by incompressibility and
\eqref{s6:three-divergences}. For $2\le j\le r$ its highest
pressure derivative on the left is transferred by
\[
 -\int_\cS h\,\partial_X^jp\,g_j
 =\int_\cS\partial_X^{j-1}p\,\partial_X(hg_j).
\]
By \eqref{s6:three-divergences}, the differentiated factor
needs at most $j+1$ derivatives of the height. Thus the pressure
needs only $j-1$ as in \eqref{a6:pressure-transfer}. The corrected
kinematic identity \eqref{a6:good-kinematic} converts the leading
capillary work into the surface derivative in \eqref{s6:actual-energy}.

For $1\le\ell\le q$, $0\le j\le r-2\ell$, test
\eqref{a6:time-parent} with the divergence-free field
$\partial_X^j\partial_T^\ell\mathcal U$. The principal transport
combines with the rate of the mass coefficients. The surface
derivative follows from
\[
 B(\partial_X^j\partial_T^\ell\mathcal U)
    =\partial_X^j\partial_T^{\ell+1}h .
\]
The scaling $z_{\mathcal U}=(\mathcal P,\eps\mathcal Q)$ commutes
with all derivatives. For $C=h\mathsf R_h^{\mathsf T}\mathsf R_h$
and $j\ge2$, integrate the exceptional acceleration term once in $X$ to obtain
\[
 \begin{aligned}
 &\int_\cS \partial_X^{j-1}\partial_T^{\ell+1}z_{\mathcal U}
     \cdot\big[(\partial_X C)\partial_X^j\partial_T^\ell z_{\mathcal U}\big]\\
 &\quad=-\int_\cS\partial_X^{j-2}\partial_T^{\ell+1}z_{\mathcal U}
     \cdot\Big[(\partial_X^2 C)\partial_X^j\partial_T^\ell z_{\mathcal U}
     +(\partial_X C)\partial_X^{j+1}\partial_T^\ell z_{\mathcal U}\Big].
 \end{aligned}
\]
The acceleration on the right has degree
$(j-2)+2(\ell+1)=j+2\ell$. If $j=1$, then $1+2\ell\le8$ and
evenness of $8$ gives $2(\ell+1)\le8$ directly. This commutator is
absent at $j=0$. When the coordinate Hessian occurs in either strain,
\eqref{a6:time-hessian-trace} gives
\[
 \|\partial_T^\ell h\|_{H^{j+2}}
 \le \|\partial_T^\ell h\|_{H^{j+3/2}}^{1/2}
      \|\partial_T^\ell h\|_{H^{j+5/2}}^{1/2}
 \le C_KE^{1/4}D^{1/4}.
\]
For the highest time derivative of the map one first integrates
the extra horizontal derivative in
\eqref{a6:connection-parent} onto the coefficient and the test.
Even at $\ell=q$, \eqref{a6:connection-rate} gives
\[
 \begin{aligned}
 \|\partial_X^j\partial_T^{\ell+1}h\|_2
 &\le \|B(\partial_X^j\partial_T^\ell\mathcal U)\|_{H^{-1/2}}^{1/2}
        \|B(\partial_X^j\partial_T^\ell\mathcal U)\|_{H^{1/2}}^{1/2}\\
 &\le C_\eps E^{1/4}(D^\circ)^{1/4}
 \le C_K E^{1/4}D^{1/4}.
 \end{aligned}
\]
In the last step we used $D^\circ\le C_KD$ from
\eqref{s6:comparisons}. The two strain terms and the map rate
thus contribute $E^{1/4}D^{3/4}$ and $E^{3/4}D^{1/4}$ after testing.
The full sums in Lemmas~\ref{a6:spatial-test}
and \ref{a6:time-test} give \eqref{a6:all-pre-young}. For
the total remainder $\mathcal T_{\rm differentiated}$ we obtain
\begin{equation}\label{s6:total-growth}
 \begin{aligned}
 Y_r'+cD^\circ
 &\le|\mathcal T_{\rm differentiated}|\\
 &\le C_K(E+E^{1/2}D^{1/2}+E^{3/4}D^{1/4}+E^{1/4}D^{3/4})\\
 &\le \nu D+C_{K,\nu}E
 \le \nu C_KD^\circ+C'_{K,\nu}Y_r.
 \end{aligned}
\end{equation}
Choose $\nu C_K\le c/2$. This is the propagation inequality
\eqref{a6:finite-high}. Multiplying by $e^{-C'_{K,\nu}(T-a)}$
and integrating gives \eqref{s6:finite-growth}. The last comparison
in \eqref{s6:comparisons} gives $\int_a^{T_f}D\,\dd T<\infty$.

For the decay estimate first fix a bounded lower-order class near
flat rest. With $k=K_6^{\rm low}-1$, \eqref{E:homogeneous} gives
$\sqrt D\le C_R(\sqrt{D^\circ}+k\sqrt E)$. Fix $C_P$ with
$E\le C_PD$ and take $C_R\sqrt{C_P}d_{\rm rec}\le1/2$.
For $k\le d_{\rm rec}$ we then have $D+E\le C_1D^\circ$
with $C_1=4(1+C_P)C_R^2$. Use $c_0,C_0$ from
\eqref{a6:late-high} and fix $C_Y$ with $Y_r\le C_YE$.
Choose
\begin{equation}\label{s6:low-threshold}
 d_*\le\min\{d_{\rm rec},\ c_0/(2C_0C_1)\},
 \qquad K_6^{\rm low}-1\le d_*.
\end{equation}
Retaining the factor $k$ before applying Young's inequality gives
\[
 Y_r'+c_0D_r^\circ
 \le C_0(K_6^{\rm low}-1)D_r^{\rm full}
 \le C_0C_1d_*D_r^\circ\le\tfrac12 c_0D_r^\circ.
\]
The two comparisons $D_r^{\rm full}\le C_1D_r^\circ$ and $Y_r\le C_YC_1D_r^\circ$ then give
\begin{equation}\label{s6:lyapunov-inequality}
 Y_r'+\lambda_rY_r+c_rD_r^{\rm full}\le0,
 \qquad \lambda_r=\frac{c_0}{4C_YC_1},\qquad
 c_r=\frac{c_0}{4C_1}.
\end{equation}
Combining \eqref{a6:late-high}, \eqref{s6:low-threshold} and the two displayed energy comparisons proves \eqref{s6:lyapunov-inequality}. Both choices are independent of the value of $Y_r$.
\end{proof}

\subsection{Low estimates before a possible strong endpoint}

We first convert the estimates of Sections~\ref{s4:section}
and \ref{s5:section} into precisely \eqref{bpt:input}.
Lemma~\ref{sr:terminal-K} then applies the delayed recovery to
control $K_6^{\rm low}$.

\begin{lemma}[Lower-order bounds on the strong existence interval]
\label{sr:low-on-strong}
Assume the reference class, natural velocity smallness and parameter
thresholds of Theorems~\ref{entry:existing} and
\ref{tracking:existing}. Let the initial data also satisfy
Definition~\ref{s6:compatible-data}. On every existing interval
$I=[s,t]$ of the corresponding strong solution with $0<s<t<\infty$,
\eqref{bpt:input} holds with a constant $M_{s,t}$ depending only
on $s,t$, the fixed parameters and the lower data class. In
particular the bound is uniform among compatible approximations
in that class, independently of their extra initial $H^8$ norms.
If $0<T_{\max}<\infty$ is a
possible maximal strong time, the solution has positive thickness
and there are $0<a_{\rm end}<T_{\max}$ and $M_{\rm end}<\infty$ such that
\begin{align}
 &\sup_{a_{\rm end}\le T<T_{\max}}
  \bigl(\|h-\bar h\|_{H^7}+\|U\|_{H_X^6}+\|\partial_T U\|_H\bigr)^2
 \notag\\
 &\qquad+
 \int_{a_{\rm end}}^{T_{\max}}
       \bigl(\|U\|_{V_X^6}^2+\|\partial_T U\|_V^2\bigr)\,dT
 \le M_{\rm end}^2.                                           \label{sr:terminal-low}
\end{align}
For a specified $T_{\max}$, $M_{\rm end}$ depends only on $T_{\max}$, fixed $\varepsilon$,
and the original lower data class, not on the additional initial
$H^8$ norm.
\end{lemma}

\begin{proof}
Theorem~\ref{entry:existing} is an estimate on each existing
compatible strong interval. Its geometry bootstrap has a strict
positive margin, and its constants depend only on the original
natural norm and the reference class. We distinguish the two possible
positions of the endpoint.

\emph{1. An endpoint at or before the entrance time.}
Suppose $T_{\max}\le T_e$. Apply the six-horizontal estimate and
\eqref{entry:J0-full} on every fast interval $[0,t]$ with
$t<T_{\max}/\alpha$. The latter controls
\[
 \sup_{0<\tau<t}\|\tau\partial_\tau v(\tau)\|_H^2+
        \int_0^t\|\tau\partial_\tau v(\tau)\|_V^2\,\dd\tau .
\]
For $v(\tau)=\sqrt\alpha\,U(\alpha\tau)$ and $T=\alpha\tau$
we have the exact identities
\begin{equation}\label{realization:remove-weight}
 \begin{aligned}
 \tau\partial_\tau v(\tau)&=\sqrt\alpha\,T(\partial_T U)(T),\\
 \int_0^t\|\tau\partial_\tau v(\tau)\|_V^2\,\dd\tau
   &=\int_0^{\alpha t} T^2\|\partial_T U(T)\|_V^2\,\dd T,\\
 \int_0^t\|v(\tau)\|_{V_X^6}^2\,\dd\tau
   &=\int_0^{\alpha t}\|U(T)\|_{V_X^6}^2\,\dd T .
 \end{aligned}
\end{equation}
Write $J_*=\sup_{t<T_{\max}/\alpha}J_0^{\mathrm{acc}}(t)$
using \eqref{entry:J0S1}. This is finite by
\eqref{entry:J0-full}. Since $T^{-2}\le16/T_{\max}^2$ on $[T_{\max}/4,T_{\max})$,
\begin{equation}\label{s6:unweighted}
 \begin{aligned}
 \sup_{T_{\max}/4\le T<T_{\max}}\|\partial_T U\|_H^2
 &\le \frac{16}{\alpha T_{\max}^2}
     \sup_{0<\tau<T_{\max}/\alpha}\|\tau\partial_\tau v\|_H^2
 \le \frac{16J_*^2}{\alpha T_{\max}^2},\\
 \int_{T_{\max}/4}^{T_{\max}}\|\partial_T U\|_V^2\,\dd T
 &\le\frac{16}{T_{\max}^2}\int_0^{T_{\max}/\alpha}\|\tau\partial_\tau v\|_V^2\,\dd\tau
 \le\frac{16J_*^2}{T_{\max}^2}.
 \end{aligned}
\end{equation}
The six-horizontal bound controls the other terms, giving
\eqref{sr:terminal-low} with $a_{\rm end}=T_{\max}/4$. The factors $T_{\max}^{-2}$
are harmless since the contradiction argument fixes a single
positive finite maximal time.

\emph{2. An endpoint after the entrance time.}
If $T_{\max}>T_e$, Propositions~\ref{entry:low} and
\ref{entry:high} supply the two initial energies at $T_e$.
Theorem~\ref{tracking:existing} applies on every
$[T_e,T_f]\subset[T_e,T_{\max})$ and gives
\[
 \begin{aligned}
 &\sup_{[T_e,T_f]}\{E_\kappa+\alpha\|W\|_{H_X^6}^2+\|\eta\|_{H^7}^2\}\\
 &\quad+\int_{T_e}^{T_f}\{D_\kappa+\|W\|_{V_X^6}^2+Z_6(\eta)^2\}\,\dd T
 \le C_K(\alpha B_\eps+K_\eps).
 \end{aligned}
\]
With $c_\kappa=\kappa\eps^2$ and $\Lambda_\kappa=c_\kappa\partial_T$,
the actual derivative is
$\partial_T U=\partial_T A+c_\kappa^{-1}\Lambda_\kappa W$. On $[T_e,T_f]$,
\begin{equation}\label{s6:mixed-conversion}
 \begin{aligned}
 \sup_{[T_e,T_f]}\|\partial_T W\|_H^2
 &\le\frac{C}{\alpha c_\kappa^2}\sup_{[T_e,T_f]}E_\kappa
 \le\frac{C B_\eps}{\kappa^2\eps^4},\\
 \int_{T_e}^{T_f}\|\partial_T W\|_V^2\,\dd T
 &\le\frac{C}{c_\kappa^2}\int_{T_e}^{T_f} D_\kappa\,\dd T
 \le\frac{C\Rr}{\kappa^2} B_\eps .
 \end{aligned}
\end{equation}
Here the fixed positive weights are included in $C$ and we used
the separate mixed bound \eqref{joint2:final-budgets}. The full
derivative bounds follow by adding the norms of $\partial_T A$.
Section~\ref{s3:section} bounds the reference terms on positive
intervals. Theorem~\ref{tracking:existing} bounds the six-horizontal
velocity and height terms, with a constant independent of $T_f$.
Choose $a_{\rm end}\in(T_e,T_{\max})$ and let $T_f\uparrow T_{\max}$ to obtain
\eqref{sr:terminal-low}.

\emph{3. An arbitrary positive interval.}
On $I_-=[s,t]\cap[0,T_e]$ repeat
\eqref{realization:remove-weight} with $T\ge s$. When this
interval is nonempty, put $J_*=J_0^{\mathrm{acc}}(\min(t,T_e)/\alpha)$.
Then \eqref{entry:J0-full} gives
\begin{equation}\label{s6:positive-window}
 \sup_{I_-}\|\partial_T U\|_H^2\le\frac{J_*^2}{\alpha s^2},\qquad
 \int_{I_-}\|\partial_T U\|_V^2\,\dd T\le\frac{J_*^2}{s^2}.
\end{equation}
The other terms in \eqref{bpt:input} follow from
\eqref{n2-entry:main-spatial} and $v=\sqrt\alpha U$.
On $I_+=[s,t]\cap[T_e,\infty)$ of positive length use
\eqref{joint2:final-budgets} and \eqref{s6:mixed-conversion}.
In \eqref{tracking:Qstar-definition} the index $(0,1)$ gives
$c_\kappa\|\partial_T A\|_{V_X^1}\le Q(T)$, so the reference derivative
has both required norms at fixed $\eps,\kappa$. The same bound on
$\|A\|_{V_X^6}$ and \eqref{s3:static-H9} for the reference height
$b$ on $T\ge T_e\ge\alpha$ (take $c=1$)
control the undifferentiated reference. If $s<T_e<t$, take the
larger of the two supremum bounds and add the integral bounds.
Both estimates use the same strong solution at $T_e$. This proves
the claim for every $[s,t]$ with the asserted uniformity.
\end{proof}

\begin{lemma}[A bounded full lower hierarchy up to a finite endpoint]
\label{sr:terminal-K}
Under the hypotheses of Lemma~\ref{sr:low-on-strong},
there are $a'_{\rm end}<T_{\max}$ and $K_{\rm end}<\infty$ with
$K_6^{\rm low}(T)\le K_{\rm end}$ for $a'_{\rm end}\le T<T_{\max}$. The constants have the same
independence of the added high initial norm as
\eqref{sr:terminal-low}.
\end{lemma}
\begin{proof}
Fix $a=a_{\rm end}$, $\Delta=(T_{\max}-a_{\rm end})/4$ and $a'_{\rm end}=a_{\rm end}+2\Delta$.
By \eqref{sr:terminal-low}, the input on $[a_{\rm end},s]$ is bounded by
$M_{\rm end}^2$ for every $a'_{\rm end}<s<T_{\max}$. The right-truncated version of
Proposition~\ref{bpt:target} therefore gives
\begin{equation}\label{s6:terminal-window}
 \begin{aligned}
 \sup_{a'_{\rm end}\le T<T_{\max}}K_6^{\rm low}(T)
 &=\lim_{s\uparrow T_{\max}}\sup_{a'_{\rm end}\le T\le s}K_6^{\rm low}(T)\\
 &\le1+P_{\eps,\Delta,\mathrm{geom}}(M_{\rm end})=:K_{\rm end} .
 \end{aligned}
\end{equation}
This fixes $a'_{\rm end}$ as the starting time of the high-energy estimate.
\end{proof}

\subsection{Strong endpoints and global continuation}
\begin{lemma}[Strong endpoint of the high hierarchy]\label{s6:strong-endpoint}
Let a solution in \eqref{s6:local-class} exist on $[a,T_{\max})$,
where $T_{\max}<\infty$. Assume $\inf_{\TT\times[a,T_{\max})}h>0$,
$K_6^{\rm low}\le K$, and
\[
 \sup_{a\le T<T_{\max}} E_r^\circ(T)
       +\int_a^{T_{\max}}D_r^{\rm full}(T)\,\dd T<\infty.
\]
Put $d_\ell=r-2\ell$. The following limits exist as $T\uparrow T_{\max}$.
Each value on the right, for example
$(\partial_T^\ell\mathcal U)(T_{\max})$, is defined by this one-sided
strong limit.
\begin{equation}\label{s6:strong-limits}
 \begin{aligned}
 w(T)&\longrightarrow w(T_{\max})&&\text{in }H^r,\\
 h(T)&\longrightarrow h(T_{\max})&&\text{in }H^{r+1},\\
 \partial_T^\ell\mathcal U(T)&\longrightarrow(\partial_T^\ell\mathcal U)(T_{\max})
   &&\text{in }H^{d_\ell},\quad 0\le\ell\le q,\\
 \partial_T^\ell p(T)&\longrightarrow(\partial_T^\ell p)(T_{\max})
   &&\text{in }H^{d_\ell-1},\quad 0\le\ell<q,\\
 \partial_T^\ell h(T)&\longrightarrow(\partial_T^\ell h)(T_{\max})
   &&\text{in }H^{d_\ell+3/2},\quad 1\le\ell\le q,\\
 \partial_T^5 h(T)&=B\partial_T^4\mathcal U(T)
     \longrightarrow B(\partial_T^4\mathcal U)(T_{\max})
     &&\text{in }H^{-1/2}.
 \end{aligned}
\end{equation}
These limits give compatible data for Proposition~\ref{s6:local-theorem}.
\end{lemma}
\begin{proof}
A uniform energy bound alone would give only weak compactness.
Apply Lemma~\ref{s6:closed-traces} using
\eqref{a6:energy-recovery} and \eqref{a6:full-recovery}. The Piola
map fixes the solenoidal space. The conservative equation
\eqref{s6:top-mass-endpoint} and
Lemma~\ref{realization:mass-trace} give the strong top trace.
The other velocity and surface derivatives use Hilbert triples, for example
\[
 w\in L^2(a,T_{\max};H^{r+1}),\quad \partial_T w\in L^2(a,T_{\max};H^{r-1})
 \quad\Longrightarrow\quad w\in C([a,T_{\max}];H^r).
\]
The full weak equation with the fixed test $z=(0,Y)$ gives the
pressure means. The momentum equation gives the ordinary gradients
from these strongly continuous velocity and surface derivatives by
\eqref{s6:pressure-row-continuity}. Together these facts yield
\eqref{s6:strong-limits} without assuming existence at $T_{\max}$.

The positive lower thickness persists by uniform convergence.
Kinematics passes to the limit, including $\partial_T^5h=B\partial_T^4\mathcal U$
by the mass normal trace. Divergence and the bottom and complete
stress conditions pass through order three. Even at that order
$\partial_T^3w\in H^2$ and $\partial_T^3p\in H^1$ give stress traces in $H^{1/2}$.
Momentum through order three passes in the corresponding volume
spaces, ending in $L^2$. At order four $\partial_T^4\mathcal U\in H$
retains divergence and its weak normal constraint. Uniqueness of
the mixed pressure problems identifies these limits with the
actual recursive derivatives of Definition~\ref{local:compatibility}.
They lie in \eqref{local:jet-spaces}, as required for restarting.
\end{proof}

\begin{theorem}[Global strong control without high-order smallness]\label{s6:posterior-theorem}\label{sr:realization}
Assume the natural data, reference and parameter conditions of Theorem~\ref{entry:existing}, the tracking thresholds of Theorem~\ref{tracking:existing}, and the compatible high data in Definition~\ref{s6:compatible-data}. Then there is a global
strong Navier--Stokes trajectory. It satisfies the entrance
bounds \eqref{s4:entry-budget}--\eqref{s4:sharp-entry-target}
and the tracking estimates \eqref{joint2:final-budgets} relative
to $(A,b)$ on every finite interval after $T_e$. It also satisfies
the comparisons with the original film in
\eqref{fg2:film-height-low}--\eqref{fg2:film-velocity}.
On every finite interval it has the regularity
\eqref{s6:local-class} at $r=8$. Globally,
\begin{align}\label{regularity:global-high}
 w&\in C([0,\infty);H^8)\cap L^2(0,\infty;H^9),\notag\\
 p&\in C([0,\infty);H^7)\cap L^2(0,\infty;H^8),\\
 h&\in C([0,\infty);H^9),\qquad
 h-\bar h\in L^2(0,\infty;H^{19/2}).\notag
\end{align}
Here $w,p$ are the Cartesian velocity and traction-normalized pressure
in the height chart. These full-space bounds are at fixed $\eps$.

There exists a time $T_*$ depending only on $\varepsilon$ and the
original lower-order data class, independent of the additional high
initial velocity norm, such that
\begin{equation}
 e^{\lambda_8(T-T_*)}Y_8(T)
 +c_8\int_{T_*}^T e^{\lambda_8(s-T_*)}
                       D_8^{\rm full}(s)\,ds
 \le Y_8(T_*),\qquad T\ge T_* .                       \label{sr:late}
\end{equation}
The right-hand side may depend on the finite high initial norm.
The constants and decay rates in \eqref{sr:late} may depend on $\varepsilon$.
\end{theorem}

\begin{proof}
Start with the local strong solution from Proposition~\ref{s6:local-theorem}
and suppose $T_{\max}$ is a
finite maximal time. Lemmas~\ref{sr:low-on-strong} and
\ref{sr:terminal-K} supply $K_6^{\rm low}\le K_{\rm end}$ on a terminal interval
$[a'_{\rm end},T_{\max})$. Proposition~\ref{s6:two-estimates} there gives
\[
 Y_8(T)+c_{\rm end}\int_{a'_{\rm end}}^T D_8^\circ(s)\,ds
       \le Y_8(a'_{\rm end})e^{C_{\rm end}(T-a'_{\rm end})}.
\]
Here $Y_8(a'_{\rm end})$ is finite because that time lies in the existing
strong interval. No upper bound on it is used to choose a low
smallness threshold. Full recovery gives
$\sup E_8^\circ+\int D_8^{\rm full}<\infty$ up to $T_{\max}$.
Lemma~\ref{s6:strong-endpoint} supplies the actual
compatible traces, including the fourth flux derivative and the full
traction-normalized pressure. With these traces as initial data, the local
existence and uniqueness theorem extends the strong solution beyond
$T_{\max}$, contradicting maximality. Hence the strong solution is global.

For every finite $T_f>T_e$, the continued solution is a strong
solution on $[0,T_f]$ with the original initial data. We apply
Theorem~\ref{entry:existing} up to $T_e$ and
Theorem~\ref{tracking:existing} on $[T_e,T_f]$, keeping the
initial anchor $h_0$ and the reference $(A,b)$ fixed. The constants
are independent of $T_f$. In particular, for $T_e\le T\le T_f$,
\[
 E_\kappa(T_e)\le C\alpha b_\varepsilon(\delta),\qquad
 e^{\beta(T-T_e)}E_\kappa(T)
       +\int_{T_e}^T e^{\beta(s-T_e)}D_\kappa(s)\,ds
       \le C\alpha B_\varepsilon,
\]
and the corresponding horizontal estimate with
$K_\varepsilon=\delta^2/L+\varepsilon^4(1+L+b_\varepsilon)$.
The same corrected reference $(A,b)$ is used throughout.
Corollary~\ref{fg2:film-tracking} now gives
\eqref{fg2:film-height-low}--\eqref{fg2:film-velocity} on each
such interval, comparing both physical velocities on the actual
domain by \eqref{fg2:leading-transport}.

Finally, for every $s\ge T_e$,
Corollary~\ref{tracking:translated-low} bounds the left side of
\eqref{bpt:input} on $[s,s+1]$ by
$M(s)^2\le C_\eps e^{-\beta'(s-T_e)}$, after increasing $C_\eps$
to bound the square of the sum. Apply Proposition~\ref{bpt:target}
with $a=s$ and $\Delta=1/4$. Its estimate on $[s+1/2,s+1]$ gives
\[
 K_6^{\rm low}(s+1)-1\le
 P_{\eps,1/4,\mathrm{geom}}\bigl(C_\eps^{1/2}e^{-\beta'(s-T_e)/2}\bigr).
\]
Since $P$ is continuous and $P(0)=0$, choose $s_0\ge T_e$ so that
\[
 P_{\eps,1/4,\mathrm{geom}}\bigl(C_\eps^{1/2}e^{-\beta'(s_0-T_e)/2}\bigr)
 \le d_* .
\]
Set $T_*=s_0+1$. For each $T\ge T_*$ take $s=T-1$.
Monotonicity of $P$ gives $K_6^{\rm low}(T)-1\le d_*$ with $T_*$
independent of the additional high initial norm. Applying
\eqref{a6:late-high} of Proposition~\ref{a6:classical-estimate}
with the choice \eqref{s6:low-threshold} yields
\begin{equation}\label{s6:late-absorption}
 \begin{aligned}
 Y_8'+c_0D_8^\circ
 &\le C_0(K_6^{\rm low}-1)D_8^{\rm full}\\
 &\le C_0C_1d_*D_8^\circ\le\tfrac12 c_0D_8^\circ .
 \end{aligned}
\end{equation}
Use $Y_8\le C_YC_1D_8^\circ$ and
$D_8^{\rm full}\le C_1D_8^\circ$ on equal halves of the remaining
dissipation. Using $\lambda_8,c_8$ from
\eqref{s6:lyapunov-inequality} gives
\[
 Y_8'+\lambda_8 Y_8+c_8D_8^{\rm full}\le0,\qquad
 (e^{\lambda_8(T-T_*)}Y_8)' + c_8 e^{\lambda_8(T-T_*)}D_8^{\rm full}\le0 .
\]
Integration proves \eqref{sr:late}. No smallness of $Y_8(T_*)$ is required.

For the full-time integrability, split the time axis at $T_*$.
The local class \eqref{s6:local-class} and the strong continuation
just proved give
$\int_0^{T_*}D_8^{\rm full}(s)\,\dd s<\infty$.
Since the exponential weight in \eqref{sr:late} is at least one,
letting $T\uparrow\infty$ gives
\[
 \int_{T_*}^{\infty}D_8^{\rm full}(s)\,\dd s
       \le c_8^{-1}Y_8(T_*)<\infty .
\]
The definition \eqref{a6:full-dissipation} contains
$\|w\|_{H^9}^2$, $\|p\|_{H^8}^2$ and
$\|h-\bar h\|_{H^{19/2}}^2$. Combining the two time integrals
with the continuous components of \eqref{s6:local-class} proves
\eqref{regularity:global-high}. The resulting bounds may depend
on fixed $\eps$ and the finite high initial norm.
\end{proof}

\begin{corollary}[Physical high-order convergence]\label{s6:physical-decay}
For the compatible solution of Theorem~\ref{s6:posterior-theorem},
$h\in C([0,\infty);H^9)$ and the normalized Cartesian velocity belongs
to $C([0,\infty);H^8)$. For fixed $\eps$, the pair $(h,w)$ converges
exponentially to $(\bar h,0)$ in $H^9\times H^8$ for $T\ge T_*$,
with the corresponding decay of the time derivatives in the spatial
norms of \eqref{s6:local-class}. Under $T=\alpha\tau$, the physical
velocity is $(\alpha/\eps)w$. With the value of $\lambda_8$ in
\eqref{sr:late}, the squared high energy decays at physical-time rate
$\alpha\lambda_8$, whereas the high Sobolev norms decay at rate
$\alpha\lambda_8/2$. The amplitude may depend on the finite high datum.
The entry time and the original tracking thresholds do not.
\end{corollary}
\begin{proof}
Combine \eqref{sr:late}, the energy recovery
\eqref{a6:energy-recovery}, and the fixed-parameter coordinate and
physical scaling formulas. Explicitly, with $\tau_*=T_*/\alpha$,
\[
 \mathcal H_8(\alpha\tau)
 \le C_\eps Y_8(T_*)^{1/2}
           e^{-\alpha\lambda_8(\tau-\tau_*)/2},\qquad \tau\ge\tau_*.
\]
For the extra half derivative in the continuous surface traces use
$\partial_T^\ell h=B\partial_T^{\ell-1}\mathcal U$, $1\le\ell\le4$.
The trace of the $H^{d_\ell+2}$ flux lies in
$H^{d_\ell+3/2}$, where $d_\ell=8-2\ell$. For $\ell=1$ use
$z_{\mathcal U}=\mathsf P_h w$. For $\partial_T^5h$ use the bounded normal
trace $B:H\to H^{-1/2}$. The integrated orders follow from
\eqref{sr:late} and the dissipation comparison.
Taking the square root of the energy estimate is the source of the
factor $1/2$ in this norm rate. The fixed factor $\alpha/\eps$ in the
physical velocity changes only the prefactor. The strong continuity
at zero is the local class. Continuity across every later joining time follows from
Lemma~\ref{s6:strong-endpoint}.
\end{proof}

\subsection{Compatible approximation and the original reference}

The main argument for Theorem~\ref{s1:posterior} is now complete.
We turn to Theorem~\ref{s1:main}. Our approximation uses precisely
the estimates independent of the extra high initial norms. These
norms may grow along the sequence even for one fixed $\eps$.

\begin{proposition}[Approximation of the natural initial data]
\label{realization:density-main}
Let $h_0$ belong to the uniform reference class
\eqref{s3:uniform-class} and let $v_0$ satisfy
\eqref{s4:natural-data}. There are smooth positive
heights $h_0^{(n)}$ and actual compatible velocities $v_0^{(n)}$ such that
\begin{equation}\label{realization:data-limit}
 h_0^{(n)}\longrightarrow h_0\quad\hbox{in }H^9,\qquad
 v_0^{(n)}\longrightarrow v_0\quad\hbox{in }H_X^6\cap V .
\end{equation}
Their heights preserve the mean, the positive lower bound, the
admission margin and the $H^9$ bound. If $\delta>0$, their
natural velocity norm sums are at most $\delta$;
if $\delta=0$, those sums are at most numbers $\delta_n\downarrow0$.
Each normalized Cartesian initial velocity has finite $H^8$ norm and
satisfies the actual compatibility conditions through order three.
\end{proposition}
\begin{proof}
Take $h_0^{(n)}=G_{s_n}*h_0$, with $G_s$ the periodic heat kernel
of mass one and $s_n\downarrow0$. These heights have the original
mean and no smaller minimum. By \eqref{s3:heat}, with
$u_0=h_0/\bar h$,
\begin{equation}\label{s6:analytic-margin}
 E(G_{s_n}*u_0)\le E_0,\qquad S(G_{s_n}*u_0)\le S_0,\qquad
 \|h_0^{(n)}\|_{H^9}\le\|h_0\|_{H^9}.
\end{equation}
Thus $b_1$ cannot decrease and the quantity
$K_0=E_0(S_0^2/12+45/16)$ cannot increase. Either original
margin in Definition~\ref{s3:positive-class} persists. Strong
$H^9$ convergence follows from the Fourier multipliers.

On each fixed smooth graph apply
Proposition~\ref{realization:density} with $J=3$, $m=16$.
The common Piola strip allows the same target $v_0$ on each graph.
In the notation of Appendix~\ref{realization:appendix}, the recursion
\eqref{compat:recursion}--\eqref{compat:remainders} and the
regularity bounds \eqref{s6:ordinary-jets} yield
\[
 u_4\in H^8,\qquad p_3\in H^9,\qquad \widehat h_5\in H^{15/2}.
\]
These are physical initial derivatives. At fixed $\eps$ the change of
variables \eqref{compat:slow-jets} and the finite Piola product
\eqref{s6:piola-time-products} give \eqref{local:jet-spaces}.
In particular, for each compatible approximation (suppressing $(n)$),
\[
 \left.\partial_T^5 h\right|_{T=0}
       =B\left(\left.\partial_T^4\mathcal U\right|_{T=0}\right).
\]
The bottom and traction conditions are those of
Definition~\ref{local:compatibility}. Only the approximations
are required to satisfy this compatibility chain.
For $\delta>0$ approximate $(1-1/n)v_0$, $n\ge2$, within
$\delta/(2n)$ in the natural sum norm. For $\delta=0$ approximate
zero within $\delta_n\downarrow0$ below the fixed entrance threshold.
This proves \eqref{realization:data-limit} and the norm assertions.
\end{proof}

\begin{lemma}[Convergence to the reference fixed by the original height]
\label{realization:same-reference}
Let $(H_n,\chi_n,A_n,b_n)$ be the references constructed from
$h_0^{(n)}$, and $(H,\chi,A,b)$ the reference constructed from $h_0$.
For every $0<T_0<T_f<\infty$,
\begin{equation}\label{realization:reference-limit}
 b_n\to b\ \hbox{in }C([T_0,T_f];H^7),\qquad
 A_n\to A\ \hbox{in }C([T_0,T_f];H_X^6\cap V_X^6).
\end{equation}
The finite derivatives of these references used in the entrance and
tracking estimates converge on the same positive intervals.
\end{lemma}
\begin{proof}
Put $e_n=H_n-H$. The difference equation is
\[
 \partial_T e_n=-\tfrac13\partial_X
       \{H_n^3\partial_X^3 e_n+(H_n^3-H^3)\partial_X^3 H\}.
\]
The means agree. Testing with $-\partial_X^2 e_n$ gives
\[
 \frac12\frac d{dT}\|\partial_X e_n\|_2^2
   +\tfrac13\int H_n^3|\partial_X^3 e_n|^2
 =-\tfrac13\int(H_n^3-H^3)\partial_X^3 H\partial_X^3 e_n.
\]
Since $e_n$ has zero mean, $\|e_n\|_\infty\le C\|\partial_X e_n\|_2$.
Before applying Young's inequality, we bound the right-hand side by
$C\|\partial_X e_n\|_2\|\partial_X^3 H\|_2\|\partial_X^3 e_n\|_2$.
Absorb half of the positive third-derivative term and use the
integrable slope dissipation of Section~\ref{s3:section}. Gronwall
gives $e_n\to0$ in $CH^1\cap L^2H^3$ on $[0,T_f]$.
The common $H^9$ bound then gives convergence in $CH^s$, $s<9$.

For the correction put $\zeta_n=\chi_n-\chi$,
$a_n=H_n^3/3$, $d_n=H_n^2\partial_X^3 H_n$, with $a,d$ defined
from $H$. Subtraction of the correction equations gives
\begin{equation}\label{realization:correction-difference}
 \partial_T\zeta_n+\partial_X\{a_n\partial_X^3\zeta_n+d_n\zeta_n\}
       =-\partial_XR_n,\qquad \zeta_n(0)=0,
\end{equation}
where the full source is
\[
 R_n=(a_n-a)\partial_X^3\chi+(d_n-d)\chi+q_2[H_n]-q_2[H].
\]
The explicit differential polynomial $q_2$ in
Section~\ref{s3:section} has order five. Choosing $5<s<9$ in the
preceding convergence and using $\chi\in CH^7$ gives
$R_n\to0$ in $L^2(0,T_f;L^2)$. Testing
\eqref{realization:correction-difference} with $\zeta_n$ yields
\[
 \begin{aligned}
 &\frac12\frac d{dT}\|\zeta_n\|_2^2+\int a_n|\partial_X^2\zeta_n|^2\\
 &\qquad=-\int(\partial_X a_n)(\partial_X\zeta_n)\partial_X^2\zeta_n
        +\int d_n\zeta_n\partial_X\zeta_n+\int R_n\partial_X\zeta_n .
 \end{aligned}
\]
For the three terms use, respectively,
\[
 \begin{aligned}
 C\|\partial_X\zeta_n\|_2\|\partial_X^2\zeta_n\|_2
   &\le \nu\|\partial_X^2\zeta_n\|_2^2+C_\nu\|\zeta_n\|_2^2,\\
 C\|\zeta_n\|_2\|\partial_X\zeta_n\|_2
   &\le \nu\|\partial_X^2\zeta_n\|_2^2+C_\nu\|\zeta_n\|_2^2,\\
 \|R_n\|_2\|\partial_X\zeta_n\|_2
   &\le \nu\|\partial_X^2\zeta_n\|_2^2
                           +C_\nu(\|\zeta_n\|_2^2+\|R_n\|_2^2).
 \end{aligned}
 \]
Choose $3\nu$ below half the common lower bound of $a_n$.
Combining these estimates and Gronwall gives
$\zeta_n\to0$ in $CL^2\cap L^2H^2$.
The positive-time smoothing estimates of Section~\ref{s3:section}
give common higher norms on $[T_0,T_f]$. Interpolation yields every
finite derivative needed in \eqref{realization:reference-limit}.
The equations identify their time derivatives.
Finally, the construction of $A$ in
\eqref{s3:reference-def}--\eqref{s3:Piola} and of $p_A$ in
\eqref{reference:pressure-definition} consists of
finite spatial derivatives, vertical integrals, products and division
by the positive height. The reference charts satisfy
\[
 \psi_n-\psi=Y(h_0^{(n)}-h_0)
    +E_\eps\{(b_n-b)-(h_0^{(n)}-h_0)\}.
\]
Their coefficients converge at the required orders. Applying these
operations to the preceding convergences proves the lemma.
\end{proof}

\begin{remark}[Regularity of the reference and its anchor]
\label{s6:reference-anchor}
For every $0<T_0<T_f$ and every finite $m$, interpolation of the
low convergence just proved with the higher positive-time bounds of
Proposition~\ref{s3:weighted} gives
\[
 (H_n,\chi_n,b_n)\longrightarrow(H,\chi,b)
             \quad\text{in }C([T_0,T_f];H^m).
\]
The order seven in \eqref{realization:reference-limit} suffices
for the estimates below. In the chart
$\psi=Yh_0+E_\eps(b-h_0)$ the fixed anchor $h_0\in H^9$ does
not evolve. Its regularity still limits the available derivatives
of the map and of the pulled-back reference flux $A$.
\end{remark}

\subsection{The global solution for natural data}

\begin{theorem}[Global realization and thin-film tracking]
\label{realization:natural}\label{s5:global-theorem}
Assume the natural data, reference and parameter conditions of
Theorem~\ref{entry:existing}, with the thresholds of
Theorem~\ref{tracking:existing}. There is a global solution of the
original Navier--Stokes equations, with complete capillary traction
and no-slip bottom, whose anchored flux and height satisfy
\begin{align}\label{realization:natural-class}
 U&\in C([0,\infty);H_X^6)\cap L^2(0,\infty;V_X^6),\notag\\
 v=\sqrt\alpha U&\in C_{\rm w}([0,\infty);V),\qquad
 h\in C([0,\infty);H^7),\\
 h-\bar h&\in L^2(0,\infty;H^{15/2}),\qquad
 U(0)=v_0/\sqrt\alpha,\quad h(0)=h_0.\notag
\end{align}
It has the positive-time acceleration and Cartesian regularity
\eqref{regularity:positive-output}. Its reference is the pair
$(A,b)$ determined by this original $h_0$. With the quantities
$b_\eps(\delta)$, $B_\eps$ and $K_\eps$ defined in
Sections~\ref{s4:section}--\ref{s5:section}, it satisfies
\begin{align}\label{realization:global-budgets}
 E_\kappa(T_e)&\le C_K\alpha b_\eps(\delta),\notag\\
 \alpha\|W(T_e)\|_{H_X^6}^2+\|\eta(T_e)\|_{H^7}^2
      &\le C_K\{\delta^2/L+\eps^4(1+L)\},\\
 e^{\beta(T-T_e)}E_\kappa(T)
    +\int_{T_e}^T e^{\beta(s-T_e)}D_\kappa(s)\,\dd s
      &\le C_K\alpha B_\eps,\qquad T\ge T_e.\notag
\end{align}
Both estimates in \eqref{joint2:final-budgets} hold on every
$[T_e,T_f]$, including the sixth-order estimate with bound $CK_\eps$.
The comparisons with the original film are
\eqref{fg2:film-height-low}--\eqref{fg2:film-velocity}.
The constants in these estimates are uniform in $\eps$ and independent
of the additional high norms of the compatible approximations.
\end{theorem}
\begin{proof}
We pass to the equations by compactness at lower orders. We then
recover the pressure gradient integral and differentiate the limiting
equation at the highest horizontal order. This gives strong time
continuity of $v$ in $H_X^6$ and of $h$ in $H^7$, together with weak
time continuity of $v$ in $V$. Finally we pass the two
entrance estimates and the tracking inequalities to the reference
determined by the original height.

\emph{1. Global compatible solutions and compactness.}
Proposition~\ref{realization:density-main} gives compatible data.
For each $n$, Theorem~\ref{s6:posterior-theorem} gives a global
strong solution. The entrance and tracking estimates are uniform in
$\eps$ and common to this sequence. For compactness fix $\eps>0$ and
a finite interval. On its initial portion, \eqref{n2-entry:main-spatial}
and the first form estimate give
\[
 \begin{aligned}
 v^{(n)}&\ \hbox{bounded in }L^\infty H_X^6\cap L^2V_X^6\cap L^\infty V,\\
 \partial_\tau v^{(n)}&\ \hbox{bounded in }L^2H .
 \end{aligned}
\]
In \eqref{pressure:strong} move the mass derivative to the right.
This term belongs to $L^2L^2$, as does the transport density by
\eqref{s4:strong-inertia} and \eqref{n2-entry:main-spatial}.
The $H^7$ bound on the surfaces controls the traction in $L^2H^{1/2}$.
Integration of \eqref{pressure:general-base-estimate} thus bounds
the velocities in $L^2H^2$ and the anchored pressures in $L^2H^1$.
For $0<T_0<T_f$, Lemma~\ref{sr:low-on-strong} gives \eqref{bpt:input}
on $[T_0/2,T_f]$ uniformly in $n$, including intervals containing $T_e$.
Apply Proposition~\ref{regularity:positive} to the compatible
approximations on this interval. The bounds on $[T_0,T_f]$ may
depend on the fixed $\eps$ and $T_0$. The Aubin--Lions lemma
with $H^2\Subset H^1\hookrightarrow L^2$ yields strong compactness
in $L^2H^1$. For uniform-in-time convergence, the $L^\infty V$
bound gives pointwise compactness in $H$, including the vertical
variable. For $\tau_1<\tau_2$,
\[
 \|v^{(n)}(\tau_2)-v^{(n)}(\tau_1)\|_H
 \le|\tau_2-\tau_1|^{1/2}\|\partial_\tau v^{(n)}\|_{L^2H}.
\]
Arzel\`a--Ascoli and interpolation with $L^\infty H_X^6$ give
compactness in $CH_X^p$ for $p<6$, with noninteger orders defined by
horizontal Fourier interpolation. The surface follows by
$\partial_\tau h^{(n)}=\sqrt\alpha Bv^{(n)}$, the bounded mass trace
$B:H\to H^{-1/2}$, convergence of the initial heights and
interpolation with $L^\infty H^7$. A diagonal subsequence on
nested finite intervals therefore satisfies
\begin{equation}\label{realization:compactness}
 v^{(n)}\to v\quad\hbox{in }L^2H^1\cap CH_X^p\ (p<6),\qquad
 h^{(n)}\to h\quad\hbox{in }CH^s\ (s<7).
\end{equation}
The uniform estimates also pass by weak or weak-star compactness
at the top orders, in particular in $L^2V_X^6$ for $v$ and
$L^2H^{15/2}$ for $h-\bar h$ on finite intervals.

Passing to the limit in $\partial_\tau h^{(n)}=\sqrt\alpha Bv^{(n)}$
gives the kinematic equation. Weak closure in $L^2V$ preserves the
bottom condition. The mass and chart coefficients converge strongly
in their lower multiplier norms, and the strong $L^2H^1$ convergence
handles the quadratic velocity products. With the pressure converging
weakly in $L^2H^1$, the Green formula \eqref{pressure:green-eq}
passes to the limit for every smooth bottom-zero vector test, including
tests with nonzero divergence. This recovers the complete traction
before any differentiation at the highest horizontal order.

\emph{2. The pressure integral and the highest horizontal equation.}
On a fixed initial fast-time interval, let $\pi_n$ denote the
traction-normalized pressure in the scaling of
Proposition~\ref{entry:pressure-integral}. That proposition gives a common
bound for
\[
 \sum_{j=0}^5\int\|\partial_X^j\nabla_\eps\pi_n\|_2\,\dd\tau .
\]
To pass this estimate, let $P_m$ be the orthogonal projection onto
$|k|\le m$ horizontal Fourier modes and the first $m$ members of
a fixed orthonormal basis in $Y$. For fixed $m$ and
$0<\tau_0<t$, weak $L^2H^1$ convergence of the pressures implies
\[
 P_m\partial_X^j\nabla_\eps\pi_n
           \rightharpoonup P_m\partial_X^j\nabla_\eps\pi
                   \quad\hbox{in }L^2(\tau_0,t;L^2).
\]
The functional $F\mapsto\int_{\tau_0}^t\|F\|_2\,\dd\tau$ is convex
and continuous on this Hilbert space. Weak lower semicontinuity
gives the bound for the finite projections of the limiting pressure.
Let $m\uparrow\infty$, using Parseval and monotone convergence,
and then let $\tau_0\downarrow0$. This proves the pressure
integral bound on the initial interval.

On later finite intervals Corollary~\ref{tracking:translated-low}
controls the \emph{gradient} of the pressure error in $L^1(H_X^5)$.
With $p=p^{\rm anc}$ in the notation of \eqref{pressure:strong},
Definition~\ref{tracking:fast-objects} and
\eqref{tracking:wall-quantities} give the scaling
\[
 \nabla_\eps(\sqrt\alpha\,p)=
 \nabla_\eps\big[\sqrt\alpha(p-p_A)\big]+\sqrt\alpha\,\nabla_\eps p_A .
\]
The second term is bounded on these intervals by
\eqref{reference:pressure-definition} and the positive-time reference
bounds. The change between fast and slow time contributes only a
fixed factor at fixed $\eps$. The same finite-projection argument
therefore gives the required integral for the limiting pressure.

Apply horizontal difference quotients to the limiting equation
using \eqref{pressure:green-eq}--\eqref{pressure:green-derivative}.
Let $\xi=h-h_0$ and let $\mathbf M_h$ be the operator on $H$ representing
$M_h$. Use the sources of Lemma~\ref{entry:row} at each order $j$
and write $K_{h_0}$ for the frozen surface form. The conservative
version of \eqref{entry:row-equation}, for $0\le j\le6$, is
\begin{equation}\label{realization:actual-row}
 \begin{aligned}
 \partial_\tau(\mathbf M_h\,\partial_X^jv)
   ={}&F_{H,j}+F_{V,j}-a_h(\partial_X^jv,\cdot)\\
      &-\sqrt\alpha K_{h_0}(\partial_X^j\xi,B\,\cdot)
             +(\partial_\tau\mathbf M_h)\partial_X^jv,\\
 \partial_\tau\partial_X^j\xi={}&\sqrt\alpha B(\partial_X^jv).
 \end{aligned}
\end{equation}
In the mass term we write the derivative of the product minus the
derivative of the coefficient acting on $\partial_X^j v$. Moving the
latter to the right gives the plus sign in \eqref{realization:actual-row}
and avoids
any extension of $\mathbf M_h$ to $V^*$. On smooth strip tests
the horizontal product rule gives the finite sums
\eqref{entry:row-full}. The inverse mass calculation there
places at most five horizontal derivatives on $\nabla_\eps\pi$.
Each difference quotient up to those orders converges in the
corresponding $L^1$ space by translation continuity. The viscous
terms use $L^2$ convergence of horizontal differences of the
single limiting field through order six in $V$.

By \eqref{s4:row-point}--\eqref{entry:FV} and
Lemma~\ref{entry:row}, the pressure integral, fixed curvature
density and inertia give $F_{H,j}\in L^1H^*\simeq L^1H$.
Both viscous sums, the top normal strain, the variable curvature
remainder and the lower frozen terms give $F_{V,j}\in L^2V^*$.
These product estimates for the limiting fields require only finite
constants on each finite interval at fixed $\eps$. Indeed the chart
interpolating between the anchor and the current chart has Jacobian
\[
 \partial_Y\bigl(Yh_0+\theta E_\eps(h-h_0)\bigr)
       =(1-\theta)h_0+\theta J,\qquad 0\le\theta\le1,
\]
with a common positive lower bound. Thus all coefficient estimates
along this segment remain finite on later intervals without requiring
the initial smallness of $h-h_0$ there. The principal terms satisfy
\[
 \begin{aligned}
 \|a_h(\partial_X^j v,\cdot)\|_{V^*}&\le C\|\partial_X^j v\|_V,\\
 |K_{h_0}(\partial_X^j\xi,B\Phi)|
 &\le C\|\partial_X^j\xi\|_{H^{3/2}}\|B\Phi\|_{H^{1/2}}
 \le C\|\partial_X^j\xi\|_{H^{3/2}}\|\Phi\|_V .
 \end{aligned}
\]
These belong to $L^2V^*$ since $\partial_X^j v\in L^2V$ and
$\partial_X^j\xi\in L^2H^{3/2}$. Finally
$\partial_\tau h=\sqrt\alpha Bv\in L^\infty H^{11/2}$ by the
normal trace bound following \eqref{bpt:base}. Thus
$\mathbf M_h\in W^{1,\infty}(\mathcal L(H))$ and
$(\partial_\tau\mathbf M_h)\partial_X^jv\in L^\infty H$. These estimates
justify the distributional passage and extension to all $V$ tests.

\emph{3. Strong initial traces and positive-time derivatives.}
The conservative derivative in \eqref{realization:actual-row}
is now in $L^1H+L^2V^*$. Lemma~\ref{realization:mass-trace}
gives $\partial_X^jv\in CH$ for every $j\le6$. The lower convergence in
\eqref{realization:compactness} identifies the initial value
by distributional differentiation in $X$, so $(\partial_X^jv)(0)=\partial_X^jv_0$.
This proves strong time continuity of the limit in $H_X^6$.
We have used no strong convergence of the approximating sequence
in that highest space.
On every finite interval $[0,S]$ we have $v\in L^\infty(0,S;V)\cap C([0,S];H)$.
Approximating each time by times of full measure, weak compactness in
$V$ and continuity in $H$ extend the same $V$ bound to every time.
For any convergent sequence of times the strong $H$ limit then
identifies every weak $V$ cluster point. Hence
$v\in C_{\rm w}([0,S];V)$, including at time zero.

For the surface, the joint energy and kinematics give
\[
 \xi\in L^2H^{15/2},\qquad
 \partial_\tau\xi=\sqrt\alpha Bv\in L^2H^{13/2}.
\]
The Hilbert triple gives $\xi\in CH^7$, with $\xi(0)=0$.
Using again Lemma~\ref{sr:low-on-strong} on $[T_0/2,T_f]$,
the cutoff for the second time derivative \eqref{pt:weighted-result} and
\eqref{s6:pointwise-stokes} give uniform bounds on $[T_0,T_f]$ for
$\partial_T U^{(n)}\in L^\infty H^2\cap L^2H^3$ and
$\partial_T^2 U^{(n)}\in L^\infty H\cap L^2V$.
The $H^2$ bound gives compactness of the values in $H$ and the
bound on $\partial_T^2 U^{(n)}$ gives equicontinuity. Thus
$\partial_T U^{(n)}\to \partial_T U$ in $CH$ there after extraction. Testing
against smooth time functions identifies the derivatives of the limit,
so in particular the value at $T_e>0$ is the actual acceleration.
The Bochner and reconstruction arguments in
Proposition~\ref{regularity:positive} now give its full conclusions
for the limit, including the pressure time trace.

\emph{4. Passage to the limit at $T_e$ and global estimates.}
Lemma~\ref{realization:same-reference} identifies the limit of
the approximating references as the reference of the original
$h_0$. The strong convergence of $\partial_T U^{(n)}$ in $CH$
identifies its value at $T_e$. In addition,
\eqref{realization:reference-limit} and
\eqref{realization:compactness} at horizontal order two give
$W^{(n)}\to W$ in $C([T_e,T_f];H_X^2)$ at fixed $\eps$.
By \eqref{s1:flux},
\[
 \Lambda_\kappa\eta^{(n)}=c_\kappa BW^{(n)}
 \longrightarrow c_\kappa BW=\Lambda_\kappa\eta
                 \quad\text{in }C([T_e,T_f];H^1).
\]
The spatial entrance bounds pass by weak lower semicontinuity.
Thus both entrance estimates in \eqref{realization:global-budgets}
hold for the same reference. To apply the last assertion of
Corollary~\ref{tracking:translated-low}, observe that the surfaces
converge in $CH^6$ by \eqref{realization:compactness}, and their
initial anchors converge in $H^9$ by \eqref{realization:data-limit}.
At each fixed time the lower strong convergence identifies every
weak limit of the uniformly bounded high derivatives. For the
positive quadratic forms $Y_\kappa,Y_6$, including their cross
terms, the cited coefficient continuity gives convergence in
operator norm. Indeed, if $x_n\rightharpoonup x$ in the corresponding
Hilbert space and $\mathcal A_n\to\mathcal A$ in operator norm with
$\mathcal A_n$ symmetric nonnegative, then
\begin{equation}\label{s6:lsc}
 \begin{aligned}
 (\mathcal A x,x)=\|\mathcal A^{1/2}x\|^2
 &\le\liminf_n\|\mathcal A^{1/2}x_n\|^2\\
 &=\liminf_n(\mathcal A_nx_n,x_n).
 \end{aligned}
\end{equation}
The last equality uses boundedness of $x_n$. The same argument
on the time-integrated Hilbert space passes the positive dissipations
on each compact interval, with the fixed exponential weight.
Equivalently the concrete norms in \eqref{joint2:final-budgets}
pass term by term. Let the right endpoint increase
to infinity. The early sixth-order bound and the subsequent
tracking bound, together with reference decay, then give the
two full-time $L^2$ assertions in \eqref{realization:natural-class}.
If $\delta=0$, use the continuous expressions for these bounds
with $\delta_n\downarrow0$. This proves the stated bounds with
the original $\delta$ in every case.

Finally use the identities for the limiting fields
\[
 h-H=\eta+\eps^2\chi,\qquad
 U-A^{(0)}=W+(A-A^{(0)}).
\]
For $T\ge T_e\ge\alpha$, \eqref{s3:leading-profile-error} with $c=1$ bounds
$\eps^2\|\chi\|_{H^7}+\|A-A^{(0)}\|_{H_X^2}$ by
$C\eps^2e^{-\omega_1T}$. The limiting estimates
\eqref{joint2:final-budgets} give \eqref{fg2:tracking-seeds}
for $\eta,W$. Taking $\lambda=\min(\beta/2,\omega_1)$ and using
$\sqrt\alpha=\sqrt{\Rr}\eps^2$ proves both
\eqref{fg2:film-height-low} and \eqref{fg2:film-height-high}.
In \eqref{fg2:leading-transport} the same matrix $R_\phi$ acts
on both fluxes, and its first two horizontal derivatives are
bounded by the lower geometry. The product rule therefore gives
\[
 \frac{\alpha}{\eps}\|R_\phi(z_U-z_{A^{(0)}})\|_{L_Y^2H_X^2}
 \le C\frac{\alpha}{\eps}
       \big(\|W\|_{H_X^2}+\|A-A^{(0)}\|_{H_X^2}\big).
\]
This proves \eqref{fg2:film-velocity} for the natural solution by
the same comparison as in Corollary~\ref{fg2:film-tracking}.
\end{proof}

\subsection{Proofs of the main results}\label{main:proofs}

\phantomsection\label{main:compatible-proof}
\begin{proof}[Proof of Theorem~\ref{s1:posterior}]
Theorem~\ref{s6:posterior-theorem} gives the global compatible solution,
its strong initial traces and the hierarchy \eqref{s6:local-class}.
Theorem~\ref{entry:existing} supplies both entrance estimates.
Applying Theorem~\ref{tracking:existing} on arbitrary finite intervals
and increasing their right endpoints proves
\eqref{s1:entry}--\eqref{s1:global-budgets}.
Corollary~\ref{fg2:film-tracking} gives the two height estimates in
\eqref{s1:surface-tracking}.

For the corrected Cartesian velocity, the exact reconstruction and
the mass part of $E_\kappa$ give
\[
 \begin{aligned}
 u^{\rm phys}\circ F_\phi-u_A\circ F_\phi
       &=\frac\alpha\eps R_\phi z_W,\\
 \|R_\phi z_W\|_{L_Y^2H_X^2}
       &\le C\|W\|_{H_X^2}
        \le C\alpha^{-1/2}E_\kappa^{1/2}.
 \end{aligned}
\]
Here the first inequality is the product rule for zero, one and two
horizontal derivatives; the corresponding derivatives of $R_\phi$
are bounded by the lower geometric norms. Thus
\[
 \|u^{\rm phys}\circ F_\phi-u_A\circ F_\phi\|_{L_Y^2H_X^2}
 \le C\Rr\eps^3e^{-\beta(T-T_e)/2}\sqrt{B_\eps(\delta)},
\]
which is \eqref{s1:velocity-tracking} after decreasing the common
rate if necessary.

The comparisons in \eqref{s6:comparisons} convert
\eqref{sr:late} into \eqref{s1:posterior-decay}, including the
complete pressure. The full-time regularity
\eqref{s1:global-regularity} is \eqref{regularity:global-high}.
Its proof integrates $D_8^{\rm full}$ first on $[0,T_*]$ by the local
class and continuation, and then on $[T_*,\infty)$ by \eqref{sr:late}.
The terms with no time derivatives in \eqref{a6:full-dissipation} are exactly the stated
$H^9$ velocity, $H^8$ pressure and $H^{19/2}$ mean-zero height norms.
The additional initial high norms enter these finite bounds and the
decay amplitude. All entrance and tracking constants retain the
uniformity of Sections~\ref{s4:section}--\ref{s5:section}.
\end{proof}

\phantomsection\label{main:natural-proof}
\begin{proof}[Proof of Theorem~\ref{s1:main}]
Theorem~\ref{realization:natural} constructs compatible initial
approximations, continues each corresponding strong solution globally,
and then passes to the natural initial traces, both entrances and the
integrated tracking estimates. Its same-reference conclusion identifies
$(A,b)$ with the pair determined by the original $h_0$. The theorem
also gives the full-time integrability in \eqref{s1:natural-class}.
The Cartesian product estimate in the preceding proof applies to this
trajectory and proves its velocity tracking bound.

On each $[T_1,T_2]\subset(0,\infty)$,
Proposition~\ref{regularity:positive} supplies the anchored
Cartesian fields. For the Eulerian time derivative taken before
pullback the conversion is
\[
 \begin{aligned}
 u^{\rm phys}\circ F_\phi&=\frac\alpha\eps w^{\rm anc},\\
 (\partial_\tau u^{\rm phys})\circ F_\phi
    &=\frac{\alpha^2}{\eps}
            \bigl(\partial_T w^{\rm anc}
                   -(\partial_T\phi)J^{-1}\partial_Y w^{\rm anc}\bigr),\\
 p^{\rm phys}\circ F_\phi&=\frac\alpha\eps p^{\rm anc}.
 \end{aligned}
\]
The second line follows by differentiating the first at fixed
$(X,Y)$ and subtracting the vertical chart velocity
$\partial_\tau\phi=\alpha\partial_T\phi$. The positive-time estimates control the
quantity in parentheses in $CL^2\cap L^2H^1$. Multiplication by the
displayed fixed parameters therefore proves
\eqref{s1:natural-strong-class}.
\end{proof}

\phantomsection\label{main:film-proof}
\begin{proof}[Proof of the assertions in Remark~\ref{s1:uncorrected}]
Both global solutions are now available. We first extend the $H^3$ comparison to the initial interval.
Write $h(\alpha\tau)$ for the surface in viscous time, and denote
the fixed constant in Definition~\ref{s4:data-definition} by $K_{\mathrm{geom}}$.
For compatible solutions, \eqref{n2-entry:main-spatial} gives
$M_6^{\mathrm{vel}}=\sup_{0\le\tau\le L}\|v(\tau)\|_{H_X^6}
 \le C(\delta+\sqrt{\alpha}L)$.
By \eqref{entry:impulse},
\[
 \sup_{0\le\tau\le L}\|h(\alpha\tau)-h_0\|_{H^3}
 \le C\sqrt{\alpha}\,(M_6^{\mathrm{vel}})^{1/2}
 \bigl(\delta^{1/2}+\alpha^{1/4}K_{\mathrm{geom}}^{1/2}L\bigr)
 \le C\eps^2,
\]
since $\sqrt{\alpha}=\sqrt{\Rr}\eps^2$ and
$\eps L$ is bounded. For the solution of Theorem~\ref{s1:main} this
estimate follows by passing to the limit at fixed $\eps$
using \eqref{realization:data-limit} and \eqref{realization:compactness} with $s=3$.
By \eqref{s1:thin-film} and the uniform $H^9$ bound in Proposition~\ref{s3:weighted},
$\sup_{T\ge0}\|\partial_T H(T)\|_{H^5}\le C$. Thus
\[
 \sup_{0\le T\le T_e}\|H(T)-h_0\|_{H^5}
 \le C\alpha L\le C\eps^2 .
\]
The triangle inequality on $[0,T_e]$ and \eqref{s1:surface-tracking} on $[T_e,\infty)$,
together with $T_e\le1$, give
\[
 \sup_{T\ge0}e^{\lambda T}\|h(T)-H(T)\|_{H^3}
 \le C\eps^2 .
\]

We prove the velocity comparison for both global solutions. Write
$B_\eps=B_\eps(\delta)$ and
$K_\eps=K_\eps(\delta)$. For $T\ge T_e$, set
\[
 I_j(T)=\int_T^\infty\|W(s)\|_{V_X^j}^2\,ds,\qquad
 \mathcal J(T)=\int_T^\infty\|\partial_s W(s)\|_V^2\,ds,
 \qquad D=T-T_e .
\]
Here $\partial_s W$ denotes the slow time derivative at fixed strip coordinates.
The spatial terms in \eqref{s1:mixed-norms}, the dissipation in \eqref{s1:horizontal-norms}, and \eqref{s1:global-budgets} give
\[
 I_2(T)\le C\alpha B_\eps e^{-\beta D},
 \qquad
 I_6(T)\le C K_\eps e^{-\beta D}.
\]
The time derivative in \eqref{s1:mixed-norms} is $c_\kappa \partial_T W$.
Since $\alpha/c_\kappa^2=\Rr/\kappa^2$, \eqref{s1:acceleration} yields
\[
 \mathcal J(T)\le
 C\frac{\Rr}{\kappa^2}B_\eps e^{-\beta D}.
\]

Let $\Pi_N$ be the horizontal Fourier projection onto $|k|\le N$.
At each fixed $N$ horizontal differentiation of the projection is
bounded on $V$, with a bound that may depend on $N$. Thus
$\Pi_N W\in H^1((T_e,\infty);V_X^m)$ for $m\le3$ by the two
time integrals above. Its continuous representative tends to zero
in $V_X^m$ at infinity. For $0\le j\le m$, integration in time and
horizontal periodicity give
\[
\begin{aligned}
 \|\partial_X^j(\Pi_N W)(T)\|_V^2
 &=-2\int_T^\infty
    \big(\partial_X^j(\Pi_N W)(s),
         \partial_X^j\partial_s(\Pi_N W)(s)\big)_V\,\dd s\\
 &=-2(-1)^j\int_T^\infty
    \big(\partial_X^{2j}(\Pi_N W)(s),
                   \partial_s(\Pi_N W)(s)\big)_V\,\dd s .
\end{aligned}
\]
The inner product in \eqref{s1:data-norms} has constant coefficients
in the strip, so horizontal integrations by parts preserve all the
weights in the $V$ norm. Summing in $j$, applying Cauchy--Schwarz
and using contractivity of $\Pi_N$ gives, for $m=1,3$,
\[
 \|\Pi_N W(T)\|_{V_X^m}^2
 \le C_m\left(\int_T^\infty\|W(s)\|_{V_X^{2m}}^2\,\dd s\right)^{1/2}
        \left(\int_T^\infty\|\partial_s W(s)\|_V^2\,\dd s\right)^{1/2}.
\]
The constant is independent of $N$ and $\eps$.
For natural data use \eqref{s1:natural-class}, and for compatible
data use \eqref{s1:global-regularity} and the coordinate change.
The reference flux is continuous for positive times.
The $H$-continuous representative of $W$ on finite intervals starting
at $T_e>0$ identifies each projected trace, including the trace at $T_e$.
Monotone convergence of the Fourier sums therefore gives the same
inequality for $W(T)$ at every $T\ge T_e$. Taking square roots yields
\[
\begin{aligned}
 \|W(T)\|_{V_X^1}
 &\le C_\kappa\eps B_\eps^{1/2}e^{-\beta D/2},\\
 \|W(T)\|_{V_X^3}
 &\le C_\kappa (B_\eps K_\eps)^{1/4}e^{-\beta D/2}.
\end{aligned}
\]
For $s_j(k)=\sum_{\ell=0}^j|k|^{2\ell}$, the inequality
$s_2(k)^2\le C s_1(k)s_3(k)$ allows Cauchy--Schwarz with the same
$V$ weight in each mode. Thus horizontal interpolation gives
\[
\begin{aligned}
 \|W(T)\|_{V_X^2}
 &\le C\|W(T)\|_{V_X^1}^{1/2}\|W(T)\|_{V_X^3}^{1/2}\\
 &\le C_\kappa\eps^{1/2} B_\eps^{3/8}
       K_\eps^{1/8}e^{-\beta D/2}.
\end{aligned}
\]

For $T\ge T_e\ge\alpha$, Lemma~\ref{s3:film-comparison-reference}
with $c=1$ gives
\[
 \|A(T)-A^{(0)}(T)\|_{H_X^2}
 \le C\eps^2 e^{-\omega_1 T}.
\]
Both velocities are reconstructed using the actual chart. By \eqref{fg2:leading-transport},
\[
 (u^{\mathrm{phys}}-u_0^{\mathrm{film}})\circ F_\phi
 =\frac{\alpha}{\eps} R_\phi
       \bigl(z_W+z_{A-A^{(0)}}\bigr).
\]
Using the multiplier bound following \eqref{fg2:leading-transport} and
$\alpha/\eps=\Rr\eps^3$, we obtain
\[
\begin{aligned}
 \frac{\|(u^{\mathrm{phys}}-u_0^{\mathrm{film}})\circ F_\phi
             \|_{L_Y^2H_X^2}}{\Rr\eps^3}
 &\le C\bigl(\|W\|_{V_X^2}+\|A-A^{(0)}\|_{H_X^2}\bigr)\\
 &\le C_\kappa e^{-\lambda D}
    \bigl(\eps^{1/2}B_\eps^{3/8}
          K_\eps^{1/8}+\eps^2\bigr)
\end{aligned}
\]
with $\lambda=\min\{\beta/2,\omega_1\}$. This proves \eqref{s1:leading-velocity-tracking}.
For the comparison with $u_A$, the same argument omits the last
$\eps^2$ term.

The vertical component admits a comparison at its own scale. For
$f=U-A^{(0)}$, \eqref{fg2:leading-transport} gives
\[
 \frac{(u^{\rm phys}_2-u^{\rm film}_{0,2})\circ F_\phi}
      {\Rr\eps^4}=Q_f+(\partial_X\phi/J)P_f .
\]
Since $Q_W=-\int_0^Y\partial_XP_W(X,y)\dd y$, we have
$\|Q_W\|_{L_Y^2H_X^2}\le C\|W\|_{V_X^3}$.
For $A-A^{(0)}$ the weighted estimate
\eqref{s3:leading-profile-error} gives $C\eps^2e^{-\omega_1T}$ for
the first component and $C\eps e^{-\omega_1T}$ for the unweighted
second component in $L_Y^2H_X^2$. To bound the multiplier in the
display, use $|t_q|\le1$, $|\partial_Y t_q|\le C(1+q)$ for the
extension in \eqref{s2:extension}, $q=\eps|k|$. The $H^9$ bound on
$h_0$ and uniform $H^7$ bound on $h$ control $\partial_X\phi,J$ and their
first two horizontal derivatives in $L^\infty$. Since $J$ is bounded
below, the same bounds hold for $\partial_X\phi/J$. Consequently
\begin{equation}\label{s6:vertical-limit}
 \frac{\|(u^{\rm phys}_2-u^{\rm film}_{0,2})\circ F_\phi\|_{L_Y^2H_X^2}}
      {\Rr\eps^4}
 \le C_\kappa e^{-\lambda(T-T_e)}
       \big[(B_\eps K_\eps)^{1/4}+\eps\big].
\end{equation}
For fixed admissible $\delta$, \eqref{s1:budgets} gives
$B_\eps\to\delta^2$ and $K_\eps\to0$, so both normalized errors
and the $H^7$ error in \eqref{s1:surface-tracking} vanish uniformly
on $[T_e,\infty)$.

For the cosine data, the bound $h_0/\bar h\ge1/20$ is an initial
bound only. Corollary~\ref{s3:cosines} gives the common
analytical margin in the $H^1$ neighborhood \eqref{s3:example-ball},
and Theorem~\ref{s3:global-film} yields positive thickness.
The separate $H^9$ bound in \eqref{s1:non-small-example} fixes the
uniform reference constants in \eqref{s3:uniform-class}.
\end{proof}

\clearpage\appendix
\section{Spatial Stokes estimates and the local strong solution}\label{a2:appendix}

\subsection{Uniform scaled Stokes recovery}\label{appendix:scaled-stokes}

We prove Proposition~\ref{pressure:general-base} in the chart
$\phi=Yh_0+E_\eps(h-h_0)$. We first record the coefficient and
trace estimates used here and in Appendix~\ref{appendix:local-graph}.
In these two proofs $C_K$ may depend on $c_0$ as well as $K$.
Choose the upper bound on $\eps$ as in
Proposition~\ref{s2:form-comparison} for this class.

\begin{lemma}[Multiplication on the scaled half-order trace space]
\label{spatial:half-multiplier}
For $a\in H^1(\mathbb T)$ and $0<\eps\le1$,
$\|ag\|_{H^{1/2}_\eps}\le C\|a\|_{H^1}\|g\|_{H^{1/2}_\eps}$.
\end{lemma}
\begin{proof}
The $L^2$ bound uses $H^1(\mathbb T)\hookrightarrow L^\infty$.
At order one the only extra term in
$\delta_X(ag)=a\delta_X g+\eps a_Xg$ satisfies
\[
 \eps\|a_Xg\|_2\le\eps\|a_X\|_2\|g\|_\infty
 \le C\eps^{1/2}\|a\|_{H^1}\|g\|_{H^1_\eps}
 \le C\|a\|_{H^1}\|g\|_{H^1_\eps}.
\]
Here the scaled one-dimensional Sobolev inequality follows from
$\sum_k(1+\eps^2k^2)^{-1}\le C\eps^{-1}$.
Interpolation between these two bounded multiplication maps gives
$H^{1/2}_\eps$, since their Fourier weights interpolate to
$(1+\eps^2k^2)^{1/2}$. The endpoint constants are uniform in $\eps$.
\end{proof}

For the wall trace we will need a small coefficient on the normal
derivative. For each Fourier mode of $v\in H_\eps^1(\cS)$, set
$\lambda_k=(1+\eps^2k^2)^{1/2}$ and $v_k=\widehat v(k,\cdot)$.
Integrate the derivative of $(1-Y)|v_k|^2$ to find, for $\eta>0$,
\[
 \begin{aligned}
 \lambda_k|v_k(0)|^2
 &\le\lambda_k\|v_k\|_{L_Y^2}^2
       +2\lambda_k\|v_k\|_{L_Y^2}\|v_k'\|_{L_Y^2}\\
 &\le\eta^2\|v_k'\|_{L_Y^2}^2
       +(1+\eta^{-2})\lambda_k^2\|v_k\|_{L_Y^2}^2 .
 \end{aligned}
\]
Summing and taking square roots yields
\begin{equation}\label{np:parameter-trace}
 \|v|_0\|_{H_\eps^{1/2}}
 \le\eta\|v_Y\|_2+C_\eta(\|\delta_Xv\|_2+\|v\|_2).
\end{equation}

\begin{proof}[Proof of Proposition~\ref{pressure:general-base}]
We use $u,p,F$ for the scaled vector, pressure and force in
\eqref{pressure:general-base-problem}. Set $w=R_\phi u$ and write
\[
 \mathcal L_\phi u=-JR_\phi^{\mathsf T}\Delta_\phi(R_\phi u),
 \qquad \mathcal L_\phi u+\nabla_\eps p=F .
\]
The pressure estimate will use the weak mixed equation for a general
$F\in L^2$. In particular it must apply to the new force obtained
after subtracting a lift of the traction.

\emph{1. Coefficients and boundary data.}
By \eqref{s2:extension} each scaled derivative of order $m\le3$
of $t_q(Y)e^{ikX}$ is bounded by $C_m(1+q)^m$, $q=\eps|k|$.
Cauchy--Schwarz with $\sum_k(1+k^2)^{-1}<\infty$ gives
\begin{equation}\label{pressure:general-chart-low}
 \sum_{m=1}^3\|\nabla_\eps^m\phi\|_\infty
 \le C\big(\|h_0\|_{H^4}+\|h-h_0\|_{H^4}\big)\le C_K .
\end{equation}
Hence $R_\phi^{\pm1},C_\phi^{\pm1}$ have two bounded scaled
derivatives. For the full form \eqref{pressure:full-form},
the entries \eqref{pressure:three-strains} involve $J,G$ and
their first scaled derivatives. In particular
$G_Y=\delta_XJ$ and $J_Y=-\delta_XG+\beta_0$ from
\eqref{s2:anchor-identities} include the fixed part of the chart.
Taking one scaled horizontal derivative of any product of the
coefficients on the two sides uses at most three scaled derivatives
of $\phi$. Thus for general vectors, including tests of nonzero
divergence,
\begin{equation}\label{s2:full-form-rate}
 |\eps\mathfrak a_\phi^{[1]}(y,\Phi)|
 \le C_K\|y\|_{H_\eps^1}\|\Phi\|_{H_\eps^1}.
\end{equation}

Put $s=\eps h_X$, $\sigma_h=\sqrt{1+s^2}$,
$t_h=(1,s)/\sigma_h$ and $n_h=(-s,1)/\sigma_h$.
The multipliers for $(J-h_0)|_1$ and $(J-h_0)|_0$ are $q\coth q$
and $q/\sinh q$ with value one at zero. They grow at most linearly,
so $J|_1,J|_0$ are bounded in ordinary $H^1$. By $J\ge c_0$,
the same bounds hold for their inverses and for
$R_\phi^{\pm1}|_1,\sigma_h^{\pm1},t_h,n_h$.
Lemma~\ref{spatial:half-multiplier} applied in both directions gives
\begin{equation}\label{pressure:traction-normalization}
 \|g\|_{H_\eps^{1/2}}\asymp_{K,c_0}
 \|\sigma_h g\|_{H_\eps^{1/2}}\asymp_{K,c_0}
 \|\sigma_h(R_\phi|_1)^{\mathsf T}g\|_{H_\eps^{1/2}} .
\end{equation}
These data correspond to the unit normal, the unnormalized normal
and the boundary pairing against a scaled flux test, respectively.

At each fixed $\eps>0$, Proposition~\ref{s2:traction-recovery} at $k=2$
applies to the Cartesian unknowns $w,p$ with data
\[
 \big((JR_\phi^{\mathsf T})^{-1}F,\ 0,\ \sigma_h g\big).
\]
Indeed $(JR_\phi^{\mathsf T})^{-1}\nabla_\eps p=\nabla_\phi p$,
and the scaled and ordinary boundary norms are equivalent at fixed
$\eps$. Here we use the height-chart estimate of
Proposition~\ref{a2:finite-graph} and the change of variables in the
proof of Proposition~\ref{s2:traction-recovery}. They give existence,
uniqueness and $u=R_\phi^{-1}w\in H^2$, $p\in H^1$ at fixed $\eps$.
This regularity justifies the tests below. We derive all uniform
bounds directly in the actual chart.

\emph{2. A general volume force.}
The argument of Lemma~\ref{pressure:mixed} applied to the stationary
equation gives, for smooth fields,
\begin{equation}\label{np:mixed}
 \begin{aligned}
 \operatorname{div}_\eps\!\left[C_\phi^{-1}
              (\nabla_\eps p-F)\right]&=0,\\
 \left[C_\phi^{-1}(\nabla_\eps p-F)\right]_2\big|_0
       &=-\delta_X[(J^{-2}u_{1,Y})|_0] .
 \end{aligned}
\end{equation}
Indeed $C_\phi^{-1}(\nabla_\eps p-F)=R_\phi^{-1}\Delta_\phi w$,
whose second component at the wall equals $-D_1D_2w_1|_0$.
For smooth data the pressure conormal contains $(C_\phi^{-1}F)_2|_0$.
Integrating the difference in \eqref{np:mixed} against $q$ with
$q|_1=0$ cancels this flux and yields
\begin{equation}\label{s2:general-force}
 \int_\cS C_\phi^{-1}\nabla_\eps p\cdot\nabla_\eps q
  =\int_\cS C_\phi^{-1}F\cdot\nabla_\eps q
   +\big\langle\delta_X[(J^{-2}u_{1,Y})|_0],q|_0\big\rangle .
\end{equation}

For $F\in L^2$ one can verify the identity without defining its trace.
Put $\omega=D_2w_1-D_1w_2\in H^1$. Since $D_1,D_2$ commute and
$\operatorname{div}_\phi w=0$,
\[
 \Delta_\phi w=(D_2\omega,-D_1\omega),\qquad
 R_\phi^{-1}\Delta_\phi w=(\omega_Y,-\delta_X\omega).
\]
Pairing this last vector with $\nabla_\eps q$ for smooth $q$ gives
$-\int_\TT\omega|_0\,\delta_X(q|_0)$ by integration by parts.
Here $D_1 w_2|_0=0$ and $\omega|_0=(J^{-2}u_{1,Y})|_0$.
This gives the stated positive sign in the dual pairing. Its
continuity follows from
\begin{equation}\label{np:bottom}
 \begin{aligned}
 \|\delta_X[(J^{-2}u_{1,Y})|_0]\|_{H_\eps^{-1/2}}
 &\le\|(J^{-2}u_{1,Y})|_0\|_{H_\eps^{1/2}}
 \le C_K\|u_Y|_0\|_{H_\eps^{1/2}} .
 \end{aligned}
\end{equation}
The first inequality uses $\eps^2k^2/\lambda_k\le\lambda_k$ and
the second uses Lemma~\ref{spatial:half-multiplier}.
Thus \eqref{s2:general-force} holds for every $H^1$ test with
zero top trace. This calculation used only the bottom condition.

\emph{3. Zero traction.}
Suppose $g=0$. By the full stress formula
\eqref{pressure:green-eq} with zero top load,
\[
 \mathfrak a_\phi(u,\Phi)-\int_\cS p\operatorname{div}_\eps\Phi
 =\int_\cS F\cdot\Phi,\qquad \Phi|_0=0 .
\]
Use first $u$ and then $-\delta_X^2u$ as tests. For the second
identity one may first take $-d_{-s'}d_{s'}u$ with
$d_{s'}=\eps(\mathsf T_{s'}-1)/s'$ and
$\mathsf T_{s'}u(X,Y)=u(X+s',Y)$. It is an admissible solenoidal
test. Moving one difference onto the coefficients and $u$, we can
pass to the limit since $d_{s'}u\to\delta_Xu$ in $H^1$ and
$d_{-s'}d_{s'}u\to\delta_X^2u$ in $L^2$. We get
\[
 \begin{aligned}
 c_K\|u\|_{H_\eps^1}^2
 &\le\mathfrak a_\phi(u,u)\le\|F\|_2\|u\|_2 ,\\
 c_K\|\delta_Xu\|_{H_\eps^1}^2
 &\le\mathfrak a_\phi(\delta_Xu,\delta_Xu)
  =-\int_\cS F\cdot\delta_X^2u
      -\eps\mathfrak a_\phi^{[1]}(u,\delta_Xu)\\
 &\le\big(\|F\|_2+C_K\|u\|_{H_\eps^1}\big)
                                  \|\delta_Xu\|_{H_\eps^1}.
 \end{aligned}
\]
The lower bounds use \eqref{s2:coercivity}, and the last term uses
\eqref{s2:full-form-rate}. Hence
\begin{equation}\label{np:tangential-graph}
 \|u\|_{H_\eps^1}+\|\delta_Xu\|_{H_\eps^1}\le C_K\|F\|_2 .
\end{equation}

The top pressure is given by \eqref{pressure:normal-strain}.
Use the multiplier bound, the trace estimate \eqref{s2:trace-mode}
and the product rule to obtain
\begin{equation}\label{np:top}
 \begin{aligned}
 p^\top:=p|_1&=-2\sigma_h^{-1}t_h\cdot\delta_X(w|_1),\\
 \|p^\top\|_{H_\eps^{1/2}}
 &\le C_K\|\delta_X(R_\phi u)\|_{H_\eps^1}\\
 &\le C_K(\|\delta_Xu\|_{H_\eps^1}+\|u\|_{H_\eps^1})
 \le C_K\|F\|_2 .
 \end{aligned}
\end{equation}
The flat lift in Lemma~\ref{pressure:mixed} satisfies
$\|\nabla_\eps Lp^\top\|_2\le\|p^\top\|_{H_\eps^{1/2}}$,
since $b(\eps|k|)^2\le\lambda_k$. Take $q=p-Lp^\top$ in
\eqref{s2:general-force}. The bottom trace of $q$ costs only
$\|\nabla_\eps q\|_2$, as in \eqref{s2:zero-top-trace}.
It follows from \eqref{np:bottom} that
\[
 c_K\|\nabla_\eps q\|_2^2
 \le C_K\big(\|F\|_2+\|\nabla_\eps Lp^\top\|_2
           +\|u_Y|_0\|_{H_\eps^{1/2}}\big)\|\nabla_\eps q\|_2 .
\]
Add back the lift, then apply \eqref{np:parameter-trace} to $u_Y$.
By \eqref{np:tangential-graph} we obtain
\begin{equation}\label{np:pressure-absorption}
 \begin{aligned}
 \|\nabla_\eps p\|_2
 &\le C_K\big(\|F\|_2+\|u_Y|_0\|_{H_\eps^{1/2}}\big)\\
 &\le C_K\eta\|u_{YY}\|_2+C_{K,\eta}\|F\|_2 .
 \end{aligned}
\end{equation}

\emph{4. The normal derivative.}
To identify the coefficients also needed in the localized estimate,
write $(\partial_1,\partial_2)=(\delta_X,\partial_Y)$ and
$D_i=\sum_a m_{ia}\partial_a$ with
\[
 m=\begin{pmatrix}1&-G/J\\0&1/J\end{pmatrix},\quad
 H_{ab}=\sum_i m_{ia}m_{ib},\qquad d_b=\sum_i D_i m_{ib}.
\]
Then $\Delta_\phi=\sum_{a,b}H_{ab}\partial_a\partial_b+
\sum_b d_b\partial_b$. In particular
\begin{equation}\label{s2:viscous-expansion}
 \begin{aligned}
 \mathcal L_\phi u
 &=-C_\phi\delta_X^2u
       +2(G/J)C_\phi\delta_Xu_Y
       -\frac{1+G^2}{J^2}C_\phi u_{YY}
       +\sum_b B_b\partial_bu+A_0u,\\
 A_{ab}&=-H_{ab}C_\phi,\qquad A_0=-JR_\phi^{\mathsf T}\Delta_\phi R_\phi,\\
 B_b&=-JR_\phi^{\mathsf T}
      \left(2\sum_a H_{ab}\partial_a R_\phi+d_bR_\phi\right).
 \end{aligned}
\end{equation}
Here $\sum_{a,b}A_{ab}\partial_a\partial_bu$ is the displayed
second-order part. All coefficients are bounded by
\eqref{pressure:general-chart-low}. Fix $M=M(K,c_0)$ bounding
the norm of the inverse of the positive normal coefficient,
\[
 -A_{22}=\frac{1+G^2}{J^2}C_\phi,\qquad
 (-A_{22})^{-1}=\frac{J^2}{1+G^2}C_\phi^{-1}.
\]
The equation gives
\[
 \begin{aligned}
 \|u_{YY}\|_2
 &\le M\|\nabla_\eps p\|_2
  +C_K\big(\|F\|_2+\|\delta_Xu\|_{H_\eps^1}+\|u\|_{H_\eps^1}\big)\\
 &\le MC_K\eta\|u_{YY}\|_2+C_{K,\eta}\|F\|_2 .
 \end{aligned}
\]
Choose $\eta>0$ with $MC_K\eta\le1/2$. After absorption, use
\eqref{np:pressure-absorption} again and integrate vertically from
$p^\top$ to bound $\|p\|_2\le\|p^\top\|_2+\|p_Y\|_2$. Together
with \eqref{np:tangential-graph} this proves
\begin{equation}\label{np:graph-zero}
 \|u\|_{H_\eps^2}+\|p\|_{H_\eps^1}\le C_K\|F\|_2
 \qquad (g=0).
\end{equation}

\emph{5. The complete traction.}
The normal and tangential parts can be lifted separately.
Let $r=1-Y$, let $\zeta(r)$ be smooth, equal to one near zero and
supported in $0\le r<1/2$, and let $\Lambda_\eps$ have symbol
$\lambda_k$. Define
\begin{equation}\label{s2:traction-lift}
 \begin{gathered}
 \beta=-(J|_1)^2\sigma_h^{-2}(g\cdot t_h),\qquad
 \psi_g=\tfrac12r^2\zeta(r)e^{-r\Lambda_\eps}\beta,\\
 u_g=(\partial_Y\psi_g,-\delta_X\psi_g),\qquad
 p_g=L(g\cdot n_h).
 \end{gathered}
\end{equation}
Then $\operatorname{div}_\eps u_g=0$, $u_g$ vanishes on both boundaries
and $u_{g,Y}|_1=(\beta,0)$. For $w_g=R_\phi u_g$, the tangential
derivative vanishes at the top, while
\[
 \partial_n w_g|_1
 =\frac{\sigma_h}{J|_1}\,\partial_Y w_g|_1
 =\frac{\sigma_h^2}{(J|_1)^2}\beta\,t_h .
\]
Since the trace of $w_g$ is zero, the tangential derivative
vanishes. Its normal derivative is tangential by the preceding
identity, so $(\nabla_\phi w_g)^{\mathsf T}n_h=0$.
Thus $\mathbb D_\phi w_g\,n_h=\partial_n w_g$ there. The use of
the actual top Jacobian in \eqref{s2:traction-lift} gives
$(p_g I-\mathbb D_\phi w_g)n_h=(g\cdot n_h)n_h+(g\cdot t_h)t_h=g$.

For $a+b\le3$, change variables to $s'=\lambda_k r$ in the square
integral of a mode. The factor $r^2e^{-\lambda_k r}$ becomes
$\lambda_k^{-2}(s')^2e^{-s'}$, each derivative costs at most
$\lambda_k$ and derivatives of $\zeta$ are bounded. Hence
\[
 \|\widehat{\delta_X^a\partial_Y^b\psi_g}(k,\cdot)\|_{L_Y^2}^2
 \le C\lambda_k^{2(a+b)-5}|\widehat\beta(k)|^2 .
\]
At $a+b=3$ the squared weight is $\lambda_k$, precisely the weight
in the squared $H_\eps^{1/2}$ norm of $\beta$. The estimate for $L$, vertical
integration and Lemma~\ref{spatial:half-multiplier} now give
\[
 \begin{aligned}
 \|u_g\|_{H_\eps^2}+\|p_g\|_{H_\eps^1}
 &\le C(\|\beta\|_{H_\eps^{1/2}}+\|g\cdot n_h\|_{H_\eps^{1/2}})
 \le C_K\|g\|_{H_\eps^{1/2}},\\
 \|\mathcal L_\phi u_g+\nabla_\eps p_g\|_2
 &\le C_K\|g\|_{H_\eps^{1/2}}
 \end{aligned}
\]
by \eqref{s2:viscous-expansion}. Apply \eqref{np:graph-zero}
to $u-u_g,p-p_g$ with force $F-\mathcal L_\phi u_g-\nabla_\eps p_g$.
Adding the lift proves \eqref{pressure:general-base-estimate}.

For the reference surface in
Corollary~\ref{pressure:reference-geometry}, linearity gives
$\phi=Yh_0+E_\eps(b+\eta-h_0)$. With $e_0\le1$ as in that corollary,
the height and Jacobian are bounded below by $c_0/2$ and the joint
norm bound is at most $K+1$. This proves the reference estimate with
the stated uniform dependence.
\end{proof}

\subsection{Recovery near the wall with a single cutoff}
\label{appendix:local-graph}

In this subsection $\chi=\chi^{\mathrm{wall}}$ is the wall cutoff
of Lemma~\ref{pressure:observation}. The acceleration in
Proposition~\ref{pressure:local-graph} is controlled only after
multiplication by $\chi$. The tests $-\chi^2\delta_X^2u$ and
$\chi^2(p-c)$ leave one factor of $\chi$ on the force. The velocity
test has nonzero divergence, so its pressure pairing costs one
undifferentiated pressure on the support of $\chi'$.

\begin{lemma}[Localized second derivatives]\label{s2:local-second}
In the chart of Proposition~\ref{pressure:general-base}, let
$u\in H^2$, $p\in H^1$ solve
\[
 \mathcal L_\phi u+\nabla_\eps p=F,\qquad
 \operatorname{div}_\eps u=0,\qquad u|_0=0 .
\]
For $\chi$ as in Lemma~\ref{pressure:observation} and any spatial
constant $c$,
\begin{equation}\label{ls:base}
 \begin{aligned}
 &\|\chi\delta_X^2u\|_2+\|\chi\delta_Xu_Y\|_2
    +\|\chi u_{YY}\|_2+\|\chi\nabla_\eps p\|_2\\
 &\qquad\le C_{K,c_0,\chi}
   \big(\|\chi F\|_2+\|u\|_{H_\eps^1}+\|\chi'(p-c)\|_2\big).
 \end{aligned}
\end{equation}
The same estimate holds on $S_a=\TT\times(0,a)$, $a=2/3$, with
$u\in H^2(S_a)$, $p\in H^1(S_a)$, $F\in L^2(S_a)$ and all bulk norms
taken on $S_a$. No boundary condition is required at $Y=a$.
\end{lemma}
\begin{proof}
\emph{1. The horizontal test.}
Write $v=\delta_Xu$ and test with $\Phi=-\chi^2\delta_X^2u$.
More precisely, use the periodic difference quotient tests
$-\chi^2 d_{-s'}d_{s'}u$ of \eqref{np:tangential-graph}. Horizontal
differences commute with $\chi$ and preserve $S_a$. Before passage to
the limit these tests vanish at the wall and near the upper edge, so
we may apply the full Green formula of Lemma~\ref{pressure:green}.
Passing to the limit gives
\[
 \mathfrak a_\phi(u,-\chi^2\delta_X^2u)
  -\int_\cS p\operatorname{div}_\eps(-\chi^2\delta_X^2u)
  =-\int_\cS F\cdot\chi^2\delta_X^2u .
\]
On the left the viscous term is understood after horizontal
integration by parts. With all three entries of
\eqref{pressure:three-strains}, we obtain
\begin{align*}
 \mathfrak a_\phi(u,-\chi^2\delta_X^2u)
 &=\mathfrak a_\phi(v,\chi^2v)
      +\eps\mathfrak a_\phi^{[1]}(u,\chi^2v),\\
 |\eps\mathfrak a_\phi^{[1]}(u,\chi^2v)|
 &\le C_K\|u\|_{H_\eps^1}\|\chi^2v\|_{H_\eps^1}
 \le C_{K,\chi}\|u\|_{H_\eps^1}\|\chi v\|_{H_\eps^1}.
\end{align*}
The estimate follows from \eqref{s2:full-form-rate} and
$\chi^2v=\chi(\chi v)$.

For the principal term let $\mathscr E_\phi v=\mathbb D_\phi(R_\phi v)$
and set
\[
 B_\chi(v)=(R_\phi v)\otimes\nabla_\phi\chi+
               \nabla_\phi\chi\otimes(R_\phi v),\qquad
 \nabla_\phi\chi=J^{-1}(-G,1)\chi'.
\]
The product rule gives
\[
 \mathscr E_\phi(\chi v)=\chi\mathscr E_\phi v+B_\chi(v),
 \qquad
 \mathscr E_\phi(\chi^2v)=\chi^2\mathscr E_\phi v+2\chi B_\chi(v).
\]
Expanding the square cancels the two cross terms in the difference,
so
\begin{equation}\label{s2:cutoff-strain}
 \begin{aligned}
 \mathfrak a_\phi(v,\chi^2v)
 &=\mathfrak a_\phi(\chi v,\chi v)
       -\tfrac12\int_\cS J|B_\chi(v)|^2\\
 &\ge\mathfrak a_\phi(\chi v,\chi v)-C_{K,\chi}\|v\|_2^2 .
 \end{aligned}
\end{equation}
For $W\circ F_\phi=R_\phi(\chi v)$, the Cartesian field $W$ vanishes
on the top and the bottom. Integrating the cross products
$\partial_i W_j\,\partial_j W_i$ by parts twice and using
periodicity on the sides gives
\[
 \begin{aligned}
 \mathfrak a_\phi(\chi v,\chi v)
 &=\frac{\eps}{4\pi}\int_{\Omega_h^{\rm phys}}|\mathbb D W|^2\\
 &=\frac{\eps}{2\pi}\int_{\Omega_h^{\rm phys}}
                \big(|\nabla W|^2+|\operatorname{div} W|^2\big)
 \ge c_K\|\chi v\|_{H_\eps^1}^2 .
 \end{aligned}
\]
The last step uses vertical Poincar\'e, the change of variables
\eqref{s2:geometry} and the first derivative bounds for $R_\phi^{-1}$
in \eqref{pressure:general-chart-low}. This argument allows
$\operatorname{div}_\eps(\chi v)$ to be nonzero.

Since $\operatorname{div}_\eps u=0$,
$\operatorname{div}_\eps\Phi=-2\chi\chi'\delta_X^2u_2$.
Periodicity eliminates $c$ for every $Y$. Hence
\begin{equation}\label{s2:cutoff-pairing}
 \begin{aligned}
 -\int_\cS p\operatorname{div}_\eps\Phi
 &=2\int_\cS\chi'(p-c)\,\chi\delta_X^2u_2,\\
 \left|-\int_\cS p\operatorname{div}_\eps\Phi\right|
    +\left|\int_\cS F\cdot\Phi\right|
 &\le\big(2\|\chi'(p-c)\|_2+\|\chi F\|_2\big)
                       \|\chi\delta_X^2u\|_2 .
 \end{aligned}
\end{equation}
Use $\|\chi\delta_X^2u\|_2\le\|\chi v\|_{H_\eps^1}$.
Combining with \eqref{s2:cutoff-strain} gives
\[
 \begin{aligned}
 c_K\|\chi v\|_{H_\eps^1}^2
 &\le C_{K,\chi}\|u\|_{H_\eps^1}^2\\
 &\quad+\big(C_{K,\chi}\|u\|_{H_\eps^1}
       +2\|\chi'(p-c)\|_2+\|\chi F\|_2\big)\|\chi v\|_{H_\eps^1}.
 \end{aligned}
\]
Absorb $\tfrac12 c_K\|\chi v\|_{H_\eps^1}^2$ by Young's inequality.
Since $\chi\delta_Xu_Y=(\chi v)_Y-\chi'v$, this proves
\begin{equation}\label{s2:local-tangential}
 \begin{aligned}
 &\|\chi\delta_Xu\|_{H_\eps^1}
          +\|\chi\delta_X^2u\|_2+\|\chi\delta_Xu_Y\|_2\\
 &\qquad\le C_{K,\chi}
       \big(\|\chi F\|_2+\|u\|_{H_\eps^1}+\|\chi'(p-c)\|_2\big).
 \end{aligned}
\end{equation}

\emph{2. The pressure test.}
Take $q=\chi^2(p-c)$ in \eqref{s2:general-force} and put
$a=\chi(p-c)$. Both fields vanish at the top, while $q|_0=a|_0$.
The two product rules are
\[
 \chi\nabla_\eps p=\nabla_\eps a-\chi'(p-c)e_2,\qquad
 \nabla_\eps q=\chi\big(\nabla_\eps a+\chi'(p-c)e_2\big).
\]
By symmetry the mixed terms cancel, giving
\begin{equation}\label{s2:cutoff-pressure}
 \begin{aligned}
 \int_\cS C_\phi^{-1}\nabla_\eps p\cdot\nabla_\eps q
 &=\int_\cS C_\phi^{-1}\nabla_\eps a\cdot\nabla_\eps a
          -\int_\cS(C_\phi^{-1})_{22}|\chi'(p-c)|^2 ,\\
 \left|\int_\cS C_\phi^{-1}F\cdot\nabla_\eps q\right|
 &\le C_K\|\chi F\|_2
       \big(\|\nabla_\eps a\|_2+\|\chi'(p-c)\|_2\big).
 \end{aligned}
\end{equation}
For the remaining term use the trace bound for zero top data in
\eqref{s2:zero-top-trace}. Since $\chi(0)=1$,
\[
 \begin{aligned}
 \big|\langle\delta_X[(J^{-2}u_{1,Y})|_0],q|_0\rangle\big|
 &\le\|\delta_X[(J^{-2}u_{1,Y})|_0]\|_{H_\eps^{-1/2}}
                          \|a|_0\|_{H_\eps^{1/2}}\\
 &\le C_K\|(\chi u_Y)|_0\|_{H_\eps^{1/2}}\|\nabla_\eps a\|_2
 \end{aligned}
\]
by \eqref{np:bottom}. Combining these bounds and absorbing half the
elliptic lower bound $c_K\|\nabla_\eps a\|_2^2$ yields
\[
 \begin{aligned}
 \|\chi\nabla_\eps p\|_2
 &\le\|\nabla_\eps a\|_2+\|\chi'(p-c)\|_2\\
 &\le C_K\big(\|\chi F\|_2+\|\chi'(p-c)\|_2
                   +\|(\chi u_Y)|_0\|_{H_\eps^{1/2}}\big).
 \end{aligned}
\]
In \eqref{np:parameter-trace} the normal derivative of $\chi u_Y$
is $\chi u_{YY}+\chi'u_Y$, and its scaled horizontal derivative is
$\chi\delta_Xu_Y$. Thus
\[
 \|(\chi u_Y)|_0\|_{H_\eps^{1/2}}
 \le\eta\|\chi u_{YY}\|_2+
 C_{\chi,\eta}(\|u\|_{H_\eps^1}+\|\chi\delta_Xu_Y\|_2).
\]
Given $\nu>0$, take $\eta$ with $C_K\eta\le\nu$. Substitution of
\eqref{s2:local-tangential} gives
\begin{equation}\label{s2:local-pressure}
 \begin{aligned}
 \|\chi\nabla_\eps p\|_2
 &\le \nu\|\chi u_{YY}\|_2\\
 &\quad+C_{K,\chi,\nu}
   \big(\|\chi F\|_2+\|u\|_{H_\eps^1}+\|\chi'(p-c)\|_2\big).
 \end{aligned}
\end{equation}

\emph{3. The second normal derivative.}
Multiply the equation by $\chi$ and use
\eqref{s2:viscous-expansion} with the same inverse bound $M$.
Then
\[
 \begin{aligned}
 \|\chi u_{YY}\|_2
 &\le M\|\chi\nabla_\eps p\|_2+C_K\big(\|\chi F\|_2
        +\|\chi\delta_X^2u\|_2+\|\chi\delta_Xu_Y\|_2
        +\|u\|_{H_\eps^1}\big)\\
 &\le M\nu\|\chi u_{YY}\|_2+C_{K,\chi,\nu}
     \big(\|\chi F\|_2+\|u\|_{H_\eps^1}+\|\chi'(p-c)\|_2\big).
 \end{aligned}
\]
Here we used \eqref{s2:local-tangential} and
\eqref{s2:local-pressure}. With $M$ fixed choose $M\nu\le1/2$
and the corresponding $\eta$ in the trace estimate. Absorb the
first term and return to those two inequalities to obtain
\eqref{ls:base}. Throughout the argument the force carries the
original $\chi$, including where $\chi'$ is nonzero.
On $S_a$ both tests vanish near $Y=a$, so neither the horizontal
test nor the vorticity calculation contributes a boundary term
there. For the trace estimates extend $\chi u_Y$ and $\chi(p-c)$
by zero above $a$ and apply \eqref{np:parameter-trace} and
\eqref{s2:zero-top-trace} on the full strip.
\end{proof}

\begin{proof}[Proof of Proposition~\ref{pressure:local-graph}]
At a fixed time let $0\le j\le6$. Since the divergence and wall
conditions have constant coefficients, $u=\partial_X^jz$ satisfies
both conditions of Lemma~\ref{s2:local-second}. Its equation,
with $p=\partial_X^j\pi$, is
\begin{equation}\label{ls:localized-force}
 \begin{aligned}
 \mathcal L_\phi u+\nabla_\eps p&=F_j,\\
 F_j&=\partial_X^j(f-C_\phi z_\tau)
                -[\partial_X^j,\mathcal L_\phi]z .
 \end{aligned}
\end{equation}
We need only $\chi F_j$ and the ordinary pressure term
$\chi'(\partial_X^j\pi-c)$.
Suppose the right side of \eqref{pressure:local-graph-eq} is
finite, with $V_6,G_5$ as in
Lemma~\ref{pressure:observation}. The following local regularity
suffices to justify these operations for $0\le j\le6$:
\begin{equation}\label{A:local-strip}
 \partial_X^j z\in H^2(S_a),\qquad
 \partial_X^j\pi\in H^1(S_a),\qquad
 \partial_X^j f,\ \partial_X^j z_\tau\in L^2(S_a).
\end{equation}
Differentiate on $S_a$ and apply the local version of \eqref{ls:base}.
For example, $H^8(S_a)\times H^7(S_a)$ suffices for the velocity
and pressure. No top trace of the differentiated pair is needed.

\emph{1. The coefficients on the support of $\chi$.}
For $q=\eps|k|\ge1$, $Y\le3/4$ and $m\le3$,
each scaled derivative of order $m$ of $t_q(Y)e^{ikX}$ is
bounded by $C_m(1+q)^me^{-q/4}$. The bound for $q\le1$ follows
from $\sinh q\ge q$ and $t_0(Y)=Y$. By Parseval and one horizontal
embedding, as in \eqref{pressure:geometry-bounds}, we have on
this substrip
\begin{equation}\label{ls:localized-coeff}
 \begin{aligned}
 \|\partial_X^a\nabla_\eps^mE_\eps\xi\|_{L_Y^\infty L_X^2}
 &\le C_m\|\xi\|_{H^7}, &&0\le a\le7,\\
 \|\partial_X^a\nabla_\eps^mE_\eps\xi\|_\infty
 &\le C_m\|\xi\|_{H^7}, &&0\le a\le6 .
 \end{aligned}
\end{equation}
For the fixed term $Yh_0$ all derivatives of total order at most
eight are bounded in $L^\infty$. Among the derivatives with at most
six ordinary and three scaled differentiations, only
\[
 \partial_X^6\delta_X^3(Yh_0)=\eps^3Y\partial_X^9h_0
\]
can require nine derivatives of $h_0$. It is bounded in
$L_Y^\infty L_X^2$.

In \eqref{s2:viscous-expansion} the matrices $A_{ab}$ and
$C_\phi$ depend only on first derivatives of $\phi$.
Each $B_b$ uses at most second derivatives, while
$A_0=-JR_\phi^{\mathsf T}\Delta_\phi R_\phi$ is linear in third
derivatives with additional products of second derivatives.
Indeed $\partial_a\partial_b R_\phi$ is a sum of derivatives of
$R_\phi$ as a function of $(J,G)$ times either
$\partial_a\partial_b(J,G)$ or a product of two first derivatives
of $(J,G)$. The lower bound on $J$ and the preceding estimates give
\begin{equation}\label{ls:localized-sup}
 \begin{aligned}
 \sum_{r=0}^6\|\partial_X^r(A_{ab},B_b,C_\phi)\|_\infty
 &+\sum_{r=0}^5\|\partial_X^r A_0\|_\infty\\
 &+\|\partial_X^6 A_0\|_{L_Y^\infty L_X^2}\le C_K
 \qquad (Y\le3/4).
 \end{aligned}
\end{equation}

\emph{2. The commutator and acceleration.}
With $(\partial_1,\partial_2)=(\delta_X,\partial_Y)$, expand
\[
 \begin{aligned}
 [\partial_X^j,\mathcal L_\phi]z
 &=\sum_{r=1}^j\binom jr\bigg\{
    \sum_{a,b}(\partial_X^rA_{ab})\partial_a\partial_b\partial_X^{j-r}z\\
 &\hspace{20mm}
   +\sum_b(\partial_X^r B_b)\partial_b\partial_X^{j-r}z
   +(\partial_X^r A_0)\partial_X^{j-r}z\bigg\}.
 \end{aligned}
\]
Since $j-r+1\le6$ for $r\ge1$, the terms with at least one
horizontal derivative in the principal part obey
\[
 \begin{aligned}
 \|\chi\delta_X^2\partial_X^{j-r}z\|_2
 &=\eps\|\chi\delta_X\partial_X^{j-r+1}z\|_2\le\eps V_6,\\
 \|\chi\delta_X\partial_X^{j-r}z_Y\|_2
 &=\eps\|\chi\partial_X^{j-r+1}z_Y\|_2\le\eps V_6 .
 \end{aligned}
\]
The double normal term is bounded by
$C_K\|\chi\partial_X^{j-r}z_{YY}\|_2$, of strictly lower horizontal
order. The first and zeroth order terms cost $C_K V_6$ by
\eqref{ls:localized-sup}, except when all six derivatives fall on
$A_0$. In that case the velocity is undifferentiated, and
\begin{equation}\label{s2:ninth-derivative}
 \begin{aligned}
 \|\chi(\partial_X^6 A_0)z\|_2
 &\le\|\chi\partial_X^6 A_0\|_{L_Y^\infty L_X^2}
             \|z\|_{L_Y^2 L_X^\infty}\\
 &\le C_K\|z\|_{H_X^1}\le C_K V_6 .
 \end{aligned}
\end{equation}
Thus
\begin{equation}\label{s2:local-commutator}
 \|\chi[\partial_X^j,\mathcal L_\phi]z\|_2
 \le C_K\left(V_6+\sum_{\ell=0}^{j-1}
                      \|\chi\partial_X^\ell z_{YY}\|_2\right).
\end{equation}
For the mass term all coefficients are bounded pointwise on the
support of $\chi$, so
\begin{equation}\label{ls:acceleration-cutoff}
 \begin{aligned}
 \|\chi\partial_X^j(C_\phi z_\tau)\|_2
 &\le \sum_{r=0}^j\binom jr
      \|(\partial_X^r C_\phi)\chi\partial_X^{j-r}z_\tau\|_2\\
 &\le C_K\sum_{r=0}^j\|\chi\partial_X^r z_\tau\|_2 .
 \end{aligned}
\end{equation}
No derivative of $\chi$ multiplies an acceleration.

\emph{3. The pressure remainder and the induction.}
Use the spatial mean $\bar\pi=\int_\cS\pi$ as the test constant
when $j=0$, and zero for $j\ge1$. Ordinary Poincar\'e on the fixed
strip, followed by $\delta_X=\eps\partial_X$, gives
\begin{equation}\label{ls:pressure-cutoff}
 \begin{aligned}
 \|\chi'(\pi-\bar\pi)\|_2
 &\le C_\chi(\|\partial_X\pi\|_2+\|\pi_Y\|_2)
 \le C_\chi\eps^{-1}G_5,\\
 \|\chi'\partial_X^j\pi\|_2
 &\le C_\chi\eps^{-1}\|\delta_X\partial_X^{j-1}\pi\|_2
 \le C_\chi\eps^{-1}G_5,\qquad 1\le j\le6 .
 \end{aligned}
\end{equation}
This is the only negative power of $\eps$ in the recovery.
The subtraction takes place in the tests alone and preserves the
pressure fixed by the complete traction.

Insert \eqref{ls:localized-force} and
\eqref{s2:local-commutator}--\eqref{ls:pressure-cutoff} into
\eqref{ls:base}. Since $\|\partial_X^jz\|_{H_\eps^1}\le V_6$,
\begin{equation}\label{s2:wall-induction}
 \begin{aligned}
 \|\chi\partial_X^jz_{YY}\|_2
 &\le C_{K,\chi}\bigg(\sum_{r=0}^j\|\chi\partial_X^r z_\tau\|_2
                  +\|\chi f\|_{H_X^j}+V_6\\
 &\hspace{29mm}+\eps^{-1}G_5
          +\sum_{\ell=0}^{j-1}\|\chi\partial_X^\ell z_{YY}\|_2\bigg).
 \end{aligned}
\end{equation}
At $j=0$ the last sum is empty. Substituting the bounds at
orders $0,\ldots,j-1$ in \eqref{s2:wall-induction} removes this
sum at order $j$. Summation for $0\le j\le6$ now gives
\eqref{pressure:local-graph-eq}.

For $\phi=Yh_*+E_\eps(b-h_*)+E_\eps\xi$, use
Corollary~\ref{pressure:reference-geometry} for positivity and
apply \eqref{ls:localized-coeff} to $b-h_*$ and $\xi$ separately.
Only $Yh_*$ can produce the ninth derivative in
\eqref{s2:ninth-derivative}. Thus \eqref{ls:localized-sup}
holds with the prescribed bounds, and the same tests and induction
apply. All constants depend only on $K,c_0,\chi$ and fixed orders.
In particular they are independent of $\eps,\delta,e$, of subsequent
bootstrap radii and of any additional high initial norms.
\end{proof}

\subsection{Proof of the fixed-parameter Stokes estimate}\label{a2:stokes-proof}

The estimate below supplies the normal derivatives and the full pressure on a fixed positive graph.  Its constants may depend on a fixed $\eps>0$. It is used for normal spatial recovery and local continuation.

\begin{lemma}[A fractional boundary multiplier with a half-order remainder]
\label{pc:fractional-low}
For $s\in\{1/2,3/2,5/2\}$ on $\mathbb T$,
\[
 \|az\|_{H^s}\le C_s\|a\|_\infty\|z\|_{H^s}
                 +C_s\|a\|_{H^4}\|z\|_{H^{s-1/2}}.
\]
\end{lemma}
\begin{proof}
For $s=1/2$, expand the difference as
$a(x)z(x)-a(y)z(y)=a(x)(z(x)-z(y))+(a(x)-a(y))z(y)$.
In the second term use $|a(x)-a(y)|\le\|a_X\|_\infty|x-y|$.
The Gagliardo integral then gives
$\|az\|_{H^{1/2}}\le C\|a\|_\infty\|z\|_{H^{1/2}}
 +C\|a\|_{W^{1,\infty}}\|z\|_2$.
For $s=3/2$, apply this identity to
$(az)_X=az_X+a_Xz$; the remainder uses at most $z\in H^1$
and $a\in W^{2,\infty}$. For $s=5/2$, use
$(az)_{XX}=az_{XX}+2a_Xz_X+a_{XX}z$; the remainder uses at most
$z\in H^2$ and $a\in W^{3,\infty}$.
The one-dimensional inclusion $H^4\subset W^{3,\infty}$ supplies
all of these coefficient norms. Combining the three calculations
proves the assertion with the stated $H^4$ coefficient norm.
\end{proof}

\begin{proposition}[Full-traction recovery with a fifth-order low graph]\label{a2:finite-graph}
\label{pc:stokes-low}
Use the height chart $\phi(X,Y)=Yh(X)$, with fixed $\eps>0$,
$h\ge c_0>0$ and $\|h\|_{H^5}\le K$. Consider the complete
Stokes problem \eqref{s2:strong-traction-problem} in that chart,
with unnormalized normal $n=(-\eps h_X,1)$, and put
\[
 K_0=1+c_0^{-1}+K,\qquad Q_k=1+\|h\|_{H^k},\qquad
 X_s=\|w\|_{H^s}+\|p\|_{H^{s-1}},\quad s\ge1,
\]
\[
 \mathcal F_k=\|F\|_{H^{k-2}}+\|g_0\|_{H^{k-1}}
                         +\|t\|_{H^{k-3/2}}.
\]
For integers $2\le k\le9$ with $Q_k<\infty$, the unique weak solution has the following regularity whenever
the displayed data are finite:
\begin{equation}\label{pc:stokes-low-est}
 \begin{aligned}
 X_k&\le C_{\eps,K_0,k}\mathcal F_k,&&2\le k\le4,\\
 X_k&\le C_{\eps,K_0,k}(\mathcal F_k+Q_k\mathcal F_4),
                                      &&5\le k\le9.
 \end{aligned}
\end{equation}
The high graph norm
$Q_k$ occurs only as the explicit linear factor in the second line.
The pressure representative is fixed by the complete traction; no
mean-zero condition on pressure or divergence data is imposed.
\end{proposition}
\begin{proof}
\textit{Step 1. The weak equation, pressure, and a right inverse for divergence.}
Write
\[
 \beta=G/J,\qquad
 D_1=\eps\partial_X-\beta\partial_Y,\qquad D_2=J^{-1}\partial_Y,
 \qquad n=(-\eps h_X,1).
\]

For general nonzero divergence data $g_0$ the Cartesian identity is
\begin{equation}\label{a2:stress-divergence}
 \operatorname{div}_\phi(pI-\mathbb D_\phi w)
    =-\Delta_\phi w+\nabla_\phi p-\nabla_\phi g_0.
\end{equation}
Accordingly the full-strain weak equation for a periodic test $\zeta$ with zero bottom trace is
\begin{equation}\label{a2:weak-stokes}
 \underbrace{\frac12\int_\cS J\mathbb D_\phi w:\mathbb D_\phi\zeta}_{\mathrm I_w}
       \underbrace{-\int_\cS Jp\operatorname{div}_\phi\zeta}_{\mathrm {II}_w}
   =\underbrace{\int_\cS J(F-\nabla_\phi g_0)\cdot\zeta}_{\mathrm {III}_w}
                         \underbrace{-\int_\TT t\cdot\zeta|_1}_{\mathrm {IV}_w}.
\end{equation}
Indeed, multiply \eqref{a2:stress-divergence} by $J\zeta$ and integrate.  The stress contraction is $p\operatorname{div}_\phi\zeta-\frac12\mathbb D_\phi w:\mathbb D_\phi\zeta$; the bottom test is zero and the top flux is $t$.  Moving these terms gives exactly \eqref{a2:weak-stokes}.  Its two source terms have the explicit bounds
\begin{equation}\label{a2:weak-source-bounds}
 \begin{aligned}
 |\mathrm {III}_w|&\le C\big(\norm{F}_2+\norm{g_0}_{H^1}\big)\norm{\zeta}_{H^1},\\
 |\mathrm {IV}_w|&\le \norm{t}_{H^{-1/2}(\TT)}\norm{\zeta|_1}_{H^{1/2}(\TT)}
                          \le C\norm{t}_{H^{1/2}}\norm{\zeta}_{H^1}.
 \end{aligned}
\end{equation}
The top sign follows from the stress convention in \eqref{s2:strong-traction-problem}.  The term $-\nabla_\phi g_0$ accounts for the prescribed divergence in the full-strain formulation.

\smallskip\noindent\emph{The mean mode and the nonzero modes.}

The top normal velocity is free, so divergence data have no zero-mean restriction.  Here is an explicit construction.  For $f\in L^2(\cS)$ let the zero Fourier mode be
$z_{1,0}=0$ and $z_{2,0}(Y)=\int_0^Yf_0(s)\dd s$.
For $\ell\ne0$ put $\xi=\eps\ell$, $q=|\xi|$, and solve
\[
 -\psi_{\ell}''+q^2\psi_{\ell}=f_{\ell},\qquad \psi_{\ell}(0)=\psi_{\ell}(1)=0.
\]
Set
\begin{equation}\label{a2:divergence-lift}
 \begin{split}
 z_{\ell}^g&=(-i\xi\psi_{\ell},-\psi_{\ell}'),\\
 r_{\ell}(Y)&=\frac{i\psi_{\ell}'(0)}{\xi}(1+qY)e^{-qY},\qquad
 z_{\ell}^c=(r_{\ell}',-i\xi r_{\ell}),\qquad z_{\ell}=z_{\ell}^g+z_{\ell}^c.
 \end{split}
\end{equation}
The first vector has divergence $f_{\ell}$; the second is divergence free.  At the bottom $r_{\ell}'(0)=0$ and $-i\xi r_{\ell}(0)=\psi_{\ell}'(0)$, so both components of $z_{\ell}$ vanish there.
For $q\ge1$, the one-dimensional resolvent and its Green kernel give
\[
 \norm{\psi_{\ell}''}_2+q\norm{\psi_{\ell}'}_2+q^2\norm{\psi_{\ell}}_2
       \le C\norm{f_{\ell}}_2,
 \qquad
 |\psi_{\ell}'(0)|\le Cq^{-1/2}\norm{f_{\ell}}_2.
\]
For the second inequality the relevant boundary kernel is
$\sinh(q(1-Y))/\sinh q$, whose $L^2$ norm is at most $Cq^{-1/2}$.
Differentiating the explicit correction in \eqref{a2:divergence-lift} shows
\[
 \norm{z_{\ell}^c}_2\le Cq^{-1/2}|\psi_{\ell}'(0)|,
 \qquad q\norm{z_{\ell}^c}_2+\norm{(z_{\ell}^c)'}_2
                           \le Cq^{1/2}|\psi_{\ell}'(0)|.
\]
For $\eps\le q\le1$, the same expressions and Poincare's inequality give a bound with constant $C_\eps$.  Replacing $q$ by $\eps|\ell|$ and summing proves
\[
 \operatorname{div}_\eps\mathfrak B_\eps f=f,\qquad
 (\mathfrak B_\eps f)|_0=0,\qquad
 \norm{\mathfrak B_\eps f}_{H^1}\le C_\eps\norm{f}_2.
\]
The Piola identity then gives the actual right inverse
\begin{equation}\label{a2:actual-divergence-lift}
 g_0\longmapsto R_\phi\mathfrak B_\eps(Jg_0).
\end{equation}
For any $q\in L^2(\cS)$, take $\zeta=R_\phi\mathfrak B_\eps(Jq)$.  Then
\[
 \operatorname{div}_\phi\zeta=q,\qquad
 \norm{\zeta}_{H^1}\le C_{\eps,K_0}\norm{q}_2,
 \qquad
 \sup_{\zeta|_0=0}\frac{\int_\cS Jq\operatorname{div}_\phi\zeta}
                              {\norm{\zeta}_{H^1}}
       \ge c_{\eps,K_0}\norm{q}_2.
\]
Thus the pressure inf-sup estimate includes constants.
At fixed $\eps$, Korn's inequality is uniform over these graphs.
Indeed their closure in $C^1$ is compact and $h\ge c_0$ persists.
On each limiting domain the bottom condition excludes rigid motions.
Pulling the inequality back to the strip, an $L^\infty$ perturbation
of the strain coefficients costs at most a small multiple of the
$H^1$ norm, which we absorb. A finite subcover gives the uniform bound.

Let $w_g=R_\phi\mathfrak B_\eps(Jg_0)$ and write $w=w_g+w_s$, with $\operatorname{div}_\phi w_s=0$.  The weak equation for $w_s$ is obtained from \eqref{a2:weak-stokes} by subtracting the known strain of $w_g$.  Testing it by $w_s$, Korn's inequality and \eqref{a2:weak-source-bounds} give
\begin{equation}\label{a2:weak-young}
 c\norm{w_s}_{H^1}^2
 \le C\big(\mathcal F_2+\norm{w_g}_{H^1}\big)\norm{w_s}_{H^1}
 \le\tfrac c2\norm{w_s}_{H^1}^2+C_{\eps,K_0}\mathcal F_2^2.
\end{equation}
Lax--Milgram constructs $w_s$.  Applying the inf-sup estimate to the remaining functional in \eqref{a2:weak-stokes} gives
$\norm{p}_2\le C(\mathcal F_2+\norm{w}_{H^1})$.
Combining this with \eqref{a2:weak-young} and the divergence lift proves the weak solution bound.  We obtain
\begin{equation}\label{a2:weak-estimate}
 X_1:=\norm{w}_{H^1}+\norm{p}_2\le C_{\eps,K_0}\mathcal F_2.
\end{equation}
For the difference of two solutions test by the velocity difference.
Its divergence vanishes, so Korn's inequality gives zero velocity
difference. The inf-sup bound in the full test space then gives zero
pressure difference, including the mean.

\smallskip\noindent\textit{Step 2. The actual coefficient orders.}

Write $\partial_1=\partial_X$, $\partial_2=\partial_Y$,
$D_i=\sum_{a=1}^2 A_{ia}\partial_a$, and set
\[
 A=\begin{pmatrix}\eps&-\beta\\0&J^{-1}\end{pmatrix},\qquad
 a^{(2)}=(a_{ab})=A^{\mathsf T}A.
\]
Expansion of the pulled-back Laplacian gives
\begin{equation}\label{a2:laplace-coefficients}
 \Delta_\phi=\eps^2\partial_{XX}-2\eps\beta\partial_{XY}
             +(\beta^2+J^{-2})\partial_{YY}+c\partial_Y,
 \qquad c=-\eps\beta_X+\beta\beta_Y+J^{-1}(J^{-1})_Y.
\end{equation}
Thus the lower-order coefficient uses one derivative of the first-order geometry, as shown by the explicit formula.
In this chart $J=h$ and $G=\eps Yh_X$. Tame rational composition under $h\ge c_0$ gives
\begin{equation}\label{a2:coefficient-ledger}
 \begin{split}
 &\norm{(\beta,J^{-1})}_{H^{k-1}}+
    \norm{(\eps^2,-2\eps\beta,\beta^2+J^{-2})}_{H^{k-1}}
                         +\norm{c}_{H^{k-2}}\\
 &\quad+\norm{n}_{H^{k-3/2}(\TT)}
       +\norm{(\beta,J^{-1})|_1}_{H^{k-3/2}(\TT)}
       \le C_{\eps,K_0,k}Q_k.
 \end{split}
\end{equation}
Indeed $\phi=Yh$, so each principal coefficient is a rational function of $(h,h_X,Y)$, and $c$ uses at most $h_{XX}$. Thus the bulk coefficient orders in \eqref{a2:coefficient-ledger} are supplied by $h\in H^k$. The boundary coefficient orders are no larger.  In each rational-chain product use
\[
 \norm{fg}_{H^s}\le C_s(\norm{f}_\infty\norm{g}_{H^s}
                       +\norm{g}_\infty\norm{f}_{H^s}),\qquad s>0,
\]
and interpolate the internal allocations against the bounded low norms.  Their high exponents add to one.  Thus the highest graph norm occurs linearly in \eqref{a2:coefficient-ledger}.

\smallskip\noindent\textit{Step 3. The frozen boundary problem and its complete sources.}

We use the classical constant-coefficient Stokes boundary estimate with velocity order $k$, pressure order $k-1$, volume force $H^{k-2}$, divergence $H^{k-1}$ and full traction $H^{k-3/2}$, with an additional low $H^1\times L^2$ term.  This is the complementing-boundary estimate of Agmon--Douglis--Nirenberg \cite{ADN1964}.  We use the smooth boundary theory also for qualitative regularity. Only the constant-coefficient estimate supplies quantitative bounds here.

The frozen coefficients do have the required boundary relation.  At a top point let
$A_*=(\begin{smallmatrix}\eps&-\beta_*\\0&J_*^{-1}\end{smallmatrix})$.
Then $A_*e_Y=J_*^{-1}n_*$.  An invertible affine change transforms the frozen problem to the isotropic Stokes problem on a half-space.  The homogeneous decaying solution at a nonzero tangential frequency has zero strain by the energy test, whether its boundary condition is zero traction or zero velocity.  Decay excludes the rigid motions, and momentum and traction then give zero pressure.  This verifies the complementing condition.  The top and bottom are disjoint smooth boundary components, so there is no boundary-condition junction.

\par\smallskip\noindent\textit{Remark on localization.}
Choose a finite partition of unity $\{\chi_m\}$ with bounded overlap
using the low-order bounds on the geometry. On each slightly enlarged
patch the oscillation of $A$ and, at the top, of $n$ is at most $d$.
On patch $m$ write $\chi=\chi_m$, $W=\chi w$, $P=\chi p$, and set
\[
  X_{s,m}=\|W\|_{H^s}+\|P\|_{H^{s-1}},\qquad s\ge 1.
\]
In product estimates we multiply each coefficient difference by
a smooth cutoff supported in the enlarged patch and equal to one
near $\operatorname{supp}\chi_m$. Each localized difference has
supremum norm at most $C_*d$. The constant $C_*$ depends only on
$\eps,K_0,k$. Constants denoted by $C_d$ may also depend on
the partition and the cutoffs. We absorb the leading terms on each
patch before summing over the cover.
We extend $W,P$ by zero across the artificial edges of the patch.
The frozen matrices and their inverses are uniformly bounded. The
affine changes of variables thus give a common constant on the whole
space and half-space, independent of patch diameter and number.
The auxiliary cutoff on the coefficient differences is used only
for products, including fractional boundary products. Its derivatives
enter $C_d$, which is independent of $Q_k$.
The frozen local equations are
\begin{equation}\label{a2:frozen-parent}
 \begin{cases}
 -\displaystyle\sum_{a,b=1}^2a_{ab,*}\partial_{ab}W+\nabla_*P
 =\chi F+\mathrm I+\mathrm {II}+\mathrm {III}+R_\chi&\text{in the patch},\\
 \operatorname{div}_*W=\chi g_0+\mathrm {IV}+r_\chi&\text{in the patch},\\
 (PI-\mathbb D_*W)n_*=\chi t+\mathrm V+t_\chi&\text{on the top},\\
 W=0&\text{on the bottom, if present}.
 \end{cases}
\end{equation}
Here the first four coefficient groups are
\begin{equation}\label{a2:five-groups}
 \begin{aligned}
 \mathrm I&=\underbrace{\sum_{a,b=1}^2(a_{ab}-a_{ab,*})\partial_{ab}W}_{\text{principal velocity}},
 &\mathrm {II}&=\underbrace{c\partial_YW}_{\text{first-order velocity}},\\
 (\mathrm {III})_i&=\underbrace{\sum_{a=1}^2(A_{ia,*}-A_{ia})\partial_aP}_{\text{pressure}},
 &\mathrm {IV}&=\underbrace{\sum_{i,a=1}^2(A_{ia,*}-A_{ia})\partial_aW_i}_{\text{divergence}}.
 \end{aligned}
\end{equation}
The fifth group retains all three traction differences:
\begin{equation}\label{a2:traction-difference}
 \mathrm V=\underbrace{P(n_*-n)}_{\mathrm V_p}
   \underbrace{-[(\mathbb D_* -\mathbb D_\phi)W]n_*}_{\mathrm V_d}
   \underbrace{-(\mathbb D_\phi W)(n_*-n)}_{\mathrm V_n}.
\end{equation}
In $\mathrm V_d$ the normal is frozen while the strain coefficients
vary. In $\mathrm V_n$ the difference of normals multiplies the
actual strain.
For example,
$(\mathrm V_d)_i=-\sum_{j=1}^2[(\mathbb D_* -\mathbb D_\phi)W]_{ij}(n_*)_j$.
The cutoff groups come directly from substituting $W=\chi w$, $P=\chi p$:
\begin{equation}\label{a2:cutoff-parent}
 \begin{aligned}
 (R_\chi)_i
 &=-\sum_{a,b=1}^2a_{ab}\{2(\partial_a\chi)\partial_bw_i
                                  +(\partial_{ab}\chi)w_i\}
       -c\chi_Yw_i+(D_i\chi)p,\\
 r_\chi&=\sum_{i=1}^2(D_i\chi)w_i,\\
 t_\chi&=-\{w\otimes\nabla_\phi\chi+
                           \nabla_\phi\chi\otimes w\}n.
 \end{aligned}
\end{equation}
Thus the pressure-normal difference and the complete traction cutoff are among the sources of the frozen problem, before any norm is taken.

\smallskip\noindent\textit{Step 4. Estimate all five groups and the cutoffs.}
For $5\le k\le9$, the five families have the following individual bounds before combination:
\begin{align}
 \norm{\mathrm I}_{H^{k-2}}
 &\le C_*d X_{k,m}+C_d Q_kX_4,\label{a2:top-volume}\\
 \norm{\mathrm {II}}_{H^{k-2}}
 &\le C_d(X_{k-1}+Q_kX_4),\label{a2:first-volume}\\
 \norm{\mathrm {III}}_{H^{k-2}}
 &\le C_*d X_{k,m}+C_d Q_kX_4,\label{a2:pressure-volume}\\
 \norm{\mathrm {IV}}_{H^{k-1}}
 &\le C_*d X_{k,m}+C_d Q_kX_4,\label{a2:divergence-volume}\\
 \norm{\mathrm V_p}_{H^{k-3/2}}+\norm{\mathrm V_d}_{H^{k-3/2}}+\norm{\mathrm V_n}_{H^{k-3/2}}
 &\le C_*d X_{k,m}+C_d Q_kX_4.\label{a2:top-traction}
\end{align}
For $|\gamma|\le k-2$, the first group has the complete Leibniz expansion
\begin{equation}\label{a2:principal-leibniz}
 \partial^\gamma\mathrm I
 =\sum_{a,b=1}^2\left\{
 \underbrace{(a_{ab}-a_{ab,*})\partial^{\gamma+e_a+e_b}W}_{\mathrm I_0}
 +\underbrace{\sum_{0<\mu\le\gamma}\binom\gamma\mu
       (\partial^\mu a_{ab})\partial^{\gamma-\mu+e_a+e_b}W}_{\mathrm I_1}
                                      \right\}.
\end{equation}
Apply the two-dimensional product inequality of Step~2, interpolating
as in Lemma~\ref{s2:horizontal-product-lemma}. This yields
\[
 \begin{aligned}
 \norm{\mathrm I}_{H^{k-2}}
 &\le C\norm{a^{(2)}-a^{(2)}_*}_\infty\norm{\nabla^2W}_{H^{k-2}}
       +C\norm{a^{(2)}-a^{(2)}_*}_{H^{k-2}}\norm{\nabla^2W}_\infty
 \\ &\le C_*dX_{k,m}+C_dQ_kX_4.
 \end{aligned}
\]
Every internal $\mu$ in \eqref{a2:principal-leibniz} is bounded by the geometric mean of these two endpoints, whose interpolation exponents add to one.  This proves \eqref{a2:top-volume}.  For the next three groups the explicit endpoint products are
\begin{equation}\label{a2:middle-allocations}
 \begin{aligned}
 \norm{\mathrm {II}}_{H^{k-2}}
 &\le C\norm{c}_\infty\norm{\nabla W}_{H^{k-2}}
       +C\norm{c}_{H^{k-2}}\norm{\nabla W}_\infty
       \\ &\le C_d(X_{k-1}+Q_kX_4),\\
 \norm{\mathrm {III}}_{H^{k-2}}
 &\le C\norm{A-A_*}_\infty\norm{\nabla P}_{H^{k-2}}
       +C\norm{A-A_*}_{H^{k-2}}\norm{\nabla P}_\infty
       \\ &\le C_*dX_{k,m}+C_dQ_kX_4,\\
 \norm{\mathrm {IV}}_{H^{k-1}}
 &\le C\norm{A-A_*}_\infty\norm{\nabla W}_{H^{k-1}}
       +C\norm{A-A_*}_{H^{k-1}}\norm{\nabla W}_\infty
       \\ &\le C_*dX_{k,m}+C_dQ_kX_4.
 \end{aligned}
\end{equation}
These estimates use $H^2(\cS)\hookrightarrow L^\infty(\cS)$: the low pressure gradient needs $p\in H^3$, and the highest coefficient order occurs in the divergence group, namely $H^{k-1}$.  Their finite derivative sums are \eqref{a2:principal-leibniz} with $(a_{ab},\partial_{ab}W)$ replaced, respectively, by $(c,\partial_YW)$, $(A_{ia,*}-A_{ia},\partial_aP)$, and $(A_{ia,*}-A_{ia},\partial_aW_i)$, with the last sum running through $|\gamma|=k-1$.

On the one-dimensional top boundary put $s=k-3/2$.  The three traction terms separately satisfy
\begin{equation}\label{a2:traction-allocations}
 \begin{aligned}
 \norm{\mathrm V_p}_{H^s}
 &\le C\norm{n_*-n}_\infty\norm{P|_1}_{H^s}
      +C\norm{n_*-n}_{H^s}\norm{P|_1}_\infty
          \\ &\le C_*dX_{k,m}+C_dQ_kX_4,\\
 \norm{\mathrm V_d}_{H^s}
 &\le C\norm{A_*-A}_\infty\norm{\nabla W|_1}_{H^s}
      +C\norm{A_*-A}_{H^s}\norm{\nabla W|_1}_\infty
          \\ &\le C_*dX_{k,m}+C_dQ_kX_4,\\
 \norm{\mathrm V_n}_{H^s}
 &\le C\norm{n_*-n}_\infty\norm{\mathbb D_\phi W|_1}_{H^s}
      +C\norm{n_*-n}_{H^s}\norm{\mathbb D_\phi W|_1}_\infty
          \\ &\le C_*dX_{k,m}+C_dQ_kX_4.
 \end{aligned}
\end{equation}
Here $n_*$ is bounded and the high traces follow from
$H^k\times H^{k-1}$. For half-integer $s$, differentiate its integer
part and use
$\Delta_\rho(az)=a(X+\rho)\Delta_\rho z+(\Delta_\rho a)z(X)$
in the $H^{1/2}$ difference quotient. Applied to the products of
$A|_1$ and $\nabla W|_1$ in the strain, this estimate and
\eqref{a2:coefficient-ledger} give
\[
 \begin{aligned}
 \|(\mathbb D_\phi W)|_1\|_{H^s}
  &\le C_*X_{k,m}+C_dQ_kX_4,\\
 \|(\mathbb D_\phi W)|_1\|_\infty &\le C_dX_4 .
 \end{aligned}
\]
In $\mathrm V_n$ the high strain norm multiplies the supremum norm of
the normal difference. Its high normal norm multiplies only the low
strain norm. Thus the sum in \eqref{a2:top-traction} is linear in $Q_k$.

Finally, every cutoff derivative in \eqref{a2:cutoff-parent} belongs to the fixed finite cover.  Applying the same product allocation to its displayed terms gives
\begin{equation}\label{a2:cutoff-estimate}
 \norm{R_\chi}_{H^{k-2}}+\norm{r_\chi}_{H^{k-1}}+
                 \norm{t_\chi}_{H^{k-3/2}}
 \le C_d(X_{k-1}+Q_kX_4).
\end{equation}
The corresponding data norms of $\chi F,\chi g_0,\chi t$ sum to at
most $C_d\mathcal F_k$. Apply the frozen Stokes estimate to
\eqref{a2:frozen-parent} and use
\eqref{a2:top-volume}--\eqref{a2:top-traction} and \eqref{a2:cutoff-estimate}.
On each patch we obtain
\[
 X_{k,m}\le C_*dX_{k,m}+C_d(\mathcal F_k+X_{k-1}+Q_kX_4).
\]
Choose $d$ so that $C_*d\le1/4$. Absorb the first term and then sum
over $m$. Since $w=\sum_m\chi_m w$ and $p=\sum_m\chi_m p$, this gives
\begin{equation}\label{a2:before-absorption}
 X_k\le C_d(\mathcal F_k+X_{k-1}+Q_kX_4),\qquad 5\le k\le9.
\end{equation}
When $k=5$ the lower norm is $X_4$. For $k>5$ use the global
interpolation $X_{k-1}\le\nu X_k+C_{\nu,k}X_4$ and, with the cover
fixed, choose $C_d\nu\le1/2$. Since $Q_k\ge1$, absorption gives
\begin{equation}\label{a2:tame-stokes}
 X_k\le C_{\eps,K_0,k}(\mathcal F_k+Q_kX_4),\qquad 5\le k\le9.
\end{equation}
The high solution norms enter linearly.

\smallskip\noindent\textit{Step 5. The low orders and passage to the original weak solution.}\par\nopagebreak[4]

For $k=2,3,4$, a direct use of a low stress supremum would
be circular. Apply Lemma~\ref{pc:fractional-low} to each of the
three traction differences in \eqref{a2:traction-difference}.
For $k=3,4$ and $s=k-3/2$, the three separate bounds are
\begin{equation}\label{a2:low-traction-three}
 \begin{aligned}
 \|\mathrm V_p\|_{H^s}
 &\le C_*d\|P|_1\|_{H^s}+C_d\|P|_1\|_{H^{s-1/2}},\\
 \|\mathrm V_d\|_{H^s}
 &\le C_*d\|\nabla W|_1\|_{H^s}
                   +C_d\|\nabla W|_1\|_{H^{s-1/2}},\\
 \|\mathrm V_n\|_{H^s}
 &\le C_*d\|\mathbb D_\phi W|_1\|_{H^s}
                   +C_d\|\mathbb D_\phi W|_1\|_{H^{s-1/2}}.
 \end{aligned}
\end{equation}
The outer cutoffs enter $C_d$ through the $H^4$ multiplier norms.
In $\mathrm V_n$ the uncut $A|_1$ is bounded in $H^4$ by the low
graph norm. Thus the lower strain trace is bounded by the corresponding
local solution norm. For the half-order remainders interpolate on the
localized fields first and then use $X_{k-1,m}\le C_d X_{k-1}$:
\[
 C_dX_{k-1/2,m}\le\nu X_{k,m}+C_{d,\nu}X_{k-1}.
\]
At $k=2$ the multiplier lemma leaves an $L^2$ stress trace. Use the
strict trace orders $W\in H^{7/4}$ and $P\in H^{3/4}$, and again
interpolate locally to obtain
\begin{equation}\label{a2:low-traction-base}
 \sum_{\star=p,d,n}\|\mathrm V_\star\|_{H^{1/2}}
 \le C_*dX_{2,m}+C_dX_{7/4,m}
 \le(C_*d+\nu)X_{2,m}+C_{d,\nu}X_1.
\end{equation}
For the volume terms use the Leibniz expansion
\eqref{a2:principal-leibniz} and the analogous expansions for the
products in \eqref{a2:middle-allocations}. At $k\le4$ they require at most
three derivatives of $A$ and two of $c$. Since
$A=A(h,h_X,Y)$ and $c=c(h,h_X,h_{XX},Y)$, all these coefficients
are bounded by $h\in H^5$ and the one-dimensional inclusions
$H^4\subset W^{3,\infty}$ and $H^3\subset W^{2,\infty}$.
The undifferentiated principal differences are $O(d)$. Each
differentiated coefficient leaves at most $k-1$ velocity derivatives
or $k-2$ pressure derivatives. We conclude that
\begin{equation}\label{a2:low-groups}
 \begin{aligned}
 \norm{\mathrm I}_{H^{k-2}}+\norm{\mathrm {III}}_{H^{k-2}}
                       +\norm{\mathrm {IV}}_{H^{k-1}}
           &\le C_*dX_{k,m}+C_d X_{k-1},\\
 \norm{\mathrm {II}}_{H^{k-2}}+\norm{R_\chi}_{H^{k-2}}
               +\norm{r_\chi}_{H^{k-1}}&\le C_d X_{k-1},\\
 \norm{\mathrm V_p}_{H^{k-3/2}}+\norm{\mathrm V_d}_{H^{k-3/2}}
   +\norm{\mathrm V_n}_{H^{k-3/2}}+\norm{t_\chi}_{H^{k-3/2}}
          &\le(C_*d+\nu)X_{k,m}+C_{d,\nu} X_{k-1}.
 \end{aligned}
\end{equation}
The boundary interpolation supplies the term $\nu X_{k,m}$.
Combine \eqref{a2:frozen-parent} and \eqref{a2:low-groups}
in the frozen estimate. Choose $d$ first and then $\nu$ independently
of Step~4 so the total coefficient of $X_{k,m}$ is at most $1/2$.
Absorb on each patch before summation to get
\[
 X_2\le C(\mathcal F_2+X_1),\qquad
 X_k\le C(\mathcal F_k+X_{k-1}),\quad k=3,4.
\]
Combining with \eqref{a2:weak-estimate} yields $X_k\le C\mathcal F_k$ for $2\le k\le4$, and \eqref{a2:tame-stokes} becomes
\begin{equation}\label{a2:final-tame}
 X_k\le C_{\eps,K_0,k}(\mathcal F_k+Q_k\mathcal F_4),\qquad 5\le k\le9.
\end{equation}

To pass to the given weak solution, smooth $h$ by the periodic heat
kernel. Positivity and unit mass preserve $h\ge c_0$, and contraction
in $H^5$ and $H^k$ preserves both graph bounds. Approximate the data
strongly in their indicated spaces. Solve the weak problems using
\eqref{a2:actual-divergence-lift}. Smooth boundary regularity justifies
the calculations above. The estimates for $2\le k\le4$ and
\eqref{a2:final-tame} give weak compactness in $H^k\times H^{k-1}$.
Low coefficients converge strongly, so we can pass in
\eqref{a2:weak-stokes}, the divergence equation and the bottom condition.
The top traction is identified by its actual boundary functional in that
weak equation. Uniqueness identifies the limit and weak lower
semicontinuity gives the claimed bounds.

Combining the weak construction, the three low-order boundary
allocations and \eqref{a2:final-tame} proves
\eqref{pc:stokes-low-est}. For the actual capillary load
$t_{\rm cap}=-\eps^{-1}\partial_Xf_\eps(h_X)n$ we absorb the fixed
$\eps^{-1}$ into the constant and use
\[
 \|\partial_Xf_\eps(h_X)(-\eps h_X,1)\|_{H^{k-3/2}}
       \le C_{\eps,K,k}\|h-\overline h\|_{H^{k+1/2}}
\]
with the relevant finite lower coefficient bounds. This higher
surface norm is part of the load. The low geometric constant remains the one in the proposition.

\end{proof}

\clearpage
\subsection{Adaptation of the compatible local theory}\label{a2:local-match}

\begin{proof}[Proof of Proposition~\ref{s6:local-theorem}]
Fix $\eps>0$. In the local construction for viscous flow in the author's
thesis~\cite{AuthorThesis}, take a no-slip bottom, a constant unit
director and $g=0$. The elastic stress vanishes and the fixed-point iteration
preserves two-dimensional flows. Volume fixes the mean height, so
for bounded slope the second variation of area controls mean-zero variations
in $H^1$.

With initial velocity in $H^8$ and height in $H^9$, the fourth time
derivative of velocity is initially only in $L^2$. We therefore impose
compatibility through order three as in Definition~\ref{local:compatibility}.
In \eqref{a2:compatibility-sum} each strain term is differentiated by
$\partial_T^j(A_{i\beta}\partial_\beta w_k)
=\sum_{a=0}^j\binom ja(\partial_T^a A_{i\beta})
\partial_\beta\partial_T^{j-a}w_k$.

We take as input the unique local solution with the spatial bounds for
$h,p$ in \eqref{s6:local-class} and
$\partial_T^\ell w\in L^\infty H^{d_\ell}\cap L^2H^{d_\ell+1}$,
where $d_\ell=8-2\ell$ and $0\le\ell\le4$. In the height chart,
\begin{equation}\label{s6:piola-time-products}
 \partial_T^\ell z_{\mathcal U}
 =\sum_{a=0}^\ell\binom{\ell}{a}
   (\partial_T^a\mathsf P_h)\partial_T^{\ell-a}w,\qquad
 \mathsf P_h=\begin{pmatrix}h&0\\-\eps Yh_X&1\end{pmatrix}.
\end{equation}
For $\ell\ge1$ the same bounds hold for $\partial_T^\ell\mathcal U$,
since $\partial_T^\ell h_X\in L^\infty H^{d_\ell+1/2}\cap
L^2H^{d_\ell+3/2}$. At order zero we only need $\mathcal U\in L^\infty H^8$.
Lemmas~\ref{realization:mass-trace} and~\ref{s6:closed-traces}
give the strong time traces in \eqref{s6:local-class}, including those
of the pressure. The boundary conditions through order three therefore
persist at every strong endpoint, allowing restart at positive depth.
\end{proof}
\clearpage
\section{Construction and decay of the frozen auxiliary solution}
\label{frozen:appendix}

We construct the solution of \eqref{frozen:equation} used in
Section~\ref{s4:section}. We justify the differentiated tests by
coupled elliptic steps and time convolution, then derive separate bounds for
the velocity and surface. The geometry throughout this appendix is
$\phi_0=Yh_0$, with $h_0\ge h_->0$ and $\norm{h_0}_{H^9}\le K$.
Write $M=M_0$, $a=a_0$ and $K_0=K_{h_0}$, where $K_0(f,g)=\int c_0f_Xg_X$ and
$c_0=(1+\eps^2h_{0,X}^2)^{-3/2}$. Surface functions have zero mean.
Here $t$ is the fast time $\tau$ in \eqref{frozen:equation}, $T$ a finite endpoint in this variable,
and $\alpha=\Rr\eps^4$. As in Definition~\ref{s4:data-definition},
$C_K$ allows dependence on the lower thickness bound through $h_-^{-1}$,
on the $H^9$ bound and on fixed physical parameters. Denote the
solution operator with the fixed forcing removed, constructed in Lemma~\ref{frozen:basic}, by $\mathcal S_{h_0}(t)$.
For $f\in H$ write
\[
 (u_f,\xi_f)(t)=\mathcal S_{h_0}(t)(f,0),\qquad
 \mathcal U_f(t)=\int_0^t u_f(s)\dd s.
\]
The homogeneous system retains the linear surface traction.
The primitive $\mathcal U_f$ gives the velocity response to a constant
force. Integrating the norm in the $t^{-1}$ estimate alone would
introduce a logarithm.

\begin{theorem}[The frozen evolution and the contribution of the initial velocity]
\label{frozen:decay}\label{a5:frozen-decay}
For $v_0\in H_X^6\cap V$, the system \eqref{frozen:equation} has a
unique solution on every finite interval, with
\[
 v^f\in C(H_X^6\cap V)\cap L^2V_X^6\cap H^1H,
 \qquad \xi^f\in CH^7,\qquad Z_6(\xi^f)\in L^2.
\]
For every $t\ge1$,
\begin{equation}\label{frozen:decay-bound}
 \begin{split}
 \norm{v^f(t)}_{H_X^6}
       &\le C_K\{t^{-1}\norm{v_0}_{H_X^6}+\sqrt\alpha K\},\\
 \norm{\xi^f(t)}_{H^7}
       &\le C_K\{t^{-1/2}\norm{v_0}_{H_X^6}+\sqrt{\alpha t}K\}.
 \end{split}
\end{equation}
The constants are uniform for the allowed small $\eps$ and fixed $\Rr$.
The terms of orders $t^{-1}$ and $t^{-1/2}$ describe the initial
velocity contribution. The other two terms arise from the fixed
curvature force.
For every $f\in H_X^6$ the homogeneous solution also satisfies
\begin{equation}\label{frozen:primitive-target}
 \sup_{t\ge0}\norm{\mathcal U_f(t)}_{H_X^6}
                              \le C_K\norm f_{H_X^6}.
\end{equation}
The bounds \eqref{frozen:decay-bound} extend to $v_0\in H_X^6$;
the strong $V$ initial trace in the first assertion uses $v_0\in V$.
\end{theorem}

\subsection{An elliptic step and the basic trajectory}

\begin{definition}[The coupled elliptic step]\label{frozen:step}
Let
\[
 \mathscr W=\{v\in V:Bv\in H^1\},\quad
 \mathcal E=H\times\dot H^1,\quad
 \|(v,\xi)\|_{\mathcal E}^2=M(v,v)+K_0(\xi,\xi).
\]
Given $g=(g_v,g_\xi)\in\mathcal E$ and $\sigma>0$, define
$\mathcal R_\sigma g=(v_\sigma,\xi_\sigma)$ by
\begin{equation}\label{frozen:step-equation}
 \begin{split}
 M(v_\sigma-g_v,\Phi)+\sigma a(v_\sigma,\Phi)
                  +\sigma\sqrt\alpha K_0(\xi_\sigma,B\Phi)&=0,
                  \qquad\Phi\in\mathscr W,\\
 \xi_\sigma-g_\xi&=\sigma\sqrt\alpha Bv_\sigma.
 \end{split}
\end{equation}
\end{definition}

\begin{lemma}[Solvability, bounds, and approximation by elliptic steps]
\label{frozen:step-bounds}
The step is uniquely solvable and is a contraction in $\mathcal E$.
For every integer $0\le j\le6$, uniformly for $0<\sigma\le1$,
\begin{equation}\label{frozen:step-horizontal}
 \norm{v_\sigma}_{H_X^j}^2+\norm{\xi_\sigma}_{H^{j+1}}^2
 +\sigma\norm{v_\sigma}_{V_X^j}^2
 +\alpha\sigma^2\norm{Bv_\sigma}_{H^{j+1}}^2
 \le C_{\eps,K}\{\norm{g_v}_{H_X^j}^2+\norm{g_\xi}_{H^{j+1}}^2\}.
\end{equation}
It converges strongly to the identity on
$\mathcal F=(H_X^6\cap V)\times\dot H^7$ as $\sigma\downarrow0$.
\end{lemma}
\begin{proof}
Eliminating $\xi_\sigma$ gives the positive elliptic equation
\begin{equation}\label{frozen:step-eliminated}
 M(v_\sigma,\Phi)+\sigma a(v_\sigma,\Phi)
      +\alpha\sigma^2K_0(Bv_\sigma,B\Phi)
 =M(g_v,\Phi)-\sigma\sqrt\alpha K_0(g_\xi,B\Phi).
\end{equation}
For fixed $\sigma,\eps>0$ the three quadratic terms give a norm
equivalent to $\norm v_V+\norm{Bv}_{H^1}$ by \eqref{s2:coercivity}
and the zero-mean Poincar\'e inequality. This graph is complete.
Indeed, convergence in $V$ identifies the trace limit in $H^{1/2}$
and hence identifies any $H^1$ limit of the traces.
The data are bounded on the graph, so Lax--Milgram gives the solution.
Testing the difference of two steps by their velocity
difference and using the discrete kinematic equation gives
\begin{equation}\label{frozen:step-contraction}
 \norm{\mathcal R_\sigma g-\mathcal R_\sigma\widetilde g}_{\mathcal E}^2
 +2\sigma a(v_\sigma-\widetilde v_\sigma,v_\sigma-\widetilde v_\sigma)
 \le\norm{g-\widetilde g}_{\mathcal E}^2.
\end{equation}

Horizontal differences preserve both flux constraints and commute
with $B$. Denote coefficient derivatives by
$M^{[b]},a^{[b]},K_0^{[b]}$.
For $v_j=\partial_X^jv_\sigma$, the differentiated test identity is
\begin{align}\label{frozen:step-row}
 &M(v_j,v_j)+\sigma a(v_j,v_j)
                       +\alpha\sigma^2K_0(Bv_j,Bv_j)\notag\\
 &=\sum_{b=0}^j\binom jb M^{[b]}(\partial_X^{j-b}g_v,v_j)
 -\sigma\sqrt\alpha\sum_{b=0}^j\binom jb
                         K_0^{[b]}(\partial_X^{j-b}g_\xi,Bv_j)\notag\\
 &\quad-\sum_{b=1}^j\binom jb
   \{M^{[b]}(\partial_X^{j-b}v_\sigma,v_j)
     +\sigma a^{[b]}(\partial_X^{j-b}v_\sigma,v_j)
     +\alpha\sigma^2K_0^{[b]}(B\partial_X^{j-b}v_\sigma,Bv_j)\}.
\end{align}
Let $P_j$ denote the sum of the three positive terms on the left.
The mass coefficients and $\partial_X^bc_0$ are bounded in $L^\infty$ for
$0\le b\le j$. Pair $\partial_X^{j-b}g_v$ with $v_j$ in the mass norm
and $\partial_X^{j-b+1}g_\xi$ with $\partial_X  Bv_j$ in $L^2(\TT)$.
Summing the absolute values in the two data groups gives at most
\[
 C_K\big(\norm{g_v}_{H_X^j}\norm{v_j}_H+
 \norm{g_\xi}_{H^{j+1}}\sqrt\alpha\,\sigma\norm{Bv_j}_{H^1}\big).
\]
The full strain coefficients contain at most $h_{0,XX}$, so six
derivatives use $h_0^{(8)}\in H^1\subset L^\infty$. For $j\ge1$
the three remaining groups are bounded, respectively, by
\[
 C_K\norm{v_\sigma}_{H_X^{j-1}}\norm{v_j}_H,
 \quad C_K(\sqrt\sigma\norm{v_\sigma}_{V_X^{j-1}})
                    (\sqrt\sigma\norm{v_j}_V),
\]
\[
 C_K(\sqrt\alpha\sigma\norm{Bv_\sigma}_{H^j})
                    (\sqrt\alpha\sigma\norm{Bv_j}_{H^1}).
\]
Since $Bv_j$ has zero mean, $K_0(Bv_j,Bv_j)$ controls its squared
$H^1$ norm. Apply Young's inequality to each of the five products
using one eighth of the corresponding positive term. This costs
two eighths of the mass, one of viscosity and two of the surface term.
By coercivity,
\[
 \tfrac34 P_j\le C_K\big(\norm{g_v}_{H_X^j}^2+
        \norm{g_\xi}_{H^{j+1}}^2\big)+C_K\sum_{r<j}P_r .
\]
For $0\le m\le6$ choose $0<\rho<1$ with $C_K\rho/(1-\rho)\le1/4$.
Reversing the finite sum gives
\[
 C_K\sum_{j=0}^m\rho^j\sum_{r<j}P_r
 =C_K\sum_{r<m}P_r\sum_{j=r+1}^m\rho^j
 \le\tfrac14\sum_{r=0}^m\rho^r P_r.
\]
Thus the data through order $m$ control $\sum_{j=0}^mP_j$
with a fixed loss at most $C_K\rho^{-6}$. These estimates apply
first to horizontal difference quotients. The discrete product rule
only translates factors, preserving the bounds above, and the term
with no coefficient difference can be taken with the original
coefficient by translating the other terms. Weak passage to the
limit gives the stated derivatives. Finally \eqref{frozen:step-equation}
gives
\[
 \norm{\xi_\sigma}_{H^{m+1}}\le\norm{g_\xi}_{H^{m+1}}
 +\sigma\sqrt\alpha\norm{Bv_\sigma}_{H^{m+1}}.
\]
The square of the last term is controlled by $\sum_{j=0}^mP_j$,
which proves \eqref{frozen:step-horizontal}.

To prove the $V$ initial approximation, use that $v_\sigma$ minimizes
\[
 M(v-g_v,v-g_v)+\sigma a(v,v)
          +K_0(g_\xi+\sigma\sqrt\alpha Bv,g_\xi+\sigma\sqrt\alpha Bv).
\]
For $g\in\mathcal F$ the comparison $v=g_v$ is admissible because
$Bg_v\in H^5$. Put $w=v_\sigma-g_v$. Expanding the squares gives
\begin{align}\label{frozen:minimum}
 M(w,w)+\sigma a(v_\sigma,v_\sigma)
       +\alpha\sigma^2K_0(Bv_\sigma,Bv_\sigma)
 \le{}&\sigma a(g_v,g_v)+\alpha\sigma^2K_0(Bg_v,Bg_v)\notag\\
 &-2\sigma\sqrt\alpha K_0(g_\xi,Bw).
\end{align}
Since $Bw=-\partial_X\int_0^1P_w\dd Y$, periodic integration gives
\begin{equation}\label{frozen:cap-density}
 \begin{aligned}
 K_0(\zeta,Bw)
 &=-\int_\cS c_0\zeta_X\,\partial_X^2P_w
   =-\int_\cS \partial_X^2(c_0\zeta_X)P_w,\\
 |K_0(\zeta,Bw)|&\le C_K\norm\zeta_{H^3}\norm w_H .
 \end{aligned}
\end{equation}
Thus this functional on $\mathscr W$ extends to $H$.
Use half of $M(w,w)$ for the last term of \eqref{frozen:minimum}
and $\norm{Bg_v}_{H^1}\le C\norm{g_v}_{H_X^2}$ to obtain
\[
 \tfrac12M(w,w)+\sigma a(v_\sigma,v_\sigma)
 \le\sigma a(g_v,g_v)+C_K\alpha\sigma^2
               (\norm{g_v}_{H_X^2}^2+\norm{g_\xi}_{H^3}^2).
\]
For smooth data, subtract the datum in \eqref{frozen:step-eliminated}
and repeat \eqref{frozen:step-row}; the right side consists of
$-\sigma a(g_v,\Phi)$, the density in \eqref{frozen:cap-density},
and $-\alpha\sigma^2K_0(Bg_v,B\Phi)$. It follows that
\[
 \norm{v_\sigma-g_v}_{H_X^6}+\norm{\xi_\sigma-g_\xi}_{H^7}
 \le C_{\eps,K}\{\sqrt\sigma\norm{g_v}_{V_X^6}
   +\sigma\sqrt\alpha\norm{\partial_X^2(c_0g_{\xi,X})}_{H^6}
   +\sigma\sqrt\alpha\norm{Bg_v}_{H^7}\}.
\]
Smooth constrained velocities are dense in $H_X^6\cap V$: write
$P=\psi_Y$, $\eps Q=-\eps\psi_X$ with
$\psi|_0=\psi_Y|_0=0$, extend by zero at the bottom, translate
slightly into the strip, and convolve. Periodic smoothing and this
normal construction preserve the two constraints and converge in both
norms. The uniform bound \eqref{frozen:step-horizontal} extends
the energy convergence through order six to $\mathcal F$. Dividing
the minimizing inequality by $\sigma$ leaves an error bounded by
$C_K\alpha\sigma(\norm{g_v}_{H_X^2}^2+\norm{g_\xi}_{H^3}^2)$.
Thus $\limsup a(v_\sigma,v_\sigma)\le a(g_v,g_v)$.
The strong $H$ limit identifies every weak $V$ limit, so the convergence
of norms in the coercive form gives strong $V$ convergence.

We shall also use convergence on $\mathcal E_6=H_X^6\times\dot H^7$.
First truncate horizontal Fourier modes, then approximate the velocity
in the mass norm by smooth constrained velocities as in
Definition~\ref{velocity-spaces}, projecting back to the same modes.
On a finite set of modes the $H_X^6$ norm is bounded by a multiple
of the mass norm. This argument imposes no tangential wall trace on
mass data. Density and \eqref{frozen:step-horizontal} now give
convergence in $\mathcal E_6$, and
\[
 \mathcal R_\sigma^{13}-I
  =\sum_{i=0}^{12}\mathcal R_\sigma^i(\mathcal R_\sigma-I)
\]
gives the same conclusion for the thirteenth power.
Density and \eqref{frozen:step-contraction} give both limits
on $\mathcal E$ as well.
\end{proof}

\begin{lemma}[The basic energy trajectory]\label{frozen:basic}
For every $g\in\mathcal E$, the homogeneous frozen system has a unique
trajectory $y=(v,\xi)\in C([0,T];\mathcal E)$ with $v\in L^2(0,T;V)$,
and
\begin{equation}\label{frozen:basic-bound}
 \sup_{0\le t\le T}\left\{\norm{y(t)}_{\mathcal E}^2
                   +2\int_0^t a(v,v)\dd s\right\}\le\norm g_{\mathcal E}^2.
\end{equation}
\end{lemma}
\begin{proof}
For step length $\tau$, set $y^n=\mathcal R_\tau y^{n-1}$.
The velocity test and the discrete surface equation give the exact
identity
\[
 \norm{y^n}_{\mathcal E}^2+\norm{y^n-y^{n-1}}_{\mathcal E}^2
                   +2\tau a(v^n,v^n)=\norm{y^{n-1}}_{\mathcal E}^2.
\]
First let the datum have a derivative $q^0\in\mathcal E$ satisfying
the frozen equation at zero. Such data include $\mathcal R_\sigma g$,
with $q^0=(\mathcal R_\sigma g-g)/\sigma$, and are dense by the
step convergence and the energy contraction. Differences of steps
give $q^n=(y^n-y^{n-1})/\tau=\mathcal R_\tau q^{n-1}$ and
$\norm{q^n}_{\mathcal E}\le Q:=\norm{q^0}_{\mathcal E}$.
Let $y_\tau$ be the piecewise linear interpolation and $\bar y_\tau$
the right constant interpolation. For two step lengths,
\[
 \ip{(y_\tau-y_\eta)'}{\bar y_\tau-\bar y_\eta}_{\mathcal E}
                  =-a(\bar v_\tau-\bar v_\eta,\bar v_\tau-\bar v_\eta).
\]
Also $\norm{y_\tau-\bar y_\tau}_{\mathcal E}\le\tau Q$.
Consequently
\[
 \tfrac12\partial_t\norm{y_\tau-y_\eta}_{\mathcal E}^2
          \le2Q^2(\tau+\eta),\qquad
 \sup_{t\le T}\norm{y_\tau-y_\eta}_{\mathcal E}^2
          \le4TQ^2(\tau+\eta).
\]
This proves a strong continuous energy limit. Approximation of an
arbitrary datum, followed by the discrete contraction, gives the same
limit for every $g\in\mathcal E$. The integrated momentum equation
against fixed $\Phi\in\mathscr W$ and the surface equation pass to
the limit, the latter in distributions. For uniqueness convolve a
difference of two solutions in time on an interior interval. Its
smoothed velocity $v_r$ belongs to $\mathscr W$ because
$Bv_r=\partial_t\xi_r/\sqrt\alpha\in\dot H^1$. Testing by $v_r$
and using this identity yields
$\frac12\partial_t\norm{(v_r,\xi_r)}_{\mathcal E}^2+a(v_r,v_r)=0$.
Integrate, remove the convolution in $C\mathcal E$ and $L^2V$ on
compact subintervals, and take the left endpoint to zero using the
strong energy trace. The difference vanishes.
For each $t$ sum the discrete identity up to the first mesh point
at or beyond $t$. The interpolants converge in energy there and the
constant velocities converge weakly in $L^2(0,t;V)$. Thus
\[
 \norm{y(t)}_{\mathcal E}^2+2\int_0^t a(v,v)\dd s
 \le\liminf_{\tau\downarrow0}
 \left(\norm{y^{\lceil t/\tau\rceil}}_{\mathcal E}^2+
 2\tau\sum_{n\le\lceil t/\tau\rceil} a(v^n,v^n)\right)\le\norm g_{\mathcal E}^2.
\]
Taking the supremum of this sum proves \eqref{frozen:basic-bound}.
\end{proof}

\subsection{Spatial regularization and time convolution}

\begin{lemma}[Spatial regularization by iterated resolvents]\label{frozen:thirteen}
For $\mathcal E_r=H_X^r\times\dot H^{r+1}$, using Fourier weights
also when $r$ is a half integer, one has
\begin{equation}\label{frozen:thirteen-bound}
 \mathcal R_\sigma^{13}:\mathcal E_0\longrightarrow
                       V_X^6\times\dot H^{15/2}.
\end{equation}
Its norm may depend on the fixed $\sigma,\eps,K$.
The smoothed basic trajectory $\mathcal R_\sigma^{13}y(t)$ is a
trajectory of the same homogeneous frozen system.
\end{lemma}
\begin{proof}
For a smooth zero-mean $b$, a stream-function extension gives a
bottom-zero solenoidal $\Phi_b$ with
$B\Phi_b=b$ and $\norm{\Phi_b}_V\le C_{\eps,K}\norm b_{H^{1/2}}$.
Indeed prescribe top stream-function value $-\partial_X^{-1}b$ and bottom
value and normal derivative zero, use the $H^2$ trace extension,
and take its rotated gradient. Thus, if
$|K_0(f,B\Phi)|\le A\norm\Phi_V$, then
$\partial_X (c_0f_X)\in H^{-1/2}$ with norm at most $C_{\eps,K}A$.
Writing its zero-mean primitive as $g\in H^{1/2}$, one has
\[
 c_0f_X=g+C_f,\qquad
 C_f=-\frac{\int c_0^{-1}g}{\int c_0^{-1}}.
\]
Multiplication by $c_0^{-1}$ and the zero mean of $f$ give
\begin{equation}\label{frozen:half-dual}
 \norm f_{H^{3/2}}\le C_{\eps,K}
              \sup_{\Phi\in\mathscr W\setminus\{0\}}
                         \frac{|K_0(f,B\Phi)|}{\norm\Phi_V}.
\end{equation}
Apply $\partial_X^j$, $0\le j\le6$, to the uneliminated static momentum:
\begin{align}\label{frozen:half-row}
 \sqrt\alpha K_0(\partial_X^j\xi_\sigma,B\Phi)
 ={}&-\sigma^{-1}\sum_{b=0}^j\binom jb
             M^{[b]}(\partial_X^{j-b}(v_\sigma-g_v),\Phi)\notag\\
 &-\sum_{b=0}^j\binom jb a^{[b]}(\partial_X^{j-b}v_\sigma,\Phi)
 -\sqrt\alpha\sum_{b=1}^j\binom jb
                        K_0^{[b]}(\partial_X^{j-b}\xi_\sigma,B\Phi).
\end{align}
The last terms have the integral
$\int(\partial_X^bc_0)\partial_X^{j-b+1}\xi_\sigma(B\Phi)_X$.
For $1\le b\le j\le6$, the two factors in
$(\partial_X^bc_0)\partial_X^{j-b+1}\xi_\sigma$ lie in $H^2$
and $H^b$, respectively. Thus the product is in $H^{1/2}$, with norm
at most $C_K\norm{\xi_\sigma}_{H^{j+1}}$. It pairs with
$(B\Phi)_X\in H^{-1/2}$ by the trace estimate. Hence
\eqref{frozen:half-dual} gives
\[
 \sqrt\alpha\norm{\xi_\sigma}_{H^{j+3/2}}
 \le C_{\eps,K}\{\sigma^{-1}\norm{v_\sigma-g_v}_{H_X^j}
           +\norm{v_\sigma}_{V_X^j}
           +\sqrt\alpha\norm{\xi_\sigma}_{H^{j+1}}\}.
\]
Since $\norm{v_\sigma}_{H_X^{j+1}}\le C_\eps\norm{v_\sigma}_{V_X^j}$,
the step maps $\mathcal E_j$ into $\mathcal E_{j+1/2}$.
Horizontal Fourier weights preserve the flux constraints, so interpolation
between the endpoints $j$ and $j+1$ for $0\le j\le5$ gives
$\mathcal R_\sigma:\mathcal E_{j+1/2}\to\mathcal E_{j+1}$.
Twelve steps reach $\mathcal E_6$ and the thirteenth supplies the
$V_X^6$ and $H^{15/2}$ norms just proved.

For completeness, two different steps commute by the concrete identity
\begin{equation}\label{frozen:steps-commute}
 \mathcal R_\sigma\mathcal R_\tau g
 =\mathcal R_\tau\mathcal R_\sigma g
 =\frac{\sigma\mathcal R_\sigma g-\tau\mathcal R_\tau g}{\sigma-\tau},\qquad \sigma\ne\tau.
\end{equation}
Indeed, denote the quotient on the right by $y_*$. Then
\[
 \frac{y_*-\mathcal R_\tau g}{\sigma}
 =\frac{y_*-\mathcal R_\sigma g}{\tau}
 =\frac{\mathcal R_\sigma g-\mathcal R_\tau g}{\sigma-\tau}.
\]
Taking the same linear combination of the two equations
\eqref{frozen:step-equation} gives the step equations for $y_*$
with each of these difference quotients. Uniqueness proves the claim,
which is immediate for equal steps. Apply it at every Euler node and
pass to the continuous energy limit. It follows that
$\mathcal R_\sigma^{13}y(t)$ has initial state
$\mathcal R_\sigma^{13}g$ and solves the same evolution. It belongs
to $C(V_X^6\times H^{15/2})$ by \eqref{frozen:thirteen-bound}.
\end{proof}

\begin{lemma}[Time smoothing and strong tests]\label{frozen:tests}
For the trajectories furnished by Lemma~\ref{frozen:thirteen},
forward time convolution produces solutions with all the regularity
needed for the horizontal, wall-acceleration and static surface tests.
More generally, the test regularity holds after forward convolution
of any frozen trajectory in $C\mathcal E_6\cap
L^2(V_X^6\times\dot H^{15/2})$ on a slightly larger finite interval,
including one with the constant force of \eqref{frozen:equation}.
For such a trajectory with initial velocity in $V$ one has
$v\in CV\cap H^1H$. The uniform energy estimates will be independent
of the smoothing parameters.
\end{lemma}
\begin{proof}
Choose $\rho\in C_c^\infty((1,2))$, $\rho\ge0$, $\int\rho=1$,
and put $v_r(t)=\int r^{-1}\rho(s/r)v(t+s)\dd s$, with the same
definition for $\xi_r$. Fixed coefficients make both equations commute
with convolution. Its integral is one, so a constant force is unchanged.
All time derivatives of $v_r$ lie in $V_X^6$ and those of $\xi_r$
in $H^{15/2}$. Write $w_r=R_0z_{v_r}$ and
$\widetilde\pi_r=\pi_r-\pi_*$, where $\pi_*=0$ in the homogeneous
case and $\pi_*=-\sqrt\alpha\,\kappa_\eps(h_0)/\eps$, independent of
$Y$, in the forced case. For each $m\ge0$ the complete traction
problem for $(\partial_t^mw_r,\partial_t^m\widetilde\pi_r)$ has data
\[
 F_m=-\partial_t^{m+1}w_r
       +\mathbf1_{m=0}\sqrt\alpha(\partial_X \kappa_\eps(h_0),0),\qquad
 t_m=-\frac{\sqrt\alpha}{\eps}\partial_X (c_0\partial_t^m\xi_{r,X})n_0.
\]
The force indicator is omitted for the homogeneous system.
Here $n_0$ is the unit normal and
$N_0=(-\eps h_{0,X},1)=\sqrt{1+\eps^2 h_{0,X}^2}\,n_0$ is the normal used in
\eqref{pc:stokes-low-est}. Both versions of the traction lie in $H^{11/2}$.
To identify this Stokes problem, use the solenoidal test
$\zeta=R_0z_\Phi$ in \eqref{a2:weak-stokes} with zero divergence datum. We have $\operatorname{div}_{\phi_0}\zeta=0$,
$J_0\zeta_1=P_\Phi$ and $N_0\cdot\zeta=\eps B\Phi$, so the added
body force gives $\sqrt\alpha\,\ell_{h_0}(\Phi)$ when present, and
\[
 -\int_\TT\sqrt{1+\eps^2 h_{0,X}^2}\,t_m\cdot\zeta
 =\sqrt\alpha\int_\TT\partial_X(c_0\partial_t^m\xi_{r,X})B\Phi
 =-\sqrt\alpha K_0(\partial_t^m\xi_r,B\Phi).
\]
By \eqref{frozen:cap-density} the test identity extends from
$\mathscr W$ to $V$ by horizontal Fourier truncation.
Testing the difference of the two velocity equations by the velocity difference identifies the solutions by coercivity. The full prescribed
traction fixes the pressure constant. Apply Proposition~\ref{pc:stokes-low}
at each stage simultaneously for all time orders,
\[
 \begin{array}{c|c|c}
 F_m\text{ known in}&\text{Stokes order}&(\partial_t^mw_r,\partial_t^m\widetilde\pi_r)\\\hline
 H^1&3&H^3\times H^2\\
 H^3&5&H^5\times H^4\\
 H^5&7&H^7\times H^6
 \end{array}
\]
Thus the force involving time order $m+1$ is already available for
the next stage. For the local calculation of Lemma~\ref{s2:local-second}
and \eqref{A:local-strip}, take $a=2/3$ and choose
$\widetilde\chi$ equal to one near the closure of $S_a$ and zero
near the top. This second cutoff serves only to establish regularity
at fixed parameters. For $w=\partial_t^mw_r$,
$p=\partial_t^m\widetilde\pi_r$, the localized force and divergence are
\[
 \begin{aligned}
 F_{\rm loc}
 &=\widetilde\chi F_m-2\nabla_{\phi_0}\widetilde\chi\cdot\nabla_{\phi_0}w
  -(\Delta_{\phi_0}\widetilde\chi)w+p\nabla_{\phi_0}\widetilde\chi,\\
 \operatorname{div}_{\phi_0}(\widetilde\chi w)
 &=\nabla_{\phi_0}\widetilde\chi\cdot w .
 \end{aligned}
\]
Here $F_m\in H^6$ since $\partial_X\kappa_\eps(h_0)\in H^6$ and
$\partial_t^{m+1}w_r\in H^7$. The localized data belong to $H^6$
and $H^7$, respectively, with zero traction. Stokes order eight
therefore gives $H^8\times H^7$ on $S_a$. Restoring $\pi_*\in H^7$
preserves the stated orders. Since $h_0\in H^9$, the same velocity
orders hold for $z_{v_r}=R_0^{-1}w_r$. Thus
$\partial_X^6z_{v_r}\in H^2(S_a)$ and
$\partial_X^6\pi_r\in H^1(S_a)$, where $S_a=\TT\times(0,a)$.
Horizontal differences preserve this strip, and the two wall tests
of \eqref{ls:localized-force}--\eqref{s2:wall-induction}
vanish near its artificial upper boundary. Through five horizontal derivatives
the global orders suffice for the strong equations. At order six
the global stress traction is interpreted in $H^{-1/2}$ by
\eqref{pressure:green-derivative}, first against smooth tests
by horizontal integration and then by density. The local orders
justify the sixth wall test, whose initial form vanishes with the time factor.
The constants of this regularity argument need not be uniform.

The following trace argument assumes the stated trajectory spaces.
For a homogeneous trajectory before elliptic smoothing these spaces
will first be obtained in Lemma~\ref{frozen:unit}. For the forced
solution we apply the argument after constructing its integral
representation below. For the strong $V$ trace, the exact density
\eqref{frozen:cap-density} writes the velocity equation as
$M(v_t,\Phi)+a(v,\Phi)=F(t)(\Phi)$ with
$\norm F_{H^*}\le C_K\sqrt\alpha(\norm\xi_{H^3}+K)$.
Expand in the static generalized eigenvectors
$a(e_j,\Phi)=\lambda_jM(e_j,\Phi)$, orthonormal for $M$.
These eigenvectors exist by compactness of $V\hookrightarrow H$
at fixed $\eps$. Set $c_n=M(v,e_n)$ and $F_n=F(e_n)$.
The scalar equation $c_n'+\lambda_nc_n=F_n$ follows by density of
$\mathscr W$ in $V$. Test by $c_n'$, use Young's inequality and sum
to obtain for $P>N\ge0$
\[
 \begin{aligned}
 &\sup_{t\le T}\sum_{N<n\le P}\lambda_n|c_n(t)|^2+
       \int_0^T\sum_{N<n\le P}|c_n'|^2\dd t\\
 &\qquad\le 2\sum_{n>N}\lambda_n|c_n(0)|^2+
              2\int_0^T\sum_{n>N}|F_n|^2\dd t.
 \end{aligned}
\]
Both tails tend to zero by $v(0)\in V$ and $F\in L^2H^*$.
The series thus converges in $CV\cap H^1H$ to the given velocity.
Under the same hypotheses, forward
convolution consequently converges in $C(H_X^6\cap V)\cap L^2V_X^6$,
with surface convergence in $CH^7\cap L^2H^{15/2}$.

When uniform weighted bounds are available, the weak limits of
the corresponding derivatives are identified in distributions.
In particular, suppose that the pressures are bounded in $L^2H^1$
on each $[a,T]$, $a>0$, and their gradients bounded in $L^1H_X^5$
on $[0,T]$. Let $P_N$ project
$(\partial_X^j\nabla_\eps\pi)_{j=0}^5$ to finitely many horizontal Fourier
and vertical cosine modes. On each $[a,T]$, $a>0$, the low
$L^2H^1$ pressure bound gives weak $L^2$ convergence of these
finite coefficient vectors. Their distributional limit is the
corresponding vector of the limiting pressure. The functional
$q\mapsto\int_a^T|q(t)|\dd t$ is convex and weakly lower
semicontinuous on this finite-vector $L^2$ space. Hence, if $C_T$
is the uniform bound for the approximating $L^1H_X^5$ norms,
\[
 \int_a^T\left|P_N(\partial_X^j\nabla_\eps\pi)_{j=0}^5\right|\dd t
 \le\liminf_r\int_a^T
       \left|P_N(\partial_X^j\nabla_\eps\pi_r)_{j=0}^5\right|\dd t
 \le C_T.
\]
First let $N\uparrow\infty$ using Parseval and monotone convergence,
and then let $a\downarrow0$. This proves the full $L^1H_X^5$
bound for the limiting pressure gradient. Once that bound is obtained,
forward time convolution of this gradient converges strongly in
$L^1H_X^5$ by continuity of Bochner translations.
\end{proof}

\subsection{A unit-interval estimate for data in \texorpdfstring{$\mathcal E_6$}{E6}}

\begin{lemma}[The unit interval estimate]\label{frozen:unit}
For the homogeneous frozen system with initial state
$(f,\eta_0)\in H_X^6\times\dot H^7$, put
\[
 d=\norm f_{H_X^6}+\norm{\eta_0}_{H^7},\qquad
 X(T)=\sup_{t\le T}(\norm v_{H_X^6}+\norm\xi_{H^7})
       +\norm v_{L^2(0,T;V_X^6)}
       +\sqrt\alpha\norm{Z_6(\xi)}_{L^2(0,T)}.
\]
For $0<T\le1$,
\begin{equation}\label{frozen:unit-bound}
 X(T)+\sup_{0<t\le T}\sqrt t\norm{v(t)}_V
                  +\norm{\sqrt t\,v_t}_{L^2(0,T;H)}\le C_Kd.
\end{equation}
The trajectory is continuous in $\mathcal E_6=H_X^6\times\dot H^7$.
\end{lemma}
\begin{proof}
We first use the regularized trajectories of
Lemmas~\ref{frozen:thirteen} and \ref{frozen:tests}.
In the estimates let $d$ denote the norm of the regularized
initial state until the final passage to the limit. Set $e=\sup\norm\xi_{H^7}$,
$B_6=\norm v_{L^2V_X^6}$, and
$S=\sqrt\alpha\norm{Z_6(\xi)}_{L^2}$.
The two original equations give
\begin{equation}\label{frozen:unit-energy}
 \frac12\frac{\dd}{\dd t}\{M(v,v)+K_0(\xi,\xi)\}+a(v,v)=0,
 \qquad \int_0^T\norm v_V^2\dd t\le C_Kd^2.
\end{equation}
For $F_\xi(\Phi)=-\sqrt\alpha K_0(\xi,B\Phi)$,
\eqref{frozen:cap-density} gives
$|F_\xi(\Phi)|\le C_K\sqrt\alpha\norm\xi_{H^3}\norm\Phi_H$.
Testing the velocity equation by $tv_t$ gives
\[
 tM(v_t,v_t)+\frac12\frac{\dd}{\dd t}\{t a(v,v)\}
       =\frac12a(v,v)+tF_\xi(v_t).
\]
Use $|tF_\xi(v_t)|\le\frac12tM(v_t,v_t)
+C_K\alpha t\norm\xi_{H^3}^2$ and integrate:
\begin{equation}\label{frozen:unit-weight}
 \sup_{t\le T}t\norm v_V^2+\int_0^Tt\norm{v_t}_H^2\dd t
             \le C_K(d^2+\alpha T^2e^2).
\end{equation}
The initial term $t a(v,v)|_{t=0}$ vanishes. For the low graph
estimate only, subtract the complete linear capillary pressure as in
\eqref{entry:low-graph-capillary},
\[
 \pi_{\rm lin}=-\frac{\sqrt\alpha}{\eps}\partial_X(c_0\xi_X),\quad
 \widehat\pi=\pi-\pi_{\rm lin},\quad
 -\nabla_\eps\pi_{\rm lin}=\sqrt\alpha\,\partial_X^2(c_0\xi_X)e_1 .
\]
The adjusted traction vanishes and the additional force costs at most
$C_K\sqrt\alpha\norm\xi_{H^3}$. By \eqref{pressure:general-base-estimate},
$\norm z_{H_\eps^2}\le C_K(\norm{v_t}_H+\sqrt\alpha\norm\xi_{H^3})$
for $z=z_v$. Since $\int_0^T t\norm\xi_{H^3}^2\dd t\le T^2e^2/2$,
\eqref{frozen:unit-weight} gives
\begin{equation}\label{frozen:unit-graph}
 \begin{aligned}
 L_w&:=\norm{\sqrt t\,v_t}_{L^2H}
                  +\norm{\sqrt t\,z}_{L^2H_\eps^2}\\
 &\le C_K(d+\sqrt\alpha\,T e)
 \le C_K(d+\eps T X).
 \end{aligned}
\end{equation}
Here $e\le X=X(T)$ and $\sqrt\alpha=\sqrt{\Rr}\eps^2$
with $0<\eps\le1$.

Return to the original pressure $\pi$. The linearized capillary
traction is still present. With $\chi=\chi^{\mathrm{wall}}$ from
Lemma~\ref{pressure:observation} put
\[
 V_6=\norm v_{V_X^6},\quad Y_6=\norm{\chi z_{YY}}_{H_X^6},\quad
 A_\chi=\norm{\chi z_t}_{H_X^6},\quad G_5=\norm{\nabla_\eps\pi}_{H_X^5}.
\]
Write $R_5$ for the $H_X^5$ norm of the pressure gradient due to
normal strain and linear curvature. Apply \eqref{pressure:local-graph-eq}
to the original solenoidal field, using $A_\chi\le A_6\le\sqrt7 A_\chi$
for its sum of seven norms. Apply \eqref{s2:wall-response} to the
pressure induced by wall shear. This yields
\begin{equation}\label{frozen:unit-wall}
 \begin{aligned}
 Y_6&\le C_K(A_\chi+V_6+\eps^{-1}G_5),\\
 G_5&\le C_K\eps(\sqrt{V_6Y_6}+V_6)+R_5.
 \end{aligned}
\end{equation}
Corollary~\ref{pressure:wall-absorption} absorbs
$C_K\sqrt{V_6Y_6}\le Y_6/2+C'_K V_6$ after substitution and gives
\[
 Y_6\le C_K(A_\chi+V_6+\eps^{-1}R_5).
\]
In Lemma~\ref{entry:wall-test} take $t$ in place of $\tau$.
There is no bulk force, so $Q_6=0$. The chart $\phi_0=Yh_0$
is fixed, whence $(a_\chi)_t=0$ at fixed arguments.
The tested identity is \eqref{entry:wall-test-four}, and its
viscous form is \eqref{entry:wall-test-viscous}. Their initial
weighted form vanishes for each regularized trajectory.

Write $A_w=\norm{\sqrt t A_\chi}_{L^2}$,
$Y_w=\norm{\sqrt t Y_6}_{L^2}$ and
$R_5^{\mathrm{wt}}=\norm{\sqrt t R_5}_{L^2}$.
By \eqref{frozen:unit-graph}, $\int_0^T tL_{\rm low}^2\dd t\le L_w^2$.
With this contribution retained in
\eqref{entry:wall-test-estimate}, we obtain
\begin{equation}\label{frozen:unit-wall-weight}
 A_w^2\le C_K\{(1+T)B_6^2+L_w^2+\eps^{-2}(R_5^{\mathrm{wt}})^2\},\qquad
 Y_w\le C_K(A_w+\sqrt T B_6+\eps^{-1}R_5^{\mathrm{wt}}).
\end{equation}
The second bound follows by integrating the pointwise bound for $Y_6$
obtained from \eqref{frozen:unit-wall} with weight $t$.
No initial form norm enters the right side,
and the uniform estimates pass through the regularization limit
at the end of this proof.
The linearized case following \eqref{entry:R-cap-point}
and the fixed-chart estimate \eqref{entry:R-normal-point} give
\[
 R_5\le C_K\left[\eps V_6+\sqrt\alpha
       \{\norm\xi_{H^7}^{1/2}Z_6(\xi)^{1/2}
                          +\eps Z_6(\xi)+\norm\xi_{H^7}\}\right].
\]
Thus, with $R_5^{L^1}=\norm{R_5}_{L^1}$,
\begin{equation}\label{frozen:unit-remainder}
 R_5^{L^1}+R_5^{\mathrm{wt}}\le C_K\{\eps\sqrt T B_6
    +\alpha^{1/4}T^{3/4}\sqrt{eS}
    +\eps\sqrt T S+\sqrt\alpha T e\}
                   \le C_K\eps\sqrt T X.
\end{equation}
Indeed, for $D=\sqrt\alpha\norm\xi_{H^7}^{1/2}Z_6(\xi)^{1/2}$
the two applications of H\"older give
\[
 \begin{aligned}
 \norm D_{L^1}&\le\sqrt\alpha\,e^{1/2}T^{3/4}\norm{Z_6(\xi)}_{L^2}^{1/2}
 =\alpha^{1/4}\sqrt{eS}\,T^{3/4},\\
 \norm{\sqrt t D}_{L^2}
 &\le\sqrt\alpha\,e^{1/2}\left(\int_0^Tt^2\dd t\right)^{1/4}
         \norm{Z_6(\xi)}_{L^2}^{1/2}
 =3^{-1/4}\alpha^{1/4}\sqrt{eS}\,T^{3/4}.
 \end{aligned}
\]
Since $\alpha^{1/4}=\Rr^{1/4}\eps$ and $T\le1$,
$\eps^{-2}(R_5^{\mathrm{wt}})^2\le C_KTX^2$.
Equations \eqref{frozen:unit-graph}--\eqref{frozen:unit-remainder}
imply $A_w+Y_w\le C_K(X+d)$. The remaining wall pressure is
integrable by H\"older's inequality with exponents $4,4,2$:
\begin{equation}\label{frozen:unit-pressure-integral}
 \begin{split}
 \int_0^T\sqrt{V_6Y_6}\dd t
 &=\int_0^T V_6^{1/2}(\sqrt tY_6)^{1/2}t^{-1/4}\dd t
 \le\sqrt2 T^{1/4}B_6^{1/2}Y_w^{1/2},\\
 \norm{G_5}_{L^1}+\norm{\sqrt t G_5}_{L^2}
 &\le C_K\eps(T^{1/4}+\sqrt T)(X+d).
 \end{split}
\end{equation}
Here $\norm{t^{-1/4}}_{L^2(0,T)}=\sqrt2 T^{1/4}$, and for the
weighted estimate $\int_0^TtV_6Y_6\dd t\le\sqrt T B_6Y_w$.

First use the linearized load on the fixed chart with zero body
density, then differentiate as in \eqref{entry:row-full}.
Once the principal capillary form is on the left, the remaining
surface term is
\[
 -\sqrt\alpha\int_\TT [\partial_X^j,c_0]\xi_X\,\partial_X (B\Phi).
\]
The geometry increment vanishes, but spatial commutators with the
fixed coefficients remain. By \eqref{s4:viscous-comm},
\eqref{s4:cap-comm} and the pressure and normal strain bounds
following \eqref{entry:row-full}, for $0\le j\le6$ we have
\[
 \begin{aligned}
 |F_{H,j}(\Phi)|&\le C_K G_5\norm\Phi_H,\\
 |F_{V,j}(\Phi)|&\le C_K\left(\sum_{r<j}\norm{\partial_X^rv}_V
       +\eps V_6+\sqrt\alpha\,\eps\norm\xi_{H^7}\right)\norm\Phi_V .
 \end{aligned}
\]
Test with $\Phi_j=\partial_X^jv-\theta\sqrt\alpha l_{h_0,\partial_X^j\xi}$.
In \eqref{s4:combined} the mass rates and the viscous difference
vanish. The fixed-geometry transpose estimate in
Lemma~\ref{entry:surface-test} bounds the remaining mass term
by $C_K\theta\Rr\norm{\partial_X^jv}_V^2$, absorbed with the same choice of
$\theta$. By \eqref{s2:lift-mass-bounds} and
\eqref{s2:lift-dissipation-bound},
\[
 \sup_{t\le T}\norm{\Phi_j}_H\le C_K X,\qquad
 \norm{\Phi_j}_{L^2V}\le C_K X .
\]
The integrated pressure work is at most $C_K\norm{G_5}_{L^1}X$.
The normal strain and capillary commutator contribute at most
$C_K\eps(B_6+\sqrt{\alpha T}\,e)X\le C_K\eps X^2$ since $T\le1$.
For the lower viscous terms, use
$\norm{\Phi_j}_V\le C_K(\norm{\partial_X^jv}_V+\theta\sqrt\alpha Z_0(\partial_X^j\xi))$
and Young's inequality with a quarter of the row dissipation.
With the fixed row weights of \eqref{s4:weighted-sum} the remainder
is absorbed by reversing the order of summation,
\[
 C_K\sum_{j=0}^6\rho^j\sum_{r<j}\int_0^T\norm{\partial_X^rv}_V^2\dd t
 \le \frac{C_K\rho}{1-\rho}
       \sum_{r=0}^5\rho^r\int_0^T\norm{\partial_X^rv}_V^2\dd t.
\]
Here $\rho$ denotes the weight base, chosen so that the ratio
including $C_K$ is at most $1/4$ after normalization by coercivity.
The initial modified energies sum to at most $C_Kd^2$.
Taking the time supremum and retaining the integrated dissipation gives
\[
 X^2\le C_Kd^2+C_K\norm{G_5}_{L^1}X+C_K\eps X^2.
\]
Combining with \eqref{frozen:unit-pressure-integral}, choosing
$\eps$ small, and using
$C_K\eps dX\le\frac14X^2+C_K\eps^2d^2$ proves $X\le C_Kd$.
Only $\eps$ has been restricted, independently of $d$.
Equation \eqref{frozen:unit-weight} proves the weighted assertion.

Apply the just proved bound first to differences of the time-smoothed
homogeneous trajectories at fixed $\sigma$. Their initial states converge
in $\mathcal E_6$ by \eqref{frozen:thirteen-bound} and continuity of
the basic trajectory. Pass to this limit. Now $\mathcal R_\sigma^{13}g\to g$
in $\mathcal E_6$ by Lemma~\ref{frozen:step-bounds} and the telescoping identity in its proof.
Applying the same bound to differences again gives convergence in
$C\mathcal E_6$, both dissipation spaces and the two weighted norms.
The basic energy limit identifies the trajectory. This proves
\eqref{frozen:unit-bound} with the original $d$. For fixed $\eps$
the surface dissipation gives $L^2 H^{15/2}$ by its Fourier weight.
Successive unit intervals give all these spaces on finite intervals.
For initial data in $\mathcal F$ the trace argument in
Lemma~\ref{frozen:tests} now applies.
\end{proof}

\subsection{Time derivatives and the velocity primitive}

Equip $\Sigma=\dot H^1(\TT)$ with $\|\zeta\|_\Sigma^2=K_0(\zeta,\zeta)$
and write $\|u\|_M^2=M(u,u)$. For mean-zero $\zeta$ with
$Z_0(\zeta)<\infty$, equivalently $\zeta\in\dot H^{3/2}$ at fixed
$\eps$, define $Q\zeta=-\sqrt\alpha l_{h_0,\zeta}\in V$ by
\begin{equation}\label{frozen:Q-definition}
 a(Q\zeta,\Phi)=\sqrt\alpha K_0(\zeta,B\Phi).
\end{equation}
The integral for $\Phi\in\mathscr W$ extends by boundary duality
to $\Phi\in V$. By \eqref{s2:lift-dissipation-bound},
$\norm{Q\zeta}_V\asymp_K\sqrt\alpha Z_0(\zeta)$.
The first estimate in \eqref{s2:lift-mass-bounds} extends $Q$ by
density to $\Sigma\to H$. For $u\in V$ the trace $Bu$ is only in
$H^{1/2}$, so a separate transposition is needed.
Given $g\in H$, solve $a(q,\Phi)=M(g,\Phi)$. Then
\[
 \begin{aligned}
 M(g,Q(\sqrt\alpha Bu))
 &=-\alpha M(g,l_{h_0,Bu})\\
 &=\Rr\big\langle\delta_X(z_{u,2}|_1),c_0\,\delta_X(z_{q,2}|_1)
     \big\rangle_{H_{\eps,\Sigma}^{-1/2},H_{\eps,\Sigma}^{1/2}}.
 \end{aligned}
\]
The last pairing with its prefactor is bounded by
$C_K\norm u_V\norm g_H$ by \eqref{s2:lift-mass-bounds}.
Together these give
\begin{equation}\label{frozen:Q-mass}
 \norm{Q\zeta}_M\le C_K\norm\zeta_\Sigma,\qquad
 \norm{Q(\sqrt\alpha Bu)}_M\le C_K\norm u_V .
\end{equation}

\begin{lemma}[Time tests and the pure-velocity gain]
\label{frozen:low-kernels}
For the homogeneous frozen solution and every integer $k\ge0$,
\begin{equation}\label{frozen:general-kernel}
 \begin{split}
 \norm{\partial_t^ku}_M+\norm{\partial_t^k\xi}_\Sigma
       &\le C_k t^{-k}\norm{(u(0),\xi(0))}_{\mathcal E},\\
 \norm{\partial_t^ku}_V+\norm{Q\partial_t^k\xi}_V
       &\le C_k t^{-k-1/2}\norm{(u(0),\xi(0))}_{\mathcal E}.
 \end{split}
\end{equation}
For initial state $(f,0)$ and $t\ge1$,
\begin{equation}\label{frozen:pure-kernel}
 \begin{split}
 \norm{\partial_t^ku}_M&\le C_k t^{-k-1}\norm f_H,\\
 \norm{\partial_t^k\xi}_\Sigma&\le C_k t^{-k-1/2}\norm f_H,\\
 \norm{\partial_t^ku}_V+\norm{Q\partial_t^k\xi}_V
       &\le C_k t^{-k-1}\norm f_H.
 \end{split}
\end{equation}
For the same initial state the primitives
$\mathcal U(t)=\int_0^tu(s)\dd s$ and $\Xi(t)=\int_0^t\xi(s)\dd s$ satisfy
\begin{equation}\label{frozen:low-primitives}
 \sup_{t\ge0}(\norm{\mathcal U}_V+\norm{Q\Xi}_V)\le C_K\norm f_H.
\end{equation}
\end{lemma}
\begin{proof}
Start with the regularized homogeneous trajectories in
Lemmas~\ref{frozen:thirteen} and \ref{frozen:tests}, with
general initial displacement.
Put $u_k=\partial_t^ku$, $\xi_k=\partial_t^k\xi$, $q_k=Q\xi_k$,
and
\[
 E_k=\norm{u_k}_M^2+\norm{\xi_k}_\Sigma^2,\qquad
 D_k^2=a(u_k,u_k)+a(q_k,q_k).
\]
The differentiated original equations are
\begin{equation}\label{frozen:time-parent}
 M((u_k)_t,\Phi)+a(u_k+q_k,\Phi)=0,\qquad
 (\xi_k)_t=\sqrt\alpha Bu_k.
\end{equation}
By \eqref{frozen:cap-density} and \eqref{frozen:Q-definition}
the momentum identity extends from $\mathscr W$ to $V$.
In particular $q_k$ is admissible without an $H^1$ trace assumption
on $Bq_k$.
Choose fixed small $\theta>0$ and set
$\widehat E_k=E_k+2\theta M(u_k,q_k)$.
By \eqref{frozen:Q-mass}, $\frac12E_k\le\widehat E_k\le2E_k$.
Differentiating the cross term using the original equations gives
\begin{equation}\label{frozen:modified-identity}
 \tfrac12\widehat E_k'
 =-a(u_k,u_k)-\theta a(u_k,q_k)-\theta a(q_k,q_k)
                  +\theta M(u_k,Q(\sqrt\alpha Bu_k)).
\end{equation}
If $a(u,u)\ge\lambda_*\norm u_M^2$, the mixed terms obey
\[
 \theta|a(u_k,q_k)|\le\tfrac\theta2a(q_k,q_k)
                                  +\tfrac\theta2a(u_k,u_k),\qquad
 \theta|M(u_k,Q(\sqrt\alpha Bu_k))|
                     \le C_K\theta \lambda_*^{-1/2}a(u_k,u_k).
\]
Choose $\theta$ to absorb both velocity terms. We obtain
\begin{equation}\label{frozen:modified-decay}
 \widehat E_k'+cD_k^2\le0.
\end{equation}
Testing \eqref{frozen:time-parent} by $u_{k+1}$ gives the mass
part of $E_{k+1}$. For its surface part use
\[
 a(u_k,q_{k+1})=\sqrt\alpha K_0(\xi_{k+1},Bu_k)
 =K_0(\xi_{k+1},\xi_{k+1}).
\]
Adding the two identities gives
\begin{equation}\label{frozen:adjacent}
 E_{k+1}=-a(u_k+q_k,u_{k+1})+a(u_k,q_{k+1})
                                \le2D_kD_{k+1}.
\end{equation}
If $\int t^mD_k^2\le A$, multiply
\eqref{frozen:modified-decay} at level $k+1$ by $t^{m+2}$.
The derivative of the weight is bounded, using the adjacent identity,
by
\[
 C_m\int t^{m+1}D_kD_{k+1}
 \le\tfrac c2\int t^{m+2}D_{k+1}^2+C_m\int t^mD_k^2.
\]
This controls $\sup t^{m+2}E_{k+1}$ and
$\int t^{m+2}D_{k+1}^2$ by $C_mA$ since the weighted initial term
vanishes. Applying \eqref{frozen:adjacent} once more gives
\[
 \int t^{m+1}E_{k+1}\le
 2\left(\int t^mD_k^2\right)^{1/2}
  \left(\int t^{m+2}D_{k+1}^2\right)^{1/2}.
\]
Thus on every finite interval starting at zero,
\begin{equation}\label{frozen:weighted-induction}
 \sup t^{m+2}E_{k+1}+\int t^{m+2}D_{k+1}^2
                           +\int t^{m+1}E_{k+1}\le C_m A.
\end{equation}
Moreover $|(D_k^2)'|\le2D_kD_{k+1}$. Averaging over $[t/2,t]$ gives
\[
 \begin{aligned}
 D_k(t)^2 &\le \frac2t\int_{t/2}^t D_k^2
      +2\int_{t/2}^t D_kD_{k+1}\\
 &\le C_m t^{-m-1}(A+\sqrt A\,(C_mA)^{1/2}).
 \end{aligned}
\]
Start with $m=0,k=0$ in \eqref{frozen:modified-decay} and
iterate with $m=2k$. This proves \eqref{frozen:general-kernel}.

We now remove both regularizations for arbitrary energy data.
On $[\delta,T]$, $\delta>0$, apply \eqref{frozen:general-kernel}
to differences, first removing the time convolution at fixed
$\sigma$ and then taking $\sigma\downarrow0$. In both limits the
initial states converge in $\mathcal E$. Thus every time derivative
of the state converges in $C([\delta,T];\mathcal E)$ and the velocity
and static response derivatives converge in $C([\delta,T];V)$.
Passing to the limit in the time integral identities identifies
these as strong derivatives. At order zero the difference estimate
\eqref{frozen:modified-decay} gives convergence of $u,Q\xi$ in
$L^2(0,T;V)$ down to zero. Equation \eqref{s2:lift-dissipation-bound}
identifies the latter limit. The kinematic equation yields
$Bu(t)=\xi_t(t)/\sqrt\alpha\in\Sigma$ for $t>0$, so $u(t)\in\mathscr W$.

We can now impose the exact initial condition $(f,0)$.
Regularizing this datum could introduce a displacement $\eta$ and
a term $\int_0^T K_0(\xi,\eta)$ bounded in absolute value by
$\tfrac12\int_0^T\norm\xi_\Sigma^2+\tfrac T2\norm\eta_\Sigma^2$.
This estimate removes the error for fixed $T$, without yielding an all-time bound.
For the limiting trajectory, $\sqrt\alpha B\mathcal U=\xi$. On $[\delta,t]$
test momentum with $\mathcal U$, using
\[
 \begin{aligned}
 M(u_t,\mathcal U)&=\partial_t M(u,\mathcal U)-\norm u_M^2,\qquad
 a(u,\mathcal U)=\tfrac12\partial_t a(\mathcal U,\mathcal U),\\
 \sqrt\alpha K_0(\xi,B\mathcal U)&=\norm\xi_\Sigma^2 .
 \end{aligned}
\]
Since $\norm{\mathcal U(\delta)}_V\le\sqrt\delta\norm u_{L^2(0,\delta;V)}$,
integration and $\delta\downarrow0$ give
\begin{equation}\label{frozen:primitive-identity}
 \tfrac12a(\mathcal U(t),\mathcal U(t))+\int_0^t\norm\xi_\Sigma^2\dd s
      =\int_0^t\norm u_M^2\dd s-M(u(t),\mathcal U(t)).
\end{equation}
Korn's inequality and the basic energy give
$|M(u(t),\mathcal U(t))|\le\frac14a(\mathcal U(t),\mathcal U(t))+C_K\norm f_H^2$
and $\int_0^\infty\norm u_M^2\le C_K\norm f_H^2$.
Hence $\sup\norm{\mathcal U}_V^2+\int_0^\infty E_0\le C_K\norm f_H^2$.
Multiplying \eqref{frozen:modified-decay} by $t$ and integrating,
the initial endpoint vanishes by continuity in $\mathcal E$ and
$\int\widehat E_0\le2\int E_0$. Thus
$\sup tE_0+\int tD_0^2\le C_K\norm f_H^2$.
Repeat the weighted induction with $m=2k+1$ on $[\delta,t]$.
At every level the lower endpoint
$\delta^{2k+1}\widehat E_k(\delta)$ is $O(\delta)$ by
\eqref{frozen:general-kernel}. Hence
$E_k(t)\le C_kt^{-2k-1}\norm f_H^2$ and
$D_k(t)\le C_kt^{-k-1}\norm f_H$.

The velocity estimate in \eqref{frozen:pure-kernel} already
follows by Korn's inequality. We give a second argument that will
also apply to translated graphs. For two pure-velocity solutions,
differentiate on $\delta\le s\le t-\delta$. With the second solution
evaluated at $t-s$, symmetry gives
\[
 \begin{aligned}
 \partial_s M(u_f,u_g)&=-\sqrt\alpha K_0(\xi_f,Bu_g)
                          +\sqrt\alpha K_0(Bu_f,\xi_g)\\
 &=\partial_s K_0(\xi_f,\xi_g).
 \end{aligned}
\]
Use the midpoint and let $\delta\downarrow0$ by energy continuity.
Then
\begin{equation}\label{frozen:midpoint}
 M(u_f(t),g)=M(u_f(t/2),u_g(t/2))
                         -K_0(\xi_f(t/2),\xi_g(t/2)).
\end{equation}
After $k$ time derivatives each summand is $2^{-k}\binom{k}{j}$
times a product of a $j$th and a $(k-j)$th state derivative.
The last state bounds make it at most
$C_kt^{-k-1}\norm f_H\norm g_H$.
The mass dual norm proves the velocity line of
\eqref{frozen:pure-kernel}. Finally $Q\Xi=\int_0^tQ\xi(s)\dd s$
in $V$ by \eqref{s2:lift-dissipation-bound} and the integrated
static estimate. Integrating momentum gives
$a(Q\Xi,\Phi)=M(f-u,\Phi)-a(\mathcal U,\Phi)$.
Its $V$ dual bound proves \eqref{frozen:low-primitives}.
\end{proof}

\begin{corollary}[Local estimates at every horizontal order]
\label{frozen:graded-local}
For $0\le j\le6$, with $\mathcal E_j=H_X^j\times\dot H^{j+1}$,
\begin{equation}\label{frozen:graded-bound}
 \sup_{t\le1}\norm{(v,\xi)(t)}_{\mathcal E_j}
       +\norm v_{L^2(0,1;V_X^j)}
       +\sqrt\alpha\norm{Z_j(\xi)}_{L^2(0,1)}
                  \le C_K\norm{(v(0),\xi(0))}_{\mathcal E_j}.
\end{equation}
\end{corollary}
\begin{proof}
At $j=0$ use \eqref{frozen:modified-decay} and the two-sided
static response estimate; at $j=6$ use Lemma~\ref{frozen:unit}.
For the state interpolate the evaluation maps at a fixed $t$ and
then take the supremum. Interpolate the two $L^2$ outputs separately
as linear trajectory maps, taking Fourier multipliers for the surface.
Horizontal Fourier weights preserve divergence and the bottom trace, and
\[
 Z_j(\xi)^2=\sum_{k\ne0}(1+k^2)^j
           \frac{|k|^6}{1+(\eps|k|)^3}|\widehat\xi(k)|^2.
\]
Thus interpolation preserves the common $\eps$ frequency factor.
Density and the uniform bound also give $C\mathcal E_j$ continuity.
\end{proof}

\subsection{A static positive form for the primitive}

The primitive bound controls the accumulated forcing created when
the coefficients are differentiated in the horizontal direction.
The following scalar estimate will bound that primitive and its
time derivatives using a positive static form; it will close the
sixth-order induction below.

\begin{lemma}[A scalar convolution estimate]\label{frozen:scalar}
Let $\lambda_n\ge0$ and let $R$ be strongly measurable with values
in $\ell^2$. Set
\[
 w_n(t)=\int_0^t\lambda_ne^{-\lambda_n(t-s)}R_n(s)\dd s .
\]
Use the $\ell^2$ norm for $w,R$. If
$R\in W^{1,\infty}_{\rm loc}((0,\infty);\ell^2)$ and
$B_0=\sup_{s>0}\norm{R(s)}$ and
$B_1=\sup_{s>0}s\norm{R'(s)}$ are finite, then
\begin{equation}\label{frozen:scalar-bounded}
 \sup_{t>0}\norm{w(t)}\le C(B_0+B_1).
\end{equation}
More generally, suppose $B_0<\infty$, $\tau_*>0$,
$R\in W^{k+1,\infty}_{\rm loc}([\tau_*,\infty);\ell^2)$, and
$s^j\norm{R^{(j)}(s)}\le B_j$ for $s\ge\tau_*$ and
$1\le j\le k+1$. Then
\begin{equation}\label{frozen:scalar-late}
 t^k\norm{w^{(k)}(t)}\le C_k\sum_{j=0}^{k+1}B_j,
                  \qquad t\ge4\tau_*.
\end{equation}
The bounds are independent of the number and size of the
$\lambda_n$.
\end{lemma}
\begin{proof}
Write $\Lambda=\operatorname{diag}(\lambda_n)$. The elementary
maximum of $x^me^{-x}$ gives
$\norm{\Lambda^me^{-r\Lambda}}\le C_mr^{-m}$.
To remove the nonintegrable endpoint in the first kernel, write
\begin{equation}\label{frozen:scalar-cancellation}
 w(t)=(I-e^{-t\Lambda})R(t)
   +\int_0^t\Lambda e^{-(t-s)\Lambda}\{R(s)-R(t)\}\dd s.
\end{equation}
For $s\le t/2$, the operator norm is at most $C/t$ and
$\norm{R(s)-R(t)}\le2B_0$. For $s\ge t/2$,
$\norm{R(s)-R(t)}\le2B_1(t-s)/t$.
The last factor $t-s$ cancels the singularity of the kernel.
These two integrals are bounded by $CB_0$ and $CB_1$, proving
\eqref{frozen:scalar-bounded}.

Fix $t_0\ge4\tau_*$ and choose a smooth cutoff $\chi_0(s/t_0)$
which is zero for $s\le t_0/4$ and one for $s\ge t_0/2$.
Split $R=(1-\chi_0)R+\chi_0R$ while differentiating at $t=t_0$.
For the first part all $k$ derivatives fall on the kernel, where
$t_0-s\ge t_0/2$, giving
\[
 \left\|\int_0^{t_0/2}(-\Lambda)^k
       \Lambda e^{-(t_0-s)\Lambda}(1-\chi_0)R(s)\dd s\right\|
                  \le C_kt_0^{-k}B_0.
\]
For strong derivatives let $F=\chi_0 R$, $G=R-F$, keeping $t_0$
fixed, and denote the corresponding convolutions by $w_F,w_G$.
Write $P_N$ for projection onto the first $N$ coordinates.
For $t\in I_0=[3t_0/4,5t_0/4]$ the support of $G$ is separated
from $t$ by at least $t_0/4$. Thus for $0\le j\le k$
\[
 \sup_{t\in I_0}\norm{\partial_t^j(I-P_N)w_G(t)}
 \le C_jt_0^{-j-1}\int_0^{t_0/2}\norm{(I-P_N)R(s)}\dd s\longrightarrow0 .
\]
For each coordinate move $j$ derivatives onto $F$, which vanishes
near zero. One more integration by parts, using
$\partial_s e^{-(t-s)\Lambda}=\Lambda e^{-(t-s)\Lambda}$, gives
\[
 \partial_t^jP_Nw_F(t)=P_NF^{(j)}(t)
     -\int_0^t e^{-(t-s)\Lambda}P_NF^{(j+1)}(s)\dd s .
\]
Since $F^{(j)}(0)=0$ and the exponential is contractive, for $M>N$
\[
 \sup_{0\le t\le5t_0/4}\norm{\partial_t^j(P_M-P_N)w_F(t)}
 \le 2\int_0^{5t_0/4}\norm{(I-P_N)F^{(j+1)}(s)}\dd s\longrightarrow0 .
\]
Both limits follow by dominated convergence. Uniform convergence
at successive orders passes the finite-dimensional time integral
identities to the limit and gives strong $C^k$ regularity on $I_0$.
On the support of the cutoff the product rule gives
\[
 \norm{F^{(j)}}\le C_j t_0^{-j}\sum_{i=0}^j B_i,\qquad 0\le j\le k+1 .
\]
In particular,
\[
 \norm{\partial_t^kw_F(t_0)}\le
 \norm{F^{(k)}(t_0)}+\int_0^{t_0}\norm{F^{(k+1)}(s)}\dd s
 \le C_kt_0^{-k}\sum_{j=0}^{k+1}B_j .
\]
Together with the separated part this proves \eqref{frozen:scalar-late}.
\end{proof}

\begin{lemma}[Spectral representation of the primitive]
\label{frozen:positive-primitive}
On $V$ with inner product $a$, consider the closed positive form
\[
 \ell(v,\Phi)=\alpha K_0(Bv,B\Phi),\qquad v,\Phi\in\mathscr W.
\]
Suppose $w\in H^1_{\mathrm{loc}}([0,\infty);V)$,
$w(0)=0$, $w-R\in L^2_{\mathrm{loc}}\mathscr W$, and
\begin{equation}\label{frozen:positive-equation}
 a(w_t,\Phi)+\ell(w-R,\Phi)=0,\qquad\Phi\in\mathscr W.
\end{equation}
Under the corresponding hypotheses on $R$ in $V$ the conclusions of
Lemma~\ref{frozen:scalar} hold in the $a$ norm.
In particular, for the pure-velocity solution, they
apply to
\begin{equation}\label{frozen:positive-actual}
 w=Q\Xi,\qquad R=\mathcal U+Q\Xi.
\end{equation}
\end{lemma}
\begin{proof}
Let $V_0=\ker B$ and let $V_1$ be its $a$ orthogonal complement.
The minimizer of $a(v,v)$ at prescribed trace is the unique lift
in $V_1$. By \eqref{s2:trace-norm} and \eqref{s2:trace-right-inverse}
the squared trace norm is
\[
 \inf_{Bw=g} a(w,w)\asymp_K \norm g_{\mathcal B_\eps}^2
 =\sum_{k\ne0}(|k|^{-2}+\eps^3|k|)|\widehat g(k)|^2.
\]
Thus $\mathscr W\cap V_1$ with the $\ell$ norm embeds compactly
in $V_1$ at fixed $\eps$, since $\dot H^1$ embeds compactly in
$\mathcal B_\eps$. The form domain is complete by the minimum lift
and dense by projecting $\mathscr W$ orthogonally onto $V_1$.
For $f\in V_1$, solve $\ell(Tf,\Phi)=a(f,\Phi)$ on this domain
by Lax--Milgram. As an operator on $V_1$, $T$ is compact,
self-adjoint, positive and injective. Its $a$ orthonormal eigenbasis
$\{\psi_n\}$ satisfies, with reciprocal eigenvalues $\lambda_n$,
\[
 \ell(\psi_n,\Phi)=\lambda_n a(\psi_n,\Phi),\qquad
 \lambda_n>0,\quad\Phi\in\mathscr W .
\]
The identity extends to the whole domain since both sides vanish
on $V_0$. Testing \eqref{frozen:positive-equation} on $V_0$
gives a constant component, hence zero. In the other directions
use only the difference in the form domain,
\[
 \ell(w-R,\psi_n)=\ell(\psi_n,w-R)=\lambda_n a(\psi_n,w-R).
\]
For $w_n=a(w,\psi_n)$ and $R_n=a(R,\psi_n)$ this gives
$w_n'+\lambda_n w_n=\lambda_nR_n$. Apply Lemma~\ref{frozen:scalar}
to the projection of $R$ onto $V_1$. Projection is contractive
and the strong derivative conclusion transfers by Parseval.
No uniform lower bound on the eigenvalues is used.

For \eqref{frozen:positive-actual}, the kinematic equation gives
$B\mathcal U=\xi/\sqrt\alpha$. Hence
$a(w_t,\Phi)=a(Q\xi,\Phi)=\sqrt\alpha K_0(\xi,B\Phi)
=\ell(\mathcal U,\Phi)$. This is \eqref{frozen:positive-equation},
since $w-R=-\mathcal U$. Here $\mathcal U\in\mathscr W$, and $Q\xi\in L^2_{\mathrm{loc}}V$
by the static energy estimate. Thus the equation is legitimate
even when $w$ and $R$ separately have no $H^1$ flux trace.
By \eqref{frozen:low-primitives}, $R$ is bounded for all time.
For $R'=u+Q\xi$ the bounds \eqref{frozen:general-kernel}
and \eqref{frozen:pure-kernel} give
$t\norm{R'}_V\le C_K\sqrt t\norm f_H$ on $0<t\le1$ and
$t\norm{R'}_V\le C_K\norm f_H$ for $t\ge1$.
The latter estimate extends to $t^j\norm{R^{(j)}}_V$ for every $j\ge1$,
with a constant also depending on $j$.
\end{proof}

\subsection{Translations of the fixed geometry}

Horizontal derivatives also differentiate the nonconstant chart
coefficients. Translating the graph organizes these commutator
terms into a finite induction: at each translation order, the
new forcing contains only lower translation orders.
We now differentiate only the translated graphs
$h_\vartheta(X)=h_0(X+\vartheta)$.
Let $M_\vartheta,a_\vartheta,K_\vartheta$ be their three forms and
write $M^{[b]}=\partial_\vartheta^bM_\vartheta|_0$, and similarly
for $a^{[b]},K_0^{[b]}$. These are coefficient derivatives, with their
arguments held fixed.

\begin{lemma}[Coefficient bounds for translations]
\label{frozen:coefficients}
For $0\le b\le6$,
\begin{equation}\label{frozen:coefficient-bounds}
 \begin{aligned}
 |M^{[b]}(u,v)|&\le C_K\norm u_H\norm v_H,\\
 |a^{[b]}(u,v)|&\le C_K\norm u_V\norm v_V,\\
 |K_0^{[b]}(\xi,\eta)|&\le C_K\norm\xi_\Sigma\norm\eta_\Sigma,\\
 \sqrt\alpha|K_0^{[b]}(\Xi,B\Phi)|
       &\le C_K\norm{Q\Xi}_V\norm\Phi_V .
 \end{aligned}
\end{equation}
In the last line $Z_0(\Xi)<\infty$ and $\Phi\in V$.
All constants are uniform for small $\eps$.
\end{lemma}
\begin{proof}
The mass matrix is
$C_0=\bigl(\begin{smallmatrix}(1+G_0^2)/J_0&G_0\\G_0&J_0
\end{smallmatrix}\bigr)$ with $J_0=h_0$, $G_0=\eps Yh_{0,X}$.
Its sixth derivative uses at most $h_0^{(7)}\in L^\infty$.
In the full viscous form the coefficients multiply first scaled
derivatives and zero-order velocities. Their sixth derivatives
use at most $h_0^{(8)}\in H^1\subset L^\infty$.
The coefficient product estimate and Korn's inequality give the
first two bounds.

Writing $K_0^{[b]}(\xi,\eta)=\int c_b\xi_X\eta_X$, the chain rule gives
\begin{equation}\label{frozen:curvature-coefficient}
 c_b=\partial_X^b(1+\eps^2h_{0,X}^2)^{-3/2},\qquad
 \norm{c_b}_{H^2}\le C_K\eps^2\quad(1\le b\le6).
\end{equation}
The highest derivative here is $h_0^{(9)}$ in $L^2$.
The undifferentiated coefficient and its reciprocal have bounded
$H^2$ norms. This proves the third bound. For the last,
\eqref{s2:surface-multiplier-bound} and
\eqref{s2:lift-dissipation-bound} give
\[
 \begin{aligned}
 K_0^{[b]}(\Xi,B\Phi)&=\langle-\partial_X(c_b\Xi_X),B\Phi\rangle_{
           \mathcal B_\eps^*,\mathcal B_\eps},\\
 \sqrt\alpha|K_0^{[b]}(\Xi,B\Phi)|
 &\le C_K\sqrt\alpha Z_0(\Xi)\norm\Phi_V
 \le C_K\norm{Q\Xi}_V\norm\Phi_V .
 \end{aligned}
\]
For fixed input $Z_0(\eta)<\infty$, difference quotients of the
coercive equation give the operator derivatives
$Q^{[b]}=\partial_\vartheta^b Q_{h_\vartheta}|_0$ via
\[
 a(Q^{[b]}\eta,\Phi)=\sqrt\alpha K_0^{[b]}(\eta,B\Phi)
  -\sum_{i=1}^b\binom bi a^{[i]}(Q^{[b-i]}\eta,\Phi).
\]
Induction gives $\norm{Q^{[b]}\eta}_V\le C_K\norm{Q\eta}_V$.
In \eqref{frozen:R-static} below we apply the fixed operator $Q$
to differentiated data.
\end{proof}

\begin{proposition}[Decay at six horizontal orders]
\label{frozen:translation-decay}
For the homogeneous solution with initial state $(f,0)$ and
$0\le j\le6$,
\begin{equation}\label{frozen:horizontal-decay}
 \norm{u(t)}_{H_X^j}\le C_Kt^{-1}\norm f_{H_X^j},\qquad
 \norm{\xi(t)}_{H^{j+1}}\le C_Kt^{-1/2}\norm f_{H_X^j},
                         \qquad t\ge1,
\end{equation}
and
\begin{equation}\label{frozen:horizontal-primitive}
 \sup_{t\ge0}\left\|\int_0^t u(s)\dd s\right\|_{H_X^j}
                                      \le C_K\norm f_{H_X^j}.
\end{equation}
\end{proposition}
\begin{proof}
Use $\mathcal S_h(t)$ for the homogeneous solution operator on graph $h$.
Uniqueness and horizontal translation give, with
$\mathcal T_\vartheta f(X,Y)=f(X+\vartheta,Y)$,
\begin{equation}\label{frozen:covariance}
 \mathcal S_{h_\vartheta}(t)=\mathcal T_\vartheta
                         \mathcal S_{h_0}(t)\mathcal T_{-\vartheta}.
\end{equation}
For $0\le p\le6$, differentiate at fixed $f\in H_X^p$ and denote
the components by $(u^{[p]},\xi^{[p]})$. Thus
\[
 \begin{aligned}
 (u^{[p]},\xi^{[p]})(t)
 &=\left.\partial_\vartheta^p\mathcal S_{h_\vartheta}(t)(f,0)\right|_0\\
 &=\sum_{b=0}^p(-1)^b\binom pb\partial_X^{p-b}
       \mathcal S_{h_0}(t)(\partial_X^bf,0).
 \end{aligned}
\]
Set $d_p^{\mathrm{in}}=\norm f_{H_X^p}$. For $p>0$ the initial
state vanishes. The formula follows first on smooth inputs, then by
density using \eqref{frozen:graded-bound} on each term. In fact,
on any fixed $[0,L]$, successive unit intervals give
\[
 \begin{aligned}
 &\norm{(u^{[p]},\xi^{[p]})}_{C\mathcal E}+
 \norm{u^{[p]}}_{L^2 V}+\sqrt\alpha\norm{Z_0(\xi^{[p]})}_{L^2}
 \le C_{K,p,L}d_p^{\mathrm{in}},\\
 &\sup_{t\le L}\big(\norm{\mathcal U^{[p]}(t)}_V+\norm{Q\Xi^{[p]}(t)}_V\big)\\
 &\qquad\le\sqrt L\big(\norm{u^{[p]}}_{L^2 V}+\norm{Q\xi^{[p]}}_{L^2 V}\big)
 \le C_{K,p,L}d_p^{\mathrm{in}} .
 \end{aligned}
\]
The primitives start at zero and the last estimate uses
\eqref{s2:lift-dissipation-bound}. The same bounds for nearby
translations justify differentiation in each trajectory norm.

We induct on $p$ with $\tau_0=1$ and $\tau_p=8\tau_{p-1}$.
The base case is Lemma~\ref{frozen:low-kernels}. For $1\le p\le6$
first prove \eqref{frozen:param-state} and \eqref{frozen:param-velocity}
for every $m\ge0$ on $t\ge2\tau_{p-1}$, using all time orders
at lower translation orders. We then separate the primitives and
obtain \eqref{frozen:param-diss} on $t\ge\tau_p$ and
\eqref{frozen:param-primitive} on the entire time axis.
The estimates are
\begin{align}
 \norm{\partial_t^mu^{[p]}}_H+\norm{\partial_t^m\xi^{[p]}}_\Sigma
       &\le C_{K,p,m}d_p^{\mathrm{in}} t^{-m-1/2},\label{frozen:param-state}\\
 \norm{\partial_t^mu^{[p]}}_H
       &\le C_{K,p,m}d_p^{\mathrm{in}} t^{-m-1},\label{frozen:param-velocity}\\
 \norm{\partial_t^mu^{[p]}}_V+\norm{Q\partial_t^m\xi^{[p]}}_V
       &\le C_{K,p,m}d_p^{\mathrm{in}} t^{-m-1},\label{frozen:param-diss}\\
 \sup_{t\ge0}\big(\norm{\mathcal U^{[p]}(t)}_V+\norm{Q\Xi^{[p]}(t)}_V\big)
        &\le C_{K,p}d_p^{\mathrm{in}}.
 \label{frozen:param-primitive}
\end{align}
Here $\mathcal U^{[p]}=\int_0^t u^{[p]}(s)\dd s$ and
$\Xi^{[p]}=\int_0^t \xi^{[p]}(s)\dd s$.

\emph{A comparison identity with a fixed backward solution.}
Let $(v,\zeta)$ solve the homogeneous equation for $h_0$ with
initial state $(g,\eta)$ and let $(u_\vartheta,\xi_\vartheta)$
denote the forward solution with fixed initial state $(f,0)$ on
the translated graph. All backward arguments are $t-s$ and
$v_t$ denotes differentiation in the backward solution's own time.
Write $\Delta M=M_\vartheta-M$ and likewise for the other forms.
For $0<\rho<t/2$ differentiate on $[\rho,t-\rho]$ to obtain
\[
 \begin{aligned}
 &\frac{\dd}{\dd s}\{M_\vartheta(u_\vartheta,v)
                            -K_\vartheta(\xi_\vartheta,\zeta)\}\\
 &\quad=-\Delta a(u_\vartheta,v)
  -\sqrt\alpha\,\Delta K(Bu_\vartheta,\zeta)
  -\Delta M(u_\vartheta,v_t).
 \end{aligned}
\]
On $[\rho,t-\rho]$ first use $(\xi_\vartheta)_s=\sqrt\alpha Bu_\vartheta$
and transfer its time derivative to the smooth backward surface
$\zeta(t-s)$, keeping both endpoint terms. Leave $v_t(t-s)$ in the
mass term. Differentiating $p$ times in $\vartheta$ now requires only
the continuous energy traces and $L^2V$ dependence in
\eqref{frozen:covariance}. Each difference of coefficients vanishes
at $\vartheta=0$. Hence at least one derivative hits a coefficient
and the forward index in each integral is $\ell=p-b<p$.
On $[t/2,t-\rho]$ transfer the surface derivative back to $\xi^{[\ell]}$
and the mass derivative to $u^{[\ell]}$. This is legitimate since
$t/2\ge\tau_{p-1}$. On the first half use the velocity primitive
for the viscous term. In particular the expression with $(\xi^{[\ell]})_t$
below on the first half is interpreted by this integration by parts.
We can now pass to the limit as $\rho\downarrow0$. The resulting identity is
\begin{equation}\label{frozen:two-trajectory}
 \begin{aligned}
 &M(u^{[p]}(t),g)-K_0(\xi^{[p]}(t),\eta)\\
 &=M^{[p]}(f,v(t))
  -\sum_{b=1}^p\binom pb\{M^{[b]}(u^{[p-b]}(t),g)
                   -K_0^{[b]}(\xi^{[p-b]}(t),\eta)\}\\
 &\quad-\sum_{b=1}^p\binom pb
       (I_{\mathrm{visc}}^{b,p-b}+I_K^{b,p-b}+I_M^{b,p-b}).
 \end{aligned}
\end{equation}
Here, with $\ell=p-b$,
\[
 \begin{aligned}
 I_{\mathrm{visc}}^{b,\ell}&=\lim_{\rho\downarrow0}
             \int_\rho^{t-\rho}a^{[b]}(u^{[\ell]}(s),v(t-s))\dd s,\\
 I_K^{b,\ell}&=\lim_{\rho\downarrow0}
             \int_\rho^{t-\rho}K_0^{[b]}((\xi^{[\ell]})_t(s),\zeta(t-s))\dd s,\\
 I_M^{b,\ell}&=\lim_{\rho\downarrow0}
             \int_\rho^{t-\rho}M^{[b]}(u^{[\ell]}(s),v_t(t-s))\dd s .
 \end{aligned}
\]
The first half of $I_K^{b,\ell}$ is always read in the integrated
form below, without assuming $\partial_t\xi^{[\ell]}\in L^1\Sigma$ near zero.
For $c=t/2$, integration by parts on $[\rho,c]$ in the
viscosity and surface terms, and on $[c,t-\rho]$ in the mass
term, gives the following limits:
\begin{align}
 I_{\mathrm{visc}}^{b,\ell}
 ={}&a^{[b]}(\mathcal U^{[\ell]}(c),v(c))
   +\int_0^c a^{[b]}(\mathcal U^{[\ell]}(s),v_t(t-s))\dd s
   \notag\\
   &+\int_0^c a^{[b]}(u^{[\ell]}(t-s),v(s))\dd s,
                         \label{frozen:half-viscosity}\\
 I_K^{b,\ell}
 ={}&K_0^{[b]}(\xi^{[\ell]}(c),\zeta(c))
   +\int_0^c K_0^{[b]}(\xi^{[\ell]}(s),\zeta_t(t-s))\dd s
   \notag\\
   &+\int_0^c K_0^{[b]}((\xi^{[\ell]})_t(t-s),\zeta(s))\dd s,
                         \label{frozen:half-surface}\\
 I_M^{b,\ell}
 ={}&-M^{[b]}(u^{[\ell]}(t),g)+M^{[b]}(u^{[\ell]}(c),v(c))\notag\\
 &+\int_0^c M^{[b]}(u^{[\ell]}(s),v_t(t-s))\dd s
   +\int_0^c M^{[b]}((u^{[\ell]})_t(t-s),v(s))\dd s.
                         \label{frozen:half-mass}
\end{align}
The sign $\partial_s v(t-s)=-v_t(t-s)$ produces
$-M^{[b]}(u^{[\ell]}(t),g)$ in \eqref{frozen:half-mass}, cancelling the
corresponding endpoint of \eqref{frozen:two-trajectory} after substitution.
Here are the endpoint limits and their regularity. The local
$C\mathcal E_0$ continuity and $L^2V$ velocity bounds, their
parameter versions from \eqref{frozen:covariance}, and the
positive-time bounds give
\[
 \begin{aligned}
 a^{[b]}(\mathcal U^{[\ell]}(\rho),v(t-\rho))&\longrightarrow0,\\
 \mathcal U^{[\ell]}(\rho)&\longrightarrow0\quad\hbox{in }V,\\
 K_0^{[b]}(\xi^{[\ell]}(\rho),\zeta(t-\rho))&\longrightarrow0,\\
 \xi^{[\ell]}(\rho)&\longrightarrow0\quad\hbox{in }\Sigma,\\
 -M^{[b]}(u^{[\ell]}(t-\rho),v(\rho))&\longrightarrow-M^{[b]}(u^{[\ell]}(t),g),\\
 v(\rho)&\longrightarrow g\quad\hbox{in }H.
 \end{aligned}
\]
The first convergence also follows directly from
$\norm{\mathcal U^{[\ell]}(\rho)}_V\le\sqrt\rho\,\norm{u^{[\ell]}}_{L^2(0,\rho;V)}$.
The initial and final pairings in
\eqref{frozen:two-trajectory} converge by the same
$C\mathcal E_0$ traces, with $\xi^{[\ell]}(0)=0$ and
$(v,\zeta)(0)=(g,\eta)$. Every integral after this integration
by parts has the ordinary integrable majorant displayed below.
These bounds justify the truncated limits defining $I_K^{b,\ell}$
and $I_M^{b,\ell}$ for the stated energy data.
For higher time derivatives the exact rule is
\begin{equation}\label{frozen:half-derivatives}
 \begin{aligned}
 \frac{\dd^m}{\dd t^m}\int_0^{t/2}F(s)G(t-s)\dd s
 ={}&\int_0^{t/2}F(s)G^{(m)}(t-s)\dd s\\
 &+\frac12\sum_{j=0}^{m-1}
   \left(\frac{\partial_s+\partial_r}{2}\right)^{m-1-j}
     [F(s)G^{(j)}(r)]_{s=r=t/2}.
 \end{aligned}
\end{equation}
Thus every differentiated integral places its time derivatives at
an argument at least $t/2$.
For example, for $1\le r\le m$ the midpoint derivative
$\partial_t^r[\mathcal U^{[\ell]}(t/2)]$ equals
$2^{-r}(\partial_t^{r-1}u^{[\ell]})(c)$, of $V$ norm at most
$C_{K,r}d_\ell^{\mathrm{in}} t^{-r}$. For $r=0$ use the all-time
primitive bound. Pairing with the $(m-r)$th derivative of $v(t/2)$
costs $C_{K,m}t^{-m+r-1/2}\norm{(g,\eta)}_{\mathcal E}$ and thus
gives the required power $t^{-m-1/2}$.

\emph{Decay of the state at translation order $p$.}
For this and the velocity estimate it suffices that $t\ge2\tau_{p-1}$,
so all large arguments are at least $\tau_{p-1}$.
Take arbitrary $(g,\eta)\in\mathcal E$ in
\eqref{frozen:two-trajectory}. The lower-order primitive bound
and \eqref{frozen:general-kernel} give, for example,
\[
 |a^{[b]}(\mathcal U^{[\ell]}(c),v(c))|\le C_Kd_\ell^{\mathrm{in}} t^{-1/2}\norm{(g,\eta)}_{\mathcal E},
 \quad
 \int_0^c|a^{[b]}(\mathcal U^{[\ell]},v_t(t-s))|
 \le C_Kd_\ell^{\mathrm{in}} t\cdot t^{-3/2}\norm{(g,\eta)}_{\mathcal E}.
\]
For the remaining viscosity integral use
$\norm{u^{[\ell]}(t-s)}_V\le C_Kd_\ell^{\mathrm{in}}t^{-1}$ and
$\int_0^c\norm v_V\le C_K\sqrt t\norm{(g,\eta)}_{\mathcal E}$.
The surface integrals use
$\int_0^c\norm{\xi^{[\ell]}}_\Sigma\le C_Kd_\ell^{\mathrm{in}}\sqrt t$ and
$\int_0^c\norm\zeta_\Sigma\le C_Kt\norm{(g,\eta)}_{\mathcal E}$.
Their large-time factors are respectively $t^{-1}$ and $t^{-3/2}$.
The mass integrals use
$\int_0^c\norm{u^{[\ell]}}_H\le C_Kd_\ell^{\mathrm{in}}\log(2+t)$ and
$\int_0^c\norm v_H\le C_Kt\norm{(g,\eta)}_{\mathcal E}$,
paired with $t^{-1}$ and $t^{-2}$; since
$t^{-1}\log(2+t)\le Ct^{-1/2}$, they have the required bound.
The coefficient endpoints have the same bound by induction.
For the input endpoint the second line of \eqref{frozen:general-kernel}
and $V\hookrightarrow H$ give the extra half power,
\[
 |M^{[p]}(f,\partial_t^m v(t))|
 \le C_Kd_p^{\mathrm{in}}\norm{\partial_t^m v(t)}_V
 \le C_{K,m}d_p^{\mathrm{in}}t^{-m-1/2}\norm{(g,\eta)}_{\mathcal E}.
\]
Applying \eqref{frozen:half-derivatives} gives an extra $t^{-m}$
in every case. Duality in $\mathcal E$ proves
\eqref{frozen:param-state}.

\emph{Improved velocity decay for zero initial displacement.}
Now take $\eta=0$. The pure backward solution obeys
\eqref{frozen:pure-kernel}; the preceding surface and mass
estimates then gain a half-power. For example, their integral
scales are
\[
 \sqrt t\,t^{-3/2},\quad \sqrt t\,t^{-3/2},\quad
 \log(2+t)t^{-2},\quad \log(2+t)t^{-2},
\]
all bounded by $C/t$. Direct integration of the backward $V$ norm
from $1$ to $c$ in the second-half viscous term would cost
$t^{-1}\log(2+t)$. Use the bounded backward primitive $\mathcal U_g$
and place the derivative at forward time $t-s\ge t/2$,
\begin{equation}\label{frozen:second-primitive}
 \begin{aligned}
 \int_0^c a^{[b]}(u^{[\ell]}(t-s),u_g(s))\dd s
 &=a^{[b]}(u^{[\ell]}(c),\mathcal U_g(c))\\
 &\quad+\int_0^c a^{[b]}((u^{[\ell]})_t(t-s),\mathcal U_g(s))\dd s .
 \end{aligned}
\end{equation}
Its two bounds are $C_Kd_\ell^{\mathrm{in}} t^{-1}\norm g_H$ and
$C_Kd_\ell^{\mathrm{in}} t\cdot t^{-2}\norm g_H$.
The first-half viscosity terms already use bounded $\mathcal U^{[\ell]}$
and the $t^{-1}$, $t^{-2}$ backward $V$ bounds.
The derivative rule \eqref{frozen:half-derivatives} proves the
same conclusion with $t^{-m-1}$. Duality in $H$ gives
\eqref{frozen:param-velocity}.
To verify strong differentiability, let $F(t)$ be the pairing on
the left of \eqref{frozen:two-trajectory} for a unit backward datum.
The scalar estimates at all orders give uniform bounds on compact
late-time intervals. In particular
\[
 \left|\frac{F^{(m)}(t+h)-F^{(m)}(t)}h-F^{(m+1)}(t)\right|
 \le\tfrac12|h|\sup_{0\le\theta\le1}|F^{(m+2)}(t+\theta h)|.
\]
Take the supremum over the unit ball. Since
$(g,\eta)\mapsto(g,-\eta)$ is an isometry, the Riesz representatives
therefore differentiate strongly in $\mathcal E$ at every order.
Taking $\eta=0$ gives the improved velocity bound in the mass norm.

\emph{Separating the primitives and recovering dissipation.}
Integrate momentum from zero before differentiating in $\vartheta$.
This uses only the energy trace at zero. Start with $\Phi\in\mathscr W$
and extend by \eqref{frozen:coefficient-bounds} to $V$. Put
\[
 w^{[p]}=Q\Xi^{[p]},\qquad R^{[p]}=\mathcal U^{[p]}+w^{[p]} .
\]
Here $Q$ is fixed on $h_0$ and only the forward solution is
differentiated. We obtain
\begin{equation}\label{frozen:R-static}
 \begin{aligned}
 a(R^{[p]},\Phi)
 &= -M(u^{[p]},\Phi)+M^{[p]}(f,\Phi)\\
 &\quad-\sum_{b=1}^p\binom pb\big\{
       M^{[b]}(u^{[p-b]},\Phi)\\
 &\qquad\qquad +a^{[b]}(\mathcal U^{[p-b]},\Phi)
       +\sqrt\alpha K_0^{[b]}(\Xi^{[p-b]},B\Phi)\big\}.
 \end{aligned}
\end{equation}
The velocity bound \eqref{frozen:param-velocity} controls the
current order at late times. Together with the lower primitives
and the local estimate up to $2\tau_{p-1}$ this yields
\[
 \sup_{t\ge0}\norm{R^{[p]}(t)}_V\le C_{K,p}d_p^{\mathrm{in}}.
\]
For $m\ge1$ differentiation gives
\begin{equation}\label{frozen:R-time}
 \begin{aligned}
 a(\partial_t^m R^{[p]},\Phi)
 &=-\sum_{b=0}^p\binom pb M^{[b]}(\partial_t^mu^{[p-b]},\Phi)\\
 &\quad-\sum_{b=1}^p\binom pb\big\{
       a^{[b]}(\partial_t^{m-1}u^{[p-b]},\Phi)\\
 &\hspace{16mm}+\sqrt\alpha K_0^{[b]}(\partial_t^{m-1}\xi^{[p-b]},B\Phi)\big\}.
 \end{aligned}
\end{equation}
Coercivity and \eqref{frozen:coefficient-bounds} yield
\[
 \begin{aligned}
 \norm{\partial_t^mR^{[p]}}_V
 &\le C_{K,p}\sum_{b=0}^p\norm{\partial_t^m u^{[p-b]}}_H\\
 &\quad+C_{K,p}\sum_{b=1}^p\big(
   \norm{\partial_t^{m-1}u^{[p-b]}}_V+
   \norm{Q\partial_t^{m-1}\xi^{[p-b]}}_V\big)\\
 &\le C_{K,p,m}d_p^{\mathrm{in}}(t^{-m-1}+t^{-m}),\qquad t\ge2\tau_{p-1}.
 \end{aligned}
\]
At order $p$ only the velocity mass bound enters. All $V$ bounds
use lower translation orders. Since
$\sqrt\alpha B\mathcal U^{[p]}=\xi^{[p]}$,
$w^{[p]}-R^{[p]}=-\mathcal U^{[p]}$ belongs to $L^2_{\rm loc}\mathscr W$.
The local estimate gives $\partial_t w^{[p]}=Q\xi^{[p]}\in L^2_{\rm loc}V$.
Hence $w^{[p]}(0)=0$ and
\[
 a(\partial_t w^{[p]},\Phi)
 =\sqrt\alpha K_0(\xi^{[p]},B\Phi)=\ell(\mathcal U^{[p]},\Phi)
 =-\ell(w^{[p]}-R^{[p]},\Phi).
\]
In Lemma~\ref{frozen:positive-primitive} take $\tau_*=2\tau_{p-1}$.
Estimate \eqref{frozen:scalar-late} applies from
$4\tau_*=8\tau_{p-1}=\tau_p$ onwards. With $k=0$ it bounds $w^{[p]}$
and thus $\mathcal U^{[p]}=R^{[p]}-w^{[p]}$. The local estimate
with $L=\tau_p$ covers the remaining interval in
\eqref{frozen:param-primitive}. For \eqref{frozen:param-diss}
take $k=m+1$, using $R^{[p]}$ through order $m+2$ even when $m=0$.
Indeed,
\[
 \partial_t^m u^{[p]}=\partial_t^{m+1}(R^{[p]}-w^{[p]}),\qquad
 Q\partial_t^m\xi^{[p]}=\partial_t^{m+1}w^{[p]}.
\]
Both $V$ norms are bounded by $C_{K,p,m}d_p^{\mathrm{in}} t^{-m-1}$.
This completes the induction.

Finally differentiate the covariance identity in the form
\[
 \partial_X^j\mathcal S_{h_0}(t)(f,0)=\sum_{p=0}^j\binom jp
 \left.\partial_\vartheta^p\mathcal S_{h_\vartheta}(t)
       (\partial_X^{j-p}f,0)\right|_{\vartheta=0}.
\]
The cost at order $p$ is $\norm{\partial_X^{j-p}f}_{H_X^p}
\le C_j\norm f_{H_X^j}$. Summation and time integration prove
\eqref{frozen:horizontal-decay} and
\eqref{frozen:horizontal-primitive} for $t\ge\tau_6$.
Successive unit intervals cover $[1,\tau_6]$ at a fixed cost
independent of $\eps$. On the first interval \eqref{frozen:graded-bound}
also gives
\[
 \sup_{0\le t\le1}\norm{\mathcal U_f(t)}_{H_X^j}
 \le\sup_{0\le s\le1}\norm{u_f(s)}_{H_X^j}\le C_K\norm f_{H_X^j}.
\]
\end{proof}

\subsection{The time-independent capillary force}

\begin{proof}[Proof of Theorem~\ref{frozen:decay}]
By \eqref{s2:flux} and \eqref{s2:capillary-load} the mass
representative $g$ of the fixed force satisfies
\begin{equation}\label{frozen:force-representative}
 M(g,\Phi)=\ell_{h_0}(\Phi)=\int_\TT\kappa_\eps(h_0)B\Phi
         =\int_\cS\partial_X\kappa_\eps(h_0)P_\Phi.
\end{equation}
Lax--Milgram on $H$ defines $g$. Horizontal differences preserve
divergence and the weak normal wall condition. Test the difference
equation by the same quotient of $g$ before taking its weak limit.
In derivative notation the equation reads
\[
 M(\partial_X^jg,\Phi)=\int_{\mathcal S}
          \partial_X^j(\partial_X \kappa_\eps(h_0),0)\cdot z_\Phi
       -\sum_{b=1}^j\binom jb M^{[b]}(\partial_X^{j-b}g,\Phi).
\]
Testing by $\partial_X^jg$ and inducting to $j=6$ proves
\begin{equation}\label{frozen:force-norm}
 \norm g_{H_X^6}\le C_K K,
\end{equation}
because the largest derivative of $h_0$ is nine.
The homogeneous construction applies to $(g,0)$ without a
bottom trace assumption. By linearity, the actual forced solution is
\begin{equation}\label{frozen:duhamel}
 (v^f,\xi^f)(t)
  =\mathcal S_{h_0}(t)(v_0,0)
       +\sqrt\alpha\int_0^t\mathcal S_{h_0}(s)(g,0)\dd s.
\end{equation}
Let $(\mathcal U_g,\Xi_g)=\int_0^t\mathcal S_{h_0}(s)(g,0)\dd s$.
Integrate the homogeneous equations from zero and use
$\partial_t\mathcal U_g=u_g$ to obtain
\[
 \begin{aligned}
 M(\partial_t\mathcal U_g,\Phi)+a(\mathcal U_g,\Phi)
 +\sqrt\alpha K_0(\Xi_g,B\Phi)&=M(g,\Phi),\\
 \partial_t\Xi_g&=\sqrt\alpha B\mathcal U_g .
 \end{aligned}
\]
Multiplication by $\sqrt\alpha$ gives the original force and zero
initial state. On $[0,T]$, use successive applications
of Lemma~\ref{frozen:unit} and Minkowski's inequality,
\[
 \left\|\int_0^t \mathcal S_{h_0}(t-s)(g,0)\dd s\right\|_{L^2(0,T;V_X^6\times H^{15/2})}
 \le T\norm{\mathcal S_{h_0}(\cdot)(g,0)}_{L^2(0,T;V_X^6\times H^{15/2})}.
\]
The corresponding $C\mathcal E_6$ assertion follows by time integration.
Only finiteness at fixed $T,\eps$ is used here. The capillary density
and Lemma~\ref{frozen:tests} now give $CV\cap H^1H$ for
$v_0\in V$. For the uniform velocity bound use the primitive
\eqref{frozen:horizontal-primitive} directly. Integrating
the $t^{-1}$ norm estimate would introduce a logarithm. We obtain
\[
 \norm{v^f(t)-u_{v_0}(t)}_{H_X^6}
 =\sqrt\alpha\norm{\mathcal U_g(t)}_{H_X^6}\le C_K\sqrt\alpha K.
\]
For the surface, combine the unit interval bound and
\eqref{frozen:horizontal-decay} to get
\[
 \norm{\xi^f(t)-\xi_{v_0}(t)}_{H^7}
 \le C_K\sqrt\alpha K\int_0^t(1+s)^{-1/2}\dd s
 \le 2C_K\sqrt{\alpha t}K,\qquad t\ge1.
\]
Together with \eqref{frozen:horizontal-decay}, these are
\eqref{frozen:decay-bound}. The homogeneous primitive assertion
is \eqref{frozen:horizontal-primitive}.
Uniqueness follows from the homogeneous energy estimate.
\end{proof}

\begin{corollary}[Approximation with the original force]\label{s4:frozen-smooth}
On any $[0,T]$ the forced trajectory with $v_0\in H_X^6\cap V$
is the limit of trajectories $(v_r^f,\xi_r^f)$ satisfying the same
forced equations, kinematics and full traction, with the test
regularity of Lemma~\ref{frozen:tests}. In particular
\begin{equation}\label{s4:initial-r}
 d_r:=\norm{v_r^f(0)-v_0}_{H_X^6\cap V}
       +\norm{\xi_r^f(0)}_{H^7}\longrightarrow0.
\end{equation}
The convergence is strong in $C\mathcal E_6$, $CV$ for the velocity,
and both dissipation spaces. Moreover
$\partial_t v_r^f\to\partial_t v^f$ in $L^2(0,T;H)$.
If the bounds for the pressure gradients in $L^2(0,T;t\,\dd t;H_X^5)$
and $L^1(0,T;H_X^5)$ are uniform in $r$, both pass to the limit
with the same constants.
\end{corollary}
\begin{proof}
Construct \eqref{frozen:duhamel} on $[0,T+1]$ and apply only
the forward time convolution of Lemma~\ref{frozen:tests} to
the entire forced trajectory with $2r<1$. Its normalization preserves
the fixed curvature force. Elliptic steps were used for the homogeneous
construction and need not preserve that force. Time translation in the
spaces of Theorem~\ref{frozen:decay} gives the stated convergence.
In particular $v_0\in V$ gave $v^f\in H^1(0,T+1;H)$, so
translations also converge for the velocity derivative in $L^2H$.
Remove the entire capillary pressure in the low-order Stokes problem.
Strong acceleration convergence and $\xi_r^f\to\xi^f$ in $CH^7$
identify the adjusted pressure by uniqueness. Add back the explicit
capillary terms to identify the original pressure.
Along a sequence realizing the $L^1H_X^5$ lower limit, extract a
weakly convergent subsequence of $\sqrt t\,\nabla_\eps\pi_r^f$
in $L^2H_X^5$. The identified limit is $\sqrt t\,\nabla_\eps\pi^f$. Weak lower
semicontinuity applies to this norm. On $[a,T]$, $a>0$, the same
weak convergence holds without the weight and the $L^1H_X^5$ norm is
convex and continuous on $L^2H_X^5$. Thus
\[
 \norm{\nabla_\eps\pi^f}_{L^1(a,T;H_X^5)}
 \le\liminf_{r\downarrow0}\norm{\nabla_\eps\pi_r^f}_{L^1(0,T;H_X^5)}.
\]
Let $a\downarrow0$. These arguments apply also after subtraction
of the common fixed pressure.
\end{proof}
\clearpage
\section{Complete Error Sources and Long-Time Pressure Work}
\label{tracking:appendix}
Lemma~\ref{tracking:source-proof} estimates the five source terms in
\eqref{tracking:ordinary-source}, using the sixth-order weak transport
estimate of Lemma~\ref{tracking:weak-six}. In Sections~\ref{tracking:fast-setup}--\ref{tracking:pressure-proof}
we combine the wall pressure estimate with a localized acceleration test
to control the pressure work in \eqref{tracking:pressure-slow-bound}
on arbitrary time intervals.

\subsection{Ordinary sources after pointwise mass inversion}
\label{tracking:ordinary-proof}
Write $Z=Z_6(\eta)$. Throughout the appendix
$Q(T)$ is the decreasing bound in \eqref{tracking:Qstar-definition}
and $\sigma$ is given by \eqref{joint2:sigma}. In particular $Q+\sigma$
is uniformly bounded. For the transport terms put
\[
 \mathcal L=1+Q+\sigma+\|W\|_{H_X^6}.
\]
We estimate the two viscous commutators together and then treat
the boundary stress and the remaining source terms. Terms with a differentiated
inverse mass matrix require the full strain and the strong force,
since their test need not be solenoidal.

\begin{lemma}[Estimates of the complete horizontal source]
\label{tracking:source-proof}
The finite sums in \eqref{tracking:ordinary-source} satisfy
\eqref{tracking:source-bound} on the joint class of
Definition~\ref{s5:horizontal-norm}.
\end{lemma}
\begin{proof}
\emph{1. The two differentiated strain factors.}
As in \eqref{s4:strain-entries}--\eqref{s4:strain-dictionary},
we express the three strains of \eqref{pressure:three-strains}
in terms of five entries. This also works for $\mathsf K_{h,a} z_\Phi$, whose
scaled divergence need not vanish. We use
\[
 \mathcal T y=(\delta_Xy_1,\partial_Yy_1,
                   \delta_Xy_2,\partial_Yy_2,y_1).
\]
For the explicit scalar coefficients
$c_{\mu\nu}(J,G,\nabla_\eps J,\nabla_\eps G)$, that equation reads
\[
 \mathfrak a_\phi(y,v)=\sum_{\mu,\nu=1}^5
       \int_\cS c_{\mu\nu}(\mathcal T_\mu y)
                                      (\mathcal T_\nu v).
\]
Each $c_{\mu\nu}$ contains rational functions of $J,G$ and at most
two factors from $\mathcal H=\nabla_\eps^2\phi$. With $S_\mu$ the
coefficient columns of the three strains, weighted by $1,\sqrt2,1$,
we have $c_{\mu\nu}=JS_\mu^{\mathsf T}S_\nu/2$. Thus
\begin{equation}\label{tracking:strain-products}
 \begin{aligned}
 \partial_X^b(c\,\mathcal T_\mu y)
 &=\sum_{r=0}^b\binom br(\partial_X^rc)\mathcal T_\mu \partial_X^{b-r}y,\\
 \partial_X^b(JS_\mu^{\mathsf T}S_\nu)
 &=\sum_{r+s+t=b}\frac{b!}{r!s!t!}
      \partial_X^rJ(\partial_X^sS_\mu)^{\mathsf T}\partial_X^tS_\nu.
 \end{aligned}
\end{equation}
In $\mathrm{III}_j$ one must also expand the test,
\[
 \nabla_\eps(\mathsf K_{h,a} z_\Phi)=(\nabla_\eps \mathsf K_{h,a}) z_\Phi+
                    \mathsf K_{h,a}\nabla_\eps z_\Phi,\qquad
 \mathsf K_{h,a}=(\partial_X^a C_\phi^{-1})C_\phi .
\]
A Hessian from $\nabla_\eps \mathsf K_{h,a}$ is therefore always paired with a
test value. Likewise every Hessian in a strain multiplies a value
on that side. At most six additional horizontal derivatives are
distributed among the factors. This count excludes the derivatives
already present in $\mathcal T$, $\nabla_\eps \mathsf K_{h,a}$ and the Hessian
of the chart.

For the terms $\mathrm {II}_j+\mathrm {III}_j$ in
\eqref{tracking:ordinary-source}, split every coefficient into
its value at $\psi$ and its difference from that value. Known
coefficient derivatives multiply at most five derivatives of $W$.
Their finite sum is bounded by
$C\|W\|_{V_X^5}\|\Phi\|_V$.
For the difference terms, Lemma~\ref{joint2:geometry} supplies
\begin{equation}\label{tracking:high-hessian-pairs}
 \|\partial_X^6\delta g\|_{L_Y^\infty L_X^2}\le Cx,
 \quad\|\partial_X^5\delta\mathcal H\|_{L_Y^\infty L_X^2}\le C\eps x,
 \quad\|\partial_X^6\delta\mathcal H\|_2
                     \le C(\eps x+\eps^3Z),
\end{equation}
where, in the order of Lemma~\ref{joint2:geometry},
\[
 \delta g=(\delta J,\delta G)=(J_\phi-J_\psi,G_\phi-G_\psi)
          =(\partial_Y,\delta_X)E_\eps\eta,\qquad
 \delta\mathcal H=\nabla_\eps^2E_\eps\eta .
\]
The pure reference terms with a sixth Hessian derivative use its
$L_Y^\infty L_X^2$ bound from the $H^9$ reference and anchor,
paired with $\|W\|_{V_X^1}$. We give the five cases for products
containing a geometric difference.

\emph{Lower derivatives.} For at most five derivatives on $g$ and
four on $\mathcal H$, the coefficient difference is bounded by $Cx$.
The contribution is at most
$Cx\|W\|_{V_X^6}\|\Phi\|_V$ by Cauchy--Schwarz.

\emph{Five derivatives on a Hessian.} At most one derivative remains
on $W$. With $q\le1$ either placement is bounded by
\[
 \begin{aligned}
 &C\|\partial_X^5\delta\mathcal H\|_{L_Y^\infty L_X^2}
 \left(\|\partial_X^q z_W\|_{L_Y^2L_X^\infty}\|\nabla_\eps z_\Phi\|_2
 +\|\nabla_\eps \partial_X^q z_W\|_{L_Y^2L_X^\infty}\|z_\Phi\|_2\right)\\
 &\qquad\le C\eps x\|W\|_{V_X^2}\|\Phi\|_V.
 \end{aligned}
\]
If the high factor is known, the lower difference gives $Cx$ and
the known Hessian still contributes $C\eps$.

\emph{Six derivatives on $g$.} By horizontal embedding and
\eqref{joint2:sigma}, the contribution is bounded by
\[
 C\|\partial_X^6\delta g\|_{L_Y^\infty L_X^2}
 \|(z_W,\nabla_\eps z_W)\|_{L_Y^2H_X^1}\|\Phi\|_V
 \le Cx\sigma\|\Phi\|_V.
\]

\emph{Six derivatives on a velocity-side Hessian.}
By \eqref{s2:mixed-embeddings} and \eqref{joint2:sigma},
$\|z_W\|_\infty\le C\|W\|_{V_X^1}\le C\sigma$. This gives
\[
 \|\partial_X^6\delta\mathcal H\|_2\|z_W\|_\infty\|\Phi\|_V
 \le C(\eps x+\eps^3 Z)\sigma\|\Phi\|_V .
\]

\emph{Six derivatives on a test-side Hessian.}
The anchor cancels and $E_\eps\eta$ is harmonic in the scaled
variables. Thus $\partial_Y\delta J=-\delta_X\delta G$ and
$\partial_Y\delta G=\delta_X\delta J$, so
the high difference is $\pm\delta_X F$ for a component $F=\partial_X^6\delta g$.
Let $S(W)$ be a scaled velocity derivative or a velocity component,
and $c$ the remaining coefficient. Then
\begin{align}\label{tracking:test-hessian-transfer}
 \int_\cS c\,\delta_XF\,S(W)\,z_\Phi
 ={}&-\int_\cS F(\delta_Xc)S(W)z_\Phi
       -\int_\cS Fc\,\delta_XS(W)z_\Phi\notag\\
 &-\int_\cS Fc\,S(W)\delta_Xz_\Phi.
\end{align}
Since $c,\delta_X c$ are bounded, the sum of the three absolute
values on the right is at most
\[
 \begin{aligned}
 &C\|F\|_{L_Y^\infty L_X^2}
 (\|S(W)\|_{L_Y^2H_X^1}+\|\delta_X S(W)\|_{L_Y^2H_X^1})\|\Phi\|_V\\
 &\qquad\le Cx\|W\|_{V_X^2}\|\Phi\|_V .
 \end{aligned}
\]
A derivative $\delta_X$ on $S(W)$ followed by horizontal embedding
costs at most $\|W\|_{V_X^2}$, and $\delta_Xz_\Phi$ is already
controlled by $\|\Phi\|_V$.
When the sixth derivative hits a known Hessian, use the mixed
$L_Y^\infty L_X^2$ estimate of the known factor directly and keep
the difference on a lower factor. Combining the five cases gives
\begin{equation}\label{tracking:viscous-source-bound}
 |\mathrm {II}_j|+|\mathrm {III}_j|
 \le C\{\|W\|_{V_X^5}+x\|W\|_{V_X^6}
                     +\sigma x+\eps^3\sigma Z\}\|\Phi\|_V.
\end{equation}

\emph{2. The boundary term $\mathrm V_j$.}
Put $N_h(v)=n_h\cdot\mathbb D_\phi v\,n_h$. At the top
$\sigma_h R_\phi^{\mathsf T}n_h=e_2$ since $G=\eps h_X$ there.
The tangential stress of $R_\phi z_{A+W}$ vanishes, so
\begin{equation}\label{tracking:strain-boundary-split}
 \mathcal B_h(W)=N_h(R_\phi z_W)e_2+\mathcal H_A(h),
 \qquad \mathcal H_A(h)=N_h(R_\phi z_A)e_2-\mathcal B_h(A).
\end{equation}
On the reference surface set $J_b=J_\psi|_1$ and $G_b=\eps b_X$.
The traction in \eqref{s3:normal-traction} gives
\[
 \begin{aligned}
 \sigma_b t_A&=-J_b\tau_A e_1-\eps^{-1}\nu_A(-G_b,1),\\
 \sigma_b R_\psi^{\mathsf T}t_A&=-\tau_A e_1-\eps^{-1}\nu_A e_2,\\
 t_A\cdot n_b&=-\eps^{-1}\nu_A+J_b G_b\tau_A/(1+G_b^2),\\
 \mathcal H_A(b)
 &=\sigma_b R_\psi^{\mathsf T}t_A-(t_A\cdot n_b)e_2
 =-\tau_A(e_1+J_bG_b e_2/(1+G_b^2)).
 \end{aligned}
\]
The normal residual cancels in this vector difference. It still
enters the scalar pressure datum in \eqref{tracking:pressure-top}.
The top coefficients in $\mathcal H_A(h)$ use at most two derivatives
of the chart. The extension bounds through order five, the $H^5$
product inequality and the vertical trace estimate applied to
\eqref{reference:QA2-definition} and \eqref{tracking:Qstar-definition} give
\[
 \|\mathcal H_A(h)-\mathcal H_A(b)\|_{H^5}
 \le C\|\eta\|_{H^7}
   \|(z_A,\nabla_\eps z_A)|_1\|_{H^5}
 \le CQx .
\]
For the velocity part, incompressibility gives
$n_h\cdot\mathbb D_\phi v\,n_h=-t_h\cdot\mathbb D_\phi v\,t_h$
for the unit tangent $t_h$. Thus
\[
 N_h(v)=-2\eps\frac{(1,\eps h_X)}{1+\eps^2h_X^2}\cdot \partial_X (v|_1).
\]
For $1\le a\le5$ use $\|\mathsf K_{h,a}|_1\|_\infty\le C$ and
\[
 \|\partial_X^{j-a}N_h(R_\phi z_W)\|_2\le C\eps\|R_\phi z_W|_1\|_{H^6}
 \le C\eps\|R_\phi|_1\|_{H^6}\|z_W|_1\|_{H^6}
 \le C\eps\|W\|_{V_X^6}.
\]
For $a=6$ use instead
\[
 \|\mathsf K_{h,6}|_1\|_2\|N_h(R_\phi z_W)\|_\infty
                  \|z_\Phi|_1\|_2
 \le C\eps\|W\|_{V_X^2}\|\Phi\|_V.
\]
The reference part uses its low top supremum in the same product.
Combining these cases gives
\begin{equation}\label{tracking:inverse-boundary-bound}
 |\mathrm V_j|
 \le C\{\eps\|W\|_{V_X^6}+(Q+\sigma)x
                               +\|\tau_A\|_{H^5}\}\|\Phi\|_V.
\end{equation}

\emph{3. Reference terms and transport in $\mathrm I_j,\mathrm{IV}_j$.}
We use \eqref{s5:weak} for $\mathrm I_j$, avoiding a separate
estimate of the pressure trace in \eqref{s5:strong}.
Up to a common minus sign, the main reference terms in $\mathrm I_j$ have the finite
Leibniz sums
\[
 \sum_{a=0}^j\binom ja\int_\cS \partial_X^a\delta C\,
                          z_{\alpha \partial_X^{j-a}A_T}\cdot z_\Phi,
 \qquad
 \sum_{a=0}^j\binom ja\delta a^{[a]}(\partial_X^{j-a}A,\Phi).
\]
For $a\le5$ put $\partial_X^a\delta C$ in $L^\infty$ with norm at most
$Cx$, and use $\|\alpha \partial_X^{j-a}A_T\|_H\le Q$.
Only $a=j=6$ requires a different allocation:
\[
 \|\partial_X^6\delta C\|_{L_Y^\infty L_X^2}
 \|z_{\alpha A_T}\|_\infty\|z_\Phi\|_2
 \le CxQ\|\Phi\|_V .
\]
Thus the whole mass sum is bounded by $CQx\|\Phi\|_V$.
For viscosity the highest derivatives now multiply only reference
fields. Thus
\[
 \begin{aligned}
 \left|\sum_{a=0}^j\binom ja\delta a^{[a]}(\partial_X^{j-a}A,\Phi)\right|
 &\le C\big[x\|A\|_{V_X^6}
      +(\eps x+\eps^3Z)\|(z_A,\nabla_\eps z_A)\|_\infty\big]\|\Phi\|_V\\
 &\le CQ(x+\eps^3Z)\|\Phi\|_V .
 \end{aligned}
\]
In $\mathrm{IV}_j$ one has $j-a\le5$. In
$(\mathcal L_\phi-\mathcal L_\psi)z_A$ the exceptional term occurs
when both spatial derivatives hit the reconstruction matrix and
all five horizontal derivatives hit the same Hessian. Every third
scaled derivative of the harmonic increment contains a $\delta_X$
after replacing $\partial_Y^2$ by $-\delta_X^2$ if necessary. Hence by \eqref{s2:hessian-bound}
\[
 \|\partial_X^5\nabla_\eps^3 E_\eps\eta\|_2
 \le C\eps\|\partial_X^6\nabla_\eps^2E_\eps\eta\|_2
 \le C(\eps^2x+\eps^4 Z).
\]
It multiplies $z_A$ in $L^\infty$. The remaining terms are bounded
by $CQx$ using the known first and second derivatives in
\eqref{reference:QA2-definition}. For $a=6$ necessarily $j=6$, and
\[
 \left|\int_\cS F_0\cdot \mathsf K_{h,6}z_\Phi\right|
 \le C\|\mathsf K_{h,6}\|_{L_Y^\infty L_X^2}\|F_0\|_{L_Y^2H_X^1}\|z_\Phi\|_2 .
\]
For $a\le5$ use $\|\mathsf K_{h,a}\|_\infty\le C$.

Lemma~\ref{tracking:weak-six} applies to the weak transport in
$\mathrm I_j$. For $\mathrm{IV}_j$ apply the five-derivative strong
product estimates of Step 3 of Lemma~\ref{tracking:error-pressure}
pointwise in slow variables. Before taking a supremum those products give
\[
 \|\Delta\mathbf N\|_{L_Y^2H_X^5}\le
 C\mathcal L\|W\|_{V_X^6}+CQ^2x .
\]
The strong vertical product uses
$\Gamma_u$ in $L_Y^\infty H_X^5$ and
$\partial_Y(R_\phi z_v)$ in $L_Y^2H_X^5$, with a low factor
in $L_X^\infty$ in each endpoint estimate. At $a=6$ use the same
estimate through order one. Together the transport terms are bounded by
\[
 C\left\{\frac{\alpha}{\eps}\mathcal L\|W\|_{V_X^6}
   +\alpha(x+\eps^2Z)\mathcal L^2
   +\frac{\alpha}{\eps} Q^2x\right\}\|\Phi\|_V .
\]
Since $\alpha=\Rr\eps^4$ and $\sqrt\alpha\|W\|_{H_X^6}\le x$,
\begin{align*}
 (\alpha/\eps)\mathcal L
 &\le C\Rr\eps^3+\sqrt{\Rr}\eps x,\qquad
 (\alpha/\eps)Q^2x\le C\Rr\eps^3x,\\
 \alpha\eps^2\mathcal L^2&\le C_{\Rr}(\eps^6+\eps^2 x^2),
 &\alpha\mathcal L^2&\le C_{\Rr}(\eps^4+x^2).
\end{align*}
In particular $\alpha\eps^2\mathcal L^2 Z\le C(\eps^6+\eps^2x^2)Z
\le C(\eps^3+\eps x)d$.
\emph{4. Curvature and the two different reference residual norms.}
Set $p=b_X$ and $q=\eta_X$. For $j\ge1$ the curvature term in
$\mathrm I_j$ has the exact decomposition
\[
 C_j=(f_\eps'(h_X)-f_\eps'(b_X))\partial_X^{j+1}b
          +\mathcal R_j(h_X)-\mathcal R_j(b_X),
\]
\[
 \mathcal R_j(v)=
 \sum_{r=2}^j\frac{f_\eps^{(r)}(v)}{r!}
    \sum_{\substack{a_1+\cdots+a_r=j\\a_i\ge1}}
       \frac{j!}{a_1!\cdots a_r!}\prod_{i=1}^r\partial_X^{a_i}v.
\]
For $j=0$, $C_0=-q^2\int_0^1s f_\eps''(p+sq)\,ds$.
Every derivative $f_\eps^{(r)}$, $r\ge2$, contains $\eps^2$
on the bounded slope class. For $j=6$ the largest derivative in
$\mathcal R_j$ is $\partial_X^5h_X$, since there are at least two positive
parts. Its $H^1$ norm uses $h\in H^7$. The other factors are
bounded, and the product difference retains one $\eta$. The first
display uses $b\in H^8$. Hence
\[
 \sum_{j=0}^6\|C_j\|_{H^1}\le C\eps^2x.
\]
By \eqref{s2:trace-norm}, the normal-trace multiplier for $\int C_j(B\Phi)_X$ is
$|k|^2/(1+\eps^3|k|^3)^{1/2}$. Dividing it by
$\langle k\rangle$ gives at most $C\eps^{-1}$, so
\[
 \left|\int_\TT C_j(B\Phi)_X\right|
                      \le C\eps x\|\Phi\|_V.
\]

For the main load, exact integration in the divergence constraint is
\[
 \int_\cS f_QQ_\Phi
   =\int_\cS\partial_X\!\left(\int_Y^1f_Q(X,s)\,ds\right)P_\Phi,
 \qquad \int_\TT\nu_AB\Phi
              =\int_\TT(\partial_X\nu_A)\int_0^1P_\Phi\,dY.
\]
The tangential traction remains paired with $P_\Phi|_1$.
Applying $\partial_X^j$, $j\le6$, gives a bound $Cr_{(j,0)}$ by
\eqref{s3:normal-transpose}--\eqref{s3:r-def}. Squaring and
summing gives $Cr_6^2$ by \eqref{s3:horizontal-residual-def}.
In the inverse terms $\mathsf K_{h,a} z_\Phi$ need not be solenoidal.
The strong body residual and the surviving tangential traction in
\eqref{tracking:inverse-boundary-bound} cost at most
$C(r_{5,H}+\|\tau_A\|_{H^5})\|\Phi\|_V
\le C r_{5,\mathrm{com}}\|\Phi\|_V$.
For clarity its squared bound is
\begin{align*}
 r_{5,\mathrm{com}}^2\le C\{r_{5,H}^2
   +\|\tau_A\|_{H^5}^2
   +\eps\|\tau_A\|_{H^5}\|\tau_A\|_{H^6}
   +\eps^{-2}\|\nu_A\|_{H^5}^2
   +\eps^{-1}\|\nu_A\|_{H^5}\|\nu_A\|_{H^6}\}.
\end{align*}
This follows from $(1+\eps^2k^2)^{1/2}\le1+\eps|k|$
and Cauchy--Schwarz in Fourier variables. The weighted time integral
of $r_{5,\mathrm{com}}^2$
is $O(\eps^6)$ by \eqref{reference:strong-time-low}.

\emph{5. Sum of the five groups.}
Combining the preceding estimates, for $\|\Phi\|_V\le1$ we have
\[
 \begin{aligned}
 |\mathrm I_j|&\le C\{Q(x+\eps^3 Z)+(\eps^3+\eps x)d+x+r_6\},\\
 |\mathrm{II}_j|+|\mathrm{III}_j|
 &\le C\{\|W\|_{V_X^5}+xd+\sigma(x+\eps^3 Z)\},\\
 |\mathrm{IV}_j|&\le C\{Q(x+\eps^4 Z)+(\eps^3+\eps x)d+x+r_{5,\mathrm{com}}\},\\
 |\mathrm V_j|&\le C\{\eps d+(Q+\sigma)x+r_{5,\mathrm{com}}\}.
 \end{aligned}
\]
Here $Z\le d$, $Q+\sigma\le C$ and $x\le1$. Taking the supremum over
the tests and summing over $j$ proves \eqref{tracking:source-bound}.
\end{proof}

\subsection{Fast-time error equation and wall quantities}
\label{tracking:fast-setup}

\begin{definition}[Common variables for the pressure estimates]
\label{tracking:fast-objects}
Let a compatible strong solution exist on $[T_e,T_f]$, and suppose the
joint bounds of Definition~\ref{s5:horizontal-norm} hold there. Set
\[
 \begin{aligned}
 t&=(T-T_e)/\alpha,\qquad T=T_e+\alpha t,\qquad F=(T_f-T_e)/\alpha,\\
 w&=\sqrt\alpha W,\qquad z=z_w,\qquad \pi=\sqrt\alpha\,\pi_s=\sqrt\alpha(p-p_A),\\
 f_{\rm err}&=\sqrt\alpha F_0,\qquad \varpi(t)=e^{\beta\alpha t}=e^{\beta(T-T_e)} .
 \end{aligned}
\]
Here $F_0$ is the strong force of Proposition~\ref{tracking:horizontal-sources}.
We use $L\ge1$, $T_e=\alpha L\le1$ and take $0<\beta\le\min(\beta_r,\omega)$, where the two rates are
those in \eqref{tracking:residual-bounds} and
Proposition~\ref{reference:strong-time-bounds}, respectively.
Here $p$ is the slow-velocity pressure of
\eqref{s2:strong-pulled}, and $p_A$ has the same normalization.
Use the same cutoff $\chi=\chi^{\mathrm{wall}}$ as in Lemma~\ref{pressure:observation}, equal to one near $Y=0$ and zero
for $Y\ge1/2$.

The strong error equation, including the reference acceleration,
spatial difference, transport difference and residual, is
\begin{equation}\label{tracking:fast-parent}
 \begin{aligned}
 C_\phi z_t+\mathcal L_\phi z+\nabla_\eps\pi&=f_{\rm err},\\
 f_{\rm err}=-\sqrt\alpha\big\{&
 (C_\phi-C_\psi)z_{\alpha A_T}
 +(\mathcal L_\phi-\mathcal L_\psi)z_A\\
 &+\alpha\Delta\mathbf N+(f_P,\eps^{-1}f_Q)\big\}.
 \end{aligned}
\end{equation}
Here $\mathcal L_\phi y=-JR_\phi^{\mathsf T}
\Delta_\phi(R_\phi y)$, and $\Delta\mathbf N$ is the strong density
whose weak action is $\Delta\mathcal N$ in
\eqref{s5:undifferentiated-error}.
Set
\begin{equation}\label{tracking:wall-quantities}
 \begin{aligned}
 V_6^2&=\sum_{j=0}^6\bigl(\|\partial_X^jz\|_2^2+\|\partial_Y\partial_X^jz\|_2^2
                                      +\|\delta_X\partial_X^jz\|_2^2\bigr),\\
 X_{\rm wall}^2&=\sum_{j=0}^6\|\chi\partial_X^jz_{YY}\|_2^2,\qquad
 A_\chi^2=\sum_{j=0}^6\|\chi\partial_X^jz_t\|_2^2,\\
 Q_6^2&=\sum_{j=0}^6\|\chi\partial_X^j f_{\rm err}\|_2^2,\qquad
 G_5=\|\nabla_\eps\pi\|_{H_X^5},\\
 L_0^2&=\|z_t\|_2^2+\|z\|_{H_\eps^2}^2,\qquad
 \mathcal D^2=V_6^2+\alpha Z_6(\eta)^2=\alpha d^2.
 \end{aligned}
\end{equation}
The $H_X^j$ and $H_\eps^2$ norms of $z$ in this definition are the componentwise norms of $(P_w,\eps Q_w)$.
Here $V_6=\|w\|_{V_X^6}$ and $X_{\rm wall}=\|\chi z_{YY}\|_{H_X^6}$
play the roles of $V_6,Y_6$ in Lemma~\ref{pressure:observation}.
In particular $V_6^2\dd t=\|W\|_{V_X^6}^2\dd T$ and
$\mathcal D^2\dd t=d^2\dd T$.
\end{definition}

\subsection{The pressure equation for the error}
\label{tracking:error-pressure-proof}

\begin{lemma}[The non-wall parts of the error pressure]
\label{tracking:error-pressure}
Use the variables of Definition~\ref{tracking:fast-objects}.  Let
$Z=Z_6(\eta)$ and
$m_*=C\sup_{[T_e,T_f]}\{x+\sqrt\alpha(Q+\sigma)\}$,
with $\sigma$ as in \eqref{joint2:sigma}. Write
$R_\ell=\|\nabla_\eps\pi_\ell\|_{H_X^5}$ for $\ell\in\{N,\kappa,F,A\}$.
\begin{equation}\label{tracking:nonwall-definition}
 \pi=\pi_B+\pi_N+\pi_\kappa+\pi_F+\pi_A,
 \qquad \mathcal R_{5,\mathrm{err}}=\sum_{\ell\in\{N,\kappa,F,A\}}R_\ell.
\end{equation}
The subscript $\kappa$ in $\pi_\kappa$ denotes curvature.
Here the error has an additional reference traction, so we use the sum
of the four norms to dominate the non-wall pressure gradient. In
particular this quantity is distinct from the norm of the sum used
in Lemma~\ref{pressure:observation}.
Here $\pi_B$ is the pressure generated by the bottom shear, and the
other four terms, defined in the proof, satisfy
\begin{align}\label{tracking:nonwall-bounds}
 R_N&\le C\{\eps V_6+\eps^4m_*Z+\sqrt\alpha Qx\},\notag\\
 R_\kappa&\le C\sqrt\alpha\{\sqrt{xZ}+\eps Z+x\},\notag\\
 R_F&\le C\sqrt\alpha
       \{m_*V_6+Qx+\eps^4QZ+r_{5,H}\},\\
 R_A&\le C\sqrt\alpha
                  (\|\nu_A\|_{H^6}+\eps^2\|\tau_A\|_{H^6}).\notag
\end{align}
For every $\nu>0$, after decreasing $x_0,\eps_0$,
\begin{equation}\label{tracking:nonwall-integral}
 \int_0^F e^{\beta\alpha t}\mathcal R_{5,\mathrm{err}}^2\,dt
 \le\nu\int_{T_e}^{T_f}e^{\beta(T-T_e)}d^2\,dT
       +C_\nu\int_{T_e}^{T_f}e^{\beta(T-T_e)}E_\kappa\,dT
       +C\eps^6.
\end{equation}
\end{lemma}
\begin{proof}
\emph{1. Subtract the full traction and retain the bottom force.}
Throughout this proof $n_h,n_b$ are the unit normals of \eqref{s2:strong-pulled}. Write $w_A^h=R_\phi z_A$, $w_A^b=R_\psi z_A$ and
\[
 t_A=(p_AI-\mathbb D_\psi w_A^b)n_b
                              +\eps^{-1}\kappa_\eps(b)n_b.
\]
The physical complete traction of the slow error is exactly
\begin{align}\label{tracking:traction-difference}
 ((p-p_A)I-\mathbb D_\phi(R_\phi z_W))n_h
 ={}&-\eps^{-1}(\kappa_\eps(h)-\kappa_\eps(b))n_h\notag\\
 &+(\mathbb D_\phi w_A^h-\mathbb D_\psi w_A^b)n_h\notag\\
 &-\{p_AI-\mathbb D_\psi w_A^b
                 +\eps^{-1}\kappa_\eps(b)I\}(n_h-n_b)-t_A.
\end{align}
In particular the pressure-normal difference $p_A(n_h-n_b)$
is part of this identity. Solenoidality gives
\[
 N_h(v)=-2\eps\frac{(1,\eps h_X)}{1+\eps^2h_X^2}
                                    \cdot \partial_X (v|_1).
\]
Project each traction on its own unit normal:
\[
 \begin{aligned}
 p|_1&=N_h(R_\phi z_{A+W})-\eps^{-1}\kappa_\eps(h),\\
 p_A|_1&=N_b(R_\psi z_A)-\eps^{-1}\kappa_\eps(b)+t_A\cdot n_b .
 \end{aligned}
\]
Subtracting and multiplying by $\sqrt\alpha$ gives
\begin{equation}\label{tracking:pressure-top}
 \pi|_1=N_h(R_\phi z)
 +\sqrt\alpha\{N_h(w_A^h)-N_b(w_A^b)\}
 -\frac{\sqrt\alpha}{\eps}(\kappa_\eps(h)-\kappa_\eps(b))
 -\sqrt\alpha\,t_A\cdot n_b.
\end{equation}
The four summands define $\pi_N,\pi_\kappa,\pi_A$ with homogeneous
volume equation and zero bottom conormal.  The first two summands
are grouped into $\pi_N$.

The body force in the error equation need not vanish at the bottom.
For smooth fields the computation of \eqref{s2:wall-momentum}
now gives the upward component
\[
 (C_\phi^{-1}\nabla_\eps\pi)_2|_0
  =(C_\phi^{-1}f_{\rm err})_2|_0
       -\delta_X[(J_\phi^{-2}\partial_Y P_w)|_0].
\]
The outward normal there is $-e_2$. Testing the divergence equation
with $\zeta\in H^1(\cS)$, $\zeta|_1=0$, gives
\[
 \begin{aligned}
 \int_\cS C_\phi^{-1}\nabla_\eps\pi\cdot\nabla_\eps\zeta
   ={}&\int_\cS C_\phi^{-1}f_{\rm err}\cdot\nabla_\eps\zeta\\
      &+\langle\delta_X[(J_\phi^{-2}\partial_Y P_w)|_0],\zeta|_0\rangle .
 \end{aligned}
\]
The first term determines the body part. Set $\pi_F|_1=0$ and define it by
\begin{equation}\label{tracking:body-pressure-weak}
 \int_\cS C_\phi^{-1}\nabla_\eps\pi_F\cdot\nabla_\eps\zeta
       =\int_\cS C_\phi^{-1}f_{\rm err}\cdot\nabla_\eps\zeta,
 \qquad \zeta|_1=0.
\end{equation}
For smooth fields this equation has volume source
$\operatorname{div}_\eps(C_\phi^{-1}f_{\rm err})$ and upward bottom
conormal $(C_\phi^{-1}f_{\rm err})_2|_0$. Thus it includes the
bottom force without requesting a separate trace of the strong
body density. The remaining pressure $\pi_B$ has zero top value,
zero body source and the actual bottom shear datum
$-\delta_X(J^{-2}P_{w,Y})|_0$.
Differentiating \eqref{tracking:body-pressure-weak} through order
five and testing with $\partial_X^j\pi_F$ gives
\begin{align*}
 \int_\cS C_\phi^{-1}\nabla_\eps \partial_X^j\pi_F\cdot\nabla_\eps \partial_X^j\pi_F
 ={}&\int_\cS \partial_X^j(C_\phi^{-1}f_{\rm err})
                                      \cdot\nabla_\eps \partial_X^j\pi_F\\
 &-\sum_{a=1}^j\binom ja\int_\cS (\partial_X^aC_\phi^{-1})
     \nabla_\eps \partial_X^{j-a}\pi_F\cdot\nabla_\eps \partial_X^j\pi_F.
\end{align*}
Bounded
coefficient derivatives, Young, and induction on $j=0,\ldots,5$
give $R_F\le C\|f_{\rm err}\|_{H_X^5}$ as in
\eqref{s2:common-pressure} and \eqref{s2:common-estimate}.
The remaining wall term is estimated by \eqref{s2:wall-response}
for $\pi_B$, followed by the triangle inequality in
\eqref{tracking:nonwall-definition}.

\emph{2. The normal-strain and capillary boundary terms.}
The gradient of the homogeneous top extension is estimated using
$m_\eps(k)=\sqrt{\eps|k|\tanh(\eps|k|)}$.
The proof of \eqref{pressure:top-estimate} gives
$\|\nabla_\eps\pi[r]\|_{H_X^5}\le C\|m_\eps(|\partial_X|)r\|_{H^5}$.
Both bounds $m_\eps(k)\le\eps|k|$ and
$m_\eps(k)\le\sqrt{\eps|k|}$ will be used.

For the normal strain expand the five derivatives of
$-2\eps(1,\eps h_X)(1+\eps^2h_X^2)^{-1}\partial_X (R_\phi z|_1)$.
Up to five coefficient derivatives, the multipliers are bounded in
$H^1(\TT)$. For $0<\eps\le1$ the squared $H_\eps^{1/2}$ norm
is uniformly equivalent to $\|g\|_2^2+\eps\|g\|_{H^{1/2}}^2$.
In one dimension multiplication by an $H^1$ function is bounded on
both $L^2$ and $H^1$. Interpolation and this equivalence give the
uniform multiplier bound. By \eqref{reference:scaled-half-definition},
the scaled trace of $\partial_X^jz$, $j\le6$, thus gives $C\eps V_6$.
The exceptional term has $\partial_X^6R_\phi$ multiplying $z|_1$. At the top,
\[
 \|(J_\phi-J_\psi,G_\phi-G_\psi)|_1\|_{H_X^6H_\eps^{1/2}}
 \le C(x+\eps^3 Z).
\]
Indeed for $q=\eps|k|\le1$ the multiplier is bounded by
$C\langle k\rangle^6$. For $q>1$,
\[
 C|k|^6 q^{3/2}=C\eps^{3/2}|k|^{15/2}
 \le C\eps^3\langle k\rangle^6|k|^3(1+q^3)^{-1/2}.
\]
The same estimate applies to the difference of reconstruction matrices
by the product rule, using $H^1$ for all lower factors. The known sixth
derivative is bounded in $H^1$ by the $H^9$ reference estimate. Now
$\|z|_1\|_{H^1}\le C\min(V_6,\sqrt\alpha\,\sigma)$. Consequently
\[
 \begin{aligned}
 \eps\|(\partial_X^6R_\phi)z|_1\|_{H_\eps^{1/2}}
 &\le C\eps(1+x)\|z|_1\|_{H^1}
        +C\eps^4 Z\|z|_1\|_{H^1}\\
 &\le C\eps V_6+C\eps^4m_* Z .
 \end{aligned}
\]
In the difference $N_h(w_A^h)-N_b(w_A^b)$ the corresponding
bounds are $C\eps Qx$ and $C\eps^4 QZ$. Multiplying by
$\sqrt\alpha$ proves the first bound in \eqref{tracking:nonwall-bounds}.

For curvature, write out the highest order in the top data before
applying the multiplier,
\[
 \begin{aligned}
 \partial_X^6(f_\eps(h_X)-f_\eps(b_X))
 &= f_\eps'(h_X)\partial_X^7\eta+
     (f_\eps'(h_X)-f_\eps'(b_X))\partial_X^7 b\\
 &\quad+\mathcal R_6(h_X)-\mathcal R_6(b_X).
 \end{aligned}
\]
The last two differences have $H^1$ norm at most $C\eps^2 x$
by Step 4 of Lemma~\ref{tracking:source-proof}. The lower orders
are bounded by $Cx$ in $H^1$. For $c=f_\eps'(h_X)$, the derivative
of $\sqrt{q\tanh q}$ is bounded for $q>0$. The Lipschitz constant
in $k$ is therefore $O(\eps)$ and convolution gives
\[
 \|[m_\eps(|\partial_X|),c]\partial_X^7\eta\|_2
 \le C\eps\sum_k |k\widehat c(k)|\,\|\partial_X^7\eta\|_2
 \le C\eps\|c\|_{H^2} x .
\]
The principal term has low and high frequency bounds
\[
 \begin{aligned}
 \sum_{0<q\le1}\eps^{-2}m_\eps(k)^2|k|^{14}|\widehat\eta|^2
 &\le\sum_{0<q\le1}|k|^{16}|\widehat\eta|^2\le C x Z,\\
 \eps^{-1}m_\eps(k)|k|^7
 &\le\eps^{-1/2}|k|^{15/2}
 \le C\eps\frac{\langle k\rangle^6|k|^3}{\sqrt{1+q^3}}\quad(q>1).
 \end{aligned}
\]
The low-frequency inequality uses Cauchy--Schwarz at orders seven
and nine. Multiplication by $\sqrt\alpha$ gives the second bound.

\emph{3. The five-derivative body force.}
The three strong transport products are
\[
 R_\phi^{\mathsf T}JDR_\phi[E_\eps Bu]z_v,
 \quad R_\phi^{\mathsf T}P_u\partial_X (R_\phi z_v),
 \quad R_\phi^{\mathsf T}\Gamma_u\partial_Y(R_\phi z_v),
 \qquad \Gamma_u=Q_u-E_\eps Bu.
\]
By bilinearity,
\[
 \begin{aligned}
 \alpha\Delta\mathbf N={}&\mathbf N_\phi(w,w)
   +\mathbf N_\phi(w,\sqrt\alpha A)+\mathbf N_\phi(\sqrt\alpha A,w)\\
   &+(\mathbf N_\phi-\mathbf N_\psi)(\sqrt\alpha A,\sqrt\alpha A).
 \end{aligned}
\]
Use the fifth-order version of \eqref{joint2:mixed-tame}, with
horizontal exponent $10/a$ at order $a>0$ and $\infty$ at order zero.
Their complete fifth derivative has partitions between the coefficient and two velocities
$a+b+c=5$, with multinomial factor $5!/(a!b!c!)$.
To estimate the terms containing a velocity error use fast fluxes
$w$ and $\sqrt\alpha A$. By \eqref{joint2:sigma},
$\|z\|_{L_Y^\infty H_X^1}\le C\sqrt\alpha\,\sigma$ and
$\|w\|_{H_X^6}\le x$. For the highest derivatives the flux and
extension formulas give
\begin{align*}
 \|\partial_X^5\nabla_\eps E_\eps Bw\|_{L_Y^\infty L_X^2}
 &\le C(\|w\|_{H_X^6}+\eps\|w\|_{H_X^7})\le CV_6,\\
 \|\partial_X^5\Gamma_w\|_{L_Y^\infty L_X^2}
 \|\partial_Y(R_\phi z)\|_{L_Y^2H_X^1}
 &\le C\|w\|_{H_X^6}\sqrt\alpha\,\sigma\le C m_* V_6 .
\end{align*}
For the first product use $\|z\|_{L_Y^2L_X^\infty}\le Cx$
at this endpoint. For intermediate orders apply
\eqref{joint2:mixed-tame} at order five with the extension in
$L_Y^\infty H_X^5$ and $z$ in $L_Y^2H_X^5$. The low extension
factor in $L^\infty$ is bounded by $Cx$ from \eqref{s2:extension-rate}.
For the normal product $\|\partial_X^b\Gamma_w\|_\infty\le Cx$ for $b\le4$,
so all remaining terms use $\partial_Y \partial_X^{5-b}(R_\phi z)$ in $L^2$.
For the horizontal product the same one-dimensional product bound
gives
\[
 \begin{aligned}
 \|P_w \partial_X (R_\phi z)\|_{H_X^5}
 &\le C\|P_w\|_{L_Y^\infty H_X^5}\|\partial_X (R_\phi z)\|_{L_Y^2L_X^\infty}
       +C\|P_w\|_\infty\|\partial_X (R_\phi z)\|_{H_X^5}\\
 &\le C V_6 x+C\sqrt\alpha\,\sigma V_6\le C m_* V_6.
 \end{aligned}
\]
Here $\|\partial_X (R_\phi z)\|_{H_X^5}\le CV_6$ follows from
$\|R_\phi\|_{L_Y^\infty H_X^6}\le C$ and the product inequality.
With one known velocity its displayed norms are bounded by
$C\sqrt\alpha Q$, and the other factor by $CV_6$. Before using
$\|w\|_{H_X^6}\le x$, the first three products thus cost at most
$C(\|w\|_{H_X^6}+\sqrt\alpha(Q+\sigma))V_6\le Cm_*V_6$. In particular
\[
 \frac{(\|w\|_{H_X^6}+\sqrt\alpha(Q+\sigma))V_6}{\alpha}
 =(\|W\|_{H_X^6}+Q+\sigma)\|W\|_{V_X^6}.
\]
A coefficient difference with two known velocities uses at most
$\partial_X^5\nabla_\eps^2E_\eps\eta$ or $\partial_X^6\nabla_\eps E_\eps\eta$,
so it contributes $C\alpha Q^2x$ before the fast factor
$\sqrt\alpha$. This proves the transport contribution to $R_F$.

In $(\mathcal L_\phi-\mathcal L_\psi)z_A$ the only fifth-order
coefficient requiring surface dissipation is
$\partial_X^5\nabla_\eps^3E_\eps\eta$. As in Step 3 of
Lemma~\ref{tracking:source-proof}, harmonicity and
\eqref{s2:hessian-bound} give
\[
 \|\partial_X^5\nabla_\eps^3E_\eps\eta\|_2
                       \le C(\eps^2x+\eps^4Z).
\]
It multiplies the bounded low reference velocity. The remaining terms
contain $z_A$ or one of its first two scaled derivatives and are bounded
by $CQx$ by \eqref{reference:QA2-definition} and
\eqref{tracking:Qstar-definition}. The acceleration coefficient difference
has the same bound.  The last force term is bounded by
$\sqrt\alpha r_{5,H}$. Combining these estimates with
\eqref{tracking:body-pressure-weak} proves the body bound.

\emph{4. The complete reference traction and time integration.}
The traction identity \eqref{s3:normal-traction} gives
\[
 \sigma_b t_A=-J_b\tau_Ae_1
                -\eps^{-1}\nu_A(-\eps b_X,1),\qquad
 -t_A\cdot n_b=\eps^{-1}\nu_A
          -\frac{\eps J_b b_X}{1+\eps^2b_X^2}\tau_A.
\]
Apply $m_\eps(|\partial_X|)\le\eps|\partial_X|$ to this last scalar. Its gradient
bound uses $\|\nu_A\|_{H^6}+\eps^2\|\tau_A\|_{H^6}$ as in
\eqref{tracking:nonwall-bounds}. Equations
\eqref{reference:strong-time-low} and \eqref{reference:pressure-traction-time}
respectively give the square
integrals of $r_{5,H}$ and this top expression, with total
contribution $C\eps^6$ after $dt=dT/\alpha$.
The other noncapillary terms give
\[
 C(\eps^2+\alpha m_*^2)\int\varpi d^2\,dT
 +C(\eps^8m_*^2/\alpha+\eps^8\sup Q^2)\int\varpi Z^2\,dT
 +C\int\varpi Q^2x^2\,dT.
\]
Here $\eps^8/\alpha=\eps^4/\Rr$.
The curvature square gives
$C\int\varpi(xZ+\eps^2Z^2+x^2)\,dT$.
Use $Z\le d$ and apply \eqref{joint2:bridge} to $xZ$ and
$(1+\sup Q^2)x^2$, choose its
parameter to use at most $\nu/2$ of the $d^2$ integral, and
then decrease $\eps$. Combining the four source bounds proves
\eqref{tracking:nonwall-integral}.
\end{proof}

\subsection{The low spatial norm and the localized strong density}
\label{tracking:low-graph-proof}

\begin{lemma}[The low scaled Stokes norm of the error]
\label{tracking:low-graph}
On the joint class set
$\kappa_N(T)=C(\alpha/\eps)(Q+\|W\|_{H_X^6}+\sigma)$.
Then
\begin{equation}\label{tracking:low-graph-bound}
 \|W\|_{H_\eps^2}
 \le C\{(\alpha/c_\kappa)\|\Lambda_\kappa W\|_H+\kappa_N\|W\|_V
          +(\eps^{-1}+Q)\|\eta\|_{H^3}+r_{0,\mathrm{str}}\}.
\end{equation}
Here $\|W\|_{H_\eps^2}$ means the scaled norm of $z_W$.
For $L_0$ in \eqref{tracking:wall-quantities},
\begin{align}\label{tracking:low-graph-integral}
 \eps^2\int_0^F e^{\beta\alpha t}L_0^2\,dt
 \le C\bigg\{&\int_{T_e}^{T_f}e^{\beta(T-T_e)}E_\kappa\,dT
       +\eps^2(\alpha/c_\kappa)^2\int_{T_e}^{T_f}e^{\beta(T-T_e)}D_\kappa\,dT\notag\\
 &+\eps^2\sup_{[T_e,T_f]}\kappa_N^2
                 \int_{T_e}^{T_f}e^{\beta(T-T_e)}d^2\,dT
       +\eps^8\bigg\}.
\end{align}
\end{lemma}
\begin{proof}
At a fixed slow time the strong error equation is
\begin{align}\label{tracking:low-stokes-parent}
 \mathcal L_\phi z_W+\nabla_\eps(p-p_A)
 ={}&-\frac{\alpha}{c_\kappa} C_\phi z_{\Lambda_\kappa W}
      -(C_\phi-C_\psi)z_{\alpha A_T}
      -(\mathcal L_\phi-\mathcal L_\psi)z_A\notag\\
    &-\alpha\Delta\mathbf N-(f_P,\eps^{-1}f_Q).
\end{align}
Its complete traction is \eqref{tracking:traction-difference}.
For the transport density use its three original products in
Step 3 of Lemma~\ref{tracking:error-pressure} before any
vertical integration by parts. The estimates needed at order zero are
\[
 \|z_W\|_\infty\le C\|W\|_{V_X^1}\le C\sigma,
 \quad\|\nabla_\eps E_\eps BW\|_2
                           \le C\eps^{-1}\|W\|_V,
 \quad\|\Gamma_W\|_\infty\le C\|W\|_{H_X^2}.
\]
The product containing $DR_\phi[E_\eps BW]$ is bounded by the second factor
times the first. The horizontal transport is bounded by
$\|P_W\|_\infty\|\partial_X (R_\phi z_W)\|_2$, whose unscaled
derivative contributes $\eps^{-1}\|W\|_V$.
The normal transport uses
$\|\Gamma_W\|_\infty\|\partial_Y(R_\phi z_W)\|_2$.
Here we used \eqref{s2:mixed-embeddings} and \eqref{joint2:sigma}.
For a mixed term, the zero bottom trace of $\Gamma_W$ and the flux
estimate following \eqref{in2:place-first} give, with
\eqref{reference:QA2-definition} and \eqref{tracking:Qstar-definition},
\[
 \begin{aligned}
 \|\Gamma_W\|_2&\le\|\partial_Y\Gamma_W\|_2
                  \le C\eps^{-1}\|W\|_V,\\
 \alpha\|\Gamma_W\partial_Y(R_\phi z_A)\|_2
   &\le\alpha\|\Gamma_W\|_2\|\partial_Y(R_\phi z_A)\|_\infty
    \le C(\alpha/\eps)Q\|W\|_V .
 \end{aligned}
\]
Use the low form bound $\|W\|_V\le\sigma$ in the low
supremum factor.  Mixed reference terms use the corresponding
known velocity or gradient, and the pure reference coefficient
difference retains $\|\eta\|_{H^3}$. Thus
\[
 \alpha\|\Delta\mathbf N\|_2
 \le\kappa_N\|W\|_V+CQ\|\eta\|_{H^3}.
\]
The two reference differences in \eqref{tracking:low-stokes-parent}
are bounded by $CQ\|\eta\|_{H^3}$. Their highest coefficient,
$\nabla_\eps^3E_\eps\eta$, is in $L^2$ and multiplies the low
reference velocity. All other coefficients are bounded by the same
height norm in the mixed spaces of Lemma~\ref{s2:traces}.

In $H_\eps^{1/2}(\TT)$ the four traction contributions satisfy
\begin{align*}
 \eps^{-1}\|(\kappa_\eps(h)-\kappa_\eps(b))n_h\|_{H_\eps^{1/2}}
                  &\le C\eps^{-1}\|\eta\|_{H^3},\\
 \|(\mathbb D_\phi w_A^h-\mathbb D_\psi w_A^b)n_h\|_{H_\eps^{1/2}}
                  &\le CQ\|\eta\|_{H^3},\\
 \|\{p_AI-\mathbb D_\psi w_A^b+\eps^{-1}\kappa_\eps(b)I\}
                          (n_h-n_b)\|_{H_\eps^{1/2}}
                  &\le CQ\|\eta\|_{H^3},\\
 \|t_A\|_{H_\eps^{1/2}}
                  &\le C(\|\tau_A\|_{H^1}
                                      +\eps^{-1}\|\nu_A\|_{H^1}).
\end{align*}
For the second inequality,
$\|(\nabla_\eps^2E_\eps\eta)|_1\|_{H^1}\le C\eps\|\eta\|_{H^3}$
by \eqref{s2:lower-hessian}. For the third,
$\|n_h-n_b\|_{H^1}\le C\eps\|\eta\|_{H^2}$ cancels the reciprocal
power in $p_A=\eps^{-1}\Pi_A$ and $\eps^{-1}\kappa_\eps(b)$.
Here $\|\kappa_\eps(b)\|_{H^1}\le CQ$ by the decay of the reference
surface, enlarging $C_K$ in $Q$ if necessary. The last follows from the exact formula for
$\sigma_bt_A$ in the preceding proof. Use
\eqref{reference:strong-norm-def} for the residuals. Applying
\eqref{pressure:general-base-estimate} of
Proposition~\ref{pressure:general-base} to this strong force and
complete unit-normal traction proves
\eqref{tracking:low-graph-bound}.

The fast and slow exponential weights agree. In the time conversion,
\[
 \begin{aligned}
 z_t&=\sqrt\alpha\,(\alpha/c_\kappa)z_{\Lambda_\kappa W},\\
 \eps^2\int_0^F\varpi\|z_t\|_2^2\,dt
       &=\eps^2(\alpha/c_\kappa)^2\int_{T_e}^{T_f}\varpi\|\Lambda_\kappa W\|_H^2\dd T,\\
 \eps^2\int_0^F\varpi\|z\|_{H_\eps^2}^2\,dt
       &=\eps^2\int_{T_e}^{T_f}\varpi\|W\|_{H_\eps^2}^2\,dT.
 \end{aligned}
\]
Square \eqref{tracking:low-graph-bound}, multiply by $\eps^2$
and integrate with the same weight. The height integrand is bounded by
$CE_\kappa$. In fact
$\|\eta\|_{H^3}^2\le CE_\kappa$ by the three spatial rows.
The acceleration terms in $z_t$ and in
\eqref{tracking:low-stokes-parent} both satisfy
\[
 \eps^2(\alpha/c_\kappa)^2\|\Lambda_\kappa W\|_H^2
 \le C\frac{\Rr^2\eps^6}{\kappa^2}D_\kappa
 \le C\eps^4D_\kappa,
\]
since $\Rr\eps/\kappa\le1$ as stipulated in Section~\ref{s5:section}.
The strong residual contributes $C\eps^8$ by
\eqref{reference:strong-time-low}. Combining these bounds proves
\eqref{tracking:low-graph-integral}.
\end{proof}

\begin{lemma}[The localized six-derivative strong force]
\label{tracking:local-density}
The actual density $f_{\rm err}$ in
\eqref{tracking:fast-parent} satisfies
\begin{equation}\label{tracking:local-density-bound}
 \begin{aligned}
 Q_6&\le\kappa_Q V_6+C\sqrt\alpha Qx+C\sqrt\alpha r_{6,H},\\
 \kappa_Q&=C\frac{\sqrt\alpha}{\eps}
   \left[x_0+\sqrt\alpha\left(\sup_{[T_e,T_f]}\sigma+\sup_{[T_e,T_f]}Q\right)\right].
 \end{aligned}
\end{equation}
Consequently, for every $\nu>0$ and small $\eps$,
\begin{align}\label{tracking:local-density-integral}
 \eps^2\int_0^F e^{\beta\alpha t}Q_6^2\,dt
 \le{}&\nu\int_{T_e}^{T_f}e^{\beta(T-T_e)}d^2\,dT
 +C_\nu\int_{T_e}^{T_f}e^{\beta(T-T_e)}E_\kappa\,dT\notag\\
 &+C(\eps^8+\eps^6L^{-1/2}).
\end{align}
\end{lemma}
\begin{proof}
Choose the fixed constant in $\kappa_Q$ sufficiently large.
By the wall estimate \eqref{pressure:geometry-bounds}, the multiplier
of $E_\eps\eta$ is bounded for $q=\eps|k|\le1$. For $q>1$ and $Y\le1/2$
the exponential decay absorbs any fixed power of $q$. Thus
\[
 \|\chi \partial_X^j\nabla_\eps^mE_\eps\eta\|_{L_Y^\infty H_X^1}
                       \le C_{j,m}\|\eta\|_{H^7},
 \qquad j\le6,\quad m\le3,
\]
whenever the horizontal $H_X^1$ is required. The two endpoints are
\[
 \begin{aligned}
 \|\chi\partial_X^6\nabla_\eps^3 E_\eps\eta\|_{L_Y^\infty H_X^1}&\le Cx,\\
 \|\chi\partial_X^7\nabla_\eps E_\eps\eta\|_{L_Y^\infty L_X^2}&\le Cx .
 \end{aligned}
\]
The latter occurs when the inner $\partial_X$ in horizontal transport
falls on $R_\phi$. The ninth derivative of the fixed anchor $Yh_0$
is used only in $L_Y^\infty L_X^2$, with a low coefficient difference
of size $Cx$ and $z_A$ in $L_Y^2H_X^1$. The reference spatial difference
therefore has the actual bound
\[
 \|\chi\{(\mathcal L_\phi-\mathcal L_\psi)z_A
                     +(C_\phi-C_\psi)z_{\alpha A_T}\}\|_{H_X^6}
                  \le C Qx.
\]
At the ninth anchor derivative, place the other known factor in
$L_Y^2H_X^1$ using \eqref{reference:QA2-definition}.

For the three transport products apply the following identity componentwise:
\[
 \partial_X^6(cuv)=\sum_{\substack{r+s+\ell=6\\r,s,\ell\ge0}}
 \frac{6!}{r!\,s!\,\ell!}(\partial_X^rc)(\partial_X^su)(\partial_X^\ell v).
\]
The endpoint extension derivative satisfies
$\|\partial_X^6\nabla_\eps E_\eps Bw\|_2\le C\eps^{-1}V_6$.
The horizontal transport satisfies
$\|\partial_X^7z_w\|_2\le C\eps^{-1}V_6$.
Both multiply a low velocity bounded by
$C\{x_0+\sqrt\alpha(\sup\sigma+\sup Q)\}$.
For the normal product the endpoint is
$\partial_X^6\Gamma_w$ in $L_Y^\infty L_X^2$ and the low normal
velocity derivative in $L_Y^2H_X^1$. The latter is bounded by
$C\sqrt\alpha(\sigma+Q)$. The remaining factor is at most
$C\eps^{-1}V_6$.
Intermediate partitions use the mixed one-dimensional product
estimate \eqref{joint2:mixed-tame}, with vertical exponents
$\infty,2,2$ for this normal product and $2,\infty,2$ for the
extension product. All coefficients are bounded on the wall
support by the preceding extension estimate. Multiplication by the
fast transport coefficient $\sqrt\alpha$ bounds all terms containing
$w$ by $\kappa_Q V_6$. With two known fields the difference in coefficients
supplies $x$. A highest derivative on a reference velocity may still
require the unscaled derivative, for example
\[
 \begin{aligned}
 &\sqrt\alpha\,\alpha
   \|\chi\delta(R_\phi^{\mathsf T}R_\phi)P_A \partial_X^7 z_A\|_2\\
 &\qquad\le C\sqrt\alpha\,(\alpha/\eps)
         x\|P_A\|_\infty \|\delta_X\partial_X^6 z_A\|_2
 \le C\sqrt\alpha\,(\alpha/\eps)Q^2 x
 \le C\sqrt\alpha Qx .
 \end{aligned}
\]
The bounds \eqref{joint2:inertia-factors} and
\eqref{c:inertia-six} give the same estimate
for a differentiated extension or flux. On the support of $\chi$,
the sixth horizontal derivatives of the differences between the
geometric coefficients are bounded by $Cx$ in $L_Y^\infty L_X^2$.
The corresponding reference coefficients are bounded in terms of
the prescribed geometry.
The last actual body term contributes $\sqrt\alpha r_{6,H}$.
Combining these three estimates proves
\eqref{tracking:local-density-bound}.

Since $dt=dT/\alpha$, its square gives
\[
 \eps^2\int\varpi Q_6^2\,dt
 \le C\eps^2\kappa_Q^2\int\varpi\|W\|_{V_X^6}^2\,dT
       +C\eps^2\int\varpi Q^2x^2\,dT
       +C\eps^2\int\varpi r_{6,H}^2\,dT.
\]
The first coefficient tends to zero. Apply
\eqref{joint2:bridge} to the second term. For the third use the
strong estimate \eqref{reference:strong-time-six}, which gives
$C(\eps^8+\eps^6L^{-1/2})$. Combining these bounds proves
\eqref{tracking:local-density-integral}.
\end{proof}

\subsection{Pressure work on overlapping time intervals}
\label{tracking:pressure-proof}

The pressure in the differentiated horizontal equation is estimated on
intervals of unit fast-time length.  The acceleration test has a weight
which vanishes at the left endpoint of each interval.  Its terminal
viscous energy is nonnegative, so we can add the intervals
without introducing an initial high viscous norm at each new endpoint.

\begin{lemma}[Long-time work of the actual error pressure]
\label{tracking:pressure-work}
Use the compatible strong interval and the common variables in
Definition~\ref{tracking:fast-objects}. Recall that $t=(T-T_e)/\alpha$,
$w=\sqrt\alpha W$, $\pi=\sqrt\alpha(p-p_A)$, and
$\varpi(t)=e^{\beta\alpha t}$.
The strong density $f_{\rm err}$ and the non-wall majorant $\mathcal R_{5,\mathrm{err}}$
are defined in \eqref{tracking:fast-parent} and
\eqref{tracking:nonwall-definition}. For $0\le j\le6$, put
$l_j=l_{h,\partial_X^j\eta}$ and $\mathsf K_{h,a}=(\partial_X^aC_\phi^{-1})C_\phi$.
As in Step 3 of Proposition~\ref{tracking:high-energy},
\[
 \begin{aligned}
 \Phi_j^{\rm slow}(T)&=\partial_X^j W-\theta l_j,\\
 \Phi_j^{\rm fast}(t)&=\partial_X^j w-\theta\sqrt\alpha\,l_j
      =\sqrt\alpha\,\Phi_j^{\rm slow}(T_e+\alpha t).
 \end{aligned}
\]
The factors $\sqrt\alpha$ from the pressure gradient and the test
match $\dd T=\alpha\dd t$. Here $l_{h,f}$ is the response in
\eqref{s2:lift-definition}.  Then, for every $\nu>0$ and sufficiently
small $\eps$ depending on $\nu$ and the fixed geometric class,
\begin{align}
 &\int_0^F\!\varpi(t)
 \left|\sum_{j=0}^6\sum_{a=1}^j\binom ja
       \int_\cS\nabla_\eps \partial_X^{j-a}\pi\cdot \mathsf K_{h,a} z_{\Phi_j^{\rm fast}}\right|\,dt
 \notag\\
 &\qquad\le\nu\left\{\sup_{0\le t\le F}\varpi(t)x(t)^2
                    +\int_0^F\varpi\mathcal D^2\,dt\right\}
 +C_\nu\int_0^F\varpi
                 \{\mathcal R_{5,\mathrm{err}}^2+\eps^2(Q_6^2+L_0^2)\}\,dt.
 \label{tracking:pressure-work-bound}
\end{align}
The constants are independent of $F$ and of the additional compatible
high initial norm.  Any fixed positive weights in the finite sum can
be incorporated into these constants.
\end{lemma}

\begin{proof}
\emph{1. Recovery of the wall pressure from the error equation.}
In \eqref{tracking:fast-parent}, Step 1 of the proof of
Lemma~\ref{tracking:error-pressure}, \eqref{s2:wall-response}
and the triangle inequality in \eqref{tracking:nonwall-definition} give
\begin{equation}\label{tracking:wall-pointwise}
 G_5\le C\eps\{V_6^{1/2}X_{\rm wall}^{1/2}+V_6\}+\mathcal R_{5,\mathrm{err}}.
\end{equation}
Apply Proposition~\ref{pressure:local-graph} in
$\phi=\psi+E_\eps\eta$ with this same $\chi$.
The acceleration terms in \eqref{pressure:local-graph-eq} are
$\chi\partial_X^j z_t$ for $0\le j\le6$. Since
$\sum_{j=0}^6\|\chi\partial_X^jz_t\|_2\le\sqrt7 A_\chi$, we obtain
\[
 X_{\rm wall}\le C(A_\chi+V_6+Q_6+\eps^{-1}G_5).
\]
Substituting \eqref{tracking:wall-pointwise} and using
$C\sqrt{V_6X_{\rm wall}}\le X_{\rm wall}/2+C'V_6$ gives the pointwise estimate
\begin{equation}\label{tracking:wall-joined}
 X_{\rm wall}\le C(A_\chi+V_6+Q_6+\eps^{-1}\mathcal R_{5,\mathrm{err}}).
\end{equation}
Only $\eta$ is small in this argument.  The reference map $\psi$
belongs to the bounded positive class in
Corollary~\ref{pressure:reference-geometry}.

\emph{2. The weighted acceleration test on one interval.}
Fix $0\le a\le b\le\min(a+1,F)$, and write $s=t-a$.
We use the translated calculation of Lemma~\ref{entry:wall-test} with
\[
 \tau=t-a,\qquad \chi=\chi^{\mathrm{wall}},\qquad v=w,\qquad
 \mathbf f=f_{\rm err},\qquad R_5=\mathcal R_{5,\mathrm{err}},
 \qquad \rho=C(\alpha Q+\sqrt\alpha x).
\]
Its two spatial hypotheses are \eqref{tracking:wall-pointwise}
and the local graph inequality preceding
\eqref{tracking:wall-joined}.  The coefficient-rate hypothesis
follows from $h_t=\alpha BA+\sqrt\alpha Bw$,
\eqref{s2:geometry-rate}, \eqref{s2:extension-rate} and
\eqref{tracking:Qstar-definition}.  The bounded positive geometry
is supplied by $h\in H^7$, $h_0\in H^9$ and the joint bounds.
Both spatial inequalities use the same cutoff. Finally,
$L_{\mathrm{low}}^2\le2L_0^2$ in the notation of that lemma.
Here $\rho$ denotes only the coefficient rate in
\eqref{entry:wall-test-estimate}. Since $b-a\le1$ and $\rho$
is bounded, the time factor
$1+(b-a)+(b-a)\rho_*$ is uniformly bounded.
We give the actual differentiated equation and the estimates of
its four sources below.

Set $u=\partial_X^6z$ and $\mathcal B_\phi=C_\phi^{-1}\mathcal L_\phi$.
By Step 3 in the proof of Lemma~\ref{s5:error-equation}, for fixed
$\eps>0$ the chain rule in the anchored coordinates, \eqref{s6:local-class}
and \eqref{s3:jet-bound} at $T_e>0$ give $W_T\in L_T^2H^7$. Thus
\[
 u_t=\alpha^{3/2}\partial_X^6z_{W_T}\in L_t^2H^1(\cS),\qquad
 u_t|_0=0,\qquad \operatorname{div}_\eps u_t=0 .
\]
Horizontal difference quotients preserve both constraints. This
regularity is used only to justify the test.
Multiply \eqref{tracking:fast-parent} by $C_\phi^{-1}$,
apply $\partial_X^6$, and pair with $s\chi^2C_\phi u_t$.  The four
right-hand groups are
\begin{align}
 s\int_\cS\chi^2u_t^{\mathsf T}C_\phi u_t
  +s\int_\cS\mathcal L_\phi u\cdot\chi^2u_t
 ={}&\underbrace{s\int_\cS C_\phi \partial_X^6(C_\phi^{-1}f_{\rm err})
                                      \cdot\chi^2u_t}_{\mathrm I}
 \notag\\
 &\underbrace{-s\int_\cS C_\phi[\partial_X^6,\mathcal B_\phi]z
                                      \cdot\chi^2u_t}_{\mathrm {II}}
 \notag\\
 &+\underbrace{s\int_\cS(\chi^2)'\partial_X^6\pi\,(u_t)_2}_{\mathrm {III}}
 \notag\\
 &\underbrace{-s\sum_{r=1}^6\binom6{r}
 \int_\cS\chi^2\nabla_\eps \partial_X^{6-r}\pi
                                  \cdot \mathsf K_{h,r}u_t}_{\mathrm {IV}}.
 \label{tracking:unit-parent}
\end{align}
The principal pressure has been integrated in space.  Since
$\operatorname{div}_\eps(\chi^2u_t)=(\chi^2)'(u_t)_2$,
its only contribution is the positive term $\mathrm{III}$.
The top term vanishes by the support of $\chi$,
and the bottom term vanishes because $u_t|_0=0$.

For viscosity use the integration by parts in the proof of
Lemma~\ref{pressure:green} before substitution of the traction, and set
\[
 a_\chi(y,v)=\tfrac12\int_\cS\chi^2J
       \mathbb D_\phi(R_\phi y):\mathbb D_\phi(R_\phi v),
 \qquad b_Y=\nabla_\phi Y=(-G/J,J^{-1}).
\]
The full stress Green formula gives, with no boundary remainder,
\begin{align}
 s\int_\cS\mathcal L_\phi u\cdot\chi^2u_t
 ={}&\tfrac12\frac d{dt}\{s a_\chi(u,u)\}
       -\tfrac12a_\chi(u,u)-\tfrac s2(a_\chi)_t(u,u)
 \notag\\
 &+2s\int_\cS J\chi\chi'
            \{\mathbb D_\phi(R_\phi u)b_Y\}\cdot R_\phi u_t.
 \label{tracking:unit-viscous}
\end{align}
The differentiated form in this identity differentiates coefficients
only. The cutoff is independent of time. Since
$h_t=\alpha BA+\sqrt\alpha Bw$, estimates \eqref{s2:geometry-rate},
\eqref{s2:extension-rate} and \eqref{tracking:Qstar-definition}
bound its absolute value by
$C(\alpha Q+\sqrt\alpha x)V_6^2$.  The last integral is bounded by
$CsV_6 A_\chi$.  All constants involve only the fixed geometry and the
joint bounds, so these terms are bounded by
$\gamma sA_\chi^2+C_\gamma V_6^2$ on $0\le s\le1$.

For $\mathrm I$, the complete finite product rule is
\[
 C_\phi \partial_X^6(C_\phi^{-1}f_{\rm err})
 =\sum_{r=0}^6\binom6{r}C_\phi(\partial_X^{r}C_\phi^{-1})
                                      \partial_X^{6-r}f_{\rm err}.
\]
On the wall support the coefficients $\partial_X^{r}C_\phi^{-1}$ use
at most seven derivatives of the chart and are bounded by the
interior extension estimates and the $H^9$ anchor norm.
Thus $|\mathrm I|\le CsQ_6A_\chi$.
Write the second-order expression
$\mathcal B_\phi=\sum_{|\mu|\le2}b_\mu\partial_\eps^\mu$.
The whole viscous commutator is
\[
 [\partial_X^6,\mathcal B_\phi]z
 =\sum_{|\mu|\le2}\sum_{r=1}^6\binom6{r}
       (\partial_X^{r}b_\mu)\partial_\eps^\mu \partial_X^{6-r}z.
\]
Its second normal derivative has at most five horizontal derivatives.
The horizontal second derivatives have their factors $\eps^2$ and
are bounded by $V_6$.  The mixed derivatives are bounded by $V_6$ as
well.  The same interior coefficient bounds and the low-order
$L_X^\infty$ placement at $r=6$ therefore give
\[
 |\mathrm {II}|\le CsA_\chi
       \{\|\chi z_{YY}\|_{H_X^5}+V_6\}.
\]
The possible ninth derivative of the fixed anchor occurs here in the
zeroth-order coefficient of $\mathcal B_\phi$. It is placed in
$L_Y^\infty L_X^2$, with the undifferentiated velocity in
$L_Y^2H_X^1$. This accounts for the same $V_6$ term.
Interpolation with this same cutoff yields
\[
 \|\chi z_{YY}\|_{H_X^5}
 \le\zeta X_{\rm wall}+C_\zeta\|\chi z_{YY}\|_2
 \le\zeta X_{\rm wall}+C_\zeta L_0.
\]
Fix the constant in \eqref{tracking:wall-joined} and the local
Young allowance $\gamma$ for this term, then choose $\zeta$ sufficiently
small in terms of both. This yields
$|\mathrm {II}|\le\gamma sA_\chi^2+
C_\gamma s(V_6^2+Q_6^2+\eps^{-2}\mathcal R_{5,\mathrm{err}}^2+L_0^2)$.

For $\mathrm {III}$ use
$\partial_X^6\pi=\eps^{-1}\delta_X\partial_X^5\pi$ and
$(\chi^2)'=2\chi\chi'$.  For $\mathrm {IV}$ use
$\|\mathsf K_{h,r}\|_\infty\le C$ when $r\le5$. At $r=6$
use $L_Y^\infty L_X^2$ for $\mathsf K_{h,6}$ and
$L_Y^2H_X^1$ for the low pressure gradient.  The bounds are
\[
 |\mathrm {III}|\le Cs\eps^{-1}G_5A_\chi,
 \qquad |\mathrm {IV}|\le CsG_5A_\chi.
\]
Substituting \eqref{tracking:wall-pointwise} first gives
$Cs\{A_\chi\sqrt{V_6X_{\rm wall}}+A_\chi V_6+\eps^{-1}A_\chi \mathcal R_{5,\mathrm{err}}\}$.
Then \eqref{tracking:wall-joined} bounds this expression by
\[
 \begin{aligned}
 Cs\bigl\{&A_\chi^{3/2}V_6^{1/2}+A_\chi V_6
       +A_\chi V_6^{1/2}Q_6^{1/2}\\
       &+\eps^{-1/2}A_\chi V_6^{1/2}\mathcal R_{5,\mathrm{err}}^{1/2}
       +\eps^{-1}A_\chi \mathcal R_{5,\mathrm{err}}\bigr\}.
 \end{aligned}
\]
Young with exponents $4/3,4$ for the first product, and then
with exponents $2,2$ for the other four, gives the required bounds.
In particular, the direct non-wall product satisfies
\[
 Cs\eps^{-1}A_\chi \mathcal R_{5,\mathrm{err}}
 \le\gamma sA_\chi^2+C_\gamma s\eps^{-2}\mathcal R_{5,\mathrm{err}}^2.
\]
Combining the five bounds yields
\[
 |\mathrm {III}|+|\mathrm {IV}|
 \le\gamma sA_\chi^2+C_\gamma s(V_6^2+Q_6^2+\eps^{-2}\mathcal R_{5,\mathrm{err}}^2).
\]
The cutoff depends only on $Y$. For nonzero integer $k$,
$\sum_{j=0}^6|k|^{2j}\le7|k|^{12}$, and the zero mode costs only
the low norm. Hence
\[
 A_\chi^2\le7\|\chi\partial_X^6z_t\|_2^2+\|z_t\|_2^2 .
\]
Let $c_M$ be the mass lower bound. The local allowances $\gamma$ can be chosen independently in each group. Denote the total coefficients of
$sA_\chi^2$ for the cutoff, $\mathrm I$, $\mathrm{II}$ and
$\mathrm{III}+\mathrm{IV}$ by $\delta_i$, $1\le i\le4$.
Choose the local Young parameters so that $7\sum_{i=1}^4\delta_i\le c_M/2$.
Their highest-order contributions then use at most half of the coercive
mass term. The remaining low-frequency term is bounded by $CsL_0^2$.
The initial weighted form vanishes, and the terminal form is
nonnegative. Combining \eqref{tracking:unit-parent},
\eqref{tracking:unit-viscous} and the four estimates proves
\begin{equation}\label{tracking:unit-estimate}
 \int_a^b(t-a)A_\chi^2\,dt
 \le C\int_a^b(V_6^2+Q_6^2+\eps^{-2}\mathcal R_{5,\mathrm{err}}^2+L_0^2)\,dt.
\end{equation}
On each interval $I=[a,b]$ of length at most one,
$\sup_I\varpi\le e^{\beta\alpha}\inf_I\varpi$. Applying this
comparison to \eqref{tracking:unit-estimate} gives the weighted
estimate with a constant independent of $a$ and $F$.

\emph{3. Add the overlapping intervals.}
For $F=0$ the asserted integral vanishes. Otherwise set $a_n=n/2$
for $n\ge0$ with $a_n<F$. Apply \eqref{tracking:unit-estimate}
on $[a_n,\min(a_n+1,F)]$. Use the second half only when $a_n+1/2\le F$,
so $t-a_n\ge1/2$ there. These pieces cover $[1/2,F]$ and the full
intervals overlap at most twice almost everywhere. When $F<1/2$ the
left side below is taken to be zero. Combining the estimates with
\eqref{tracking:wall-joined} gives
\begin{equation}\label{tracking:long-wall-graph}
 \int_{1/2}^F\varpi X_{\rm wall}^2\,dt
 \le C\int_0^F\varpi(V_6^2+Q_6^2+\eps^{-2}\mathcal R_{5,\mathrm{err}}^2+L_0^2)\,dt.
\end{equation}

\emph{4. The later pressure work and its absorption.}
The mass bound \eqref{s2:lift-mass-bounds} and the form bounds
\eqref{s2:coercivity}, \eqref{s2:lift-dissipation-bound} together with
\eqref{s5:horizontal-energy}, \eqref{tracking:wall-quantities} give
\[
 \left(\sum_j\|\Phi_j^{\rm fast}\|_H^2\right)^{1/2}\le Cx,
 \qquad
 \left(\sum_j\|\Phi_j^{\rm fast}\|_V^2\right)^{1/2}\le C\mathcal D.
\]
The proof of \eqref{pressure:bulk-work-bound}, applied to these
tests, bounds the absolute pressure sum both by $CG_5x$ and by
$CG_5\mathcal D$. On $[1/2,F]$ we have $X_{\rm wall}\in L^2$,
so we use the latter. Substituting \eqref{tracking:wall-pointwise}
gives the following three products.
\[
 C\eps V_6^{1/2}X_{\rm wall}^{1/2}\mathcal D,
 \qquad C\eps V_6\mathcal D,\qquad C\mathcal R_{5,\mathrm{err}}\mathcal D.
\]
They satisfy, respectively,
\begin{align*}
 C\eps V_6^{1/2}X_{\rm wall}^{1/2}\mathcal D
 &\le\nu\mathcal D^2+C_\nu\eps^2V_6X_{\rm wall}
 \le2\nu\mathcal D^2+C_\nu\eps^4X_{\rm wall}^2,\\
 C\eps V_6\mathcal D&\le C\eps\mathcal D^2,\\
 C\mathcal R_{5,\mathrm{err}}\mathcal D&\le\nu\mathcal D^2+C_\nu \mathcal R_{5,\mathrm{err}}^2.
\end{align*}
Use \eqref{tracking:long-wall-graph} in the first bound.
The pressure contribution has coefficient
$C_\nu\eps^4\eps^{-2}=C_\nu\eps^2$ on $\mathcal R_{5,\mathrm{err}}^2$.
Take $\eps$ small so that $C\eps+C_\nu\eps^4\le\nu$.
Since $V_6\le\mathcal D$, these two terms share the last allowance,
and the later work is at most
\begin{equation}\label{tracking:later-pressure}
 4\nu\int_0^F\varpi\mathcal D^2\,dt
 +C_\nu\int_0^F\varpi\{\mathcal R_{5,\mathrm{err}}^2+\eps^4(Q_6^2+L_0^2)\}\,dt.
\end{equation}

\emph{5. The first half interval.}
Put $b=\min(F,1/2)$. Only $\sqrt t X_{\rm wall}$ has a uniform
$L^2$ bound here, so we use $CG_5x$. H\"older with exponents $4,4,2$
on $V_6^{1/2},(\sqrt t X_{\rm wall})^{1/2},t^{-1/4}$ gives
\[
 \int_0^b\sqrt{V_6X_{\rm wall}}\,dt
 \le\left(\int_0^bV_6^2\right)^{1/4}
     \left(\int_0^btX_{\rm wall}^2\right)^{1/4}
     \left(\int_0^bt^{-1/2}\,dt\right)^{1/2}.
\]
The last factor is bounded uniformly for $b\le1/2$.
The case $a=0$ of \eqref{tracking:unit-estimate}, followed by
\eqref{tracking:wall-joined}, therefore yields
\[
 \int_0^bG_5\,dt
 \le C\{\eps\|V_6\|_{L^2(0,b)}
        +\eps\|Q_6\|_{L^2(0,b)}
        +\eps\|L_0\|_{L^2(0,b)}+\|\mathcal R_{5,\mathrm{err}}\|_{L^2(0,b)}\}.
\]
For example the mixed product $\eps^{1/2}\|V_6\|_2^{1/2}
\|\mathcal R_{5,\mathrm{err}}\|_2^{1/2}$ is at most
$(\eps\|V_6\|_2+\|\mathcal R_{5,\mathrm{err}}\|_2)/2$.
Use the pressure bound $CG_5x$ on this first interval.  Young gives
$\nu\sup\varpi x^2+C_\nu\int\varpi
\{\eps^2(V_6^2+Q_6^2+L_0^2)+\mathcal R_{5,\mathrm{err}}^2\}$.
The $\eps^2V_6^2$ term is absorbed by the dissipation since $V_6\le\mathcal D$ and $\eps$ is small.  Combining this
bound with \eqref{tracking:later-pressure}, and replacing the
individual allowances by a suitably smaller common $\nu$, proves
\eqref{tracking:pressure-work-bound}.
\end{proof}

\subsection{The transport difference at six horizontal derivatives}
\begin{lemma}[The complete sixth-order weak transport bound]
\label{tracking:weak-six}
On the joint class of Definition~\ref{s5:horizontal-norm}, for every
$\Phi\in V$ and $0\le j\le6$ the transport difference obeys
\[
 \begin{aligned}
 |\alpha\mathscr D_X^j\Delta\mathcal N(\Phi)|
 &\le C\left[\frac{\alpha}{\eps}\mathcal L\|W\|_{V_X^6}
       +\alpha(x+\eps^2 Z)\mathcal L^2+
             \frac{\alpha}{\eps}Q^2x\right]\|\Phi\|_V .
 \end{aligned}
\]
Here $\mathcal L=1+Q+\sigma+\|W\|_{H_X^6}$, $Z=Z_6(\eta)$.
\end{lemma}
\begin{proof}
\emph{The six densities and their finite derivative sum.}
In the next computation $u,v$ denote the two arguments of
$\mathcal N_\phi$, in the slow normalization.
Write $\mathscr D_X^j=\mathscr D_{(j,0)}$ as in
\eqref{s5:coefficient-derivatives}. We start with smooth tests.
For $z_u=(P_u,\eps Q_u)$ and $\Gamma_u=Q_u-E_\eps Bu$, the weak
form in \eqref{in2:weak}--\eqref{in2:six} is
$\int_\cS F_0(u,v)\cdot z_\Phi+\int_\cS F_1(u,v)\cdot\partial_Y z_\Phi$,
with
\begin{align}\label{joint2:six-inertia}
 F_0(u,v)={}&\underbrace{R_\phi^{\mathsf T}JDR_\phi[E_\eps Bu]z_v}_{\mathrm I}
 +\underbrace{R_\phi^{\mathsf T}R_\phi P_u\partial_Xz_v}_{\mathrm{II}}
 -\underbrace{R_\phi^{\mathsf T}R_\phi\Gamma_{u,Y}z_v}_{\mathrm{III}}\notag\\
 &+\underbrace{R_\phi^{\mathsf T}(\partial_X R_\phi)P_u z_v}_{\mathrm{IV}}
 -\underbrace{(\partial_Y R_\phi)^{\mathsf T}R_\phi\Gamma_u z_v}_{\mathrm V},\notag\\
 F_1(u,v)={}&\underbrace{-R_\phi^{\mathsf T}R_\phi\Gamma_u z_v}_{\mathrm{VI}}.
\end{align}
At the bottom both terms of $\Gamma_u$ vanish, and at the top
$Q_u|_1=Bu=(E_\eps Bu)|_1$. In vertical integration by parts the
$R_\phi^{\mathsf T}(\partial_Y R_\phi)$ part of
$\partial_Y(R_\phi^{\mathsf T}R_\phi)$ cancels the corresponding
product from $\partial_Y(R_\phi z_v)$. This leaves $\mathrm V$ and
the term $\mathrm{VI}$ paired with $\partial_Yz_\Phi$.

Each product is differentiated by
\[
 \partial_X^j\prod_{i=1}^q f_i=
 \sum_{a_1+\cdots+a_q=j}\frac{j!}{a_1!\cdots a_q!}
                      \prod_{i=1}^q\partial_X^{a_i}f_i.
\]
Subtract the reference by the ordered telescoping identity for a product.
Thus every summand contains a velocity error or a geometry error.
By \eqref{s2:mixed-embeddings}, vertical integration and horizontal
embedding, the endpoint bounds for velocity and flux are
\begin{align}\label{joint2:inertia-factors}
 \|z_u\|_\infty&\le C\|u\|_{V_X^1},&
 \|\Gamma_u\|_\infty&\le C\|u\|_{H_X^2},\\
\label{c:inertia-six}
 \|\partial_X^6\Gamma_u\|_{L_Y^\infty L_X^2}
 +\|\partial_X^6\Gamma_{u,Y}\|_{L_Y^2L_X^2}
 &\le C\varepsilon^{-1}\|u\|_{V_X^6},&
 \|\partial_X^6\nabla_\varepsilon E_\varepsilon Bu\|_2
 &\le C\varepsilon^{-1}\|u\|_{V_X^6}.
\end{align}
In the second line $\Gamma_{u,Y}$ is measured only in
$L_Y^2L_X^2$, which is the norm used in density III.
The flux identities are $Q_u=-\int_0^YP_{u,X}$ and
$\Gamma_{u,Y}=-P_{u,X}-(E_\varepsilon Bu)_Y$. The extension estimate
after \eqref{in2:place-first} and the trace bound \eqref{s2:scaled-traces} give
\[
 \|\partial_X^6\nabla_\eps E_\eps Bu\|_2
 \le C\eps^{-1}\|(\partial_X^6 z_u)_2|_1\|_{H_\eps^{1/2}}
 \le C\eps^{-1}\|u\|_{V_X^6}.
\]
The identity for $\Gamma_{u,Y}$ bounds $\partial_X^6\Gamma_{u,Y}$
in $L_Y^2L_X^2$. Integrating from its zero bottom trace bounds
$\partial_X^6\Gamma_u$ in $L_Y^\infty L_X^2$.
At low order $\nabla_\eps E_\eps Bu$ is bounded by
$C\|u\|_{H_X^4}\le C\mathcal L$.

Here is the spatial allocation for the six positions. Densities I
and III pair the high extension or flux derivative in $L^2$ with the
other velocity in $L^\infty$. Density II pairs its high unscaled
horizontal derivative in $L^2$ with the other velocity in
$L^\infty$. If the high derivatives lie on $P_u$, use instead
$L_Y^\infty L_X^2$ for $P_u$ and
$L_Y^2L_X^\infty$ for the differentiated velocity. Densities IV and
V use $L^2\times L^\infty\times L^\infty$ when the differentiated
matrix has highest order. The bounds for the matrix differences are
$C(x+\varepsilon^2Z)$ for $(\partial_X R_\phi)$ and the smaller
$C(\varepsilon x+\varepsilon^3Z)$ for $(\partial_Y R_\phi)$.
Density VI pairs the high flux in $L_Y^\infty L_X^2$ with the other velocity in
$L^\infty$, and is tested against $z_{\Phi,Y}$.
When a known coefficient is highest, its finite $H^9$ multiplier
norm is used and a remaining velocity error is kept in $V_X^6$.

We next give the mixed-$Y$ argument for every intermediate allocation.
For a scalar or vector field $f$ define
\[
 \begin{aligned}
 m_0(f;Y)&=\|f(\cdot,Y)\|_{L_X^\infty},&
 m_6(f;Y)&=\|f(\cdot,Y)\|_{H_X^6},\\
 [f]_{r,0}&=\|m_0(f;\cdot)\|_{L_Y^r},&
 [f]_{r,6}&=\|m_6(f;\cdot)\|_{L_Y^r}.
 \end{aligned}
\]
At each fixed $Y$, the one-dimensional Gagliardo--Nirenberg
inequality, including its inhomogeneous lower term, gives
\[
 \|\partial_X^a f\|_{L_X^{12/a}}
 \le C m_6(f;Y)^{a/6}m_0(f;Y)^{1-a/6},\qquad 0\le a\le6,
\]
with the endpoint $12/0=\infty$. The finite horizontal period is
fixed. For $b=6-a$, H\"older in $X$ therefore gives
\[
 \|\partial_X^af\,\partial_X^bg\|_{L_X^2}
 \le C(m_6(f;Y)m_0(g;Y))^{a/6}(m_0(f;Y)m_6(g;Y))^{b/6}.
\]
If $m_0(f;Y),m_6(f;Y)\in L_Y^r$ and $m_0(g;Y),m_6(g;Y)\in L_Y^s$, H\"older in
$Y$ with $1/t=1/r+1/s$, followed by the scalar weighted
arithmetic--geometric mean inequality, yields
\begin{equation}\label{joint2:mixed-tame}
 \|\partial_X^af\,\partial_X^bg\|_{L_Y^tL_X^2}
 \le C\{[f]_{r,6}[g]_{s,0}+[f]_{r,0}[g]_{s,6}\}.
\end{equation}
For example the middle split $a=b=3$ is bounded by
\[
 C\{[f]_{r,6}[g]_{s,0}[f]_{r,0}[g]_{s,6}\}^{1/2}
 \le\tfrac C2\{[f]_{r,6}[g]_{s,0}+[f]_{r,0}[g]_{s,6}\}.
\]
For total order $1\le j<6$ use the same calculation with $j$ in
place of six. One may stop at $H_X^j$, as in the fifth-order
calculation of Lemma~\ref{tracking:error-pressure}, or use
$\|f\|_{H_X^j}\le\|f\|_{H_X^6}$.
The order-zero product follows directly from H\"older. In particular
the two distinct norms used here have the concrete tame bounds
\begin{align}\label{joint2:two-Y-norms}
 \|fg\|_{L_Y^1H_X^6}
 &\le C\{[f]_{2,6}[g]_{2,0}+[f]_{2,0}[g]_{2,6}\},\\
\label{c:two-Y-L2}
 \|fg\|_{L_Y^2H_X^6}
 &\le C\{[f]_{\infty,6}[g]_{2,0}
                        +[f]_{\infty,0}[g]_{2,6}\}.
\end{align}
The displayed mixed norms retain their actual vertical exponents.

For densities I and III apply \eqref{joint2:two-Y-norms}, respectively to
$(\nabla_\varepsilon E_\varepsilon Bu,z_v)$ and
$(\Gamma_{u,Y},z_v)$. Their actual low and high endpoints are
\[
 [\nabla_\varepsilon E_\varepsilon Bu]_{2,0}
       +[\Gamma_{u,Y}]_{2,0}\le C\|u\|_{H_X^4},\quad
 [\nabla_\varepsilon E_\varepsilon Bu]_{2,6}
       +[\Gamma_{u,Y}]_{2,6}\le C\varepsilon^{-1}\|u\|_{V_X^6},
\]
\[
 [z_v]_{2,0}\le C\|v\|_{H_X^1},\qquad
 [z_v]_{2,6}=\|v\|_{H_X^6}\le\|v\|_{V_X^6}.
\]
Thus \eqref{joint2:two-Y-norms} places these densities in $L_Y^1L_X^2$, which pairs with
$z_\Phi\in L_Y^\infty L_X^2$.
For density II the $L_Y^2$ bound
\eqref{c:two-Y-L2} applies to $(P_u,\partial_X z_v)$ since
\[
 [P_u]_{\infty,0}\le C\|u\|_{V_X^1},\quad
 [P_u]_{\infty,6}\le C\|u\|_{V_X^6},\quad
 [\partial_Xz_v]_{2,0}\le C\|v\|_{H_X^2},\quad
 [\partial_Xz_v]_{2,6}\le C\varepsilon^{-1}\|v\|_{V_X^6}.
\]
The $L_Y^2$ bound also controls the $L_Y^1$ norm on this unit strip.
For density VI \eqref{c:two-Y-L2} is used with $(\Gamma_u,z_v)$,
where
\[
 [\Gamma_u]_{\infty,0}\le C\|u\|_{H_X^2},\qquad
 [\Gamma_u]_{\infty,6}\le C\varepsilon^{-1}\|u\|_{V_X^6}.
\]
The product belongs to $L_Y^2L_X^2$, as required for its pairing
with $z_{\Phi,Y}$. 

For densities IV and V retain the geometric gradient as a third
factor. The same pointwise-$Y$ proof with $a+b+c=6$ gives
\begin{align}\label{joint2:three-Y-norm}
 \|Kfg\|_{L_Y^2H_X^6}\le C\{&
 [K]_{2,6}[f]_{\infty,0}[g]_{\infty,0}\notag\\
 &+[K]_{2,0}[f]_{\infty,6}[g]_{\infty,0}
  +[K]_{2,0}[f]_{\infty,0}[g]_{\infty,6}\}.
\end{align}
For a single allocation the three factors on the right before
Young have exponents $a/6,b/6,c/6$, respectively, summing to one.
H\"older in $Y$ leaves the $K$ factor in $L_Y^2$ and both velocity
factors in $L_Y^\infty$. For example $a=b=3,c=0$ costs the geometric
mean of the first and second endpoints in
\eqref{joint2:three-Y-norm}. In density IV take $(K,f,g)=((\partial_X R_\phi),P_u,z_v)$
and in density V take $((\partial_Y R_\phi),\Gamma_u,z_v)$. Here
\[
 [z_v]_{\infty,0}\le C\|v\|_{V_X^1},\qquad
 [z_v]_{\infty,6}\le C\|v\|_{V_X^6},
\]
and the corresponding $P,\Gamma$ endpoints have just been displayed.
By \eqref{s5:hessian-four}--\eqref{s5:hessian-six} the Hessian
difference through order four is bounded by $Cx$ in $L^\infty$, at
order five by $C\eps x$ in $L_Y^\infty L_X^2$ and at order six by
$C(\eps x+\eps^3Z)$ in $L^2(\cS)$. The known derivatives use the
$H^9$ bounds on the reference and the anchor. Since
$\partial_X=\eps^{-1}\delta_X$, the rational product rule gives
\[
 \begin{aligned}
 [\partial_X(R_\phi-R_\psi)]_{2,6}&\le C(x+\eps^2 Z),\\
 [\partial_Y(R_\phi-R_\psi)]_{2,6}&\le C(\eps x+\eps^3 Z).
 \end{aligned}
\]

Finally the rational coefficient depending on $(J,G)$ in front of each
displayed product is expanded by its finite horizontal chain rule.
Its low norm is $L_Y^\infty L_X^\infty$ and its high norm is
$L_Y^\infty H_X^6$. One further application of the same product
calculation leaves the preceding $Y$ exponent unchanged. When the
coefficient has highest order both velocity factors are low in the
$Y$ spaces displayed above. A coefficient difference is bounded by
$Cx$ and a known coefficient by a constant. By
Lemma~\ref{joint2:geometry}, the fifth horizontal derivative of a
Hessian belongs to $L_Y^\infty L_X^2$ and its
remaining velocity has at most one horizontal derivative. For almost
every $T$ this is controlled by $\|u\|_{V_X^2}\le\|u\|_{V_X^6}$.
For the flux in density V,
$\eps\|\partial_X\Gamma_u\|_\infty\le C\|u\|_{V_X^2}$ by
the flux formula, the extension of its top trace and horizontal
embedding. The factor $\eps$ comes from $\partial_YR_\phi$.
Only the sixth horizontal derivative of the geometric Hessian requires
$Z$. In that case both velocity factors are undifferentiated.

It remains to distinguish the two ways in which a derivative can
fall on a reference velocity. If there is also a velocity error,
even a low-order factor of $W$ can be estimated by $\|W\|_{V_X^6}$.
For example, $\|z_W\|_\infty\|\partial_X^6\partial_X z_A\|_2
\le C\eps^{-1}Q\|W\|_{V_X^6}$. When both velocities are known,
a low-order coefficient difference supplies $x$. In particular,
\[
 \begin{aligned}
 \|\delta(R_\phi^{\mathsf T}R_\phi)P_A \partial_X^6\partial_X z_A\|_{L_Y^1L_X^2}
 &\le Cx\|P_A\|_\infty\eps^{-1}\|\delta_X\partial_X^6 z_A\|_2
 \le C\eps^{-1}Q^2x,\\
 \|\partial_X^6\nabla_\eps E_\eps BA\|_2
 +\|\partial_X^6\Gamma_{A,Y}\|_2+\|\partial_X^6\Gamma_A\|_{L_Y^\infty L_X^2}
 &\le C\eps^{-1}\|A\|_{V_X^6}\le C\eps^{-1}Q.
 \end{aligned}
\]
These terms retain the loss of one unscaled derivative. If instead
the highest derivative falls on the geometric difference, both other
factors are low and the bound is $C(x+\eps^2 Z)\mathcal L^2$.
Thus, with the norm on the left taken over horizontal orders zero
through six, combining all six products gives
\begin{equation}\label{joint2:inertia-bound}
 \|\Delta\mathcal N\|_{H_X^6 V^*}
 \le C\left[\eps^{-1}\mathcal L\|W\|_{V_X^6}
             +(x+\eps^2 Z)\mathcal L^2+\eps^{-1}Q^2x\right].
\end{equation}
Estimate \eqref{joint2:inertia-bound} extends the functional by density
to $V$. Multiplying by $\alpha$ proves the lemma.
\end{proof}
\clearpage
\section{Compatible Approximation and Strong Time Traces}
\label{realization:appendix}

We first prove a density result at a fixed initial surface. The small
parameter in its proof is the width of a correction near the boundary.
The physical parameters and the graph are fixed before choosing this
width. We then prove the strong time trace results used in
Section~\ref{s6:section}.

\begin{proposition}[Compatibility at a prescribed periodic graph]
\label{realization:density}
Fix a horizontal period, a flat bottom, viscosity $\nu>0$ and surface
tension $\sigma>0$. Let $J\ge1$ and $m\ge2J+10$ be integers. Suppose
the initial periodic graph has class $C^{m+6}$ and strictly positive
thickness. Identify velocities with their Piola fluxes $v$ on the
height strip, with any fixed horizontal scaling $\eps>0$. Equip the
solenoidal bottom-zero space $H_X^6\cap V$ with the sum norm.

First fix the graph and the physical parameters. For each prescribed
tolerance in the sum norm we choose the layer widths after fixing the
amplitude balls. Keeping the graph fixed, every such velocity is the limit in this norm
of velocities with physical Cartesian representatives in $H^m$
satisfying the nonlinear compatibility conditions through time order
$J$. These consist of the equations for the time derivatives, including
kinematics and divergence, and the bottom and full stress conditions
differentiated through $J$ as in
\eqref{compat:recursion}--\eqref{compat:remainders}.
In particular, for every $\delta>0$ there is such a velocity with
\begin{equation}\label{compat:density-convergence}
 0<\|v\|_{H_X^6}+\|v\|_V<\delta .
\end{equation}
The statement holds for arbitrary finite slope and amplitude, also
with $\eps=1$. No uniform estimate for the $H^m$ norms is asserted.
\end{proposition}

The normal component of the stress prescribes the top pressure.
Enforcing zero bottom normal acceleration supplies its Neumann datum.
Thus at each time-derivative order greater than zero we have two independent scalar equations
left, one on each boundary. We shall prescribe two normal derivatives
of a stream function to solve them. This also changes the pressure
throughout the fluid. We estimate that change in tangential Sobolev
spaces before solving the equations simultaneously.

\subsection{Stream functions and the zero-order stress}

\begin{lemma}[Smooth approximation and tangential stress]
\label{compat:zeroth}
On the graph of Proposition~\ref{realization:density}, velocities
with physical stream function in $H^{m+1}$ satisfying zero tangential
stress, divergence and bottom no slip are dense in $H_X^6\cap V$.
\end{lemma}
\begin{proof}
The solenoidal flux has the stream function
\begin{equation}\label{compat:stream}
 z_v=(P,\eps Q)=(\psi_Y,-\eps\psi_X),\qquad
 \psi(X,Y)=\int_0^Y P(X,s)\dd s,\qquad \psi|_0=\psi_Y|_0=0.
\end{equation}
Truncate first in $X$. Approximate the finitely many remaining vertical
coefficients in $H^2(0,1)$, preserving both bottom values. On each
finite horizontal sum this gives convergence in $H_X^6\cap V$; a
diagonal choice gives a smooth approximating strip stream function.
Use the given height $h=h_0$ throughout. Put
$G=\eps Yh_X$ and
\[
 w=\mathsf R_hz_v=(h^{-1}\psi_Y,-\eps\psi_X+Gh^{-1}\psi_Y),\quad
 D_1=\eps\partial_X-Gh^{-1}\partial_Y,\quad D_2=h^{-1}\partial_Y.
\]
For $s_{ij}=D_iw^j+D_jw^i$, divergence gives $s_{22}=-s_{11}$.
The unnormalized tangential stress is
$\mathcal T_h\psi=(1-G^2)s_{12}-2Gs_{11}$ at $Y=1$.
If $\omega|_1=\omega_Y|_1=0$, their tangential derivatives vanish.
Substitution into the strain gives
\begin{equation}\label{compat:shear-coefficient}
 \mathcal T_h\omega=\frac{(1+G^2)^2}{h^2}\omega_{YY}\big|_1.
\end{equation}
Choose $\vartheta\in C_c^\infty([0,1))$, equal to one near zero, and set
\[
 g=-\frac{h^2}{(1+\eps^2h_X^2)^2}\mathcal T_h\psi,\qquad
 \omega_\rho=\tfrac12(1-Y)^2\vartheta((1-Y)/\rho)g(X).
\]
Its second normal derivative at the top is $g$, so
$\mathcal T_h(\psi+\omega_\rho)=0$. The top velocity and bottom
conditions are preserved. The substitution $1-Y=\rho r$ gives
\begin{equation}\label{compat:zeroth-cost}
 \|\operatorname{curl}_\eps\omega_\rho\|_{H_X^6}\le C_g\rho^{3/2},
 \qquad
 \|\operatorname{curl}_\eps\omega_\rho\|_V\le C_{\eps,h,g}\rho^{1/2}.
\end{equation}
The stress uses at most two derivatives of $h$, so our assumption
gives $g\in C^{m+4}$. Changing back to physical coordinates and
multiplying by the constant velocity normalization gives a physical
stream function in $H^{m+1}$. The coefficient in
\eqref{compat:shear-coefficient} is positive for every slope.
Choose $\rho$ last in \eqref{compat:zeroth-cost}.
\end{proof}

\subsection{Normal derivatives in frequency-dependent layers}

Choose disjoint tubular neighborhoods of the two compact boundary
components. Arclength and inward distance give charts of class at
least $C^{m+5}$ on sufficiently narrow tubes. Orient arclength by
$\tau=(n^2,-n^1)$ for outward unit normal $n$ on each component.
Frequencies below refer to its own arclength period. All corrections
are supported in the innermost quarter of the corresponding tube.

\begin{lemma}[A boundary derivative extension]\label{compat:extension}
In an arclength--inward-normal chart $(s,r)$, let $R\ge2$ be an integer,
$0<\rho\le1$, and $\lambda_k=(1+|k|^2)^{1/2}$. Define
\begin{equation}\label{compat:jet-extension}
 E_{R,\rho}g(s,r)=\sum_k\widehat g(k)e^{iks}\frac{r^R}{R!}
                                      \vartheta(r\lambda_k/\rho).
\end{equation}
For $R$ in the trace range the $R$th inward normal trace equals
$g$. The other normal traces within the Sobolev range vanish.
In the applications $R=2j+1$ or $2j+2$, $1\le j\le J$, so
$R\le2J+2\le m$. For nonnegative integers $a,b$,
\begin{align}
 \|\partial_s^a\partial_r^bE_{R,\rho}g\|_{L^2}
 &\le C_{R,a,b}\rho^{R-b+1/2}\|g\|_{H^{a+b-R-1/2}},
                      \label{compat:extension-L2}\\
 \|\partial_s^a\partial_r^bE_{R,\rho}g\|_{L_r^\infty L_s^2}
 &\le C_{R,a,b}\rho^{R-b}\|g\|_{H^{a+b-R}}.
                      \label{compat:extension-Linfty}
\end{align}
If $b\le R$ and $\gamma>0$, then
\begin{equation}\label{compat:extension-sup}
 \|\partial_s^a\partial_r^bE_{R,\rho}g\|_\infty
 \le C_{R,a,b,\gamma}\rho^{R-b}\|g\|_{H^{a+b-R+1/2+\gamma}}.
\end{equation}
For fixed $\rho$, $E_{R,\rho}:H^{m-R+1/2}\to H^{m+1}$ is continuous.
Its velocity correction tends to zero in $H_X^6\cap V$ as
$\rho\downarrow0$ on the fixed bounded amplitude sets below.
\end{lemma}
\begin{proof}
For finite Fourier sums the cutoff is constant near the boundary,
giving the asserted traces mode by mode.
For each mode put $r=\rho\lambda_k^{-1}y$. The polynomial, the normal
derivatives and the integration measure contribute
$(\rho/\lambda_k)^R$, $(\lambda_k/\rho)^b$ and $\rho/\lambda_k$,
respectively. Parseval therefore gives
\[
 \|\partial_s^a\partial_r^bE_{R,\rho}g\|_2^2
 \le C\rho^{2R-2b+1}\sum_k
                \lambda_k^{2a+2b-2R-1}|\widehat g(k)|^2.
\]
This proves \eqref{compat:extension-L2}; taking the supremum before
normal integration proves \eqref{compat:extension-Linfty}.
For the pointwise estimate sum the mode bounds and use
$\sum_k\lambda_k^{-1-2\gamma}<\infty$. At total order $m+1$ the
amplitude exponent is $m-R+1/2$, which proves continuity. Approximation at fixed
width in $H^{m+1}$ now passes the identities to all normal traces
of order at most $m$.

The original strip derivative has the form
\begin{equation}\label{compat:horizontal-chart}
 \partial_X=A(s,r)\partial_s+rB(s,r)\partial_r.
\end{equation}
The factor $r$ follows because $\partial_X$ is tangent to both
boundaries. Every $r\partial_r$ preserves the power of $\rho$ in the
mode estimate. The finitely many chart coefficients are bounded for
the fixed graph. Indeed, in powers of \eqref{compat:horizontal-chart}
the coefficient of each $\partial_s^a\partial_r^b$ is divisible by
$r^b$, by the product rule. On a mode this supplies
$(\rho/\lambda_k)^b$. The velocity uses one stream-function
derivative, and its $V$ norm uses at most one further normal
derivative. Their smallest powers are $\rho^{R-1/2}$ and
$\rho^{R-3/2}$, respectively. Combining these bounds proves the
natural-norm convergence.
\end{proof}

\subsection{Pressure and compatibility conditions on the initial domain}

Use physical coordinates on the fixed initial domain
$\Omega_0$. In the compatibility calculation, $t$ denotes physical time
(the variable $\tau$ in \eqref{s2:scales}), and $u,p$ denote the physical
Cartesian fields. Write
$\widehat h(t,x)=h(\eps x,\alpha t)$ and
$\widehat h_j=\partial_t^j\widehat h|_{t=0}$; in particular
$\widehat h_0(x)=h_0(\eps x)$. Let
$u_j=\partial_t^ju|_{t=0}$ and $p_j=\partial_t^jp|_{t=0}$
be Eulerian derivatives. The fixed physical viscosity and surface
tension are $\nu=1$ and $\sigma=\Rr$ for \eqref{s1:NS}.
Here we allow arbitrary positive $\nu,\sigma$. Start with
$u_0=(\partial_y\Psi,-\partial_x\Psi)$ for the physical stream
function $\Psi$. The recursion is
\begin{align}\label{compat:recursion}
 u_{j+1}&=\nu\Delta u_j-\nabla p_j-N_j,
 &N_j&=\sum_{a=0}^j\binom ja u_a\cdot\nabla u_{j-a},\notag\\
 \Delta p_j&=F_j,
 &F_j&=-\sum_{a=0}^j\binom ja
               (\partial_i u_a^k)(\partial_k u_{j-a}^i).
\end{align}
First impose only the normal component of the new bottom velocity.
The divergence equation and the previously vanishing normal traces
determine the Neumann datum even when a tangential residual remains.
The bottom condition
\begin{equation}\label{compat:pressure-bottom}
 \partial_{n_b}p_j=n_b\cdot(\nu\Delta u_j-N_j)
\end{equation}
makes every newly computed velocity normal component zero there.
The top pressure value comes from normal traction.

These derivatives are computed algebraically without assuming a
solution on a time interval. For any field $L$ with Eulerian
derivatives $L_b$, write $H_+(t)=\sum_{a\ge1}\widehat h_a t^a/a!$.
Only coefficients through the indicated order are used. Taylor
expansion at $y=\widehat h_0(x)$ gives the moving trace
\begin{equation}\label{compat:moving-trace}
 \mathscr B_kL=k![t^k]\!
 \sum_{b+c\le k}\frac{t^b H_+(t)^c}{b!\,c!}
      (\partial_y^cL_b)|_{\Gamma_0}.
\end{equation}
For instance $\mathscr B_2L=L_2+2\widehat h_1\partial_yL_1+
\widehat h_2\partial_yL_0+\widehat h_1^2\partial_y^2L_0$ on the top.
Knowing $u_0,\ldots,u_k$ and the heights through $k$, kinematics gives
\begin{equation}\label{compat:height-jets}
 \widehat h_{k+1}=\mathscr B_k u^2-
   \sum_{a=0}^k\binom ka\widehat h_{a,x}\mathscr B_{k-a}u^1 .
\end{equation}
Set $S_j=\mathscr B_j(\mathbb Du)$, $N(q)=(-q,1)/\sqrt{1+q^2}$,
$f(q)=q/\sqrt{1+q^2}$ and $Q(t)=\widehat h_{0,x}+\partial_xH_+(t)$.
The remaining geometric derivatives are
\begin{equation}\label{compat:normal-jets}
 n_j=j![t^j]N(Q(t)),\qquad \tau_j=(n_j^2,-n_j^1),\qquad
 \kappa_j=j![t^j]\partial_x f(Q(t)).
\end{equation}
For $0\le j\le J$ write $d_j$ for the following Dirichlet value,
\begin{equation}\label{compat:pressure-top}
 p_j|_{\Gamma_0}=
 \nu\sum_{a+b+c=j}\frac{j!}{a!b!c!}n_a^{\mathsf T}S_b n_c
 -\sigma\kappa_j-(\mathscr B_jp-p_j)|_{\Gamma_0}.
\end{equation}
Its last term involves only earlier pressure derivatives. In particular,
\begin{align}\label{compat:pressure-top12}
 p_1={}&\nu(n^{\mathsf T}S_1n+2n_1^{\mathsf T}S_0n)
                  -\sigma\kappa_1-\widehat h_1\partial_yp_0,\notag\\
 p_2={}&\nu(n^{\mathsf T}S_2n+4n_1^{\mathsf T}S_1n
              +2n_2^{\mathsf T}S_0n+2n_1^{\mathsf T}S_0n_1)
                 -\sigma\kappa_2\notag\\
       &-2\widehat h_1\partial_yp_1-\widehat h_2\partial_yp_0-\widehat h_1^2\partial_y^2p_0 .
\end{align}
At the bottom, all previous velocities have zero normal component.
Consequently $(N_j)_n=0$ there, since in each product either the
transporting normal component vanishes or the tangential derivative
of the normal trace vanishes. Flatness and divergence give
$\Delta u_{j,n}=\partial_{nn}u_{j,n}
=-\partial_s\partial_nu_{j,\tau}$. Hence the Neumann datum is
\begin{equation}\label{s6:bottom-recursion}
 e_j=-\nu\partial_s\partial_nu_{j,\tau}.
\end{equation}
This argument allows a nonzero tangential residual on the bottom.
Solve the mixed problem for $p_j$ with these data. Its top value fixes
the constant. The momentum equation then gives a solenoidal $u_{j+1}$
with zero bottom normal component, by \eqref{compat:recursion}
and \eqref{compat:pressure-bottom}. The independent residuals are
\begin{equation}\label{compat:remainders}
 \mathcal C_{B,j}=u_j\cdot\tau_b|_{\Gamma_b},\qquad
 \mathcal C_{T,j}=\sum_{a+b+c=j}\frac{j!}{a!b!c!}\tau_a^{\mathsf T}S_b n_c,
 \quad 1\le j\le J.
\end{equation}
Lemma~\ref{compat:zeroth} supplies the condition at order zero.
The normal and tangential stress components recover the full vector
condition by the product rule in the moving orthonormal basis.

For fixed layer widths these operations are legitimate in the following
spaces, up to $u_{J+1},p_J$ and $\widehat h_{J+2}$, respectively,
\begin{equation}\label{s6:ordinary-jets}
 u_k\in H^{m-2k},\qquad p_k\in H^{m-2k-1},\qquad
 \widehat h_a\in H^{m+3/2-2a}\quad(a\ge1).
\end{equation}
Indeed a term in \eqref{compat:moving-trace} has $2b+c\le2k$.
The velocity trace in the kinematic equation thus has at least
$m-2k-1/2$ derivatives, and every differentiated height multiplying it
has at least that regularity. In the pressure problem $F_k$ is in
$H^{m-2k-1}$, $d_k$ in $H^{m-2k-3/2}$ and $e_k$ in
$H^{m-2k-5/2}$. The strain uses one velocity derivative, the bottom
datum uses two, and for $k>0$ the curvature uses at most two
derivatives of $\widehat h_k$. Terms involving $p_b$, $b<k$, have
$2b+c\le2k-1$. The mixed elliptic estimate and momentum give the
next pressure and velocity. This proves \eqref{s6:ordinary-jets}
by induction. Only $p_0,\ldots,p_{J-1}$ are needed to find the zeros
of \eqref{compat:remainders}. We then also compute $p_J,u_{J+1}$
and use \eqref{compat:height-jets} once more.

To compare these physical derivatives with the slow-time jets in
\eqref{local:jet-definition}, define, for a Cartesian field $F$,
\[
 \mathscr T_jF(X,Y)=
 \left.\frac{\dd^j}{\dd t^j}
   F\bigl(t,X/\eps,Y\widehat h(t,X/\eps)\bigr)\right|_{t=0}.
\]
The chain rule gives the exact conversion
\begin{equation}\label{compat:slow-jets}
 \begin{aligned}
 \left.\partial_T^jw\right|_0
    &=\frac\eps{\alpha^{j+1}}\mathscr T_j u,\qquad
 p_j^0=\frac\eps{\alpha^{j+1}}\mathscr T_j p,\\
 h_j^0(X)&=\alpha^{-j}\widehat h_j(X/\eps).
 \end{aligned}
\end{equation}
Here $w$ and $p_j^0$ use the height chart of
\eqref{local:jet-definition}. At $Y=1$ the moving-coordinate
terms are exactly \eqref{compat:moving-trace}; at an interior
$Y$, each $\widehat h_k$ there is replaced by $Y\widehat h_k$.
The finite Piola product \eqref{s6:piola-time-products} then gives
$\mathcal U_j^0$. Thus the vanishing physical residuals give the
slow-time compatibility conditions, with all powers of $\alpha$
and the velocity and pressure normalization included. Since the
parameters are fixed in this construction, these changes preserve
the stated finite Sobolev spaces and convergence of the natural norms.

\subsection{Tangential pressure estimates}

In the pressure calculations below, the normal coordinate $n$ is
oriented outward. Thus $\partial_n=-\partial_r$ on a boundary,
where $r$ is the inward distance in \eqref{compat:jet-extension}.
At the bottom the unit tangent is chosen to match this outward
normal, just as $\tau=(n^2,-n^1)$ at the top.

\begin{lemma}[Mixed pressure estimates with tangential derivatives]
\label{compat:pressure-estimate}
On the fixed smooth domain let $\Delta P=F$,
$P|_{\Gamma_0}=d$ and $\partial_{n_b}P|_{\Gamma_b}=e$.
For $0\le q\le m-3$ integral, sum the norms on the left
over smaller boundary tubes and include the $H^{q+2}$ norm on a
compact interior region covering their complement. Then
\begin{align}\label{compat:tangential-estimate}
 \sum_{a=0}^q\|\partial_s^aP\|_{H^2}
 &\le C_q\{\|F\|_{H_s^qL_n^2}
              +\|d\|_{H^{q+3/2}}+\|e\|_{H^{q+1/2}}\},\notag\\
 \|P_n|_{\Gamma_0}\|_{H^{q+1/2}}
       +\|P|_{\Gamma_b}\|_{H^{q+3/2}}
 &\le C_q\{\|F\|_{H_s^qL_n^2}
              +\|d\|_{H^{q+3/2}}+\|e\|_{H^{q+1/2}}\}.
\end{align}
Here the source norm on the right sums $H_s^qL_n^2$ over the
two larger tubes and $H^q$ away from their inner halves, with overlap
on a fixed annulus disjoint from all layers. The cutoff changes only in
that annulus. Thus the interior bound involves no high isotropic norm
on the shrinking layers.
The constants depend on the fixed smooth geometry and physical parameters.
\end{lemma}
\begin{proof}
In a boundary chart,
\begin{equation}\label{compat:laplacian}
 \Delta P=P_{nn}+bP_n+aP_{ss}+cP_s,\qquad a>0.
\end{equation}
The mixed $H^2$ estimate applies since the Dirichlet and Neumann
boundaries are disjoint. This first controls the global $H^2$ norm.
Interior regularity controls $H^{q+2}$ on compact subsets away from
the layers by this bound and the $H^q$ source on a slightly larger
interior set. Choose cutoffs depending on distance, transitioning
in the overlap. All terms with cutoff derivatives are thus controlled
by the interior estimate. In a full periodic tube there are no lateral
cutoffs. After $k$ tangential derivatives the additional
terms are the complete sum
\[
 \sum_{\ell=1}^k\binom k\ell
 \{(\partial_s^\ell b)\partial_s^{k-\ell}P_n
  +(\partial_s^\ell a)\partial_s^{k-\ell}P_{ss}
  +(\partial_s^\ell c)\partial_s^{k-\ell}P_s\}.
\]
Each has fewer than $k$ tangential derivatives of a field with at most
two further derivatives. Its $L^2$ bound is supplied by previous $H^2$
steps. At the bottom the coordinate derivatives commute with the Neumann
trace. Induction from $k=0$ to $q$ proves the first inequality;
the $H^2$ trace theorem proves the second. Tangential interpolation gives
the intermediate fractional orders.
\end{proof}

For the integers $m,J$ in Proposition~\ref{realization:density}
the residual and amplitude spaces coincide,
\begin{equation}\label{compat:graded-spaces}
 Y_j=H^{m-2j-1/2}(\Gamma_b)\times H^{m-2j-3/2}(\Gamma_0),
 \qquad 1\le j\le J.
\end{equation}
Let $\Psi_*$ be a physical stream function furnished by
Lemma~\ref{compat:zeroth}. In the two disjoint tubes add
\[
 \Psi(g)=\Psi_*+\sum_{j=1}^J
  \big(E_{2j+1,\rho_j}g_{B,j}+E_{2j+2,\rho_j}g_{T,j}\big),
 \qquad g_j=(g_{B,j},g_{T,j})\in Y_j,
\]
extending each correction by zero outside its tube. These additions
preserve the zeroth conditions. Denote by $\mathcal C_i(g)$ the
pair in \eqref{compat:remainders} calculated for this velocity.

\begin{lemma}[Pressure changes under a boundary correction]
\label{compat:pressure-change}
Fix $i$ and the widths of layers $k<i$. On bounded amplitude balls,
for all sufficiently small widths of the remaining layers and
$i\le j\le J$, let $g^{(j,0)}$ be $g$ with only $g_j$ set to zero.
Then
\begin{equation}\label{compat:diagonal-remainder}
 \begin{aligned}
 \mathcal C_i(g)-\mathcal C_i(g^{(j,0)})
   &=\mathbf1_{i=j}\mathsf D_jg_j+\mathcal R_{ij}(g),\qquad
 \mathsf D_j=\diag(-\nu^j,\nu^j),\\
 \|D_{g_j}\mathcal R_{ij}\|_{\mathcal L(Y_j,Y_i)}
   &\le C_{i,<i}\rho_j .
 \end{aligned}
\end{equation}
In operator norms for unit directions in the indicated spaces,
\begin{equation}\label{compat:lower-triangle}
 \|D_{g_k}\mathcal C_i\|\le C_{i,<i}\quad(k<i),\qquad
 \|D_{g_k}D_{g_j}\mathcal C_i\|\le C_{i,<i}\rho_j
 \quad(k<j,\ j\ge i).
\end{equation}
Constants may depend on the earlier widths and amplitudes, the
fixed geometry and parameters, $m,J$ and $\Psi_*$. They are uniform
in the current and later widths once the smallness condition
\eqref{compat:mixed-small} below is imposed.
\end{lemma}
\begin{proof}
One must distinguish the total derivative order, which determines
the tangential regularity, from the number of normal derivatives,
which determines whether a local trace changes. We first verify the
Sobolev estimates and then determine the local traces exactly.

\emph{1. Tangential regularity in the fluid and on the boundaries.}
For $0\le\ell<i$ put
\begin{equation}\label{compat:pressure-norms}
 q_\ell=m-2\ell-3,\qquad
 \mathfrak P_\ell(P)=\sum_{a=0}^{q_\ell}\|\partial_s^aP\|_{H^2}
 +\|P_n|_{\Gamma_0}\|_{H^{q_\ell+1/2}}
 +\|P|_{\Gamma_b}\|_{H^{q_\ell+3/2}},
\end{equation}
with the interior convention of \eqref{compat:tangential-estimate}.
In each boundary tube use the norm
\[
 \mathcal A_i(\Psi)=\sum_{b=0}^{2i}
     \|\partial_r^b\Psi\|_{L_r^\infty H_s^{m-1-b}} .
\]
For each component of a layer $j\ge i$, $R-b\ge1$. By
\eqref{compat:extension-Linfty},
\begin{equation}\label{compat:mixed-small}
 \begin{aligned}
 \|\partial_r^b E_{R,\rho_j}g\|_{L_r^\infty H_s^{m-1-b}}
 &\le C\rho_j^{R-b}\|g\|_{H^{m-1-R}}
 \le C\rho_j\|g\|_{H^{m+1/2-R}},\\
 \sum_{j\ge i}\sum_{B,T}\mathcal A_i(E_{R,\rho_j}g)&\le1
 \quad\text{for sufficiently small widths}.
 \end{aligned}
\end{equation}
On a fixed tube $L_r^\infty$ also bounds $L_r^2$. For example,
for $q\ge1$ the one-dimensional product estimate gives
\begin{equation}\label{compat:product}
 \|fg\|_{L_r^2H_s^q}
 \le C_q\{\|f\|_{L_r^2H_s^q}\|g\|_{L_r^\infty H_s^1}
            +\|g\|_{L_r^2H_s^q}\|f\|_{L_r^\infty H_s^1}\}.
\end{equation}

The following table assigns an order $c$ to each factor after $k$
additional spatial derivatives. For products take the maximum of
the orders of the separate factors. For example, $u_0$ contains
one derivative of $\Psi$, so $\partial^k u_0$ has order $1+k$.
\begin{equation}\label{s6:jet-table}
\begin{array}{c|cccccc}
 &\partial^k\Psi&\partial^k u_\ell&\partial^k p_\ell&
 \partial^k N_\ell&\partial^k F_\ell&\partial_s^k\widehat h_a,\ a\ge1\\ \hline
 c& k&2\ell+1+k&2\ell+2+k&2\ell+2+k&2\ell+2+k&2a-1+k
\end{array}
\end{equation}
In the tubes we claim $L_r^\infty H_s^{m-1-c}$ for fluid factors with
$c\le2i$. On the boundary we claim $H^{m+1/2-c}$ for $c\le2i+2$,
using prescribed stream function traces separately. These indices
exceed $1/2$, so taking a maximum is justified by the algebra estimate
at the smallest exponent. Smooth fixed coefficients act boundedly.
For $\Psi$ these claims use $\mathcal A_i$ in the fluid and the
traces of $H^{m+1}$ on the boundary. Uniformity for the local traces
that actually occur will be verified in Step 2.

Suppose $u_\ell$ is available and the pressure estimates hold at lower
indices. In $N_\ell,F_\ell$ each factor uses at most one additional
derivative and a time index at most $\ell$. Thus $F_\ell$ has the
required $L_r^2H_s^{q_\ell}$ bound. On the moving boundary,
$2b+c'\le2k$ for the term $\partial_y^{c'}L_b$ in
\eqref{compat:moving-trace}, with strict inequality if $b<k$.
In \eqref{compat:height-jets} each $\widehat h_{a,x}$ for $a>0$
has order $2a$. This proves order $2k+1$ for $\widehat h_{k+1}$,
$2k$ for $n_k,\tau_k$ and $2k+1$ for $\kappa_k$. In
\eqref{compat:pressure-top} the strain has order at most
$2\ell+2$, the moving pressure terms at most $2\ell+1$. By
\eqref{s6:bottom-recursion} the bottom datum has order at most
$2\ell+3$. Thus
\[
 d_\ell\in H^{m-2\ell-3/2}=H^{q_\ell+3/2},\qquad
 e_\ell\in H^{m-2\ell-5/2}=H^{q_\ell+1/2}.
\]

Lemma~\ref{compat:pressure-estimate} now bounds
$\mathfrak P_\ell(p_\ell)$. Away from the layers the $H^{q_\ell}$
source bound follows from the fixed local stream function and earlier
interior estimates. Indeed the momentum recursion gives $u_\ell$
there in $H^{m-2\ell}$ since $p_{\ell-1}$ is in
$H^{q_{\ell-1}+2}=H^{m-2\ell+1}$. For this finite induction take
successively smaller compact interior regions, all containing the
annulus where the final tube cutoff varies. This uses no uniform
isotropic high norm across a layer.

In the tube $p_\ell,\partial_np_\ell$ belong respectively to
$H_n^1H_s^{q_\ell+1},H_n^1H_s^{q_\ell}$ and hence satisfy the
asserted supremum estimates. Their traces on either component
belong to $H^{q_\ell+3/2},H^{q_\ell+1/2}$. For $k\ge2$ use
\begin{equation}\label{compat:normal-reduction}
 \partial_n^kp_\ell=\partial_n^{k-2}F_\ell
 -\partial_n^{k-2}(b\partial_np_\ell+a\partial_{ss}p_\ell+
                                    c\partial_sp_\ell).
\end{equation}
Here $a,b,c$ are the coefficients of \eqref{compat:laplacian}.
The source has order at most $2\ell+k$, two below that assigned
to $\partial_n^kp_\ell$. All remaining pressure factors have no
larger order and strictly fewer normal derivatives. The same
argument works after any additional tangential derivatives within
the stated ranges. It gives the interior bounds up to
$k=2i-2\ell-2$ and the corresponding boundary bounds up to
$k=2i-2\ell$. This includes products of two pressure Hessians
arising in $\nabla u_1\nabla u_1$. Finally $\nu\Delta u_\ell$ and
$\nabla p_\ell$ have order $2\ell+3$, and $N_\ell$ has one less.
This proves the next velocity estimate and closes the induction.

More explicitly, the largest allowed total numbers of derivatives
on $p_\ell$ in the top and bottom residuals are $2(i-\ell)$ and
$2(i-\ell)-1$. After \eqref{compat:normal-reduction} the top
may use $2(i-\ell)-1$ tangential derivatives of $\partial_np_\ell$,
or one more of $p_\ell$. The corresponding regularity is
\[
 q_\ell+\tfrac12-[2(i-\ell)-1]
   =q_\ell+\tfrac32-2(i-\ell)=m-2i-\tfrac32 .
\]
The bottom retains one more derivative. In particular the terms
$\partial_s\partial_np_{i-1}$ at the top and $\partial_sp_{i-1}$
at the bottom lie exactly in the two spaces of $Y_i$.

\emph{2. Normal derivatives of the local stream function.}
Use the convention $u_{0,\tau}=\Psi_n$,
$u_{0,n}=-a_0(s,n)\Psi_s$, with $a_0(s,0)=1$. In Cartesian
components iteration gives
\begin{equation}\label{compat:u23}
 u_k=\nu^k\Delta^ku_0-
 \sum_{b=0}^{k-1}\nu^{k-1-b}\Delta^{k-1-b}(\nabla p_b+N_b).
\end{equation}
The nonlinear summands have order at most $2k$. For $b<k-1$
replace the pressure term by $\nabla\Delta^{k-2-b}F_b$, of order
at most $2k-1$. The remaining $\nabla p_{k-1}$ uses the two
pressure traces already estimated. When extra normal derivatives
fall on them, \eqref{compat:normal-reduction} introduces local
source factors two orders lower. In counting local normal derivatives
we keep the pressure value and first normal derivative as separate,
nonlocal variables.

At the top the only term of order $2\ell+2$ in the normal strain
that could use that many normal derivatives is
$2\partial_nu_{\ell,n}$. Divergence changes this to
\[
 -2\partial_su_{\ell,\tau}-2(\operatorname{div}n)u_{\ell,n}.
\]
Its local normal order is at most $2\ell+1$. Differentiating the
frame gives lower order terms. All moving strain terms with earlier
indices have the strict saving proved in Step 1. At the bottom
\eqref{s6:bottom-recursion} contains an explicit tangential
derivative. Thus the largest local normal orders of $\Psi$ in
$F_{i-1},d_{i-1},e_{i-1}$ are bounded respectively by
$2i,2i-1,2i$. The same bounds at earlier indices show inductively
that no earlier pressure problem uses a higher local normal trace.

The Laplacian has unit coefficient on $\partial_n^2$. Consequently
\begin{equation}\label{compat:principal-derivatives}
 \begin{aligned}
 \mathcal C_{B,i}&=\nu^i\partial_n^{2i+1}\Psi|_{\Gamma_b}
                   +\text{terms of local normal order at most }2i,\\
 \mathcal C_{T,i}&=\nu^i\partial_n^{2i+2}\Psi|_{\Gamma_0}
                   +\text{terms of local normal order at most }2i+1 .
 \end{aligned}
\end{equation}
Indeed only $\partial_nu_{i,\tau}$ in the shear can give the second
displayed leading term. The other derivative is tangential, and
differentiating the moving trace at lower indices again saves one
order. Since $\partial_n=-\partial_r$, the leading response to
the $i$th pair is $\mathsf D_i$. The remaining local traces, including
their tangential derivatives, are identical for all choices of layers
$j\ge i$. This observation gives the uniform boundary bounds required
in Step 1 after separating the displayed diagonal term.

\emph{3. Derivatives with respect to amplitudes.}
The remaining pressure dependence is essential even for $i=1$.
For example, on adding a velocity $v$ from a positive-order layer,
the first pressure change solves
\begin{equation}\label{compat:first-pressure-difference}
 \begin{cases}
 \Delta P=-\partial_a u_0^b\partial_b v^a
 -\partial_a v^b\partial_b u_0^a-\partial_a v^b\partial_b v^a,&\Omega_0,\\
 P=0,&\Gamma_0,\\
 \partial_{n_b}P=0,&\Gamma_b .
 \end{cases}
\end{equation}
The boundary data vanish by Step 2. For a first-order example hold
the graph and all other amplitudes fixed, changing $g_1$ from zero
to $(g_{B,1},g_{T,1})$. With $P$ the finite difference in
\eqref{compat:first-pressure-difference}, including the quadratic
term in $v$, the residuals of \eqref{compat:remainders} change by
\[
 \begin{aligned}
 \Delta\mathcal C_{B,1}&=-\nu g_{B,1}-\partial_sP|_{\Gamma_b},\\
 \Delta\mathcal C_{T,1}&=\nu g_{T,1}-2\partial_s(\partial_nP)|_{\Gamma_0}.
 \end{aligned}
\]
Indeed $\partial_n=-\partial_r$ gives opposite signs at orders three
and four in \eqref{compat:principal-derivatives}. At the top the
stream correction has zero traces through order three. The lower
geometric terms are unchanged, and $P|_{\Gamma_0}=0$ implies
$(\partial_s n)\cdot\nabla P=0$, since $\partial_s n$ is tangential.
Thus $\tau^{\mathsf T}\nabla^2P\,n=\partial_s(\partial_nP)$.
There is no extra viscosity in the shear residual. With $q_0=m-3$,
\eqref{compat:tangential-estimate} places these pressure remainders
in $H^{m-5/2}(\Gamma_b)$ and $H^{m-7/2}(\Gamma_0)$, precisely the two
components of $Y_1$. At subsequent time orders the boundary data
also contain changes of earlier pressure traces.

All operations at fixed graph are finite multilinear products,
fixed derivatives and linear mixed solution operators. The Taylor
coefficients in \eqref{compat:normal-jets} are evaluated at the
fixed slope. Thus the maps are continuously differentiable, also
twice, in the stated spaces. After subtracting the diagonal response,
every differentiated term in a direction $\dot g_j$, $j\ge i$,
either contains a fluid factor estimated by
\eqref{compat:mixed-small}, or contains an earlier differentiated
pressure. The local boundary factors have zero derivative in that
direction. More explicitly, let $\delta=D_{g_j}[\dot g_j]$, $\ell<i\le j$.
For the first pressure this differentiation retains the two cross terms
of \eqref{compat:first-pressure-difference} with the current velocity
and the direction. The term quadratic in the increment drops out.
With the tube and interior convention of \eqref{compat:tangential-estimate},
\[
 \begin{aligned}
 &\|\delta F_\ell\|_{H_s^{q_\ell}L_n^2}
 +\|\delta d_\ell\|_{H^{q_\ell+3/2}}
 +\|\delta e_\ell\|_{H^{q_\ell+1/2}}\\
 &\qquad\le C_{i,<i}\left(\rho_j\|\dot g_j\|_{Y_j}
              +\sum_{b<\ell}\mathfrak P_b(\delta p_b)\right).
 \end{aligned}
\]
In fact \eqref{compat:mixed-small}--\eqref{compat:principal-derivatives}
place at most $2i$ normal derivatives on the differentiated layer in
a fluid term. Since $R\ge2j+1$, the power $\rho_j^{R-2i}$ contributes
at least one factor $\rho_j$. Once the diagonal term is separated the
required lower local traces of the correction vanish, while the earlier
pressure traces need not. Starting with $\delta d_0=\delta e_0=0$,
successive applications of \eqref{compat:tangential-estimate} now yield
\begin{equation}\label{compat:pressure-small}
 \mathfrak P_\ell(D_{g_j}p_\ell[\dot g_j])
 \le C_{i,<i}\rho_j\|\dot g_j\|_{Y_j},\qquad 0\le\ell<i.
\end{equation}
A further derivative in $g_k$, $k<j$, still contains the same
small direction in each multilinear term. The $k$th direction is
bounded by its fixed-width estimate for $k<i$ and by
\eqref{compat:mixed-small} otherwise. Earlier directions alone
give finite bounds independent of the later widths. This proves
\eqref{compat:lower-triangle} and the derivative estimate in
\eqref{compat:diagonal-remainder}. Integrating along the segment
from $g^{(j,0)}$ to $g$ gives the asserted increment.
\end{proof}

\subsection{Solving the compatibility conditions at every prescribed order}

\begin{proof}[Proof of Proposition~\ref{realization:density}]
Choose the approximation in Lemma~\ref{compat:zeroth} so that
its error is less than half the prescribed tolerance. At each subsequent step choose the
new amplitude ball first, then its width. Require that the correction
on the entire ball have norm less than $1/(2J)$ times the tolerance.
Lemma~\ref{compat:extension} permits this together with
\eqref{compat:mixed-small} for every preceding index, by assigning
each layer at most $1/J$ of each bound.

Suppose the first $i-1$ equations have a joint zero $G_*$
in the interiors of the chosen balls, with invertible derivative.
Write $G=(g_1,\ldots,g_{i-1})$, $g=g_i$, and set all subsequent
amplitudes to zero. Denote the preceding equations by $F(G,g)$ and
let $A=D_GF(G_*,0)$. All older widths are fixed. At $g=0$ the
new layer vanishes, so $\mathcal C_i(G_*,0)$ is independent of $\rho_i$.
Choose
\[
 L>2\|\mathsf D_i^{-1}\mathcal C_i(G_*,0)\|_{Y_i}+1 .
\]
Choose a closed ball of radius $r>0$ about $G_*$ inside the old
balls so that $\|I-A^{-1}D_GF(G,0)\|\le1/4$ throughout it. For
$\|g\|_{Y_i}\le L$ the mixed derivative estimate
\eqref{compat:lower-triangle} gives
\[
 \|D_GF(G,g)-D_GF(G,0)\|+\|F(G_*,g)\|\le C_{<i}L\rho_i .
\]
The estimate for a derivative in an old amplitude later than the
equation being differentiated is included in the case $k<j$ of
that formula. Decrease $\rho_i$ to secure, uniformly on these balls,
\[
 \|I-A^{-1}D_GF(G,g)\|\le\tfrac12,\qquad
 \|A^{-1}F(G_*,g)\|\le r/4.
\]
Now $G\mapsto G-A^{-1}F(G,g)$ maps the old ball into its concentric
ball of radius $3r/4$ and contracts distances by at least a factor
of two. Its fixed point $G(g)$ satisfies every old equation exactly
and $G(0)=G_*$. The implicit derivative, valid on the whole new
ball by uniqueness and the uniform inverse bound, satisfies
\[
 G'(g)=-(D_GF)^{-1}D_gF,\qquad
 \|G'(g)\|\le 2\|A^{-1}\|\|D_gF\|\le C_{<i}\rho_i .
\]
For $H(g)=\mathcal C_i(G(g),g)$, evaluating all derivatives on the
right at $(G(g),g)$, we therefore have
\begin{equation}\label{compat:second-contraction}
 DH=D_g\mathcal C_i-D_G\mathcal C_i(D_GF)^{-1}D_gF
     =\mathsf D_i+O_{i,<i}(\rho_i).
\end{equation}
Both $D_g\mathcal C_i-\mathsf D_i$ and $D_G\mathcal C_i\,G'(g)$
are bounded by $C_{i,<i}\rho_i$. The possibly large norm of
$D_G\mathcal C_i$ is already bounded
independently of $\rho_i$. Take $\rho_i$ small enough that
$\|I-\mathsf D_i^{-1}DH\|\le1/4$. Then
$g\mapsto g-\mathsf D_i^{-1}H(g)$ contracts and maps the new ball
into the ball of radius $L/2+L/4$. At its zero of $H$ the joint
derivative is invertible since $D_GF$ and its Schur complement
$DH$ are invertible. For $i=1$ simply omit the old equations and
use the last contraction. This completes induction without ever
changing a previously fixed width.

The final velocity belongs to $H^m$ by the fixed-width extension
estimate. The preceding recursion supplies all remaining boundary
conditions and \eqref{s6:ordinary-jets}. All old amplitudes remain
within their original balls, so the full approximation is within
the prescribed tolerance. Finally take a nonzero velocity generated
by a smooth stream function supported strictly inside the fluid,
rescale it to natural norm $\delta/2$ and approximate within
$\delta/4$. This proves \eqref{compat:density-convergence}.
\end{proof}

\subsection{Strong time representatives for a varying mass}

\begin{lemma}[Mass energy and time continuity]\label{realization:mass-trace}
Let $V\subset H\subset V^*$ be a dense real Hilbert triple on a finite
interval $I=[a,b]$. Suppose $M(t)$ is symmetric on $H$ and
\[
 M\in W^{1,\infty}(I;\mathcal L(H)),\qquad
 c\|z\|_H^2\le(M(t)z,z)_H\le C\|z\|_H^2,\quad c>0.
\]
If $z\in L^2(I;V)$ and
\begin{equation}\label{realization:mass-source}
 (Mz)'=F_2+F_1,\qquad F_2\in L^2(I;V^*),\quad F_1\in L^1(I;H),
\end{equation}
in distributions, then $z$ has a unique representative in $C(I;H)$ and
\begin{equation}\label{realization:mass-identity}
 \begin{aligned}
 &\tfrac12(M(t)z(t),z(t))_H-\tfrac12(M(s)z(s),z(s))_H\\
 &\qquad
 =\int_s^t\{\langle F_2,z\rangle+(F_1,z)_H
                    -\tfrac12(M'z,z)_H\}\dd r .
 \end{aligned}
\end{equation}
In particular, if $z\in L^\infty H\cap L^2V$ and $(Mz)'\in L^2V^*$,
then $z\in C([a,b];H)$ and
\begin{equation}\label{s6:mass-differential}
 ((Mz,z)_H)'=2\langle (Mz)',z\rangle-(M'z,z)_H
 \quad\text{a.e.}
\end{equation}
There is no invariance requirement on $V$ under $M$ or its inverse.
An initial weak $H$ trace or a conservative trace
$(Mz)(a)=M(a)z_a$ identifies $z(a)=z_a$.
\end{lemma}
\begin{proof}
Set $y=Mz$. The equation gives $y\in W^{1,1}(I;V^*)$.
We give the difference quotient proof first when $z\in L^\infty H$.
The continuous $V^*$ representative of $y$ is weakly continuous
in $H$ by the uniform $H$ bound and density of $V$. Since $M^{-1}$
is continuous in $\mathcal L(H)$, $z=M^{-1}y$ is weakly continuous
as well. For $e=(Mz,z)_H$ symmetry gives
\[
 \begin{aligned}
 e(t+s)-e(t)
 &=\langle y(t+s)-y(t),z(t+s)+z(t)\rangle\\
 &\quad-((M(t+s)-M(t))z(t+s),z(t))_H
 \end{aligned}
\]
at almost every pair of times. Divide by $s$ and test on the
interior. Translation continuity in $L^2V$ handles the $F_2$ term.
For the $F_1$ term one can move the translation of $z$ onto the
averaged $F_1$ and the smooth scalar test, using convergence in
$L^1H$ against bounded $z$. The difference quotients of $M$ are
uniformly bounded and converge a.e. in operator norm. Thus $e$
has an absolutely continuous representative with derivative
$2\langle F_2,z\rangle+2(F_1,z)_H-(M'z,z)_H$.

To identify its values even at the endpoints, fix $t\in[a,b]$
and take an adjacent one-sided interval $J$ of length $\ell$
shrinking to $t$. We have
\begin{equation}\label{s6:trace-average}
 \begin{aligned}
 \left|\ell^{-1}\!\int_J\langle y(s)-y(t),z(s)\rangle\,\dd s\right|
 &\le\|F_2\|_{L^2(J;V^*)}\|z\|_{L^2(J;V)}\\
 &\quad+\|F_1\|_{L^1(J;H)}\|z\|_{L^\infty H}\longrightarrow0 .
 \end{aligned}
\end{equation}
Indeed each $F_2$ integral from $t$ to $s$ is bounded by
$\ell^{1/2}\|F_2\|_{L^2(J;V^*)}$. The mean of $(y(t),z(s))_H$
tends to $(y(t),z(t))_H$ by weak continuity. Hence the energy of
the weak trace agrees everywhere with the continuous representative.
For $s\to t$, expand $(M(t)(z(s)-z(t)),z(s)-z(t))_H$ and use weak
continuity, continuity of $M$ and this equality of energies. The
result tends to zero, so coercivity gives strong continuity.

We include the extension to the hypotheses without an a priori
$L^\infty H$ bound. Reflect $y=Mz$, $M$ and $z$ evenly beyond each
endpoint, and $F_1,F_2$ oddly. The continuous $V^*$ representative
of $y\in W^{1,1}(I;V^*)$ excludes endpoint jumps, so the extended
distributional equation has no boundary mass.
For the Steklov averages put
\[
 z_h=h^{-1}\int_t^{t+h}z(r)\dd r,\qquad
 y_h=h^{-1}\int_t^{t+h}y(r)\dd r,\qquad q_h=Mz_h-y_h .
\]
Then $z_h\in H^1(I;V)$ and
\begin{equation}\label{realization:mass-commutator}
 q_h'=M'z_h+\frac{M(t)-M(t+h)}h z(t+h).
\end{equation}
Translation continuity in $L^2H$, bounded difference quotients of $M$,
and their almost everywhere convergence give $q_h'\to0$ in $L^2H$.
Thus $(Mz_h)'=(F_2)_h+(F_1)_h+q_h'$.

Set $e=z_h-z_k$,
$G_2=(F_2)_h-(F_2)_k+q_h'-q_k'$ and
$G_1=(F_1)_h-(F_1)_k$. Since $e\in H^1(I;V)$, ordinary
differentiation gives
\[
 \frac{d}{dt}(Me,e)_H
       =2\langle G_2,e\rangle+2(G_1,e)_H-(M'e,e)_H .
\]
Choose a time where the energy is at most its time average, and
integrate toward any other time. Positivity and Young's inequality give
\begin{equation}\label{realization:mass-Cauchy}
 \|e\|_{CH}^2\le C_{I,M}
 \{\|e\|_{L^2H}^2+\|G_2\|_{L^2V^*}\|e\|_{L^2V}
                              +\|G_1\|_{L^1H}^2\}.
\end{equation}
The right side tends to zero. Hence $z_h$ converges in $CH$ to the
representative of $z$. The $F_2$ term in its energy identity passes
by $L^2V$ convergence; the $F_1$ term passes by $CH$ convergence.
This proves \eqref{realization:mass-identity}. The conservative
$V^*$ trace and positivity of $M(a)$ identify the initial value.
\end{proof}

\subsection{Velocity, surface and pressure on the closed time interval}
\begin{lemma}[Strong traces in the height chart]\label{s6:closed-traces}
Suppose the actual equations hold on a bounded open interval $I$
with uniformly positive thickness, bounded $K_6^{\rm low}$, $E_r^\circ\in
L^\infty(I)$ and $D_r^{\rm full}\in L^1(I)$. Assume the spatial
bounds \eqref{a6:energy-recovery} and \eqref{a6:full-recovery},
or directly the corresponding essential bounds and square integrals
in \eqref{s6:local-class}. Then all time-continuous components of
\eqref{s6:local-class} extend strongly to $\overline I$.
\end{lemma}
\begin{proof}
Write $I=(a,b)$ and use $C$ for strong continuity on $[a,b]$.
Only spatial estimates are used before proving this continuity.
In particular the argument also applies on a local interval with
the stated essential bounds.

\emph{1. The fixed solenoidal space.}
Let $M_h$ be the operator on $H$ representing
$M_h^\sharp$ of \eqref{s6:raw-forms} in height coordinates.
Its coefficients and their first time derivatives are bounded by
the lower geometry, including $\partial_T h\in L^\infty H^5$. Uniform
positivity gives the two-sided bounds of
Lemma~\ref{realization:mass-trace}. The highest time derivative
$\partial_T^q\mathcal U$ of the Piola flux lies in $L^\infty H\cap L^2V$.
For $I_*=(0,q)$, $q=4$, differentiate the weak equation in distributions
against a fixed smooth test. With the signed functionals of
\eqref{a6:time-parent} and $a_\Sigma=f_\eps'(\partial_Xh)$ we obtain
\[
 \begin{aligned}
 \alpha\langle\partial_T(M_h\partial_T^q\mathcal U),\Phi\rangle
 ={}&\alpha((\partial_TM_h)\partial_T^q\mathcal U,\Phi)_H
       -a_h^\sharp(\partial_T^q\mathcal U,\Phi)\\
   &-\int_\TT a_\Sigma\partial_X\partial_T^q h\,(B\Phi)_X
     -\alpha\mathcal N_h^\sharp(\mathcal U,\partial_T^q\mathcal U;\Phi)\\
   &+\mathfrak M_{I_*}(\Phi)+\mathfrak A_{I_*}(\Phi)
     +\mathfrak N_{I_*}(\Phi)+\mathfrak C_{I_*}(\Phi).
 \end{aligned}
\]
The commutator $\mathfrak M_{I_*}$ already contains
$-4\alpha M^{[(0,1)]}(\partial_T^4\mathcal U,\Phi)$.
Writing the derivative in conservative form adds the single positive
coefficient derivative displayed above. After integration by parts,
$\partial_X(a_\Sigma\partial_X\partial_T^q h)\in H^{-1/2}$ pairs with
$B\Phi\in H^{1/2}$. The estimates for arbitrary tests in
\eqref{a6:connection-parent}--\eqref{a6:connection-functional}
and the remaining spatial product estimates extend the equation to $V$.
Dividing by the fixed $\alpha$ yields
\begin{equation}\label{s6:top-mass-endpoint}
 \begin{aligned}
 &\partial_T(M_h\partial_T^q\mathcal U)=\mathcal F_q,
 \qquad E=E_r^\circ,\quad D=D_r^{\rm full},\\
 &
 \qquad
 \|\mathcal F_q\|_{V^*}
 \le C_{\eps,K}\{E^{1/2}+D^{1/2}+E^{1/4}D^{1/4}\}.
 \end{aligned}
\end{equation}
In particular $E^{1/4}D^{1/4}\in L^2(I)$ since $E$ is bounded and
$\int_a^b D^{1/2}\le(b-a)^{1/2}(\int_a^b D)^{1/2}$. Hence
$\mathcal F_q\in L^2 V^*$. So far we have used only spatial estimates
and the distributional equation.
Lemma~\ref{realization:mass-trace} gives $\partial_T^q\mathcal U\in CH$.
This supplies the strong trace needed for the highest time energy
test \eqref{a6:time-test-parent}.
All terms in the differentiated equation are interpreted with the
conservative mass derivative, without applying $M_h$ to a
$V^*$ derivative. For the lower spatial pairs one may first apply
a single fixed strip extension bounded at all the Sobolev indices
in question, use the whole-space Hilbert triple and restrict back.
For $1\le\ell<q$, we combine the $L^2H^{r-2\ell+1}$ bound for $\partial_T^\ell\mathcal U$ with the $L^2H^{r-2\ell-1}$ bound for $\partial_T^{\ell+1}\mathcal U$ to obtain $\partial_T^\ell\mathcal U\in CH^{r-2\ell}$. We treat the undifferentiated velocity in Cartesian form.  The exact reconstruction derivative is
\[
 \partial_T w=\underbrace{\mathsf R_h\partial_T z_{\mathcal U}}_{\mathrm I_w}
                  +\underbrace{(\partial_T\mathsf R_h)z_{\mathcal U}}_{\mathrm {II}_w}.
\]
The first term in $H^{r-1}$ is supplied by the dissipation estimate for $\partial_T\mathcal U$.  In the second term the highest coefficient costs $\partial_T h\in H^r$, supplied by the stronger $L^2H^{r+1/2}$ surface time norm; every other factor is a lower multiplier or an energy factor.  The two product estimates, before combining, are
\[
 \begin{aligned}
 \|\mathrm I_w\|_{H^{r-1}}
  &\le C_{\eps,K}\{\|\partial_T\mathcal U\|_{H^{r-1}}
                    +\|h-\bar h\|_{H^r}\|\partial_T\mathcal U\|_{H^2}\},\\
 \|\mathrm {II}_w\|_{H^{r-1}}
  &\le C_{\eps,K}\{\|\partial_T h\|_{H^r}\|\mathcal U\|_{H^2}
               +\|\partial_T h\|_{H^3}\|\mathcal U\|_{H^{r-1}}\\
  &\qquad\quad+\|h-\bar h\|_{H^r}\|\partial_T h\|_{H^3}\|\mathcal U\|_{H^2}\}.
 \end{aligned}
\]
The last product accounts for all $r-1$ derivatives falling on
$\partial_X h$ in $\partial_T(\mathsf R_h)_{21}
=\eps Y(\partial_X\partial_T h/h-(\partial_X h)(\partial_T h)/h^2)$. The low time norms in these formulas are supplied by $K_6^{\rm low}$. Combining the two estimates gives, with the finite low bound fixed,
\[
 \|\partial_T w\|_{H^{r-1}}
       \le C_{\eps,K}\bigl((D_r^{\rm full})^{1/2}
                                      +(E_r^\circ)^{1/2}\bigr).
\]
Consequently $w\in L^2H^{r+1}$ and $\partial_T w\in L^2H^{r-1}$ give $w\in CH^r$.

\emph{2. Surface rows and Cartesian time jets.}
Put $d_\ell=r-2\ell$. For $1\le\ell<q$ the time derivative
of $\partial_T^\ell h$ uses the next row of \eqref{a6:full-dissipation},
since $d_{\ell+1}+5/2=d_\ell+1/2$. The Hilbert-triple pairs are
\begin{equation}\label{s6:surface-hilbert-pairs}
 \begin{array}{c|c|c|c}
 \text{field}&L^2\text{ spatial space}&L^2\text{ space of its time derivative}
            &\text{strong time trace}\\ \hline
 h&H^{r+3/2}&H^{r+1/2}&CH^{r+1}\\
 \partial_T^\ell h, 1\le\ell\le q&H^{d_\ell+5/2}&H^{d_\ell+1/2}
            &CH^{d_\ell+3/2}
 \end{array}
\end{equation}
For $\ell=q$, the third column follows from $\partial_T^{q+1} h=B\partial_T^q\mathcal U\in L^2H^{1/2}$, the form normal trace. The same bounded mass trace gives $\partial_T^{q+1} h\in CH^{-1/2}$ from $\partial_T^q\mathcal U\in CH$. Thus these time traces use exactly the stated hierarchy. The row-zero Piola product gives $\mathcal U\in CH^r$ from $w\in CH^r$ and $h\in CH^{r+1}$, without an $L^2H^{r+1}$ bound for the undifferentiated flux.

Before discussing pressure, reconstruct all Cartesian time jets from
\begin{equation}\label{s6:cartesian-time-continuity}
 \partial_T^\ell w=\mathsf R_h \partial_T^\ell z_{\mathcal U}
       +\sum_{a=1}^\ell\binom{\ell}{a}
                 (\partial_T^a\mathsf R_h)\partial_T^{\ell-a}z_{\mathcal U}
       \in CH^{d_\ell},\qquad1\le\ell\le q.
\end{equation}
The high coefficient in a product needs $\partial_T^a h\in H^{d_\ell+1}$, whereas \eqref{s6:surface-hilbert-pairs} supplies $H^{r-2a+3/2}$, leaving $2(\ell-a)+1/2$ derivatives. The high velocity factor belongs to an already continuous Piola row, with the complementary low multiplier; the finite product inequalities preserve continuity. At $\ell=q$ the conclusion is only $CL^2$. None of these steps uses pressure continuity.

In particular $\partial_T^q\mathsf R_h$ may have just
$CH^{1/2}$ regularity. It multiplies $z_{\mathcal U}\in CH^8$,
so this endpoint gives $CL^2$ as required.

\emph{3. Pressure mean and gradient.}
At this point \eqref{a6:energy-recovery} and
\eqref{a6:full-recovery} have supplied the spatial regularity.
To obtain the missing time continuity use the complete weak equation
before restricting to solenoidal tests. For fixed $z\in H^1(\cS)^2$
with $z|_0=0$ put $v=\mathsf R_hz$ and
$\operatorname{div}_\eps z=\eps z_{1,X}+z_{2,Y}$. Here
$n=(-\eps\partial_X h,1)$ is the unnormalized normal in
\eqref{a6:raw-system}. Integration
of \eqref{a6:raw-system}, using $h\operatorname{div}_h v=
\operatorname{div}_\eps z$ and $n\cdot v|_1=z_2|_1$, gives
\begin{equation}\label{s6:pressure-mean-continuity}
 \begin{aligned}
 \int_\cS p\,\operatorname{div}_\eps z
 &=\alpha\int_\cS h\bigl(\partial_T w-Y(\partial_T h)\mathcal D_2w
               +\eps^{-1}w\cdot\nabla_hw\bigr)\cdot v\\
 &\quad+\tfrac12\int_\cS h\mathbb D_hw:\mathbb D_hv
     -\eps^{-1}\int_\TT\kappa_\eps z_2|_1 .
 \end{aligned}
\end{equation}
Take $z=(0,Y)$. Then $v=z$, $\operatorname{div}_\eps z=1$, and the last
integral vanishes by periodicity. Differentiate in distributions
through $\ell<q$. All terms on the right are continuous by the
preceding velocity and height traces. At the highest order only
$\partial_T^q w$ needs the $CL^2$ trace and the stress uses at most one
space derivative of $\partial_T^{q-1} w\in CH^2$. Thus $\int_\cS \partial_T^\ell p$
has a continuous representative for every such $\ell$.

For the ordinary gradient invert the coefficient matrix $d_h$
of $\nabla_h=d_h\nabla_{X,Y}$ before differentiating. With
$A^{ab}=\sum_i d_i^ad_i^b$, $b^c=\sum_{i,a}d_i^a\partial_a d_i^c$
for the entries $d_i^a$ of $d_h$, the actual momentum equation gives
\begin{equation}\label{s6:pressure-row-continuity}
 \begin{aligned}
 \nabla_{X,Y}\partial_T^\ell p
 =\partial_T^\ell\big\{d_h^{-1}\big[&
 A^{ab}\partial_{ab}w+b^c\partial_cw-\alpha \partial_T w\\
 &+\alpha Y(\partial_T h) h^{-1}\partial_Yw-\alpha\eps^{-1}w\cdot\nabla_hw
 \big]\big\}\in CH^{d_\ell-2}.
 \end{aligned}
\end{equation}
Indeed $d_h^{\pm1},A$ are in $CH^8$, $b$ in $CH^7$, $\partial_T h$
in $CH^{15/2}$. For $1\le j\le\ell\le3$ the differentiated
$d_h^{\pm1},A$ are in $CH^{d_j+1/2}$ and the differentiated
$b,\partial_T h$ in $CH^{d_j-1/2}$ by the product rule and
\eqref{s6:surface-hilbert-pairs}. When $\ell\le2$ every
factor has at least the target order $6,4,2$, respectively, and
the strip Sobolev space is an algebra. For $\ell=3$ the terms
$\partial_T^4 w,\partial_{ab}\partial_T^3 w$ are in $CL^2$ with undifferentiated bounded
coefficients. First derivatives of $\partial_T^3 w$ in $CH^1$ multiply bounded
functions. All $\partial_T^j w$ for $j\le3$ without spatial derivatives are
at least in $CH^2$, and the least regular coefficients
$\partial_T^3 b,\partial_T^4 h$ are in $CH^{3/2}$. This covers also the
products with the outer inverse matrix. Every term is continuous
in $L^2$ and no fourth pressure derivative occurs.

Poincar\'e's inequality applied to pressure differences, with the
mean just computed, now gives $\partial_T^\ell p\in CH^{d_\ell-1}$. This
completes the proof on the entire closed interval.
\end{proof}
\clearpage
\section{Positive-Time Recovery and High-Order Energy Calculations}\label{a6:appendix}
All constants in this appendix are allowed to depend on fixed $\eps>0$.
We first recover the lower-order bounds in Proposition~\ref{bpt:target}
using only past times in the anchored chart. We then pass to height
coordinates, where the differentiated geometric coefficients vanish
at flat rest. Only the undifferentiated velocity in a full spatial
norm is composed for the quantitative comparison of the two charts.

\subsection{Past-time recovery from bounded lower norms}\label{a6:bounded-smoothing}

Choose any existing $T_f\in[a+2\Delta,a+4\Delta]$ and use only
$[a,T_f]$, with $T_f<T_{\max}$ on a right-open interval. The weights
start at $a$ and $a+\Delta/2$ and give unweighted bounds from
$a+\Delta/2$ and $a+\Delta$, respectively. Write
$q_a=E_\eps Ba$, $\Gamma_a=Q_a-q_a$,
and $z_a=(P_a,\eps Q_a)$. Then $\partial_T^{j+1} h=B\partial_T^jU$ for $j\ge0$.
Put $K_h(f,g)=\int_\TT f_\eps'(\partial_X h)f_Xg_X$ and
\[
 e_j^2=\alpha M_h(\partial_T^jU,\partial_T^jU)+K_h(\partial_T^j h,\partial_T^j h),\qquad
 d_j^2=\|\partial_T^jU\|_V^2+\|\partial_T^j h\|_{H^{3/2}}^2.
\]
Conservation of the mean height gives $\int_\TT \partial_T^j h=0$ for $j\ge1$. The notation $C_M$ below denotes
a finite function of the supplied bound and fixed geometry; $P(M)$ is
continuous, nondecreasing and vanishes at zero.
\subsection{The exact pure-time equations}

On compact strong intervals \eqref{s6:local-class} justifies the
time tests in the anchored chart. To see this directly put
\[
 \varphi^{\rm anc}=Yh_0+E_\eps(h-h_0),\qquad
 \Xi=(X,\varphi^{\rm anc}/h),\qquad
 z_U=R_{\varphi^{\rm anc}}^{-1}[(\mathsf R_h z_{\mathcal U})\circ\Xi].
\]
Write $w^{\rm anc}=R_{\varphi^{\rm anc}}z_U$, $w=\mathsf R_hz_{\mathcal U}$.
After $j$ time derivatives, a factor
$(\partial_Y^m\partial_T^a w)\circ\Xi$ comes with $m$ positive
time derivatives of $\Xi$, of orders $b_i$ with $a+\sum_i b_i\le j$.
Thus $2a+m\le2j$. The product rule and change of variables give
$\partial_T^jU\in C H^{8-2j}$ for $0\le j\le4$. Indeed the lower
rates use $\partial_T^b h\in CH^{8-2b+3/2}$ for $1\le b<4$,
and the last coefficient $\nabla E_\eps\partial_T^4h$ multiplies
only the bounded base velocity. Here $\partial_T^4h\in CH^{3/2}$
suffices for $\partial_T^4U\in CH$. These higher norms justify the
tests and do not enter the constants of the cutoff estimates.

The actual weak equation, before any differentiation, is
\begin{equation}\label{pt:parent}
 \alpha M_h(\partial_T U,\Phi)+a_h(U,\Phi)
 +\int f_\varepsilon(\partial_X h)(B\Phi)_X
 +\alpha\mathcal N_h(U,U;\Phi)=0,\qquad \partial_T h=BU.
\end{equation}
For $j=1,2,3$ its time derivative is
\begin{equation}\label{pt:row}
 \alpha M_h(\partial_T^{j+1}U,\Phi)+a_h(\partial_T^jU,\Phi)
       +K_h(\partial_T^j h,B\Phi)=F_j(\Phi),
 \qquad \partial_T^{j+1}h=B\partial_T^jU,
\end{equation}
with the complete source
\begin{align}\label{pt:all-sources}
 F_j(\Phi)={}&
 \underbrace{-\alpha\sum_{b=1}^j\binom{j}{b}
             M_h^{(b)}(\partial_T^{j+1-b}U,\Phi)}_{\mathrm M_j}
 \underbrace{-\sum_{b=1}^j\binom{j}{b}
             a_h^{(b)}(\partial_T^{j-b}U,\Phi)}_{\mathrm A_j}\\
 &\underbrace{-\alpha\partial_T^j\mathcal N_h(U,U;\Phi)}_{\mathrm N_j}
 \underbrace{-\int C_j(B\Phi)_X}_{\mathrm C_j}.\notag
\end{align}
The test is not differentiated in this formula. The three curvature
remainders are, exactly,
\[
 C_1=0,\qquad C_2=f_\varepsilon''(\partial_X h)(\partial_X\partial_T h)^2,
 \quad C_3=3f_\varepsilon''(\partial_X h)(\partial_X\partial_T h)(\partial_X\partial_T^{2} h)
                  +f_\varepsilon'''(\partial_X h)(\partial_X\partial_T h)^3.
\]
For either $L=M$ or $L=a$, the time coefficient derivatives are
\begin{align*}
 L^{(1)}&=L'[\partial_T h],\\
 L^{(2)}&=L'[\partial_T^{2} h]+L''[\partial_T h,\partial_T h],\\
 L^{(3)}&=L'[\partial_T^{3} h]+3L''[\partial_T h,\partial_T^{2} h]+L'''[\partial_T h,\partial_T h,\partial_T h].
\end{align*}
For $L=a$, the derivatives act on $J$ and on the coefficients of both strains. More explicitly,
with the fixed differential vector $Tz=(\varepsilon P_X,P_Y,P,
\varepsilon Z_X)$,
\[
 a_h(u,\Phi)=\sum_{\mu,\nu=1}^4
       \int A_h^{\mu\nu}T_\mu z_uT_\nu z_\Phi,
 \qquad A_h^{\mu\nu}=J\sum_{i=1}^2c_{i\mu}c_{i\nu}.
\]
Every derivative of $A_h$ is differentiated as this product; a
Hessian in $c_{i\nu}$ is a test-side Hessian and is retained.

Write $N^{(j)}$ for the total time derivative of
$\mathcal N_h(U,U;\Phi)$ with $\Phi$ fixed. Primes differentiate
the geometry with the velocity arguments fixed. Then
\begin{align*}
 N^{(1)}={}&N'[\partial_T h](U,U)+N(\partial_T U,U)+N(U,\partial_T U),\\
 N^{(2)}={}&\{N'[\partial_T^{2} h]+N''[\partial_T h,\partial_T h]\}(U,U)
 +2N'[\partial_T h](\partial_T U,U)+2N'[\partial_T h](U,\partial_T U)\\
 &+N(\partial_T^2 U,U)+2N(\partial_T U,\partial_T U)+N(U,\partial_T^2 U),\\
 N^{(3)}={}&\{N'[\partial_T^{3} h]+3N''[\partial_T h,\partial_T^{2} h]+N'''[\partial_T h,\partial_T h,\partial_T h]\}(U,U)\\
 &+3\{N'[\partial_T^{2} h]+N''[\partial_T h,\partial_T h]\}(\partial_T U,U)
  +3\{N'[\partial_T^{2} h]+N''[\partial_T h,\partial_T h]\}(U,\partial_T U)\\
 &+3N'[\partial_T h](\partial_T^2 U,U)+6N'[\partial_T h](\partial_T U,\partial_T U)
                +3N'[\partial_T h](U,\partial_T^2 U)\\
 &+N(\partial_T^3 U,U)+3N(\partial_T^2 U,\partial_T U)+3N(\partial_T U,\partial_T^2 U)+N(U,\partial_T^3 U).
\end{align*}
The notation $N$ denotes the actual bilinear weak transport, whose
six densities are displayed next.

\subsection{Conservative estimates for quadratic velocity terms}

\begin{lemma}[The boundary term in the middle quadratic product]
\label{pt:conservative}
For $a,c,\Phi\in\mathscr V_\infty$ as in Definition~\ref{velocity-spaces}, let $R=R_{\varphi^{\rm anc}}$ and $\mathbf e_2=(0,1)$.
The six-density definition of $\mathcal N$ is equivalent to
\begin{align}\label{pt:conservative-parent}
 \mathcal N_h(a,c;\Phi)={}&
 -\int_\cS P_a(Rz_c)\cdot\partial_X(Rz_\Phi)
 -\int_\cS\Gamma_a(Rz_c)\cdot\partial_Y(Rz_\Phi)\\
 &-\int_\cS q_a z_c\cdot\nabla_\varepsilon(\mathbf e_2\cdot Rz_\Phi)
 +\int_{Y=1}(Ba)Z_c(\mathbf e_2\cdot Rz_\Phi).\notag
\end{align}
Here $Z_c=\eps Q_c$.
The last sign is positive: it comes from the
top flux of $\operatorname{div}_\eps(q_a z_c)$, which persists when
$\Gamma_a|_1=0$. Here $Ba\in H^1$; the mixed estimate
\eqref{bpt:mass-transport-bound} below instead uses
$H^{-1/2},H^{1/2}$ duality. We have
\begin{equation}\label{pt:middle-bound}
 \|\mathcal N_h(a,c)\|_{V^*}
 \le C\|a\|_H^{1/2}\|a\|_V^{1/2}
          \|c\|_H^{1/2}\|c\|_V^{1/2}
       +C\|Ba\|_{H^1}\|c\|_V.
\end{equation}
The last boundary norm is retained as a height-jet norm. It is not
estimated from the mass norm of $a$.
\end{lemma}
\begin{proof}
The six densities, before this further integration, are
\begin{align*}
 F_0={}&R^{\mathsf T}JDR[q_a]z_c
       +R^{\mathsf T}RP_a z_{c,X}
       -R^{\mathsf T}R\Gamma_{a,Y}z_c\\
 &+R^{\mathsf T}R_XP_az_c-R_Y^{\mathsf T}R\Gamma_az_c,
 \qquad F_1=-R^{\mathsf T}R\Gamma_az_c,
\end{align*}
and $N=\int F_0z_\Phi+\int F_1z_{\Phi,Y}$.
Use $\Gamma_{a,Y}=-P_{a,X}-(q_a)_Y$ and
\[
 JDR[q]z_c=-(q_Y)R\mathbf e_1P_c+\varepsilon q_X\mathbf e_2P_c.
\]
The two $q_Y$ contributions combine, without a remainder, as
\[
 R^{\mathsf T}\mathbf e_2\{
       \varepsilon(q_a)_XP_c+(q_a)_YZ_c\}
   =R^{\mathsf T}\mathbf e_2\operatorname{div}_\varepsilon(q_az_c),
\]
because $\operatorname{div}_\varepsilon z_c=0$.
The remaining horizontal pair is
$R^{\mathsf T}R\partial_X(P_az_c)$.
Integrate these two divergences. The first gives the displayed top
term since $q_a|_1=Ba$; its bottom term is zero. The horizontal
integration has no boundary. Combining the coefficient derivatives
with the fourth and fifth densities gives the first two integrals
in \eqref{pt:conservative-parent}. This proves the exact identity,
including its sign and complete top contribution.

The solenoidal mass normal trace and extension satisfy
\[
 \|q_a\|_2\le C\|a\|_H,\qquad
 \|q_a\|_{H^1}\le C\|a\|_V.
\]
The first bound is $H^{-1/2}(\mathbb T)\to L^2(\mathcal S)$
for the Poisson extension; the second is the form normal trace
$H^{1/2}\to H^1$. Thus the two-dimensional interpolation gives
\[
 \|P_a\|_4+\|\Gamma_a\|_4+\|q_a\|_4
      \le C\|a\|_H^{1/2}\|a\|_V^{1/2}.
\]
H\"older with exponents $(4,4,2)$ controls the three volume
integrals. On the top, $H^1(\mathbb T)\subset L^\infty$ and
the $H^1(\mathcal S)$ trace into $L^2(\mathbb T)$ give
\[
 \left|\int_1(Ba)Z_c(\mathbf e_2\cdot Rz_\Phi)\right|
       \le C\|Ba\|_{H^1}\|c\|_V\|\Phi\|_V.
\]
Combining these four bounds proves \eqref{pt:middle-bound}.
\end{proof}

In particular the two middle configurations used below have
\begin{align}\label{pt:middle-uses}
 \|N(\partial_T U,\partial_T U)\|_{V^*}
 &\le C\|\partial_T U\|_H\|\partial_T U\|_V
          +C\|\partial_T^{2} h\|_{H^1}\|\partial_T U\|_V,\\
 \|N(\partial_T^2 U,\partial_T U)\|_{V^*}
 &\le C\|\partial_T^2 U\|_V\|\partial_T U\|_{H^2}
          +C\|\partial_T^{3} h\|_{H^1}\|\partial_T U\|_V.\notag
\end{align}
For the second volume estimate one may directly use $\partial_T U\in H^2$,
so that its $L^\infty$ norm and the required first-derivative $L^4$
norms are known. The reversed product uses $B\partial_T U=\partial_T^{2} h$, already
known after the first smoothing step. 

The following elementary shape estimates specify the endpoint
allocations used for $j=2,3$:
\begin{align}\label{pt:shape-bounds}
 |M'[r](v,\Phi)|
 &\le C\|r\|_{H^1}\|v\|_{H^1}\|\Phi\|_H,\\
 |a'[r](u,\Phi)|
 &\le C\|r\|_{H^{3/2}}\|u\|_{H^2}\|\Phi\|_V,\notag\\
 |N'[r](u,u;\Phi)|
 &\le C\|r\|_{H^{3/2}}\|u\|_{H^2}^2\|\Phi\|_V.\notag
\end{align}
For the first line, $\nabla E_\varepsilon r\in H^{1/2}
\subset L^4$ and $v\in H^1\subset L^4$; their product is in
$L^2$. For the second, the highest Hessian has body $L^2$ norm
$C\|r\|_{H^{3/2}}$. Its input-side placement is
\[
 \|\nabla^2E r\|_2\|u\|_\infty\|\nabla\Phi\|_2;
\]
its test-side placement is
\[
 \|\nabla^2E r\|_2\|\nabla u\|_4\|\Phi\|_4.
\]
The terms containing a first derivative of $E_\eps r$ are bounded by
$\|\nabla Er\|_4\|\nabla u\|_4\|\nabla\Phi\|_2$.
All remaining Hessians are bounded background coefficients.
These three placements cover the two differentiated strain factors
and their mass coefficient. In the last line, differentiate each
of the six densities once in the direction $Er$. A variation of
$(J,G)$ uses the same $L^4,L^4,L^2$ allocation; a
differentiated $R_X$ or $R_Y$ uses the displayed Hessian placement.
The direction $q_u$ is linear in $u$ and independent of $h$.
When a vertical derivative is transferred, $\Gamma_u=0$ at both
boundaries, so no new traction is dropped. With one direction equal
to the already strong $\partial_T h\in H^{11/2}$, the same estimates hold
for $M'',a'',N''$ and their third shape derivatives, with a factor
$C_{\rm geom}(\|\partial_T h\|_{H^{11/2}})$; a sole less regular direction retains
exactly the norm in \eqref{pt:shape-bounds}.

\subsection{A cutoff identity for the preceding time row}

\begin{lemma}[The surface part of the cutoff]
\label{pt:cutoff}
Suppose the equations \eqref{pt:row} at two consecutive time orders hold on $[a,b]$.
Put $\sigma =T-a$. Suppose $\partial_T^{j-1} h\in L^\infty H^{3/2}$,
$\partial_T^{j-1}U\in L^2V$, $F_{j-1}\in L^2V^*$, and the coefficients
and their first time rates have the bounded low norms supplied above.
The static bounds depend on the geometry. The first coefficient
rates also use $\|\partial_T h\|_{L^\infty H^{11/2}}
\le C_\eps\|U\|_{L^\infty H_X^6}\le C_\eps M$ by the Fourier
calculation following \eqref{bpt:base}.
For every $\mu>0$,
\begin{equation}\label{pt:cutoff-bound}
 \int_a^t \sigma  e_j^2\,dT
 \le \mu\int_a^t \sigma ^2d_j^2\,dT
  +C_{\mu,{\rm geom},\varepsilon,M,b-a}
    \left\{\|\partial_T^{j-1}U\|_{L^2V}^2
       +\|F_{j-1}\|_{L^2V^*}^2
       +\|\partial_T^{j-1} h\|_{L^\infty H^{3/2}}^2\right\}.
\end{equation}
The estimate contains no value of $\partial_T^jU$ or $\partial_T^j h$ at $a$.
\end{lemma}
\begin{proof}
For a smooth actual solution $\sigma \partial_T^jU$ is a solenoidal,
bottom-zero test in the preceding row. Test that row with $\sigma \partial_T^jU$:
\begin{align}\label{pt:cutoff-parent}
 \sigma \alpha M_h(\partial_T^jU,\partial_T^jU)
 ={}&\underbrace{-\tfrac \sigma 2\partial_Ta_h(\partial_T^{j-1}U,\partial_T^{j-1}U)
       +\tfrac \sigma 2 a_h^{(1)}(\partial_T^{j-1}U,\partial_T^{j-1}U)}_{\mathrm I}\\
 &\underbrace{-\sigma \partial_TK_h(\partial_T^{j-1} h,\partial_T^j h)
       +\sigma K_h(\partial_T^j h,\partial_T^j h)+\sigma K_h^{(1)}(\partial_T^{j-1} h,\partial_T^j h)}_{\mathrm {II}}\notag\\
 & +\underbrace{\sigma F_{j-1}(\partial_T^jU)}_{\mathrm {III}}.\notag
\end{align}
Here $B\partial_T^jU=\partial_T^{j+1} h$ was used; the sign of $\sigma K_h(\partial_T^j h,\partial_T^j h)$
is positive on the right and must not be discarded.

Integrate I and II in time. The upper viscous endpoint is
$-\sigma  a_h(\partial_T^{j-1}U,\partial_T^{j-1}U)/2$. The other endpoint is bounded by
\[
 \sigma |K_h(\partial_T^{j-1} h,B\partial_T^{j-1}U)|
   \le C\sigma \|\partial_T^{j-1} h\|_{H^{3/2}}\|\partial_T^{j-1}U\|_V
   \le\tfrac \sigma 4a_h(\partial_T^{j-1}U,\partial_T^{j-1}U)
                +C\sigma \|\partial_T^{j-1} h\|_{H^{3/2}}^2.
\]
All lower endpoints vanish because $\sigma =0$. The derivatives of the
weight produce $a_h(\partial_T^{j-1}U,\partial_T^{j-1}U)/2$ and
$K_h(\partial_T^{j-1} h,\partial_T^j h)$, and the coefficient-rate terms have the same
known bounds. These are controlled by the braces in
\eqref{pt:cutoff-bound}. For the remaining positive surface term,
\begin{align}\label{pt:surface-cutoff}
 \sigma \|\partial_T^j h\|_{H^1}^2
 &\le C\sigma \|\partial_T^j h\|_{H^{1/2}}\|\partial_T^j h\|_{H^{3/2}}\\
 &\le C\sigma \|\partial_T^{j-1}U\|_V\|\partial_T^j h\|_{H^{3/2}}
 \le\mu \sigma ^2d_j^2+C_\mu\|\partial_T^{j-1}U\|_V^2.\notag
\end{align}
This is the kinematic trace before Young's inequality; it is the
reason that a cutoff need not assume $\partial_T^j h(a)\in H^1$ uniformly.
Finally III is bounded by
$\mu \sigma ^2\|\partial_T^jU\|_V^2+C_\mu\|F_{j-1}\|_{V^*}^2$.
Use \eqref{pt:surface-cutoff} twice: once for the positive term
in II and once for the additional surface term needed to form $\sigma  e_j^2$
on the left. Give the third allowance to III. The negative upper
viscous endpoint absorbs the cross endpoint. This proves
\eqref{pt:cutoff-bound}.

\end{proof}

Use the stationary velocity $l_{h,f}$ with the sign convention
\[
 a_h(l_{h,f},\Phi)=-K_h(f,B\Phi),\qquad
 Y_j=\tfrac12e_j^2-\lambda\alpha M_h(\partial_T^jU,l_{h,\partial_T^j h}).
\]
For sufficiently small fixed $\lambda>0$, $Y_j\asymp e_j^2$.
Differentiating this cross term along the actual equation gives
\begin{align}\label{pt:cross-parent}
 \partial_T\{\alpha M_h(\partial_T^jU,l_{h,\partial_T^j h})\}={}&
 -a_h(\partial_T^jU,l_{h,\partial_T^j h})+a_h(l_{h,\partial_T^j h},l_{h,\partial_T^j h})+F_j(l_{h,\partial_T^j h})\notag\\
 &+\alpha M_h(\partial_T^jU,l_{h,B\partial_T^jU})
 +\alpha M_h(\partial_T^jU,\partial_T^\circ l_{h,\partial_T^j h})
 +\alpha M_h^{(1)}(\partial_T^jU,l_{h,\partial_T^j h}).
\end{align}
Here $\partial_T^\circ$ differentiates the coefficients at fixed scalar
load. At $j=3$, $B\partial_T^3 U=\partial_T^4 h\in C H^{3/2}$
permits differentiation of the stationary equation. We justify the
coercive comparison also for fixed $\eps$ directly. Set
$c=f_\eps'(\partial_Xh)>0$, $g=c\partial_Xf$, $g_*=g-\av{g}$.
Periodicity and the zero mean of $f$ give
\[
 \av{g}=-\frac{\av{c^{-1}g_*}}{\av{c^{-1}}},\qquad
 \|f\|_{H^{3/2}}\le C_{\eps,{\rm geom}}\|g_*\|_{H^{1/2}}
 \le C_{\eps,{\rm geom}}\|\partial_Xg\|_{H^{-1/2}} .
\]
The reverse inequality follows by multiplication. The right inverse
\eqref{s2:trace-right-inverse} and the trace bound therefore identify
the dual norm of $K_h(f,B\cdot)$ with $\|f\|_{H^{3/2}}$ up to fixed
factors. By Korn's inequality with zero bottom trace and the variational
identity \eqref{s2:lift-definition},
$a_h(l_{h,f},l_{h,f})\asymp_{\eps,{\rm geom}}\|f\|_{H^{3/2}}^2$.
The mass bound for the energy comparison follows from the stronger
duality estimate below.

The term with $B\partial_T^jU$ uses the mass-valued extension of this same
stationary solution. To prove its estimate, for $F\in H$ solve
\[
 a_h(\psi_F,\Phi)=(F,\Phi)_H.
\]
In Cartesian variables this has body force
$J^{-1}R_{\varphi^{\rm anc}}^{-\mathsf T}z_F$ and zero traction.
At fixed time change to the height chart by
Lemma~\ref{s6:coordinate-comparison}. This preserves zero traction
and bounds the transformed body force in $L^2$ by $C_{\rm geom}\|F\|_H$.
Apply \eqref{pc:stokes-low-est} with $k=2$ and change back to the
anchored flux as in the argument following \eqref{s6:spatial-descent}.
The full-traction estimate gives $\|\psi_F\|_{H^2}\le C\|F\|_H$,
and hence $\|B\psi_F\|_{H^{3/2}}\le C\|F\|_H$. For smooth $g$,
symmetry and one horizontal integration give
\[
 |(l_{h,g},F)_H|=|K_h(g,B\psi_F)|
 \le C\|g\|_{H^{1/2}}\|B\psi_F\|_{H^{3/2}}
 \le C\|g\|_{H^{1/2}}\|F\|_H.
\]
Density therefore extends $l_{h,g}$ continuously from $H^{1/2}$ to
$H$. Since $\|Bz\|_{H^{1/2}}\le C_\eps\|z\|_V$,
\begin{equation}\label{posterior:stationary-mass-extension}
 \|l_{h,Bz}\|_H\le C_{\eps,{\rm geom}}\|z\|_V.
\end{equation}
The shape derivative satisfies the actual variational equation
\[
 a_h(\partial_T^\circ l_{h,f},\Phi)
 =-K_h^{(1)}(f,B\Phi)-a_h^{(1)}(l_{h,f},\Phi).
\]
The spatial coefficient estimates and coercivity yield
\begin{equation}\label{posterior:response-rate}
 \|\partial_T^\circ l_{h,f}\|_V
 \le C_{{\rm geom},\|\partial_T h\|_{H^{11/2}}}\|f\|_{H^{3/2}}.
\end{equation}
The first cross term has pre-Young scale
$\lambda\|\partial_T^jU\|_V\|\partial_T^j h\|_{H^{3/2}}$; choose $\lambda$
so that its Young remainder is less than half the surface term.
The fourth term is $C\lambda\|\partial_T^jU\|_V^2$. The fifth term has
the pre-Young scale
\[
 \lambda\alpha|M_h(\partial_T^jU,\partial_T^\circ l_{h,\partial_T^j h})|
 \le C_{\rm low}\lambda\sqrt\alpha\,e_jd_j
 \le\nu d_j^2+C_{\nu,\rm low}\lambda^2\alpha e_j^2.
\]
The last mass-rate term is bounded by a known coefficient times
$e_j^2$, using the undifferentiated lift mass bound.

Test \eqref{pt:row} with $\partial_T^jU$, subtract $\lambda$ times
\eqref{pt:cross-parent}, and suppose $\|F_j\|_{V^*}\le A_je_j+\rho_j$. Its source work
has the explicit pre-Young scale
\[
 C(A_je_j+\rho_j)(d_j+e_j).
\]
First allocate at most one eighth of the surviving dissipation to
the fifth cross term by choosing its $\nu$. Allocate one further eighth to the two products
$A_je_jd_j,\rho_jd_j$.
Coefficient-rate terms contribute only to the integrable energy
coefficient. The result is
\begin{equation}\label{pt:energy}
 Y_j'+c d_j^2\le C(1+A_j^2)e_j^2+C \rho_j^2.
\end{equation}
Multiplying by $\sigma ^2$ and integrating produces $2\int \sigma Y_j$.
Use Lemma~\ref{pt:cutoff} with $\mu$ small enough to absorb that
term into half the left dissipation. Ordinary integral Gronwall,
with coefficient $C(1+A_j^2)\in L^1$, now gives
\begin{equation}\label{pt:weighted-result}
\begin{aligned}
 &\sup_{a<T\le b}\sigma ^2e_j(T)^2+\int_a^b \sigma ^2d_j^2\\
 &\quad\le C\exp\!\left(C\int_a^b(1+A_j^2)\right)
 \Bigl\{\|\partial_T^{j-1}U\|_{L^2V}^2+\|F_{j-1}\|_{L^2V^*}^2\\
 &\hspace{5.2cm}+\|\partial_T^{j-1} h\|_{L^\infty H^{3/2}}^2
                         +\|\rho_j\|_{L^2}^2\Bigr\}.
\end{aligned}
\end{equation}
There is no differentiated integrating factor in the cutoff test;
in particular no product $A_j^2\|\partial_T^{j-1}U\|_V^2$ has been assumed
integrable.
The constants in \eqref{pt:energy} and \eqref{pt:weighted-result}
allow the same dependence on $M,\eps$, the geometry and $b-a$ as
\eqref{pt:cutoff-bound}.

\subsection{Transport estimates in the mass norm}

\begin{lemma}[Two transport bounds in the mass norm]
\label{bpt:mass-transport}
On the allowed fixed chart class, for smooth admissible $z,v$,
\begin{equation}\label{bpt:mass-transport-bound}
 \|N_h(z,v)\|_{V^*}+\|N_h(v,z)\|_{V^*}
           \le C_{\varepsilon,{\rm geom}}\|v\|_{H^2}\|z\|_H.
\end{equation}
Here the first input is the advecting Piola velocity. The two
orders require different integrations; in particular no trace of
the high tangential mass input is estimated in $L^2$.
\end{lemma}
\begin{proof}
For $N_h(z,v)$ use the exact conservative identity
\begin{align*}
 N_h(z,v;\Phi)={}&-\int P_z(Rz_v)\cdot\partial_X(Rz_\Phi)
 -\int\Gamma_z(Rz_v)\cdot\partial_Y(Rz_\Phi)\\
 &-\int q_z z_v\cdot\nabla_\varepsilon(\mathbf e_2\cdot Rz_\Phi)
 +\langle Bz,Z_v(\mathbf e_2\cdot Rz_\Phi)|_1\rangle.
\end{align*}
The mass normal trace gives
\[
 \|Bz\|_{H^{-1/2}}+\|q_z\|_2+\|P_z\|_2
                   +\|\Gamma_z\|_2\le C\|z\|_H.
\]
Each volume term has the allocation $(L^2,L^\infty,L^2)$,
bounded by $C\|z\|_H\|v\|_{H^2}\|\Phi\|_V$.
For the top term use the actual negative-order pairing:
\[
 \|Z_v(\mathbf e_2\cdot Rz_\Phi)|_1\|_{H^{1/2}}
 \le C\|Z_v|_1\|_{H^{3/2}}
                 \|(Rz_\Phi)|_1\|_{H^{1/2}}
 \le C\|v\|_{H^2}\|\Phi\|_V.
\]
The one-dimensional product $H^{3/2}\cdot H^{1/2}\to H^{1/2}$
is away from the multiplier endpoint. Thus the high normal trace
is paired without requesting a high tangential trace.

For the reversed order return instead to the original transport integral
\[
 N_h(v,z;\Phi)=\int
 \{JDR[q_v]z_z+P_v\partial_X(Rz_z)
                       +\Gamma_v\partial_Y(Rz_z)\}\cdot Rz_\Phi.
\]
Integrate the two derivatives off $z_z$. Horizontal periodicity
and $\Gamma_v|_{0,1}=0$ remove their boundary terms. Derivatives
of the low flux and reconstruction are in $L^4$, while the low
undifferentiated fluxes are in $L^\infty$, all bounded by
$C\|v\|_{H^2}$. The resulting two allocations are
\[
 \|z_z\|_2\|\nabla(P_v,\Gamma_v,q_v)\|_4\|\Phi\|_4,
 \qquad
 \|z_z\|_2\|(P_v,\Gamma_v)\|_\infty\|\nabla\Phi\|_2.
\]
They have the same bound. This proves both orders of
\eqref{bpt:mass-transport-bound}.
\end{proof}

Consequently the top-current pieces in row $j$ satisfy
\[
 \alpha\|N(\partial_T^jU,U)+N(U,\partial_T^jU)\|_{V^*}
          \le C_{\varepsilon,{\rm geom}}\|U\|_{H^2}e_j.
\]
The coefficient may be large; it multiplies energy rather than the
unabsorbed dissipation norm $d_j$.

\subsection{The actual elliptic equations used before the energy test}

In the following formulas $R'[f]=DR[E_\eps f]$, and higher
primes likewise differentiate in the height directions.
Use $p^{\rm anc}$ for the anchored pressure and $R=R_{\varphi^{\rm anc}}$.
For $b\ge1$, $\partial_T^b\varphi^{\rm anc}=E_\varepsilon \partial_T^{b} h$.
Let $D^{(b)}$ denote a derivative of the coefficients of
$D=\nabla_{\varphi^{\rm anc}}$, with the input held fixed, and let
$\Delta^{(b)},\mathbb D^{(b)}$ have the same convention.
The full differentiated Cartesian problem is
\begin{equation}\label{bpt:stokes}
 \begin{cases}
 -\Delta_{\varphi^{\rm anc}} \partial_T^\ell w^{\rm anc}+\nabla_{\varphi^{\rm anc}} \partial_T^\ell p^{\rm anc}=G_\ell,
       &\operatorname{div}_{\varphi^{\rm anc}} \partial_T^\ell w^{\rm anc}=g_\ell,\\
 (\mathbb D_{\varphi^{\rm anc}} \partial_T^\ell w^{\rm anc}-\partial_T^\ell p^{\rm anc} I)n=t_\ell &(Y=1),\\
 \partial_T^\ell w^{\rm anc}=0 &(Y=0),
 \end{cases}
\end{equation}
where, with all integrands evaluated in the anchored chart,
\begin{align}\label{bpt:stokes-body}
 G_\ell={}&-\alpha \partial_T^{\ell+1} w^{\rm anc}
 +\alpha\!\sum_{a+b+c=\ell}\frac{\ell!}{a!b!c!}
                  (\partial_T^{a+1}\varphi^{\rm anc})D_2^{(b)}\partial_T^{c} w^{\rm anc}\\
 &-\alpha\varepsilon^{-1}
       \!\sum_{a+b+c=\ell}\frac{\ell!}{a!b!c!}
                    \partial_T^a w^{\rm anc}\cdot D^{(b)}\partial_T^{c} w^{\rm anc}
 +\sum_{b=1}^\ell\binom{\ell}{b}\Delta^{(b)}\partial_T^{\ell-b} w^{\rm anc}
 -\sum_{b=1}^\ell\binom{\ell}{b}D^{(b)}\partial_T^{\ell-b} p^{\rm anc},\notag\\
 g_\ell={}&-\sum_{b=1}^\ell\binom{\ell}{b}
                    D^{(b)}\cdot \partial_T^{\ell-b} w^{\rm anc},\notag\\
 t_\ell={}&\varepsilon^{-1}\partial_T^\ell(\kappa_\varepsilon n)
 -\sum_{c=1}^\ell\binom{\ell}{c}
            (\mathbb D_{\varphi^{\rm anc}} \partial_T^{\ell-c} w^{\rm anc}-\partial_T^{\ell-c} p^{\rm anc}I)\partial_T^{c} n\notag\\
 &-\!\sum_{a+b+c=\ell,\ b\ge1}\frac{\ell!}{a!b!c!}
                       (\mathbb D^{(b)}\partial_T^a w^{\rm anc})\partial_T^{c} n.\notag
\end{align}
In this system $n=(-\varepsilon \partial_X h,1)$ is the unnormalized graph
normal. Multiplying both sides of the physical traction identity
with unit normal by the normal's length gives exactly this system.
In particular, $\partial_T^{c} n=(-\varepsilon (\partial_X\partial_T^{c} h),0)$
for $c\ge1$. Both the pressure and the viscous stress contribute terms
involving derivatives of the normal.
At $\ell=1$ each derivative falls in exactly one coefficient or
one input. The multiplicity two of the internal split at $\ell=2$
applies to two-factor products. Three-factor products keep the
displayed multinomial coefficients. For the convention of
\eqref{a2:weak-stokes} the traction datum is $-t_\ell$.
For $1\le\ell\le3$ the strong curvature term is
\[
 \partial_T^\ell\kappa_\eps(h)
   =\partial_X\bigl(f_\eps'(\partial_X h)(\partial_X\partial_T^\ell h)+C_\ell\bigr).
\]
After integration by parts in $X$ the remainder in the weak equation
\eqref{pt:all-sources} is expressed in terms of $C_\ell$.

The supplied anchored $\partial_T U\in H$, $U\in H_X^6$ and $h\in H^7$ first give
\begin{equation}\label{bpt:base}
 \|U\|_{H^2}+\|w^{\rm anc}\|_{H^2}+\|p^{\rm anc}\|_{H^1}
       +\|\partial_T h\|_{H^{11/2}}\le P_{\rm geom}(M).
\end{equation}
To prove the first bound directly, put
$X=\|w^{\rm anc}\|_{H^2}$ and $m=\|w^{\rm anc}\|_{H_X^2}$. Extension in $Y$ and
Cauchy--Schwarz in Fourier variables give
\[
 \|\partial_Y w^{\rm anc}\|_{L_Y^2H_X^1}\le Cm^{1/2}X^{1/2},\qquad
 \|w^{\rm anc}\|_\infty\le Cm^{3/4}X^{1/4}.
\]
Consequently
\[
 \|w^{\rm anc}\cdot\nabla_{\varphi^{\rm anc}} w^{\rm anc}\|_2
 \le C_{\rm geom}(m^2+m^{5/4}X^{3/4})
 \le\eta X+C_{{\rm geom},\eta}(m^2+m^5).
\]
The known chart-rate term is first order and is absorbed by
$L^2/H^2$ interpolation. The actual acceleration is in $L^2$ by
$\partial_T w^{\rm anc}=R\partial_T z_U+DR[E_\eps \partial_T h]z_U$, while
$\partial_T h=BU\in H^{11/2}$. This half derivative follows directly from
the divergence equation. If $P_k,Q_k$ are the horizontal Fourier
coefficients of $U$, then $Q_k'=-ikP_k$, $Q_k(0)=0$, and
\[
 |Q_k(1)|^2
 \le C\|Q_k\|_{L^2_Y}
          \bigl(\|Q_k\|_{L^2_Y}+|k|\|P_k\|_{L^2_Y}\bigr).
\]
Multiply by $\langle k\rangle^{11}$, sum, and apply Cauchy--Schwarz
with weights $\langle k\rangle^6$ on both factors. This gives
$\|BU\|_{H^{11/2}}\le C_\eps\|U\|_{H_X^6}$.
Curvature is in $H^{1/2}$ from the given
$h\in H^7$. Applying the complete-traction estimate and choosing $\eta$
after its constant proves \eqref{bpt:base} without any smallness.
 In what follows $C_M$ denotes a
finite nondecreasing function of this base bound and the fixed
parameters. A term denoted $P(M)$ vanishes when $M=0$.

\begin{lemma}[A Stokes estimate for the first time derivative]
\label{bpt:preceding-two}
On the existing strong solution interval, before estimating $e_2$, one has
\begin{equation}\label{bpt:shape-two}
 \|\partial_T U\|_{H^2}+\|\partial_T w^{\rm anc}\|_{H^2}+\|\partial_T p^{\rm anc}\|_{H^1}
       +\|\partial_T^{2} h\|_{H^{3/2}}
          \le C_Me_2+P(M).
\end{equation}
The constants do not depend on $e_2$ or on a higher initial norm.
\end{lemma}
\begin{proof}
The actual Piola derivative is
$\partial_T^2 w^{\rm anc}=R\partial_T^2 z_U+2R^{(1)}\partial_T z_U+R^{(2)}z_U$.
Here $R^{(2)}=R'[\partial_T^{2} h]+R''[\partial_T h,\partial_T h]$.
The sole unknown coefficient satisfies
\[
 \|R'[\partial_T^{2} h]z_U\|_2
 \le C\|\nabla E \partial_T^{2} h\|_4\|U\|_4
 \le C_M\|\partial_T^{2} h\|_{H^1}\le C_Me_2.
\]
Therefore $\|\partial_T^{2} w^{\rm anc}\|_2\le C_Me_2+P(M)$.
Apply \eqref{bpt:stokes} with $(\ell,k)=(1,2)$.
The body requires $L^2$, divergence $H^1$, and traction $H^{1/2}$.
The complete allocations from \eqref{bpt:stokes-body} are:
\[
 \begin{array}{c|l}
 \hbox{source}&\hbox{known factor allocation}\\\hline
 (\partial_T^2\varphi^{\rm anc})D_2w^{\rm anc}& E \partial_T^{2} h\in H^{3/2}\subset L^\infty,
                                      \quad Dw^{\rm anc}\in L^2\\
 (\partial_T\varphi^{\rm anc})D_2^{(1)}w^{\rm anc},\ \Delta^{(1)}w^{\rm anc},\ D^{(1)}p^{\rm anc}
                    &\partial_T h\in H^{11/2},\quad w^{\rm anc}\in H^2,p^{\rm anc}\in H^1\\
 \partial_T w^{\rm anc}\cdot Dw^{\rm anc},\ w^{\rm anc}\cdot D\partial_T w^{\rm anc}
&\partial_T w^{\rm anc}\in H^1\text{ by interpolation}
                   \\
 w^{\rm anc}\cdot D^{(1)}w^{\rm anc}&\partial_T h\in H^{11/2},\quad w^{\rm anc}\in H^2\\
 g_1&\partial_T h\in H^{11/2},\quad Dw^{\rm anc}\in H^1\\
 t_1&\partial_T h\in H^{11/2},\quad (Dw^{\rm anc},p^{\rm anc})|_1\in H^{1/2}.
 \end{array}
\]
The term $(\partial_T\varphi^{\rm anc})D_2\partial_T w^{\rm anc}$ is likewise a current first derivative.
For these current terms use the known $\partial_T w^{\rm anc}\in L^2$ norm, bounded by
the given $\partial_T U\in H$ and $\partial_T h$, and interpolation
$\|\partial_T w^{\rm anc}\|_{H^1}\le\eta\|\partial_T w^{\rm anc}\|_{H^2}+C_\eta\|\partial_T w^{\rm anc}\|_2$.
Products with $Dw^{\rm anc}\in L^4$ use $\partial_T w^{\rm anc}\in L^4$, with the same sublinear
interpolation. Choose $\eta$ after $C_M$ and the Stokes constant;
no base velocity smallness is needed. This proves the first three
terms of \eqref{bpt:shape-two}. The Piola conversion for $\partial_T U\in H^2$
uses only the strong $\partial_T h$ and the already known base $U\in H^2$.
Finally the form-normal trace at one more derivative gives
$\|B\partial_T U\|_{H^{3/2}}\le C\|\partial_T U\|_{H^2}$.
Since $\partial_T^{2} h=B\partial_T U$, the last assertion follows. This gives an algebraic
bound linear in the current energy size $e_2$.
\end{proof}

\subsection{The second-row cutoff}

In the exact row-two source \eqref{pt:all-sources}, separate the top-current velocities and highest shape directions. By Lemma~\ref{bpt:mass-transport},
the two top-current inertias are bounded by $C_Me_2$.
The highest viscous and inertia shapes satisfy, before Young,
\begin{align*}
 \|a'[\partial_T^{2} h](U,\cdot)\|_{V^*}
       &\le C\|U\|_{H^2}\|\partial_T^{2} h\|_{H^{3/2}}
         \le C_Me_2+P(M),\\
 \|N'[\partial_T^{2} h](U,U)\|_{V^*}
       &\le C\|U\|_{H^2}^2\|\partial_T^{2} h\|_{H^{3/2}}
         \le C_Me_2+P(M).
\end{align*}
Both Hessian placements are those proved in \eqref{pt:shape-bounds}:
\[
\begin{gathered}
 \|\nabla^2Er\|_2\|U\|_\infty\|\nabla\Phi\|_2,\\
 \|\nabla^2Er\|_2\|\nabla U\|_4\|\Phi\|_4.
\end{gathered}
\]
The preceding-row Stokes estimate has replaced their form norm by current energy.

For all other terms retain the original lower input, not the new
bound for $\partial_T U\in H^2$. In particular
\[
\begin{aligned}
 \|M'[\partial_T^{2} h]\partial_T U\|_{V^*}&\le C\|\partial_T U\|_Ve_2,\\
 \|N(\partial_T U,\partial_T U)\|_{V^*}
       &\le C\|\partial_T U\|_H\|\partial_T U\|_V+C\|\partial_T U\|_Ve_2.
\end{aligned}
\]
Thus no product of two current energies is introduced.
The mass partitions, with their multiplicities, are
\[
 2M'[\partial_T h]\partial_T^2 U+M'[\partial_T^{2} h]\partial_T U+M''[\partial_T h,\partial_T h]\partial_T U.
\]
Their respective bounds are $C_Me_2$,
$C\|\partial_T U\|_Ve_2$, and $P(M)\|\partial_T U\|_H$ in $V^*$.
The viscosity partitions are
$2a'[\partial_T h]\partial_T U+a'[\partial_T^{2} h]U+a''[\partial_T h,\partial_T h]U$.
Their first and last terms use the known $\partial_T U\in V$ and $U\in V$ norms;
the middle one was bounded above. In $N^{(2)}$, the three $\partial_T h$
shape terms use those same known norms, while the sole middle velocity
product is the conservative $2N(\partial_T U,\partial_T U)$ displayed above.
Finally $C_2\in H^{1/2}$ because $\partial_T h\in H^{11/2}$, and
$|\langle C_2,(B\Phi)_X\rangle|\le C\|C_2\|_{H^{1/2}}\|\Phi\|_V$.
The first-row source has only $\partial_T U\in H,\partial_T U\in V,U\in V$ and strong $\partial_T h$ inputs,
so $F_1\in L^2V^*$ with a vanishing bound.

In detail, the direction $\partial_T h\in H^{11/2}$ gives
$DR[E_\eps\partial_T h]\in W^{1,\infty}$. For the form estimates use
H\"older exponents $(2,4,4)$ on $\nabla E_\eps Bv$, the velocity and
test, moving the $L^2$ position with the derivative. Thus
\begin{align*}
 |a_h'[\partial_T h](v,\Phi)|&\le C_M\|v\|_V\|\Phi\|_V,\\
 |\mathcal N_h'[\partial_T h](v,z;\Phi)|
 &\le C_M\|v\|_V\|z\|_V\|\Phi\|_V .
\end{align*}
In \eqref{pt:conservative-parent} the fixed fluxes leave $q_a,\Gamma_a$
unchanged under shape differentiation. The two integrations in
Lemma~\ref{bpt:mass-transport} therefore also give
\begin{align*}
 &\|\mathcal N_h'[\partial_T h](\partial_T U,U)\|_{V^*}
 +\|\mathcal N_h'[\partial_T h](U,\partial_T U)\|_{V^*}\\
 &\qquad\le C_{\eps,{\rm geom}}\|\partial_T h\|_{H^{11/2}}
                 \|U\|_{H^2}\|\partial_T U\|_H .
\end{align*}
We may take $A_2=C_M(1+\|\partial_T U\|_V)$ and
$\rho_2=P(M)(1+\|\partial_T U\|_V)$ after enlarging the bounds.
Combining
the full row-two finite source list gives
\begin{equation}\label{bpt:F2}
 \|F_2\|_{V^*}\le A_2(T)e_2+\rho_2(T),
 \quad A_2,\rho_2\in L^2(I),
 \quad \|A_2\|_{L^2}\le C_M,\quad\|\rho_2\|_{L^2}\le P(M).
\end{equation}
Also $\|F_1\|_{L^2V^*}\le P(M)$ from the bounded input.

The exact capillary cross identity now has source work
\[
 C(A_2e_2+\rho_2)(d_2+e_2)
 \le\nu d_2^2+C_\nu(1+A_2^2)e_2^2+C_\nu \rho_2^2.
\]
Estimate \eqref{posterior:response-rate} bounds the lift rate from
$H^{3/2}$ to $V$; its work is $C_M\lambda\sqrt\alpha e_2d_2$, treated
by the separately allocated Young allowance. Consequently
\[
 Y_2'+c d_2^2\le C(1+A_2^2)e_2^2+C \rho_2^2.
\]
Use the same preceding-row cutoff test $\sigma \partial_T^2 U$, $\sigma =T-a$, and
the same estimate for the positive surface term
$\sigma \|\partial_T^{2} h\|_{H^1}^2\le\nu \sigma ^2d_2^2+C_\nu\|\partial_T U\|_V^2$.
Its upper cross endpoint uses the known $\partial_T h$ norm in $H^{3/2}$.
The integrated Gronwall argument therefore yields
\begin{equation}\label{bpt:stage-two}
 \sup_{[a+\Delta/2,T_f]}e_2
  +\|d_2\|_{L^2([a+\Delta/2,T_f])}\le P(M).
\end{equation}
No initial value of $\partial_T^2 U$ or $\partial_T^{2} h$ enters this inequality.

\subsection{One additional spatial derivative supplies the next curvature}

From \eqref{bpt:shape-two} and \eqref{bpt:stage-two},
$\partial_T U\in H^2,\partial_T w^{\rm anc}\in H^2,\partial_T p^{\rm anc}\in H^1,\partial_T^{2} h\in H^{3/2}$ are pointwise bounded
by $P(M)$ on the new window. Applying the original Stokes row
through spatial order four gives $\|w^{\rm anc}\|_{H^4}+\|p^{\rm anc}\|_{H^3}\le P(M)$ there.
The current first-order material terms are interpolated between
the known full $H^2$ and target $H^4$ norms; their coefficients
depend on $M$ but need not be small.
For clarity, with $W_k=\|w^{\rm anc}\|_{H^k}$, the current convection has
\[
 \|w^{\rm anc}\cdot\nabla_{\varphi^{\rm anc}} w^{\rm anc}\|_{H^2}
   \le C_{\rm geom}(W_2W_3+W_2^{3/2}W_3^{1/2}+W_2^2),
 \qquad W_3\le C W_2^{1/2}W_4^{1/2}.
\]
The highest product uses $w^{\rm anc}\in L^\infty$ and $D^3w^{\rm anc}\in L^2$; the middle
product uses $Dw^{\rm anc}\in L^4$ and $D^2w^{\rm anc}\in L^4$, with
$\|D^2w^{\rm anc}\|_4\le C W_2^{1/2}W_3^{1/2}$.
The powers of $W_4$ are $1/2$ and $1/4$. Young's inequality
therefore applies for every bounded $M$, with a remainder
controlled by $P(M)$.

\begin{lemma}[An integrated curvature supply for row three]
\label{bpt:curvature-supply}
On $J=[a+\Delta/2,T_f]$,
\begin{equation}\label{bpt:curvature-L2}
 \|\partial_T U\|_{L^2(J;H^3)}+\|\partial_T w^{\rm anc}\|_{L^2(J;H^3)}
       +\|\partial_T p^{\rm anc}\|_{L^2(J;H^2)}+\|\partial_T^{2} h\|_{L^2(J;H^{5/2})}
       \le P(M).
\end{equation}
\end{lemma}
\begin{proof}
Apply the same row $\ell=1$ in \eqref{bpt:stokes}, now with
spatial target $k=3$. Its targets are body $H^1$, divergence
$H^2$, and complete traction $H^{3/2}$. The next acceleration
obeys the actual product estimate
\[
 \|\partial_T^{2} w^{\rm anc}\|_{H^1}\le C_M\|\partial_T^2 U\|_V+P(M).
\]
Indeed in $R'[\partial_T^{2} h]z_U$ the differentiated coefficient is
$\nabla^2E \partial_T^{2} h\in L^2$, multiplied by $U\in H^4\subset
W^{1,\infty}$; the other placement is
$\nabla E \partial_T^{2} h\in L^4$ times $\nabla U\in L^4$.
The remaining $R^{(1)}\partial_T z_U$ and $R''[\partial_T h,\partial_T h]z_U$ terms have
strong $\partial_T h$ coefficients and pointwise $\partial_T U\in H^2,U\in H^4$ inputs.

The connection $(\partial_T^2\varphi^{\rm anc})D_2w^{\rm anc}$ has body $H^1$ because
$E \partial_T^{2} h\in H^2$, while $w^{\rm anc}\in H^4$ is already known.
Every $\partial_T h$ elliptic, divergence or connection coefficient is
strong enough for the displayed targets. The complete top traction
contains only $\partial_T h$, the normal $\partial_T n$, and the base stress
$(Dw^{\rm anc},p^{\rm anc})|_1\in H^{5/2}$; it therefore lies in $H^{3/2}$ without
using $\partial_T^{2} h\in H^{5/2}$. Current $\partial_T w^{\rm anc}$ first derivatives are bounded
from its already known $H^2$ norm, or absorbed below the $H^3$
target. The Stokes estimate gives the pointwise bound
\begin{equation}\label{s6:pointwise-stokes}
 \|\partial_T U\|_{H^3}+\|\partial_T w^{\rm anc}\|_{H^3}+\|\partial_T p^{\rm anc}\|_{H^2}
          \le C_M\|\partial_T^2 U\|_V+P(M).
\end{equation}
Square and integrate; $\partial_T^2 U\in L^2V$ was obtained in
\eqref{bpt:stage-two}. The curvature datum in
\eqref{bpt:curvature-L2} follows from the trace $\partial_T^{2} h=B\partial_T U$:
the recovered $H^3$ norm of $\partial_T U$ gives $\partial_T^{2} h\in H^{5/2}$.
\end{proof}

\begin{lemma}[A Stokes estimate for the second time derivative]
\label{bpt:preceding-three}
For almost every $T\in J$,
\begin{equation}\label{bpt:shape-three}
 \|\partial_T^2 U\|_{H^2}+\|\partial_T^{2} w^{\rm anc}\|_{H^2}+\|\partial_T^{2} p^{\rm anc}\|_{H^1}
       +\|\partial_T^{3} h\|_{H^{3/2}}
       \le C_Me_3+f_*(T),
 \quad \|f_*\|_{L^2(J)}\le P(M).
\end{equation}
\end{lemma}
\begin{proof}
The next Cartesian acceleration is
$\partial_T^{3} w^{\rm anc}=R\partial_T^3 z_U+3R^{(1)}\partial_T^2 z_U+3R^{(2)}\partial_T z_U+R^{(3)}z_U$.
Only the single direction $R'[\partial_T^{3} h]z_U$ is new; its mass bound is
$C\|\partial_T^{3} h\|_{H^1}\|U\|_{H^2}\le C_Me_3$.
Every $\partial_T^{2} h$ direction uses its already bounded $H^{3/2}$ norm,
$\partial_T U\in H^2$, and $U\in H^4$. Thus
$\|\partial_T^{3} w^{\rm anc}\|_2\le C_Me_3+P(M)$.

Use \eqref{bpt:stokes} at $(\ell,k)=(2,2)$. All the
binomial and multinomial partitions are retained in
\eqref{bpt:stokes-body}; their endpoint allocations are:
\[
 \begin{array}{c|l}
 \hbox{source}&\hbox{allocation}\\\hline
 (\partial_T^3\varphi^{\rm anc})D_2w^{\rm anc}&E\partial_T^{3} h\in H^{3/2}\subset L^\infty,\quad w^{\rm anc}\in H^4
                                      \quad(C_Me_3)\\
 (\partial_T^2\varphi^{\rm anc})D_2\partial_T w^{\rm anc}& E\partial_T^2h\in H^2,\quad \partial_Tw^{\rm anc}\in H^2\\
 (\partial_T^2\varphi^{\rm anc})D_2^{(1)}w^{\rm anc}
 & E\partial_T^2h\in H^2,\quad w^{\rm anc}\in H^4\\
 \Delta^{(2)}w^{\rm anc},\ D^{(2)}p^{\rm anc}
                   &\nabla^2E\partial_T^{2} h\in L^2,\ \nabla E\partial_T^{2} h\in L^4,
                                 \quad w^{\rm anc}\in H^4,p^{\rm anc}\in H^3\\
 \Delta^{(1)}\partial_T w^{\rm anc},\ D^{(1)}\partial_T p^{\rm anc}
                   &\partial_T h\in H^{11/2},\quad \partial_T w^{\rm anc}\in H^2,\partial_T p^{\rm anc}\in H^1\\
 \hbox{middle material products}&\partial_T w^{\rm anc}\in H^2,\quad \partial_T h\in H^{11/2},
                                        \quad \partial_T^{2} h\in H^{3/2}\\
 g_2&\partial_T h\in H^{11/2},\quad \partial_T w^{\rm anc}\in H^2;
                      \quad E\partial_T^{2} h\in H^2,\quad w^{\rm anc}\in H^4\\
 \hbox{non-curvature }t_2& \partial_T^{2} n\in H^{1/2},\quad
                           (Dw^{\rm anc},p^{\rm anc})|_1\in H^{5/2};\\
 &                      \quad \partial_T n\in H^{9/2},\quad
                           (D\partial_T w^{\rm anc},\partial_T p^{\rm anc})|_1\in H^{1/2}\\
 \hbox{principal curvature }t_2&\partial_T^{2} h\in H^{5/2}.
 \end{array}
\]
First-geometry products in the divergence have the required $H^1$
norm because $E\partial_T^{2} h\in H^2$ multiplies the known $Dw^{\rm anc}\in H^3$;
test-side and input-side traction derivatives are both in the
non-curvature row. The $(\partial_T h)^2$ pieces are strong coefficient
products. For the last row it suffices to use the bound
$\partial_T^2h\in L^2H^{5/2}$ from \eqref{bpt:curvature-L2}. The current
$\partial_T^{2} w^{\rm anc}$ material and chart-velocity terms have only one spatial
derivative and are absorbed by interpolation below $H^2$, using
the already bounded $\partial_T^{2} w^{\rm anc}\in L^2$ norm and known base coefficients.
Hence
\[
 \|\partial_T^{2} w^{\rm anc}\|_{H^2}+\|\partial_T^{2} p^{\rm anc}\|_{H^1}+\|\partial_T^2 U\|_{H^2}
       \le C_Me_3+C_M\|\partial_T^{2} h\|_{H^{5/2}}+P(M).
\]
The Piola conversion here uses $\partial_T^{2} h\in H^{5/2}$, which is permitted
in the integrated forcing. In particular derivatives of
$R'[\partial_T^{2} h]z_U$ through order two require
$E\partial_T^{2} h\in H^3$, exactly this supplied norm. Finally $\partial_T^{3} h=B\partial_T^2 U$
gives the asserted $H^{3/2}$ estimate. Taking
$f_*=C_M\|\partial_T^{2} h\|_{H^{5/2}}+P(M)$ proves the lemma.
\end{proof}

\subsection{The third cutoff and the final height-chart conclusion}\label{s6:third-stage}

In the exact third-row source keep the fourteen inertia partitions and all mass, viscous and curvature partitions of \eqref{pt:all-sources}. The top-current velocity products and the highest shape directions satisfy
\begin{align*}
 \|N(\partial_T^3 U,U)+N(U,\partial_T^3 U)\|_{V^*}&\le C_Me_3,\\
 \|a'[\partial_T^{3} h](U,\cdot)\|_{V^*}
       +\|N'[\partial_T^{3} h](U,U)\|_{V^*}
          &\le C_M\|\partial_T^{3} h\|_{H^{3/2}}
           \le C_Me_3+C_Mf_*.
\end{align*}
The remaining mass, viscosity, inertia and curvature terms are estimated as follows: the current mass
direction $M'[\partial_T^{3} h]\partial_T U$ is $C_Me_3$; the middle conservative
boundary is $\partial_T^{3} h\in H^1$ times the already bounded $\partial_T U\in V$; the
$\partial_T^{2} h$ shapes use pointwise $\partial_T^{2} h\in H^{3/2},\partial_T U\in H^2$; and the only
previously differentiated velocity which is merely time-integrable
is $\partial_T^2 U\in V$. In particular the new algebraic bound for $\partial_T^2 U\in H^2$
is not substituted into a second current factor. The curvature
remainder $C_3$ uses only pointwise $\partial_T^{2} h\in H^{3/2}$ and strong
$\partial_T h$. 
For the two orders of the inputs in the terms with direction
$\partial_T^2 h$, polarize the diagonal bound
\eqref{pt:shape-bounds} for their sum, using the pointwise
$H^2$ bounds on both $U$ and $\partial_T U$. Hence
\[
 \|F_3\|_{V^*}\le A_3(T)e_3+\rho_3(T),\qquad
 \|A_3\|_{L^2(J)}\le C_M,\quad\|\rho_3\|_{L^2(J)}\le P(M).
\]
Use the capillary cross energy and preceding-row cutoff at
$a+\Delta/2$. The preceding source $F_2$ belongs to
$L^2V^*$ by \eqref{bpt:F2} and the bounded $e_2$.
The upper cutoff endpoint uses the bounded $\partial_T^2 h$ norm in $H^{3/2}$.
The same Young allocation and integral Gronwall give
\begin{equation}\label{s6:third-cutoff}
 \sup_{[a+\Delta,T_f]}(\|\partial_T^3 U\|_H+\|\partial_T^{3} h\|_{H^1})\le P(M).
\end{equation}
All lower coefficients have entered a finite $L^1$ energy
coefficient.

\begin{lemma}[Instantaneous estimate from the second differentiated equation]
\label{s6:instantaneous}
On $I'=[a+2\Delta,T_f]$ the preceding cutoffs imply
\begin{equation}\label{s6:instantaneous-bound}
 \sup_{I'}\bigl(\|\partial_T^2 U\|_V+\|\partial_T U\|_{H^3}
          +\|\partial_T^{2} h\|_{H^{5/2}}+\|\partial_T^2 U\|_{H^2}
          +\|\partial_T^{2} w^{\rm anc}\|_{H^2}+\|\partial_T^{2} p^{\rm anc}\|_{H^1}\bigr)\le P(M).
\end{equation}
\end{lemma}
\begin{proof}
Return to \eqref{pt:row} at $j=2$. Its integrated source estimate
\eqref{bpt:F2} alone does not suffice. We now have pointwise bounds
by $P(M)$ on $U$ in $H^4$, $\partial_T U$ in $H^2$, $\partial_T^2 U$ in $H$,
$\partial_T h$ in $H^{11/2}$ and $\partial_T^{2} h$ in $H^{3/2}$ by
\eqref{bpt:base}, \eqref{bpt:shape-two}, \eqref{bpt:stage-two}
and the order-four recovery. Apply these to \eqref{pt:all-sources}
with a test of unit $V$ norm. The mass terms are bounded by
\[
 C_M\bigl(\|\partial_T^2 U\|_H+(1+\|\partial_T^{2} h\|_{H^1})\|\partial_T U\|_{H^2}\bigr).
\]
Indeed $M'[\partial_T h]$ has bounded coefficients, and
$M'[\partial_T^{2} h]$ needs just $\nabla E_\eps \partial_T^{2} h$ in $L^2$ with $\partial_T U$
bounded. The two viscosity terms with $\partial_T h$ derivatives use
$\|\partial_T U\|_{H^2}+\|U\|_{H^4}$. For the single $\partial_T^{2} h$ directions
\eqref{pt:shape-bounds} gives
\[
 \|a'[\partial_T^{2} h](U,\cdot)\|_{V^*}+\|N'[\partial_T^{2} h](U,U)\|_{V^*}
 \le C_{\rm geom}\|\partial_T^{2} h\|_{H^{3/2}}\bigl(\|U\|_{H^2}+\|U\|_{H^2}^2\bigr).
\]
The two extreme velocity products in $N^{(2)}$ are bounded by
$C_M\|\partial_T^2 U\|_H$ by Lemma~\ref{bpt:mass-transport}. The middle
product in \eqref{pt:middle-uses} is at most
$C_M\|\partial_T U\|_V(\|\partial_T U\|_H+\|\partial_T^{2} h\|_{H^1})$. The other three
terms have one or two $\partial_T h$ directions and use only
$C_M(\|U\|_{H^4}^2+\|U\|_{H^4}\|\partial_T U\|_{H^2})$.
Finally $C_2=f_\eps''(\partial_X h)(\partial_X\partial_T h)^2$ is bounded in $H^{1/2}$
by $C_M\|\partial_T h\|_{H^{11/2}}^2$. This gives
$\|F_2(T)\|_{V^*}\le P(M)$ pointwise without using $\|\partial_T^2 U\|_V$.

At almost every time the strong solution permits the
test $\Phi=\partial_T^2 U$. The surface term is the pairing of
$f_\eps'(\partial_X h)(\partial_X\partial_T^{2} h)\in H^{1/2}$ with $(B\partial_T^2 U)_X\in H^{-1/2}$.
Coercivity and \eqref{s6:third-cutoff} give
\begin{equation}\label{s6:instantaneous-test}
 \begin{aligned}
 c_{\rm geom}\|\partial_T^2 U\|_V^2
 &\le\bigl(\|F_2\|_{V^*}+C_{\rm geom}\alpha\|\partial_T^3 U\|_H+
                        C_{\rm geom}\|\partial_T^{2} h\|_{H^{3/2}}\bigr)\|\partial_T^2 U\|_V\\
 &\le P(M)\|\partial_T^2 U\|_V .
 \end{aligned}
\end{equation}
Now \eqref{s6:pointwise-stokes} gives $\partial_T U\in H^3$ and
$\partial_T^{2} h=B\partial_T U\in H^{5/2}$ pointwise. Substitution in
\eqref{bpt:shape-three} bounds $f_*$ pointwise and gives the last
three terms in \eqref{s6:instantaneous-bound}. Strong continuity
on compact subintervals extends these bounds to every time in the
interval under consideration. Neither cutoff nor this test uses a high initial
norm, and all remainders vanish at rest.
\end{proof}

The curvature datum is now pointwise. We perform the finite
full-traction recovery in the following order:
\begin{equation}\label{s6:spatial-descent} (\ell,k)=(2,2),\quad(1,3),(1,4),\quad(0,5),(0,6).\end{equation}
All the differentiated strong equations and time jets in this
descent are still in the anchored chart. The complete Stokes
equations are obtained by moving the next anchored Cartesian
acceleration to the body source,
retaining
\[\begin{aligned}
 & -\Delta_{\varphi^{\rm anc}} \partial_T^\ell w^{\rm anc}+\nabla_{\varphi^{\rm anc}} \partial_T^\ell p^{\rm anc}=G_\ell,
 \quad \operatorname{div}_{\varphi^{\rm anc}} \partial_T^\ell w^{\rm anc}=g_\ell,\\
 & \quad(\mathbb D_{\varphi^{\rm anc}} \partial_T^\ell w^{\rm anc}-\partial_T^\ell p^{\rm anc} I)n=t_\ell,
 \quad \partial_T^\ell w^{\rm anc}|_0=0.
\end{aligned}\]
Here $G_\ell$ includes the full Leibniz derivatives of
$\alpha\{(\partial_T\varphi^{\rm anc})D_2w^{\rm anc}-\varepsilon^{-1}w^{\rm anc}\cdot\nabla_{\varphi^{\rm anc}} w^{\rm anc}\}$
and of the two elliptic coefficients; $g_\ell$ is the complete
coefficient commutator of divergence; and $t_\ell$ is the complete
traction derivative, including the derivatives of $n$ and of
$\kappa_\varepsilon/\varepsilon$. Two-factor commutators use
$\binom{\ell}{b}$, while the three-factor products retain
$\ell!/(a!b!c!)$. These are the equations used
in the full differentiated system \eqref{bpt:stokes-body}, now with the
following spatial targets:
\[
 \begin{array}{c|c|c|c}
 (\ell,k)&\hbox{next acceleration}&\hbox{principal curvature}
                         &\hbox{highest connection}\\\hline
 (2,2)&\partial_T^{3} w^{\rm anc}\in L^2&\partial_T^{2} h\in H^{5/2}
                         &\partial_T^{3} h\in H^1\\
(1,3)&\partial_T^{2} w^{\rm anc}\in H^1&\partial_T h\in H^{7/2}&\partial_T^{2} h\in H^{3/2}\\
 (1,4)&\partial_T^{2} w^{\rm anc}\in H^2&\partial_T h\in H^{11/2}\subset H^{9/2}
                         &\partial_T^{2} h\in H^{5/2}\\
(0,5)&\partial_T w^{\rm anc}\in H^3&h\in H^{11/2}&\partial_T h\in H^{11/2}\\
 (0,6)&\partial_T w^{\rm anc}\in H^4&h\in H^7\subset H^{13/2}
                         &\partial_T h\in H^{11/2}.
 \end{array}
\]
For the first row $E\partial_T^{3} h\in H^{3/2}\subset L^\infty$ and
$\nabla E\partial_T^{3} h\in L^4$ multiply the already recovered $w^{\rm anc}\in H^4$;
they are body terms, not independently traced traction. The
$(1,1)$ products use $\partial_T w^{\rm anc}\in H^2,\partial_T p^{\rm anc}\in H^1$ and strong $\partial_T h$;
the $(2,0)$ products use $\partial_T^{2} h\in H^{5/2}$ and $w^{\rm anc}\in H^4,p^{\rm anc}\in H^3$.
They are respectively in $L^2,H^1,H^{1/2}$ for the body,
divergence and top traction targets. At $(1,4)$ the corresponding
targets are $H^2,H^3,H^{5/2}$, supplied by the preceding row,
$w^{\rm anc}\in H^4,p^{\rm anc}\in H^3$, and the displayed $\partial_T h,\partial_T^{2} h$. In this row the only
$\partial_T^{2} h$ term is the body product $(E_\eps \partial_T^{2} h)D_2w^{\rm anc}$. Both factors
belong to $H^3$, sufficient for the $H^2$ target, while the
traction uses only $\partial_T h$ and the base graph. The $(1,3)$ estimate
has already been obtained in \eqref{s6:pointwise-stokes}.
At $(0,5)$ use the preceding $H^3$ acceleration and the known
$H^4$ base solution; at $(0,6)$ use the $H^4$ acceleration and the
just recovered $H^5$ solution. For $s=5,6$ the product bounds are
\begin{align*}
 \|w^{\rm anc}\cdot\nabla_{\varphi^{\rm anc}} w^{\rm anc}\|_{H^{s-2}}
 &\le C_{\rm geom}\|w^{\rm anc}\|_{H^{s-1}}^2,\\
 \|(\partial_T\varphi^{\rm anc})D_2 w^{\rm anc}\|_{H^{s-2}}
 &\le C_{\rm geom}\|\partial_T h\|_{H^{11/2}}\|w^{\rm anc}\|_{H^{s-1}} .
\end{align*}
The static coefficients are controlled by the $H^7$ graph.

To use Proposition~\ref{pc:stokes-low} at the higher spatial orders,
fix the time in \eqref{bpt:stokes}. Compose the Cartesian velocity
and pressure in this row and the already computed volume and divergence
data with $\Theta=F_{\varphi^{\rm anc}}^{-1}\circ\Psi_h$ from
Lemma~\ref{s6:coordinate-comparison}. The Cartesian differential
operators are then those in the height chart. The boundary traces,
the horizontal variable and the physical traction are unchanged.
The estimate \eqref{s6:composition-six} and its inverse bound the
compositions through order six, in particular at the data orders
$k-2,k-1$ and the solution orders $k,k-1$. We may therefore apply
\eqref{pc:stokes-low-est} and compose back. No time derivative acts
on $\Theta$ in this spatial step. This proves the stated recovery
from \eqref{bpt:input} and the preceding cutoff bounds.
All sources vanish at flat physical rest, and each interpolation
has a vanishing remainder. Combining the two cutoff estimates,
Lemma~\ref{s6:instantaneous} and these five Stokes
recoveries gives the anchored spatial estimate
\[
 \|w^{\rm anc}(T)\|_{H^6}\le P_{\varepsilon,\Delta,{\rm geom}}(M)
 \qquad(T\in I').
\]
At each fixed time, compose with the map between the anchored and
height charts. The existing spatial coordinate estimate, using
$h\in H^7$ and the fixed allowed chart class including the anchor
$h_0$, gives
\[
 \|w(T)\|_{H^6}
       \le C_{\rm geom}\|w^{\rm anc}(T)\|_{H^6}.
\]
Only spatial derivatives are used in this conversion. Thus the
height-chart low spatial quantity
$L_6=\|h-\bar h\|_{H^7}+\|w\|_{H^6}$
is bounded by a continuous function of $M$ which vanishes at zero.
Apply Lemma~\ref{pc:low-chain} to the
actual solution in height coordinates. Its pressure Poisson
problem, complete normal traction, bottom conormal and momentum
equations generate the actual height-chart chain
\[
 (w,\partial_T w,\partial_T^{2} w,\partial_T^{3} w)\in H^6\times H^4\times H^2\times L^2,
 \qquad(p,\partial_T p,\partial_T^{2} p)\in H^5\times H^3\times H^1,
\]
with the same vanishing dependence on $L_6$. This proves
\eqref{s6:bounded-low-output} without comparing any anchored ordinary time jet
with a height-chart ordinary time jet.

Every forcing displayed above contains a positive solution or
height factor. The first Stokes interpolation and each subsequent
algebraic recovery have a vanishing remainder. The finite Gronwall
factors are continuous functions of $M$, while their right sides
vanish at zero. The final function can therefore be chosen finite,
continuous, nondecreasing, and with $P(0)=0$. This proves the
assertion on the given strong solution interval.
All cutoff integrals have length at most $4\Delta$. The two
bounds are effective from $a+\Delta/2$ and $a+\Delta$ respectively.
The instantaneous test is available on the latter interval, hence
on $[a+2\Delta,T_f]$. The constants stay uniform as $T_f$ increases
to a right-open endpoint under uniform lower and geometric bounds.

\subsection{Pressure before acceleration}\label{s6:pressure-before}
In this subsection the coordinates are the height map. Write
$\mathcal D_1=\eps\partial_X-\eps Y(\partial_X h)h^{-1}\partial_Y$,
$\mathcal D_2=h^{-1}\partial_Y$, $n=(-\eps \partial_X h,1)$, and
$\mathcal D_i=\sum_{e=X,Y}d_i^e\partial_e$.
The actual equations are \eqref{a6:raw-system}.

\begin{lemma}[Pressure determined by velocity and geometry]
\label{pc:pressure-parent}
For a solution of \eqref{a6:raw-system}, put
\[
 M^{\rm pr}=h\begin{pmatrix}
 \varepsilon^2&-\varepsilon^2Y\partial_X h/h\\
 -\varepsilon^2Y\partial_X h/h&(1+\varepsilon^2Y^2(\partial_X h)^2)/h^2
 \end{pmatrix},\qquad
 F=-\alpha\varepsilon^{-1}\sum_{i,j=1}^2(\mathcal D_iw^j)(\mathcal D_jw^i).
\]
The pressure is the solution of the scalar mixed problem
\begin{equation}\label{pc:pressure-problem}
\begin{cases}
 \partial_a((M^{\rm pr})^{ab}\partial_b p)=hF,&0<Y<1,\\
 p=d:=\displaystyle\frac{n\cdot\mathbb D_h w\,n}{|n|^2}
                    -\varepsilon^{-1}\kappa_\varepsilon,&Y=1,\\
 -(M^{\rm pr})^{Yb}\partial_b p=b_{\rm bot}:=
              \varepsilon\partial_X(h^{-1}\partial_Yw^1),&Y=0.
\end{cases}
\end{equation}
In particular the bottom datum is meaningful in $H^{-1/2}$ when
$w\in H^2$.  No trace of $\Delta_h w$ is needed for that assertion.
\end{lemma}
\begin{proof}
In physical coordinates, divergence of momentum gives
$\Delta p=-\alpha\varepsilon^{-1}\partial_iw^j\partial_jw^i$.
The physical time derivative has zero divergence because the physical
velocity is divergence free. Pulling back this identity and using
$\Delta_h p=h^{-1}\partial_a((M^{\rm pr})^{ab}\partial_b p)$ proves the
interior equation. Taking the scalar product of the complete traction
with $n/|n|^2$ gives the top equation, with the displayed minus sign
before curvature.

The bottom is stationary.  There $w=0$, the physical time derivative
vanishes, and the convective term vanishes.  The normal component of
momentum gives $\mathcal D_2p=\Delta_h w^2$.  In physical coordinates the
zero trace of $w^2$ and divergence give
\[
 \Delta w^2|_{y=0}=\partial_y^2w^2|_{y=0}
       =-\partial_x\partial_yw^1|_{y=0}.
\]
Consequently
$-h^{-1}\partial_Yp=\varepsilon\partial_X(h^{-1}\partial_Yw^1)$.
At $Y=0$, $(M^{\rm pr})^{YX}=0$ and $(M^{\rm pr})^{YY}=h^{-1}$, so this is exactly the
last line of \eqref{pc:pressure-problem}.  Finally
\[
 \|b_{\rm bot}\|_{H^{-1/2}}
 \le C_{\varepsilon,h}\|\partial_Yw^1|_0\|_{H^{1/2}}
 \le C_{\varepsilon,h}\|w\|_{H^2}.
\]
This proves both the identity and the endpoint interpretation.
\end{proof}

The time derivatives of this scalar problem must retain the conormal
commutator.  Write
\[
 (C_\ell^{\rm pr})^a=\sum_{b=1}^\ell\binom{\ell}{b}
                (\partial_T^b(M^{\rm pr})^{ac})\partial_c \partial_T^{\ell-b} p.
\]
The exact equations are
\begin{equation}\label{pc:pressure-jets}
\begin{cases}
 \partial_a((M^{\rm pr})^{ab}\partial_b \partial_T^\ell p)
       =\partial_T^\ell(hF)-\partial_a (C_\ell^{\rm pr})^a,\\
 \partial_T^\ell p=\partial_T^\ell d\quad(Y=1),\\
 -(M^{\rm pr})^{Yb}\partial_b \partial_T^\ell p
       =\partial_T^\ell b_{\rm bot}+(C_\ell^{\rm pr})^Y\quad(Y=0).
\end{cases}
\end{equation}

Equivalently, the combined flux satisfies
\[
 J_\ell^{\rm pr}=M^{\rm pr}\nabla\partial_T^\ell p+C_\ell^{\rm pr},
 \quad\operatorname{div}J_\ell^{\rm pr}=\partial_T^\ell(hF),\qquad
 -(J_\ell^{\rm pr})^Y|_0=\partial_T^\ell b_{\rm bot}.
\]
At $\ell=2$ only this combined conormal is used. For $q|_1=0$ the
weak identity is
\begin{equation}\label{pc:pressure-weak}
 \int M^{\rm pr}\nabla \partial_T^\ell p\cdot\nabla q
 =-\int\partial_T^\ell(hF)q-\int C_\ell^{\rm pr}\cdot\nabla q
                  +\langle\partial_T^\ell b_{\rm bot},q|_0\rangle.
\end{equation}
The signs follow by applying the outward conormal at the bottom.

\begin{lemma}[A low spatial norm supplies a finite low time chain]
\label{pc:low-chain}
Let $h\ge c>0$ and set
\[
 L_6=\|h-\bar h\|_{H^7(\mathbb T)}+\|w\|_{H^6(\mathcal S)}.
\]
On an actual strong solution, the following norms are bounded by a
continuous nondecreasing function $P_{\varepsilon,c,\bar h}(L_6)$,
where $P_{\varepsilon,c,\bar h}(0)=0$:
\begin{equation}\label{pc:chain-table}
\begin{array}{c|ccc}
 \ell& \partial_T^\ell w&\partial_T^\ell p&\partial_T^{\ell+1} h\\\hline
 0&H^6&H^5&H^{11/2}\\
 1&H^4&H^3&H^{7/2}\\
 2&H^2&H^1&H^{3/2}\\
 3&L^2&\text{--}&\text{--}.
\end{array}
\end{equation}
Thus the quantity $K_6^{\rm low}$ in \eqref{pc:K6}, including the equivalent Piola norms for time derivatives of order at least one, satisfies
$K_6^{\rm low}-1\le P_{\varepsilon,c,\bar h}(L_6)$.
The function is independent of the additional $H^8$ velocity norm.
\end{lemma}
\begin{proof}
For the scalar problem at orders $s=1,3,5$, use the mixed elliptic
estimate
\begin{equation}\label{pc:scalar-reception}
 \|q\|_{H^s}\le C_{\varepsilon,c,\|h\|_{H^7}}
 \bigl(\|f\|_{H^{s-2}}+\|A\|_{H^{s-1}}
       +\|d_q\|_{H^{s-1/2}}+\|b_q\|_{H^{s-3/2}}\bigr)
\end{equation}
for $\operatorname{div}(M^{\rm pr}\nabla q)=f-\operatorname{div}A$,
top value $d_q$, and bottom conormal $b_q+A^Y$.
At $s=1$ we take $H^{-1}$ here to be the dual of
$\{z\in H^1:z|_{Y=1}=0\}$ and use the weak equation for the combined
volume and conormal terms.
The determinant of $M^{\rm pr}$ is $\eps^2$. The lower
thickness bound and $H^7$ graph bound give uniform ellipticity and
$W^{4,\infty}$ coefficients for fixed $\eps$. Lift the top value,
then use coercivity and the top-zero Poincar\'e inequality. For $s=3,5$
take $s-1$ horizontal difference quotients in the weak equation,
transferring one derivative to the test in the volume pairing.
The coefficient commutators cost at most $\|q\|_{H^{s-1}}$, controlled
inductively. This gives all order-$s$ derivatives with at most one
normal derivative. Solve the equation for
$(M^{\rm pr})^{YY}\partial_{YY}q$; after applying $s-2$ derivatives,
each remaining principal term has fewer normal derivatives.
Proceed in increasing normal order. The two boundaries are disjoint,
so this proves \eqref{pc:scalar-reception} without corner terms.

First $F\in H^3$, $d\in H^{9/2}$ and $b_{\rm bot}\in H^{7/2}$.
For example,
\[
 \|\nabla_h w\,\nabla_h w\|_{H^3}
 \le C_h\|w\|_{H^4}\|w\|_{H^6},\qquad
 \|b_{\rm bot}\|_{H^{7/2}}\le C_h\|w\|_{H^6}.
\]
The scalar estimate gives $p\in H^5$. Read the next two equations
from the bottom up: determine the height rate before the acceleration.
\begin{align}\label{pc:first-time}
 \partial_T w&=Y\partial_T h\mathcal D_2w-\varepsilon^{-1}w\cdot\nabla_h w
                         +\alpha^{-1}(\Delta_h w-\nabla_h p),\\
\label{e:first-kinematic}
 \partial_T h&=\varepsilon^{-1}n\cdot w|_1.
\end{align}
Their targets are respectively $H^4$ and $H^{11/2}$.

Next differentiate \eqref{pc:pressure-problem} once.  The coefficient
term is exactly $C_1^{\rm pr}=(\partial_T M^{\rm pr})\nabla p$. Its $H^2$ norm is finite from
$\partial_T h\in H^{11/2}$ and $p\in H^5$. The differentiated volume density
uses $\nabla \partial_T w\nabla w$, coefficient rates, and $(\partial_T h)F$; it is in
$H^1$.  The differentiated top value is
\[
 \partial_T d=c_j^e\partial_e(\partial_T w)^j+(\partial_T c_j^e)\partial_e w^j
                         -\varepsilon^{-1}\partial_T\kappa_\varepsilon,
 \qquad
 c_j^e=2|n|^{-2}\sum_i n_i n_jd_i^e.
\]
It belongs to $H^{5/2}$, while
$\partial_T b_{\rm bot}=\varepsilon\partial_X\partial_T(h^{-1}\partial_Yw^1)$ belongs to
$H^{3/2}$. The scalar estimate gives $\partial_T p\in H^3$.
Differentiate \eqref{pc:first-time} and \eqref{e:first-kinematic} once. The momentum products use
$\partial_T^{2} h\mathcal D_2w$, $\partial_T h\partial_T(\mathcal D_2w)$, $\partial_T w\cdot\nabla_h w$,
$w\cdot\partial_T(\nabla_h w)$, and differentiated coefficients in
$\Delta_h w-\nabla_h p$.  Kinematics first gives
\[
 \partial_T^{2} h=\varepsilon^{-1}(n\cdot \partial_T w+\partial_T n\cdot w)|_1\in H^{7/2};
\]
all those products then belong to $H^2$. Thus $\partial_T^{2} w\in H^2$.

At the next pressure row the complete conormal commutator is
$C_2^{\rm pr}=2(\partial_T M^{\rm pr})\nabla \partial_T p+(\partial_T^2 M^{\rm pr})\nabla p$.  It belongs to $L^2$.
The differentiated top datum is
\[
 \partial_T^2 d=c_j^e\partial_e(\partial_T^{2} w)^j
       +2(\partial_T c_j^e)\partial_e(\partial_T w)^j
       +(\partial_T^2 c_j^e)\partial_e w^j
                         -\varepsilon^{-1}\partial_T^2\kappa_\varepsilon
       \in H^{1/2}.
\]
Every summand in
$\partial_T^2 b_{\rm bot}=\varepsilon\partial_X\sum_{a=0}^2\binom{2}{a}
 (\partial_T^ah^{-1})\partial_Y(\partial_T^{2-a} w)^1|_0$
belongs to $H^{-1/2}$: the only endpoint with $\partial_T^{2} w$ uses
$\partial_T^{2} w\in H^2$, as in Lemma~\ref{pc:pressure-parent}.
The volume terms are in $H^{-1}$, with the strongest pair
$\nabla \partial_T w\nabla \partial_T w$ already in $L^2$.
Using \eqref{pc:pressure-weak} gives $\partial_T^{2} p\in H^1$ without tracing
$C_2^{\rm pr}$ separately.  Kinematics yields
\[
 \partial_T^{3} h=\varepsilon^{-1}(n\cdot \partial_T^{2} w+2\partial_T n\cdot \partial_T w+\partial_T^{2} n\cdot w)|_1
          \in H^{3/2}.
\]
Twice differentiating momentum then gives $\partial_T^{3} w\in L^2$; its highest
linear terms are $\alpha^{-1}\Delta_h \partial_T^{2} w$ and
$-\alpha^{-1}\nabla_h \partial_T^{2} p$, and all coefficient products have
the just established norms.

For Piola conversion use the actual finite identity
\[
 \partial_T^\ell z_{\mathcal U}
 =\sum_{a=0}^\ell\binom{\ell}{a}
       (\partial_T^a\mathsf P_h)\partial_T^{\ell-a} w,\qquad
 \mathsf P_h=\begin{pmatrix}h&0\\-\varepsilon Y\partial_X h&1\end{pmatrix}.
\]
For $\ell=1,2,3$ the needed velocity targets are $H^4,H^2,L^2$.
The high coefficient endpoints cost respectively
$\partial_T h\in H^5$, $\partial_T^{2} h\in H^3$ and $\partial_T^{3} h\in H^1$;
\eqref{pc:chain-table} supplies each with a half derivative to spare.
The reverse conversion is obtained by the finite derivative identity
for $\mathsf P_h^{-1}$.  Combining the three pressure estimates, momentum,
kinematics and these Piola products proves the lemma. All terms vanish
at flat rest, which gives $P(0)=0$.
\end{proof}

\subsection{The actual equations in the height chart}\label{a6:raw}

For the remainder of the appendix use $r=8$, $q=4$ and
$\varphi=Yh$, $J=h$, $G=\eps Y\partial_Xh$. The flux
$\mathcal U=(\mathcal P,\mathcal Q)$ of Section~\ref{s6:section}
has $z_{\mathcal U}=(\mathcal P,\eps\mathcal Q)$.
Use $w=\mathsf R_h z_{\mathcal U}$ and the pressure
$p=(\eps/\alpha)p^{\rm phys}\circ\Psi_h$ of
\eqref{s1:pressure-normalization}. Superscripts $w^i$ denote Cartesian
components. Set
\[
 \mathcal D_T=\partial_T-(\partial_T\varphi)\mathcal D_2,\qquad
 n=(-\eps \partial_X h,1),\qquad \kappa_\eps=\partial_Xf_\eps(\partial_X h).
\]
Here $\mathcal D_1=\eps(\partial_X-Y(\partial_X h)h^{-1}\partial_Y)$ and $\mathcal D_2=h^{-1}\partial_Y$, and $p$ is normalized by the complete upper traction.  The exact strong equations corresponding to \eqref{s2:weak-equation} are
\begin{equation}\label{a6:raw-system}
 \begin{cases}
 \alpha\bigl(\mathcal D_Tw+\eps^{-1}w\cdot\nabla_h w\bigr)
               -\Delta_h w+\nabla_h p=0,\qquad
                    \operatorname{div}_h w=0,&\cS,\\
 (\mathbb D_h w-pI)n=(\kappa_\eps/\eps)n,&Y=1,\\
 w=0,&Y=0,\\
 \eps \partial_T h=n\cdot w|_1.&
 \end{cases}
\end{equation}
The factor $\eps^{-1}$ in the normal traction is necessary: pairing it with a reconstructed test $\mathsf R_h z_\Phi$ gives
$\eps^{-1}\kappa_\eps n\cdot \mathsf R_h z_\Phi=\kappa_\eps B\Phi$.
The same identity verifies the kinematic equation.  To check the acceleration, write
$\partial_T w=\mathsf R_h \partial_T z_{\mathcal U}+(\partial_T\mathsf R_h)z_{\mathcal U}$ and use
\[
 J\bigl(\mathcal D_Tw+\eps^{-1}w\cdot\nabla_h w\bigr)
 =J\mathsf R_h \partial_T z_{\mathcal U}+J(\partial_T\mathsf R_h)z_{\mathcal U}
       +\mathcal P\partial_X w+(\mathcal Q-YB\mathcal U)\partial_Y w.
\]
Thus every connection and transport term in \eqref{s2:transport} is retained.  The relative transport vector
\[
 \mathcal A=(\mathcal P,\mathcal Q-YB\mathcal U)
\]
satisfies $\operatorname{div}_{X,Y}\mathcal A=-\partial_T J$ and
$\mathcal A_2|_{0,1}=0$.  There is no transport work at either boundary.

For a vector $v$ write
$\|v\|_{\mathscr H_X^r}^2=\sum_{j=0}^r\|\partial_X^jv\|_{L^2(\cS)}^2$.
\begin{lemma}[Horizontal comparison of Cartesian velocity and flux]\label{a6:raw-comparison}
For positive $h$ in a fixed low geometric class, and horizontal order $r\ge1$, the actual Cartesian field $w=\mathsf R_h z_{\mathcal U}$ satisfies
\begin{align}\label{a6:raw-product}
 \|\mathsf R_h z_{\mathcal U}\|_{\mathscr H_X^r}
 &\le C\|\mathcal U\|_{H_X^r}
   +C_r\|h\|_{H^{r+1}}
                    \|\mathcal U\|_{H_X^1},\\
 \|\mathcal U\|_{H_X^r}
 &\le C\|w\|_{\mathscr H_X^r}
   +C_r\|h\|_{H^{r+1}}
                    \|w\|_{\mathscr H_X^1}.\notag
\end{align}
The constants use a lower bound for $J$ and a fixed low bound for the graph.
\end{lemma}
\begin{proof}
For the highest product, the allocation is
\[
 \|(\partial_X^r\mathsf R_h)z_{\mathcal U}\|_2
 \le \|\partial_X^r\mathsf R_h\|_{L_Y^\infty L_X^2}
       \|z_{\mathcal U}\|_{L_Y^2L_X^\infty}
 \le C_r\|h\|_{H^{r+1}}\|\mathcal U\|_{H_X^1}.
\]

For each fixed $Y$, apply the horizontal product bound
\eqref{s2:tame-product} to $\mathsf R_h$ and $z_{\mathcal U}$. Take
$L_Y^2$ and use \eqref{s2:mixed-embeddings}: the coefficient in
$L_Y^\infty L_X^2$ pairs with the flux in $L_Y^2L_X^\infty$, while
the bounded coefficient multiplies the $r$th flux derivative. The inverse uses
$\mathsf R_h^{-1}=\bigl(\begin{smallmatrix}J&0\\-G&1\end{smallmatrix}\bigr)$ and the same allocations.
At $T=0$, $J=h_0$ and $G=\eps Y\partial_X h_0$, so the data $h_0\in H^{r+1}$ and $\mathcal U(0)\in H_X^r$ suffice for \eqref{a6:raw-product}. Combining the highest product with the internal horizontal product bound proves both comparison inequalities.
\end{proof}

\subsection{The exact differentiated strain and pressure terms}\label{a6:raw-commutators}

For raw Cartesian vectors $u,v$ define
\[
 A_h(u,v)=\frac12\int_\cS J\mathbb D_h u:\mathbb D_h v,
 \qquad
 P_h(p,v)=\int_\cS Jp\operatorname{div}_h v.
\]
Unlike $a_h$ in \eqref{s2:forms}, $A_h$ contains no derivative of $\mathsf R_h$.  All of its coefficients depend only on $(J,G)$.  It is useful to retain their exact tensor form.  Set
\[
 d_1=(\eps,-G/J),\qquad d_2=(0,J^{-1}),\qquad
 (\mathbb D_h u)_{ij}=d_i\cdot\nabla u^j+d_j\cdot\nabla u^i.
\]
For $r\ge1$, differentiation of these formulas produces precisely the finite sums
\begin{align}\label{a6:raw-leibniz}
 \partial_X^r(\mathbb D_h u)_{ij}
 &= (\mathbb D_h\partial_X^ru)_{ij}
 +\sum_{a=1}^r\binom{r}{a}
   \{(\partial_X^ad_i)\cdot\nabla\partial_X^{r-a}u^j
        +(\partial_X^ad_j)\cdot\nabla\partial_X^{r-a}u^i\},\\
 \partial_X^r\operatorname{div}_h u
 &=\operatorname{div}_h\partial_X^ru
 +\sum_{a=1}^r\binom{r}{a}
      (\partial_X^ad_i)\cdot\nabla\partial_X^{r-a}u^i.\notag
\end{align}
The repeated index $i$ in the second line is summed over $1,2$.  In particular a divergence-free velocity has
\begin{equation}\label{a6:raw-divergence}
 \operatorname{div}_h(\partial_X^rw)
 =-\sum_{a=1}^r\binom{r}{a}
       (\partial_X^ad_i)\cdot\nabla\partial_X^{r-a}w^i.
\end{equation}
Therefore $\partial_X^rw$ is an admissible test vanishing at the bottom in the full velocity--pressure weak equation, but is not a divergence-free test.  Its pressure work is exactly
\begin{equation}\label{a6:pressure-work}
 -\int_\cS J(\partial_X^rp)
              \operatorname{div}_h(\partial_X^rw).
\end{equation}
Any high-order energy estimate using raw spatial derivatives must retain \eqref{a6:pressure-work}, together with the coefficient derivatives of $P_h$ and the complete upper traction.

\subsection{Cancellation of the highest coordinate derivative}\label{a6:good-unknown}

\begin{lemma}[Corrected differentiation and exact kinematics]\label{a6:good-identities}
Let $w,p,h$ solve \eqref{a6:raw-system}. For a scalar or Cartesian vector $f$, put
\[
 1\le j\le r,\qquad
 f^{\langle j\rangle}=\partial_X^jf-(\partial_X^j\varphi)\mathcal D_2f.
\]
The subtraction is an Eulerian coordinate correction.  Its differential identity can be checked without an elliptic estimate.  For $i=1,2$ define
\begin{equation}\label{a6:good-remainder}
 \mathcal C_i^j(f)
   =[\partial_X^j,\mathcal D_i]f+(\mathcal D_i(\partial_X^j\varphi))\mathcal D_2f.
\end{equation}
Then, exactly,
\begin{equation}\label{a6:good-differential}
 \partial_X^j\mathcal D_if
  =\mathcal D_if^{\langle j\rangle}+(\partial_X^j\varphi)\mathcal D_2\mathcal D_if+\mathcal C_i^j(f).
\end{equation}
The corrected divergence and top kinematics are \eqref{a6:good-divergence} and \eqref{a6:good-kinematic}; in particular the corrected spatial velocity need not be divergence free.
\end{lemma}
\begin{proof}
Since $[\mathcal D_1,\mathcal D_2]=0$, expansion of the right side cancels
$-(\mathcal D_i(\partial_X^j\varphi))\mathcal D_2f+(\partial_X^j\varphi)[\mathcal D_2,\mathcal D_i]f$.
Moreover $\mathcal C_i^1(f)=0$.  For general $j$, its complete expansion is
\[
 \mathcal C_i^j(f)=
  \sum_{a=1}^j\binom{j}{a}(\partial_X^ad_i)\cdot
                       \nabla\partial_X^{j-a}f
             +(\mathcal D_i(\partial_X^j\varphi))\mathcal D_2f.
\]
The term linear in the highest derivative of $(J,G)$ in $\partial_X^jd_i$ is
$-(\mathcal D_i(\partial_X^j\varphi))J^{-1}e_Y$; it cancels the last term.  
For a finite formula including the time derivative, write
$\mathcal D_i=\delta_i+b_i\partial_Y$ with
\[
 (\delta_1,\delta_2,\delta_T)=(\eps\partial_X,0,\partial_T),\qquad
 (hb_1,hb_2,hb_T)=(-\eps Y\partial_Xh,1,-Y\partial_T h).
\]
In the product rule for $hb_i$ the two endpoints combine with
$(\mathcal D_i\partial_X^j\varphi)\mathcal D_2 f$. This leaves
\[
 \mathcal C_i^j(f)=\sum_{a=1}^{j-1}\binom ja(\partial_X^ab_i)
  [\partial_Y\partial_X^{j-a}f-(\partial_X^{j-a}h)\mathcal D_2f].
\]
Equivalently, start with $h\mathcal D_2f=\partial_Y f$ and insert
$\mathcal D_2$ into the horizontal and material derivatives:
\begin{align*}
 \mathcal C_2^j(f)&=-h^{-1}\sum_{m=1}^{j-1}\binom jm
  (\partial_X^mh)\partial_X^{j-m}\mathcal D_2f,\\
 \mathcal C_1^j(f)&=-\eps Y(\partial_Xh)\mathcal C_2^j(f)
 -\eps Y\sum_{m=1}^{j-1}\binom jm
  (\partial_X^{m+1}h)\partial_X^{j-m}\mathcal D_2f,\\
 \mathcal C_T^j(f)&=-Y(\partial_T h)\mathcal C_2^j(f)
 -Y\sum_{m=1}^{j-1}\binom jm
  (\partial_X^m\partial_T h)\partial_X^{j-m}\mathcal D_2f .
\end{align*}
There are at most $j-1$ horizontal derivatives on $\nabla f$.
Counting also the vertical derivative allows total order $j$.
At $j=1$ all three sums vanish.

The corrected velocity satisfies
\begin{equation}\label{a6:good-divergence}
 \operatorname{div}_h w^{\langle j\rangle}
       =-\sum_{i=1}^2\mathcal C_i^j(w^i).
\end{equation}
At the top, using $(\partial_X^j\varphi)|_1=\partial_X^jh$, the exact differentiated kinematic identity is
\begin{equation}\label{a6:good-kinematic}
 \partial_T\partial_X^jh+\partial_X(w^1|_1\,\partial_X^jh)
 =\eps^{-1}n\cdot w^{\langle j\rangle}|_1
   -\sum_{a=1}^{j-1}\binom{j}{a}
       (\partial_X^{a+1}h)(\partial_X^{j-a}w^1)|_1.
\end{equation}
To verify the coefficient of the first-order transport, differentiate
$\eps \partial_T h=w^2-\eps (\partial_X h)w^1$.  Substitute
$\partial_X^jw=w^{\langle j\rangle}+(\partial_X^jh)\mathcal D_2w$.
Divergence at the upper graph gives
$n\cdot \mathcal D_2w=-\eps\partial_Xw^1$.  These two terms become
$-w^1\partial_X^{j+1}h-(\partial_X^jh)\partial_Xw^1$, which is exactly the left transport derivative in \eqref{a6:good-kinematic}.  The displayed finite sum contains all other Leibniz allocations.

The correction is compatible with the stated initial norm.  At $T=0$, $(\partial_X^j\varphi)=Y\partial_X^jh_0$ and
\[
 \|(\partial_X^j\varphi)\mathcal D_2w_0\|_2
 \le C\|\partial_X^jh_0\|_{L_X^\infty}\|\partial_Yw_0\|_2
 \le C_j\|h_0\|_{H^{j+1}}\|w_0\|_{H^1}.
\]
The full compatible initial class supplies this $H^1$ norm.  Combining \eqref{a6:good-differential} with divergence and kinematics proves the two claimed identities. The dissipative norm of the correction is included in the mixed estimate below.
\end{proof}

\subsection{A full spatial class and its change of coordinates}\label{a6:full-class}

For comparison with the original coordinates, recall the height map
\[
 \Psi_h(X,Y)=(X/\eps,Yh(X,T)),\qquad
 J=h,\quad G=\eps Y\partial_X h,
\]
and denote its Cartesian velocity by $w$ and fixed flux by $\mathcal U$:
\[
 z_{\mathcal U}=(hw^1,w^2-\eps Y(\partial_X h)w^1),\qquad
 \partial_T h=B\mathcal U=\eps^{-1}(w^2-\eps (\partial_X h)w^1)|_1.
\]
The reference and tracking variables of
Sections~\ref{s3:section}--\ref{s5:section} retain their original
coordinates. To detail the spatial comparison, write
$f=u\circ F_{\varphi^{\rm anc}}$ and $\Theta=F_{\varphi^{\rm anc}}^{-1}\circ\Psi_h$ as in
Lemma~\ref{s6:coordinate-comparison}. For $3\le k\le8$ when
the right side is finite, the full Sobolev comparison is
\begin{equation}\label{a6:chart-tame}
 \|u\circ\Psi_h\|_{H^k}
 \le C_{\eps,{\rm geom},k}\bigl(\|f\|_{H^k}
  +(\|h\|_{H^{k+1}}+\|h_0\|_{H^{k+1}})\|f\|_{H^3}\bigr).
\end{equation}
To see the two endpoint contributions, the linear chain term
$(\nabla f\circ\Theta)\nabla^k\Theta$ is bounded in $L^2$ by
$C\|f\|_{H^3}\|\Theta\|_{H^k}$. The term with $k$ derivatives
on $f$ is bounded by $C_{\rm geom}\|f\|_{H^k}$ by change of variables.
Through $k=6$ the other map factors have at most five derivatives
and are bounded. For $k=7,8$, if a map factor in an intermediate
product has at least six derivatives, it is unique and the
derivative of $f$ has order at most three. Bound this derivative
in $L^\infty$ by $C\|f\|_{H^k}$ and the map factor in $L^2$ by
the low $H^7$ bound. To estimate $\nabla^8\Theta$ differentiate
$\varphi^{\rm anc}(X,\vartheta)=Yh$ once more as in
\eqref{s6:composition-six}. Only the term with eight derivatives
on $\varphi^{\rm anc}$ or $h$ can exceed the low bound. Thus
$\|\Theta\|_{H^k}\le C_{\rm geom}(1+\|h\|_{H^{k+1}}+\|h_0\|_{H^{k+1}})$.
The inverse map $(X,\varphi^{\rm anc}/h)$ has the same estimates. In particular,
\[
 \|u\circ\Psi_h\|_{H^6}
 \le C_{\rm geom}\big(\|f\|_{H^6}+\|f\|_{H^3}\|\Theta\|_{H^6}\big)
 \le C_{\rm geom}\|f\|_{H^6}.
\]
This comparison requires the full spatial norm.

The height chart approaches a constant-coefficient map when $h$ approaches its conserved mean.  Thus its differentiated geometric coefficients vanish at physical rest.

For $j\ge1$ write
\[
 Q_j=\partial_X^jw-Y\partial_X^jh\,\mathcal D_2w,\qquad
 \Pi_j=\partial_X^jp-Y\partial_X^jh\,\mathcal D_2p,
 \qquad Q_0=w.
\]
\begin{lemma}[Complete corrected momentum and traction]\label{a6:complete-correction}
For $1\le j\le r$, the corrected fields $Q_j,\Pi_j$ obey \eqref{a6:corrected-parent}, the divergence identity \eqref{a6:good-divergence}, and the complete traction \eqref{a6:good-traction}. The normal-stress derivative in that traction has the pre-Young and Young bounds \eqref{a6:taylor-work} on every fixed positive geometric class.
\end{lemma}
\begin{proof}

We derive the traction formula for smooth fields. In the class
\eqref{s6:local-class}, $S=\mathbb D_h w-pI\in L^2H^8$, so
$\partial_X^8(S|_1)\in L^2H^{-1/2}$ pairs with $Q_8|_1\in L^2H^{1/2}$.
The bulk $L^2$ control of $\mathbb D_hQ_8$ alone gives no such trace.
Take horizontal differences in the weak stress equation, combine
the boundary work with that of \eqref{a6:stress-parent}, and then
pass to the limit as justified after \eqref{s6:strong-testing}.
Write $k_\Sigma=\kappa_\eps/\eps$ and
\[
 S_j^g=\mathbb D_h Q_j-\Pi_jI,
 \qquad \mathcal R_{S,j}=\partial_X^jS-S_j^g-Y(\partial_X^jh)\mathcal D_2S.
\]
Differentiating $Sn=k_\Sigma n$ and retaining both endpoints of the product gives
\begin{equation}\label{a6:good-traction}\begin{aligned}
 S_j^gn&=\partial_X^j k_\Sigma n+(k_\Sigma I-S)\partial_X^jn-(\partial_X^jh)(\mathcal D_2S)n-\mathcal R_{S,j}n\\
 & +\sum_{a=1}^{j-1}\binom{j}{a}(\partial_X^a k_\Sigma I-\partial_X^aS)\partial_X^{j-a}n.
\end{aligned}\end{equation}
Here all quantities are top traces and
$\partial_X^jn=(-\eps \partial_X^{j+1}h,0)$.  In particular the term involving $\mathcal D_2S$ includes both
$(\partial_X^jh)(\mathcal D_2p)n$ and $-(\partial_X^jh)(\mathcal D_2\mathbb D_h w)n$.  Neither is discarded, and no Taylor sign is imposed.

For later estimation the following boundary allocation is explicit.  The trace theorem and interpolation on the strip give
\[
 \|(\mathcal D_2S)|_1\|_2\le C_{\eps,K}(\|w\|_{H^3}+\|p\|_{H^2}),\,\,
 \|(\partial_X^jh)\|_\infty\le C\|(\partial_X^jh)\|_{H^1},\,\,
 \|Q_j|_1\|_2\le C\|Q_j\|_2^{1/2}\|Q_j\|_{H^1}^{1/2}.
\]
If $E$ contains $\alpha\|Q_j\|_2^2+\|(\partial_X^jh)\|_{H^1}^2$ and $D$ contains
$\|Q_j\|_{H^1}^2$, then, for fixed $\eps,\alpha$,
\begin{equation}\label{a6:taylor-work}
 \left|\int_\TT (\partial_X^jh)(\mathcal D_2S)n\cdot Q_j\right|
 \le C_{\eps,K}(\|w\|_{H^3}+\|p\|_{H^2})E^{3/4}D^{1/4}
 \le\nu D+C_{\eps,K,\nu}(\|w\|_{H^3}+\|p\|_{H^2})^{4/3}E.
\end{equation}
The exponents are Young exponents $4$ and $4/3$.  This establishes the stated boundary allocation without using a small highest norm.

We now derive the corrected momentum equation. Let
$L=\mathcal D_T+\eps^{-1}w\cdot\nabla_h$.  Define $\mathcal C_T^j$ by
\eqref{a6:good-remainder} with $\mathcal D_i$ replaced by $\mathcal D_T$, and put
\[
 \mathcal R_j^L=\mathcal C_T^j(w)
 +\eps^{-1}\sum_{i=1}^2\left[
       w^i\mathcal C_i^j(w)
       +\sum_{a=1}^{j-1}\binom{j}{a}
                  (\partial_X^aw^i)\partial_X^{j-a}\mathcal D_iw\right].
\]
Direct expansion, using the commuting physical derivatives, yields
\begin{equation}\label{a6:corrected-parent}
 \begin{split}
 \alpha LQ_j-\Delta_h Q_j+\nabla_h\Pi_j
 ={}&-\alpha\eps^{-1}Q_j\cdot\nabla_h w-\alpha\mathcal R_j^L\\
 &+\sum_{i=1}^2\{\mathcal D_i\mathcal C_i^j(w)+\mathcal C_i^j(\mathcal D_iw)\}
           -\mathcal C^j(p).
 \end{split}
\end{equation}
In this formula $\mathcal C^j(p)$ is the vector with components
$\mathcal C_i^j(p)$.  The divergence condition is
\eqref{a6:good-divergence}, and the boundary conditions are
\eqref{a6:good-traction} and \eqref{a6:good-kinematic}.
The term $-\alpha\eps^{-1}Q_j\cdot\nabla_h w$ results from the two endpoint allocations in the material product; the displayed internal sum contains exactly $1\le a\le j-1$. Combining the differentiated product $Sn=k_\Sigma n$ with \eqref{a6:good-differential} proves the stated momentum and traction identities; the three explicit boundary norm allocations give \eqref{a6:taylor-work}.
\end{proof}

Use $E_r^\circ,D_r^\circ,D_r^{\rm full}$ from
Definition~\ref{a6:norms} and $K_6^{\rm low}$ from \eqref{pc:K6}.
In the following high-order estimates fix a bound $K_6^{\rm low}\le K$ and
positive lower thickness. Constants are independent of $\mathcal H_8$.

\begin{lemma}[The normal products at order eight]
\label{pc:normal-products}
Put $E=E_8^\circ$, $D=D_8^{\rm full}$. Let $1\le\ell\le4$, $0\le j\le8-2\ell$.
The products involving time derivatives of the normal in the kinematic identity satisfy
\begin{align}\label{pc:normal-bounds}
 \sum_{a=1}^{\ell-1}\binom{\ell-1}{a}
 \|\partial_T^a n\cdot \partial_T^{\ell-1-a} w|_1\|_{H^{j+3/2}}
      &\le C_{\varepsilon,K_6^{\rm low}}E^{1/2},\\
 \sum_{a=1}^{\ell-1}\binom{\ell-1}{a}
 \|\partial_T^a n\cdot \partial_T^{\ell-1-a} w|_1\|_{H^{j+5/2}}
      &\le C_{\varepsilon,K_6^{\rm low}}D^{1/2}.\notag
\end{align}
Here the full energy-level norms are interpreted after their Stokes
recovery.  No $H^2$ low norm of $\partial_T^{3} w$ is assumed.
\end{lemma}
\begin{proof}
Since $\partial_T^a n=(-\varepsilon (\partial_X\partial_T^a h),0)$, the complete time list is
\[
 \begin{array}{c|c|c}
 \ell& (a,\ell-1-a)&j_{\max}\\\hline
 2&(1,0)&4\\
 3&(1,1),(2,0)&2\\
 4&(1,2),(2,1),(3,0)&0.
 \end{array}
\]
Except for $(3,0)$, both factors have their low $L^\infty$ norms in
\eqref{pc:K6}: $\partial_T^a h\in H^2$ and $\partial_T^{b} w\in H^2$ suffice. The one-
dimensional tame product and the velocity trace give the two endpoints
\[
 C_{\varepsilon,K_6^{\rm low}}
   (\|\partial_T^a h\|_{H^{j+5/2}}+\|\partial_T^{b} w\|_{H^{j+2}}),\qquad
 C_{\varepsilon,K_6^{\rm low}}
   (\|\partial_T^a h\|_{H^{j+7/2}}+\|\partial_T^{b} w\|_{H^{j+3}}).
\]
For each pair in the table these are within the energy and
dissipation indices. For $(3,0)$ put the height factor exclusively in
the high slot: $w|_1\in H^{11/2}$ is a multiplier on both $H^{3/2}$
and $H^{5/2}$, and the required height orders are $5/2$ and $7/2$.
This avoids placing $\partial_T^{3} h$ in a low derivative multiplier norm.
Combining the six pairs proves \eqref{pc:normal-bounds}.
The undifferentiated-normal product with $\partial_T^{3} w$ occurs only at
$(\ell,j)=(4,0)$ and uses the fixed low height multiplier with the
high $\partial_T^3w$ norm, which is supplied by \eqref{a6:energy-recovery}.
\end{proof}

\subsection{Kinematic interpolation and pressure transfer}\label{a6:mixed-reception}

Let $r=8=2q$.  The compatible full spatial estimate uses the finite time triangle
$j+2\ell\le r$.  We use $Q_j$ for $\ell=0$ and
$\partial_X^j\partial_T^\ell\mathcal U$ for $\ell\ge1$.  The required kinematic interpolation and pressure identities follow directly from the equations.

\begin{lemma}[Kinematic trace interpolation and one pressure transfer]\label{a6:trace-transfer}
For $\ell\ge1$ and $j+2\ell\le r$, the kinematic condition gives the two trace estimates \eqref{a6:time-hessian-trace}. Interpolation between them controls the $H^{j+2}$ geometric coefficient. At a pure spatial row $j\ge1$, the corrected pressure work has the exact transfer \eqref{a6:pressure-transfer}, whose geometry order is at most $j+1$.
\end{lemma}
\begin{proof}
In the height map the highest second geometric derivative at such a derivative pair is
$\partial_X^{j+2}\partial_T^\ell h$.  The kinematic equation gives
$\partial_T^\ell h=\eps^{-1}n\cdot\partial_T^{\ell-1}w$ on top, plus the finite product terms in which at least one time derivative falls on $n$.  For the leading term, the trace theorem gives
\begin{align}\label{a6:time-hessian-trace}
 \|\partial_T^\ell h\|_{H^{j+3/2}}
 &\le C_{\eps,K}\|\partial_T^{\ell-1}w\|_{H^{j+2}}\notag\\
 &\quad+C_\eps\|h-\bar h\|_{H^{j+5/2}}
                      \|\partial_T^{\ell-1}w\|_{H^2}\notag\\
 &\quad+C_\eps\sum_{a=1}^{\ell-1}\binom{\ell-1}{a}
       \|(\partial_T^an)\cdot\partial_T^{\ell-1-a}w|_1\|_{H^{j+3/2}},\\
 \|\partial_T^\ell h\|_{H^{j+5/2}}
 &\le C_{\eps,K}\|\partial_T^{\ell-1}w\|_{H^{j+3}}\notag\\
 &\quad+C_\eps\|h-\bar h\|_{H^{j+7/2}}
                      \|\partial_T^{\ell-1}w\|_{H^2}\notag\\
 &\quad+C_\eps\sum_{a=1}^{\ell-1}\binom{\ell-1}{a}
       \|(\partial_T^an)\cdot\partial_T^{\ell-1-a}w|_1\|_{H^{j+5/2}}.\notag
\end{align}
The second product in each line retains the highest spatial derivative of the normal even when no time derivative falls on it.  Its height indices are at most $r+1/2$ and $r+3/2$, respectively, because $\ell\ge1$ and $j\le r-2\ell$.  They therefore belong to the surface energy and full surface dissipation.  If the velocity time jet has degree greater than $r/2$, the indicated height multiplier instead has low degree and its complete multiplier norm is in $K_6^{\rm low}$; the velocity $H^2$ norm is within the preceding time energy.  The other branch uses the low $H^2$ velocity as multiplier.  Thus these products are bounded by $C_KE^{1/2}$ and $C_KD^{1/2}$ in their respective lines.  The first velocity terms are exactly the full energy and dissipation indices at the preceding time derivative pair.  Time derivatives of the normal of order at least one are estimated in Lemma~\ref{pc:normal-products}.  
For the lower endpoint use \eqref{a6:energy-recovery};
for the upper endpoint expand the time derivatives of the velocity using
$\mathsf R_h z_{\mathcal U}$ in \eqref{a6:full-dissipation}.
The two comparisons use the stated full norms and do not supply
the independent recovery of Lemma~\ref{a6:recovery}. Interpolating the two estimates gives
\[
 \|\partial_T^\ell h\|_{H^{j+2}}
 \le\|\partial_T^\ell h\|_{H^{j+3/2}}^{1/2}
       \|\partial_T^\ell h\|_{H^{j+5/2}}^{1/2}.
\]
Let $L_v$ denote the supremum norm of the low velocity factor in this product.
Pairing the highest geometric Hessian with this factor and the high form test gives
\begin{equation}\label{a6:time-hessian-young}
 C_{\eps,K}L_v E^{1/4}D^{3/4}
       \le\nu D+C_{\eps,K,\nu}L_v^4 E.
\end{equation}
Lemma~\ref{pc:normal-products} supplies every differentiated normal product in \eqref{a6:time-hessian-trace}, with the same midpoint scale.

For the pressure work in a spatial test the corrected divergence cancels the highest geometry. With
$g_j=-\sum_i\mathcal C_i^j(w^i)$, one has $g_1=0$. For
$2\le j\le r$, the part of the pressure work containing
$\partial_X^jp$ satisfies the exact identity
\begin{equation}\label{a6:pressure-transfer}
 -\int_\cS J(\partial_X^jp)g_j
    =\int_\cS(\partial_X^{j-1}p)\partial_X(Jg_j),\qquad 2\le j\le r.
\end{equation}
Unlike differentiation of \eqref{a6:raw-divergence}, the expression on the right contains no derivative of $h$ above $j+1$.  It does require $\partial_X^{j-1}p$ in $L^2$.  The mixed full spatial estimate supplies this pressure through the Stokes problem, whose volume force contains $\alpha \partial_T w$. Thus the pressure transfer lowers the pressure requirement without increasing the available surface order.
\end{proof}

\subsection{Mixed high-order estimates for strong solutions}\label{a6:tame-high}

\begin{proposition}[High-order energy inequality under lower-order bounds]\label{a6:classical-estimate}
Let a solution of \eqref{a6:raw-system} in the strong class
\eqref{s6:local-class} exist on a closed interval $I$, and suppose $K_6^{\rm low}\le K$ there.  There are positive constants $c_K,C_K$, depending on $\eps,r,K$ and the positive geometric class, and a differentiated energy $Y_r$, such that
\begin{equation}\label{a6:finite-high}
 c_KE_r^\circ\le Y_r\le C_KE_r^\circ,\qquad
 Y_r'+c_KD_r^\circ\le C_KE_r^\circ.
\end{equation}
The constants and the coefficient on the right are independent of the value of the high energy.  In a fixed neighborhood of the flat rest state the same energy can be chosen so that
\begin{equation}\label{a6:late-high}
 Y_r'+c_0D_r^\circ
       \le C_0(K_6^{\rm low}-1)D_r^{\rm full},\qquad
 D_r^{\rm full}+E_r^\circ\le C_1D_r^\circ.
\end{equation}
Here $c_0,C_0,C_1$ are fixed after that low neighborhood and $\eps$ have been fixed.  No smallness of $E_r^\circ$ is assumed.
\end{proposition}

\begin{lemma}[Recovery in the order velocity, pressure, and surface]\label{a6:recovery}
Under the hypotheses of Proposition~\ref{a6:classical-estimate}, the energy comparison \eqref{a6:energy-recovery} and the full dissipation comparison \eqref{a6:full-recovery} hold. If $K_6^{\rm low}-1\le d_{\rm rec}$, where $d_{\rm rec}>0$ depends only on the fixed low class and $\eps$, then $D_r^{\rm full}+E_r^\circ\le C_1D_r^\circ$. No constant depends on the value of $E_r^\circ$.
\end{lemma}
\begin{proof}
Throughout this proof $r=8$, $q=4$, $d_\ell=8-2\ell$,
$E=E_r^\circ$, $D^\circ=D_r^\circ$, $D=D_r^{\rm full}$ and
$k=K_6^{\rm low}-1$. Thus $0\le k\le K-1$. All comparisons up to the final
absorption hold on the whole fixed low class. We first use traction
to recover the energy norms. For the extra spatial derivative we
prescribe the velocity trace, descend in Cartesian time derivatives,
and only then use normal stress to recover the pressure means and
the surface.
\emph{1. Energy-level complete-traction recovery.}
All estimates are pointwise almost everywhere on the strong interval.
In particular \eqref{a6:concrete-energy} gives
$\partial_X^j\partial_T\mathcal U\in V$ for $0\le j\le6$.
These tangential norms alone do not give the full $H^7$ bound for
$\partial_T\mathcal U$ in \eqref{a6:full-dissipation}.
For $0\le\ell\le3$, put $d_\ell=r-2\ell$.  The complete differentiated Stokes problem has acceleration $\alpha\partial_T^{\ell+1}w$, divergence determined by the differentiated geometry, and the differentiated complete traction.  Its energy-level velocity target is $H^{d_\ell}$, and its pressure target is $H^{d_\ell-1}$.  The acceleration therefore needs $H^{d_\ell-2}$, exactly the next time level.  The capillary part needs $\partial_T^\ell h$ in $H^{d_\ell+1/2}$, below the surface norm $H^{d_\ell+1}$ in \eqref{a6:concrete-energy}.  To specify the differentiated sources, write $d_i=(d_i^1,d_i^2)$,
\[
 A^{ab}=\sum_i d_i^ad_i^b,\qquad
 b^b=\sum_{i,a}d_i^a\partial_ad_i^b,
 \qquad \Delta_h=A^{ab}\partial_{ab}+b^b\partial_b.
\]
The elliptic problem at time order $\ell$ is
\begin{equation}\label{a6:stokes-parent}
 \begin{cases}
 -\Delta_h \partial_T^\ell w+\nabla_h \partial_T^\ell p=F_\ell,\quad
       \operatorname{div}_h \partial_T^\ell w=g_\ell,&\cS,\\
 (\mathbb D_h \partial_T^\ell w-\partial_T^\ell p I)n=T_\ell,&Y=1,\\
 \partial_T^\ell w=0,&Y=0,
 \end{cases}
\end{equation}
where every source is
\begin{align}\label{a6:stokes-sources}
 F_\ell={}&\underbrace{-\alpha \partial_T^{\ell+1} w}_{F_\ell^{(1)}}
 +\underbrace{\alpha\partial_T^\ell((\partial_T\varphi)\mathcal D_2w-\eps^{-1}w\cdot\nabla_h w)}_{F_\ell^{(2)}}\notag\\
 &+\underbrace{\sum_{a=1}^\ell\binom{\ell}{a}
   \{(\partial_T^aA^{bc})\partial_{bc}\partial_T^{\ell-a} w
      +(\partial_T^ab^c)\partial_c\partial_T^{\ell-a}w
      -(\partial_T^ad_i^c)\partial_c\partial_T^{\ell-a}p\,e_i\}}_{F_\ell^{(3)}},\notag\\
 g_\ell={}&-\sum_{a=1}^\ell\binom{\ell}{a}
                      (\partial_T^ad_i^c)\partial_c(\partial_T^{\ell-a} w)^i,\notag\\
 T_\ell={}&\sum_{a=0}^\ell\binom{\ell}{a}\partial_T^a(\kappa_\eps/\eps)\partial_T^{\ell-a} n
       -\sum_{a=1}^\ell\binom{\ell}{a}\partial_T^{\ell-a} S\partial_T^a n-B_\ell n,\notag\\
 (B_\ell)_{ij}={}&\sum_{a=1}^\ell\binom{\ell}{a}
   \{(\partial_T^ad_i^c)\partial_c(\partial_T^{\ell-a} w)^j
      +(\partial_T^ad_j^c)\partial_c(\partial_T^{\ell-a} w)^i\}.
\end{align}
Empty sums vanish. In this paragraph the repeated letters $a$ in $A^{ab}$ are spatial indices only; the summation variable in \eqref{a6:stokes-sources} is a time index. Thus $F^{(1)}$ is exactly the next time row, $F^{(2)}$ is the displayed material source, and $F^{(3)},g_\ell,T_\ell$ contain all coefficient, divergence and traction derivatives. We now give the source estimates in their actual spaces. The recovery is performed at an intermediate spatial order $2\le s\le d_\ell=r-2\ell$; the final choice $s=d_\ell$ gives the asserted row. Put
\[
 R_{s,\ell}=\sum_{a=0}^{\ell-1}
       (\|\partial_T^a w\|_{H^s}+\|\partial_T^a p\|_{H^{s-1}}),
 \qquad R_{s,0}=0.
\]
This notation includes only strictly lower time rows at the same spatial target. Those rows will be recovered first. The coefficient products in \eqref{a6:stokes-sources} have the following separate bounds:
\begin{align}\label{a6:recovery-source-bounds}
 \|F_\ell^{(1)}\|_{H^{s-2}}
   &\le\alpha\|\partial_T^{\ell+1} w\|_{H^{s-2}},\notag\\
 \|F_\ell^{(2)}\|_{H^{s-2}}
   &\le C_K\{E^{1/2}+R_{s,\ell}+\|\partial_T^\ell w\|_{H^{s-1}}\},\notag\\
 \|F_\ell^{(3)}\|_{H^{s-2}}
   &\le C_K\{E^{1/2}+R_{s,\ell}\},\notag\\
 \|g_\ell\|_{H^{s-1}}
   &\le C_K\{E^{1/2}+R_{s,\ell}\},\notag\\
 \|T_\ell\|_{H^{s-3/2}(\TT)}
   &\le C_K\{\|\partial_T^\ell(h-\bar h)\|_{H^{s+1/2}(\TT)}
                              +E^{1/2}+R_{s,\ell}\}.
\end{align}
The surface norm is written as $\|\partial_T^\ell(h-\bar h)\|$ so that its zeroth time row has mean zero. We verify the five estimates before applying the elliptic inequality.

For $F_\ell^{(1)}$ there is no product. Its target $s-2$ is the preceding spatial target, and $s-2\le r-2(\ell+1)$. For $F_\ell^{(2)}$, expand its two material products as
\begin{equation}\label{a6:material-source-partitions}
 \begin{aligned}
 \partial_T^\ell((\partial_T\varphi)\mathcal D_2w)
   &=\sum_{a+b+c=\ell}\frac{\ell!}{a!b!c!}
            (Y\partial_T^{a+1} h)(\partial_T^bh^{-1})\partial_Y\partial_T^{c} w,\\
 \partial_T^\ell(w^i\mathcal D_iw)
   &=\sum_{a+b+c=\ell}\frac{\ell!}{a!b!c!}
             (\partial_T^a w)^i(\partial_T^bd_i^e)\partial_e\partial_T^cw.
 \end{aligned}
\end{equation}
At $a=\ell$ in the first line, both spatial endpoints matter:
\[
 \|Y(\partial_T^{\ell+1}h)\mathcal D_2w\|_{H^{s-2}}
 \le C_K\big(\|\partial_T^{\ell+1}h\|_{H^{s-2}}\|w\|_{H^3}
       +\|\partial_T^{\ell+1}h\|_{H^1}\|w\|_{H^{s-1}}\big).
\]
The first index is at most $d_{\ell+1}$; the second term includes
$\partial_X^4\partial_Yw$ when $(\ell,s)=(1,6)$. For $\ell=0$ we
interpolate the current velocity, and for $\ell=1,2$ the base velocity
is already available. At $(3,2)$ the first term alone suffices by
$L^2\times L^\infty$.

The endpoints $c=\ell$ in both lines cost
$C_K\|\partial_T^\ell w\|_{H^{s-1}}$; $a=\ell$ in the second line costs
$C_K\|\partial_T^\ell w\|_{H^{s-2}}$. The other time indices obey $a,c\le\ell-1$ and are bounded by $R_{s,\ell}$ when the velocity is high, or by the surface energy when the coefficient is high. After any spatial derivative $\partial^\nu$, $|\nu|\le s-2$, the finite Leibniz sum places a high factor in $L^2$ and its low partner in $L^\infty$. The internal spatial allocations interpolate between these two endpoints. This proves the second line of \eqref{a6:recovery-source-bounds}.

For $F_\ell^{(3)}$ and $g_\ell$, the time index of every differentiated coefficient is $1\le a\le\ell$, and its velocity or pressure partner has row $\ell-a<\ell$. The actual highest coefficient products have the allocations
\begin{equation}\label{a6:coefficient-source-allocation}
 \begin{aligned}
 \|(\partial^\beta\partial_T^aA^{bc})
              \partial^{\nu-\beta}\partial_{bc}\partial_T^{\ell-a} w\|_2
 &\le\|\partial^\beta\partial_T^aA^{bc}\|_2
                   \|\partial^{\nu-\beta}\partial_{bc}\partial_T^{\ell-a} w\|_\infty,\\
 \|(\partial^\beta\partial_T^ab^c)
              \partial^{\nu-\beta}\partial_c\partial_T^{\ell-a}w\|_2
 &\le\|\partial^\beta\partial_T^ab^c\|_2
                   \|\partial^{\nu-\beta}\partial_c\partial_T^{\ell-a}w\|_\infty,\\
 \|(\partial^\beta\partial_T^ad_i^c)
              \partial^{\nu-\beta}\partial_c\partial_T^{\ell-a}p\|_2
 &\le\|\partial^\beta\partial_T^ad_i^c\|_2
                   \|\partial^{\nu-\beta}\partial_c\partial_T^{\ell-a}p\|_\infty.
 \end{aligned}
\end{equation}
Here $0\le\beta\le\nu$, and $|\nu|\le s-2$. The high coefficients cost, respectively, $\partial_T^a h$ in $H^{s-1}$, $H^s$ and $H^{s-1}$. Each is below its energy order $r-2a+1$, since $a\le\ell$ and $s\le r-2\ell$. If the solution factor is high instead, interchange $L^2$ and $L^\infty$ in these three products; the targets are $\partial_T^{\ell-a} w$ in $H^s$ and $\partial_T^{\ell-a} p$ in $H^{s-1}$, precisely in $R_{s,\ell}$. For $g_\ell$ take $|\nu|\le s-1$; the same calculation costs $\partial_T^a h$ in $H^s$ and $\partial_T^{\ell-a} w$ in $H^s$. The inverse powers of $h$ are expanded by \eqref{a6:coefficient-chain}; the identical endpoint allocation applies to each of its finite products.

Here the complete time rows are $(\ell,8-2\ell)=(0,8),(1,6),
(2,4),(3,2),(4,0)$. A coefficient times $\nabla \partial_T^{2} p$ can occur only
at $(\ell,a,s)=(3,1,2)$, or at $s=3$ for dissipation. Put $\partial_T^{2} p$
in its high $H^1$ or $H^2$ slot and the time-one coefficient, supplied
by $\partial_T h\in H^5$, in the low slot. No $\nabla \partial_T^{2} p$ supremum is used.
Likewise a coefficient times $D^2\partial_T^{2} w$ has $s\le2$ (or $3$ for
dissipation) and a time-one coefficient. For $D^2\partial_T w$ the time-one
coefficient is low through $s\le4$ (or $5$). A time-two coefficient
at row two multiplies the base velocity. The additional case
$(\ell,a)=(3,2)$ has $s=2$ or $3$: use
$D^2\partial_T w\in H^2\subset L^\infty$ from $\partial_T w\in H^4$ and bound the
coefficient in $L^2$ or $H^1$ from $\partial_T^{2} h\in H^3$.
At $(\ell,a)=(3,3)$ the highest geometric coefficient uses
$\|\partial_T^3h\|_{H^3}$ from the surface energy, paired with a
low base solution. All remaining products
have $a+b\le3$ (or rational subpartitions $a+b+c\le3$); their middle
pairs are $(1,1),(1,2),(2,1)$. The displayed $K_6^{\rm low}$ supplies each low
factor. Spatial internal products interpolate between these endpoints.
Thus the third and fourth lines of \eqref{a6:recovery-source-bounds}
use exactly the stated lower hierarchy.

For $T_\ell$, separate its capillary endpoint from the three remaining boundary products:
\begin{equation}\label{a6:traction-source-allocation}
 \begin{aligned}
 \|\partial_T^\ell(\kappa_\eps/\eps)n\|_{H^{s-3/2}}
 &\le C_K\{\|\partial_T^\ell(h-\bar h)\|_{H^{s+1/2}}+E^{1/2}\},\\
 \sum_{a=0}^{\ell-1}\binom{\ell}{a}
          \|\partial_T^a(\kappa_\eps/\eps)\partial_T^{\ell-a} n\|_{H^{s-3/2}}
 &\le C_KE^{1/2},\\
 \sum_{a=1}^{\ell}\binom{\ell}{a}
          \|\partial_T^{\ell-a} S\partial_T^a n\|_{H^{s-3/2}}
       +\|B_\ell n\|_{H^{s-3/2}}
 &\le C_K\{E^{1/2}+R_{s,\ell}\}.
 \end{aligned}
\end{equation}
Differentiating $\kappa_\eps/\eps=\eps^{-1}(1+\eps^2(\partial_X h)^2)^{-3/2}\partial_X^2 h$
in time gives the first bound. The term containing $\partial_X^2\partial_T^\ell h$
requires $\partial_T^\ell h\in H^{s+1/2}$. Every other height time row has at least two more available spatial orders. For the last line put $m=\ell-a<\ell$.
The differentiated stress also contains the derivatives of the
coefficients of the strain. In the notation of
\eqref{a6:stokes-sources},
\[
 \begin{aligned}
 \partial_T^m S&=\mathbb D_h \partial_T^m w-\partial_T^m p I+B_m,\\
 \|\partial_T^m S|_1\|_{H^{s-3/2}}
 &\le C_K\big(\|\partial_T^m w\|_{H^s}+\|\partial_T^m p\|_{H^{s-1}}
                         +\|B_m\|_{H^{s-1}}\big)
 \le C_K(E^{1/2}+R_{s,\ell}).
 \end{aligned}
\]
Indeed each summand of $B_m$ places at least one time derivative on
$d_i^c$, so its velocity has time index below $m$ and is included in
$R_{s,\ell}$. The coefficient estimate for $g_m$ in
\eqref{a6:coefficient-source-allocation} applies to both
symmetric entries before taking the trace.
For $B_\ell$ itself we use the divergence calculation following
\eqref{a6:coefficient-source-allocation}:
\[
 \|[(\partial_T^a d_i^c)\partial_c(\partial_T^{\ell-a}w)^j]|_1\|_{H^{s-3/2}}
 \le C\|(\partial_T^a d_i^c)\partial_c(\partial_T^{\ell-a}w)^j\|_{H^{s-1}}
 \le C_K(\sqrt E+R_{s,\ell}).
\]
Pair $\partial_T^a n=(-\eps\partial_X\partial_T^a h,0)$ with the low
stress when the normal carries the highest order. In the converse
endpoint $(s,\ell,a)=(2,3,1)$, multiply $\partial_T^2 S|_1\in H^{1/2}$
by $\partial_T n\in H^4$. The fractional product estimate on the circle
interpolates the internal allocations.

In fact $\partial_T^\ell w=\sum_{a=0}^\ell\binom{\ell}{a}
(\partial_T^a\mathsf R_h)\partial_T^{\ell-a}z_{\mathcal U}$.
The undifferentiated matrix is bounded and the flux mass costs
$C\alpha^{-1/2}\sqrt E$ for $\ell\ge1$. For $a=1,2$ use the
low multiplier bounds from $\partial_T h\in H^5$, $\partial_T^2h\in H^3$.
When $a=3,4$ the differentiated matrix in $L^2$ needs at most
$\partial_T^a h\in H^1$ and the remaining flux has at most one time
derivative, bounded in $L^\infty$ by the low hierarchy. For $\ell=0$
we have $Q_0=w$.
We recover the derivatives in the following order. First, the Piola reconstruction and its finite time products give $\|\partial_T^\ell w\|_2\le C_KE^{1/2}$ for every $0\le\ell\le q$. The top row $\ell=q$ needs no elliptic recovery. For each $s=2,3,\ldots,r$, treat successively
$\ell=0,1,\ldots,\lfloor(r-s)/2\rfloor$. At a derivative pair $(s,\ell)$, the acceleration has the already obtained spatial order $s-2$; for $s=3$ use interpolation between the preceding $L^2$ and $H^2$ bounds. The sum $R_{s,\ell}$ contains only rows already treated at that same $s$. The only current unknown in \eqref{a6:recovery-source-bounds} is $\|\partial_T^\ell w\|_{H^{s-1}}$, which is interpolated by Young's inequality. The order of the steps is
\[
\begin{array}{c|c|l}
 s &\ell\text{ in order}&\text{input for }\partial_T^{\ell+1} w\\\hline
 2&0,1,2,3 & L^2\text{ by the mass bounds}\\
 3&0,1,2 & H^1\text{ by interpolation}\\
 4&0,1,2 & H^2\\
 5,6&0,1&H^{s-2}\\
 7,8&0&H^{s-2}
\end{array}
\]
In particular, interpolation on the strip and Young's inequality give,
for every $\eta>0$,
\[
\begin{aligned}
 \|\partial_T^\ell w\|_{H^{s-1}}
 &\le C_s\|\partial_T^\ell w\|_2^{1/s}
          \|\partial_T^\ell w\|_{H^s}^{1-1/s}\\
 &\le \eta\|\partial_T^\ell w\|_{H^s}
     +C_{s,\eta}\|\partial_T^\ell w\|_2.
\end{aligned}
\]
To determine the pressure mass norm at the initial step, the full velocity--pressure weak equation, tested against the bounded divergence right inverse with zero bottom trace and free top normal trace, gives
\begin{equation}\label{a6:pressure-base}
 \|\partial_T^\ell p\|_2\le C_K\{\|\partial_T^\ell w\|_{H^1}
      +\|F_\ell\|_2+\|g_\ell\|_{H^1}
      +\|T_\ell\|_{H^{-1/2}(\TT)}\}.
\end{equation}
Here the convention of \eqref{a2:weak-stokes} gives $t=-T_\ell$.
The $g_\ell$ term appears because
$-\operatorname{div}_h\mathbb D_h \partial_T^\ell w+\nabla_h \partial_T^\ell p
=F_\ell-\nabla_h g_\ell$.
Both volume terms are in $L^2$ already at $s=2$.
Keep $-\nabla_h g_\ell$ in this form because the test has free
top trace. In fact, writing $v=\mathsf R_h z$ with $z|_0=0$ gives
\[
 \int_\cS \partial_T^\ell p(\eps z_{1,X}+z_{2,Y})
 =\tfrac12\int_\cS h\,\mathbb D_h \partial_T^\ell w:\mathbb D_h v
 -\int_\cS h(F_\ell-\nabla_h g_\ell)\cdot v
 -\int_\TT T_\ell\cdot v|_1.
\]
Choose $z$ with divergence $\eps z_{1,X}+z_{2,Y}=\partial_T^\ell p$ and
$\|z\|_{H^1}\le C_\eps\|\partial_T^\ell p\|_2$.
The right inverse covers constants as well since the top normal component is free, so one first supplies the mean divergence by a zero-bottom vertical field and then solves the zero-mean divergence. Thus \eqref{a6:pressure-base} controls the actual pressure constant, not pressure modulo constants. Its current velocity $H^1$ norm is interpolated between mass and $H^2$. At $s=2$ this estimate controls the low pressure term of the full-traction estimate; at every larger $s$, the pressure $H^{s-2}$ term is already known from the preceding spatial step. The complete-traction estimate from Proposition~\ref{pc:stokes-low}, followed by these five source bounds, gives
\begin{equation}\label{a6:row-recovery}
 \|\partial_T^\ell w\|_{H^s}+\|\partial_T^\ell p\|_{H^{s-1}}
 \le C_{K,\eta}\{E^{1/2}+\alpha\|\partial_T^{\ell+1} w\|_{H^{s-2}}+R_{s,\ell}\}
       +C_K\eta\|\partial_T^\ell w\|_{H^s}.
\end{equation}

For $s>4$ the graph product in \eqref{a2:tame-stokes} has the form
\[
 (1+\|h\|_{H^s})(\|\partial_T^\ell w\|_{H^4}+\|\partial_T^\ell p\|_{H^3}).
\]
In \eqref{pc:stokes-low-est} and \eqref{a2:final-tame} the graph factor
instead multiplies the fourth-order data norm; its bounded part is
controlled by the order-$s$ data. For the solution product, the graph
is bounded through $s=7$ and the fourth-order solution was recovered
first. At $s=8$ only $\ell=0$ occurs. Split
$1+\|h\|_{H^8}\le C_K+\|h-\bar h\|_{H^8}$; multiply the first term
by the recovered fourth-order norm, the second by the low norm in
$K_6^{\rm low}$.  At the lowest elliptic row $(s,\ell)=(2,q-1)$, the next velocity is only $\partial_T^{q} w\in L^2$, the traction target is $H^{1/2}$ and the pressure target is $H^1$; \eqref{a6:pressure-base} supplies its missing pressure mass norm. At the highest spatial row $(r,0)$, the sums involving time derivatives of the coefficients are empty, and its acceleration $(r-2,1)$ has already been recovered. Choose $C_K\eta\le1/2$ after the elliptic constant is fixed. Combining \eqref{a6:recovery-source-bounds}, \eqref{a6:material-source-partitions}, \eqref{a6:coefficient-source-allocation} and \eqref{a6:traction-source-allocation} in the finite order just specified proves
\begin{equation}\label{a6:energy-recovery}
 \mathcal H_r^2+
 \sum_{\ell=0}^{q-1}\|\partial_T^\ell p\|_{H^{r-2\ell-1}}^2
                \le C_K E_r^\circ.
\end{equation}
The same induction gives the Cartesian estimates
\[
 \sum_{\ell=0}^4\|\partial_T^\ell w\|_{H^{d_\ell}}
 +\sum_{\ell=0}^3\|\partial_T^\ell p\|_{H^{d_\ell-1}}\le C_K\sqrt E .
\]
This derivation uses neither the later dissipation estimate nor a
comparison involving its unknown terms.
For the pure spatial tangential input use
$\partial_X^jw=Q_j+Y(\partial_X^jh)\mathcal D_2w$: its second term is bounded by the surface energy times the low $H^3$ velocity. For the flux derivatives with $\ell\ge1$, use the finite inverse Piola product \eqref{s6:piola-time-products}; its high coefficient costs $\partial_T^a h$ in $H^{d_\ell+1}$, within the surface energy, and its high velocity belongs to a previously recovered lower time row. These conversions are linear in the high norm after the lower factors are fixed. They change $C_K$, not the power of $E_r^\circ$.

\emph{2. Dissipation-level Dirichlet recovery.}
For dissipation recovery we use the velocity trace as Dirichlet data before using the normal traction.  The needed tame Dirichlet estimate is
\begin{equation}\label{a6:dirichlet-stokes}
 \begin{aligned}
 \|u\|_{H^s}+\|\nabla p\|_{H^{s-2}}
 &\le C_K\bigl(\|F\|_{H^{s-2}}+\|g\|_{H^{s-1}}
           +\|u|_1\|_{H^{s-1/2}}+\|u\|_2\bigr)\\
 &\quad+C_K\mathbf1_{\{s>7\}}\|h-\bar h\|_{H^s}
             (\|u\|_{H^4}+\|\nabla p\|_{H^2}).
 \end{aligned}
\end{equation}
For $2\le s\le7$ the second line is absent. The ordinary Dirichlet
estimate has constants controlled by the given $H^7$ graph. In
particular at $(\ell,s)=(3,3)$ no fourth derivative of $\partial_T^{3} w$
or third derivative of $\partial_T^{3} p$ is used. For $s=8,9$ only the
undifferentiated time level occurs.

Here $-\Delta_hu+\nabla_hp=F$, $\operatorname{div}_hu=g$,
$u|_0=0$. Put $\pi=p-\av{p}_\cS$. To control the pressure in derivatives
of a cutoff we need a lift $\operatorname{div}_\eps z=\pi$ with
\emph{both} traces zero and $\|z\|_{H^1}\le C_\eps\|\pi\|_2$.
The vertical primitive of the zero mode vanishes at both ends.
For a nonzero frequency $\xi=\eps n_{\rm F}$ take the Dirichlet solution
$(-\partial_Y^2+\xi^2)\psi=\widehat\pi$ of the construction in
\eqref{a2:divergence-lift}. Fix $\chi$ supported in $[0,1/3)$ with
$\chi(0)=1$, $\chi'(0)=0$. With $m=\max(1,|\xi|)$ set
\[
 b(Y)=\frac{i}{\xi}\{\psi'(0)\chi(mY)+\psi'(1)\chi(m(1-Y))\},\quad
 \widehat z=(-i\xi\psi,-\psi')+(b',-i\xi b).
\]
The correction has zero divergence and cancels both traces. For
$|\xi|\ge1$ the endpoint kernels $\sinh(|\xi|Y)/\sinh|\xi|$ and its
reflection have $L^2$ norms at most $C|\xi|^{-1/2}$. The scaled
first-order norm of the correction is bounded by
$Cm^{1/2}(|\psi'(0)|+|\psi'(1)|)$. The remaining nonzero frequencies
cost a fixed $C_\eps$, so Parseval gives the claimed bound.
Testing the ordinary gradient equation by $\mathsf R_hz$, using
$h\operatorname{div}_h(\mathsf R_hz)=\pi$, yields
\begin{align*}
 \|\pi\|_2^2&=\int_\cS h\nabla_hu:\nabla_h(\mathsf R_hz)
                    -\langle F,h\mathsf R_hz\rangle,\\
 \|\pi\|_2&\le C_K(\|\nabla u\|_2+\|F\|_{H^{-1}}),
\end{align*}
where the negative norm uses tests vanishing at both ends.

Freeze the coefficients in the interior and divergence equations as in
\eqref{a2:frozen-parent}. Use the constant-coefficient Dirichlet
estimate with the localized velocity trace. For
$X_{s,m}=\|\chi_m u\|_{H^s}+\|\chi_m\pi\|_{H^{s-1}}$, the principal
coefficient differences cost $C_*\delta X_{s,m}$ on a patch of
oscillation at most $\delta$. As in
\eqref{a2:top-volume}--\eqref{a2:divergence-volume}, differentiating
a coefficient costs at most $s$ derivatives of $h$. Above order seven
place this high factor in $L^2$ and use $H^2\hookrightarrow L^\infty$
for $\nabla^2u,\nabla p$. The cutoff terms also involve derivatives of the graph coefficients.
For example, applying $\partial_X^{s-1}$ to
$\nabla_h\chi_m\cdot u$ gives, among other terms,
\[
 -\eps Y(\partial_Y\chi_m)\frac{u_1}{h}\,\partial_X^s h.
\]
The first-order coefficient of $\partial_Y$ in \eqref{a2:laplace-coefficients} contains
$-\eps^2Yh_{XX}/h$, so the commutator
$[\Delta_h,\chi_m]u$ can also involve $s$ derivatives of $h$
when estimated in $H^{s-2}$.

Using the bulk and divergence cutoff terms in \eqref{a2:cutoff-parent} with pressure
$\pi=p-\av{p}_\cS$, we obtain, as in \eqref{a2:cutoff-estimate},
\[
\begin{aligned}
 &\|[\Delta_h,\chi_m]u\|_{H^{s-2}}
    +\|(\nabla_h\chi_m)\pi\|_{H^{s-2}}
    +\|\nabla_h\chi_m\cdot u\|_{H^{s-1}}\\
 &\quad\le C_{\delta,K}
     \bigl(\|u\|_{H^{s-1}}+\|\pi\|_{H^{s-2}}\bigr)\\
 &\qquad {}+C_{\delta,K}\mathbf{1}_{\{s>7\}}
      \|h-\bar h\|_{H^s}
      \bigl(\|u\|_{H^4}+\|\nabla p\|_{H^2}\bigr).
\end{aligned}
\]
For $2\le s\le7$ the last line is omitted entirely.
Indeed, the commutator contains at most one derivative of $u$.
The coefficients of the second-order part and of the divergence
operator depend on $h$ and $h_X$, whereas the first-order part
of the Laplacian also involves $h_{XX}$. Thus the fixed $H^7$
bound on the graph suffices through order seven.
For $s=8,9$ we estimate the highest derivatives of the coefficients
in $L^2$ and the accompanying factors $u$, $\nabla u$ or $\pi$
in $L^\infty$. The remaining products follow from the same tame
product estimate. Since $\av{\pi}_\cS=0$, Poincar\'e's
inequality gives $\|\pi\|_{H^3}\le C\|\nabla p\|_{H^2}$.
The constants $C_{\delta,K}$ may depend on the fixed cover and its
cutoffs.
The constant $C_*$ is independent of the number of patches and cutoff
derivatives. Absorb the principal difference on each patch before
summing. Globally interpolate the lower norms against the left side,
$\|u\|_2$ and the preceding pressure bound. A final interpolation
of $\|\nabla u\|_2$ proves \eqref{a6:dirichlet-stokes}.

\emph{3. The fixed normal trace and the Cartesian descent.}
For $2\le\ell\le4$, apply the two trace estimates for $B$ to
$\partial_X^j\partial_T^{\ell-1}\mathcal U$, $0\le j\le d_\ell+2=d_{\ell-1}$.
The fixed identity $\partial_T h=B\mathcal U$ gives
\begin{equation}\label{E:fixed-traces}
\begin{aligned}
 \|\partial_T^\ell h\|_{H^{d_\ell+3/2}}
 &\le C_\eps\sum_{j=0}^{d_\ell+2}
    \|\partial_X^j\partial_T^{\ell-1}\mathcal U\|_H
 \le C_\eps\alpha^{-1/2}\sqrt E,\\
 \|\partial_T^\ell h\|_{H^{d_\ell+5/2}}
 &\le C_\eps\sum_{j=0}^{d_\ell+2}
    \|\partial_X^j\partial_T^{\ell-1}\mathcal U\|_V
 \le C_\eps\sqrt{D^\circ}.
\end{aligned}
\end{equation}
Indeed the $H$ normal trace has order $-1/2$ and the $V$ trace
has order $1/2$. For $\ell=4$ only $j=0,1,2$ on the third time
derivative occur. At $\ell=1$ use instead
$\eps\partial_T h=n\cdot w|_1$. The $H^8$ Cartesian estimate yields
$\|\partial_T h\|_{H^{15/2}}\le C_K\sqrt E$, and the corrected velocities give
\begin{equation}\label{a6:dirichlet-trace}
 \|w|_1\|_{H^{r+1/2}}
 \le C_K\biggl(\sum_{j=0}^r\|Q_j\|_{H^1}+
                                  \|w\|_{H^3}\|h-\bar h\|_{H^{r+1}}\biggr).
\end{equation}
Indeed $\partial_X^rw|_1=Q_r|_1+(\partial_X^rh)(\mathcal D_2w)|_1$.
Place $Q_r|_1$ in $H^{1/2}$ and use the $H^{1/2}$ product inequality
with $(\mathcal D_2w)|_1\in H^{3/2}$. Applying the same kinematic identity
with $\partial_X h\in H^8$ now gives
\[
 \|w|_1\|_{H^{17/2}}+\|\partial_T h\|_{H^8}
 \le C_K(\sqrt{D^\circ}+k\sqrt E).
\]
The remaining half derivative of $\partial_T h$ will follow from curvature.

Start with $\mathsf P_h=\mathsf R_h^{-1}=
\left(\begin{smallmatrix}h&0\\-\eps Y\partial_X h&1\end{smallmatrix}\right)$:
\[
 \mathsf P_h\partial_T^4w=\partial_T^4 z_{\mathcal U}
 -\sum_{a=1}^4\binom4a(\partial_T^a\mathsf P_h)\partial_T^{4-a}w .
\]
The first term in $H^1$ is bounded by $C_\eps\sqrt{D^\circ}$.
For $a=1,2$ the $W^{1,\infty}$ matrix norms cost $Ck$ from
$\partial_T h\in H^5$, $\partial_T^2 h\in H^3$, with the velocities
in $H^1$ by \eqref{a6:energy-recovery}. For $a=3$ use
$\|\partial_T^3h\|_{H^2}\|\partial_T w\|_{H^4}$, and for $a=4$ use
$\|\partial_T^4h\|_{H^2}\|w\|_{H^6}\le C_\eps k\sqrt{D^\circ}$
by \eqref{E:fixed-traces}. Multiplication by $\mathsf R_h$ gives
$\|\partial_T^4w\|_{H^1}\le C_K(\sqrt{D^\circ}+k\sqrt E)$.

Next apply \eqref{a6:dirichlet-stokes} in the following order.
The factor $\alpha$ in $F_\ell^{(1)}$ stays fixed throughout.
\[
\begin{array}{c|c|c|c|c|c}
 \ell&s=d_\ell+1&\partial_T^{\ell+1}w&
 (\partial_T^\ell w)|_1&\partial_T^\ell w&\nabla\partial_T^\ell p\\\hline
 3&3&H^1&H^{5/2}&H^3&H^1\\
 2&5&H^3&H^{9/2}&H^5&H^3\\
 1&7&H^5&H^{13/2}&H^7&H^5\\
 0&9&H^7&H^{17/2}&H^9&H^7
\end{array}
\]
Each acceleration is precisely the preceding Cartesian estimate.
In particular the ninth-order step uses the $H^7$ bound just obtained
for $\partial_T w$.

Only the first four estimates of \eqref{a6:recovery-source-bounds}
are needed at $s=d_\ell+1$. In \eqref{a6:material-source-partitions}
the highest height rate needs $H^{s-2}=H^{d_{\ell+1}+1}$ and the
current velocity at most $H^{s-1}=H^{d_\ell}$. Their partners are
low velocity or height rates. In
\eqref{a6:coefficient-source-allocation} one has
$s\le d_{\ell-a}$ and $s\le d_a+1$ for $1\le a\le\ell$. Thus the
lower time solutions and the $H^s$ coefficient height are covered by
\eqref{a6:energy-recovery}, with the exceptional $(3,1)$ and $(3,2)$
allocations above. In particular $\partial_T^3w$ never serves as a low
$H^2$ multiplier. Every product retains a vanishing low factor:
\[
 \|F_\ell^{(2)}\|_{H^{s-2}}+\|F_\ell^{(3)}\|_{H^{s-2}}
       +\|g_\ell\|_{H^{s-1}}\le C_K k\sqrt E .
\]
The additional graph product at $(0,9)$ is bounded by
$\|h-\bar h\|_{H^9}(\|w\|_{H^4}+\|\nabla p\|_{H^2})\le C_Kk\sqrt E$.

For $1\le\ell\le3$ expand
\[
 \partial_T^\ell w=\mathsf R_h \partial_T^\ell z_{\mathcal U}
 +\sum_{a=1}^\ell\binom{\ell}{a}
                  (\partial_T^a\mathsf R_h)\partial_T^{\ell-a} z_{\mathcal U}.
\]
The $V$ estimates through $j=d_\ell$ give the principal flux trace
in $H^{d_\ell+1/2}$. At $\ell=1$ keep the other endpoint
\[
 \|(\mathsf R_h-\mathsf R_{\bar h})|_1\|_{H^{13/2}}
 \|(\partial_T z_{\mathcal U})|_1\|_\infty
 \le C_K\|h-\bar h\|_{H^{15/2}}k\le C_K k\sqrt E .
\]
For $\ell=2,3$ the entire matrix acts as a low multiplier. At $a=\ell$
use $\partial_T^\ell h$ in $H^{d_\ell+3/2}$ from the preceding traces.
For $0<a<\ell$ the lower time flux has two extra spatial orders in
the energy estimate and the coefficient uses only the first two height
rates as low multipliers. Indeed, kinematics and its first time
derivative give the extra half derivative in \eqref{pc:chain-table}.
By \eqref{pc:K6}, the Piola products and the trace theorem,
\[
 \|\partial_T h\|_{H^{11/2}}+\|\partial_T^2 h\|_{H^{7/2}}
 \le C_\eps\bigl(\|\mathcal U\|_{H^6}
       +\|\partial_T\mathcal U\|_{H^4}\bigr)\le C_K k .
\]
The mass term uses $Q_0=w$, the positive
time $V$ norms and the same products. Thus, including
\eqref{a6:dirichlet-trace},
\[
 \|\partial_T^\ell w\|_2+\|(\partial_T^\ell w)|_1\|_{H^{s-1/2}}
 \le C_K(\sqrt{D^\circ}+k\sqrt E),\qquad 0\le\ell\le3 .
\]
Write $\mathcal X_4=\|\partial_T^4w\|_{H^1}$ and
$\mathcal X_\ell=\|\partial_T^\ell w\|_{H^{d_\ell+1}}+
\|\nabla\partial_T^\ell p\|_{H^{d_\ell-1}}$ for $\ell<4$.
The four successive inequalities give
\begin{equation}\label{E:descent}
 \mathcal X_\ell\le C_K(\sqrt{D^\circ}+\alpha\mathcal X_{\ell+1}+k\sqrt E),
 \qquad \sum_{\ell=0}^4\mathcal X_\ell
 \le C_K(\sqrt{D^\circ}+k\sqrt E).
\end{equation}

\emph{4. Pressure constant and surface curvature.}
Recover the pressure constant from the actual normal traction:
\begin{equation}\label{a6:pressure-constant}
 p|_1=\frac{n\cdot\mathbb D_h w\,n}{|n|^2}-\kappa_\eps/\eps,
       \qquad \int_\TT\kappa_\eps=0.
\end{equation}
To display the normalization, write the strain projection as
\[
 c_j^e(h,\partial_X h)\partial_ew^j
   =\frac{n\cdot\mathbb D_h w\,n}{|n|^2},
 \qquad c_j^e=\frac{2\sum_i n_i n_jd_i^e}{|n|^2}.
\]
Since $\int_\TT\partial_T^\ell\kappa_\eps=0$, differentiation of the exact traction gives the mean identity
\begin{equation}\label{a6:pressure-mean}
 \av{\partial_T^\ell p|_1}_\TT
   =\sum_{a=0}^\ell\binom{\ell}{a}
          \av{(\partial_T^ac_j^e)\partial_e(\partial_T^{\ell-a} w)^j|_1}_\TT.
\end{equation}
For $1\le a\le\ell\le3$ use Cauchy--Schwarz on the circle:
\[
 \left|\av{(\partial_T^a c_j^e)\partial_e(\partial_T^{\ell-a}w)^j|_1}_\TT\right|
 \le C\|\partial_T^ac_j^e\|_{L^2(\TT)}
           \|\partial_T^{\ell-a}w\|_{H^2(\cS)}\le C_K k\sqrt E .
\]
The highest coefficient derivative is $\partial_X\partial_T^3h\in L^2$;
the remaining factors have low multiplier bounds. Only an $L^2$ strain
trace is required. For $a=0$ we keep the linear contribution
\begin{equation}\label{a6:pressure-mean-bound}\begin{gathered}
 |\av{\partial_T^\ell p|_1}_\TT|\le C_K(\|\partial_T^\ell w\|_{H^2}+k\sqrt E),\\
 \|\partial_T^\ell p\|_{H^s}
   \le C\{\|\nabla \partial_T^\ell p\|_{H^{s-1}}+|\av{\partial_T^\ell p|_1}_\TT|\},
 \quad s\ge1.
\end{gathered}\end{equation}
For the second inequality, subtract the volume mean, apply Poincare and the $H^1$ trace theorem, and use
$\av{\partial_T^\ell p}_\cS=\av{\partial_T^\ell p|_1}_\TT-\av{(\partial_T^\ell p-\av{\partial_T^\ell p}_\cS)|_1}_\TT$.
Combining the recovered pressure-gradient bound with \eqref{a6:pressure-mean}--\eqref{a6:pressure-mean-bound} recovers the complete pressure norm. No independent pressure normalization is imposed.
In the energy comparison the first term is bounded by
\eqref{a6:energy-recovery}. For the homogeneous comparison it is paid
by $\mathcal X_\ell$ in \eqref{E:descent}. Thus the recovered
$H^{d_\ell}$ pressure norms sum to at most $C_K(\sqrt{D^\circ}+k\sqrt E)$.

Finally solve the same normal traction for the curvature, including its mean-zero projection:
\begin{equation}\label{a6:surface-recovery}
 \partial_X^2(h-\bar h)
  =(1+\eps^2(\partial_X h)^2)^{3/2}\,\eps
          \left(\frac{n\cdot\mathbb D_h w\,n}{|n|^2}-p\right)\bigg|_1.
\end{equation}
The right side has the required zero mean because it equals $\partial_X^2 h$ for this actual solution.  The periodic Fourier inverse of $\partial_{XX}$ on mean-zero functions gives the $H^{r+3/2}$ height norm from the $H^{r-1/2}$ right side.  A high coefficient is paired with a low stress, and costs only the height energy.  The high stress trace is supplied by the recovered $H^{r+1}\times H^r$ velocity--pressure pair.  More explicitly, the $H^{15/2}$ stress trace
and the product of the $H^{15/2}$ coefficient variation with low
stress bound the right side by $C_K(\sqrt{D^\circ}+k\sqrt E)$.
Invert $\partial_{XX}$ first, and then apply
$\eps\partial_T h=n\cdot w|_1$ with the improved normal:
\[
 \|h-\bar h\|_{H^{19/2}}+\|\partial_T h\|_{H^{17/2}}
 \le C_K(\sqrt{D^\circ}+k\sqrt E).
\]
The remaining height rates are given by \eqref{E:fixed-traces}.

\emph{5. Piola conversion for time derivatives and the full recovery estimate.}
The full dissipation also contains the time derivatives of the Piola flux. To recover them, write
\[
 \mathsf P_h=\begin{pmatrix}h&0\\-\eps Y\partial_X h&1\end{pmatrix},\qquad
 \partial_T^\ell z_{\mathcal U}
 =\mathsf P_h\partial_T^\ell w+
       \sum_{a=1}^\ell\binom{\ell}{a}(\partial_T^a\mathsf P_h)
                                         \partial_T^{\ell-a}w.
\]

Take $H^{d_\ell+1}$ for $1\le\ell\le4$. At $a=0$ the coefficient
needs at most $h\in H^{d_\ell+2}$, hence at most $H^8$. At $\ell=1$
pair its high part with low $\partial_T w$; for $\ell\ge2$ the whole
matrix is in $W^{d_\ell+1,\infty}$. At $a=\ell$ the required
$\partial_T^\ell h\in H^{d_\ell+2}$ follows from the $H^8$ estimate
for $\partial_T h$ and \eqref{E:fixed-traces} for $\ell\ge2$.
The extra cost is at most $C_K(k\sqrt{D^\circ}+k^2\sqrt E)$ after
multiplication by the low base velocity. Intermediate terms put the
lower time velocity in the energy norm and the first or second height
rate in the low multiplier norm, or the high height rate against the low
velocity derivative. For instance $a=3,\ell=4$ uses
$\|\partial_T^3h\|_{H^2}\|\partial_T w\|_{H^4}$. Since $k$ is bounded,
\eqref{E:descent}, the pressure and surface bounds and these
estimates for the time derivatives of the flux yield
\begin{equation}\label{E:homogeneous}
 \sqrt D\le C_R(\sqrt{D^\circ}+k\sqrt E),\qquad C_R=C_R(K,\eps).
\end{equation}

\emph{Interpolation at the geometric endpoints.}
To record also the intermediate orders in \eqref{a6:time-hessian-trace},
one may interpolate
\[
 \|\partial_T^4 h\|_{H^2}
 \le C\|\partial_T^4 h\|_{H^{3/2}}^{1/2}
      \|\partial_T^4 h\|_{H^{5/2}}^{1/2}
 \le C_K E^{1/4}D^{1/4}.
\]
The second endpoint already has the direct fixed trace bound.
In $\partial_T w=\mathsf R_h\partial_T z_{\mathcal U}
+(\partial_T\mathsf R_h)z_{\mathcal U}$ the geometric product uses
\begin{align*}
 \|\partial_T h\|_{H^8}
 &\le C_K(\|w\|_{H^{17/2}}+\|h-\bar h\|_{H^9}\|w\|_{H^3}),\\
 \|w\|_{H^{17/2}}&\le C\|w\|_{H^8}^{1/2}\|w\|_{H^9}^{1/2}.
\end{align*}
This checks the intermediate product; the acceleration at $(0,9)$
was obtained directly at $(1,7)$. More generally the midpoint between
$H^{d_\ell+3/2}$ and $H^{d_\ell+5/2}$ gives $H^{d_\ell+2}$
with cost $C_KE^{1/4}D^{1/4}$ by the energy and full norms.
For these interpolation remainders use
\begin{equation}\label{a6:recovery-young}
 C_KE^{1/4}D^{1/4}\le \nu\sqrt D+\frac{C_K^2}{4\nu}\sqrt E .
\end{equation}
Dividing the allowance as $\nu/L_r$ over the $L_r$ such products
gives the alternative comparison
\[
 (D_r^{\rm full})^{1/2}
 \le A_K(D_r^\circ)^{1/2}+C_{K,\nu}E^{1/2}
                         +A_K\nu(D_r^{\rm full})^{1/2}.
\]
Here $A_K\ge1$ is independent of $\nu$. Choose $\nu=(2A_K)^{-1}$
and absorb the last term, leaving the fixed energy coefficient
$C_{K,\nu}$. This gives the flux bounds for $\ell\ge1$ together with the
full dissipation comparison. The full flux norm enters $D_r^{\rm full}$
only for $\ell\ge1$. We have proved
\begin{equation}\label{a6:full-recovery}
 D_r^{\rm full}\le C_K(D_r^\circ+E_r^\circ),\qquad
 E_r^\circ\le C_K\mathcal H_r^2\le C_KD_r^{\rm full}.
\end{equation}
For the second comparison use the finite time products, bottom
Poincar\'e for the velocities, and the zero means of $h-\bar h$ and its
time derivatives. Conversely, each $V$ term with $\ell\ge1$ is in the full
flux sum and $Q_j=\partial_X^j w-Y(\partial_X^j h)\mathcal D_2w$ for $j\ge1$.
Taking one more spatial derivative of the product costs at most
$\|h-\bar h\|_{H^9}\|w\|_{H^3}$. Hence $D^\circ\le C_K D$.

\emph{6. Absorption near rest.}
Fix $C_P$ with $E\le C_P D$ on the entire low class.
Choose $d_{\rm rec}$ with $C_R\sqrt{C_P}d_{\rm rec}\le1/2$.
For $k\le d_{\rm rec}$, \eqref{E:homogeneous} gives
$\sqrt D\le2C_R\sqrt{D^\circ}$ and thus
$D+E\le4(1+C_P)C_R^2 D^\circ$. Only the low trajectory is restricted.

\end{proof}

\begin{lemma}[Spatial differentiated energy, including pressure and traction]\label{a6:spatial-test}
For the spatial calculation write $w=(w^1,w^2)$. For $1\le j\le r$, set $e_j=\frac12\{\alpha\int_\cS h|Q_j|^2+\int_\TT a_\Sigma|\partial_X^{j+1}h|^2\}$. The exact tested identity is \eqref{a6:spatial-ledger} below. Its complete remainder $\mathcal T_{s,j}$ satisfies, with $E=E_r^\circ$ and $D=D_r^{\rm full}$,
\begin{equation}\label{a6:spatial-bound}
 \sum_{j=1}^r|\mathcal T_{s,j}|
 \le C_K\{E+E^{1/2}D^{1/2}+E^{3/4}D^{1/4}+E^{1/4}D^{3/4}\}.
\end{equation}
In the fixed low neighborhood its alternative bound is $C(K_6^{\rm low}-1)D$.
\end{lemma}
\begin{proof}
\emph{1. Differentiate the conservative stress equation.}
We differentiate the conservative stress equation, which retains the pressure work of the corrected velocity.  Write
$\mathcal R_{S,j}=\partial_X^jS-S_j^g-Y(\partial_X^jh)\mathcal D_2S$.
Applying the good differentiation to the exact equation
$\alpha Lw-\operatorname{div}_h S=0$ gives
\begin{equation}\label{a6:stress-parent}
 \alpha(LQ_j+\eps^{-1}Q_j\cdot\nabla_h w)
       -\operatorname{div}_h S_j^g
 =\operatorname{div}_h\mathcal R_{S,j}
       +\sum_i\mathcal C_i^j(S_{i\cdot})-\alpha\mathcal R_j^L.
\end{equation}
\emph{2. Test and keep the complete boundary work.}
The field $Q_j$ has zero bottom trace. It is an admissible test of the full velocity--pressure equation. For the transport term, write
\[
 hLQ_j=h\partial_TQ_j+\mathcal A\cdot\nabla Q_j,
 \qquad \operatorname{div}\mathcal A=-\partial_T h,
 \qquad\mathcal A_2|_{0,1}=0.
\]
Thus its product rule is exactly
\[
 \int_\cS hLQ_j\cdot Q_j
 =\frac12\frac{\dd}{\dd T}\int_\cS h|Q_j|^2
   -\frac12\int_\cS \partial_T h|Q_j|^2
   -\frac12\int_\cS(\operatorname{div}\mathcal A)|Q_j|^2
 =\frac12\frac{\dd}{\dd T}\int_\cS h|Q_j|^2.
\]
Integration by parts in the conservative stress gives
\[
 -\int_\cS h\operatorname{div}_h S_j^g\cdot Q_j
 =\frac12\int_\cS h|\mathbb D_h Q_j|^2
       -\int_\cS h\Pi_j\operatorname{div}_h Q_j
       -\int_\TT S_j^gn\cdot Q_j.
\]
The boundary term from $\operatorname{div}_h\mathcal R_{S,j}$ cancels the term $-\mathcal R_{S,j}n$ in \eqref{a6:good-traction}, with their displayed signs. Put
\[
 G_j=\partial_X(w^1|_1(\partial_X^jh))
       +\sum_{a=1}^{j-1}\binom{j}{a}\partial_X^{a+1}h\partial_X^{j-a}w^1|_1,
 \quad C_j=\partial_X^jf_\eps(\partial_X h)-a_\Sigma\partial_X^{j+1}h,
 \quad g_j=\operatorname{div}_h Q_j.
\]
Since $\eps^{-1}n\cdot Q_j=\partial_T\partial_X^jh+G_j$, the principal capillary work is
\[\begin{aligned}
 \int_\TT \partial_X^j k_\Sigma n\cdot Q_j
 &=-\frac12\frac{\dd}{\dd T}\int_\TT a_\Sigma|\partial_X^{j+1}h|^2
   +\frac12\int_\TT (\partial_Ta_\Sigma)|\partial_X^{j+1}h|^2\\
 &   +\int_\TT\partial_X(a_\Sigma\partial_X^{j+1}h)G_j
   -\int_\TT C_j\partial_X(\eps^{-1}n\cdot Q_j).
\end{aligned}\]
Combining these three exact calculations gives the tested identity
\begin{align}\label{a6:spatial-ledger}
 e_j'+\frac12\int_\cS h|\mathbb D_h Q_j|^2
 ={}&\underbrace{\int_\cS h\Pi_jg_j}_{\mathrm I_j}
 -\underbrace{\int_\cS h\mathcal R_{S,j}:\nabla_h Q_j}_{\mathrm {II}_j}
 +\underbrace{\sum_i\int_\cS h\mathcal C_i^j(S_{i\cdot})\cdot Q_j}_{\mathrm {III}_j}\notag\\
 &-\underbrace{\alpha\eps^{-1}\int_\cS h(Q_j\cdot\nabla_h w)\cdot Q_j}_{\mathrm {IV}_j}
 -\underbrace{\alpha\int_\cS h\mathcal R_j^L\cdot Q_j}_{\mathrm V_j}\notag\\
 &+\underbrace{\int_\TT (k_\Sigma I-S)\partial_X^jn\cdot Q_j}_{\mathrm {VI}_j}
 -\underbrace{\int_\TT (\partial_X^jh)(\mathcal D_2S)n\cdot Q_j}_{\mathrm {VII}_j}\notag\\
 &+\underbrace{\sum_{a=1}^{j-1}\binom{j}{a}\int_\TT
                 (\partial_X^a k_\Sigma I-\partial_X^aS)\partial_X^{j-a}n\cdot Q_j}_{\mathrm {VIII}_j}\notag\\
 &+\underbrace{\frac12\int_\TT (\partial_Ta_\Sigma)|\partial_X^{j+1}h|^2
       +\int_\TT\partial_X(a_\Sigma\partial_X^{j+1}h)G_j
       -\int_\TT C_j\partial_X(\eps^{-1}n\cdot Q_j)}_{\mathrm {IX}_j}.
\end{align}
All top integrals have the flat measure $\dd X$ and the unnormalized physical normal $n$; this is the boundary measure produced by the Piola identity. The signed sum of the nine displayed groups is $\mathcal T_{s,j}$.

At $j=1$ the empty commutators give $g_1=0$ and $\mathcal R_1^L=0$.
For $j\ge2$ the negative pressure work in \eqref{a6:pressure-transfer}
has moved to the right. Consequently
\[
 \mathrm I_j=-\int_\cS(\partial_X^{j-1}p)\partial_X(hg_j)
 -\int_\cS hY(\partial_X^jh)(\mathcal D_2p)g_j .
\]
The finite sum for $\mathcal C_i^j$ leaves at most $j+1$ derivatives
of the height and velocity after this transfer. At $j=8$ only
$\partial_X^7p$ is needed in the first term. Thus
\[
 \begin{aligned}
 |\mathrm I_j|\le{}&\|\partial_X^{j-1}p\|_2\,
                       \|\partial_X(hg_j)\|_2
 +\|h\|_\infty\|(\partial_X^jh)\|_{L_X^\infty}
                         \|\mathcal D_2p\|_\infty\|g_j\|_2\\
 \le{}&C_K E^{1/2}\{D^{1/2}+E^{1/2}\}+C_KE.
 \end{aligned}
\]
In the first factor of the first product only $j-1$ pressure derivatives are used. In its second factor the highest velocity has $j+1$ derivatives and is in $D^{1/2}$; the highest height has $j+1$ derivatives and is in $E^{1/2}$. The other factors have the lower multiplier orders specified below. Thus \eqref{a6:energy-recovery} gives the pre-Young bound
\begin{equation}\label{a6:pressure-budget}
 |\mathrm I_j|\le C_K(E_r^\circ)^{1/2}(D_r^{\rm full})^{1/2}
                         +C_KE_r^\circ.
\end{equation}
Every term here has a positive derivative of the actual height or a velocity or pressure in its low factor.  On a small low neighborhood its alternative homogeneous bound is
$C(K_6^{\rm low}-1)D_r^{\rm full}$.

\emph{3. Viscous and transport integrals.}
All volume allocations come from the finite sums
\eqref{a6:raw-leibniz}, \eqref{a6:good-remainder} and
\eqref{a6:stress-parent}.  For the pure spatial rows, use the low endpoints
$w\in H^4$, $p\in H^3$ and $h\in H^4$ already in $K_6^{\rm low}$. Interpolate the
internal spatial allocations between these endpoints and the single
high factor; no derivative-count reserve from a larger index is used.

In group III the stress still costs $w\in H^{j+1}$ and $p\in H^j$.
For example, in $(\partial_X^a d_i)\cdot\nabla\partial_X^{j-a}S$
with $a\le5$ put the coefficient in $L^\infty$ by $h\in H^7$.
For $a\ge6$ the second factor involves at most four velocity and
three pressure derivatives, bounded in $L^\infty$ by \eqref{pc:K6}.
Use the horizontal estimate \eqref{s2:commutator-product} for
intermediate allocations and $H^2(\cS)\subset L^\infty(\cS)$ for
their low bulk factors. The high interpolation exponents sum to one.
Each remainder retains a positive geometric derivative or a low
solution factor. Summing gives
\[
 C_K(E_r^\circ)^{1/2}(D_r^{\rm full})^{1/2}
                  +C_KE_r^\circ
\]
for the full spatial volume sum. More explicitly, the endpoint and internal sums in \eqref{a6:good-remainder} give
\begin{align}\label{a6:volume-allocation}
 |\mathrm {II}_j|
 &\le C\|\mathcal R_{S,j}\|_2\|Q_j\|_{H^1}
 \le C_K E^{1/2}D^{1/2},\notag\\
 |\mathrm {III}_j|
 &\le C_K\{\|h-\bar h\|_{H^{j+1}}(\|w\|_{H^4}+\|p\|_{H^3})
          +\|h-\bar h\|_{H^4}(\|w\|_{H^{j+1}}+\|p\|_{H^j})\}\|Q_j\|_2\notag\\
 &\le C_KE^{1/2}D^{1/2}+C_KE,\notag\\
 |\mathrm {IV}_j|&\le\alpha\eps^{-1}\|h\|_\infty
                       \|\nabla_h w\|_\infty\|Q_j\|_2^2\le C_KE,\notag\\
 |\mathrm V_j|&\le\alpha\|h\|_\infty\|\mathcal R_j^L\|_2\|Q_j\|_2
                  \le C_K\{E+E^{1/2}D^{1/2}\}.
\end{align}
In group V the term
$-(\partial_X^j\partial_T\varphi)\mathcal D_2w$ cancels the first
part of $(\mathcal D_T\partial_X^j\varphi)\mathcal D_2w$.
Thus $\mathcal C_T^j(w)$ needs at most $j-1$ horizontal derivatives
of $\partial_T h$, covered by its $H^7$ bound in
\eqref{a6:energy-recovery}. The advective endpoint belongs to IV.
For the internal sum in $\mathcal R_j^L$ apply the order-$(j-1)$
product estimate to $\partial_Xw$ and $\mathcal D_iw$. The total
velocity order can reach $j$, giving $\|\mathcal R_j^L\|_2\le C_K\sqrt E$.
The principal transport already canceled the mass rate through
$\operatorname{div}\mathcal A=-\partial_T h$ and zero boundary flux.

The remaining traction terms are exactly the four families in
\eqref{a6:good-traction} after the canceled $\mathcal R_{S,j}$ term.  The $\mathcal D_2S$ family has \eqref{a6:taylor-work}.  For $(k_\Sigma I-S)\partial_X^jn$, put the low stress in $L^\infty(\TT)$, $\partial_X^{j+1}h$ in $L^2(\TT)$, and use the $L^2$ trace interpolation for $Q_j$.  This gives $C_K E^{3/4}D^{1/4}$.  In the internal sum, if the stress is high, its trace is controlled by the full dissipation and the remaining normal derivative is low; the result is $C_KE^{1/4}D^{3/4}$.  If the normal derivative is high, the stress is low and the preceding $E^{3/4}D^{1/4}$ bound applies.  The capillary factors $\partial_X^a k_\Sigma$, $a\le j-1$, need at most $h\in H^{j+1}$ and follow the latter allocation.  These two alternatives cover the entire range $1\le a\le j-1$. With the local labels of \eqref{a6:spatial-ledger}, the actual boundary estimates are
\begin{align}\label{a6:traction-allocation}
 |\mathrm {VI}_j|&\le C\|k_\Sigma I-S\|_{L^\infty(\TT)}
       \|\partial_X^{j+1}h\|_{L^2(\TT)}\|Q_j|_1\|_2
                 \le C_KE^{3/4}D^{1/4},\notag\\
 |\mathrm {VII}_j|&\le C\|\mathcal D_2S|_1\|_2\|(\partial_X^jh)\|_\infty\|Q_j|_1\|_2
                 \le C_KE^{3/4}D^{1/4},\notag\\
 |\mathrm {VIII}_j|&\le C\sum_{a=1}^{j-1}\binom{j}{a}
             \|(\partial_X^a k_\Sigma I-\partial_X^aS)\partial_X^{j-a}n\|_2\|Q_j|_1\|_2\notag\\
 &\le C_K\{E^{3/4}D^{1/4}+E^{1/4}D^{3/4}\}.
\end{align}
The last line uses $L^2\times L^\infty$ for the high-stress branch and $L^\infty\times L^2$ for the high-normal branch. The first two lines use the exact $L^2$ trace interpolation $\|Q_j|_1\|_2\le C\|Q_j\|_2^{1/2}\|Q_j\|_{H^1}^{1/2}$, giving the displayed powers before Young.

For $j\ge1$, the principal capillary term uses
$\partial_X^j k_\Sigma=\eps^{-1}\partial_X(a_\Sigma\partial_X^{j+1}h+C_j)$,
$C_j=\partial_X^jf_\eps(\partial_X h)-a_\Sigma\partial_X^{j+1}h$.
Insert \eqref{a6:good-kinematic}, and integrate once in $X$.  The principal output is
$-\tfrac12\partial_T\int a_\Sigma|\partial_X^{j+1}h|^2$.
The coefficient rate is $(\partial_Ta_\Sigma)=-3\eps^2\partial_X h(1+\eps^2(\partial_X h)^2)^{-5/2}\partial_X\partial_T h$.
The surface transport is integrated as a derivative of
$w^1|_1 (\partial_X^jh)$; its energy contribution is a low derivative of $w^1|_1$ times the surface energy.  The remaining kinematic products are exactly the finite sum in \eqref{a6:good-kinematic}; its one high boundary velocity uses the trace interpolation just given, while its high height alternative uses the surface energy.  For $C_j$, the unique top derivative has canceled.  The one-dimensional fractional product estimate gives
$\|C_j\|_{H^{1/2}}\le C_K\|h-\bar h\|_{H^{j+1}}$.
Pair it with the $H^{-1/2}$ derivative of the test trace.  This proves the same $E^{1/2}D^{1/2}$ scale for its work.  The fractional product estimate follows by differentiating the integer part and using
$|a_\Sigma(X)-a_\Sigma(X')|\le\|(\partial_Xa_\Sigma)\|_\infty|X-X'|$ in the $H^{1/2}$ difference quotient; the high coefficient is placed in $H^{1/2}$ and the low factor in $W^{1,\infty}$.
For clarity write $v=w^1|_1$ and $K_j=G_j-\partial_X(v(\partial_X^jh))$. The transport part has the exact one-dimensional integration
\begin{align*}
 &\int_\TT\partial_X(a_\Sigma\partial_X^{j+1}h)\partial_X(v\partial_X^jh)\\
 &=\tfrac12\int_\TT((\partial_Xa_\Sigma)v-3a_\Sigma\partial_Xv)
              |\partial_X^{j+1}h|^2
 -\int_\TT a_\Sigma(\partial_X^2v)(\partial_X^jh)\partial_X^{j+1}h.
\end{align*}

The coefficients in this identity are low norms; hence its absolute value is at most $C_KE$. The internal kinematic sum has
$\|K_j\|_{H^{1/2}}\le C_K\sqrt E$. For $a\le4$ the factor
$\partial_X^{a+1}h\in H^2\subset W^{1,\infty}$ multiplies at most
seven horizontal derivatives of $v$, in $H^{1/2}$ by
\eqref{a6:energy-recovery}. For $a\ge5$ the velocity trace has at most
three derivatives and remains in $H^{5/2}$; the height has at most
eight derivatives and remains in $H^1$. Pair the resulting sum with
$\partial_X(a_\Sigma\partial_X^{j+1}h)\in H^{-1/2}$. Hence
\begin{align}\label{a6:capillary-allocation}
 \left|\frac12\int (\partial_Ta_\Sigma)|\partial_X^{j+1}h|^2\right|
      &\le\tfrac12\|(\partial_Ta_\Sigma)\|_\infty\|\partial_X^{j+1}h\|_2^2\le C_KE,\notag\\
 \left|\int\partial_X(a_\Sigma\partial_X^{j+1}h)K_j\right|
      &\le C_K\|(\partial_X^jh)\|_{H^{3/2}}\|K_j\|_{H^{1/2}}
                        \le C_KE^{1/2}D^{1/2},\notag\\
 \left|\int C_j\partial_X(\eps^{-1}n\cdot Q_j)\right|
      &\le C_{\eps,K}\|C_j\|_{H^{1/2}}\|Q_j\|_{H^1}
                        \le C_KE^{1/2}D^{1/2},\notag\\
 |\mathrm {IX}_j|&\le C_K\{E+E^{1/2}D^{1/2}\}.
\end{align}
The half-order surface norm in this estimate is supplied by Lemma~\ref{a6:recovery}.

Combining \eqref{a6:spatial-ledger}, \eqref{a6:pressure-budget}, \eqref{a6:volume-allocation}, \eqref{a6:traction-allocation}, and \eqref{a6:capillary-allocation} proves \eqref{a6:spatial-bound}. Each remainder has a low factor vanishing at flat rest; using \eqref{a6:full-recovery} before Young gives the alternative homogeneous bound.
\end{proof}

\begin{lemma}[Energy estimates for time derivatives]\label{a6:time-test}
For $I=(j,\ell)$, $\ell\ge1$, $j+2\ell\le r$, write $D^I=\partial_X^j\partial_T^\ell$. The exact weak equation and energy identity are \eqref{a6:time-parent} and \eqref{a6:time-test-parent}. The sum of all their remainders satisfies
\begin{equation}\label{a6:time-bound}
 \sum_I|\mathcal T_{t,I}|
 \le C_K\{E+E^{1/2}D^{1/2}+E^{3/4}D^{1/4}+E^{1/4}D^{3/4}\},
 \qquad E=E_r^\circ,\quad D=D_r^{\rm full}.
\end{equation}
In the fixed low neighborhood the same sum is at most $C(K_6^{\rm low}-1)D$.
\end{lemma}
\begin{proof}
\emph{1. Differentiate the actual weak equation.}
We differentiate in the height chart using the unweighted operators
$D^I$. Write $e_x=(1,0)$ and $P_v$ for the first component of $z_v$.

Write $e_t=(0,1)$, $C=hR^{\mathsf T}R$, $R=\mathsf R_h$, and $\Gamma=\mathcal Q-YB\mathcal U$. The actual weak equation, including the complete traction, is
\[
 \alpha M_h^\sharp(\partial_T\mathcal U,\Phi)+a_h^\sharp(\mathcal U,\Phi)
       +\int_\TT f_\eps(\partial_X h)(B\Phi)_X
       +\alpha\mathcal N_h^\sharp(\mathcal U,\mathcal U;\Phi)=0.
\]
For a time-dependent functional $\mathcal F$ and a fixed smooth
test $\Phi$, use the distributional convention
\begin{equation}\label{s6:dual-unweighted}
 (D^I\mathcal F)(\Phi)
   =(-1)^j\partial_T^\ell\{\mathcal F(\partial_X^j\Phi)\}.
\end{equation}
In particular apply this definition to
$\mathcal F=\mathcal N_h^\sharp(\mathcal U,\mathcal U;\cdot)$.
Periodicity transfers the horizontal derivatives to the five
densities in \eqref{a6:transport-density}, since $\partial_X$
commutes with $\partial_Y$ and with $B$. The estimates below extend
the resulting pairings to $V$. No time weight $c_\kappa$ occurs.
For $\beta=(a,b)\le I$, the binomial coefficient means $\binom{I}{\beta}=\binom{j}{a}\binom{\ell}{b}$. Coefficient derivatives are defined without differentiating the two flux arguments:
\[
 \begin{aligned}
 M^{[\beta]}(u,\Phi)&=\int_\cS z_u\cdot(D^\beta C)z_\Phi,\\
 a^{[\beta]}(u,\Phi)&=\frac12\sum_{\beta_0+\beta_1+\beta_2=\beta}
       \frac{\beta!}{\beta_0!\beta_1!\beta_2!}
       \int_\cS (D^{\beta_0}h)
       (\mathscr E_h^{[\beta_1]}z_u):(\mathscr E_h^{[\beta_2]}z_\Phi),
 \end{aligned}
\]
where $\mathscr E_hz=\mathbb D_h(Rz)$ and the brackets differentiate its coefficients only. In particular the second strain is differentiated whenever $\beta_2\ne0$. For each fixed $\Phi\in V$
interpret the mass derivative in time distributions. With $M_h$ the
operator representing $M_h^\sharp$ on $H$, put
\[
 M_h^\sharp(\partial_T D^I\mathcal U,\Phi)
 :=\langle\partial_T(M_hD^I\mathcal U),\Phi\rangle
 -((\partial_T M_h)D^I\mathcal U,\Phi)_H .
\]
Thus at $I=(0,4)$ we differentiate the mass pairing, as in
\eqref{s6:top-mass-endpoint}, without applying $M_h$ to a
$V^*$ derivative. The differentiated equation is
\begin{align}\label{a6:time-parent}
 &\alpha M_h^\sharp(\partial_T D^I\mathcal U,\Phi)+a_h^\sharp(D^I\mathcal U,\Phi)\notag\\
 &\qquad+\int_\TT a_\Sigma\partial_X D^Ih(B\Phi)_X
       +\alpha\mathcal N_h^\sharp(\mathcal U,D^I\mathcal U;\Phi)\notag\\
 &={}\underbrace{-\alpha\sum_{0<\beta\le I}\binom{I}{\beta}
          M^{[\beta]}(D^{I-\beta+e_t}\mathcal U,\Phi)}_{\mathfrak M_I(\Phi)}\notag\\
 &\underbrace{-\sum_{0<\beta\le I}\binom{I}{\beta}
          a^{[\beta]}(D^{I-\beta}\mathcal U,\Phi)}_{\mathfrak A_I(\Phi)}\notag\\
 &\underbrace{-\alpha\{D^I\mathcal N_h^\sharp(\mathcal U,\mathcal U;\cdot)
                 -\mathcal N_h^\sharp(\mathcal U,D^I\mathcal U;\cdot)\}(\Phi)}_{\mathfrak N_I(\Phi)}\notag\\
 &\underbrace{-\int_\TT C_I(B\Phi)_X}_{\mathfrak C_I(\Phi)},
 \qquad \partial_T D^Ih=BD^I\mathcal U,
\end{align}
where $C_I=D^If_\eps(\partial_X h)-a_\Sigma D^I\partial_X h$, $a_\Sigma=f_\eps'(\partial_Xh)$.
The zero derivative leaves $F(g)$ unchanged. For $|\beta|_p>0$ use
\begin{equation}\label{a6:coefficient-chain}
 D^\beta F(g)=\sum_{s=1}^{a+b}\frac1{s!}
  \sum_{\substack{\gamma_1+\cdots+\gamma_s=\beta\\|\gamma_i|_p>0}}
  \frac{\beta!}{\gamma_1!\cdots\gamma_s!}
 F^{(s)}(g)[D^{\gamma_1}g,\ldots,D^{\gamma_s}g].
\end{equation}
For $C_I$ the same formula has $g=\partial_X h$, $F=f_\eps$, and only $s\ge2$. Products of matrix entries use the ordinary multinomial rule. These formulas specify all coefficients and all index ranges of the four functionals.

We record the tested identity, first for smooth fields. For the
strong class we estimate the four functionals on arbitrary $V$ tests
below before invoking Lemma~\ref{realization:mass-trace}.
The flux $D^I\mathcal U$ has fixed zero divergence and bottom trace.
For $\Phi=D^I\mathcal U$ the principal transport and mass terms combine as
\[
 M_h^\sharp(\partial_T D^I\mathcal U,D^I\mathcal U)
       +\mathcal N_h^\sharp(\mathcal U,D^I\mathcal U;D^I\mathcal U)
             =\frac12\frac{\dd}{\dd T}M_h^\sharp(D^I\mathcal U,D^I\mathcal U).
\]
Using $\partial_T D^Ih=BD^I\mathcal U$ gives the exact tested identity
\begin{align}\label{a6:time-test-parent}
 & \frac12\frac{\dd}{\dd T}
   \left\{\alpha M_h^\sharp(D^I\mathcal U,D^I\mathcal U)+\int_\TT a_\Sigma|\partial_X D^Ih|^2\right\}
        +a_h^\sharp(D^I\mathcal U,D^I\mathcal U)\notag\\
 &={}\mathfrak M_I(D^I\mathcal U)+\mathfrak A_I(D^I\mathcal U)
       +\mathfrak N_I(D^I\mathcal U)\notag\\
 &\quad+\mathfrak C_I(D^I\mathcal U)
       +\underbrace{\frac12\int_\TT (\partial_Ta_\Sigma)|\partial_X D^Ih|^2}_{\mathfrak S_I}.
\end{align}
The sum on the right is $\mathcal T_{t,I}$. The time product rules in the strong class are justified in
\eqref{s6:strong-testing} and the argument following it.

\emph{2. The exceptional mass term.}
For mass, a spatial coefficient of order one at a derivative pair with at least two horizontal derivatives is treated by one horizontal integration, displayed below.  Its acceleration then has two fewer horizontal derivatives and one more time derivative, hence the same parabolic degree.  It is in the full energy, and its partner is a form test.  If there is only one horizontal derivative, evenness of $r$ places the next time derivative pair inside the triangle.  The first time derivative of a coefficient multiplies the current mass derivative pair and is a low coefficient times its energy.  All remaining mass allocations have total degree at most $r+2$.  If the geometry is high, the acceleration has degree at most five and its one horizontal embedding derivative has degree at most six, supplied by $K_6^{\rm low}$.  If the geometry is low, its partner lies in the full high energy after the displayed transfer.  The actual transfer, when $j\ge2$, is
\[
 \begin{aligned}
 \alpha M^{[e_x]}(\partial_X^{j-1}\partial_T^{\ell+1}\mathcal U,D^I\mathcal U)
 &=\alpha\int_\cS\partial_X\partial_X^{j-2}\partial_T^{\ell+1} z_{\mathcal U}
                                  \cdot (\partial_X C)D^I z_{\mathcal U}\\
 &=-\alpha\int_\cS \partial_X^{j-2}\partial_T^{\ell+1} z_{\mathcal U}\cdot
                \{(\partial_X^2C)D^I z_{\mathcal U}+(\partial_X C)\partial_XD^I z_{\mathcal U}\}.
 \end{aligned}
\]
The derivative pair $(j-2,\ell+1)$ has degree $j+2\ell$, so its mass norm is in $E$. The last derivative belongs to the form norm of the test, not to an unlisted acceleration. With $\beta=(a,b)$, the estimates for all mass allocations are
\begin{align}\label{a6:mass-allocations}
 |\mathfrak M_I^{[e_x]}(D^I\mathcal U)|
 &\le C_K\alpha\|\partial_X^{j-2}\partial_T^{\ell+1}\mathcal U\|_H
                    (\|D^I\mathcal U\|_H+\|D^I\mathcal U\|_V)
                       \le C_K(E+E^{1/2}D^{1/2}),\notag\\
 |\mathfrak M_I^{[\beta]}(D^I\mathcal U)|
 &\le C\alpha\|D^\beta C\|_\infty
                    \|D^{I-\beta+e_t}\mathcal U\|_H\|D^I\mathcal U\|_H
                       \le C_KE
       \quad\text{when the coefficient is low},\notag\\
 |\mathfrak M_I^{[\beta]}(D^I\mathcal U)|
 &\le C\alpha\|D^\beta C\|_{L_Y^\infty L_X^2}
             \|D^{I-\beta+e_t}z_{\mathcal U}\|_{L_Y^2L_X^\infty}
             \|D^I z_{\mathcal U}\|_{L_Y^\infty L_X^2}\notag\\
 &\le C_KE^{1/2}D^{1/2}
       \quad\text{when the coefficient is high}.
\end{align}
The $j=1$, $\beta=e_x$ case uses the next time derivative pair directly since $2(\ell+1)\le8$. For $\beta=e_t$ the coefficient is differentiated once in time, belongs to the low-order class and multiplies the velocity at the current index. The finite coefficient partitions \eqref{a6:coefficient-chain} supply the same low/high endpoints for every remaining term. Combining the three lines gives the entire mass family at scale $C_K E^{1/2}D^{1/2}+C_KE$.

\emph{3. Both placements of the highest geometric Hessian.}

In $\mathscr E_hz=\mathbb D_h(\mathsf R_hz)$ the geometric Hessian
arises only from
\[
 \mathcal D_1(G/h)=\eps^2Y\frac{\partial_X^2h}{h}
       -2\eps^2Y\frac{(\partial_Xh)^2}{h^2}.
\]
All derivatives falling on this single Hessian leave the input
undifferentiated. In $\mathfrak A_I(D^I\mathcal U)$ the two off-diagonal
entries cancel the factor $1/2$, while the Jacobian cancels $1/h$.
The exact sum is
\begin{equation}\label{a6:hessian-placements}
 -\eps^2\int_\cS Y(D^I\partial_X^2 h)
 \big[\mathcal P(\mathscr E_h D^Iz_{\mathcal U})_{12}
    +(D^I\mathcal P)(\mathscr E_h z_{\mathcal U})_{12}\big].
\end{equation}
By \eqref{a6:time-hessian-trace},
$\|D^I\partial_X^2 h\|_{L^2(\TT)}\le C_KE^{1/4}D^{1/4}$.
The absolute value of the sum is at most
\begin{align*}
 &C_\eps\|D^I\partial_X^2 h\|_{L^2(\TT)}
 \big(\|\mathcal P\|_\infty\|\mathscr E_h D^I z_{\mathcal U}\|_2
    +\|\mathscr E_h z_{\mathcal U}\|_{L_Y^2L_X^\infty}
          \|D^I z_{\mathcal U}\|_{L_Y^\infty L_X^2}\big)\\
 &\quad\le C_KE^{1/4}D^{3/4}.
\end{align*}
Both strains include their zeroth-order terms from $\nabla\mathsf R_h$.
For a single geometric factor let $m$ denote its assigned parabolic
order before the two horizontal derivatives. If every $m\le4$,
$7-m-2\ge1$ gives a low multiplier on the circle, even for two Hessians
with $4+4$ orders. After subtraction of the principal term the input
has degree at most seven, leaving one spatial derivative in the
energy. A factor with $5\le m\le7$ is unique. Use $L_X^2$ for its
$m+2\le9$ derivatives and $H^3(\cS)\subset W^{1,\infty}$ for the
remaining velocity of degree at most three. For $m=8$, only the two
positions in \eqref{a6:hessian-placements} exceed the nine surface
orders. If a time derivative falls on the normal in the kinematic
formula, the exact product is
\[
 \eps^{-1}\binom{\ell-1}{a}
           (\partial_T^an)\cdot\partial_T^{\ell-1-a}w,
                    \qquad 1\le a\le\ell-1.
\]
Here is the order count for those products.  Put $b_a=\ell-1-a$.  Since $\partial_T^an=(-\eps\partial_X\partial_T^a h,0)$, the product with $j$ horizontal derivatives has the two tame endpoint bounds
\begin{align}\label{a6:normal-product-endpoints}
 \|(\partial_T^an)\cdot\partial_T^{b_a}w|_1\|_{H^{j+3/2}}
 &\le C_K\bigl(\|\partial_T^a h\|_{H^{j+5/2}}+
                         \|\partial_T^{b_a}w\|_{H^{j+2}}\bigr),\\
 \|(\partial_T^an)\cdot\partial_T^{b_a}w|_1\|_{H^{j+5/2}}
 &\le C_K\bigl(\|\partial_T^a h\|_{H^{j+7/2}}+
                         \|\partial_T^{b_a}w\|_{H^{j+3}}\bigr).\notag
\end{align}
The high-normal term in the first line is within the energy because
$r-2a+1-(j+5/2)\ge2(\ell-a)-3/2\ge1/2$.
The high-velocity term is within the energy because
$r-2b_a-(j+2)\ge2a\ge2$.
In the second line the corresponding dissipation margins are
$r-2a+5/2-(j+7/2)\ge2(\ell-a)-1\ge1$ and
$r-2b_a+1-(j+3)\ge2a\ge2$.
The trace theorem explains the extra half derivative in each velocity target.  These endpoint estimates are read with the one-high-factor partition: if a time jet itself has parabolic degree greater than $r/2$, use only the endpoint carrying that jet, and place the other factor in its complete low multiplier norm.   If both time jets have low degree, the usual two-endpoint tame inequality applies.  Lemma~\ref{pc:normal-products} lists the six possible time pairs. The exceptional pair $(3,0)$ puts the height entirely in the high slot and uses the base $w\in H^6$ multiplier.  All internal horizontal allocations have the same endpoints by the one-dimensional fractional product estimate.  Thus the first line of \eqref{a6:normal-product-endpoints} is at most $C_KE^{1/2}$ and the second at most $C_KD^{1/2}$.  Interpolating halfway gives $C_KE^{1/4}D^{1/4}$ for the needed $H^{j+2}$ geometric norm.  Multiplication by the high form test gives the full time-Hessian scale $C_KE^{1/4}D^{3/4}$, including both strain placements.  A product of two Hessians has at most one high factor; the other lies in the low multiplier class.

\emph{4. All five weak transport densities.}
For the actual height chart, vertical integration of $\Gamma\partial_Y(Rz_\mathcal U)$ uses $\Gamma|_{0,1}=0$. Since $\partial_Y\Gamma=-\partial_X\mathcal P-B\mathcal U$, the complete weak functional is
\begin{align}\label{a6:transport-density}
 \mathcal N_h^\sharp(\mathcal U,\mathcal U;\Phi)
 ={}&\int_\cS
  \underbrace{R^{\mathsf T}h(\partial_T R)z_\mathcal U}_{F^{(1)}}\cdot z_\Phi
 +\int_\cS\underbrace{R^{\mathsf T}R\mathcal P\partial_Xz_\mathcal U}_{F^{(2)}}\cdot z_\Phi\notag\\
 &+\int_\cS\underbrace{-\partial_Y\Gamma R^{\mathsf T}Rz_\mathcal U}_{F^{(3)}}\cdot z_\Phi
 +\int_\cS\underbrace{(R^{\mathsf T}(\partial_X R)\mathcal P-\Gamma (\partial_Y R)^{\mathsf T}R)z_\mathcal U}_{F^{(4)}}\cdot z_\Phi\notag\\
 &+\int_\cS\underbrace{-\Gamma R^{\mathsf T}Rz_\mathcal U}_{F^{(5)}}\cdot\partial_Yz_\Phi .
\end{align}
Here $\partial_T R=D R[YB\mathcal U]$ is the actual reconstruction rate.
We display the differentiated densities with the signs of
$+\alpha D^I\mathcal N_h^\sharp$ before moving the remainder
to the right of \eqref{a6:time-parent}. Thus the pair in
\eqref{a6:connection-parent} contributes
$-\Theta_I^{(1)}-\Theta_I^{(2)}$ to $\mathfrak N_I(D^I\mathcal U)$, and
the fifth-density term in \eqref{pc:high-gamma-work} also changes
sign there. The estimates below use absolute values after the
principal transport cancellation in \eqref{a6:time-test-parent}. Each $D^IF^{(a)}$ means the complete finite product sum
\[
 D^I(G_1\cdots G_s)
 =\sum_{I_1+\cdots+I_s=I}\frac{I!}{I_1!\cdots I_s!}
              (D^{I_1}G_1)\cdots(D^{I_s}G_s),
\]
with coefficient factors expanded by \eqref{a6:coefficient-chain}. Subtract from these sums exactly the transported endpoint $\mathcal N_h^\sharp(\mathcal U,D^I\mathcal U;\cdot)$ already kept on the left of \eqref{a6:time-parent}. Denote the resulting groups by $\widehat F_I^{(a)}$. In the connection group, first remove the two highest-rate distributions displayed in \eqref{a6:connection-parent}; also remove the near-endpoint functional $\Xi_I$ in
\eqref{pc:near-rate}, and call the remaining ordinary density
$\widehat F_{I,\mathrm{reg}}^{(1)}$. This removes both $d=0$ terms and the $d=1$ terms involving $A^{\rm conn}$
in Lemma~\ref{pc:connection-full}. The $d=1$ terms involving $B^{\rm conn}$
remain in the regular density. For $2\le a\le5$ put $\widehat F_{I,\mathrm{reg}}^{(a)}=\widehat F_I^{(a)}$. Let $\Theta_I^{(b)}(\Phi)$ denote the expression in \eqref{a6:connection-parent} with the test $D^I\mathcal U$ replaced by $\Phi$, so that $\Theta_I^{(b)}=\Theta_I^{(b)}(D^I\mathcal U)$. For $\Phi\in V$, we estimate the regular densities in the indicated spatial norms and retain $\Theta_I^{(1)}$, $\Theta_I^{(2)}$ and $\Xi_I$ in duality with $\Phi$. This gives
\begin{align}\label{a6:transport-allocations}
 |\mathfrak N_I(\Phi)|
 &\le C\alpha\left(\sum_{a=1}^4
          \|\widehat F_{I,\mathrm{reg}}^{(a)}\|_{L_Y^1L_X^2}
            +\|\widehat F_{I,\mathrm{reg}}^{(5)}\|_2\right)\|\Phi\|_V\notag\\
 &\qquad+|\Theta_I^{(1)}(\Phi)|+|\Theta_I^{(2)}(\Phi)|+|\Xi_I(\Phi)|,\notag\\
 \|D^J\mathcal P\partial_XD^L z_{\mathcal U}\|_{L_Y^1L_X^2}
 &\le\|D^J\mathcal P\|_{L_Y^2L_X^\infty}\|\partial_XD^L z_{\mathcal U}\|_2,
 \qquad
 \|D^J\Gamma D^L z_{\mathcal U}\|_2
 \le\|D^J\Gamma\|_\infty\|D^L z_{\mathcal U}\|_2,\notag\\
 \sum_I|\mathfrak N_I(D^I\mathcal U)|
 &\le C_K\{E^{1/2}D^{1/2}+E^{3/4}D^{1/4}+E^{1/4}D^{3/4}\}.
\end{align}
For $|\beta|_p\le4$ the low hierarchy supplies $D^\beta z_{\mathcal U}$
in $H^2$, its first derivatives in $L_Y^2L_X^\infty$, and
$D^\beta\partial_T h$ in $H^1(\TT)$. An additional $X$ derivative
of this rate may leave only $L^2$, as treated in
\eqref{pc:connection-sum}. At most one factor can receive five or
more orders. The estimate for $D^J\mathcal P\,\partial_XD^L z_{\mathcal U}$
in \eqref{a6:transport-allocations} uses a low advecting factor. In $F^{(2)}$ with a high $D^J\mathcal P$
use instead
$\|D^J\mathcal P\|_2\|\partial_XD^L z_{\mathcal U}\|_{L_Y^2L_X^\infty}$,
or $\|D^I\mathcal P\|_2\|\partial_X z_{\mathcal U}\|_\infty$
at the endpoint. The term with $L=I$ was already subtracted. In
$F^{(3)}$ pair $\partial_XD^I\mathcal P$ with low velocity and the
\emph{mass} norm of the test, as detailed below. For $|J|_p\le7$
the surface energy gives $BD^J\mathcal U=D^J\partial_T h$ in $L^2$.
At degree eight use \eqref{a6:connection-rate}. In $F^{(4)}$ the
Hessian with at most seven assigned orders belongs to the energy;
at eight orders apply \eqref{a6:time-hessian-trace}. Its high
$\Gamma$ term and the corresponding term of $F^{(5)}$ use the same
normal trace interpolation in \eqref{pc:high-gamma-work}.
The connection $F^{(1)}$ has an exceptional highest time derivative. It must be handled before a density norm is assigned. Direct differentiation of
\[
 R=\begin{pmatrix}h^{-1}&0\\G/h&1\end{pmatrix},\qquad G=\eps Y\partial_X h,
 \qquad h(\partial_T R)z_{\mathcal U}=
 \begin{pmatrix}-\partial_T h\mathcal P/h\\(\partial_TG-G\partial_T h/h)\mathcal P\end{pmatrix}
\]
shows that, after the other coefficients are kept undifferentiated, its highest-rate work on the left is
\begin{align}\label{a6:connection-parent}
 &\underbrace{\alpha\eps\int_\cS Y\partial_X^{j+1}\partial_T^{\ell+1} h
                   \mathcal P(RD^I z_{\mathcal U})_2}_{\Theta_I^{(1)}}\notag\\
 &\qquad\underbrace{-\alpha\int_\cS\partial_X^j\partial_T^{\ell+1} h
         \frac{\mathcal P}{h}\{(RD^I z_{\mathcal U})_1+G(RD^I z_{\mathcal U})_2\}}_{\Theta_I^{(2)}}.
\end{align}
Every remaining product is the finite three-factor partition in
\eqref{pc:connection-sum}. At $j+2\ell=8$ the one-order shift has
a mixed energy and dissipation bound by trace interpolation. To estimate
it by energy alone we integrate once as in \eqref{pc:near-rate}.
The resulting functional $\Xi_I$ satisfies the bound
$C_{\eps,K}E^{1/2}\|\Phi\|_V$. The cases with at least two
derivatives removed are ordinary densities, with all low factors
specified in Lemma~\ref{pc:connection-full}.

For the first term, periodic integration is an exact equality:
\[
 \Theta_I^{(1)}=-\alpha\eps\int_\TT\partial_X^j\partial_T^{\ell+1} h
       \partial_X\left\{\int_0^1Y\mathcal P(RD^I z_{\mathcal U})_2\,\dd Y\right\}\,\dd X.
\]
Only one horizontal derivative now falls on the test. The high height rate is controlled by the current velocity row $D^I\mathcal U$:
\begin{align}\label{a6:connection-rate}
 \|\partial_X^j\partial_T^{\ell+1} h\|_{H^{-1/2}}
   &=\|BD^I\mathcal U\|_{H^{-1/2}}
       \le C_\eps\|D^I\mathcal U\|_H\le C_\eps\alpha^{-1/2}E^{1/2},\notag\\
 \|\partial_X^j\partial_T^{\ell+1} h\|_{H^{1/2}}
   &\le C_\eps\|D^I\mathcal U\|_V\le C_\eps(D_r^\circ)^{1/2},\notag\\
 \|\partial_X^j\partial_T^{\ell+1} h\|_{L^2}
   &\le\|BD^I\mathcal U\|_{H^{-1/2}}^{1/2}\|BD^I\mathcal U\|_{H^{1/2}}^{1/2}
       \le C_\eps\alpha^{-1/4}E^{1/4}(D_r^\circ)^{1/4}.
\end{align}
The first trace is the bounded mass normal trace. The second is the form trace. Both statements include the endpoint $j=0$, $\ell=q$, where $\partial_T^{q+1} h$ has exactly these two trace spaces. Interpolation gives an $L^2(\TT)$ height rate before the volume pairing.
In particular $\partial_T^5 h=B\partial_T^4\mathcal U
\in L^\infty H^{-1/2}\cap L^2 H^{1/2}$ with
$\|\partial_T^5 h\|_2\le C_\eps\alpha^{-1/4}E^{1/4}(D_r^\circ)^{1/4}$
almost everywhere.

Set $K_v=\|\mathcal P\|_{W_X^{1,\infty}}$, taking both suprema
over the strip. Thus $K_v\le C_{\eps,K}(K_6^{\rm low}-1)$; the low norms of
$\mathsf R_h$ and its first derivatives enter $C_{\eps,K}$.
Cauchy--Schwarz in $Y$ and H\"older in $X$ give
\[
 \left\|\partial_X\int_0^1Y\mathcal P(RD^I z_{\mathcal U})_2\,\dd Y\right\|_{L_X^2}
       \le C_{\eps,K}K_v\|D^I\mathcal U\|_V.
\]
Consequently the two pre-Young scales and their respective allowances are
\begin{align}\label{a6:connection-young}
 |\Theta_I^{(1)}|
 &\le C_{\eps,K}\alpha^{3/4}K_vE^{1/4}(D_r^\circ)^{3/4}
    \le\nu D_r^\circ+C_{\eps,K,\nu}\alpha^3K_v^4E,\notag\\
 |\Theta_I^{(2)}|
 &\le C_{\eps,K}\alpha^{1/4}K_vE^{3/4}(D_r^\circ)^{1/4}
    \le\nu D_r^\circ+C_{\eps,K,\nu}\alpha^{1/3}K_v^{4/3}E.
\end{align}
For an arbitrary $V$ test the same integration, before inserting the mass norm of $D^I\mathcal U$ as the test norm, gives
\begin{equation}\label{a6:connection-functional}
 |\Theta_I^{(1)}(\Phi)|+|\Theta_I^{(2)}(\Phi)|
 \le C_{\eps,K}\alpha^{3/4}K_v
       E^{1/4}(D_r^\circ)^{1/4}\|\Phi\|_V.
\end{equation}
Thus horizontal integration by parts bounds the exceptional connection as a functional on $V$. Combining this functional estimate with the regular-density part of \eqref{a6:transport-allocations} gives the arbitrary-test source used in \eqref{s6:top-mass-endpoint}; choosing $\Phi=D^I\mathcal U$ and using \eqref{a6:connection-young} gives the tested total in \eqref{a6:transport-allocations}.
On a finite strong interval \eqref{s6:local-class} already gives
bounded $E$ and integrable $D$. Consequently
$\sqrt E+\sqrt D+E^{1/4}D^{1/4}\in L^2$. The mass transfer, the
two viscous placements, \eqref{a6:connection-functional}, and
the curvature pairing below bound the four sources in $L^2V^*$
before testing. At $I=(0,4)$ this gives the conservative derivative
in \eqref{s6:top-mass-endpoint} required by
Lemma~\ref{realization:mass-trace}, independently of
\eqref{a6:finite-high}.
The fixed $\eps$ is included in the displayed constants. The interpolation is pointwise almost everywhere in time; with $E$ bounded and $D_r^\circ\in L^1$, its integrated work is in $L^1$ by these Young inequalities. The early estimate uses only finiteness of $K_v$, with no late-time smallness assumption. The principal transported endpoint has already canceled the exact mass rate in \eqref{a6:time-test-parent}; \eqref{a6:connection-parent} belongs to the remaining differentiated source and is not canceled a second time. A high spatial coefficient $(\partial_X R)$ in $F^{(4)}$ is controlled by \eqref{a6:time-hessian-trace}. A low coefficient instead leaves one high velocity in the full energy, giving $E^{1/2}D^{1/2}$. When the advecting factor is low, the displayed $\Gamma$ multiplier
bound applies directly. For a high advecting factor in $F^{(5)}$, use
\eqref{pc:high-gamma-work}: its current normal trace is interpolated
between $H^{-1/2}$ and $H^{1/2}$ before the volume pairing, yielding
$C_K(E^{1/2}D^{1/2}+E^{1/4}D^{3/4})$. The same flux identity
$\partial_Y\Gamma=-\partial_X\mathcal P-B\mathcal U$ gives the $F^{(3)}$ endpoint.
Indeed, when every derivative falls on $-\partial_Y\Gamma$, the product is
$(\partial_X D^I\mathcal P+BD^I\mathcal U)R^{\mathsf T}Rz_{\mathcal U}$.
The first summand is paired using
$\|\partial_X D^I\mathcal P\|_2\le C_\eps(D_r^\circ)^{1/2}$,
$\|z_{\mathcal U}\|_\infty\le C_K$ and
$\|D^I\mathcal U\|_H\le C E^{1/2}$. For $BD^I\mathcal U$ use the preceding trace
interpolation.
Every nonprincipal product has a low actual velocity or positive-order geometry factor. The lower factors are supplied by the explicit $K_6^{\rm low}$ list and the finite partitions in Lemma~\ref{pc:connection-full}. These allocations apply to each product in the finite sum, including a high time jet in its high slot.

\emph{5. Curvature and the surface coefficient rate.}
The exact remainder $C_I$ is the $s\ge2$ part of \eqref{a6:coefficient-chain}. Its two endpoint allocations put a high $h$ derivative in $H^{1/2}(\TT)$ and the other factors in $W^{1,\infty}(\TT)$. Internal allocations interpolate between them, and the $H^{1/2}$ difference-quotient bound used in the spatial proof controls the fractional part. 
Indeed the largest positive block has degree at most seven, leaving
$H^1$ for its height gradient, while each other block has degree at
most four and gives a low $H^2\subset W^{1,\infty}$ multiplier.
\begin{align}\label{a6:time-curvature}
 |\mathfrak C_I(D^I\mathcal U)|
 &\le\|C_I\|_{H^{1/2}(\TT)}\|(BD^I\mathcal U)_X\|_{H^{-1/2}(\TT)}
       \le C_KE^{1/2}\|D^I\mathcal U\|_V,\notag\\
 |\mathfrak S_I|&\le\tfrac12\|(\partial_Ta_\Sigma)\|_\infty\|\partial_X D^Ih\|_2^2
       \le C_KE.
\end{align}
The normal trace in the first line is the form trace; no pointwise boundary trace of the top mass-only velocity is used.

Combining \eqref{a6:time-test-parent}, \eqref{a6:mass-allocations}, \eqref{a6:hessian-placements}, \eqref{a6:normal-product-endpoints}, \eqref{a6:transport-allocations}, \eqref{a6:connection-parent}--\eqref{a6:connection-functional}, and \eqref{a6:time-curvature} proves \eqref{a6:time-bound}. Retaining the actual low factors and using the homogeneous recovery in Lemma~\ref{a6:recovery} gives the homogeneous alternative.
\end{proof}

\begin{lemma}[All shifted rate and horizontal connection partitions]
\label{pc:connection-full}
In this lemma write $R=\mathsf R_h$, $E=E_8^\circ$ and $D=D_8^{\rm full}$. Put $I=(j,\ell)$, $|I|_p=j+2\ell\le8$, $\ell\ge1$.
After removal of its exact highest-rate pair, the differentiated
connection $D^I(R^{\mathsf T}h(\partial_T R)z_{\mathcal U})$ is a sum of an ordinary $L^2$
density and a functional on $V$. If $k=K_6^{\rm low}-1$, its tested work is
bounded by
\[
 C_\varepsilon P(k)E^{1/2}D^{1/2},\qquad P(0)=0,
\]
on a fixed bounded low neighborhood. Its full highest-rate pair has
the additional bounds
$C_\varepsilon P(k)(E^{1/4}D^{3/4}+E^{3/4}D^{1/4})$.
\end{lemma}
\begin{proof}
The actual vector density, before any differentiation, is
\begin{equation}\label{pc:connection-expanded}
 R^{\mathsf T}h(\partial_T R)z_{\mathcal U}
 =\mathcal P\{A^{\rm conn}(h,\partial_X h,Y)\partial_X\partial_T h+B^{\rm conn}(h,\partial_X h,Y)\partial_T h\},
\end{equation}
where
\[
 A^{\rm conn}=(\varepsilon YG/h,\varepsilon Y),\qquad
 B^{\rm conn}=(-(1+G^2)/h^2,-G/h),\qquad G=\varepsilon Y\partial_X h.
\]
For $J+K+L=I$ the complete summands are
\begin{equation}\label{pc:connection-sum}
 \frac{I!}{J!K!L!}
   \underbrace{(D^J\mathcal P)(D^KA^{\rm conn})\partial_XD^L\partial_T h}_{A_{JKL}},\qquad
 \frac{I!}{J!K!L!}
   \underbrace{(D^J\mathcal P)(D^KB^{\rm conn})D^L\partial_T h}_{B_{JKL}}.
\end{equation}
The coefficient derivative $D^KA^{\rm conn}$ (or $D^KB^{\rm conn}$) is its actual rational
chain sum: each positive derivative is distributed among factors
$h^{-1}$ and $G$, with the usual multinomial coefficients. Every
such derivative has total parabolic order $|K|_p$. Thus the following
allocation also covers all rational subpartitions.

Write $L=(p,a)$ and $d=|J+K|_p$.
For $d=0$ the two terms are exactly the highest-rate pair already
displayed in \eqref{a6:connection-parent}. In particular the rate is
$\partial_X^{j+1}\partial_T^{\ell+1} h$ or $\partial_X^j\partial_T^{\ell+1} h$.
The two normal trace bounds for $BD^I\mathcal U$ give the
two bounds stated in the lemma; the low factor is $\mathcal P$ and its first
horizontal derivative, which vanish at rest.

For $d=1$ necessarily $J+K=(1,0)$, $L=(j-1,\ell)$ and $j\ge1$.
The sum of the two $A^{\rm conn}$ terms is
$j\,\partial_X(A^{\rm conn}\mathcal P)\partial_X^j\partial_T^{\ell+1} h$.
For arbitrary $\Phi\in V$, integration by parts gives
\begin{align}\label{pc:near-rate}
 &\alpha j\int\partial_X^j\partial_T^{\ell+1} h
                   \partial_X(A^{\rm conn}\mathcal P)\cdot z_\Phi\\
 &\quad=-\alpha j\int\partial_X^{j-1}\partial_T^{\ell+1} h
       \{\partial_{XX}(A^{\rm conn}\mathcal P)\cdot z_\Phi
                       +\partial_X(A^{\rm conn}\mathcal P)\cdot\partial_Xz_\Phi\}.
       \notag
\end{align}
The surface energy controls this derivative since
$j-1\le7-2\ell=8-2(\ell+1)+1$.
The low coefficients use $h$ through four derivatives and $\mathcal P$
through three spatial derivatives. Cauchy--Schwarz in $Y$ and the
horizontal embedding give
\[
 |\eqref{pc:near-rate}|\le
 C_\varepsilon P(k)E^{1/2}\|\Phi\|_V.
\]
The $B^{\rm conn}$ terms for $d=1$ are ordinary densities: their height rate has
order $j-1$ and the same energy bound. The integration in
\eqref{pc:near-rate} avoids using the dissipation at the boundary
$j+2\ell=8$.

For $d\ge2$, the $A^{\rm conn}$ height factor is
$\partial_X^{p+1}\partial_T^{a+1} h$ and satisfies
\[
 p+1\le7-2a,
 \quad\text{because }p+2a=|L|_p\le8-d\le6.
\]
It is therefore in the surface energy. If $|L|_p\ge4$, put it in
$L_X^2$ and put $D^J\mathcal P$ in $L_Y^2L_X^\infty$; all other coefficient
factors are low because $|J+K|_p\le4$. The one extra horizontal
derivative of $D^J\mathcal P$ and the coefficient multiplier are supplied by
$K_6^{\rm low}$. The resulting density is bounded by
$C_\varepsilon P(k)E^{1/2}$.

If $|L|_p\le3$, the height rate including its displayed $X$
derivative is a low $L_X^\infty$ multiplier:
$|L|_p+3+1\le7$, the last one being the horizontal embedding order.
If $|J|_p\ge5$, put $D^J\mathcal P$ in its high $L^2$ slot; then $|K|_p\le3$.

When $|K|_p\ge5$, put any factor of degree at least five in $L_X^2$,
and $D^J\mathcal P$ in $L_Y^2L_X^\infty$ since $|J|_p\le3$. There is at most
one such factor. If none occurs, put one positive derivative in $L_X^2$
and the others in $L_X^\infty$: for instance $D^{(4,2)}(G^2)$
contains $12(\partial_X^2\partial_T G)^2$. When both degrees
are at most four, all coefficient multipliers are low and one
velocity factor can still be put in its energy norm. These alternatives
exhaust the integer partitions of $I$ and give the same density bound.
For the $B^{\rm conn}$ family omit one $X$ derivative of the rate: it is low
when $|L|_p\le4$, and otherwise high with $|J+K|_p\le3$.
This proves its bound by the same allocations.

For example the middle sum at $I=(0,4)$ with undifferentiated
$A^{\rm conn}$ is
\[
 A^{\rm conn}\big[4(\partial_X\partial_T^2h)\partial_T^3\mathcal P
 +6(\partial_X\partial_T^3h)\partial_T^2\mathcal P
 +4(\partial_X\partial_T^4h)\partial_T\mathcal P\big].
\]
Use successively low $\partial_T^2h\in H^3$ with the high flux,
high $\partial_T^3h\in H^3$ with $\partial_T^2\mathcal P\in H^2$,
and high $\partial_T^4h\in H^1$ with $\partial_T\mathcal P\in H^4$.
The differentiated coefficients and the second family are included
in \eqref{pc:connection-sum}.

Every high-height or high-coefficient term has a low actual velocity
factor; every high-velocity term contains a lower-order derivative of $\partial_T h$.
These factors vanish at rest, proving $P(0)=0$ for the density and
functional estimates. Combining the $d=0$, $d=1$ and $d\ge2$ cases,
and then testing with $\Phi=D^I\mathcal U$, proves the lemma.
\end{proof}

\subsection{Vanishing coefficients in the homogeneous estimate}
Fix a bounded neighborhood of flat rest and put $k=K_6^{\rm low}-1$, $E=E_8^\circ$, $D=D_8^{\rm full}$.
The constants below depend on that neighborhood and on $\varepsilon$;
$P$ denotes a fixed increasing polynomial with $P(0)=0$.
The source-by-source pre-Young bounds are as follows:
\begin{center}
\begin{tabular}{@{}>{\raggedright\arraybackslash}p{.24\linewidth}
>{\raggedright\arraybackslash}p{.34\linewidth}
>{\raggedright\arraybackslash}p{.35\linewidth}@{}}
source & retained vanishing low factor & resulting work\\\hline
spatial pressure and divergence & a derivative of $h$ of order at least one, or a low
velocity in the high-geometry alternative &
$C_\varepsilon P(k)(E+E^{1/2}D^{1/2})$\\
spatial viscous coefficients & low $h-\bar h$, or low $\nabla w$
when geometry is high & $C_\varepsilon P(k)E^{1/2}D^{1/2}$\\
spatial transport IV and V & low $\nabla_hw$, geometry derivative,
velocity or $\partial_T h$ &
$C_\varepsilon P(k)(E+E^{1/2}D^{1/2})$\\
kinematics in IX & derivatives of $w^1|_1$ or $\partial_T h$ &
$C_\varepsilon P(k)(E+E^{1/2}D^{1/2})$\\
complete spatial traction & low actual stress in the high-normal
alternative; otherwise a low positive normal derivative &
$C_\varepsilon P(k)(E+E^{1/2}D^{1/2}
 +E^{3/4}D^{1/4}+E^{1/4}D^{3/4})$\\
mass commutators & $(\partial_X C),(\partial_X^2C)$ or a coefficient differentiated in time,
high coefficients multiply a low actual acceleration &
$C_\varepsilon P(k)(E+E^{1/2}D^{1/2})$\\
time viscosity, both Hessians & low velocity in the high-geometry
alternative, or a low differentiated geometry coefficient &
$C_\varepsilon P(k)(E^{1/2}D^{1/2}+E^{1/4}D^{3/4})$\\
ordinary weak transport densities & a low actual velocity, flux or
height rate after the principal transport cancellation &
$C_\varepsilon P(k)(E^{1/2}D^{1/2}+E^{3/4}D^{1/4}
 +E^{1/4}D^{3/4})$\\
shifted connection & the explicit factors in
Lemma~\ref{pc:connection-full} &
$C_\varepsilon P(k)(E^{1/2}D^{1/2}+E^{1/4}D^{3/4}
 +E^{3/4}D^{1/4})$\\
nonlinear curvature and $(\partial_Ta_\Sigma)$ & $\partial_X h$ for two-factor partitions;
a low positive-order height jet for longer partitions;
$\partial_X h\partial_X\partial_T h$ for $(\partial_Ta_\Sigma)$ &
$C_\varepsilon P(k)(E+E^{1/2}D^{1/2})$
\end{tabular}
\end{center}
In the pressure row, the constant pressure is the actual normal-traction
representative and vanishes at rest. In the traction row the flat
linear capillary stress remains principal; only its remainder belongs
to the displayed source. The mass-rate term cancels exactly with the principal transport term.

The three fractional estimates in the table follow from the
actual identities. The nonlinear curvature remainder is
\begin{equation}\label{pc:curvature-vanishing}
 C_I=\sum_{s\ge2}\frac1{s!}
   \sum_{\substack{I_1+\cdots+I_s=I\\|I_b|_p>0}}
    \frac{I!}{I_1!\cdots I_s!}
    f_\varepsilon^{(s)}(\partial_X h)\prod_{b=1}^s D^{I_b}\partial_X h.
\end{equation}
For $s=2$, $f_\varepsilon''(\partial_X h)$ vanishes with $\partial_X h$.
For $s\ge3$, the higher derivatives of $f_\varepsilon$ need only be
bounded: at least one $I_b$ has parabolic degree at most two since
$|I|_p\le8$. Keep that positive-order height jet in its low multiplier
norm, where it vanishes at rest. For instance at $I=(0,3)$ the term
$f_\varepsilon'''(\partial_X h)((\partial_X\partial_T h))^3$ is controlled by the low
$(\partial_X\partial_T h)$ factors, not by $f_\varepsilon'''(0)$, which equals
$-3\varepsilon^2$. The same high-slot fractional allocation as above
therefore gives
\[
 \|C_I\|_{H^{1/2}}\le C_\varepsilon P(k)E^{1/2},\qquad
 |\langle C_I,(BD^I\mathcal U)_X\rangle|
      \le C_\varepsilon P(k)E^{1/2}D^{1/2}.
\]
Also
$(\partial_Ta_\Sigma)=-3\varepsilon^2\partial_X h(1+\varepsilon^2(\partial_X h)^2)^{-5/2}\partial_X\partial_T h$,
so its energy work has the listed vanishing factor.

In the fifth weak transport density the left-hand advecting-flux term
is exactly
\begin{equation}\label{pc:high-gamma-work}
 -\alpha\int_{\mathcal S}D^I\Gamma R^{\mathsf T}Rz_{\mathcal U}
                          \cdot\partial_YD^I z_{\mathcal U},
 \qquad D^I\Gamma=D^I\mathcal Q-YBD^I\mathcal U.
\end{equation}
At fixed $\varepsilon$, the mass and form normal traces give
\[
 \|BD^I\mathcal U\|_{H^{-1/2}}\le C_\varepsilon E^{1/2},\qquad
 \|BD^I\mathcal U\|_{H^{1/2}}\le C_\varepsilon D^{1/2},\qquad
 \|BD^I\mathcal U\|_2\le C_\varepsilon E^{1/4}D^{1/4}.
\]
Thus $\|D^I\Gamma\|_2\le
C_\varepsilon(E^{1/2}+E^{1/4}D^{1/4})$.
Since $R^{\mathsf T}Rz_{\mathcal U}$ is a low actual-velocity multiplier,
the absolute value of \eqref{pc:high-gamma-work} is bounded by
\[
 C_\varepsilon P(k)
             (E^{1/2}D^{1/2}+E^{1/4}D^{3/4}).
\]
This is an interpolation of the mass normal trace before the volume
pairing, and supplies the extra scale in the ordinary-transport row.

Finally put $S=\mathbb D_h w-pI$ and
$\tau_a=\partial_X^a(\kappa_\varepsilon/\varepsilon)I-
\partial_X^aS$. The internal complete spatial traction is
\begin{equation}\label{pc:traction-eight-parent}
 \mathrm{VIII}_j=
 \sum_{a=1}^{j-1}\binom{j}{a}\int_{\mathbb T}
                  \tau_a\partial_X^{j-a}n\cdot Q_j|_1,
             \qquad 2\le j\le8.
\end{equation}
The actual trace interpolation is
$\|Q_j|_1\|_2\le C_\varepsilon E^{1/4}D^{1/4}$.
If $j-a\le4$, the positive normal derivative is a low vanishing
$L^\infty$ factor; the stress trace is bounded by
$C_\varepsilon(D^{1/2}+E^{1/2})$, the second term controlling the
capillary part. Hence this branch is at most
\[
 C_\varepsilon P(k)
       (E^{1/4}D^{3/4}+E^{3/4}D^{1/4}).
\]
If $j-a\ge5$, then $a\le3$. Put $\tau_a$ in its low vanishing
$L^\infty$ norm, using $w\in H^6$, $p\in H^5$, $h\in H^7$,
and the normal derivative in its high $L^2$ norm. This branch is
bounded by $C_\varepsilon P(k)E^{3/4}D^{1/4}$.
Combining the two cases, we bound the sum in
\eqref{pc:traction-eight-parent} by
$C_\varepsilon P(k)(E^{1/4}D^{3/4}+E^{3/4}D^{1/4})$.

The three linear contributions to recovery are the Dirichlet
operator, the next time acceleration and the normal traction.
Their bounds are given by \eqref{E:descent} and
\eqref{a6:pressure-mean-bound}. The remaining products were
estimated in \eqref{E:homogeneous}. On the fixed neighborhood,
$P(k)\le Ck$ and $E\le C_PD$. Thus each entry in the table is at
most $CkD$. This polynomial bound concerns the differentiated
products, independently of the continuous function used for recovery
on past time intervals.

\begin{proof}[Proof of Proposition~\ref{a6:classical-estimate}]
\emph{Justification of the tests.}
Here are the time product rules behind the two identities. Put
$V_b=\{v\in H^1(\cS)^2:v|_0=0\}$. For a strong solution,
\begin{equation}\label{s6:strong-testing}
 \begin{aligned}
 Q_j&\in L^2V_b,& \partial_T Q_j&\in L^2 V_b^*,\\
 \partial_X^j(h-\bar h),\ \partial_X^j\partial_T^\ell h&\in L^2H^{3/2},&
 \partial_T \partial_X^j(h-\bar h),\ \partial_T \partial_X^j\partial_T^\ell h&\in L^2H^{1/2}.
 \end{aligned}
\end{equation}

Indeed $\partial_T w\in L^2H^7$ by the product estimates preceding
\eqref{s6:surface-hilbert-pairs}. For $j=r$ put the last
horizontal derivative of $\partial_T w$ on the test. In the correction
$\partial_X^j\partial_T h\in L^2H^{1/2}$ multiplies a bounded derivative
of $w$, and $\partial_X^jh\in L^\infty H^1$ multiplies
$\partial_T(\mathcal D_2w)\in L^2L^2$. This proves the velocity
claim. The surface claims follow from \eqref{s6:local-class},
including $\partial_T^{q+1} h=B\partial_T^q\mathcal U$. The $H^{1/2}$, $L^2$,
$H^{-1/2}$ triple for the horizontal surface derivatives gives
the area Hessian product rule, since $a_\Sigma$ and $(\partial_Ta_\Sigma)$ are bounded
multipliers on these spaces. The corresponding rule for $Q_j$
uses the mass $h$ on $L^2$. Both rules follow by time averaging
or Lemma~\ref{realization:mass-trace}.

For $\partial_X^j\partial_T^\ell\mathcal U$ with $\ell<q$ the next time row is in
$L^2H^{r-2\ell-1}$ before $j$ horizontal derivatives, so the last
derivative can again fall on the test. At $(0,q)$ use the
conservative derivative \eqref{s6:top-mass-endpoint} and
Lemma~\ref{realization:mass-trace}. That estimate uses only
the spatial bounds already finite on $I$. It does not require
the energy inequality being proved. In the spatial equation take
horizontal differences of the full weak stress identity first,
combining its boundary terms as in \eqref{a6:spatial-ledger}
before taking the limit. The undifferentiated stress is in
$L^2H^r$, its top trace in $L^2H^{r-1/2}$, so even the last
horizontal derivative of that trace acts on $L^2H^{1/2}$.
The pressure transfer is horizontal integration in distributions.
The products in \eqref{a6:volume-allocation} and
\eqref{a6:traction-allocation} converge by translation continuity
in the indicated spatial and time norms. This gives both identities
in time distributions with integrable right sides.

Combining the purely spatial estimates with those for time derivatives gives, before absorption,
\begin{equation}\label{a6:all-pre-young}
 |\mathcal T_{\rm differentiated}|
 \le C_K\left[E+E^{1/2}D^{1/2}
                    +E^{3/4}D^{1/4}+E^{1/4}D^{3/4}\right],
 \qquad E=E_r^\circ,\quad D=D_r^{\rm full}.
\end{equation}
Let $L$ be the number of terms after the spatial and time sums have been collected. For each term choose an allowance $\nu/L$, using
\[
 \begin{aligned}
 A E^{1/2}D^{1/2}&\le\eta D+\frac{A^2}{4\eta}E,\\
 A E^{3/4}D^{1/4}&\le\eta D+C\eta^{-1/3}A^{4/3}E,\\
 A E^{1/4}D^{3/4}&\le\eta D+C\eta^{-3}A^4E,
 \qquad\eta=\nu/L.
 \end{aligned}
\]
These are Young exponents $(2,2)$, $(4,4/3)$ and $(4/3,4)$, respectively. Summing uses one total allowance $\nu$ and gives
$\nu D+C_{K,\nu}E$.  When $K_6^{\rm low}-1$ is small, every differentiated remainder contains a vanishing low factor, so before Young the alternative bound is
$C(K_6^{\rm low}-1)(E+D)$.

\newpage
\emph{The differentiated energy and the final absorption.}
The estimates for time derivatives and the Dirichlet--traction recovery supply the surface dissipation in this calculation.  The quantity differentiated is precisely \eqref{s6:actual-energy}:
\begin{align}\label{a6:modified-energy}
 Y_r={}&\mathscr S_\eps(h)+\frac\alpha2\int_\cS h|Q_0|^2
 +\frac12\sum_{j=1}^r\left(\alpha\int_\cS h|Q_j|^2+
                                      \int_\TT a_\Sigma|\partial_X^{j+1}h|^2\right)\notag\\
 &+\frac12\sum_{\ell\ge1,\ j+2\ell\le r}
             \left(\alpha M_h^\sharp(\partial_X^j\partial_T^\ell\mathcal U,\partial_X^j\partial_T^\ell\mathcal U)+
                                      \int_\TT a_\Sigma|\partial_X^{j+1}\partial_T^\ell h|^2\right),\notag\\
 \mathscr S_\eps(h)={}&\int_\TT\frac{\sqrt{1+\eps^2(\partial_X h)^2}-1}{\eps^2}.
\end{align}
The zeroth row uses the exact mechanical identity \eqref{s6:physical-identity}, including the exact nonlinear area energy.  The positive low bounds on $h$ and $a_\Sigma$, the mass comparison, and Poincare give
$c_KE_r^\circ\le Y_r\le C_KE_r^\circ$.
The tested principal viscous sum controls $c_KD_r^\circ$.  For a corrected Cartesian field this follows from the bottom Korn inequality; its divergence need not vanish.

Use the recovery $D_r^{\rm full}\le C_K(D_r^\circ+E_r^\circ)$ in the total Young remainder following \eqref{a6:all-pre-young}.  Choose the one total allowance $\nu$ after $C_K$ so that $\nu C_K\le c_K/2$.  The remaining contribution is $C_KE_r^\circ$.  This proves \eqref{a6:finite-high}.  
Near the flat rest state, retain the factor $K_6^{\rm low}-1$ before applying
Young's inequality. The tested identities give the first inequality
of \eqref{a6:late-high}, and the second yields
\[
 Y_r'+c_0D_r^\circ
 \le C_0(K_6^{\rm low}-1)D_r^{\rm full}
 \le C_0C_1(K_6^{\rm low}-1)D_r^\circ .
\]
Choose $d_*\le\min\{d_{\rm rec},c_0/(2C_0C_1)\}$.
For $K_6^{\rm low}-1\le d_*$ we obtain $Y_8'+(c_0/2)D_8^\circ\le0$.
Use $Y_8\le C_YC_1D_8^\circ$ on one half and $D\le C_1D_8^\circ$
on the other:
\[
 Y_8'+\frac{c_0}{4C_YC_1}Y_8+\frac{c_0}{4C_1}D\le0 .
\]
The threshold depends only on the low trajectory.

\end{proof}

\par\bigskip
\noindent\textbf{Acknowledgments.} The author would like to thank Professor Chenyun Luo, his master's thesis advisor, for introducing him to the problem of long-time stability of free-surface flows with large-amplitude surface variations.

\clearpage
\phantomsection

\end{document}